\documentclass[11pt,a4paper]{article}
\usepackage[left=21.5mm,right=21.5mm,top=21mm,bottom=22mm,headsep=6mm,footskip=11mm]{geometry}
\usepackage[T1]{fontenc}
\usepackage{lmodern,amsmath,amssymb,amsthm,mathtools,booktabs,tabularx}
\usepackage{microtype,mathrsfs,xcolor,fancyhdr}
\definecolor{paperlink}{RGB}{0,0,114}
\usepackage[hypertexnames=false]{hyperref}
\hypersetup{colorlinks=true,linktoc=all,linkcolor=paperlink,citecolor=paperlink,urlcolor=paperlink,pdfstartview=Fit,
 pdftitle={Global stability and sharp energy decay for slowly rotating viscous stars},
 pdfauthor={Ming Cheng, Zhiwu Lin, Yucong Wang},
 pdfkeywords={Navier-Stokes-Poisson system, rotating stars, physical vacuum, nonlinear stability, sharp energy decay},
 pdfsubject={Nonlinear free-boundary Navier--Stokes--Poisson equations}}
\definecolor{revision}{RGB}{192,0,0}
\newif\ifshowchanges
\showchangesfalse % Use \showchangestrue to display the original revision regions.
\newcommand{\RevisionInk}{\ifshowchanges\color{revision}\hypersetup{linkcolor=revision,citecolor=revision,urlcolor=revision}\else\color{black}\fi}
\newtheorem{theorem}{Theorem}[section]
\newtheorem{lemma}[theorem]{Lemma}
\newtheorem{proposition}[theorem]{Proposition}
\newtheorem{corollary}[theorem]{Corollary}
\theoremstyle{remark}
\numberwithin{equation}{section}
\hypersetup{bookmarksdepth=3}
\title{Global stability and sharp energy decay\\for slowly rotating viscous stars}
\author{Ming Cheng\textsuperscript{1}\qquad Zhiwu Lin\textsuperscript{2}\qquad Yucong Wang\textsuperscript{3,4}\\[0.55em]
  \small\textsuperscript{1}College of Mathematics, Jilin University, Changchun 130012, China\\
  \small\href{mailto:mcheng314@jlu.edu.cn}{\texttt{mcheng314@jlu.edu.cn}}\\[0.25em]
  \small\textsuperscript{2}School of Mathematical Sciences, Fudan University, Shanghai 200433, China\\
  \small\href{mailto:zwlin@fudan.edu.cn}{\texttt{zwlin@fudan.edu.cn}}\\[0.25em]
  \small\textsuperscript{3}School of Mathematics and Computational Science, Xiangtan University,\\
  \small Xiangtan, Hunan 411105, China\\[0.35em]
  \small\textsuperscript{4}Hunan Research Center of the Basic Discipline, Fundamental Algorithmic\\
  \small Theory and Novel Computational Methods, Xiangtan University,\\
  \small Xiangtan, Hunan 411105, China\\[0.5em]
  \small\textit{Corresponding author}\enspace Yucong Wang\quad
  \href{mailto:yucongwang666@163.com}{\texttt{yucongwang666@163.com}}}
\date{}
\begin{document}
\maketitle
\begin{abstract}
\begingroup\RevisionInk{}We study the nonlinear stability of slowly and rigidly rotating viscous stars with a physical vacuum boundary and constant positive shear and bulk viscosities. For polytropes with adiabatic exponent between four thirds and two, we prove global existence and uniqueness of strong solutions for small axisymmetric perturbations of a fixed star with nonzero angular velocity. The perturbations may have swirl. They preserve the mass, center of mass, and angular momentum and have zero linear momentum. We assume that the linearized equations have no spectrum in the open right half-plane and that axial translation spans the kernel of the density form at fixed mass and angular momentum. We verify both conditions for the slowly rotating stars issuing from each spherical polytrope in this range.

The excess mechanical energy decays algebraically. We prove that the decay rate is sharp by dilating the star and adjusting its angular velocity to keep the angular momentum fixed. For these solutions the unit normal and mean curvature converge uniformly, although the integral of the absolute difference between the inward enthalpy slopes stays bounded away from zero at large times. To estimate the particle displacement, we transport test fields that preserve the mass distribution and estimate each angular frequency band separately on layers of fixed depth. We prove convergence of the density and velocity and of the particle map in a frame rotating with the instantaneous rigid angular velocity.\endgroup{}
\end{abstract}
\begin{quote}
\small\raggedright
\textbf{Keywords.} Navier--Stokes--Poisson system, rotating stars, physical vacuum,
\mbox{nonlinear stability, sharp energy decay.}
\par\smallskip
\noindent\textbf{2020 Mathematics Subject Classification.}
Primary 35B35. \mbox{Secondary 35B40, 35Q35, 35R35, 76E20.}
\end{quote}

% Contents: list only the main sections, appendices, and back matter.
\begingroup
\makeatletter
\hypersetup{linkcolor=black}
\c@tocdepth=1\relax
\large
\addvspace{1.5em}
\pdfbookmark[1]{Contents}{papercontents}
{\centering\scshape\contentsname\par}
\medskip
\renewcommand*{\numberline}[1]{%
  \ifcat A\@car#1\@nil
    \makebox[6.5em][l]{\appendixname~#1.}%
  \else
    \makebox[2em][l]{#1.}%
  \fi}
\renewcommand*{\l@section}[2]{\noindent#1\nobreak\hfill\nobreak#2\par}
\@starttoc{toc}
\makeatother
\endgroup

\section{Introduction}\label{sec:r4-introduction}\label{round:system}
Consider the three-dimensional free-boundary Navier--Stokes--Poisson system for a viscous star surrounded by vacuum,
\begin{equation}\label{eq:model}
 \begin{cases}
  \partial_t\rho+\operatorname{div}(\rho u)=0 &\text{in }\Omega(t)\,,\\
  \rho(\partial_t u+u\cdot\nabla u)+\nabla P(\rho)+\rho\nabla V_\rho
    =\operatorname{div}\sigma(Du) &\text{in }\Omega(t)\,,\\
  \Delta V_\rho=4\pi\rho &\text{in }\mathbb R^3\,,\\
  \rho=0\,,\quad (\sigma(Du)-P(\rho)\mathrm{Id})n=0 &\text{on }\partial\Omega(t)\,,\\
  V_{\partial\Omega}=u\cdot n &\text{on }\partial\Omega(t)\,,\\
  V_\rho(t,y)\to0 &\text{as }|y|\to\infty\,.
 \end{cases}
\end{equation}
Here~$t>0$ is the time, $y\in\mathbb R^3$ is the spatial variable, and~$\Omega(t)=\{y:\rho(t,y)>0\}$ is the bounded region occupied by the star. We denote the density, velocity in an inertial frame, and gravitational potential by~$\rho$, $u$, and~$V_\rho$, respectively. The outward unit normal and normal velocity of the free surface are denoted by~$n$ and~$V_{\partial\Omega}$. The boundary conditions express the vanishing of the traction and the motion of the boundary with the fluid. We prescribe the initial data
\begin{equation*}
 \Omega(0)=\Omega_0\,,\qquad
 (\rho,u)(0,y)=(\rho_0,u_0)(y)\quad\text{for }y\in\Omega_0\,.
\end{equation*}
We normalize the gravitational constant to one and extend the density by zero outside the fluid. For a density~$f$ the Newtonian potential is
\begin{equation*}
 V_f(y)=-\int_{\mathbb R^3}\frac{f(y')}{|y-y'|}\,dy'\,.
\end{equation*}
We write~$Du=(\partial_{y_j}u_i)_{i,j=1}^3$ and denote the identity by~$\mathrm{Id}$. The pressure law and the viscous stress are given by
\begin{equation*}
 P(z)=Kz^\gamma\,,\qquad
 \sigma(A)=\mu(A+A^\top)+\lambda\operatorname{tr}(A)\mathrm{Id}\,,
\end{equation*}
where~$K>0$, $4/3<\gamma<2$, and~$A$ is a real~$3\times3$ matrix. The shear and bulk viscosities~$\mu$ and~$\lambda+2\mu/3$ are positive constants. We define the internal energy density~$H_0$, the specific enthalpy~$h$, and the exponents~$\alpha$ and~$m$ by
\begin{equation*}
 H_0(z)=\frac{Kz^\gamma}{\gamma-1}\,,\qquad
 h(z)=H_0'(z)=\frac{K\gamma}{\gamma-1}z^{\gamma-1}\,,\qquad
 \alpha=\frac1{\gamma-1}\,,\quad m=\alpha+1=\frac{\gamma}{\gamma-1}\,.
\end{equation*}

We consider a star rotating rigidly about the~$y_3$-axis with a small nonzero angular velocity~$\omega_*$. Let~$e_1,e_2,e_3$ be the standard basis of~$\mathbb R^3$, $e_z=e_3$, $Ly=e_z\times y$, $y_\perp=(y_1,y_2,0)$, and~$r=|y_\perp|$. Let~$s$ be the axisymmetric equilibrium density, $\Omega_s=\{s>0\}$ its connected fluid region, and~$\Gamma_s=\partial\Omega_s$. We choose the origin so that~$\int_{\Omega_s}y_3s\,dy=0$. By axial symmetry the center of mass is then at the origin. The rigid velocity has zero viscous stress and material acceleration~$-\omega_*^2y_\perp$. Since~$\nabla P(s)=s\nabla h(s)$, the equilibrium and the physical vacuum condition take the form
\begin{equation}\label{eq:hydrostatic}
 \begin{cases}
  \rho=s\,,\quad u=\omega_*Ly\,,\quad
       \Phi_s=V_s-\tfrac12\omega_*^2|y_\perp|^2 &\text{in }\Omega_s\,,\\
  h(s)+\Phi_s=c_* &\text{in }\overline\Omega_s\,,\\
  s=0\,,\quad 0<c_g\le\partial_n\Phi_s\le C_g &\text{on }\Gamma_s\,.
 \end{cases}
\end{equation}
Here~$\Phi_s$ is the effective potential, $c_*$ is a constant, $c_g,C_g$ are positive constants, and~$\partial_n$ denotes the outward normal derivative. Thus the inward normal derivative of~$h(s)$ on~$\Gamma_s$ is strictly positive. For~$\delta_s(y)=\operatorname{dist}(y,\Gamma_s)$, we have~$s\asymp\delta_s^\alpha$ and~$P(s)\asymp\delta_s^m$ near the surface inside~$\Omega_s$. We use~$\asymp$ for two-sided bounds by positive constant multiples.

\subsection{Previous works}

\begingroup\RevisionInk{}Lynden-Bell and Ostriker~\cite{LBO} studied dynamical and secular stability by a variational method. Friedman, Ipser, and Sorkin~\cite{FIS} used mass extrema along sequences of uniformly rotating relativistic stars at fixed angular momentum to study axisymmetric secular instability. In a Newtonian ellipsoidal model, Lai, Rasio, and Shapiro~\cite{LRS} compared the criteria for dynamical and secular instability. Shapiro~\cite{ShapiroBar} studied viscosity-driven nonaxisymmetric bar modes.\endgroup{}

\begingroup\RevisionInk{}Strauss and Wu~\cite{SW} continued spherical equilibria at fixed mass, allowing the angular velocity to depend on the cylindrical radius. For polytropes with~$6/5<\gamma<2$ and~$\gamma\ne4/3$, the spherical mass has nonzero derivative with respect to the central density, as required in their construction. For the same exponents, Jang and Makino~\cite{JM} showed that the mass and a sufficiently small constant angular velocity locally determine the central density. Under rigid rotation the viscous stress vanishes, so the corresponding equilibria solve both the Euler--Poisson and the Navier--Stokes--Poisson systems.\endgroup{}

\begingroup\RevisionInk{}In cylindrical coordinates~$(r,\varphi,z)$, where~$z=y_3$, we write~$u^r,u^\varphi,u^z$ for the radial, azimuthal, and axial components of the velocity. In an axisymmetric Euler--Poisson flow the specific angular momentum~$j=r u^\varphi$ satisfies $(\partial_t+u\cdot\nabla)j=0$. Transport of mass therefore conserves $\int_{\Omega(t)}\rho f(j)\,dy$ for every smooth~$f$ on the range of~$j$.\endgroup{}
\begingroup\RevisionInk{}Taking~$f(j)=j$ gives total angular momentum. For an angular velocity profile~$\omega=\omega(r)$ satisfying the Rayleigh condition~$r^{-3}\partial_r(r^4\omega^2)>0$ and under their surface hypotheses, Lin and Wang~\cite{LW} computed the dimension of the linearly unstable subspace for axisymmetric perturbations. Their density form involved the change in mass inside each coaxial cylinder. Under assumptions on the angular momentum profile and its evolution, Luo and Smoller~\cite[Theorem~3.3 and Remark~9]{LS} proved conditional stability of a rotating minimizer unique up to axial translation. Without uniqueness they considered stability of the set of minimizers.\par
For linearly stable nonrotating stars with nonzero mass derivative with respect to central density, Lin, Wang, and Zhu~\cite[Theorems~1.2--1.3]{LWZhu} proved orbital stability under the assumptions of global existence of a finite-energy weak solution and continuity in time of the distance functional. Under additional hypotheses on the pressure law, they constructed global weak solutions that remain close to equilibrium for small spherical perturbations.\endgroup{}

\begingroup\RevisionInk{}For small spherical perturbations of equal mass, Luo, Xin, and Zeng~\cite{LXZ} proved global existence of strong solutions and convergence to the Lane--Emden equilibrium, including convergence of the free boundary, for~$4/3<\gamma<2$. Luo, Y.-L.~Wang, and Zeng~\cite{LWZ} treated more general pressure laws, including those for white dwarfs and for polytropes with~$\gamma\ge2$. Jang and Tice~\cite[Theorem~1.3]{JT} proved nonlinear instability of Lane--Emden equilibria under radial perturbations for~$6/5<\gamma<4/3$. For a class of pressure laws, Cheng, Lin, and Wang~\cite{CLWRadial} proved a turning point principle for nonrotating viscous stars. Away from stationary points of the mass as a function of central density, they deduced nonlinear asymptotic stability from linear stability for small, mass-preserving spherical perturbations.\endgroup{}

\begingroup\RevisionInk{}In spherical symmetry the strict increase of the enclosed mass determines the particle radius~$R(t,a)$ at time~$t$ from its initial value~$a$ through $\int_0^{R(t,a)}\rho(t,r)r^2\,dr=\int_0^a\rho_0(r)r^2\,dr$, where~$r$ denotes spherical radius. Axisymmetric displacements can preserve the density even when particles move in meridian planes or change their azimuths.\endgroup{}

\begingroup\RevisionInk{}Li and Guo~\cite{LG} proved global existence of axisymmetric strong solutions with a vacuum free boundary and obtained decay rates for derivatives of the velocity components. For a bounded star, conservation of momentum determines the rigid motions to be removed when studying the velocity itself. We fix the linear momentum to be zero and subtract the rigid velocity determined by the angular momentum and the instantaneous moment of inertia.\endgroup{}

For rigidly rotating viscous stars, Cheng, Lin, and Wang~\cite[Theorem~1.1]{CLW} showed that the total algebraic multiplicity of the unstable spectrum equals the negative index of the density form at fixed angular momentum on axisymmetric variations of zero mass. They allowed perturbations without equatorial symmetry. Here the negative index is the maximal dimension of a subspace on which the form is negative definite. We follow the numbering of the first arXiv versions of~\cite{CLW,StrongUnstable}. In these two papers the shear and bulk viscosities are~$\nu_s=\mu$ and~$\nu_b=\lambda+2\mu/3$ in our notation.

\begingroup\RevisionInk{}Under the fixed-star hypotheses of~\cite[Section~1.1.1]{StrongUnstable}, the authors showed that the generators of the linearized flow in the energy and strong spaces had the same unstable spectrum, consisting of finitely many positive semisimple eigenvalues~\cite[Theorem~1.2]{StrongUnstable}. For negative index~$k>0$ they constructed a local strong unstable manifold of dimension~$k$ whose projection onto its physical image is a homeomorphism. Its states have the prescribed mass and angular momentum, zero axial momentum and zero axial first moment~\cite[Theorem~1.3]{StrongUnstable}. For each positive rate below the smallest positive eigenvalue, they characterized the manifold locally by the strong trajectories that remain in a small compatible neighborhood for all past times and converge to equilibrium at least at that exponential rate as~$t\to-\infty$~\cite[Proposition~1.4]{StrongUnstable}. In those material coordinates, compatible states have~$H^3$ displacement, $H^2$ velocity and acceleration in~$L^2(s\,dy)$, linked by the momentum identity with natural traction~\cite[Definition~1.1 and (1.6)]{StrongUnstable}.

Even without growing modes, the reduced generator on the constrained energy space has no spectral gap at zero. After normalization, the approximate zero modes converge weakly to zero, have unit norm and have images converging strongly to zero~\cite[Theorem~8.3, (8.13) and Proposition~8.4]{StrongUnstable}. This raises the following questions. If axial translation is the only null direction of the density form at fixed mass and angular momentum, does spectral stability imply global nonlinear stability? Do the particles approach limiting positions in a suitable rotating frame? What determines the sharp rate of decay of the energy?\endgroup{}

\subsection{Main results}

\phantomsection\label{round:chartpoint}We first specify the reference coordinates and the class of perturbations. Let~$B=B_{R_*}(0)\subset\mathbb R^3$ be the ball of radius~$R_*>0$ with material variable~$a$. Fix an axisymmetric meridional diffeomorphism~$\Psi_s:\overline B\to\overline\Omega_s$ close to the identity in~$C^5$. Here meridional means that the map preserves the azimuth and commutes with rotations about the axis. In a collar of~$\partial B$ write~$a=(R_*-d)\omega$, $\omega\in\mathbb S^2$, with~$d=R_*-|a|$ increasing inward, and let~$R_0$ be the spherical Lane--Emden density of radius~$R_*$ for the same~$K,\gamma$. Then~$R_0\asymp d^\alpha$. Fix a positive smooth radial extension of~$R_0$ to the interior, for instance the Lane--Emden density itself. The weighted divergence~$y\mapsto\operatorname{div}_a(R_0 y)$ then intertwines simultaneous rotations of vector fields with rotations of scalar functions. We denote the deformation gradient, its Jacobian, and the reference mass measure by~$F_s$, $J_s$, and~$dm$, respectively. We define the mass density~$\bar R$ and the coefficient~$b_s$ by
\begin{equation*}
 F_s=D\Psi_s\,,\quad J_s=\det F_s\,,\quad
 dm=\bar R(a)\,da\,,\qquad \bar R=J_s(s\circ\Psi_s)=b_sR_0\,.
\end{equation*}
For a scalar function of~$a$ the angular derivatives are the rotations~$R_i=(e_i\times a)\cdot\nabla_a$, $1\le i\le3$, and their ordered products. We assume that~$|\omega_*|$, $\|\Psi_s-\mathrm{Id}\|_{C^5}$, and the~$W^{1,\infty}$ norms of~$b_s-1$ and its ordered angular derivatives through order three are sufficiently small. The density profiles are smooth in the interior. In an inner collar of~$\Gamma_s$ we have~$s=\delta_s^\alpha b$ with~$b$ positive and Lipschitz. Indeed, $d\circ\Psi_s^{-1}$ and~$\delta_s$ vanish simply on~$\Gamma_s$, so their ratio extends to a positive Lipschitz function by integration of the normal derivative. The same argument applies to the ratio of the spherical enthalpy to~$d$. The formula for~$\bar R$ now gives the assertion.

We describe an initial displacement~$\xi_0$ by requiring~$\eta_0=\Psi_s+\xi_0$ to be an orientation-preserving chart of~$B$ onto~$\Omega_0$. We prescribe the initial density by~$\rho_0\,dy=(\eta_0)_\#dm$, where~$\#$ denotes pushforward of measures, and write~$u^0=u_0\circ\eta_0$. Both~$\eta_0$ and~$u^0$ are equivariant under rotations about the~$y_3$-axis. We allow swirl and impose no reflection symmetry across the equatorial plane. For a density~$f$ define its moment of inertia by~$I[f]=\int_{\mathbb R^3}r^2 f(y)\,dy$. Put
\begin{equation*}
 I_s=I[s]\,,\qquad J_*=\omega_*I_s\,,\qquad
 I_0=I[\rho_0]=\int_B|(\eta_0)_\perp|^2\,dm\,.
\end{equation*}
The mass is~$M=\int_Bdm=\int_{\mathbb R^3}\rho_0\,dy=\int_{\Omega_s}s\,dy$. We fix the center of mass, linear momentum, and angular momentum by requiring
\begin{equation}\label{eq:initial-moments}
 \int_B\eta_0\,dm=0\,,\qquad \int_B u^0\,dm=0\,,\qquad
 \int_B\eta_0\times u^0\,dm=J_*e_z\,.
\end{equation}
In particular, the residual velocity~$v_0=u^0-(J_*/I_0)L\eta_0$ is orthogonal to~$L\eta_0$ in~$L^2(dm)$ by the identity \mbox{$u^0\cdot L\eta_0=e_z\cdot(\eta_0\times u^0)$}.

Fix a finite family of smooth conormal fields~$Z_i$ on~$\overline B$. In the collar take the three rotations~$(e_i\times a)\cdot\nabla_a$ and~$d\partial_d$ with cutoffs away from the center. Use cutoffs of the Cartesian derivatives in the interior, with overlap so that the family spans all directions at every interior point. For each ordered multi-index~$I=(i_1,\ldots,i_j)$ of length~$|I|=j$, put~$Z_I=Z_{i_1}\cdots Z_{i_j}$, with~$Z_\varnothing=\mathrm{Id}$. Let~$\mathcal X$ and~$\mathcal Y$ consist of vector fields on~$B$ with the respective finite norms below, where the derivatives are understood in the weak sense. We measure the size of the data by~$\sqrt e$, where
\begin{equation}\label{eq:data}
 \begin{aligned}
  \|\xi\|_{\mathcal X}^2
    &=\|\xi\|_{H^2(B)}^2+\sum_{|I|\le3}\|Z_I\xi\|_{H^1(B)}^2\,,\\
  \|v\|_{\mathcal Y}^2
    &=\|v\|_{H^1(B)}^2+\sum_{|I|\le3}\int_B|Z_Iv|^2\,dm\,,\\
  e&=\|\xi_0\|_{\mathcal X}^2+\|v_0\|_{\mathcal Y}^2\,.
 \end{aligned}
\end{equation}
The Sobolev norms on~$B$ use Lebesgue measure. As explained in Sect.~\ref{loc:section}, changing the generators in boundary coordinates or including the constant matrices for rotations of vector components gives equivalent norms. We call a pair~$(\xi_0,v_0)\in\mathcal X\times\mathcal Y$ admissible if it satisfies the preceding geometric, symmetry, and integral conditions.

Write~$I(t)=I[\rho(t)]$ and~$\varpi(t)=J_*/I(t)$. We denote by~$\eta$ the particle map in the frame rotating through the angle~$\theta(t)=\int_0^t\varpi(s)\,ds$. Thus the inertial particle position is~$e^{\theta(t)L}\eta(t,a)$, with~$e^{\theta L}$ denoting rotation about the axis through angle~$\theta$. We have~$\eta(0)=\eta_0$. We write~$\xi=\eta-\Psi_s$ and~$v=\partial_t\eta$. In the equivariant class, a strong solution satisfies the material equation~\eqref{loc:path} with unknown velocity~$v$ and initial data~$(\xi_0,v_0)$. The map~$\eta$ is bi-Lipschitz onto the fluid domain and, on each compact interval~$[0,T]$ of existence (the subscript~$t$ refers to this interval),
\begin{equation*}
 \xi\in C_t\mathcal X\cap H^1_t\mathcal X\,,\qquad
 v\in C_t\mathcal Y\cap L^2_t\mathcal X\,,\qquad
 \partial_t v\in L^2_tL^2(B,dm)\,.
\end{equation*}
The variational equation imposes the traction condition. Lemma~\ref{loc:entry} requires the initial velocity regularity in~\eqref{eq:data} and no initial trace of the acceleration.

\begingroup\RevisionInk{}We next express the energy in terms of the density and the residual velocity. Fix a density~$f\ge0$ of finite mass and~$0<I[f]<\infty$. If~$u\in L^2(f\,dy)$ has axial angular momentum~$J_*$, then~$w=u-(J_*/I[f])Ly$ is orthogonal to~$Ly$ in that space. Hence
\begin{equation*}
 \frac12\int f|u|^2\,dy=\frac12\int f|w|^2\,dy+\frac{J_*^2}{2I[f]}.
\end{equation*}
At fixed~$f$ the kinetic energy attains its minimum at rigid rotation. When the internal and gravitational energies are finite, we therefore introduce the functional\endgroup{}
\begin{equation}\label{eq:potentialfront}
 \mathcal P[f]=\int H_0(f)\,dy+\frac12\int f V_f\,dy+\frac{J_*^2}{2I[f]}\,.
\end{equation}

\begingroup\RevisionInk{}For a density variation~$q$ with finite second moment, write~$I_q=\int r^2q\,dy$. For real axisymmetric~$q\in C_c^\infty(\Omega_s)$, $s+tq\ge0$ for small~$|t|$. The Newton kernel is symmetric and the inertia is~$I_s+tI_q$. Differentiating the last term in~\eqref{eq:potentialfront} at zero gives~$-\omega_*^2 I_q/2$ and~$\omega_*^2 I_q^2/I_s$ at first and second order, respectively. Thus by~\eqref{eq:hydrostatic},
\begin{align*}
 D\mathcal P(s)[q]&=\int_{\Omega_s}(h(s)+V_s-\tfrac12\omega_*^2r^2)q\,dy=c_*\int q\,dy,\\
 D^2\mathcal P(s)[q,q]&=\int_{\Omega_s}(h'(s)q^2+qV_q)\,dy+\frac{\omega_*^2}{I_s} I_q^2 .
\end{align*}
Thus~$D\mathcal P(s)[q]=0$ for these interior variations whenever~$\int q\,dy=0$.\endgroup{}

To compare the second variation with the spectrum of the linearized equations, we introduce the following spaces. The subscript~$\mathrm{ax}$ denotes invariance under axial rotations for scalars and equivariance for vectors. Set
\begin{equation*}
 X_s=L^2_{\rm ax}(\Omega_s,h'(s)\,dy;\mathbb C)\,,\quad
 X_0=\left\{q\in X_s:\int q\,dy=0\right\}\,,\quad
 X_c=\left\{q\in X_0:\int y_3q\,dy=0\right\}\,.
\end{equation*}
We extend densities by zero outside~$\Omega_s$. The Hermitian form associated with the second variation is linear in its first argument and is given by
\begin{equation}\label{eq:polar-density}
 Q_J(q,v)=\int_{\Omega_s} h'(s)q\overline v\,dy+\int V_q\overline v\,dy
              +\frac{J_*^2}{I_s^3}I_q\overline{I_v}\,,\qquad Q_J[q]=Q_J(q,q)\,.
\end{equation}
Indeed, $h'(s)^{-1}=s^{2-\gamma}/(K\gamma)$ is bounded, so~$X_s$ embeds continuously into~$L^2(\Omega_s)$. The moment functionals above are continuous, and the Newton kernel belongs to~$L^2(\Omega_s\times\Omega_s)$ in three dimensions. Thus~\eqref{eq:polar-density} extends the second variation continuously to the energy space.

\begingroup\RevisionInk{}Smooth, compactly supported axisymmetric functions are dense in~$X_s$. To see this, cut off near the boundary, mollify in the interior and average over axial rotations. The weight is locally bounded above and away from zero and is invariant under these rotations. On~$X_c$, correct the two moments with two smooth axisymmetric interior bumps of unit integral and distinct axial first moments. Their moment matrix is invertible, so the correcting coefficients tend to zero. One bump suffices on~$X_0$.\endgroup{}

The stability condition for the nonlinear problem is the following coercivity bound on real centered perturbations. For some~$c_s>0$ and all real~$q\in X_c$,
\begin{equation}\label{eq:gapfront}
 \mathcal Q(q):=\int_{\Omega_s}h'(s)q^2\,dy+\int qV_q\,dy+
        \frac{J_*^2}{I_s^3}I_q^2
  \ge c_s\int_{\Omega_s}h'(s)q^2\,dy\,.
\end{equation}
The real and complex bounds are equivalent since~$Q_J[q]=\mathcal Q(\operatorname{Re}q)+\mathcal Q(\operatorname{Im}q)$ on~$X_c$. For a subspace~$Y$ of~$X_s$, we write~$\ker(Q_J|_Y)=\{q\in Y:Q_J(q,v)=0\ \text{for all }v\in Y\}$.

\begin{proposition}[The strict secular condition]\label{r4:strict-secular}
Let~$s$ satisfy~\eqref{eq:hydrostatic} and the reference map and density assumptions following it. In the frame rotating at~$\omega_*$, let~$\mathcal A_{\rm NSP}$ be the linearized generator on the full axisymmetric space~$X_s\times L^2_{\rm ax}(\Omega_s,s\,dy;\mathbb C^3)$, without imposing equatorial symmetry, with domain and action as in~\cite[(3.16)--(3.17)]{CLW}. Denote by~$N_+(\mathcal A_{\rm NSP})$ the total algebraic multiplicity of its spectrum in the open right half-plane, counted by Riesz projections. Then
\begin{equation*}
 \begin{aligned}
 &Q_J[q]\ge c_s\|q\|_{X_s}^2\quad(q\in X_c)\quad\text{for some }c_s>0\\
 &\qquad\Longleftrightarrow\quad
 N_+(\mathcal A_{\rm NSP})=0
 \quad\text{and}\quad
 \ker(Q_J|_{X_0})=\operatorname{span}\{-\partial_3s\}\,.
 \end{aligned}
\end{equation*}
\end{proposition}

We prove Proposition~\ref{r4:strict-secular} in Appendix~\ref{sec:strict-proof}. Coercivity on~$X_c$ is consistent with the existence of approximate zero modes for the evolution generator.

A turning point illustrates the kernel condition in Proposition~\ref{r4:strict-secular}. For more general pressure laws satisfying Hypothesis~1.1 and~(1.13) of~\cite{CLW}, the first maximum of the spherical mass as a function of central density~$\nu$ is nondegenerate. Cheng, Lin, and Wang~\cite[Theorem~1.2]{CLW} continued this maximum to sufficiently small fixed angular momentum~$\kappa$. Write~$\rho_{\nu,\kappa}$ for the centered density and~$M_\kappa(\nu)$ for its mass. At the maximum, differentiation of the zero extension at fixed~$\kappa$ gives a centered variation~$q=\partial_\nu\rho_{\nu,\kappa}$ with~$\int q\,dy=M_\kappa'(\nu)=0$ and~$q(0)=1$ by~\cite[(5.9)--(5.10) and (5.22)]{CLW}. This variation is an additional null direction although there are no growing modes~\cite[(1.14)--(1.15)]{CLW}. Under the hypotheses of~\cite[Section~1.1.4 and Theorem~1.8]{StrongUnstable}, the star at the maximum is nonlinearly unstable in the strong physical topology.

For the polytropes considered here, the spherical mass~$M_0(\nu)=C_M\nu^{(3\gamma-4)/2}$ with~$C_M>0$ is strictly increasing by~\eqref{eq:spherical-scale}. In Corollary~\ref{r4:sphere-gap} we verify the strict condition for the slowly rotating stars issuing from each spherical polytrope. We next state our global stability result.

The physical residual velocity is~$w(t,y)=u(t,y)-\varpi(t)Ly$. By axial symmetry this field has the same expression in rotating coordinates, so that~$v=w\circ\eta$. We define~$\chi(t,a)$ by keeping the cylindrical radius and height of~$\eta(t,a)$ and assigning to it the azimuth of~$a$. On the axis we set~$\chi=\eta$. Then
\begin{equation*}
 \chi_\#dm=\rho\,dy\,,\qquad W=w\circ\chi\,,\qquad \partial_t\chi=P_mW\,,
\end{equation*}
where~$P_m$ is the orthogonal projection onto the plane spanned by the radial and axial unit vectors off the axis and~$W$ retains all three velocity components. The change of variables extends to the axis by Proposition~\ref{axis:reduction}. Let~$S_t$ be the shift of the azimuth on each circle of labels such that~$\eta=\chi\circ S_t$, as defined in~\eqref{axis:phase}. In particular, we have~\mbox{$\eta_0=\chi(0)\circ S_0$} and~\mbox{$v_0=W(0)\circ S_0$}. By~\eqref{axis:initial} the sum of the~$\mathcal X$ norm of~$\chi(0)-\Psi_s$ and the~$\mathcal Y$ norm of~$W(0)$ is at most~$C_s\sqrt e$, where~$C_s$ depends on the fixed reference star and its chart. Put~$x=\chi-\Psi_s$, $F=D_a\chi$, and~$J=\det F$. We reserve~$J_*$ for the conserved angular momentum and~$j_\chi$ for the area Jacobian of~$\chi|_{\partial B}$ with respect to surface measure on~$\partial B$.

Let~$\mathcal R_i z=(e_i\times a)\cdot D_a z-e_i\times z$, and let~$\mathcal R_I$ denote the ordered product indexed by~$I$, including~$\mathcal R_\varnothing=\mathrm{Id}$. Fix~$0<h_c<R_*$ small, an outer collar~$0<d<h_c$ and an overlapping compact core~$K_*\Subset B$ containing the complement of a slightly thinner collar. For~$n_a=a/|a|$ in the collar, define
\begin{equation}\label{eq:geometryfront}
 \begin{aligned}
 E_3(x)^2&=\sum_{|I|\le3}\|\mathcal R_I x\|_{H^1(B)}^2\,,\\
 G_T&=\sup_{0\le t\le T}\Big(\|x\|_{C^1(\overline B)}^2+E_3(x)^2+\|x\|_{H^3(K_*)}^2\\
 &\hspace{30mm}+\big\|\sqrt d\,\partial_d[(F-F_s)n_a]\big\|_{L^2((0,h_c);L^\infty(\mathbb S^2))}^2\Big)\,.
 \end{aligned}
\end{equation}
For~$0\le\sigma<3$ we use the angular norm~$E_\sigma(z)=\|(1-\sum_i\mathcal R_i^2)^{\sigma/2}z\|_{H^1(B)}$ of Corollary~\ref{r4:maps}, with the fractional power defined spectrally for the simultaneous rotations of the argument and the vector components. When~$G_T$ is small the map~$\chi$ is uniformly bi-Lipschitz, so the first-order Sobolev norms in physical and material coordinates are equivalent. For continuation we also use
\begin{equation}\label{eq:kinfront}
 M_T=\sup_{0\le t\le T}\int_t^{\min(T,t+1)}\|D_a W(s)\|_\infty^2\,ds\,.
\end{equation}

Let~$\mathcal L$ denote the excess mechanical energy at fixed mass and angular momentum. By the kinetic energy decomposition above,
\begin{equation}\label{eq:mechanical-excess}
 \mathcal L(t)=\mathcal P[\rho(t)]-\mathcal P[s]
                    +\frac12\int_B |W(t)|^2\,dm\,.
\end{equation}

To state the energy estimate, let~$H=L^2_{\rm ax}(B,dm;\mathbb R^3)$ and~$V=H^1_{\rm ax}(B;\mathbb R^3)$, with the usual~$H^1$ inner product on~$V$. We denote by~$G_\chi$ the first variation of~$\mathcal P$ with respect to~$\chi$ at fixed~$dm$. For a smooth equivariant field~$b$, let~$\rho_\tau\,dy=(\chi+\tau b)_\#dm$. Then~$G_\chi[b]=\left.\tfrac{d}{d\tau}\mathcal P[\rho_\tau]\right|_{\tau=0}$. In Sect.~\ref{sec:force-test} we extend~$G_\chi$ to~$V$. We define its Riesz representative~$h_G$ and the modified energy~$Y$ by
\begin{equation*}
 (h_G,b)_V=G_\chi[b]\quad(b\in V)\,,\qquad
 Y=\mathcal L+\varepsilon(W,h_G)_H\,,
\end{equation*}
where~$\varepsilon>0$ is fixed sufficiently small as in~\eqref{eq:weak-lyapunov}. We set~$p=1+1/m=2-1/\gamma$.

\begin{theorem}[Global nonlinear stability]\label{thm:globalclosure}
Fix~$4/3<\gamma<2$, $\mu>0$, and~$\lambda+2\mu/3>0$. Let~$s$ be a centered reference star satisfying~\eqref{eq:hydrostatic}, with sufficiently small nonzero angular velocity~$\omega_*$. Let~$\Psi_s$ be the meridional reference diffeomorphism above, sufficiently close to the identity in~$C^5$, and assume that~$b_s-1$ and its ordered angular derivatives through order three are sufficiently small in~$W^{1,\infty}$. Suppose that
\begin{equation*}
 N_+(\mathcal A_{\rm NSP})=0\,,\qquad
 \ker(Q_J|_{X_0})=\operatorname{span}\{-\partial_3s\}\,,
\end{equation*}
or equivalently that~\eqref{eq:gapfront} holds on~$X_c$ as in Proposition~\ref{r4:strict-secular}.

There exist constants~$e_s,C_s>0$, depending only on the fixed star, its reference map, the lower bound in~\eqref{eq:gapfront}, and the viscosity coefficients, such that every admissible axisymmetric datum satisfying~\eqref{eq:initial-moments} with~$0\le e<e_s$ in~\eqref{eq:data} generates a unique global strong solution in the original particle labels. The initial velocity may have swirl. The modified energy~$Y$ in~\eqref{eq:weak-lyapunov} satisfies~$Y(t)\asymp\mathcal L(t)$. With~$G_t$ as in~\eqref{eq:geometryfront}, we have for every~$t\ge0$
\begin{align}
 e+G_t&\le C_s e\,,\qquad Y(t)\le C_s e(1+t)^{-p}\,,\label{final3:alltime}\\
 \int_t^\infty\|W(s)\|_{H^1}\,ds&\le C_s\sqrt e(1+t)^{-1/(2m)}\,.\notag
\end{align}
If~$e=0$, the solution is the rigid rotation and all the errors in Appendix~\ref{app:rates} vanish. For~$e>0$ the density and velocity converge to~$s$ and~$\omega_*Ly$, respectively, and the particle maps~$\chi(t)$ and~$\eta(t)$ converge uniformly to maps~$\chi_\infty$ and~$\eta_\infty$ carrying~$dm$ to~$s\,dy$. The estimates in Appendix~\ref{app:rates} hold in the indicated time ranges, with~$E_*(t)=C_s e(1+t)^{-p}$ and~$k=C_s\sqrt e$ in the Eulerian estimates.
\end{theorem}

The threshold~$e_s$ also applies to perturbations that preserve the density to first order. It may depend on the coercivity constant in~\eqref{eq:gapfront}. In particular, by~\eqref{final3:alltime},
\begin{equation*}
 \mathcal L(t)\le C_s e(1+t)^{-(2-1/\gamma)}\quad(t\ge0)\,.
\end{equation*}
We show in Theorem~\ref{thm:attack-dilation-full} that this rate is sharp for every sufficiently small nonzero dilation with the angular momentum fixed.

For example, the estimates of Theorem~\ref{thm:main} give~$\|\rho(t)-s\|_{L^2(\mathbb R^3)}\le C_s\sqrt e(1+t)^{-p/2}$. The velocity on~$\Omega(t)$ converges to the rigid velocity at the same rate in~$L^a$ for~$1\le a\le6$. When we compare the two velocity fields on~$\mathbb R^3$ by extending each by zero, we must also estimate the volume of the symmetric difference of their supports.

\begingroup\RevisionInk{}For the global solution, take~$k=C_s\sqrt e$ and~$E_*=C_s e(1+t)^{-p}$ in the estimates of Theorem~\ref{thm:main}. In the estimates of the free surface we use~$r=m+1$ as an exponent. Since~$p/r=1/m$, the symmetric difference has volume at most~$C_s\sqrt e(1+t)^{-1/m}$. On this set the bounded rigid velocity contributes at most~$C_{s,a}e^{1/(2a)}(1+t)^{-1/(ma)}$ to the difference of the zero extensions for~$1\le a\le6$, and for all finite~$a\ge1$ when~$t\ge1$.

Let~$n_s$ be the outward unit normal to~$\Gamma_s$ and let~$b(t,z)$ denote the signed outward height of~$\partial\Omega(t)$ over~$\Gamma_s$, so that~$y_t(z)=z+b(t,z)n_s(z)$. We use~$y_t$ to compare the two surfaces. Setting~$v_\Gamma=5p/(5r+4)$, we bound the uniform errors in height, outward unit normal, and mean curvature by~$C_s\sqrt e$ times~$(1+t)^{-v_\Gamma}$, $(1+t)^{-3v_\Gamma/5}$ and~$(1+t)^{-v_\Gamma/5}$, respectively. For~$2\le a\le\infty$, the two estimates for the density give
\begin{equation*}
 \|\rho(t)-s\|_{L^a(\mathbb R^3)}\le C_s\min\{\sqrt e(1+t)^{-p/a},\,e^{b_a}(1+t)^{-p b_a}\},
 \qquad b_a=1/8+3/(4a),\quad 1/\infty=0 .
\end{equation*}
They agree at~$a=2$. For~$a>2$ they cross at~$(1+t)^p e^3=1$ because~$1/2-b_a=3(b_a-1/a)$.\endgroup{}

By Corollary~\ref{r4:maps}, $\chi_\infty$ is bi-Lipschitz and~$\eta_\infty$ is an equivariant homeomorphism. The limiting particle positions need not agree with the original reference positions. For~$0\le\sigma<3$ and~$t\ge0$, we have
\begin{align*}
 E_3(\chi(t)-\Psi_s)&\le C_s\sqrt e\,,\\
 E_\sigma(\chi(t)-\chi_\infty)&\le C_{s,\sigma}\sqrt e(1+t)^{-(1-\sigma/3)/(2m)}\,,\\
 \|\chi(t)-\chi_\infty\|_{L^\infty(B)}&\le C_s\sqrt e(1+t)^{-5/(12m)}\,,\\
 \|\eta(t)-\eta_\infty\|_{L^\infty(B)}&\le C_s\sqrt e(1+t)^{-1/[m(2m+3)]}\,.
\end{align*}

\begingroup\RevisionInk{}We next consider the behavior of the enthalpy at the free surface. For~$y\in\partial\Omega(t)$ let~$\beta_\rho(t,y)$ denote the limit of $h(\rho(t,y'))/\operatorname{dist}(y',\partial\Omega(t))$ as~$y'\to y$ from the interior. In Sect.~\ref{sec:attack-slope} we prove that this limit exists. Set~$\beta_s=\partial_{n_s}\Phi_s$ on~$\Gamma_s$ and~$c_J=2\mu\gamma/(2\mu+\lambda)$. We denote by~$k_0$ the smallness threshold for~$k$ in Theorem~\ref{thm:main}. For~$e>0$, we use~$M\ge1$ for a fixed upper bound for~$(e+G_T)/e$. Here dependence on~$s$ includes the reference map, the gap in~\eqref{eq:gapfront} and both viscosities.\endgroup{}

\begin{theorem}[A transported surface measure and the slope for dilations]
\label{thm:attack-surface-invariant}
On every strong solution interval in the original labels with positive vacuum slope, the particle motion transports the initial surface measure~$\beta_\rho^{-1/(1-c_J)}\,dS$ if~$c_J\ne1$. If~$c_J=1$, the inward enthalpy slope is constant on each boundary particle.

Under the hypotheses of Theorem~\ref{thm:globalclosure} let~$\eta_0=(1+\delta)\Psi_s$ and take zero residual velocity, so that~$e=\delta^2\|\Psi_s\|_{\mathcal X}^2$. For the normal graph~$y_t$ over~$\Gamma_s$ introduced above, there exist~$T_s\ge0$ and~$c_s,\delta_s>0$ such that for~$0<|\delta|<\delta_s$,
\begin{equation}\label{eq:slope-global-discrepancy}
 \|\beta_\rho(t,y_t(\cdot))-\beta_s\|_{L^1(\Gamma_s)}
             \ge c_s|\delta|\qquad(T_s\le t<\infty)\,.
\end{equation}
For~$c_J=1$ the estimate holds from~$t=0$. More generally, fix~$M\ge1$. On any strong solution interval~$[0,T]$ from the same initial data with~$e+G_T\le Me\le k_0^2$ and~$e$ sufficiently small depending on~$s,M$, the estimate holds for~$T_{s,M}\le t\le T$ with~$c_{s,M}$ independent of~$T,\delta$. The starting time~$T_{s,M}$ is independent of~$T,\delta$ and can be taken to be zero for~$c_J=1$.
\end{theorem}

Thus the unit normal and mean curvature can converge uniformly even when the inward enthalpy slope retains an~$L^1$ discrepancy.

The discrepancy in~\eqref{eq:slope-global-discrepancy} gives a lower bound for the excess mechanical energy. We first state the result for dilations.

\begin{theorem}[Sharp energy decay for dilations]\label{thm:attack-dilation-full}\label{thm:dilfront}
Under the reference and data assumptions of Theorem~\ref{thm:globalclosure}, let
\begin{equation*}
 a=1+\delta\,,\qquad \eta_0=a\Psi_s\,,\qquad
 u^0=\frac{J_*}{I_0}L\eta_0\,.
\end{equation*}
Then~$v_0=0$ and~$e=\delta^2\|\Psi_s\|_{\mathcal X}^2$. For all sufficiently small~$0<|\delta|$, the global strong solution in the original labels satisfies
\begin{equation}\label{eq:dilation-global-two-sided}
 c_s e(1+t)^{-p}\le\mathcal L(t)\le C_s e(1+t)^{-p}
 \qquad(0\le t<\infty)\,,\qquad p=1+1/m\,.
\end{equation}
Fix~$M\ge1$. For these dilation data the same bounds hold on every strong solution interval~$[0,T]$ with~$e+G_T\le Me$ and~$0<e<e_{s,M}$. The constants depend only on~$s,M$, and~$M e_{s,M}\le k_0^2$.
\end{theorem}

For~$c_J\ne1$ the conserved surface measure in Theorem~\ref{thm:attack-surface-invariant} gives the following sufficient condition for the same lower bound.

\begin{corollary}[Data with a prescribed surface moment discrepancy]
\label{cor:attack-surface-charge}
Let~$c_J\ne1$, $l=(1-c_J)^{-1}$ and~$q>0$. Every sufficiently small admissible datum of Theorem~\ref{thm:globalclosure} satisfying
\begin{equation}\label{eq:dilation-surface-gap}
 \left|\int_{\partial\Omega(0)}\beta_\rho(0)^{-l}\,dS
       -\int_{\Gamma_s}\beta_s^{-l}\,dS\right|\ge q\sqrt e>0
\end{equation}
gives a solution for which
\begin{equation*}
 c_{s,q} e(1+t)^{-p}\le\mathcal L(t)\le C_s e(1+t)^{-p}
 \qquad(t\ge0)\,.
\end{equation*}
Fix~$M\ge1$. For admissible data satisfying~\eqref{eq:dilation-surface-gap}, these bounds hold on every strong solution interval~$[0,T]$ with~$e+G_T\le Me$ and~$0<e<e_{s,M,q}$. Here~\mbox{$M e_{s,M,q}\le k_0^2$}. The constants are~$c_{s,M,q},C_{s,M}$. The subclass with strict inequality in~\eqref{eq:dilation-surface-gap} is relatively open in the admissible data. For all sufficiently small fixed~$q>0$ this subclass contains every sufficiently small nonzero dilation.
\end{corollary}

Finally, we verify the stability hypotheses for the slowly rotating stars that issue from a spherical polytrope.

\begin{corollary}\label{r4:sphere-gap}
Fix~$K>0$, $4/3<\gamma<2$ and a central density~$\nu>0$. Let~$s_0$ be the spherical Lane--Emden density with central density~$\nu$ and support~$\overline B=\overline B_{R_*}$. In the family of rigidly rotating stars with this central density constructed in~\cite[Propositions~5.3--5.5]{CLW}, all stars~$s_\omega$ with sufficiently small~$0<|\omega|$ satisfy the reference map and mass coefficient assumptions of Sect.~\ref{round:system} with~$R_0=s_0$. Inequality~\eqref{eq:gapfront} holds with a common positive constant. The main theorem applies to each such star with its own mass, angular momentum~$J_*=\omega I[s_\omega]$ and smallness threshold~$e_s$.
\end{corollary}

In Appendix~\ref{r5:equilibrium-regularity} we construct the reference maps and prove Corollary~\ref{r4:sphere-gap}. The coercivity constant can be chosen uniformly along this family. We choose the smallness threshold for the nonlinear evolution separately for each star.

\subsection{Comments on the Proofs}\label{round:strategy}

\begingroup\RevisionInk{}The first difficulty is that the energy controls the density and the residual velocity but cannot distinguish two particle maps that give the same density. For example, for a smooth axisymmetric azimuthal potential~$A$ compactly supported off the axis in~$\Omega_s$, the meridional field~$z=s^{-1}\operatorname{curl} A$ satisfies $\operatorname{div}(s z)=0$. Its flow~$R_\varepsilon$ preserves~$s\,dy$ by the Jacobian formula. Thus~$R_\varepsilon\circ\Psi_s$ can differ permanently from~$\Psi_s$ while describing the same equilibrium with zero residual velocity. We first estimate density and velocity on a strong solution interval $[0,T]$ with~$k^2=e+G_T$ small and~$e>0$. In~\eqref{eq:pot-expansion} the exterior first variation $\int_{\Omega(t)\setminus\Omega_s}(\Phi_s-c_*)\rho\,dy$ is nonnegative by the outward derivative in~\eqref{eq:hydrostatic}. Combining it with the relative internal energy, the Newton interaction and the centered gap yields~\eqref{eq:wet-comparison} on both sides of the surface.\endgroup{}

We use the Riesz representative~$h_G$ defined above as a test function in the momentum equation. Differentiating~$(W,h_G)_H$ then gives the term~$-G_\chi[h_G]=-\|h_G\|_V^2$. This is the reason for adding~$\varepsilon(W,h_G)_H$ to~$\mathcal L$. With~$d_0=\|W\|_V^2+\|h_G\|_V^2$ we prove in Sect.~\ref{round:energy} that, for a fixed small collar width~$\delta_c>0$,
\begin{equation*}
 -Y'\ge c_s d_0\,,\qquad
 Y\le C_s\big(\delta^{-m}d_0+k^2\delta^{m+1}\big)\qquad(0<\delta\le\delta_c)\,.
\end{equation*}
\begingroup\RevisionInk{}The factor~$\delta^{-m}$ arises from the bound~$d^{m-2}/d^{2m-2}\le\delta^{-m}$ for~$d\ge\delta$. For smaller depths we average the chemical potential defined in~\eqref{eq:chemical-center} over~$\delta<d<2\delta$. Choosing~$\delta^{m+1}$ a small multiple of~$Y/k^2$ when~$Y>0$ gives $-Y'\gtrsim_s(k^2)^{-1/p}Y^{1+1/p}$. The resulting decay in~\eqref{eq:main-rate} has time scale~$t_0=(k^2/e)^{1/p}$. We retain this time scale until we estimate~$G_T$, using~$\sqrt{e t_0}=k^{1/p}(\sqrt e)^{1-1/p}\le C_\epsilon\sqrt e+\epsilon k$.\endgroup{}

\begingroup\RevisionInk{}The second difficulty is the degeneracy of the pressure at the vacuum boundary. In Sect.~\ref{coll:section} we compare~$\pi=K(\bar R/J)^\gamma$ with the radial integral~$q$ of the gravitational and centrifugal forces. The damping coefficient in~\eqref{coll:physicalode} is~$\gamma\pi/(2\mu+\lambda)\asymp d^m$. Using the momentum equation and the zero traction condition, we deduce~\eqref{delay:front} from~\eqref{eq:I} and~\eqref{eq:II}. The upper bound for~$|\partial_t F|$ contains an integrable term and a term of order~$k d^m e^{-ctd^m}$. On a layer~$W_h=\{h/2<d<h\}$, the integral in time of the supremum of~$d^m e^{-ctd^m}$ is bounded by~$h^m/[c(h/2)^m]=2^m/c$. The supremum over the entire collar decays only as~$1/t$. Thus we integrate in time on each layer before summing over the layers.\endgroup{}

For~$n=1,2,4,\ldots$, let~$\Delta_n$ denote the smooth dyadic differences of the angular cutoffs for simultaneous rotations defined in Sect.~\ref{sec:layer-norms}, with the lowest frequencies included in~$\Delta_1$. For dyadic depths~$h$ in the collar we set~\mbox{$V_n=n^3\Delta_n x$} and estimate
\begin{equation*}
 \begin{aligned}
 M^2&=\sum_n\sup_{t\le T}\|V_n(t)\|_{H^1(B)}^2\,,\qquad
 u_{nh}=\sup_{t\le T}\|D_a V_n(t)\|_{L^2(W_h)}\,,\\
 \mathfrak U^2&=M^2+\sum_{n,h}u_{nh}^2\,.
 \end{aligned}
\end{equation*}
In these estimates~$M$ denotes the norm of the sequence of angular components, and the suprema on different bands and layers may be attained at different times. Integrating~$x_t=P_m W$ shows that~$\mathfrak U$ is finite for fixed~$T$. To obtain a bound independent of~$T$, we test the momentum equation against fields that preserve the mass distribution.

The linearized change of density per unit reference volume is~$Cx=-\operatorname{div}_a(\bar R F_s^{-1}x)$. Write~$T_s=F_s/b_s$. Then~$C(T_sy)=-\operatorname{div}_a(R_0y)$. We extend the force to vector tests by averaging over axial rotations. For a test~$y\in H^1(B;\mathbb R^3)$ of finite angular spectrum in the kernel of this weighted divergence, the material chemical potential~$U$, obtained by subtracting a spatial mean from~$(h(\rho)+V_\rho-\tfrac12\varpi^2 r^2)\circ\chi$ as in~\eqref{eq:chemical-center}, satisfies
\begin{equation*}
 G_\chi[Fy/b_s]=\int_B R_0 y\cdot D_a U\,da=0\,,\qquad
 Fy/b_s-T_s y=(F-F_s)y/b_s\,.
\end{equation*}
\begingroup\RevisionInk{}The boundary term vanishes by the cutoff estimate of Lemma~\ref{kn:transport}. The moving test cancels gravity, pressure, and the centrifugal force together. For a meridional test~$y_n$ in this kernel, supported in the collar and with angular frequencies in band~$n$, we correct~$T_sy_n$ using only the low frequencies of~$c=(F_s-F)/b_s$. This keeps the correction on an enlarged band. Let~$S_{<c_0n}$ be the smooth angular cutoff to frequencies below~$c_0n$ acting on both matrix indices, with~$c_0>0$ fixed sufficiently small. Then\endgroup{}
\begin{equation*}
 q_n=T_sy_n-(S_{<c_0n}c)y_n\,,\qquad
 G_\chi[q_n]=G_\chi[(c-S_{<c_0n}c)y_n]\,.
\end{equation*}
Inserting this identity in the momentum equation gives~\eqref{eq:new3-null-id}. We retain both endpoint values of~$(W,q_n)_H$ in~\eqref{kn:massends}. When a further normal derivative falls on~$F$, the vanishing of the radial component of~$y$ at the surface compensates for the weight~$\sqrt d$ in~\eqref{eq:geometryfront}. Lemma~\ref{lem:kernel-local} bounds the resulting viscous pairings on the individual layers.

To recover the displacement from these estimates, we compare the depth~$h$ with the angular wavelength~$1/n$. In this argument we write~$\mathcal Q z=-R_0^{-1}\operatorname{div}(R_0z)$. Here~$\mathcal Q$ acts on vector fields, whereas~$\mathcal Q(q)$ in~\eqref{eq:gapfront} is a quadratic form on density variations. On an enlarged band the pressure form~\eqref{eq:fixed-density-form} defines a nonnegative self-adjoint operator~$K$ in the reference viscous inner product. On the collar regions in that estimate, its form is comparable to~$\int d^m|\mathcal Q z|^2\,da$. Estimate~\eqref{eq:layer-fixed} covers any fixed finite set of low frequencies and the region away from the surface. For the other bands and layers we fix~$0<\delta<1<L$ and distinguish three ranges of~$nh$.

\begingroup\RevisionInk{}For~$nh\le\delta$, the tangential derivatives on~$W_h$ are bounded by $C_s\sqrt{nh}\sup_{t\le T}\|V_n(t)\|_{H^1}$ by~\eqref{eq:fixed-shallow-trace}. Correcting a radial primitive by the right inverse of~$\mathcal Q$ produces a mass-preserving test for the traction, with an error of order~$nh$. For~$nh\ge L$ a right inverse of~$\mathcal Q$ on the enlarged layer gives~$K\ge c_s h^m$ on the orthogonal complement of its kernel. The same inverse corrects the divergence after localization with an error of order~$(nh)^{-1}$, from the cutoff derivative~$O(h^{-1})$ and angular gain~$O(n^{-1})$.\endgroup{}

\begingroup\RevisionInk{}In the intermediate range~$\delta<nh<L$, we place an inner sphere at a depth comparable to~$K_0/n$ for a fixed~$K_0>4L$. The deep estimate controls its trace on the scale of one wavelength. A divergence-free extension for the weight~$R_0$ removes this trace without changing the pressure form. The trace coefficient is~$O(K_0^{-1})$ before time integration and~$O_{s,A}((1+\log K_0)/K_0)$ after integrating~$K e^{-tK}$, where~$A\ge1$ fixes the length of the time interval considered below. At time~$\tau$ we start the evolution formula at~$(\tau-A n^m)_+=\max\{0,\tau-A n^m\}$. If this is positive, the bound~$\|K^{1/2}e^{-tK}\|\le C t^{-1/2}$ gives a factor bounded by~$C\delta^{-m/2}A^{-1/2}$ at depths~$d\gtrsim\delta/n$. Otherwise the initial value suffices. The localized pairing in~\eqref{eq:kernel-local} controls the remaining component in the kernel.\endgroup{}

Let~$U_-$ and~$U_+(L)$ denote the~$\ell^2$ norms of~$u_{nh}$ on~$nh\le\delta$ and~$nh\ge L$, respectively. For small parameters~$\vartheta,\epsilon>0$, the estimates~\eqref{eq:fixed-shallow}, \eqref{eq:fixed-deep}, and~\eqref{eq:fixed-middle} give
\begin{align*}
 U_-+U_+(L)&\le(C_s\sqrt\delta+\vartheta)M+C\sqrt e+2\epsilon(k+\mathfrak U)\,,\\
 M&\le C_s\big(U_-+U_+(L)\big)+C\sqrt e+\epsilon(k+\mathfrak U)\,.
\end{align*}
Since~$C_s$ is independent of~$\delta,L$, we take~$\delta,\vartheta$ small and then~$L$ large. The number of intermediate layers per band is now uniformly bounded. Taking~$\epsilon$ small in terms of this bound absorbs the terms in~$\mathfrak U$. The coefficients of~$\sqrt e$ may depend on these choices. For any~$\eta>0$ and sufficiently small~$k$, Theorem~\ref{thm:separate-layers} gives~$\mathfrak U^2\le C_{s,\eta}e+\eta G_T$.

We now return to the geometric bound. At every fixed time~$\tau$ we have~$E_3(x(\tau))^2\le C M^2$. Thus~\eqref{final3:raw} follows directly from~\eqref{eq:separate-layers}. Together with the other three bounds in~\eqref{eq:global-four}, this gives~$G_T\le C_*e+G_T/2$. Continuity excludes a first exit from the geometric neighborhood. At a finite endpoint the time integral of~$\|\nabla_y w\|_\infty^2$ is finite, so Proposition~\ref{loc:restart} extends the flow in the original labels. The bound~$e+G_T\le C_s e$ now makes~$t_0$ bounded independently of~$e,T$.

\begingroup\RevisionInk{}It remains to prove the lower bound for dilations. The normal component of the traction condition yields $(2\mu+\lambda)\partial_t\log J=2\mu\,\partial_t\log j_\chi$ on the surface. The slope is a fixed material factor times~$j_\chi J^{-\gamma}$. If~$c_J\ne1$, a dilation changes the conserved surface moment by
\eqref{eq:slope-moment}. If~$c_J=1$, each particle keeps its initial
slope. Near a maximum of~$\beta_s$, tangential variation is too small to cancel the dilation factor~$(1+\delta)^{2-3\gamma}$. In either case we obtain a discrepancy in the boundary value or the inward derivative of the signed enthalpy difference in~\eqref{surf:signed}. For surface height sufficiently small relative to~$\sqrt e$, Lemma~\ref{lem:height-slope-sharp} integrates the squared affine approximation with weight~$u^{m-2}$ in the inward normal coordinate~$u$ over a layer of thickness~$H\asymp(1+t)^{-1/m}$, giving a lower bound of order $eH^{m+1}\asymp e(1+t)^{-p}$. For larger heights the energy is already bounded below by a positive multiple of~$e$.\endgroup{}

\begingroup\RevisionInk{}The paper is organized as follows. In Sect.~\ref{round:flow}, we construct local strong solutions and prove a continuation criterion. In Sect.~\ref{round:energy}, we derive the energy estimates on the interval of existence. In Sects.~\ref{round:response} and~\ref{round:pressure}, we estimate the viscous response and the relaxation of the pressure. In Sects.~\ref{round:geometry}--\ref{round:forward}, we obtain estimates near the vacuum boundary and in the interior. In Sects.~\ref{round:null} and~\ref{round:shells}, we use mass-preserving tests to bound the displacement. In Sect.~\ref{round:global}, we prove global existence and convergence. In Sect.~\ref{round:sharp}, we prove the transport law for the enthalpy slope and the sharp lower bound for the energy. In Appendix~\ref{r5:equilibrium-regularity}, we verify the spectral condition and construct the reference maps for slowly rotating stars. Appendices~\ref{app:rates} and~\ref{app:index} collect the convergence rates and notation.\endgroup{}

\medskip
\noindent{\textbf{Notation}}.
We use~$C$ and~$c$ for positive constants which may vary from line to line. A subscript~$s$ allows dependence on the star, the reference map, the constant in~\eqref{eq:gapfront}, and the viscosities. We write~$A\lesssim B$ if~$A\le CB$, and~$A\simeq B$ has the same meaning as~$A\asymp B$. Unless otherwise specified, material Sobolev norms use Lebesgue measure on~$B$. The derivatives~$D_a$ and~$\nabla_y$ act in material and physical coordinates, respectively. Boundary values are taken from the fluid side.

\section{Material flow and continuation}\label{round:flow}
\begingroup\RevisionInk{}An azimuthal shift that is constant on each circle of labels preserves the axisymmetric mass measure. We first construct the full flow in the original labels and then isolate the meridional map in Proposition~\ref{axis:reduction}. To continue the flow past a finite endpoint, we change labels once and then return to the original labels in Proposition~\ref{loc:restart}. These results enter the proof of~\eqref{eq:main-rate} in Sect.~\ref{round:energy} and the convergence analysis in Sect.~\ref{round:global}.\endgroup{}

\subsection{Local strong solutions in the original labels}\label{loc:section}
Put~$H=L^2(B,dm;\mathbb R^3)$ and~$V=H^1(B;\mathbb R^3)$. We identify~$H$ with a subspace of~$V'$ by~$\langle\iota u,b\rangle=(u,b)_H$. For a prescribed equivariant path, we solve the velocity equation against all three-component test fields in~$V$. Uniqueness ensures that the velocity inherits the equivariance of the path.

\begingroup\RevisionInk{}In a boundary chart~$(y,d)$, the generators in~\eqref{eq:data} and the fields~$\partial_{y_1},\partial_{y_2},d\partial_d$ are smooth linear combinations of one another. On compact interior sets they span all directions, so~$\mathcal X,\mathcal Y$ control~$H^4,H^3$, respectively, also near the center. The product rule gives equivalent norms for any such generators and after adding the constant matrices~$b\mapsto-e_i\times b$, since derivatives of coefficients and spin terms produce shorter words.\endgroup{}

Gui, C.~Wang, and Y.~Wang~\cite{GWW} used conormal derivatives to prove local well-posedness for a three-dimensional compressible flow with a vacuum free surface, a fixed no-slip bottom, horizontal periodicity, and pressure~$P(\rho)=\rho^2$. Their construction did not require a strong compatibility condition on the initial acceleration. Here we use the mass measure of the star in the conormal velocity norms and include self-gravity and rotation in the variational equation.

\begin{lemma}[Local existence in material coordinates]\label{loc:entry}
Fix a reference star, its~$C^5$ map~$\Psi_s$, and the coefficient~$b_s$ satisfying the physical vacuum and regularity assumptions of Sect.~\ref{round:system}. Let~$(\xi_0,v_0)\in\mathcal X\times\mathcal Y$ be admissible equivariant data as in~\eqref{eq:data}, with~$\eta_0=\Psi_s+\xi_0$ and~$v_0=u^0-(J_*/I_0)L\eta_0$. Suppose that~$\eta_0$ lies strictly inside a sufficiently small fixed~$C^1$ neighborhood of~$\Psi_s$. Write~$\eta$ for the material map in the frame rotating with angular velocity~$J_*/I_\eta$, where~$I_\eta=\int_B|\eta_\perp|^2\,dm$. For the nonlinear solution, we denote the material velocity in the rotating frame by~$u=\eta_t$ and reserve~$v$ for the prescribed velocity in the linear problem. There is a time~$\tau>0$ for which~\eqref{loc:path} with~$\eta_t=u$ has a unique strong solution satisfying
\begin{equation*}
 \begin{aligned}
 &\eta_t=u\,,\qquad \eta(0)=\eta_0\,,\qquad u(0)=v_0\,,\\
 &\eta-\Psi_s\in H^1(0,\tau;\mathcal X)\,,\qquad
 u\in C([0,\tau];\mathcal Y)\cap L^2(0,\tau;\mathcal X)\,,\qquad
 u_t\in L^2(0,\tau;H)\,.
 \end{aligned}
\end{equation*}
The natural traction condition holds for almost every positive time. The lifespan is bounded below uniformly on bounded subsets of~$\mathcal X\times\mathcal Y$ for which~$\eta_0$ stays a fixed positive distance from the boundary of this~$C^1$ neighborhood. For all sufficiently small~$e=\|\xi_0\|_{\mathcal X}^2+\|v_0\|_{\mathcal Y}^2$, the time~$\tau$ can be chosen independently of the data, and we have
\begin{equation}\label{loc:small}
 \sup_{0\le t\le\tau}\|u(t)\|_{\mathcal Y}^2+
 \int_0^\tau\!\left(\|u_t\|_H^2+\|u\|_{\mathcal X}^2+\|Du\|_\infty^2\right)dt
 \le C_s e\,.
\end{equation}
\end{lemma}

\begin{proof}
\begingroup\RevisionInk{}Set~$\theta(0)=0$ and~$\theta'=J_*/I_\eta$ for the frame angle. We first prescribe the velocity~$v$ and integrate~$\eta_t=v$ to obtain the map. We solve the linear velocity equation along this map to obtain~$u$. Conormal estimates and a bound for the second normal derivative show that~$v\mapsto u$ maps a ball into itself. We prove contraction in a weaker norm.\endgroup{}

\smallskip\noindent
\emph{Step 1. Control of the velocity gradient.}
To keep the prescribed map in the chosen~$C^1$ neighborhood, we use the interpolation estimate
\begin{equation}\label{loc:anisotropic}
 \|Du\|_\infty^2\le C\big(\|u\|_V^2\big)^{1/6}\big(\|u\|_{\mathcal X}^2\big)^{5/6}\,.
\end{equation}
\begingroup\RevisionInk{}In a flattened boundary chart, extend a localized component~$f$ of~$Du$ by even reflection across the boundary. Its normal derivative and third tangential derivatives have~$L^2$ norms bounded by~$C\|u\|_{\mathcal X}$. For normal and tangential frequencies~$(r,\zeta)$ let~$q=r^2+|\zeta|^6$. Scaling gives~$|\{q\le L^2\}|=CL^{5/3}$, hence~$\int_{q>L^2}q^{-1}\,dr\,d\zeta\le CL^{-1/3}$ by dyadic summation. Cauchy--Schwarz on the two regions yields
\begin{equation*}
 \|f\|_\infty\le C\|\widehat f\|_1
 \le C\big(L^{5/6}\|u\|_V+L^{-1/6}\|u\|_{\mathcal X}\big).
\end{equation*}
For~$u\ne0$ choose~$L=\|u\|_{\mathcal X}/\|u\|_V$. The same argument in interior charts proves~\eqref{loc:anisotropic} by a finite covering. Fourier inversion gives continuous gradients, hence continuous~$C^1$ paths after time integration of an~$L^2_t\mathcal X$ velocity.\endgroup{}

\smallskip\noindent
\emph{Step 2. The linear equation on a prescribed map.}
Given an equivariant velocity~$v\in L^2(0,T;\mathcal X)$, put~$\xi(t)=\xi_0+\int_0^t v(s)\,ds$, $\eta=\Psi_s+\xi$, $F=D\eta$, and~$J=\det F$. We work on intervals on which~$\eta$ stays in the given~$C^1$ neighborhood. The measure~$dm$ is fixed. Set~$\rho\,dy=\eta_\#dm$, $\varpi=J_*/I_\eta$, and~$Q_\eta=L\eta$. For~$b\in V$ define
\begin{align*}
 a_\eta(u,b)&=\int_B C_\eta Du:Db\,da\,,\qquad
 C_\eta Du=J\sigma(DuF^{-1})F^{-\top}\,,\\
 f_\eta[b]&=-\int_B JP(\bar R/J)F^{-\top}:Db\,da
 +\int_B\big[(\nabla V_\rho)\circ\eta-\varpi^2\eta_\perp\big]\cdot b\,dm\,,\\
 O_\eta u&=2\varpi Lu-\frac{2\varpi}{I_\eta}(u,\eta_\perp)_H Q_\eta\,.
\end{align*}
\begingroup\RevisionInk{}For smooth~$b$, $f_\eta[b]$ is the first variation of~\eqref{eq:potentialfront}. Indeed, $\delta J=JF^{-\top}:Db$, $\delta I_\eta=2(\eta_\perp,b)_H$ and $\delta[JH_0(\bar R/J)]=-P(\bar R/J)\delta J$ since~$\rho h-H_0=P$. With~$\Delta z=z(a)-z(a')$, the first variation of the Newtonian energy is
\begin{equation*}
 \frac12\iint_{B^2}\frac{\Delta\eta\cdot\Delta b}{|\Delta\eta|^3}\,dm(a)\,dm(a')
 =\int_B[(\nabla V_\rho)\circ\eta]\cdot b\,dm
\end{equation*}
by symmetry. The estimates below extend the variation to~$V$. We solve\endgroup{}
\begin{equation}\label{loc:path}
 \iota u_t+a_\eta(u,\cdot)+\iota O_\eta u=-f_\eta\quad\text{in }V'\,,\qquad u(0)=v_0\,.
\end{equation}
The term~$2\varpi Lu$ is the Coriolis acceleration. At a fixed point~$v=u$, the coefficient of~$Q_\eta$ in~$O_\eta u$ equals~$\varpi'$.

The symmetric form~$A_\eta=a_\eta+(\cdot,\cdot)_H$ is uniformly coercive on~$V$. In fact, Korn's inequality on the reference star controls the~$H^1$ norm modulo rigid motions, and the mass norm controls the rigid motions on this finite-dimensional space since~$\bar R>0$ in~$B$. Pullback by~$\Psi_s$ and a small~$C^1$ perturbation give the assertion. Moreover,
\begin{equation}\label{loc:form-derivatives}
 \|A_\eta'\|_{V\to V'}\le C\|Dv\|_\infty\,,\qquad
 \|f_\eta\|_{V'}\le C\|\xi\|_V\,,\qquad
 \|f_\eta'\|_{V'}\le C\|v\|_V\,.
\end{equation}
\begingroup\RevisionInk{}Differentiate~$J,F^{-1}$ and the pressure stress using~$F_t=Dv$. The inertia derivatives are bounded by mass norms. For smooth directions~$z,b$, the Newton Hessian is bounded by
\begin{equation*}
 C\int_{|h|\le2R_*}|h|^{-3}\|\delta_h z\|_{L^2(B_h)}\|\delta_h b\|_{L^2(B_h)}\,dh
 \le C_s\|Dz\|_2\|Db\|_2 ,
\end{equation*}
where~$B_h=B\cap(B-h)$ and~$\delta_h z(a)=z(a+h)-z(a)$. The bi-Lipschitz bound gives the factor~$|h|^{-3}$. Integrating each difference along the segment from~$a$ to~$a+h$ gains one power of~$|h|$, leaving the integrable kernel~$|h|^{-1}$. The Hessian bound extends to~$V\times V$ by density. Hydrostatic balance~\eqref{eq:hydrostatic} and the zero pressure trace give~$f_{\Psi_s}=0$. Integrating along~$\Psi_s+\vartheta\xi$, $0\le\vartheta\le1$, gives the bound for~$f_\eta$ in~\eqref{loc:form-derivatives}.\endgroup{}

To test the equation by a time derivative in~$H$, we first remove the force~$f_\eta\in V'$. Set~$X=A_\eta^{-1}f_\eta$ and~$z=u+X$. We differentiate~$A_\eta X=f_\eta$ in~$V'$, use~\eqref{loc:form-derivatives}, and substitute~$u=z-X$ in the velocity equation to obtain
\begin{align*}
 \|X\|_V&\le C\|\xi\|_V\,,\qquad \|X_t\|_V\le C\big(\|v\|_V+\|Dv\|_\infty\|\xi\|_V\big)\,,\\
 \iota z_t+A_\eta z&=\iota[X_t+(\mathrm{Id}-O_\eta)u]\,.
\end{align*}
\begingroup\RevisionInk{}Choose nested Galerkin spaces whose union is dense in~$V$ and initial values satisfying~$z_n(0)\to v_0+X(0)$ in~$V$. Testing by~$\partial_t z_n$ and using the uniform~$H$ bound on~$O_\eta$ gives
\begin{equation*}
 \frac{d}{dt}A_\eta(z_n,z_n)+\|\partial_t z_n\|_H^2
 \le C\|Dv\|_\infty\|z_n\|_V^2+C\big(\|X_t\|_H^2+\|z_n-X\|_H^2\big).
\end{equation*}
If~$T\le1$ and~$\int_0^T\|Dv\|_\infty^2\,dt\le1$, coercivity and Gronwall's inequality give weak-* compactness in~$L^\infty_t V$ and weak compactness in~$H^1_tH$, including weak convergence of the initial trace in~$H$. Testing in each fixed space and using density gives~\eqref{loc:path} for~$u=z-X$. The bounds on~$X,X_t$ give\endgroup{}
\begin{equation}\label{loc:low}
 \sup_{t\le T}\|u(t)\|_V^2+\int_0^T\|u_t\|_H^2\,dt
 \le C_s\!\left(\|v_0\|_V^2+\sup_{t\le T}\|\xi(t)\|_V^2+\int_0^T\|v\|_V^2\,dt\right)\,.
\end{equation}
For uniqueness, we test the equation for the difference of two solutions against that difference and apply coercivity of~$A_\eta$ and Gronwall's inequality.

\smallskip\noindent
\emph{Step 3. Conormal differentiation.}
Write~$Z=\theta_Z\cdot\nabla$, $c_Z=Z\log\bar R$ and~$\ell_Z=\operatorname{div}\theta_Z+c_Z$. Since~$\theta_Z$ is tangent to~$\partial B$, integration by parts in~$H$ gives the formal adjoint~$Z^*=-Z-\ell_Z$. To commute three conormal derivatives through the variational equation, we need~$Z_J\ell_Z\in W^{1,\infty}$ for~$|J|\le2$, even when~$Z_J$ contains a weighted normal derivative.

Write~$H_s=h(s)\circ\Psi_s=d\phi$ near the boundary. The functions~$\partial_y^j\phi$, $0\le j\le3$, are bounded in~$W^{1,\infty}$ since
\begin{equation*}
 \phi=\frac{K\gamma}{\gamma-1}
 \left(\frac{b_s}{J_s}\right)^{1/(m-1)}\frac{R_0^{1/(m-1)}}{d}\,.
\end{equation*}
The last factor has bounded derivative by the radial enthalpy equation and the nonzero surface slope. To estimate mixed derivatives, use the hydrostatic equation
\begin{equation*}
 \operatorname{div}(J_s F_s^{-1}F_s^{-\top}D H_s)
 =J_s(2\omega_*^2-4\pi C_h H_s^{m-1})\,,\qquad
 C_h=\left(\frac{\gamma-1}{K\gamma}\right)^{m-1}\,.
\end{equation*}
\begingroup\RevisionInk{}Uniform ellipticity allows us to solve the equation for~$\partial_d^2H_s$. Two tangential differentiations require at most~$\partial_y^4H_s,\partial_y^3\partial_dH_s$ in the principal terms, both bounded by the estimates on~$\phi$. Hence~$\partial_y^j\partial_d^2H_s$ is bounded for~$j\le2$. Differentiating normally and up to once tangentially now bounds~$\partial_y^j\partial_d^3H_s$ for~$j\le1$ since~$\partial_d H_s^{m-1}=O(d^{m-2})$ also after one tangential derivative. A second normal differentiation gives~$|\partial_d^4 H_s|\le C(1+d^{m-3})$ from~$H_s^{m-3}|\partial_dH_s|^2$. For~$1\le i\le3$ and~$i+j\le3$, use\endgroup{}
\begin{equation*}
 d^i\partial_d^{i+1}\partial_y^j\phi
 =d^{i-1}\partial_d^{i+1}\partial_y^jH_s
 -(i+1)d^{i-1}\partial_d^i\partial_y^j\phi\,.
\end{equation*}
Induction on~$i$ bounds~$\partial_d(d\partial_d)^i\partial_y^j\phi$, since the fourth normal derivative occurs with the factor~$d^2$. For the tangential derivatives, apply~$\partial_d^i\partial_y^{j+1}$ to~$H_s=d\phi$ and multiply by~$d^{i-1}$ for~$i\ge1$. The same induction bounds~$d^i\partial_d^i\partial_y^{j+1}\phi$. Finally, $\bar R=C_h J_s d^{m-1}\phi^{m-1}$, $\phi$ is bounded away from zero and~$(Zd)/d$ is smooth. This proves the asserted bounds on~$\ell_Z$.

For a functional~$\mathfrak b[\varphi]=\int_B(Q:D\varphi+P\cdot\varphi)\,da$, conormal differentiation in the mass pairing means testing by~$Z^*\varphi$. In the convention~$(D\varphi)_{ij}=\partial_j\varphi_i$,
\begin{align}
 \mathfrak b[Z^*\varphi]
 &=\int_B\big(ZQ-c_Z Q-Q(D\theta_Z)^\top\big):D\varphi\,da\notag\\
 &\quad+\int_B\big(ZP-c_ZP-Q\nabla\ell_Z\big)\cdot\varphi\,da\,.
 \label{loc:commuted-functional}
\end{align}
Indeed, $D(Z\varphi)=Z D\varphi+D\varphi D\theta_Z$, and moving~$Z$ off the test contributes~$\operatorname{div}\theta_Z-\ell_Z=-c_Z$. For~$Q,P,ZQ,ZP\in L^2$ insert a cutoff in the integration by parts along~$Z$. Since~$Zd=O(d)$, the derivative along~$Z$ of a cutoff at depth~$\epsilon$ is bounded. For smooth~$\varphi$ the error is at most~$C_\varphi\int_{\epsilon<d<2\epsilon}(|Q|+|P|)\,da\to0$.

\begingroup\RevisionInk{}For a smooth real component~$b$ put~$B_j^2=\sum_{|I|\le j}\|Z_Ib\|_2^2$, $x=\sum_Z\|Zb\|_6$ and~$y=\sum_{Z_1,Z_2}\|Z_1Z_2b\|_3$. Integration by parts along the tangent field~$Z$ gives, for~$p=3,4,6$,
\begin{equation*}
 \|Zg\|_p^p\le C\int_B |g|\,|Zg|^{p-2}(|Z^2g|+|Zg|)\,da .
\end{equation*}
For~$(g,p)=(Z_2 b,3)$, we apply H\"older's inequality with exponents~$6,3,2$, divide by~$\|ZZ_2b\|_3$ whenever this norm is positive, and sum over the ordered pairs. For~$(g,p)=(b,6)$, we use the exponents~$\infty,3/2,3$ and the interpolation inequality~$\|Zb\|_3\le\|Zb\|_2^{1/2}\|Zb\|_6^{1/2}$. This gives
\begin{equation*}
 y^2\le C xB_3,\qquad x^2\le C\|b\|_\infty(y+x^{1/2}B_3^{1/2}).
\end{equation*}
Substitution bounds~$x^{3/2}$ by~$C\|b\|_\infty B_3^{1/2}$. Including the case~$(b,4)$ with exponents~$\infty,2,2$, we obtain\endgroup{}
\begin{equation}\label{loc:ordered-products}
 x\le C\|b\|_\infty^{2/3}B_3^{1/3}\,,\quad
 y\le C\|b\|_\infty^{1/3}B_3^{2/3}\,,\quad
 \|Zb\|_4^2\le C\|b\|_\infty B_2\,.
\end{equation}
\begingroup\RevisionInk{}For~$b$ a component of~$Du$ or~$D\xi$, approximation in~$\mathcal X$ (Step~6) gives uniform gradient convergence by~\eqref{loc:anisotropic} and, commuting~$D$ through the words, convergence of the ordered derivatives of~$b$ in~$L^2$ through order three. Fatou's lemma then gives~\eqref{loc:ordered-products}. To bound products in~$L^2$, we pair derivatives of orders~$(2,1)$ in~$(L^3,L^6)$ and two first derivatives in~$(L^4,L^4)$. For three first derivatives we use~$L^6$ for each factor.\endgroup{}

\smallskip\noindent
\emph{Step 4. Estimates for the force and the viscous stress.}
Since~\mbox{$f_{\Psi_s}=0$}, we apply~\eqref{loc:commuted-functional} to~$f_\eta-f_{\Psi_s}$. The pressure increment is the difference of the tensors~$K\bar R^\gamma J^{1-\gamma}F^{-\top}$ at~$\eta$ and~$\Psi_s$. The coefficient~$\bar R^\gamma$ and its conormal derivatives through order three are bounded by Step~3. Each term in the difference contains~$D\xi$ or a derivative of~$D\xi$. Applying~\eqref{loc:ordered-products} to the differentiated factors gives~$C\|\xi\|_{\mathcal X}$ as a bound in~$V'$ for every pressure functional of order at most three. The centrifugal term satisfies the same bound since~$I_\eta$ is bounded below and~$|I_\eta-I_s|\le C\|\xi\|_H$.

For gravity let~$K_N(y)=y/|y|^3$ and~$G_\eta(a,a')=K_N(\eta(a)-\eta(a'))$. The first derivative satisfies
\begin{equation*}
 Z_a\int_B G_\eta\,dm(a')
 =\int_B\big((Z_a+Z_{a'})G_\eta+\ell_Z(a')G_\eta\big)\,dm(a')\,.
\end{equation*}
\begingroup\RevisionInk{}We integrate by parts in~$a'$ after cutting off the region~$|a-a'|<\epsilon$. The boundary term vanishes because~$\theta_Z$ is tangent to~$\partial B$. Through order three, simultaneous derivatives of the cutoff are~$O(1)$ on the transition annulus, as each differentiated relative position is a difference of smooth coefficients of size~$O(\epsilon)$. For~$C^4$ maps the corresponding kernel terms are~$O(\epsilon^{-2})$ there, so the cutoff errors are~$O(\epsilon)$.\endgroup{}

Up to order three, a term with~$j$ derivatives on~$K_N$ is bounded by
\begin{equation*}
 C_s|h|^{-2-j}\prod_{\ell=1}^j|\delta_h Z_{I_\ell}\eta(a)|\,,
 \qquad h=a'-a\,,\qquad \sum_\ell|I_\ell|\le3\,.
\end{equation*}
To estimate the difference from equilibrium, differentiate along~$\Psi_s+\vartheta\xi$. This either replaces one increment by~$\delta_h Z_{I_\ell}\xi$ or adds a kernel derivative together with~$\delta_h\xi$. Expand all the remaining increments into reference and perturbation terms. A reference increment is bounded by~$C_s|h|$.

Consider a product of~$1\le k\le4$ perturbation increments of total order~$r=\sum_{\ell=1}^k |I_\ell|\le3$. The segment formula on~$B_h$ and~\eqref{loc:ordered-products} give
\begin{align*}
 \left\|\prod_{\ell=1}^k\frac{\delta_h Z_{I_\ell}\xi}{|h|}\right\|_{L^2(B_h)}
 &\le C_s\|D\xi\|_\infty^{k-r/3}\|\xi\|_{\mathcal X}^{r/3}\\
 &\le C_s\|D\xi\|_\infty^{k-1}\|\xi\|_{\mathcal X}\,.
\end{align*}
\begingroup\RevisionInk{}Indeed, use~$L^{6/i}$ for~$D Z_{I_\ell}\xi$, $i=|I_\ell|$, with~$L^\infty$ for~$i=0$. Commuting~$D$ through~$Z_{I_\ell}$ produces terms with fewer conormal derivatives. These satisfy the same bounds by~\eqref{loc:anisotropic} and the finiteness of the volume of~$B$. The reciprocal exponents sum to~$r/6\le1/2$. Apply~\eqref{loc:anisotropic} once more for the last inequality. Since~$\|D\xi\|_\infty$ is small and~$|h|^{-2}$ locally integrable, integration in~$h$ bounds the force difference in~$L^2(B)$, hence in~$V'$, by~$C_s\|\xi\|_{\mathcal X}$.\endgroup{}

Write~$D_j=\sum_{|I|\le j}\|Z_Iu\|_V^2$ and~$K_j=\sum_{|I|\le j}\|Z_Iu\|_H^2$. We next commute the viscous operator. With~$Q=C_\eta Du$, the difference~$a_\eta(Zu,\varphi)-a_\eta(u,Z^*\varphi)$ equals
\begin{align*}
 &\int_B\big[(-ZC_\eta+c_Z C_\eta)Du
       +C_\eta(Du D\theta_Z)+Q(D\theta_Z)^\top\big]:D\varphi\,da\\
 &\qquad+\int_B(Q\nabla\ell_Z)\cdot\varphi\,da\,.
\end{align*}
After~$j$ commutations, each remainder term contains at most one ordinary derivative of the test field and fewer than~$j$ conormal derivatives of the velocity. Put~$C_{\rm ref}=C_{\Psi_s}$. The terms involving only the reference coefficients are bounded in~$V'$ by~$C D_{j-1}^{1/2}$. For the other terms the product with~$i$ derivatives on~$C_\eta-C_{\rm ref}$ and~$j-i$ on~$Du$ is bounded in~$L^2$ by
\begin{equation*}
 C\big(\|D\xi\|_\infty D_j^{1/2}\big)^{1-i/j}
  \big(\|\xi\|_{\mathcal X}\|Du\|_\infty\big)^{i/j}\,,\qquad 0\le i\le j\,.
\end{equation*}
For~$j=3$ this follows from~\eqref{loc:ordered-products} and the chain rule, for~$j=2$ from the~$L^4$ estimate, and for~$j=1$ from the ordinary product rule. The bound reduces to the first factor at~$i=0$ and to the second at~$i=j$. Thus for~$1\le j\le3$ the total commutator in~$V'$ is bounded by
\begin{equation*}
 C\big(D_{j-1}^{1/2}+\|D\xi\|_\infty D_j^{1/2}
                       +\|\xi\|_{\mathcal X}\|Du\|_\infty\big)\,.
\end{equation*}

We test the equation for~$Z_Iu$ against~$Z_Iu$. The Coriolis term vanishes since~$L$ is skew-symmetric and commutes with componentwise derivatives. The spatially constant mass moment in~$O_\eta u$ multiplies~$Z_IQ_\eta$, so the rank-one term contributes at most~$C_N K_3$ if~$\sup_{t\le T}\|\xi\|_{\mathcal X}\le N$. By coercivity, a small~$\|D\xi\|_\infty$ allows us to absorb~$C\|D\xi\|_\infty^2D_j$ into the dissipation at each order. To absorb the terms of lower order, set~$B_j^u=K_j-K_{j-1}$ with~$K_{-1}=D_{-1}=0$. After Young's inequality and absorption at order~$j$ we have
\begin{align*}
 (B_j^u)' +c(D_j-D_{j-1})
 &\le C_s D_{j-1}+C_N K_3\\
 &\quad+C_s\|\xi\|_{\mathcal X}^2(1+\|Du\|_\infty^2)
 \qquad(0\le j\le3)\,.
\end{align*}
Choose~$\alpha_3=1$ and then~$\alpha_j\ge1$ in descending order so that~$c\alpha_j\ge2C_s\sum_{i=j+1}^3\alpha_i$ for~$j<3$. The weighted energy~$\widehat K_3=\sum_{j=0}^3\alpha_j B_j^u$ then satisfies
\begin{equation}\label{loc:words}
 \widehat K_3'+cD_3\le C_N K_3+
 C_s\|\xi\|_{\mathcal X}^2(1+\|Du\|_\infty^2)\,,\qquad \widehat K_3\asymp K_3\,.
\end{equation}

\smallskip\noindent
\emph{Step 5. The second normal derivative.}
Fix a time and let~$T\in H^1(B;\mathbb R^{3\times3})$ and~$g_1\in L^2(B;\mathbb R^3)$ be given. Suppose that~$u\in V$ satisfies
\begin{equation*}
 \int_B C_{\rm ref} Du:D\varphi\,da=\int_B(T:D\varphi+g_1\cdot\varphi)\,da
 \qquad(\varphi\in V)\,.
\end{equation*}
The natural boundary condition is~$(C_{\rm ref} Du-T)n_a=0$. We use the estimate
\begin{equation}\label{loc:natural-H2}
 \|u\|_{H^2}\le C_s(\|T\|_{H^1}+\|g_1\|_2+\|u\|_V)\,.
\end{equation}
\begingroup\RevisionInk{}On a flattened boundary patch, we absorb the coordinate factors into the coefficients. Let~$\partial_h$ be a tangential difference quotient and~$\zeta$ a smooth cutoff supported away from the lateral edges. Since the variational equation holds for every~$\varphi\in V$, we may test it with~$-\partial_{-h}(\zeta^2\partial_h u)$ even when this field has nonzero trace. Write~$Y=\|\zeta D\partial_hu\|_2$. Discrete integration by parts puts a difference on~$T$ and gives~$\partial_h(C_{\rm ref}Du)=(\tau_h C_{\rm ref})D\partial_hu+(\partial_h C_{\rm ref})Du$ with~$\tau_h$ denoting translation. Korn's inequality for~$\zeta\partial_h u$ allows us to absorb the~$O_s(|h|)$ change in the principal coefficient for small~$|h|$. The remaining terms involving derivatives of the cutoff or the coefficients are bounded by~$C_s\|u\|_V(Y+\|u\|_V)$, since~$\|\partial_h u\|_2\le C\|u\|_V$ locally. The test has~$L^2$ norm at most~$C(Y+\|u\|_V)$, so
\begin{equation*}
 Y^2\le C_s(\|T\|_{H^1}+\|g_1\|_2+\|u\|_V)(Y+\|u\|_V).
\end{equation*}
Letting~$h\to0$ bounds all second derivatives except the second normal derivative. We solve~$-\operatorname{div}(C_{\rm ref} Du)=g_1-\operatorname{div}T$ for this derivative since the principal symbol at the normal covector~$n$ has the positive definite quadratic form\endgroup{}
\begin{equation*}
 J_s\big(\mu|b|^2|F_s^{-\top}n|^2+(\lambda+\mu)|b\cdot F_s^{-\top}n|^2\big)\,,
\end{equation*}
up to the positive coordinate density. Applying the same difference quotient argument in all directions on interior patches completes the proof of~\eqref{loc:natural-H2}.

Subtract~$f_{\Psi_s}=0$ in~\eqref{loc:path}. With~$\mathcal S_\eta=JP(\bar R/J)F^{-\top}$ and~$g_\eta=(\nabla V_\rho)\circ\eta-\varpi^2\eta_\perp$, the data in~\eqref{loc:natural-H2} are
\begin{align*}
 T&=(C_{\rm ref}-C_\eta)Du+\mathcal S_\eta-\mathcal S_{\Psi_s}\,,\\
 g_1&=-\bar R\big(u_t+O_\eta u+g_\eta-g_{\Psi_s}\big)\,.
\end{align*}
The pressure difference has~$H^1$ norm at most~$C_s\|\xi\|_{\mathcal X}$. For the gravitational force we estimate the difference of the two kernels in Step~4 before conormal differentiation, using~$\|\delta_h\xi\|_{L^2(B_h)}\le |h|\,\|D\xi\|_2$. Together with the inertia bound this gives~$\|g_\eta-g_{\Psi_s}\|_2\le C_s\|\xi\|_V$. Also~$\|\bar R u_t\|_2\le C_s\|u_t\|_H$. Since
\begin{equation*}
 \|(C_{\rm ref}-C_\eta)Du\|_{H^1}
 \le C_s\big(\|D\xi\|_\infty\|u\|_{H^2}+\|\xi\|_{\mathcal X}\|Du\|_\infty\big)\,,
\end{equation*}
we can absorb the first term and obtain
\begin{equation}\label{loc:ordinary}
 \|u\|_{H^2}^2\le C_s\big(\|u_t\|_H^2+\|u\|_V^2+
                        \|\xi\|_{\mathcal X}^2(1+\|Du\|_\infty^2)\big)\,.
\end{equation}
To combine~\eqref{loc:words} and~\eqref{loc:ordinary}, use~\eqref{loc:anisotropic} and Young's inequality with exponents~$6/5$ and~$6$. For any~$\epsilon>0$,
\begin{equation*}
 N^2\|Du\|_\infty^2\le\epsilon(\|u\|_{H^2}^2+D_3)+C_\epsilon N^{12}\|u\|_V^2\,.
\end{equation*}
After adding a fixed positive multiple of~\eqref{loc:ordinary} to~\eqref{loc:words}, we choose~$\epsilon$ small enough to absorb both~$\epsilon\|u\|_{H^2}^2$ and~$\epsilon D_3$. Integration and~\eqref{loc:low} control~$\|u\|_{L^2_t\mathcal X}$ in terms of the given map and the initial traces~$v_0\in V$, $Z_Iv_0\in H$.

\smallskip\noindent
\emph{Step 6. Approximation and strong time traces.}
To justify the preceding estimates for data in~$\mathcal X\times\mathcal Y$, we first approximate the data by smooth fields. In each boundary chart we translate the localized data inward by~$h>0$, replacing~$w(d,y)$ by~$w(d+h,y)$. For the term~$d^i\partial_d^i\partial_y^j w$, the multiplier relative to translation of the whole term is~$(d/(d+h))^i\le1$. Differentiating this monomial in~$d$ gives the terms~$d^i\partial_d^{i+1}\partial_y^j w$ and, for~$i\ge1$, $i d^{i-1}\partial_d^i\partial_y^j w$. The latter is controlled by the ordinary derivative of a shorter product, by induction on~$i$. Also~$\bar R(d,y)\le C\bar R(d+h,y)$. Thus translation is uniformly bounded in both norms, and it converges strongly to the identity by approximation of each weighted or unweighted~$L^2$ component by continuous functions with interior support. For fixed~$h$, mollification requires only interior regularity. A partition of unity, interior convolution, and averaging over axial rotations give approximations in~$\mathcal X$ and~$\mathcal Y$. Applying the same spatial operators to a prescribed path and its time derivative gives convergence in~$H^1_t\mathcal X$.

Keep~$\Psi_s$ and~$\bar R$ fixed. Denote the regularized initial displacement, after subtraction of its constant axial center error, by~$\xi_0^n$. Put~$\eta_0^n=\Psi_s+\xi_0^n$. To obtain the approximate velocity~$v_0^n$, subtract from the regularized velocity its mass projections onto~$e_z$ and~$L\eta_0^n$. These vectors are orthogonal in~$H$ and have squared norms~$M$ and~$I_{\eta_0^n}$, respectively. Both denominators stay bounded away from zero, so the corrections tend to zero in the data norms by the constraints on~$(\eta_0,v_0)$. For a regularized equivariant input~$v^n$, set~$\xi^n(t)=\xi_0^n+\int_0^t v^n(s)\,ds$. Since the prescribed velocity may have nonzero mean, we impose the center constraint only at~$t=0$.

For each fixed approximation, the path~$\Psi_s+\xi^n$ is~$C^5$ in space. We take the Galerkin limit in~\eqref{loc:path} before differentiating in space. Let~$\Phi_h$ be the flow of~$Z$ and~$P_h b=b\circ\Phi_h$. Since~$Z$ is tangent to~$\partial B$, its flow preserves~$B$. By change of variables,
\begin{equation*}
 P_h^*\varphi=(\varphi\circ\Phi_{-h})
 \exp\left(\int_0^{-h}\ell_Z\circ\Phi_\sigma\,d\sigma\right)\,,\qquad
 \frac{P_h b-b}{h}=\int_0^1 P_{\vartheta h}Zb\,d\vartheta\,.
\end{equation*}
The mass adjoints in the first formula act boundedly on~$V$ for small~$|h|$. For~$b,Zb\in V$ the second identity follows in distributions by testing along the flow in the interior, and hence in~$V$ by strong continuity of~$P_h$.

To compute the transformed coefficients put~$G_h=(D\Phi_h)^{-1}$, $j_h=\det D\Phi_h$ and
\begin{equation*}
 \beta_h=\frac{\bar R}{j_h(\bar R\circ\Phi_h)}
 =\exp\left(-\int_0^h\ell_Z\circ\Phi_r\,dr\right)\,.
\end{equation*}
Changing variables in the weak equation gives
\begin{equation*}
 a_\eta(u,P_h^* b)
 =\int_B j_h(C_\eta\circ\Phi_h)\big[D(P_hu)G_h\big]:
                 \big[D(\beta_h b)G_h\big]\,da\,.
\end{equation*}
The flow and the bound on~$\ell_Z$ give
\begin{equation*}
 \|G_h-\mathrm{Id}\|_{W^{1,\infty}}+\|j_h-1\|_{W^{1,\infty}}
       +\|\beta_h-1\|_{W^{1,\infty}}\le C|h|\,.
\end{equation*}
Write~$\delta_{Z,h}=(P_h-\mathrm{Id})/h$ and suppress the approximation index on~$\eta$ and~$u$. For the fixed approximation the transformed form satisfies
\begin{equation*}
 |a_\eta(w,P_h^* b)-a_\eta(P_hw,b)|
     \le C_n|h|\,\|w\|_V\|b\|_V\,,
\end{equation*}
since~$\|C_\eta\circ\Phi_h-C_\eta\|_\infty\le C_n|h|$. For a functional~$\mathfrak b$ as in~\eqref{loc:commuted-functional} write~$(Z\mathfrak b)[b]=\mathfrak b[Z^* b]$ initially on smooth tests. If~$Z\mathfrak b\in V'$, differentiation along the flow and boundedness of~$P_h^*$ on~$V$ give
\begin{equation*}
 \frac{\mathfrak b[P_h^*b]-\mathfrak b[b]}{h}
    =\int_0^1(Z\mathfrak b)[P_{\vartheta h}^*b]\,d\vartheta\,,
 \qquad
 \left|\frac{\mathfrak b[P_h^*b]-\mathfrak b[b]}{h}\right|
 \le C\|Z\mathfrak b\|_{V'}\|b\|_V\,.
\end{equation*}
Indeed, smooth fields on~$\overline B$ are dense in~$\{b\in V:Zb\in V\}$ for the graph norm. For a smooth mollifier~$\zeta_\delta$ on the line, put~$b_\delta=\int\zeta_\delta(r)P_r b\,dr$. Then
\begin{equation*}
 Zb_\delta=-\int\zeta_\delta'(r)P_r b\,dr
          =\int\zeta_\delta(r)P_r Zb\,dr\,.
\end{equation*}
The last integral tends to~$Zb$ in~$V$. For fixed~$\delta$, the first integral shows that approximating~$b$ in~$V$ by smooth fields also approximates~$Zb_\delta$ in~$V$. Thus~$\mathfrak b[Z^*b]=(Z\mathfrak b)[b]$ on this domain, which contains~$Z_J^*\varphi$ for smooth~$\varphi$ and~$|J|\le2$ by Step~3. For~$g_r=\int_0^{-r}P_\sigma\ell_Z\,d\sigma$ we have~$Zg_r=P_{-r}\ell_Z-\ell_Z$. Hence~$\partial_rP_r^*b=Z^*P_r^*b$ in~$V$ for smooth~$b$. The formula for the difference quotient follows by applying the adjoint identity to~$P_r^*b$, integrating in~$r$, and using density in~$V$.

Assume inductively that~$U_I=Z_Iu$ for~$|I|\le j<3$ belongs to~$C_tH\cap L^2_tV$ and satisfies its commuted equation with~$U_I(0)=Z_Iv_0^n$. Step~2 gives the case~$j=0$. For~$|I|=j$ put~$w_h=\delta_{Z,h}U_I$. Since~$P_h^*$ acts boundedly on~$V$,
\begin{equation*}
 \langle(\iota w_h)',b\rangle
  =\left\langle(\iota U_I)',\frac{P_h^*b-b}{h}\right\rangle
 \qquad(b\in V)\,.
\end{equation*}
Thus~$(\iota w_h)'\in L^2_tV'$ for fixed~$h\ne0$. In the equation for~$w_h$, we keep~$a_\eta(w_h,\cdot)$ on the left and use the estimate for the transformed form with~$w=U_I$ to bound the remaining difference of principal forms. For~$j\ge1$ the viscous commutators contain only words~$Z_Ju$ of length at most~$j-1$, for which
\begin{equation*}
 \|\delta_{Z,h}Z_Ju\|_{L^2_t V}
 \le \int_0^1\|P_{\vartheta h}ZZ_Ju\|_{L^2_t V}\,d\vartheta
 \le C\|ZZ_Ju\|_{L^2_t V}\,.
\end{equation*}
For fixed~$n$, the spatial~$C^5$ regularity of the path gives bounds for the derivatives of~$C_\eta$ through order three. Since~$Z\nabla q=\nabla Zq-(D\theta_Z)^\top\nabla q$, the remaining coefficients involve at most~$\nabla Z_J\ell_{Z_i}$ with~$|J|\le2$, as in Step~3. Step~4 bounds the next force derivative in~$L^2_tV'$. In the rank-one term the spatial derivative acts only on~$Q_\eta$, since the mass moment is independent of position. Thus the remaining source~$\mathcal F_h$ satisfies~$\|\mathcal F_h\|_{L^2_t V'}\le C_n$ uniformly in~$h$. Testing by~$w_h$ cancels the Coriolis term. Coercivity and Gronwall's inequality give
\begin{equation*}
 \sup_{t\le T}\|w_h(t)\|_H^2+\int_0^T\|w_h\|_V^2\,dt
 \le C\left(\|w_h(0)\|_H^2+\int_0^T\|\mathcal F_h\|_{V'}^2\,dt\right)\,,
\end{equation*}
% 2A | Mass difference quotients | original line 895
where~$\|w_h(0)\|_H\le C\|ZZ_Iv_0^n\|_H$. \begingroup\RevisionInk{}The identity for the difference quotient along the flow also holds in~$H$ for every~$b\in V$. Indeed, approximate~$b$ in~$V$ by smooth functions and use the uniform boundedness of~$P_r$ on~$H$ for $|r|\le h_0$. Thus
\begin{equation*}
 \left\|\frac{P_hb-b}{h}\right\|_H\le C\|Zb\|_H ,
 \qquad
 \frac{P_hb-b}{h}\longrightarrow Zb\quad\text{in }H
\end{equation*}
by strong continuity. For~$b=U_I(t)$ the right-hand side of the bound is square integrable in time since~$U_I\in L^2_tV$.\endgroup{} Dominated convergence therefore gives~$w_h\to ZU_I$ in~$L^2_tH$. Hence~$ZU_I\in L^\infty_tH\cap L^2_tV$ by weak compactness. Test the integrated equation for~$U_I$ by~$Z^*b\in V$ with~$b$ smooth up to the boundary. Formula~\eqref{loc:commuted-functional} and density give the next equation with initial value~$ZZ_I v_0^n$. Its mass derivative belongs to~$L^2_t V'$, so the Hilbert triple~$V\subset H\subset V'$ gives the continuous~$H$ trace needed at the next step.

% 2B | Order of regularization and absorption | original line 897
\begingroup\RevisionInk{}At fixed~$n$ we first use the principal tensor~$C_{\eta^n}$ in the tangential difference quotient argument of~\eqref{loc:natural-H2}. The tensor on the right is then only $\mathcal S_{\eta^n}-\mathcal S_{\Psi_s}$. The Korn constant is uniform in the chosen~$C^1$ neighborhood. The Lipschitz bound for the principal tensor may at this point depend on~$n$. In a normal covector direction the lower bound follows from the same quadratic form with~$J_s,F_s$ replaced by~$J^n,F^n$. Thus the solution~$u^n$ of the linear equation belongs to $L^2(0,T;H^2)$, with a bound that may depend on~$n$. Combining this bound with the estimates for~$Z_Iu^n$ at fixed~$n$, we obtain~$u^n\in L^2(0,T;\mathcal X)$ and hence $Du^n\in L^2(0,T;L^\infty)$ by~\eqref{loc:anisotropic}. We can now put~$(C_{\rm ref}-C_{\eta^n})Du^n$ on the right of the fixed reference problem. The~$H^1$ bound for this tensor contains the term $C_s\|D\xi^n\|_\infty\|u^n\|_{H^2}$, which we absorb by choosing a sufficiently small~$C^1$ neighborhood independently of~$n$. Using~\eqref{loc:words} and~\eqref{loc:ordinary} as in Step~5 gives bounds independent of~$n$. In this last argument one may take $N=1+\sup_t\|\xi(t)\|_{\mathcal X}$ for all sufficiently large~$n$, since the prescribed paths converge in~$H^1(0,T;\mathcal X)$.\endgroup{} By~\eqref{loc:anisotropic}, the prescribed maps also converge in~$C_t C^1$. In~\eqref{loc:path} the coefficients converge in~$C_t L^\infty$ and the force in~$C_t V'$ by~\eqref{loc:form-derivatives}. The weak limit in~$H^1_tH\cap L^2_t\mathcal X$ therefore solves~\eqref{loc:path} with~$u(0)=v_0$ by continuity of the~$H$ trace.

For any such solution in the given~$C^1$ neighborhood set~$U_I=Z_Iu$ for~$|I|\le3$. For~$b\in C^\infty(\overline B;\mathbb R^3)$ the reversed product of mass adjoints satisfies~$Z_I^*b\in V$ by Step~3. Write~$R_I[b]=a_\eta(U_I,b)-a_\eta(u,Z_I^*b)-f_\eta[Z_I^*b]$. Since~$(u,Z_I^*b)_H=(U_I,b)_H$ almost everywhere, testing~\eqref{loc:path} by~$Z_I^*b$ gives in time distributions
\begin{equation*}
 \langle(\iota U_I)',b\rangle+a_\eta(U_I,b)+2\varpi(LU_I,b)_H
 =R_I[b]+\frac{2\varpi}{I_\eta}(u,\eta_\perp)_H(Z_IQ_\eta,b)_H\,.
\end{equation*}

At almost every time approximate~$u,\xi$ in~$\mathcal X$ as above. Applying~\eqref{loc:ordered-products} to gradient differences gives convergence of the first three conormal derivatives of the gradients in~$L^6,L^3,L^2$, respectively. For fixed~$h\ne0$ the segment formula gives the same convergence for~$\delta_h Z_I\xi/|h|$, with order zero in~$L^\infty$. The remaining kernel~$|h|^{-2}$ is integrable. Thus~\eqref{loc:commuted-functional} applies by approximation. Step~4 extends~$R_I$ to~$V$ by density and gives
\begin{equation*}
 \|(\iota U_I)'\|_{V'}\le C_N\big(\|u\|_{\mathcal X}
       +\|\xi\|_{\mathcal X}(1+\|Du\|_\infty)\big)\in L^2(0,T)
\end{equation*}
for~$\sup_t\|\xi(t)\|_{\mathcal X}\le N$. Since~$U_I\in L^2_tV$, the Hilbert triple identity~$\tfrac12(\|U_I\|_H^2)'=\langle(\iota U_I)',U_I\rangle$ justifies~\eqref{loc:words}. Both~$u$ and~$U_I$ are continuous in~$H$, so the adjoint identity holds at every time. Testing in the interior, where the mass density is locally bounded below, identifies~$U_I(t)=Z_Iu(t)$ in distributions for all~$t$, including~$U_I(0)=Z_Iv_0$.

For continuity in~$V$ set~$z=u+X$ and~$A(t)=A_{\eta(t)}$ as in Step~2. We have~$A z=\iota l$ with~$l=(\mathrm{Id}-O_\eta)u-u_t\in L^2_tH$. Since~$z\in H^1_tH$ and~$M_z=\|z\|_{L^\infty_tV}<\infty$, its continuous~$H$ representative is weakly continuous in~$V$. Put~$E(t)=A(t)[z(t),z(t)]$. Dropping~$A(t)[z(t)-z(s),z(t)-z(s)]$ gives, for every~$s$ and almost every~$t$,
\begin{equation*}
 E(t)-E(s)\le 2(l(t),z(t)-z(s))_H
        +M_z^2\left|\int_s^t\|A'(r)\|_{V\to V'}\,dr\right|\,.
\end{equation*}
On an interval~$I$ of length~$h$ with endpoint~$s$, the average of the first term is bounded in absolute value by~$2\|l\|_{L^2(I;H)}\|z_t\|_{L^2(I;H)}$. Thus the averages of~$E$ tend to~$E(s)$ by weak lower semicontinuity and~\eqref{loc:form-derivatives}.

\begingroup\RevisionInk{}In fact, for any symmetric uniformly coercive~$A\in H^1(0,T;\mathcal L(V,V'))$ with~$z\in H^1_tH\cap L^\infty_tV$ and~$Az=\iota l$, $l\in L^2_tH$, we have
\begin{equation*}
 E'=2(l,z_t)_H+\langle A'z,z\rangle\,,\qquad E\in W^{1,1}(0,T)\,.
\end{equation*}
Write~$z^+=z(t+h)$ and similarly for other fields. By symmetry,
\begin{equation*}
 E^+-E=(l^++l,z^+-z)_H+\langle(A^+-A)z^+,z\rangle .
\end{equation*}
After division by~$h$ the right side converges locally in~$L^1$ to the asserted derivative. Indeed the differences of~$z,A$ divided by~$h$ converge in~$L^2$ in time with values in~$H,\mathcal L(V,V')$, respectively, and the translates of~$l,z$ converge in~$L^2_tH,L^2_tV$, with~$z$ bounded in~$V$. The derivative is integrable on the full interval. The one-sided averages above identify the absolutely continuous representative with~$E(s)$ at every~$s$, including both endpoints. Continuity of~$A,E$, weak continuity of~$z$ and coercivity now give~$z\in C_tV$. Since~$X\in H^1_tV$, $u\in C_tV$. Together with~$U_I\in C_tH$ this gives~$u\in C_t\mathcal Y$ with the prescribed trace.\endgroup{}
\par\smallskip\noindent
\emph{Step 7. Contraction and the conservation laws.}
\begingroup\RevisionInk{}We equip the closed ball of equivariant velocities~$\|v\|_{\mathcal U_T}\le R$ with the metric induced by~$\mathcal W_T$, where
\begin{equation*}
 \|v\|_{\mathcal U_T}^2=\|v\|_{L^\infty_t\mathcal Y}^2+\|v_t\|_{L^2_tH}^2+\|v\|_{L^2_t\mathcal X}^2,\qquad
 \|v\|_{\mathcal W_T}^2=\|v\|_{C_tH}^2+\|v\|_{L^2_tV}^2 .
\end{equation*}
The ball is complete since a limit in~$C_tH\cap L^2_tV$ agrees with the weak limit along a subsequence in~$H^1_tH\cap L^2_t\mathcal X$ and its weak-* limit in~$L^\infty_t\mathcal Y$. Step~2 gives equivariant outputs by uniqueness.\endgroup{}

\begingroup\RevisionInk{}Applying~\eqref{loc:anisotropic} and H\"older's inequality to~$v$ and integrating~$\xi_t=v$ give
\begin{equation*}
 \int_0^T\|Dv\|_\infty^2\,dt\le CT^{1/6}R^2,\qquad
 \sup_{t\le T}\|\xi(t)-\xi_0\|_{\mathcal X}\le\sqrt T R,\qquad
 \sup_{t\le T}\|\xi(t)-\xi_0\|_V\le TR .
\end{equation*}
Set~$N=\|\xi_0\|_{\mathcal X}+1$. For fixed~$R$, choose~$T\le1$ so that the first bound is at most one, $\sup_t\|\xi(t)\|_{\mathcal X}\le N$, and~$\eta$ stays strictly inside the chosen~$C^1$ neighborhood. The right-hand side of~\eqref{loc:low} is then bounded by~$C_s(e+TR^2)$. We combine~\eqref{loc:words} and~\eqref{loc:ordinary} as in Step~5 and apply Gronwall's inequality to~$\widehat K_3$ to obtain
\begin{equation*}
 \|u\|_{\mathcal U_T}^2\le C_N\left(e+\int_0^T\|\xi(t)\|_{\mathcal X}^2\,dt+TR^2\right)
 \le C_N'(e+TR^2).
\end{equation*}
For~$e>0$ choose~$R^2=2C_N'e$ and impose also~$C_N'T\le1/2$.\endgroup{}

\begingroup\RevisionInk{}Let~$\Delta$ denote differences of the inputs or outputs. Step~2 and the formula for~$O_\eta$ imply~$\|\Delta f\|_{V'}+\|\Delta O\|_{H\to H}\le C\|\Delta\eta\|_V$. Subtracting the two equations in~\eqref{loc:path} also produces the term~$-(\Delta a)(u_2,\cdot)$, whose~$V'$ norm is bounded by~$C\|D\Delta\eta\|_2\|Du_2\|_\infty$. We test the difference equation against~$\Delta u$ and use~$\Delta u(0)=0$. Coercivity and Gronwall's inequality give
\begin{equation*}
 \begin{aligned}
 \|\Delta u\|_{\mathcal W_T}^2
 &\le C\|\Delta\eta\|_{L^\infty_tV}^2
 \int_0^T(1+\|u_2\|_H^2+\|Du_2\|_\infty^2)\,dt\\
 &\le CT[T(1+R^2)+R^2]\|\Delta v\|_{\mathcal W_T}^2 ,
 \end{aligned}
\end{equation*}
using~$\|\Delta\eta\|_{L^\infty_tV}\le\sqrt T\|\Delta v\|_{\mathcal W_T}$. For fixed~$R$, we decrease~$T$ until the coefficient of~$\|\Delta v\|_{\mathcal W_T}^2$ is strictly less than one. The fixed point is unique in the stated class by the same estimate on successive short intervals. The choices are uniform for bounded data with a common strict margin. For~$e=0$ take~$\eta=\Psi_s$, $u=0$. For small positive~$e$, $N\le2$ and~$R^2\le C_s e$, so~\eqref{loc:anisotropic} gives~\eqref{loc:small} on a fixed interval.\endgroup{}

\begingroup\RevisionInk{}At the fixed point~$\varpi'=-2\varpi(\eta_\perp,u)_H/I_\eta$. The fields~$e_z,Q_\eta$ generate axial translations and rotations, which preserve the potential and have zero strain. Testing~\eqref{loc:path} by them and using~$Q_\eta'=Lu$ gives
\begin{equation*}
 (u,e_z)_H'=0,\qquad (u,Q_\eta)_H'=-2\varpi(u,\eta_\perp)_H-\varpi'I_\eta+(u,Lu)_H=0 .
\end{equation*}
Both moments start at zero. Thus the center stays fixed and the axial angular momentum is~$\varpi I_\eta=J_*$. Equivariance makes the transverse linear and angular momenta zero. Pushforward preserves mass. For~$X_{\rm phys}=e^{\theta L}\eta$,
\begin{equation*}
 e^{-\theta L}\partial_t^2 X_{\rm phys}
 =u_t+2\varpi Lu+\varpi'Q_\eta-\varpi^2\eta_\perp .
\end{equation*}
The inertial velocity gradient is the rotation of~$Du F^{-1}+\varpi L$, so rigid rotation contributes no viscous stress.\endgroup{}

\begingroup\RevisionInk{}At almost every positive time~$u,\eta-\Psi_s\in\mathcal X$. Thus $\mathcal T=J(\sigma(Du F^{-1})-P(\bar R/J)\mathrm{Id})F^{-\top}\in H^1(B)\cap C(\overline B)$ by~\eqref{loc:anisotropic}. Compactly supported tests give $\operatorname{div}\mathcal T=\bar R[u_t+O_\eta u+(\nabla V_\rho)\circ\eta-\varpi^2\eta_\perp]$. Integrating by parts against arbitrary fields in~$V$ and using the surjectivity of the trace map, we obtain~$\mathcal Tn_a=0$ in~$H^{-1/2}$ and hence pointwise. The pressure vanishes separately, and~$JF^{-\top}n_a$ is the physical area vector.\endgroup{}
\end{proof}

\subsubsection{Removal of the azimuthal phase}\label{axis:section}

Particles on different circles can rotate through different angles. To separate this motion from the meridional displacement we divide the transverse component of the map by the complex transverse coordinate. This quotient has a natural Sobolev norm in five dimensions, which also controls its behavior at the poles. As in the definition of the data, we denote the velocity~$u$ of Lemma~\ref{loc:entry} by~$v$ in the rotating frame. For reflection~$S$ across a meridian plane the meridional projection on equivariant fields is~$P_m b=(b+Sb\circ S)/2$. We use the Euclidean norm on gradient matrices.

\begin{proposition}\label{axis:reduction}
Consider an equivariant strong solution of~\eqref{loc:path} on~$[0,T]$ with bi-Lipschitz material map~$\eta$. In the frame rotating through~$\int_0^t\varpi(\tau)\,d\tau$, set~$v=\eta_t$ and~$w=v\circ\eta^{-1}$. There exist a meridional bi-Lipschitz map~$\chi$ with~$\chi_\#dm=\eta_\#dm$ and a three-component velocity~$W$ satisfying
\begin{equation*}
 \chi_t=P_m W\,,\qquad W=w\circ\chi\,,\qquad
 \|\nabla P_m W\|_\infty\le\|\nabla W\|_\infty\,.
\end{equation*}
For sufficiently small initial data near the fixed meridional map~$\Psi_s$,
\begin{equation}\label{axis:initial}
 \|\chi(0)-\Psi_s\|_{\mathcal X}+\|W(0)\|_{\mathcal Y}
 \le C_s\big(\|\eta(0)-\Psi_s\|_{\mathcal X}+\|v(0)\|_{\mathcal Y}\big)\,.
\end{equation}
The transformation preserves the regularity
\begin{equation*}
 \chi-\Psi_s\in C_t\mathcal X\cap H^1_t\mathcal X\,,\qquad
 W\in C_t\mathcal Y\cap L^2_t\mathcal X\,,\qquad W_t\in L^2_tH\,.
\end{equation*}
The bounds on the given interval may depend on the norms of the original map and the Lipschitz bound for its inverse.
\end{proposition}

\begin{proof}
Identify the transverse plane with~$\mathbb C$ and write~$b_+=b_1+i b_2$ for the transverse component of a vector~$b$. By equivariance we can write~$\eta_+=a_+q$ and~$v_+=a_+\mathfrak h$, where the complex functions~$q$ and~$\mathfrak h$ depend only on~$(t,|a_+|,a_3)$ off the axis. For smooth equivariant fields both numerators are odd functions of the signed radius on each transverse line. Dividing by the signed radius gives smooth even functions, hence smooth functions of~$(|a_+|^2,a_3)$. At a fixed time we use the same letter for~$q$ and its~$O(4)$-invariant lift~$q(|X|,z)$ to the ball of radius~$R_*$ in~$\mathbb R^4\times\mathbb R$.

\smallskip\noindent
\emph{Step 1. Comparison of the norms.}
On a sphere of radius~$s>0$, let~$\vartheta$ denote the colatitude and~$\phi$ the azimuth. For~$Aq=\sin\vartheta\,e^{i\phi}q(\vartheta)$,
\begin{equation}\label{axis:intertwine}
 -\Delta_{S^2}Aq=A(-\Delta_{S^4}+2)q\,,\qquad
 \|Aq\|_{L^2(S^2)}^2=\pi^{-1}\|q\|_{L^2(S^4)}^2\,.
\end{equation}
\begingroup\RevisionInk{}Indeed, the spherical Laplacian gives~$-\Delta_{S^2}Aq=A(-q''-3\cot\vartheta\,q'+2q)$ and the respective densities are~$2\pi\sin^3\vartheta$ and~$2\pi^2\sin^3\vartheta$. Since each rotation is skew-adjoint and commutes with the spherical Laplacian, the sum of the squared norms over all ordered products of~$j$ rotations equals the quadratic form of~$(-\Delta_S)^j$. The constant matrices acting on vector components contribute only terms of lower differential order.

On~$s\ge s_0>0$, we also apply~\eqref{axis:intertwine} to the radial derivatives of~$q$. The factor~$s$ in~$a_+q=sAq$ accounts for the change from~$s^2ds$ to~$s^4ds$ and produces only lower orders under differentiation. This compares~$H^2$ and all the conormal norms in~\eqref{eq:data}, using~$(R_*-s)\partial_s$ and the equivalent weight~$d^{m-1}$ in~$\mathcal Y$.\endgroup{}

\begingroup\RevisionInk{}For smooth fields with a radial cutoff near the center, the cross derivatives give~$\Delta_3(a_+q)=a_+\Delta_5q$ and~\eqref{axis:intertwine} gives~$\|a_+q\|_2^2=\pi^{-1}\|q\|_2^2$ on the respective balls. Applying~$(1-\Delta)^2$ or pairing~$(1-\Delta)^3$ with the original field gives equivalence in~$H^4$ or~$H^3$, respectively. By equivariant approximation (Lemma~\ref{loc:entry}, Step~6),
\begin{equation*}
 \|a_+q\|_{\mathcal X}\asymp\|q\|_{X_5},\qquad \|a_+q\|_{\mathcal Y}\asymp\|q\|_{Y_5}.
\end{equation*}
Here~$X_5,Y_5$ are the scalar versions of~\eqref{eq:data} on~$B^5_{R_*}$ with interior norms~$H^4,H^3$, all five-dimensional rotations and~$(R_*-s)\partial_s$ in the collar, and weight~$(R_*-s)^{m-1}$ for the mass terms.\endgroup{}

\smallskip\noindent
\emph{Step 2. Products in the lifted spaces.}
Let~$f_j$ be an ordered conormal derivative of~$f$ of length~$j\le3$. On the collar~$s_0\le s\le R_*$ the one-dimensional trace inequality in~$s$ gives
\begin{equation}\label{axis:mixed}
 \|f_j\|_{L^\infty_sH^{3-j}(S^4)}
 +\|\partial_s f_j\|_{L^2_sH^{3-j}(S^4)}
 +\|f_j\|_{L^2_sH^{4-j}(S^4)}\le C\|f\|_{X_5}\,.
\end{equation}
The last two terms use the ordinary derivative in the~$H^1$ norm after at most three conormal derivatives. In particular, $f\in H^1_s H^3(S^4)\subset C_s C(S^4)$, so~$f$ is continuous up to the poles. To estimate products in~$H^2$, we need~$\nabla f\in L^4$. The tangential gradient satisfies this bound by~\eqref{axis:mixed}. For the radial derivative we use
\begin{equation*}
 \|\partial_s f\|_4^4\le C\|\partial_s f\|_{L^\infty_sL^2}^2
                         \|\partial_s f\|_{L^2_sL^\infty}^2
 \le C\|f\|_{X_5}^4\,,
\end{equation*}
by the ordinary~$H^2$ estimate and~\eqref{axis:mixed} at~$j=0$.

\begingroup\RevisionInk{}In each term of the chain rule containing a radial derivative, we estimate the factor carrying that derivative in~$L^2_s$ and all other factors in~$L^\infty_s$. When three conormal derivatives are distributed among the factors as~$3,2+1,1+1+1$, we use~\eqref{axis:mixed} with angular exponents~$2$, $(4,4)$, and~$(6,6,6)$, respectively. Factors without conormal derivatives have angular regularity~$H^3$ even after one radial derivative. When the final derivative is tangential, we estimate a factor of highest order in~$L^2_s$ to gain one angular derivative. For orders~$4$, $3+1$, $2+2$, and~$2+1+1$, we use the same angular exponents as above for the corresponding number of factors. For~$1+1+1+1$ we use~$\infty,6,6,6$. This uses~$H^1(S^4)\subset L^4$ and~$H^2(S^4)\subset L^p$ for finite~$p$. We integrate the differential of the composition operator along line segments and apply these product bounds. It follows that composition with a smooth function is locally Lipschitz on~$X_5$ and satisfies the chain rule along~$H^1_t X_5$ paths.\endgroup{}

For~$M\in X_5$ and~$h_1\in Y_5$ we have
\begin{equation}\label{axis:multiplier}
 \|Mh_1\|_{Y_5}\le C\|M\|_{X_5}\|h_1\|_{Y_5}\,.
\end{equation}
For the~$H^1$ part, pair~$\partial_s M\in L^2_sL^\infty$ with~$h_1\in L^\infty_sL^2$, and~$\nabla_S M\in L^\infty_sH^2$ with~$h_1\in L^2_s H^1$ using angular~$L^4$ for both. In the weighted terms put~$i$ derivatives on~$M$ and~$j$ on~$h_1$, $i+j\le3$. The factors belong to~$L^\infty_s H^{3-i}$ and~$L^2(d^{m-1}ds;H^{3-j})$. If one order is zero, use angular~$L^\infty$ for that factor and~$L^2$ for the other. If both are positive, use~$L^4$ for each. On compact interior subsets, including the center, all the above product and composition estimates follow instead from~$H^4\cdot H^k\subset H^k$ for~$k=3,4$ in five dimensions.

\smallskip\noindent
\emph{Step 3. The meridional map and the residual velocity.}
Applying the bi-Lipschitz bounds for~$\eta$ to~$a$ and its rotation through~$\pi$ about the axis gives~$c|a_+|\le|\eta_+|\le C|a_+|$. Thus~$c\le|q|\le C$. Define
\begin{equation*}
 \chi_+=a_+|q|\,,\qquad W_+=a_+\frac{\overline q}{|q|}\mathfrak h\,,\qquad
 \chi_3=\eta_3\,,\qquad W_3=v_3\,.
\end{equation*}
\begingroup\RevisionInk{}Extend~$|q|$ and~$\overline q/|q|$ smoothly from the annulus to the plane. Steps~1 and~2 give~$\chi\in H^1_t\mathcal X$ and~$W\in C_t\mathcal Y\cap L^2_t\mathcal X$. Since~$(\Psi_s)_+=a_+q_s$ with~$q_s>0$, local Lipschitz continuity at~$q_s$ and~\eqref{axis:multiplier} give~\eqref{axis:initial} directly. Also~$q_t=\mathfrak h$, so the phase multiplier has time derivative bounded by~$C|\mathfrak h|$. Hence
\begin{equation*}
 \|W_t\|_{L^2_tH}\le C\big(\|v_t\|_{L^2_tH}
       +\|\mathfrak h\|_{L^2_tL^\infty}\|v\|_{L^\infty_tH}\big)<\infty
\end{equation*}
by~$v\in L^2_t\mathcal X$ and~$X_5\subset L^\infty$.\endgroup{}

Let~$S_t$ multiply~$a_+$ by~$q/|q|$ and leave~$a_3$ fixed. On each circle~$|a_+|=r>0$ it sends~$\phi$ to~$\phi+\arg q(t,r,a_3)$ modulo~$2\pi$. Thus~$S_t$ and its inverse preserve~$da=r\,dr\,d\phi\,da_3$ and the axisymmetric measure~$dm$. Equivariance gives
\begin{equation}\label{axis:phase}
 \eta=\chi\circ S_t\,,\qquad v=W\circ S_t\,,\qquad
 \chi_\#dm=\eta_\#dm\,,\qquad W=w\circ\chi\,.
\end{equation}
\begingroup\RevisionInk{}Off the axis, for~$r_a=|a_+|$, $\phi_a=\arg a_+$ and similarly for~$b$, we have
\begin{equation*}
 |\chi(a)-\chi(b)|^2=\inf_\psi|\eta(a)-\eta(e^{\psi L}b)|^2
    +2|\eta_+(a)||\eta_+(b)|(1-\cos(\phi_a-\phi_b)).
\end{equation*}
By the bi-Lipschitz bounds for~$\eta$, the infimum is comparable to~$(r_a-r_b)^2+|a_3-b_3|^2$. The half-turn estimate makes the second term comparable to~$2r_ar_b(1-\cos(\phi_a-\phi_b))$. Thus~$\chi$ and~$S_t=\chi^{-1}\circ\eta$ are bi-Lipschitz up to the axis. The triangular derivative gives~$\det DS_t=1$ almost everywhere. By~\eqref{axis:phase}, $I_\eta=\|\chi_\perp\|_H^2$ and~$(v,L\eta)_H,(v,\eta_\perp)_H$ equal~$(W,L\chi)_H,(W,\chi_\perp)_H$ respectively.\endgroup{}

Differentiating~$|q|$ gives~$\chi_t=P_m W$. The gradient estimate follows from~$2D(P_m W)(a)=DW(a)+S DW(Sa)S$ and orthogonality of~$S$. Finally,
\begin{equation}\label{axis:phase-rate}
 \partial_t\frac{q}{|q|}=i\Omega_\chi\frac{q}{|q|}\,,\qquad
 \Omega_\chi=\frac{\operatorname{Im}(\overline q\,\mathfrak h)}{|q|^2}\,,\qquad
 v_t=(W_t+\Omega_\chi LW)\circ S_t\,.
\end{equation}
The time regularity of~$q$ and~$W$ allows us to differentiate the transverse formula in~\eqref{axis:phase} on each circle for almost every time, giving the last identity. Both terms lie in~$L^2_tH$ since~$\Omega_\chi\in L^2_tL^\infty$.
\end{proof}

\paragraph{Equations in meridional coordinates.}
Write~$F=D\chi$, $J=\det F$, $I=\int_B|\chi_\perp|^2\,dm$, $E=DW F^{-1}$, and
\begin{equation*}
 \Theta_\chi=\big(h(\rho)+V_\rho-\tfrac12\varpi^2|y_\perp|^2\big)\circ\chi\,.
\end{equation*}
For a matrix field~$A$ we set~$(\operatorname{Div}A)_i=\sum_j\partial_{a_j}A_{ij}$. The azimuthal part of the velocity is~$W_\tau=\Omega_\chi L\chi$. In these variables the momentum equation with natural traction and the mass identity are
\begin{equation}\label{loc:actual}
 \begin{cases}
  \bar R\big(W_t+2\varpi LW+\varpi'L\chi+\Omega_\chi LW\big)
  =\operatorname{Div}\big(J\sigma(E)F^{-\top}\big)-\bar R F^{-\top}D\Theta_\chi\,,\\
  \chi_t=P_m W\,,\qquad \rho\circ\chi=\bar R/J\,,\\
  \varpi'=-2\varpi I^{-1}(\chi_\perp,P_m W)_H\,.
 \end{cases}
\end{equation}
\begingroup\RevisionInk{}At almost every time test~\eqref{loc:path} by~$b\circ S_t$, $b\in V$. By~\eqref{axis:phase} and~\eqref{axis:phase-rate} the acceleration pairs with~$b$ as~$W_t+\Omega_\chi LW$. Since~$\det DS_t=1$ and $D(b\circ S_t)(D\eta)^{-1}=(Db F^{-1})\circ S_t$ also for~$b=W$, both stresses transform by substitution. Now~$h(\rho)\circ\chi=H_s(J_s/J)^{\gamma-1}\in H^1$. Piola's identity and~$P'=\rho h'$ give
\begin{equation*}
 \operatorname{Div}\big(J(P(\rho)\circ\chi)F^{-\top}\big)
 =\bar R F^{-\top}D(h(\rho)\circ\chi).
\end{equation*}
The chain rule for the other potentials proves~\eqref{loc:actual}. The transformed stress belongs to~$H^1(B)\cap C(\overline B)$ since~$W,\chi\in\mathcal X$ and~$\chi$ is bi-Lipschitz. The trace argument in Step~7 of Lemma~\ref{loc:entry} therefore gives~$J\sigma(E)F^{-\top}n_a=0$ on~$\partial B$. Whenever~$v\in\mathcal X$, the scalar lift gives a continuous extension of the angular speed~$\varpi+\Omega_\chi$ to the axis. At the initial time we need only the velocity in~$\mathcal Y$, without a prescribed angular speed at the poles.\endgroup{}

\subsubsection{Continuation at a finite endpoint}
\begin{proposition}\label{loc:restart}
There exists~$\varepsilon_{\rm cont}>0$ such that a strong solution on~$[0,T_*)$, $T_*<\infty$, extends beyond~$T_*$ in its original particle labels provided
\begin{equation*}
 \sup_{t<T_*}\|\chi(t)-\Psi_s\|_{C^1}\le\varepsilon_{\rm cont}\,,\qquad
 \int_0^{T_*}\|\nabla_y w(t)\|_{L^\infty(\Omega(t))}^2\,dt<\infty\,.
\end{equation*}
Here~$w$ is the physical residual velocity in the rotating frame.
\end{proposition}

\begin{proof}
We first prove continuation when the full map~$\eta$ stays strictly inside the neighborhood of Lemma~\ref{loc:entry}. We then obtain this property near~$T_*$ by changing the initial labels once.

\smallskip\noindent
\emph{Step 1. Bounds for the full map.}
\begingroup\RevisionInk{}Suppose~$\eta$ stays in a smaller~$C^1$ neighborhood on~$[t_1,T_*)$. As in Lemma~\ref{loc:entry} write~$u=\eta_t$. Set~$G=\|Du\|_\infty$ and~$\mathcal M=\|\eta-\Psi_s\|_{\mathcal X}^2$. Then~$G\in L^1\cap L^2$ since~$Du=((\nabla_y w)\circ\eta)D\eta$. Testing~\eqref{loc:path} by~$u$ gives $\tfrac12(\|u\|_H^2)'+c\|u\|_V^2\le C(1+\|u\|_H^2)$ by coercivity and~\eqref{loc:form-derivatives}. Thus~$u\in L^\infty_tH\cap L^2_tV$. Repeat Step~2 of that lemma with~$v=u$. Here~$\|X_t\|_V\le C(\|u\|_V+G)$ and the Gronwall factor for~$u+X$ is at most~$\exp(C\int_{t_1}^{T_*}(1+G)\,dt)$. Hence
\begin{equation*}
 \sup_{t_1\le t<T_*}\|u(t)\|_V^2+\int_{t_1}^{T_*}\|u_t\|_H^2\,dt<\infty.
\end{equation*}\endgroup{}

\begingroup\RevisionInk{}Since the conormal derivatives in the rank-one term act only on~$Q_\eta$, its contribution to~\eqref{loc:words} is bounded by~$C\|u\|_H(1+\sqrt{\mathcal M})\sqrt{K_3}\le CK_3+C\mathcal M\|u\|_H^2$. All other constants there and in~\eqref{loc:ordinary} are uniform in the chosen~$C^1$ range by~\eqref{loc:ordered-products}. Add~$\epsilon\mathcal M'\le\epsilon(\mathcal M+D_3+\|u\|_{H^2}^2)$ to~\eqref{loc:words} and apply~\eqref{loc:ordinary}. For~$0<\epsilon<c/2$ and~$\mathcal B=\widehat K_3+\epsilon\mathcal M$ this gives
\begin{equation*}
 \mathcal B'+\tfrac c2D_3\le C_\epsilon(1+G^2+\|u\|_H^2)\mathcal B+
 C(\|u_t\|_H^2+\|u\|_V^2).
\end{equation*}
The coefficient and source are integrable up to~$T_*$. Gronwall's inequality and the preceding~$V$ bound give a uniform bound for~$\|\eta-\Psi_s\|_{\mathcal X}+\|u\|_{\mathcal Y}$. Lemma~\ref{loc:entry} therefore gives a common lifespan for solutions starting at any time in~$[t_1,T_*)$. Starting sufficiently close to~$T_*$ extends the solution past~$T_*$ by uniqueness on the overlap.\endgroup{}

\smallskip\noindent
\emph{Step 2. A fixed change of labels.}
\begingroup\RevisionInk{}The images of segments under~$\chi$ have length at most~$2R_*\|D\chi\|_\infty$. Averaging~$w(y)-w(y')$ against~$\rho(y')\,dy'/M$ and using zero residual momentum gives~$\|w\|_\infty\le C_s\|\nabla_y w\|_\infty$. Thus both norms have arbitrarily small integrals on~$[t_1,T_*)$ for~$t_1$ sufficiently late.

At this fixed~$t_1$, approximate~$\eta(t_1)$ in~$\mathcal X$ by smooth equivariant maps as in Step~6 of Lemma~\ref{loc:entry}. Their lifted quotients~$q_j$ converge to~$q$ in~$X_5$ and uniformly, with~$|q|\ge c>0$. By Steps~1--2 of Proposition~\ref{axis:reduction}, the smooth circle rotations with multipliers~$\overline q_j/|q_j|$ converge to~$S_{t_1}^{-1}$ in~$\mathcal X$, hence in~$C^1$ by~\eqref{loc:anisotropic}.

Let~$\delta$ be the neighborhood radius in Lemma~\ref{loc:entry} and take~$\varepsilon_{\rm cont}<\delta/4$. Since~$\eta(t_1)\circ S_{t_1}^{-1}=\chi(t_1)$ by~\eqref{axis:phase}, choose one such smooth rotation~$S$ with~$\|\eta(t_1)\circ S-\Psi_s\|_{C^1}<\delta/2$. Both~$S$ and~$S^{-1}$ preserve~$|a|$, $a_3$, $da$ and~$dm$. They push forward each conormal field to a smooth tangent field, a smooth combination of the generators since its normal coefficient is divisible by~$d$. Iteration and the Sobolev chain rule give bounded composition on~$\mathcal X$ and~$\mathcal Y$.\endgroup{}

\begingroup\RevisionInk{}Set~$(\widetilde\eta,\widetilde u)=(\eta,u)\circ S$. The change of variables used for~\eqref{loc:actual}, now with the fixed test~$b\circ S^{-1}$, preserves~\eqref{loc:path} and all moments. Since~$S$ is independent of time, the change of labels commutes with time differentiation. Applying Gronwall's inequality to~$\partial_t\widetilde\eta=w\circ\widetilde\eta$ and its spatial derivative gives
\begin{equation*}
 \|\widetilde\eta(t)-\widetilde\eta(t_1)\|_{C^1}
 \le \int_{t_1}^t\|w\|_\infty\,ds+
 \|D\widetilde\eta(t_1)\|_\infty
 \left(\exp\left(\int_{t_1}^t\|\nabla_yw\|_\infty\,ds\right)-1\right).
\end{equation*}
The initial derivative is bounded in terms of~$\Psi_s,\delta$, so the right side is less than~$\delta/4$ for~$t_1$ sufficiently late. Step~1 now extends the relabeled solution past~$T_*$. Composition with~$S^{-1}$ gives the unique extension in the original labels. The higher Sobolev bounds may depend on~$T_*$ and~$S$.\endgroup{}
\end{proof}

\begin{corollary}[A lower bound for the lifespan]\label{loc:logtime}
There exist constants~$c_0,c_1>0$ depending only on the reference star such that every admissible datum with~$0<e<c_0$ generates a strong solution at least up to time~$c_1\log(c_0/e)$. In particular, the solution exists on any prescribed finite interval if~$e$ is sufficiently small depending on that interval.
\end{corollary}
\begin{proof}
\begingroup\RevisionInk{}Let~$b$ be strictly below the smallness threshold in Lemma~\ref{loc:entry}, with common lifespan~$\tau$. Since~$\|\eta(t)-\eta_0\|_{\mathcal X}^2\le\tau\int_0^\tau\|u\|_{\mathcal X}^2\,dt$ for~$t\le\tau$, \eqref{loc:small} bounds the squared data norm by~$Ae$ throughout this interval for some fixed~$A>1$. Autonomy and conservation of the moments allow a restart at each~$j\tau$ with~$A^j e\le b$. Taking~$j=\lfloor\log(b/e)/\log A\rfloor$ proves the claim with~$c_0=b$ and~$c_1=\tau/\log A$.\endgroup{}
\end{proof}

\paragraph{Initial bounds for the geometry.}
For the last term in~\eqref{eq:geometryfront}, set~$f=\partial_d[(Dx)n_a]$ in the collar. Then
\begin{equation*}
 \|f\|_{L^2_dL^2_\omega}+\|df\|_{L^2_dH^2_\omega}\le C\|x\|_{\mathcal X}\,.
\end{equation*}
The~$H^2$ norm of~$x$ controls the first term. To bound the second, we commute two angular derivatives and~$d\partial_d$ through an ordinary derivative. Differentiating the smooth frame produces terms with fewer derivatives of~$x$. On each sphere, splitting frequencies at~$N\ge1$ gives~$\|f(d)\|_\infty\le C(N\|f(d)\|_2+N^{-1}\|f(d)\|_{H^2})$ by the two-dimensional Bernstein inequality and geometric summation. At depths where~$\|f(d)\|_2>0$, take~$N$ comparable to~$(\|f(d)\|_{H^2}/\|f(d)\|_2)^{1/2}$. Squaring, multiplying by~$d$, and applying Cauchy--Schwarz in depth, we obtain
\begin{equation}\label{loc:normal-column}
 \|\sqrt d\,f\|_{L^2_dL^\infty_\omega}^2
 \le C\int d\,\|f(d)\|_2\|f(d)\|_{H^2}\,dd
 \le C\|f\|_{L^2_dL^2_\omega}\|df\|_{L^2_dH^2_\omega}
 \le C\|x\|_{\mathcal X}^2\,.
\end{equation}
\begingroup\RevisionInk{}Applying~\eqref{loc:normal-column} to time differences gives continuity for~$x\in C_t\mathcal X$. On~$[0,\tau]$, integration of~$\eta_t=v$ and~\eqref{loc:small} give~$\|\eta-\Psi_s\|_{C_t\mathcal X}+\|v\|_{L^2_t\mathcal X}\le C_s\sqrt e$. The product and composition bounds of Proposition~\ref{axis:reduction} give the same estimate for~$x,W$. Hence~\eqref{loc:normal-column} and~\eqref{loc:anisotropic} give~$G_\tau+M_\tau\le C_s e$.\endgroup{}

\begin{lemma}[Angular derivatives and the surface trace]\label{round:boundarytrace}
Every~$v$ on~$B$ with~$E_3(v)<\infty$ satisfies
\begin{equation*}
 \|v|_{\partial B}\|_{H^{7/2}(\partial B)}\le C E_3(v)\,.
\end{equation*}
\end{lemma}
\begin{proof}
\begingroup\RevisionInk{}The bounded trace map~$H^1(B)\to H^{1/2}(\partial B)$ commutes with simultaneous rotations of the spatial variables and vector components. Taking successive difference quotients shows that the trace commutes with~$\mathcal R_I$ in distributions for~$|I|\le3$. In each chart the tangential derivatives are smooth combinations of rotations and zeroth order matrices. Since smooth multipliers preserve~$H^{1/2}$,
\begin{equation*}
 \|\operatorname{Tr}v\|_{H^{7/2}}^2
 \le C\sum_{|I|\le3}\|\operatorname{Tr}(\mathcal R_I v)\|_{H^{1/2}}^2
 \le C E_3(v)^2.
\end{equation*}\endgroup{}
\end{proof}
\section{Constrained energy and decay on the interval of existence}\label{round:energy}

The fluid and the equilibrium star may have different supports. We first compare their energies on a fixed region containing both stars. Testing the momentum equation against the Riesz representative of the variational force gives a dissipation term equal to the squared dual norm of that force. Interpolation in the normal direction determines the time scale of decay. To obtain the Eulerian bounds in Appendix~\ref{app:rates}, we estimate the material acceleration in the mass norm and derive a damping equation for the gradient of the chemical potential at each material depth.

\begin{theorem}[Material evolution and conditional decay]\label{thm:main}
Fix a reference star satisfying~\eqref{eq:gapfront}. There exist~$b,c,\tau,k_0>0$ depending only on the fixed reference star, its chart, the gap constant, and the viscosity coefficients such that admissible data~\eqref{eq:data} with~$e<b$ generate a unique strong solution on~$[0,\tau]$ with~$G_\tau+M_\tau\le C_s e$. If~$e=0$, the solution is the global rigid rotation. If~$0<e<b$, the maximal time of existence satisfies~$T_{\max}\ge c\log(b/e)$.

Let~$e>0$ and let~$[0,T]$ be any interval of strong existence such that~$e+G_T\le k^2\le k_0^2$. Set
\begin{equation*}
 p=1+\frac1m\,,\qquad t_0=(k^2/e)^{1/p}\,,\qquad E_*(t)=e(1+t/t_0)^{-p}\,.
\end{equation*}
Write~$F_{\rm pot}=\mathcal P[\rho]-\mathcal P[s]$ and let~$G_\chi$ be the first variation of~\eqref{eq:potentialfront} with material mass fixed. The modified energy~$Y$ defined in Sect.~\ref{round:system} satisfies~$Y\asymp F_{\rm pot}+\tfrac12\|W\|_{L^2(dm)}^2$ and, for~$0\le t\le T$,
\begin{align}
 Y(t)+\int_t^T\!\left(\|W\|_{H^1}^2+\|G_\chi\|_{(H^1_{\rm ax})'}^2\right)ds
 &\le C_s E_*(t)\,,\notag\\
 \int_t^T\|W\|_{H^1}\,ds
 &\le C_s\sqrt{e t_0}\,(1+t/t_0)^{-1/(2m)}\,.\label{eq:main-rate}
\end{align}
Moreover, $M_T\le C_s(e+k^2)$, and all Eulerian estimates in the first part of Appendix~\ref{app:rates} hold on~$[0,T]$ in the time ranges stated there. The constants are independent of~$T$, $e$, and~$k$.
\end{theorem}

The material limits in the second part of Appendix~\ref{app:rates} concern the global solution of Theorem~\ref{thm:globalclosure}. In Corollary~\ref{r4:maps} we estimate~$\chi(t')-\chi(t)$ and~$\eta(t')-\eta(t)$ on finite solution intervals with~$e+G_T\le Me$, for fixed~$M\ge1$ and sufficiently small~$Me$.
\subsection{The constrained energy on a moving support}\label{sec:wet-energy}

The density difference may extend outside the reference star. Even its restriction to~$\Omega_s$ need not belong to~$X_s$. For example, take~$\chi=(1+\epsilon)\Psi_s$ with fixed small~$\epsilon>0$. The reference surface is strictly star-shaped since~$\Psi_s$ is close to the identity in~$C^1$. Thus~$\rho$ is positive along~$\Gamma_s$, whereas~$h'(s)\asymp\delta_s^{2-m}$ on the inner side. For~$m\ge3$ this weight is not integrable across the surface. We use the signed square root of the relative internal energy to compare the two densities across the vacuum boundary.

Extend both densities by zero. Set~$R(y)=|y_\perp|^2$ and~$\Omega=\chi(B)$. With~$\mathcal P$ as in~\eqref{eq:potentialfront}, define
\begin{align*}
 F_{\rm pot}&=\mathcal P[\rho]-\mathcal P[s]\,,&
 D_s&=\int_{\mathbb R^3}\!\big[H_0(\rho)-H_0(s)-h(s)(\rho-s)\big]\,dy\,,\\
 \Phi&=V_\rho-\tfrac12\varpi^2R\,,&
 \Phi_*&=\Phi_s=V_s-\tfrac12\omega_*^2R\,.
\end{align*}
Choose a smooth axisymmetric function~$\zeta$ of integral one supported in a compact subset of~$B$ where~$\bar R$ is positive. We use the material chemical potential from~\eqref{loc:actual} and subtract its mean against~$\zeta$. Thus
\begin{equation}\label{eq:chemical-center}
 \begin{aligned}
 \Theta_\chi&=(h(\rho)+\Phi)\circ\chi\,,\qquad c=\int_B\zeta\Theta_\chi\,da\,,\qquad U=\Theta_\chi-c\,,\\
 W_c&=\int_{\Omega}\rho^{2-\gamma}|U\circ\chi^{-1}|^2\,dy\,.
 \end{aligned}
\end{equation}

\begin{proposition}[Comparison with the chemical potential]\label{prop:chemical}
Assume~\eqref{eq:gapfront}. There is a~$C^1$ neighborhood of~$\Psi_s$ such that every axisymmetric map~$\chi$ in this neighborhood preserving the mass and the center satisfies
\begin{equation}\label{eq:wet-comparison}
 c_1D_s\le F_{\rm pot}\le C_1W_c\le C_2D_s\,,\qquad
 \|\rho-s\|_2^2\le C_1D_s\,.
\end{equation}
The positive constants are uniform in this neighborhood.
\end{proposition}

\begin{proof}
\begingroup\RevisionInk{}Let~$Q$ be the union of~$\overline\Omega_s$ and a thin axisymmetric tubular neighborhood of~$\Gamma_s$. By~\eqref{eq:hydrostatic} and physical vacuum, the outward reference normal derivative of~$\Phi_*$ has a uniform positive lower bound in a two-sided tube. For~$\chi$ close in~$C^1$, $\overline\Omega\subset Q$ and the moving surface is a normal graph there. By bi-Lipschitz control and~$\rho\circ\chi=(s\circ\Psi_s)J_s/J$, $\rho$ is comparable to~$\operatorname{dist}(\cdot,\partial\Omega)^{m-1}$ in its inner collar. The vacuum bounds on the symmetric difference and uniform continuity of~$s$ on the common support give~$\|\rho-s\|_\infty\to0$. Thus~$I[\rho]\to I_s$, $\Phi\to\Phi_*$ in~$C^1(Q)$ by local integrability of~$|y|^{-1},|y|^{-2}$, and~$c\to c_*$.\endgroup{}

\smallskip\noindent
\emph{Step 1. The spectral gap and the two moments.}
We work on the real space~$L^2_{\rm ax}(Q,dy)$ and denote its inner product by~$(\cdot,\cdot)$. Set~$\psi=(K\gamma)^{-1/2}s^{(2-\gamma)/2}$, so that~$w_s=\psi^2$ equals~$1/h'(s)$ in~$\Omega_s$ and zero outside. Define
\begin{equation*}
 \mathfrak m(g)=\left(\int_Q g\,dy,\int_Q y_3g\,dy\right)\,,\qquad
 \mathcal T g=V_g+\frac{J_*^2}{I_s^3}R\int_Q Rg\,dy\,.
\end{equation*}
The operator~$\mathcal T$ is symmetric and maps~$L^2(Q)$ into~$L^\infty(Q)$ since~$\sup_{y\in Q}\int_Q|y-y'|^{-2}\,dy'<\infty$. For real axisymmetric~$q,v\in L^2(Q)$ with~$\mathfrak m(q)=0$, we claim that
\begin{equation}\label{eq:chemical-moments}
 c_0(\|v\|_2^2+\|q\|_2^2)
 \le \|v\|_2^2+(q,\mathcal T q)+C\|q-\psi v\|_2^2\,.
\end{equation}
\begingroup\RevisionInk{}Set~$r=q-\psi v$ and project~$v$ onto~$\{\psi,y_3\psi\}^\perp$, obtaining~$v_c$. Since~$\psi$ and~$y_3\psi$ are linearly independent, their Gram matrix is invertible. Using~$\mathfrak m(\psi v)=-\mathfrak m(r)$ to bound the projection coefficients, we obtain~$\|v-v_c\|_2+\|q-\psi v_c\|_2\le C\|r\|_2$. Since~$h'(s)\psi^2=1$ in~$\Omega_s$, $p_c=\psi v_c$ belongs to~$X_c$. By~\eqref{eq:gapfront} on the centered space of Proposition~\ref{r4:strict-secular},
\begin{equation*}
 \|v\|_2^2+(p_c,\mathcal T p_c)
 =\|v-v_c\|_2^2+\|v_c\|_{L^2(Q\setminus\Omega_s)}^2+\mathcal Q(p_c)
 \ge\min(1,c_s)\|v\|_2^2 .
\end{equation*}
The bound for~$\|q-p_c\|_2$ and the boundedness of~$\mathcal T$ give~$|(q,\mathcal Tq)-(p_c,\mathcal T p_c)|\le C\|r\|_2(\|v\|_2+\|r\|_2)$. Young's inequality and~$\|q\|_2\le C\|v\|_2+\|r\|_2$ give~\eqref{eq:chemical-moments}.\endgroup{}

\smallskip\noindent
\emph{Step 2. The lower bound on the moving support.}
\begingroup\RevisionInk{}Let~$q=\rho-s$, $I=I[\rho]$ and~$\delta I=\int_Q Rq\,dy=I-I_s$. The mass and center constraints give~$\mathfrak m(q)=0$, as in Lemma~\ref{loc:entry}. We expand the symmetric Newtonian form and use~$I^{-1}=I_s^{-1}-\delta I/I_s^2+(\delta I)^2/(I_s^2 I)$. After subtracting~$c_*\int q\,dy$, the linear term~$(h(s)+\Phi_*-c_*)q$ vanishes in~$\Omega_s$ by hydrostatic balance. Thus\endgroup{}
\begin{equation}\label{eq:pot-expansion}
 F_{\rm pot}=D_s+\int_{Q\setminus\Omega_s}(\Phi_*-c_*)\rho\,dy
   +\frac12\int qV_q\,dy+\frac{J_*^2(\delta I)^2}{2I_s^2I}\,.
\end{equation}
Write~$E_+$ for the exterior integral in~\eqref{eq:pot-expansion}. It is nonnegative since~$\Phi_*$ increases along the outward normals in the tube. The exact remainder after taking the quadratic part of the inertia is
\begin{equation*}
 2(F_{\rm pot}-E_+)=2D_s+(q,\mathcal Tq)
     -\frac{J_*^2(\delta I)^3}{I_s^3 I}\,.
\end{equation*}
\begingroup\RevisionInk{}For~$a,b\ge0$ set~$D(a,b)=H_0(a)-H_0(b)-h(b)(a-b)$ and~$\beta=(2-\gamma)/2>0$. Let~$\vartheta(b,b)=(K\gamma)^{-1/2}b^\beta$ and for~$a\ne b$ put~$\vartheta(a,b)=|a-b|/\sqrt{2D(a,b)}$. For~$a\ne b$, Taylor's formula gives
\begin{equation*}
 \vartheta(a,b)^{-2}=2K\gamma\int_0^1(1-t)\big(b+t(a-b)\big)^{\gamma-2}\,dt .
\end{equation*}
This integral is finite for distinct endpoints even at vacuum, as~$\gamma>1$. By monotonicity~$\vartheta(a,b)$ lies between the two diagonal values. Thus~$|\vartheta(a,b)-\vartheta(b,b)|\le (K\gamma)^{-1/2}|a-b|^\beta$. On lost and gained layers, respectively, $D(0,b)=Kb^\gamma$ and~$D(a,0)=Ka^\gamma/(\gamma-1)$.\endgroup{}

Set~$v=\operatorname{sgn}(q)\sqrt{2D(\rho,s)}$. Then~$q=\vartheta(\rho,s)v$, $\|v\|_2^2=2D_s$, and~$\vartheta(s,s)=\psi$. Consequently,
\begin{align*}
 \|q-\psi v\|_2^2&\le C\|q\|_\infty^{2\beta}\|v\|_2^2\,,\\
 \frac{J_*^2|\delta I|^3}{I_s^3 I}&\le C\|q\|_\infty\|q\|_2^2\,,
\end{align*}
since~$I\ge I_s/2$ and~$|\delta I|\le C\min(\|q\|_\infty,\|q\|_2)$. Shrink the~$C^1$ neighborhood so that both error coefficients are less than~$c_0/2$ after multiplication by the constants in~\eqref{eq:chemical-moments}. This gives~$F_{\rm pot}\ge E_++(c_0/2)D_s$. Also~$\|q\|_2^2\le C D_s$ since~$\vartheta$ is bounded on the range of the densities.

\smallskip\noindent
\emph{Step 3. The unmatched layers.}
Set~$A=((\gamma-1)/(K\gamma))^{m-1}$ and~$\widetilde\rho=A[c-\Phi]_+^{m-1}$ on~$Q$, and extend~$\widetilde\rho$ by zero. In the fixed tube the derivative of~$\Phi$ along the outward reference normals is at least~$\kappa>0$ by the~$C^1$ convergence. Thus the boundary of~$\{\widetilde\rho>0\}$ near~$\Gamma_s$ is a graph. The compact interior away from this tube remains in the support of both densities.

\begingroup\RevisionInk{}On each reference normal measure signed depth~$y$ inward from the moving surface and put~$b=\Phi|_{y=0}-c$. The coordinate Jacobians are uniformly comparable to one. In the fluid, $h(\rho)+\Phi-c=b+O(y)$ and~$\rho^{2-\gamma}\asymp y^{m-2}$. Integrating where~$0<y<\epsilon|b|$ for fixed small~$\epsilon$ gives
\begin{equation*}
 W_c\ge c'\int_{\partial\Omega}|b|^2\int_0^{\epsilon|b|}y^{m-2}\,dy\,dS
 \ge c''\int_{\partial\Omega}|b|^{m+1}\,dS .
\end{equation*}
Along each reference normal, the distance between~$\partial\Omega$ and the level surface~$\Phi=c$ is at most~$|b|/\kappa$. For fixed~$C'>1/\kappa$, the strip~$|y|\le C'|b|$ lies in the tube if the neighborhood is small. Both enthalpies are~$O(|b|)$ there, so~$|\rho^{\gamma/2}-\widetilde\rho^{\gamma/2}|^2+\rho(\Phi-c)_+=O(|b|^m)$ since~$\rho^{\gamma/2}=A^{\gamma/2}h(\rho)^{m/2}$. Since the strip has thickness~$2C'|b|$, its contribution along each normal is~$O(|b|^{m+1})$.

Outside the strip~$\rho(\Phi-c)_+=0$. On the common fluid side both enthalpies are~$O(y)$, so the mean value theorem for the power~$m/2>1$ gives
\begin{equation*}
 |\rho^{\gamma/2}-\widetilde\rho^{\gamma/2}|^2
 \le C y^{m-2}|h(\rho)+\Phi-c|^2
 \le C\rho^{2-\gamma}|h(\rho)+\Phi-c|^2 .
\end{equation*}
The last bound persists on the compact interior by positivity. Thus\endgroup{}
\begin{equation}\label{eq:chemical-strip}
 \|\rho^{\gamma/2}-\widetilde\rho^{\gamma/2}\|_2^2+
 \int_\Omega\rho(\Phi-c)_+\,dy\le C W_c\,.
\end{equation}
Since~$2/\gamma>1$, the function~$t^{2/\gamma}$ is Lipschitz on the bounded nonnegative range under consideration. Thus~$\|\rho-\widetilde\rho\|_2\le C\sqrt{W_c}$.

\smallskip\noindent
\emph{Step 4. Recovery of the density and the additive constant.}
We use~\eqref{eq:chemical-moments} a second time. For every real axisymmetric~$q\in L^2(Q)$ with~$\mathfrak m(q)=0$ and every real~$z$, we have
\begin{equation}\label{eq:chemical-linear}
 \|q\|_2+|z|\le C\|q-w_s(z-\mathcal Tq)\|_2\,.
\end{equation}
Indeed, take~$v=\psi(z-\mathcal Tq)$ and~$r=q-\psi v$. Since~$\int_Q q\,dy=0$,
\begin{equation*}
 \|v\|_2^2+(q,\mathcal Tq)=-(r,z-\mathcal Tq)\,,\qquad
 |z|\|\psi\|_2\le\|v\|_2+C\|q\|_2\,.
\end{equation*}
The first expression is bounded in absolute value by~$C\|r\|_2(\|v\|_2+\|q\|_2)$. By~\eqref{eq:chemical-moments} and Young's inequality we obtain~\eqref{eq:chemical-linear}.

\begingroup\RevisionInk{}For~$q=\rho-s$, $z=c-c_*$, write~$a_0=|z|+\|q\|_2$. The exact remainder is $\Phi-\Phi_*-\mathcal Tq=-J_*^2(I_s+2I)(\delta I)^2R/(2I_s^3 I^2)$. On~$Q$, $g(t)=A[t]_+^{m-1}$ has value~$s$ and derivative~$w_s$ at~$c_*-\Phi_*$, also outside the star. Its derivative is locally H\"older with exponent~$\theta=\min(1,m-2)>0$. Since~$\|\mathcal Tq\|_\infty\le C\|q\|_2$, Taylor's formula and~\eqref{eq:chemical-linear} give
\begin{equation*}
 a_0\le C\big(\|\rho-\widetilde\rho\|_2+
 \|\widetilde\rho-s-w_s(z-\mathcal Tq)\|_2\big)
 \le C'\big(\|\rho-\widetilde\rho\|_2+a_0^{1+\theta}+a_0^2\big).
\end{equation*}
Since~$\theta>0$, we can absorb the last two terms for sufficiently small~$a_0$. By~\eqref{eq:chemical-strip}, $a_0+\|\Phi-\Phi_*\|_\infty\le C\sqrt{W_c}$. Local Lipschitz continuity of~$[t]_+^{m/2}$ gives~$\|\widetilde\rho^{\gamma/2}-s^{\gamma/2}\|_2\le C\sqrt{W_c}$. For~$a,b\ge0$ the relative internal energy of Step~2 satisfies\endgroup{}
\begin{equation}\label{eq:chemical-scalar}
 D(a,b)\asymp(a^{\gamma/2}-b^{\gamma/2})^2\,,\qquad
 a^{2-\gamma}|h(a)-h(b)|^2\le C D(a,b)\,.
\end{equation}
\begingroup\RevisionInk{}By homogeneity it suffices to consider~$a+b=1$. Dividing both~$(a^{\gamma/2}-b^{\gamma/2})^2$ and~$a^{2-\gamma}|h(a)-h(b)|^2$ by~$D(a,b)$, we obtain ratios with finite positive limits as~$a\to b$ by Taylor's formula. At the endpoints the first ratio stays positive and finite and the second stays bounded. Hence~\eqref{eq:chemical-strip} gives~$D_s\le C W_c$. On~$Q\setminus\Omega_s$ use~$\rho=q$ to obtain
\begin{equation*}
 E_+\le\int_\Omega\rho(\Phi-c)_+\,dy
       +C(|z|+\|\Phi-\Phi_*\|_\infty)\|q\|_2\le C W_c .
\end{equation*}
Since the Newton potential maps~$L^2(Q)$ to~$L^\infty(Q)$ by Step~1 and~$I\ge I_s/2$, the last two terms of~\eqref{eq:pot-expansion} have absolute values at most~$C\|q\|_2^2\le C W_c$. This proves~$F_{\rm pot}\le C W_c$.\endgroup{}

\smallskip\noindent
\emph{Step 5. The reverse inequality.}
\begingroup\RevisionInk{}Both densities are bounded below by a positive constant on~$\chi(\operatorname{supp}\zeta)$. Subtracting~$h(s)+\Phi_*=c_*$ in~\eqref{eq:chemical-center} gives~$|z|\le C(\|q\|_2+\|\Phi-\Phi_*\|_\infty)\le C'\|q\|_2$. By~\eqref{eq:chemical-scalar} and Step~2 the terms~$h(\rho)-h(s)$ and~$\Phi-\Phi_*-z$ in~$U\circ\chi^{-1}$ contribute at most~$CD_s$ to~$W_c$. On~$\Omega$ the remainder~$h(s)+\Phi_*-c_*$ vanishes except on the gained layer. At outward distance~$y$ from~$\Gamma_s$ in a column of thickness~$H_b>0$, $|\Phi_*-c_*|\le Cy$ and~$\rho\asymp(H_b-y)^{m-1}$. Thus
\begin{equation*}
 \int_0^{H_b}\rho^{2-\gamma}|\Phi_*-c_*|^2\,dy
 \le C\int_0^{H_b}(H_b-y)^{m-2}y^2\,dy
 \asymp H_b^{m+1}\asymp\int_0^{H_b}D(\rho,0)\,dy .
\end{equation*}
The uniform Jacobian bounds now give~$W_c\le CD_s$.\endgroup{}
\end{proof}

\subsection{A material test for the variational force}\label{sec:force-test}

For the rest of this section we restrict the spaces of Sect.~\ref{loc:section} to axially equivariant fields. We take~$H=L^2_{\rm ax}(B,dm;\mathbb R^3)$ and~$V=H^1_{\rm ax}(B;\mathbb R^3)$ with the fixed~$H^1$ inner product on~$V$. Write~$F=D\chi$ and~$\bar R=b_sR_0$. For a~$C^1$ material map~$\chi$ take the first variation~$G_\chi$ of~$\mathcal P[\chi_\#dm]$ in~$C^1$ directions. In the variational formula for~$f_\chi$ in Lemma~\ref{loc:entry} the pressure acts on~$Dv$ and the body force acts on~$v$. Both coefficients are bounded, so the functional extends to~$V$. Under~\eqref{eq:lift-geometry} below it has the representation
\begin{equation}\label{eq:force-definition}
 G_\chi[v]=\int_B\bar R F^{-\top}D U\cdot v\,da\,,\qquad
 g=\|G_\chi\|_{V'}\,.
\end{equation}
We justify the pressure integration by parts in the proof of Proposition~\ref{prop:force-test}. Invariance under axial translations gives~$G_\chi[e_z]=0$. For the meridional map~$\chi$ of Proposition~\ref{axis:reduction}, reflection across a meridian plane leaves the variational formula invariant. Thus~$G_\chi[v]=G_\chi[P_m v]$ and the pairing vanishes on all toroidal fields, including differential rotations. In~\eqref{eq:force-definition} this also follows from axisymmetry of~$U\circ\chi^{-1}$. The projection~$P_m$ and subtraction of the axial mass mean are bounded on~$V$. Hence for this map we may compute~$g$, up to a fixed factor, on centered meridional tests.

The geometric hypothesis on a fixed spherical collar and an overlapping interior ball is
\begin{equation}\label{eq:lift-geometry}
 \|F\|_\infty+\|F^{-1}\|_\infty+
 \|D F\|_{L^3(\mathrm{core})}+
 \|\sqrt d\,DF\|_{L^2_dL^\infty_\omega(\mathrm{collar})}\le C_g\,.
\end{equation}
\begingroup\RevisionInk{}Here the collar measure is~$dd\,d\omega$ and its radii are bounded away from zero. For~$B_3=Dx=F-F_s$ and a local unit tangent~$\tau$ constant along rays, commutation of ordinary derivatives gives
\begin{equation}\label{loc:mixed-column}
 \partial_d(B_3\tau)=-D_\tau(B_3 n_a)+|a|^{-1}B_3\tau\,,
\end{equation}
since~$\partial_d=-D_{n_a}$ and~$D_\tau n_a=\tau/|a|$. Commuting three rotations through~$D$ bounds the~$L^2_d H^2_\omega$ norms of the tangential derivatives of~$B_3$ and of the right-hand side of~\eqref{loc:mixed-column} by~$CE_3(x)$. By~$H^2(S^2)\hookrightarrow L^\infty$, the remaining normal column in~\eqref{eq:geometryfront}, and interior Sobolev embedding,
\begin{equation*}
 \|\sqrt d\,DB_3\|_{L^2_dL^\infty_\omega(\mathrm{collar})}
 +\|DB_3\|_{L^6(K_*)}\le C_s G_T^{1/2}.
\end{equation*}
Adding the fixed reference bounds gives~\eqref{eq:lift-geometry} for small~$G_T$.\endgroup{}

\begin{lemma}[A right inverse of divergence on balls]\label{lem:ball-div-third}
Let~$B_r=B_r(x_0)\subset\mathbb R^3$ and let~$L^2_0(B_r)$ consist of functions of mean zero. There exists a linear operator~$\mathcal B_r:L^2_0(B_r)\to H^1_0(B_r;\mathbb R^3)$ such that
\begin{equation*}
 \operatorname{div}\mathcal B_r f=f\,,\qquad
 \|D\mathcal B_r f\|_2+r^{-1}\|\mathcal B_r f\|_2\le C\|f\|_2\,,
\end{equation*}
where~$C$ is absolute. The operator intertwines orthogonal transformations about~$x_0$ on scalars with the corresponding simultaneous transformations of the coordinates and vector components. It also intertwines the corresponding ordered products of infinitesimal generators on their domains.
\end{lemma}
\begin{proof}
\begingroup\RevisionInk{}On the unit ball the Bogovskii estimate gives a solution with~$\|Dv\|_2\le C\|f\|_2$, since the ball is star-shaped with respect to the concentric ball of radius~$1/2$. See~\cite[(1.1)--(1.3) and Theorem~3.2]{Duran} and~\cite[Section~III.3]{Galdi}. Select the unique solution~$\mathcal B f$ orthogonal to the divergence kernel in the Dirichlet inner product. Projection is contractive and uniqueness gives linearity. For~$g\in O(3)$, $v\mapsto g(v\circ g^{-1})$ is unitary and takes divergence to~$(\operatorname{div}v)\circ g^{-1}$. Hence
\begin{equation*}
 g((\mathcal B f)\circ g^{-1})=\mathcal B(f\circ g^{-1}).
\end{equation*}
Since~$\mathcal B$ is bounded from~$L^2_0$ to~$H^1_0$, successive difference quotients along one-parameter subgroups give the corresponding identities for ordered products of generators. Finally~$\mathcal B_r f(x)=r\,\mathcal B[f(x_0+r\,\cdot)]((x-x_0)/r)$ gives both estimates by scaling and Poincar\'e's inequality.\endgroup{}
\end{proof}

\begin{proposition}[A weighted divergence test]\label{prop:force-test}
For every axially equivariant material map in the small~$C^1$ neighborhood satisfying~\eqref{eq:lift-geometry},
\begin{equation}\label{eq:force-lift}
 \|R_0 U\|_{L^2(B)}\le C(C_g)g\,.
\end{equation}
\end{proposition}

\begin{proof}
For any scalar~$l\in L^2(B,da)$ we construct a field~$Z\in H^1_0(B)$ satisfying
\begin{equation}\label{eq:weighted-div-lift}
 -\operatorname{div}(R_0 Z)=b\,,\qquad
 b=R_0l-\zeta\int_B R_0l\,da\,,\qquad \int_B b\,da=0\,.
\end{equation}
We first solve the equation near the boundary, where division by~$R_0$ is singular. Write~$r=R_*-d$, $\pi=r^2R_0$ and~$\Lambda=(-\Delta_{S^2})^{1/2}$. We denote the outward radial and tangential components of~$Z_1$ by~$Z_1^r$ and~$Z_1^\top$. Let~$\nabla_S$ and~$\Delta_S$ be the gradient and Laplacian on the unit sphere. We set
\begin{equation}\label{eq:angular-poisson-lift}
 u(d)=\frac1{\pi(d)}\int_0^d e^{-(d-y)\Lambda}\pi(y)l(y)\,dy\,,\qquad
 Z_1^r=u\,,\qquad Z_1^\top=r\nabla_S\Lambda^{-1}u\,.
\end{equation}
The inverse multiplier vanishes on the constant harmonic. Since~$\partial_r=-\partial_d$ and~$\Delta_S\Lambda^{-1}=-\Lambda$, we obtain
\begin{equation*}
 -r^2\operatorname{div}(R_0 Z_1)
 =(\pi u)'-rR_0\operatorname{div}_S Z_1^\top
 =(\pi u)'+\pi\Lambda u=\pi l\,.
\end{equation*}
For~$0<y<d$ we have~$\pi(y)/\pi(d)\le C(y/d)^{m-1}$. On each eigenspace of~$\Lambda$ with eigenvalue~$n>0$, the kernel for~$nu$ is bounded by~$Cn e^{-n(d-y)}$. The~$L^1$ norm of this convolution kernel is bounded independently of~$n$. Young's inequality and orthogonality yield~$\|\Lambda u\|_2\le C\|l\|_2$. Substitution of~$y=vd$ in~\eqref{eq:angular-poisson-lift} gives
\begin{align*}
 \|u/d\|_2
 &\le C\int_0^1 v^{m-1}\|l(vd)\|_{L^2_dL^2_\omega}\,dv
 \le C\|l\|_2\int_0^1 v^{m-3/2}\,dv\,,\\
 \|u(d)\|_{L^2_\omega}
 &\le C\int_0^d(y/d)^{m-1}\|l(y)\|_{L^2_\omega}\,dy
 \le C\sqrt d\,\|l\|_2\,.
\end{align*}
The identity~$u'=l-\Lambda u-(\pi'/\pi)u$ and~$|\pi'/\pi|\le C/d$ control~$\|u'\|_2$, including the constant harmonic. Boundedness of~$\nabla_S\Lambda^{-1}$ on~$L^2$ and~$H^1$ yields
\begin{equation*}
 \|Z_1\|_{H^1(\mathrm{collar})}+\sup_d d^{-1/2}\|Z_1(d)\|_{L^2_\omega}
 \le C\|l\|_2\,.
\end{equation*}
In particular, $Z_1$ has zero trace on~$\partial B$.

\begingroup\RevisionInk{}Take a radial cutoff~$\psi$ equal to one near the boundary and supported in the collar away from~$\operatorname{supp}\zeta$. Then~$b_2=b+\operatorname{div}(R_0\psi Z_1)$ has zero integral by the trace condition, norm~$\|b_2\|_2\le C\|l\|_2$ and support in a concentric~$B_r\Subset B$. By Lemma~\ref{lem:ball-div-third}, $Z=Z_l=\psi Z_1-\mathcal B_r b_2/R_0$ solves~\eqref{eq:weighted-div-lift} with~$\|Z_l\|_{H^1}\le C_s\|l\|_2$. The correction extends by zero in~$H^1_0(B)$ since~$R_0^{-1}$ is smooth on~$\overline B_r$ and~$\mathcal B_r b_2$ has zero trace. On the part of the collar where the correction is supported, the depth is bounded away from zero. The embedding of~$H^1_d L^2_\omega$ into~$C_d L^2_\omega$ therefore gives the same bound for the weighted supremum over spheres.\endgroup{}

For axisymmetric~$l$ the data and~$\zeta$ are invariant under axial rotations and reflection across a meridian plane. Hence~$Z_l$ is meridional. On the subspace~$\int_B R_0l\,da=0$ the term involving~$\zeta$ drops out. On this subspace the construction commutes with every orthogonal change of coordinates by~\eqref{eq:angular-poisson-lift}, the radial cutoffs and Lemma~\ref{lem:ball-div-third}. In particular, for any ordered product~$R_I$ of scalar rotations and the corresponding simultaneous rotations~$\mathcal R_I$ on vectors,
\begin{equation}\label{eq:weighted-div-angular}
 \mathcal R_I Z_l=Z_{R_I l}\,,\qquad
 \|\mathcal R_I Z_l\|_{H^1}\le C_s\|R_I l\|_2\qquad
 \left(\int_B R_0 l\,da=0\right)\,.
\end{equation}
Indeed this subspace is rotation invariant, so we may take successive difference quotients in the linear solution formula whenever the indicated derivatives belong to~$L^2$.

Now take~$l$ axisymmetric and set~$v=FZ_l/b_s$. The coefficient~$b_s$ is positive with bounded reciprocal in~$W^{1,\infty}$. The product with~$DF$ satisfies
\begin{align*}
 \|(DF)Z\|_{L^2(\mathrm{core})}
 &\le\|DF\|_{L^3(\mathrm{core})}\|Z\|_{L^6(\mathrm{core})}\,,\\
 \|(DF)Z\|_{L^2(\mathrm{collar})}
 &\le C\|\sqrt d\,DF\|_{L^2_dL^\infty_\omega}
               \sup_d d^{-1/2}\|Z(d)\|_{L^2_\omega}\,.
\end{align*}
Thus~$\|v\|_V\le C(C_g)\|l\|_2$. To verify~\eqref{eq:force-definition}, recall that~$h(\rho)\circ\chi=H_s(J_s/J)^{\gamma-1}$ with~$H_s=O(d)$ in the collar. Set~$\mathcal T_p=J(P(\rho)\circ\chi)F^{-\top}$. In the collar the local weak derivatives satisfy
\begin{equation*}
 |D(h(\rho)\circ\chi)|\le C(1+d|DF|)\,,\qquad
 |D\mathcal T_p|\le C(d^{m-1}+d^m|DF|)\,.
\end{equation*}
\begingroup\RevisionInk{}These bounds are square integrable by~\eqref{eq:lift-geometry}, with~$DF\in L^3$ in the core. Thus~$\Theta_\chi\in H^1(B)$ since~$\nabla\Phi$ is bounded, and~$\mathcal T_p\in H^1_0(B)$ since it vanishes as~$O(d^m)$. The Piola calculation for~\eqref{loc:actual} now gives~$\operatorname{Div}\mathcal T_p=\bar R F^{-\top}D(h(\rho)\circ\chi)$ with no boundary term, proving~\eqref{eq:force-definition}. By~\eqref{eq:weighted-div-lift}, \eqref{eq:chemical-center} and~$\bar R F^{-1}v=R_0 Z_l\in H^1_0(B)$,
\begin{equation*}
 G_\chi[v]=\int_B R_0 Z_l\cdot D\Theta_\chi\,da
 =\int_B b\Theta_\chi\,da=\int_B R_0 U l\,da .
\end{equation*}
Taking the supremum over unit axisymmetric~$l$ proves~\eqref{eq:force-lift} since~$R_0 U$ is axisymmetric.\endgroup{}
\end{proof}

\subsubsection{Pressure work near the free surface}

We next derive an identity for the pressure in the normal direction. We will use it in Sect.~\ref{sec:upgraderealcov} to estimate the quadratic pressure term.

Let~$d$ increase into the star, and put~$\rho_m=\rho\circ\chi$, $\pi_p=K\rho_m^\gamma$, and~$\Phi_m=\Phi\circ\chi$. Here primes on functions of depth denote differentiation in~$d$. For fixed angular coordinates we define
\begin{equation*}
 q_p(d)=-\int_0^d\rho_m(y)\partial_y\Phi_m(y)\,dy\,,\qquad P_1=\pi_p-q_p\,.
\end{equation*}
The inward derivative of the reference effective potential is strictly negative near the surface and remains so under a small~$C^1$ perturbation. Thus~$q_p\asymp\pi_p\asymp d^m$ and~$|q_p'|\le C d^{m-1}$. Since~$\pi_p'=\rho_m(h(\rho_m))'$, we obtain~$P_1'=\rho_m U'$. Write~$j(v)=(K/v)^{1/\gamma}$, $J_q=\bar Rj(q_p)$ and
\begin{align*}
 Q_p&=\bar R\int_{q_p}^{\pi_p}\big(j(v)-j(q_p)\big)\,dv\,,\\
 B_p&=\bar R\big(j(\pi_p)-j(q_p)-j'(q_p)P_1\big)\,.
\end{align*}
\begingroup\RevisionInk{}On positive-depth shells~\eqref{eq:lift-geometry} gives absolute continuity along almost every radius, with~$|\pi_p'|\le C(d^{m-1}+d^m|DF|)$ integrable up to the surface. When we differentiate the integral defining~$Q_p/\bar R$, the lower endpoint contributes zero because the integrand vanishes at~$q_p$. Differentiating the integrand gives the term~$-j'(q_p)P_1q_p'$. Thus~$\bar R(Q_p/\bar R)'=(J-J_q)\pi_p'-\bar R j'(q_p)P_1q_p'$ since~$J=\bar Rj(\pi_p)$. Substituting~$\pi_p'=P_1'+q_p'$ gives\endgroup{}
\begin{equation}\label{eq:radial-pressure-paper}
 (J-J_q)P_1'=Q_p'-(\log\bar R)'Q_p-B_pq_p'\,.
\end{equation}
For~$z=\pi_p/q_p$,
\begin{equation*}
 \frac{Q_p}{J_q q_p}=\int_1^z(u^{-1/\gamma}-1)\,du\,,\qquad
 \frac{B_p}{J_q}=z^{-1/\gamma}-1+\frac{z-1}{\gamma}\,.
\end{equation*}
On the fixed compact positive range of~$z$, the function~$z^{-1/\gamma}$ has strictly negative first derivative and strictly positive second derivative. Taylor's formula gives~$-Q_p\asymp d^m|z-1|^2$ and~$B_p\asymp|z-1|^2$. Both lower-order terms in~\eqref{eq:radial-pressure-paper} are therefore bounded by~$Cd^{m-1}|z-1|^2$. In particular, $Q_p$ has zero trace. We first integrate~\eqref{eq:radial-pressure-paper} over a shell bounded away from the surface. Since~$Q_p$ has zero trace and~$d^{m-1}$ is integrable, we can then let the lower limit of integration tend to zero.

\subsection{A dissipative energy for the residual velocity}\label{sec:weak-energy}

The mechanical energy controls density and velocity. To obtain dissipation of the density perturbation, we add a mixed term involving the variational force.

\paragraph{The viscous form and the conserved moments.}
Let~$a_\chi$ be the pullback of the viscous form to~$B$, as in Lemma~\ref{loc:entry}. For~$S(w)=(Dw+Dw^\top)/2$ and~$S_0(w)=S(w)-\tfrac13(\operatorname{div}w)\mathrm{Id}$,
\begin{align*}
 a_\chi(W,W)&=\int_\Omega\big(2\mu|S(w)|^2+\lambda|\operatorname{div}w|^2\big)\,dy\\
 &=\int_\Omega\big(2\mu|S_0(w)|^2+(\lambda+2\mu/3)|\operatorname{div}w|^2\big)\,dy\,.
\end{align*}
\begingroup\RevisionInk{}Both coefficients are positive. As in Step~2 of Lemma~\ref{loc:entry}, Korn's inequality controls the~$V$ norm modulo rigid fields. In the equivariant space these fields are spanned by~$e_z,L\Psi_s$. Their mass Gram matrix is diagonal with entries~$\int_B dm,I_s>0$. Thus
\begin{equation*}
 \|b\|_V^2\le C_s\big(a_{\Psi_s}(b,b)+|(b,e_z)_H|^2+|(b,L\Psi_s)_H|^2\big).
\end{equation*}
Replacing~$\Psi_s$ by~$\chi$ changes the right-hand side by at most~$C_s\|\chi-\Psi_s\|_{C^1}\|b\|_V^2$. We absorb this term by taking the~$C^1$ neighborhood sufficiently small. Since~$(W,e_z)_H=(W,L\chi)_H=0$,\endgroup{}
\begin{equation}\label{eq:korn-residual}
 a_\chi(W,W)\ge c\|W\|_V^2\,.
\end{equation}

\paragraph{The mechanical energy identity.}
\begingroup\RevisionInk{}Set~$\mathcal L=F_{\rm pot}+\tfrac12\|W\|_H^2$. By Proposition~\ref{axis:reduction} and~\eqref{loc:anisotropic}, $\chi$ is absolutely continuous in~$C^1$ and~$W\in H^1_tH$. Thus~$\partial_t F_{\rm pot}=G_\chi[P_mW]=G_\chi[W]$. We test~\eqref{loc:actual} against~$W$. The boundary term vanishes because the traction and the pressure trace are zero. The terms containing~$LW$ vanish since~$LW\cdot W=0$, and the term containing~$\varpi'$ vanishes since~$(L\chi,W)_H=0$. Integration from zero gives\endgroup{}
\begin{equation}\label{eq:physical-dissip}
 \mathcal L(t)+\int_0^t a_\chi(W,W)\,ds=\mathcal L(0)\,.
\end{equation}
\begingroup\RevisionInk{}By~\eqref{axis:phase}, the initial potential is that of~$\Psi_s+\xi_0$ and~$\|W(0)\|_H=\|v_0\|_H$. For~$\mathscr P(\eta)=\mathcal P[\eta_\#dm]$ we have~$\mathscr P'(\Psi_s)=0$. Taylor's formula and the Hessian bound in Step~2 of Lemma~\ref{loc:entry} yield~$F_{\rm pot}(0)\le C_s\|\xi_0\|_V^2$ and~$\mathcal L(0)\le C_s e$.\endgroup{}

\paragraph{Variation of the force.}
Let~$h_G\in V$ be the Riesz representative of~$G_\chi$ for the fixed~$H^1$ inner product. We claim that
\begin{equation}\label{eq:force-slope}
 \|h_G\|_V=g\le C F_{\rm pot}^{1/2}\,,\qquad
 \|\partial_t h_G\|_V=\|\partial_t G_\chi\|_{V'}\le C\|W\|_V\,.
\end{equation}
Let~$Q$ be the neighborhood of the reference star used in the proof of Proposition~\ref{prop:chemical}. For~$\|b\|_V=1$ extend~$b\circ\chi^{-1}$ to a field~$\widetilde b$ on~$Q$ with~$\|\widetilde b\|_{H^1(Q)}\le C$. A common finite covering by Lipschitz graphs with uniformly bounded slopes gives a uniform extension bound. Subtract the equilibrium force tested against the same field. With~$q=\rho-s$, we obtain
\begin{align*}
 G_\chi[b]
 &=-\int_Q(P(\rho)-P(s))\operatorname{div}\widetilde b\,dy
       +\int_Q(q\nabla V_\rho+s\nabla V_q)\cdot\widetilde b\,dy\\
 &\quad-\int_Q\big(\varpi^2 q+(\varpi^2-\omega_*^2)s\big)y_\perp\cdot\widetilde b\,dy\,.
\end{align*}
The pressure derivative is bounded on the density range. Convolution with~$|y|^{-2}$ on the bounded difference set gives~$\|\nabla V_\rho\|_\infty\le C$ and~$\|\nabla V_q\|_{L^2(Q)}\le C\|q\|_2$. Also~$|\varpi^2-\omega_*^2|\le C|I-I_s|\le C\|q\|_2$. Thus~$|G_\chi[b]|\le C\|q\|_2$, and~\eqref{eq:wet-comparison} proves the first bound.

\begingroup\RevisionInk{}Apply~\eqref{loc:form-derivatives} along~$\chi$ with~$v=\chi_t=P_mW$. The fixed Riesz isometry transfers absolute continuity and the derivative bound to~$h_G$, proving~\eqref{eq:force-slope}.\endgroup{}

\paragraph{Dissipation of the variational force.}
The reflection defining~$P_m$ is orthogonal in~$V$ and leaves~$G_\chi$ invariant. Thus~$h_G$ is meridional and~$(L\chi,h_G)_H=0$. Since~$W,h_G\in H^1(0,T;H)$, the product rule and the weak momentum equation yield
\begin{align*}
 \frac{d}{dt}(W,h_G)_H
 &=-g^2-a_\chi(W,h_G)-2\varpi(LW,h_G)_H\\
 &\quad-(\Omega_\chi LW,h_G)_H+(W,\partial_t h_G)_H\,.
\end{align*}
\begingroup\RevisionInk{}Here~$G_\chi[h_G]=g^2$. Off the axis, $DW\,La=LW$ by equivariance and~$|\chi_\perp|\asymp|a_\perp|$. Hence~$|\Omega_\chi|=|W_\tau|/|\chi_\perp|\le C|DW|$ since~$|W_\tau|\le|LW|$. Also~$\bar R\Omega_\chi LW=\operatorname{div}_a(\bar R\Omega_\chi W\otimes La)$ weakly by periodicity in azimuth, with zero flux on axial cylinders and~$\partial B$. The pointwise bound gives directly
\begin{equation*}
 |(\Omega_\chi LW,h_G)_H|\le C\|DW\|_2\|W\|_4\|h_G\|_4\le C\sqrt e\,\|W\|_V^2 ,
\end{equation*}
using~$V\hookrightarrow L^4$ and~$g\le C\sqrt e$ by~\eqref{eq:force-slope} and~\eqref{eq:physical-dissip}. The viscous and Coriolis terms are bounded in absolute value by~$C\|W\|_Vg$, and~$|(W,\partial_t h_G)_H|\le C\|W\|_V^2$. Young's inequality gives\endgroup{}
\begin{equation*}
 \frac{d}{dt}(W,h_G)_H\le-\tfrac12g^2+C(1+\sqrt e)\|W\|_V^2\,.
\end{equation*}
Also~$|(W,h_G)_H|\le C\|W\|_H F_{\rm pot}^{1/2}\le C\mathcal L$. Fix the initial threshold~$e\le k_0^2$. Choose~$\varepsilon>0$ so that the correction has absolute value at most~$\mathcal L/2$ and~$\varepsilon C(1+k_0)$ is less than half the coercivity constant in~\eqref{eq:korn-residual}. Together with~\eqref{eq:physical-dissip} this gives
\begin{equation}\label{eq:weak-lyapunov}
 Y=\mathcal L+\varepsilon(W,h_G)_H\asymp\mathcal L\,,\qquad
 -Y'\ge c d_0\,,\qquad d_0=\|W\|_V^2+g^2\,.
\end{equation}
The choice of~$\varepsilon$ depends only on the reference star and the fixed neighborhood.

\paragraph{The chemical potential at the surface.}
Suppose~$\|\chi-\Psi_s\|_{C^1}\le k$ with~$k>0$, and write~$U_\Gamma(\omega)=U(0,\omega)$ in material depth. We have
\begin{equation}\label{eq:surface-chemical}
 \int_{S^2}|U_\Gamma|^{m+1}\,d\omega\le C k^{m-1}W_c\le C k^{m-1}\mathcal L\,.
\end{equation}
\begingroup\RevisionInk{}The enthalpy change at corresponding labels is~$H_s[(J_s/J)^{\gamma-1}-1]=O(kd)$. Along the uniformly bi-Lipschitz segment from~$\Psi_s$ to~$\chi$ the increments of the perturbation are bounded by~$k|a-b|$. As in Step~4 of Lemma~\ref{loc:entry}, the Newton kernel and gradient differences are thus bounded by~$Ck|a-b|^{-1}$ and~$Ck|a-b|^{-2}$, both uniformly integrable against~$dm(b)$. Since~$\|F-F_s\|_\infty+|I-I_s|\le Ck$,
\begin{equation*}
 \|\Phi\circ\chi-\Phi_*\circ\Psi_s\|_{W^{1,\infty}(B)}\le Ck.
\end{equation*}
Hence~$|c-c_*|+\|U_\Gamma\|_\infty\le Ck$ by~\eqref{eq:chemical-center}. Integration along material radii and the enthalpy bound give\endgroup{}
\begin{equation}\label{eq:chemical-modulus}
 |U(d,\omega)-U_\Gamma(\omega)|\le Ckd\,.
\end{equation}
\begingroup\RevisionInk{}As in Step~3 of Proposition~\ref{prop:chemical}, we integrate along each normal, now over the material depths~$0<d<c'|U_\Gamma|/k$. For small fixed~$c'$ these depths stay in the collar and~$|U|\ge |U_\Gamma|/2$. Integrating~$d^{m-2}|U_\Gamma|^2$ gives~$W_c\ge c''k^{1-m}\int_{S^2}|U_\Gamma|^{m+1}\,d\omega$. Combining this bound with~\eqref{eq:wet-comparison} proves~\eqref{eq:surface-chemical}.\endgroup{}
\subsection{Interpolation at the vacuum boundary and decay}\label{sec:decay}

The dissipation in~\eqref{eq:weak-lyapunov} controls~$\bar R U$ in~$L^2(B)$ by~\eqref{eq:force-lift} and the bounds on~$b_s$. The energy involves the more slowly vanishing weight~$d^{m-2}$ in the squared norm of~$U$. We compare the weights above a depth chosen in terms of the energy. The same choice will give decay of the chemical potential gradient, whose equation also contains a source. For a fixed collar and uniform constants in the hypotheses, the decay estimates are independent of~$T$.

To estimate the velocity and the surface force, we bound weighted integrals of a nonnegative function and integrals of its fractional powers by the corresponding integrals of a single decreasing function.

\begin{lemma}[Comparison of time integrals]\label{lem:tail-comparison}
Let~$0\le b\le T$, $p>0$, $t_0>0$ and~$A>0$. Suppose that~$f\ge0$ is measurable and
\begin{equation*}
 \int_v^T f(t)\,dt\le A(t_0+v)^{-p}\qquad(b\le v\le T)\,.
\end{equation*}
Put~$D_p(t)=Ap(t_0+t)^{-p-1}$. For every nonnegative nondecreasing~$\psi\in C^1([b,\infty))$,
\begin{equation}\label{eq:tail-weight}
 \int_b^T\psi(t) f(t)\,dt\le\int_b^\infty\psi(t)D_p(t)\,dt\,.
\end{equation}
For~$1/(p+1)<r\le1$,
\begin{equation}\label{eq:tail-powers}
 \int_b^T f(t)^r\,dt\le\int_b^\infty D_p(t)^r\,dt
 =\frac{(Ap)^r(t_0+b)^{1-(p+1)r}}{(p+1)r-1}\,.
\end{equation}
\end{lemma}

\begin{proof}
\begingroup\RevisionInk{}Extend~$f$ by zero after~$T$. For every~$v\ge b$ we then have~$\int_v^\infty f(t)\,dt\le\int_v^\infty D_p(t)\,dt$. Integrating~$\psi(t)=\psi(b)+\int_b^t\psi'(v)\,dv$ against both functions and applying Tonelli's theorem gives~\eqref{eq:tail-weight}. We use this inequality with the nondecreasing function~$\psi=rD_p^{r-1}$. By concavity,
\begin{equation*}
 \int_b^T f^r\,dt\le\int_b^T\big(rD_p^{r-1}f+(1-r)D_p^r\big)\,dt
 \le\int_b^\infty D_p^r\,dt .
\end{equation*}
Integration gives~\eqref{eq:tail-powers}, allowing~$r=1/2$ for~$p>1$.\endgroup{}
\end{proof}

The next comparison allows a source whose time integral decays at the rate sought for the energy. Adding the remaining integral of the source to the energy restores monotonicity.

\begin{lemma}[Decay in the presence of a source]\label{lem:forced-decay}
Let~$m>2$, $p=1+1/m$, $0<e\le k^2$ and~$t_0=(k^2/e)^{1/p}$. Let~$\mathcal E$ be nonnegative and absolutely continuous on~$[0,T]$, and let~$N,S\ge0$ belong to~$L^1(0,T)$. Suppose that for some~$c,C,\delta_c>0$,
\begin{equation*}
 \mathcal E(0)\le Ce\,,\qquad
 \int_t^T S(v)\,dv\le Ck^2(t_0+t)^{-p}\qquad(0\le t\le T)\,,
\end{equation*}
and that for almost every~$t\in(0,T)$ and every~$0<\delta\le\delta_c$,
\begin{equation*}
 \mathcal E'+cN\le S\,,\qquad
 \mathcal E\le C\big(\delta^{-m}N+k^2\delta^{m+1}\big)\,.
\end{equation*}
Then with~$\theta=p/(p+1)$,
\begin{align}
 \mathcal E&\le C_1(k^2)^{1-\theta}N^\theta\qquad\text{almost everywhere}\,,\notag\\
 \mathcal E(t)+\int_t^T N(v)\,dv
 &\le C_1 k^2(t_0+t)^{-p}\qquad(0\le t\le T)\,.\label{eq:forced-decay}
\end{align}
The constant~$C_1$ depends only on~$m,c,C$, and~$\delta_c$.
\end{lemma}

\begin{proof}
Set~$\mathcal H(t)=\mathcal E(t)+\int_t^T S(v)\,dv$. Then~$\mathcal H'\le-cN$ and~$\mathcal H\le\mathcal H(0)\le2Ce$. Choose~$a>0$ with~$Ca\le1/2$ and~$2Ca\le\delta_c^{m+1}$. Where~$\mathcal E>0$, take~$\delta^{m+1}=a\mathcal E/k^2$. This depth is admissible, and absorbing~$Ca\mathcal E$ gives
\begin{equation*}
 \mathcal E^{1+1/p}\le 2Ca^{-1/p}(k^2)^{1/p}N\,.
\end{equation*}
This also holds where~$\mathcal E=0$ and proves the first bound.

Compare~$\mathcal H$ with~$B_0(t)=K_0 k^2(t_0+t)^{-p}$ for~$K_0\ge2C$. On~$\{\mathcal H>B_0\}$ the integral of~$S$ is at most~$B_0/2$, so~$\mathcal E>B_0/2$. Thus for a constant~$c_1>0$ independent of~$K_0$,
\begin{equation*}
 \mathcal H'\le-c_1(k^2)^{-1/p} B_0^{1+1/p}
 =-c_1K_0^{1/p}\frac{B_0}{t_0+t}\le B_0'
\end{equation*}
once~$c_1K_0^{1/p}\ge p$. Since~$(\mathcal H-B_0)_+$ has nonpositive derivative almost everywhere and vanishes at zero, $\mathcal H\le B_0$. Finally~$c\int_t^T N\,dv\le\mathcal H(t)$.
\end{proof}

\begin{proposition}[Energy decay and integrated velocity]\label{prop:bulk-decay}
Let a strong solution on~$[0,T]$ satisfy~\eqref{eq:weak-lyapunov} and
\begin{equation*}
 D_s\lesssim F_{\rm pot}\lesssim
 \int_{\Omega(t)}\rho^{2-\gamma}|U\circ\chi^{-1}|^2\,dy\,,\qquad
 \|\bar R U\|_{L^2(B)}\lesssim g\,.
\end{equation*}
Assume~$\sup_{0\le t\le T}\|\chi(t)-\Psi_s\|_{C^1}\le k$ with~$k$ within the fixed small neighborhood and~$Y(0)\le C e$. For~$0<e\le k^2$ set
\begin{equation}\label{eq:decay-scales}
 p=\frac{m+1}{m}\,,\qquad t_0=(k^2/e)^{1/p}\,,\qquad E_*(t)=e(1+t/t_0)^{-p}\,.
\end{equation}
Then for every~$b\in[0,T]$,
\begin{align}
 Y(b)+\int_b^T d_0(t)\,dt&\le C E_*(b)\,,\label{eq:energy-tail}\\
 \int_b^T\big(\|W(t)\|_V+g(t)\big)\,dt
 &\le C\sqrt{e t_0}\,(1+b/t_0)^{-1/(2m)}\,.\label{eq:velocity-length}
\end{align}
If~$e=0$, then~$W=0$ and~$\rho=s$ throughout the interval.
\end{proposition}

\begin{proof}
If~$e=0$, monotonicity of~$Y$ and its lower bound by a positive multiple of~$D_s+\|W\|_H^2$ give~$W=0$ and~$\rho=s$. Suppose~$e>0$. Take~$0<\delta\le\delta_c<1$ with~$2\delta_c$ in the fixed collar. For~$0<d<\delta<y<2\delta$, inequality~\eqref{eq:chemical-modulus} gives~$|U(d,\omega)|^2\le2|U(y,\omega)|^2+Ck^2\delta^2$. Averaging in~$y$ for each~$\omega$ and then integrating in~$d$ yields
\begin{align*}
 \int_0^\delta d^{m-2}|U(d,\omega)|^2\,dd
 &\le C\delta^{m-1}\left(\frac1\delta\int_\delta^{2\delta}|U(y,\omega)|^2\,dy+k^2\delta^2\right)\\
 &\le C\delta^{-m}\int_\delta^{2\delta}y^{2m-2}|U(y,\omega)|^2\,dy
        +Ck^2\delta^{m+1}\,.
\end{align*}
\begingroup\RevisionInk{}The factor~$\delta^{-m}$ comes from~$\delta^{m-1}\delta^{-1}\delta^{-(2m-2)}$. For~$d\ge\delta$ the ratio of the weights is at most~$C\delta^{-m}$, including the core. Since~$(\rho\circ\chi)^{2-\gamma}\asymp d^{m-2}$ and~$\bar R\asymp d^{m-1}$, integration in angle and the uniform Jacobian bounds give
\begin{equation*}
 W_c\le C(\delta^{-m}\|\bar R U\|_2^2+k^2\delta^{m+1}),\qquad
 Y\le C(\delta^{-m}d_0+k^2\delta^{m+1}),
\end{equation*}
using the hypotheses and~$\|W\|_H\le C\|W\|_V$. Apply Lemma~\ref{lem:forced-decay} to~\eqref{eq:weak-lyapunov} with~$(\mathcal E,N,S)=(Y,d_0,0)$ and~$Y(0)\le Ce$. This gives~\eqref{eq:energy-tail} and~$Y\le C(k^2)^{1-\theta}d_0^\theta$ for~$\theta=(m+1)/(2m+1)$, hence~$-Y'\ge c(k^2)^{-1/p}Y^{1+1/p}$.\endgroup{}

Since~$E_*(v)=k^2(t_0+v)^{-p}$, we may apply~\eqref{eq:tail-powers} to~$f=(\|W\|_V+g)^2\le2d_0$ with~$A=Ck^2$ and~$r=1/2$. This gives~\eqref{eq:velocity-length}, as
\begin{equation}\label{eq:tail-scale}
 k(t_0+b)^{(1-p)/2}=\sqrt{(t_0+b)E_*(b)}
 =\sqrt{e t_0}\,(1+b/t_0)^{-1/(2m)}\,.
\end{equation}
\end{proof}

\subsubsection{The unweighted velocity at a fixed time}

\begin{proposition}\label{prop:instant-velocity}
Assume the hypotheses of Proposition~\ref{prop:bulk-decay}. Suppose that~$W\in C([0,T];V)$, $\|W(0)\|_V^2\le C e$, and
\begin{equation}\label{eq:rolling-M}
 M=M_T=\sup_{0\le b\le T}\int_b^{\min(b+1,T)}\|D_aW(t)\|_\infty^2\,dt<\infty\,.
\end{equation}
If~$0<e\le k^2$, then for~$0\le t\le T$ and~$1\le a\le6$,
\begin{equation}\label{eq:H1-velocity}
 \|W(t)\|_V^2+g(t)^2\le C_M E_*(t)\,,\qquad
 \|W(t)\circ\chi(t)^{-1}\|_{L^a(\Omega(t))}\le C_M E_*(t)^{1/2}\,.
\end{equation}
For~$e=0$ both left sides vanish.
\end{proposition}

\begin{proof}
We use an elliptic correction to put the right side of the evolution equation in~$H$. Write~$\iota:H\to V'$ for the mass inclusion. Define~$A:V\to V'$ by
\begin{equation*}
 \langle Ab,z\rangle=a_\chi(b,z)+(b,e_z)_H(z,e_z)_H+(b,L\chi)_H(z,L\chi)_H\,.
\end{equation*}
\begingroup\RevisionInk{}The proof of~\eqref{eq:korn-residual} gives uniform coercivity. Put~$\ell=1+\|D_a W\|_\infty$. By Proposition~\ref{axis:reduction} and~\eqref{loc:anisotropic}, $\chi\in H^1_t C^1$ with~$\|D\chi_t\|_\infty\le\|DW\|_\infty$. The time derivative of the rotational term has operator norm at most~$C\|L\chi_t\|_H\le C\|DW\|_\infty$, since equivariance forces the horizontal components of~$P_m W$ to vanish on the axis. By~\eqref{loc:form-derivatives}, $A\in H^1(0,T;\mathcal L(V,V'))$ and~$\|A'\|_{V\to V'}\le C\ell$.

As in Step~2 of Lemma~\ref{loc:entry}, set~$X=A^{-1}G_\chi$ and~$Z=W+X$. The moment constraints make~$W$ orthogonal to~$e_z$ and~$L\chi$ in~$H$. Both test fields have zero strain and are annihilated by~$G_\chi$. Testing~$AX=G_\chi$ against them therefore gives the same orthogonality for~$X$ and hence for~$Z$. For~$K b=(b,L\chi)_H\iota(L\chi)$, $K'Z=(Z,L\chi_t)_H\iota(L\chi)$ pairs to zero with~$Z$, but we retain the full derivative in~$AX_t=\partial_tG_\chi-A'X$. By~\eqref{eq:force-slope},
\begin{equation*}
 X\in H^1(0,T;V),\qquad
 \|X\|_V\le Cg,\qquad \|X_t\|_V\le C(\|W\|_V+\ell g).
\end{equation*}
Equation~\eqref{loc:actual} becomes\endgroup{}
\begin{equation}\label{eq:corrected-mass}
 \iota Z_t+AZ=\iota f\,,\qquad
 f=X_t-2\varpi LW-\varpi'L\chi-\Omega_\chi LW\,.
\end{equation}
\begingroup\RevisionInk{}Since~$I'=2(\chi_\perp,P_mW)_H$, $|\varpi'|\le C\|W\|_H$. With~$J_1=\sqrt{d_0}$, the bound~$|\Omega_\chi|\le C|DW|$ above and the estimate for~$X_t$ give~$\|f\|_H\le C\ell J_1$.\endgroup{}

Define~$P_a=f-Z_t\in L^2(0,T;H)$. For almost every time we have
\begin{equation}\label{eq:corrected-load}
 \iota P_a=AZ=a_\chi(Z,\cdot)\,,\qquad
 (P_a,e_z)_H=(P_a,L\chi)_H=0\,.
\end{equation}
\begingroup\RevisionInk{}Apply the symmetric form identity of Step~6 of Lemma~\ref{loc:entry} with~$z=Z$ and~$l=P_a$. Since~$Z\in H^1_tH\cap C_tV$ and~$P_a+Z_t=f$, we obtain\endgroup{}
\begin{equation}\label{eq:corrected-chain}
 \frac{d}{dt}\langle AZ,Z\rangle+\|Z_t\|_H^2+\|P_a\|_H^2
 =\langle A'Z,Z\rangle+\|f\|_H^2\,.
\end{equation}
\begingroup\RevisionInk{}Only the initial~$V$ trace of~$Z$ enters. Set~$\mathcal K=\langle AZ,Z\rangle+g^2\asymp J_1^2$ by coercivity, $\|X\|_V\le Cg$ and~$W=Z-X$. Since~$|(g^2)'|\le C J_1^2$ by~\eqref{eq:force-slope}, we have
\begin{equation*}
 \mathcal K'+\mathcal D\le C\ell^2\mathcal K,\qquad
 \mathcal D=\ell^2J_1^2+\|P_a\|_H^2+\|Z_t\|_H^2 .
\end{equation*}
For~$0\le v-s\le1$, $\int_s^v\ell^2\le2(1+M)$. An integrating factor gives
\begin{equation}\label{eq:kinetic-interval}
 J_1(v)^2+\int_s^v\mathcal D(t)\,dt\le C_M J_1(s)^2 .
\end{equation}
For~$e>0$ and~$v\le1$ take~$s=0$, using~$J_1(0)^2\le Ce$ by~\eqref{eq:force-slope} and the initial bounds. For~$v\ge1$ average over~$s\in[v-1,v]$ and apply~\eqref{eq:energy-tail}. Since~$E_*((v-1)_+)\le2^p E_*(v)$, this proves~\eqref{eq:H1-velocity} by Sobolev embedding and the uniform Jacobian bounds. For~$e=0$ use Proposition~\ref{prop:bulk-decay} and~\eqref{eq:force-slope}.

For~$e>0$ integrate~\eqref{eq:kinetic-interval} with~$v=\min(s+1,T)$ over~$s\in[b,T]$ and add the estimate at~$s=b$. For~$b+1\le t\le T$, the starting times~$s$ for which~$s\le t\le s+1$ form the interval~$[t-1,t]$ of length one. The estimate at~$s=b$ covers the remaining times. Thus by~\eqref{eq:energy-tail},
\begin{equation}\label{eq:rolling-product}
 \int_b^T\mathcal D(t)\,dt\le C_M\left(J_1(b)^2+\int_b^T J_1(s)^2\,ds\right)\le C_M' E_*(b).
\end{equation}\endgroup{}
\end{proof}

\begingroup\RevisionInk{}On each compact interval of existence, $M_T<\infty$ by Proposition~\ref{axis:reduction} and~\eqref{loc:anisotropic}. We obtain a bound independent of~$T$ in Proposition~\ref{prop:morrey-kinetic}.\endgroup{}
\subsubsection{The material acceleration at positive times}

\begin{proposition}\label{loc:accel}
Let~$\chi$ be the meridional map of a strong solution on~$[0,T]$ and suppose that~$\chi$ stays in the fixed small~$C^1$ neighborhood of~$\Psi_s$. Suppose that~\eqref{eq:rolling-M} holds and that, for~$0<e\le k^2$,
\begin{equation*}
 J_1(t)^2:=\|W(t)\|_V^2+\|G_\chi(t)\|_{V'}^2\le C_M E_*(t)
\end{equation*}
for all~$0\le t\le T$. Then for almost every~$t\in[1/2,T]$,
\begin{equation}\label{loc:accelrate}
 \|W_t(t)+\Omega_\chi(t)LW(t)\|_H\le C_M E_*(t)^{1/2}\,.
\end{equation}
For the equilibrium data the acceleration in~\eqref{loc:accelrate} vanishes.
\end{proposition}

\begin{proof}
Let~$e>0$. We use~$A,X,Z,f$, and~$P_a$ from~\eqref{eq:corrected-mass} and~\eqref{eq:corrected-load}. To bound~$P_a$ at positive times, we derive an equation for its time averages. We first estimate one spatial derivative of~$f$ and obtain
\begin{equation}\label{loc:accelrhs}
 \|A'\|_{V\to V'}\le C\ell\,,\qquad
 \|Z\|_V\le C J_1\,,\qquad \|f\|_V\le C\ell J_1\,,\qquad
 \ell=1+\|DW\|_\infty\,.
\end{equation}
\begingroup\RevisionInk{}The first two bounds and the estimates of~$X_t,\varpi'$ in Proposition~\ref{prop:instant-velocity} use only the fixed neighborhood and the strong solution identities. It remains to estimate~$\Omega_\chi LW$. Off the axis write~$r_a=|a_\perp|$, $R=|\chi_\perp|\asymp r_a$, $e_\phi=La/r_a$ and~$W_\phi=W\cdot e_\phi$. The identities~$DW e_\phi=LW/r_a$ and~$\Omega_\chi=W_\phi/R$ imply\endgroup{}
\begin{align*}
 |W_\phi|&\le|LW|\,,\qquad |DW_\phi|\le |DW|+C|LW|/r_a\,,\\
 |D(\Omega_\chi LW)|
 &\le C\left(\frac{|LW|}{r_a}|DW|+\frac{|LW|^2}{r_a^2}\right)
 \le C\|DW\|_\infty |DW|\,,
\end{align*}
since~$|DR|\le C$. To extend the derivative identity across the axis, integrate by parts on~$\{r_a>\delta\}$. Indeed, on~$r_a=\delta$ the product is bounded by~$C\delta\|DW\|_\infty^2$, so the boundary integral against a smooth test is~$O(\delta^2\|DW\|_\infty^2)$ at each such time. This proves~\eqref{loc:accelrhs}.

Fix~$[r,u]\subset[0,T]$ with~$r<u$. For~$0<\delta\le u-r$ set~$\psi(v)=\min(v-r,\delta)$. We prove the weighted estimate
\begin{align}
 &\sup_{r<v\le u}\psi(v)\|P_a(v)\|_H^2
   +\int_r^u\psi(v)\|P_a(v)\|_V^2\,dv\notag\\
 &\qquad\le C\int_r^{r+\delta}\|P_a\|_H^2\,dv
       +C\int_r^u\psi(v)\ell^2 J_1^2\,dv\,.\label{eq:load-window}
\end{align}
The constant is independent of~$r,u$, and~$\delta$. Since~$\psi(r)=0$, the estimate requires no~$H$ trace of~$P_a$ at~$r$.

For~$0<h<u-r$ and~$r+h\le v\le u$ write
\begin{equation*}
 [b]_h(v)=\frac1h\int_{v-h}^v b(s)\,ds\,,\qquad
 D_h b(v)=\frac{b(v)-b(v-h)}h\,.
\end{equation*}
Set~$Q_h=[P_a]_h$. For fixed~$h$ this field belongs to~$H^1(r+h,u;H)$ since~$P_a\in L^2(r,u;H)$. It also belongs to~$C([r+h,u];V)$ since~$Q_h=[f]_h-D_h Z$, $f\in L^2(r,u;V)$, and~$Z\in C([r,u];V)$. Taking differences of~\eqref{eq:corrected-load} in~$V'$ gives
\begin{align*}
 \iota Q_h'&=D_h(AZ)=A(v)D_hZ+(D_hA)Z(v-h)\,,\\
 \iota Q_h'+A(v)Q_h&=F_h\,,\qquad
 F_h=A(v)[f]_h+(D_h A)Z(v-h)\,.
\end{align*}
\begingroup\RevisionInk{}To compare the averages on the fixed interval~$[r,u]$, we extend~$Q_h$ and~$F_h$ by zero on~$[r,r+h)$. Then
\begin{equation*}
 Q_h\to P_a\quad\text{in }L^2(r,u;H),\qquad
 F_h\to Af+A'Z\quad\text{in }L^2(r,u;V').
\end{equation*}
Indeed, the truncated averages of~$P_a,f,A'$ converge in the respective~$L^2$ spaces by translation continuity of their zero extensions and absolute continuity of the integral on~$[r,r+h]$. For the term~$(D_h A)Z(v-h)$ we also use~$D_h A=[A']_h$ and the uniform continuity of~$Z$ in~$V$.

For~$\epsilon=\max(h,h')$ set~$\psi_0(v)=\psi(v-\epsilon)$ on~$[r+\epsilon,u]$. The two averages have the same principal operator. Testing their difference equation by~$\psi_0 Q$, $Q=Q_h-Q_{h'}$, gives
\begin{equation*}
 (\psi_0\|Q\|_H^2)'+c\psi_0\|Q\|_V^2
 \le\psi_0'\|Q\|_H^2+C\psi_0\|F_h-F_{h'}\|_{V'}^2 .
\end{equation*}
The initial term vanishes and the right side tends to zero in~$L^1$. On every~$[b,u]$ with~$b>r$, $\psi_0\ge\min((b-r)/2,\delta)$ for small~$\epsilon$. Hence the averages converge in~$C([b,u];H)\cap L^2(b,u;V)$ to the same representative of~$P_a$.

Use this inequality also for a single average with~$\epsilon=h$. The term containing~$\psi_0'$ tends after integration to~$\int_r^{r+\delta}\|P_a\|_H^2\,dv$ by the norm limit and bounded convergence of the indicators. We bound the other source term using~$\|Af+A'Z\|_{V'}\le C\ell J_1$. On the left we first pass to the limit as~$h\to0$ on~$[b,u]$ and then let~$b\downarrow r$ by monotonicity. Taking the supremum and integral separately gives~\eqref{eq:load-window}.\endgroup{}

In particular, $Z_t=f-P_a\in L^2(b,u;V)$, and differentiation on~$[b,u]$ gives
\begin{equation}\label{eq:load-evolution}
 (\iota P_a)'+A P_a=A'Z+Af\qquad\text{in }L^2(b,u;V')\,.
\end{equation}
By continuity, $\iota P_a=AZ$ at every positive time.

\begingroup\RevisionInk{}For~$1/2\le t\le T$ put~$s=(t-1)_+$. Use~\eqref{eq:load-window} on~$[s,t]$ with~$\delta=1/4$. Since~$\psi(t)=1/4$, we can apply the local estimate~\eqref{eq:kinetic-interval} before using the assumed decay of~$J_1$. This gives
\begin{equation*}
 \|P_a(t)\|_H^2\le C\int_s^t\mathcal D(v)\,dv\le C_M J_1(s)^2\le C_M' E_*(t).
\end{equation*}
Now~$W_t+\Omega_\chi LW=-P_a-2\varpi LW-\varpi'L\chi$ almost everywhere, with the last two terms bounded in~$H$ by~$C\|W\|_H$. This proves~\eqref{loc:accelrate}, including~$e=0$ by uniqueness.\endgroup{}
\end{proof}
\subsubsection{Damping of the chemical potential gradient at fixed material depth}

To bound the residual velocity~$w$ in~$L^\infty(\Omega(t))$, we use the full geometric bound. With~$x=\chi-\Psi_s$, $F=D\chi$, $F_s=D\Psi_s$ and~$n_a=a/|a|$ on the collar, assume that
\begin{equation}\label{loc:stronggeometry}
 \sup_{0\le t\le T}\Big(\|x\|_{C^1}+E_3(x)+\|x\|_{H^3(K_*)}
 +\big\|\sqrt d\,\partial_d[(F-F_s)n_a]\big\|_{L^2_dL^\infty_\omega}\Big)\le k\,.
\end{equation}
The left side is equivalent to~$G_T^{1/2}$ in~\eqref{eq:geometryfront}. In particular, the argument following~\eqref{eq:lift-geometry} shows that~$\chi(t)$ satisfies the geometric hypothesis there at every time for sufficiently small~$k$. Extend the depth~$d=R_*-|a|$ to a smooth radial function on~$B$, with a positive lower bound off the collar. With~$M=M_T$ in~\eqref{eq:rolling-M} bounded above, all constants below are independent of~$T$, the depth and the number of layers.

\begin{proposition}\label{loc:gradpressure}
\begingroup\RevisionInk{}Let a strong solution with data~\eqref{eq:data} satisfy~\eqref{loc:stronggeometry} and the hypotheses of Proposition~\ref{prop:instant-velocity}, with~$0<e\le k^2$. Then the chemical potential satisfies\endgroup{}
\begin{equation}\label{loc:pressure-tail}
 \|d^{m/2} D U(t)\|_2^2+\int_t^T\|d^mDU(v)\|_2^2\,dv
 \le C_M E_*(t)\,,\qquad 0\le t\le T\,.
\end{equation}
The residual velocity satisfies
\begin{equation}\label{loc:physicalsup}
 \|w(t)\|_{H^2(\Omega(t))}+\|w(t)\|_{L^\infty(\Omega(t))}
 \le C_M E_*(t)^{1/2}\,,\qquad 1\le t\le T\,.
\end{equation}
\end{proposition}

\begin{proof}
We first estimate the corrected velocity~$Z=W+X$ on the physical domain. Taking the divergence of the elliptic equation for~$X$ then yields a damping term for~$D_aU$ with rate comparable to~$d^m$.

Write~$u^p=u\circ\chi^{-1}$ for a material field~$u$ and put~$q=\chi_t=P_mW$. For a smooth compactly supported test~$\varphi$ on~$(0,T)\times\mathbb R^3$ we have
\begin{equation*}
 \int_0^T\!\int_{\Omega(t)}\rho(\varphi_t+q^p\cdot\nabla\varphi)\,dy\,dt
 =\int_B\!\int_0^T\frac d{dt}\varphi(t,\chi(t,a))\,dt\,dm=0\,.
\end{equation*}
Thus~$\rho_t+\operatorname{div}(\rho q^p)=0$ on the whole space after extension of the density and the flux by zero. The form~$A$ is invariant under reflection across a meridian plane since~$e_z$ is even and~$L\chi$ is odd under this reflection. The force vanishes on odd tests. Coercivity on the odd part of~$X=A^{-1}G_\chi$ gives~$P_mX=X$. Hence~$q=Z_m-X$ with~$Z_m=P_m Z$.

\medskip
\noindent\emph{Step 1. The elliptic estimate and the time integral of the acceleration.}
Let~$O=\Omega(t)$ and let~$n_O$ be the outward unit normal to~$\partial O$. We have
\begin{equation}\label{loc:physical-lame}
 \|v\|_{H^2(O)}\le C\big(\|\operatorname{div}\sigma(Dv)\|_{L^2(O)}
                 +\|v\|_{H^1(O)}\big)\,,\qquad \sigma(Dv)n_O=0\,.
\end{equation}
\begingroup\RevisionInk{}We interpret the zero traction condition in the weak sense. By Lemma~\ref{round:boundarytrace}, the boundary displacement is~$O(k)$ in~$H^{7/2}$ and hence in~$C^2$. Extend~$x\circ\Psi_s^{-1}|_{\Gamma_s}$ constantly along reference normals with a smooth cutoff. Adding this extension to the identity gives a diffeomorphism~$\Xi:\Omega_s\to O$ with~$\|\Xi-\mathrm{id}\|_{W^{2,\infty}}\le Ck$.

Apply the proof of~\eqref{loc:natural-H2} to~$v\circ\Xi\circ\Psi_s$ on~$B$. The transformed tensor differs from~$C_{\rm ref}$ by~$O(k)$ in~$W^{1,\infty}$, so Korn coercivity modulo the lower-order term, the tangential difference quotient bounds and positivity in the normal direction are uniform. The transformed load is~$-(\det D(\Xi\circ\Psi_s))(\operatorname{div}\sigma(Dv))\circ\Xi\circ\Psi_s$, bounded in~$L^2$ by the physical load norm times a fixed constant. Keeping the full transformed stress on the left gives a right-hand side consisting only of this load. Uniform~$W^{2,\infty}$ bounds on the comparison map and its inverse give~\eqref{loc:physical-lame}.\endgroup{}

For any~$\phi\in H^1(O;\mathbb R^3)$ the axial average~$\int_0^{2\pi} e^{-\theta L}\phi(e^{\theta L} y)\,d\theta/(2\pi)$ pulls back to an admissible test. Equivariance of the fields and isotropy of the stress leave both pairings unchanged by this averaging. Thus~\eqref{eq:corrected-load} gives
\begin{equation*}
 \int_O \sigma(DZ^p):D\phi\,dy=\int_O \rho P_a^p\cdot\phi\,dy\,.
\end{equation*}
This is the weak equation with zero traction. Coercivity gives~$c\|Z\|_V^2\le (P_a,Z)_H\le C\|P_a\|_H\|Z\|_V$. By~\eqref{loc:physical-lame}, reflection symmetry of~$O$, and~$\|\rho P_a^p\|_2^2\le\|\rho\|_\infty\|P_a\|_H^2$, we obtain
\begin{equation*}
 \|Z_m^p\|_{H^2(O)}\le C\|Z^p\|_{H^2(O)}\le C\|P_a\|_H\,.
\end{equation*}

\begingroup\RevisionInk{}Together with~\eqref{eq:rolling-product} this gives, for every~$0\le b\le T$,\endgroup{}
\begin{equation}\label{loc:kinetictail}
 \int_b^T(\|P_a\|_H^2+\|Z^p\|_{H^2}^2)\,dv\le C_M E_*(b)\,.
\end{equation}
The bound at~$b=0$ uses only the initial~$V$ trace of the velocity.

\medskip
\noindent\emph{Step 2. The time derivative of the effective potential.}
Set~$A_0=\Phi\circ\chi$ and~$\vartheta=H_0'(\rho)\circ\chi$, so~$U=\vartheta+A_0-c(t)$. We claim that
\begin{equation}\label{loc:potentialrate}
 \|D(A_{0,t})\|_2\le C J_1\,.
\end{equation}
In the fluid the gradient~$\nabla\Phi$ is uniformly bounded by the local integrability of the gradient of the Newton kernel. In~\eqref{eq:newton-local-term} the Dirac mass gives a constant matrix multiplier. The principal value kernel has a smooth angular part of mean zero. By Calder\'on and Zygmund~\cite[Chapter~I, Theorems~1 and~7]{CZ}, convolution with it is bounded on~$L^q(\mathbb R^3)$ for~$1<q<\infty$. Applying these bounds to the zero extensions and using the continuity equation, we obtain
\begin{equation*}
 \|D^2 V_\rho\|_3\le C\|\rho\|_3\,,\qquad
 \|\partial_t\nabla V_\rho\|_2\le C\|\rho q^p\|_2\,.
\end{equation*}
In the second estimate the multiplier acting on the flux is a constant multiple of~$\xi\otimes\xi/|\xi|^2$. The material chain rule gives
\begin{align*}
 D(A_{0,t})&=F^\top\big[\partial_t\nabla\Phi+(D^2\Phi)q^p\big]\circ\chi
               +(Dq)^\top(\nabla\Phi)\circ\chi\,,\\
 \|D(A_{0,t})\|_2&\le C\big(\|\rho q^p\|_2+|\varpi'|+
               (1+\|\rho\|_3)\|q^p\|_{L^6(O)}+\|Dq\|_2\big)\le C J_1\,.
\end{align*}
To justify the chain rule for weak derivatives, we mollify both the density and the flux in space on~$\mathbb R^3$ with the same kernel. The mollified fields still satisfy the continuity equation. For almost every time the Hessians of the Newton potentials converge in~$L^3$ and the time derivatives of their gradients converge in~$L^2$. The gradients themselves converge uniformly on bounded sets, since they are convolutions of a continuous field. The bounds on~$J$ and~$J^{-1}$ give the same convergences after composition with~$\chi$. The products with~$q^p$ and~$Dq$ are bounded in~$L^2(B)$ by~$C J_1(t)$. Dominated convergence in time therefore proves the derivative formula and~\eqref{loc:potentialrate}.

\medskip
\noindent\emph{Step 3. A weighted estimate for the divergence.}
Put~$D_0=d\circ\chi^{-1}$ on~$O$ and write the pressure as~$\mathfrak p(\vartheta^p)=P(\rho)$. Then~$\mathfrak p'(\vartheta^p)=\rho$ and~$\mathfrak p'(z)\asymp z^{m-1}$ for~$z>0$. The mass identity gives~$\vartheta^p\asymp D_0$ uniformly up to the surface. We subtract a comparison pressure with the same order of vanishing. Choose a compact interval~$I_0\subset(0,\infty)$ containing the range of~$\vartheta^p/D_0$ for all times. Let~$F_0$ be a smooth bounded positive function equal to the identity on a neighborhood of~$I_0$ and constant on each of the two tails of the real line. Set
\begin{equation*}
 z=\frac{c-\Phi}{D_0}\,,\quad
 \widehat\vartheta=D_0 F_0(z)\,,\quad
 \widehat\rho=\mathfrak p'(\widehat\vartheta)\,,\quad
 \pi=\mathfrak p(\vartheta^p)-\mathfrak p(\widehat\vartheta)\,.
\end{equation*}
The Lipschitz bound on~$F_0$ gives~$|\vartheta^p-\widehat\vartheta|\le C|U^p|$. Moreover,
\begin{equation*}
 \nabla(\widehat\vartheta+\Phi)
 =(1-F_0'(z))\nabla\Phi+(F_0(z)-zF_0'(z))\nabla D_0\,.
\end{equation*}
The right side is bounded since~$\nabla D_0$ is bounded and~$F_0'$ has compact support. Where it is nonzero, the distance from~$z$ to~$I_0$ is bounded below, so~$|U^p|=D_0|\vartheta^p/D_0-z|\ge c_1 D_0$. Both enthalpies are comparable to~$D_0$. Hence
\begin{equation*}
 |\pi|+D_0|\rho-\widehat\rho|+D_0|\widehat\rho\nabla(\widehat\vartheta+\Phi)|
 \le C D_0^{m-1}|U^p|\,.
\end{equation*}

Since~$AX=a_\chi(X,\cdot)=G_\chi$, the averaging in Step~1 and~\eqref{eq:force-definition} give~$-\operatorname{div}\sigma(DX^p)=\rho\nabla(\vartheta^p+\Phi)$ on~$O$. Put~$\nu=2\mu+\lambda$, $Q=\nu\operatorname{div} X^p+\pi$ and
\begin{equation*}
 B_2=(\rho-\widehat\rho)\nabla\Phi+\widehat\rho\nabla(\widehat\vartheta+\Phi)\,.
\end{equation*}
Since~$\rho\nabla(\vartheta^p+\Phi)=\nabla\pi+B_2$ and~$\operatorname{div}\operatorname{div}\sigma(DX^p)=\nu\Delta\operatorname{div}X^p$, we have
\begin{equation*}
 \Delta Q=-\operatorname{div} B_2\,,\qquad
 \mathcal B:=\nabla\big(\nu\operatorname{div}X^p+\mathfrak p(\vartheta^p)\big)
              +\rho\nabla\Phi=\nabla Q+B_2\,.
\end{equation*}
By~\eqref{eq:force-lift} and~$\|X\|_V\le Cg$,
\begin{equation*}
 \|Q\|_{2,O}+\|D_0 B_2\|_{2,O}
 \le C\big(\|X\|_V+\|d^{m-1}U\|_2\big)\le Cg\,.
\end{equation*}
\begingroup\RevisionInk{}For any compactly supported Lipschitz cutoff~$\zeta$ in~$O$, test~$\Delta Q=-\operatorname{div}B_2$ by~$\zeta^2 Q$. Young's inequality gives
\begin{equation*}
 \|\zeta\nabla Q\|_2^2
 \le C\big(\|\zeta B_2\|_2^2+\|Q\nabla\zeta\|_2^2\big).
\end{equation*}
To justify the test, we first apply the estimate to interior mollifications of~$Q$ and~$B_2$ near~$\operatorname{supp}\zeta$. Since~$Q,B_2\in L^2_{\rm loc}$, weak compactness gives~$Q\in H^1_{\rm loc}$. Take~$\zeta=(D_0-\epsilon)_+$, with gradient uniformly bounded. Monotone convergence as~$\epsilon\downarrow0$ gives\endgroup{}
\begin{equation}\label{eq:global-divergence}
 \|d\,\mathcal B\circ\chi\|_2
 \le C\big(\|D_0\nabla Q\|_{2,O}+\|D_0B_2\|_{2,O}\big)
 \le Cg\,.
\end{equation}

\medskip
\noindent\emph{Step 4. Damping at fixed material depth.}
The ratio~$d/\vartheta$ stays bounded above and below, and its time derivative cancels a term in the differentiated enthalpy equation. Set
\begin{equation*}
 b_U=\frac d\vartheta D_a U\,,\qquad
 D_q=(\operatorname{div}q^p)\circ\chi\,,\qquad
 \frac{\vartheta_t}{\vartheta}=-\frac{D_q}{m-1}\,,
\end{equation*}
where the last identity follows from~$\rho\circ\chi=\bar R/J$. We justify differentiation on the whole ball. By Proposition~\ref{axis:reduction} and~\eqref{loc:anisotropic}, $F\in H^1(0,T;H^1(B)\cap L^\infty(B))$. The space~$H^1(B)\cap L^\infty(B)$ is an algebra, and~$J$ has a positive lower bound. The identities
\begin{equation*}
 \vartheta=H_s(J_s/J)^{1/(m-1)}\,,\qquad
 \frac d\vartheta=\frac d{H_s}(J/J_s)^{1/(m-1)}
\end{equation*}
give~$D_a\vartheta\in H^1_tL^2$ and~$d/\vartheta\in H^1_tL^\infty$, since~$H_s=h(s)\circ\Psi_s\in W^{1,\infty}$ and~$d/H_s$ is bounded. Also, $q\in L^2(0,T;\mathcal X)$ gives~$D_q=\operatorname{tr}(F^{-1}D_a q)\in L^2_t(H^1\cap L^\infty)$, so the spatial product rule applies to~$\vartheta D_q$. By Step~2, $D_a A_0\in H^1_t L^2$. Its trace at zero is the gradient of the initial potential by the kernel estimate preceding~\eqref{eq:chemical-modulus} applied between~$\chi(t)$ and~$\chi(0)$. Thus on the given finite interval~$b_U\in H^1(0,T;L^2(B))$ with the trace given by the initial data.

Since~$D_a U=D_a\vartheta+D_a A_0$, we have
\begin{align*}
 \partial_t b_U
 &=\frac d\vartheta\left(D_a\vartheta_t+D_a A_{0,t}+\frac{D_q}{m-1}D_a U\right)\\
 &=-\frac d{m-1}D_aD_q+
    \frac d\vartheta\left(\frac{D_q}{m-1}D_a A_0+D_a A_{0,t}\right)\,.
\end{align*}
Use~$q=Z_m-X$ and the identity
\begin{equation*}
 F^\top(\mathcal B\circ\chi)
 =\nu D_a\big((\operatorname{div}X^p)\circ\chi\big)+(\rho\circ\chi)D_a U\,.
\end{equation*}
We obtain
\begin{align}
 \partial_t b_U+\Lambda b_U&=R_U\,,\qquad
 \Lambda=\frac{\vartheta(\rho\circ\chi)}{(m-1)\nu}\asymp d^m\,,\label{eq:enthalpy-damping}\\
 R_U&=\frac d{m-1}\left[\frac1\nu F^\top(\mathcal B\circ\chi)
       -D_a\big((\operatorname{div}Z_m^p)\circ\chi\big)\right]\notag\\
 &\quad+\frac d\vartheta\left(\frac{D_q}{m-1}D_a A_0+D_a A_{0,t}\right)\,.\notag
\end{align}
\begingroup\RevisionInk{}The first two terms of~$R_U$ are controlled in~$L^2$ by~\eqref{eq:global-divergence} and the~$H^2$ estimate in Step~1. For the others use~$\|D_a A_0\|_\infty\le C$, $\|D_q\|_2\le C J_1$, and~\eqref{loc:potentialrate}. Thus~\eqref{loc:kinetictail} and~\eqref{eq:energy-tail} give\endgroup{}
\begin{equation}\label{loc:shellrhs}
 \|R_U(t)\|_2^2\le C\big(J_1(t)^2+\|Z^p(t)\|_{H^2}^2\big)\,,\qquad
 \int_t^T\|R_U(v)\|_2^2\,dv\le C_M E_*(t)\,.
\end{equation}

\medskip
\noindent\emph{Step 5. The boundary layer and the initial value.}
For~$0<\delta\le\delta_c$ with~$\{d<2\delta_c\}$ in the collar we claim that
\begin{equation}\label{loc:layer-initial}
 \int_{\{d<\delta\}}|b_U(t)|^2\,da\le C k^2\delta\quad(0\le t\le T)\,,\qquad
 \|d^{m/2}b_U(0)\|_2^2\le Ce\,.
\end{equation}
\begingroup\RevisionInk{}With~$B_3=F-F_s$, differentiating~$\vartheta=H_s(J_s/J)^{1/(m-1)}$ gives~$|D(\vartheta-H_s)|\le C(|B_3|+d|DB_3|)$. Since~$H_s+\Phi_s\circ\Psi_s$ is constant, the potential estimate preceding~\eqref{eq:chemical-modulus} gives
\begin{equation*}
 |DU|\le C\big(\|x\|_{C^1}+d|DB_3|\big).
\end{equation*}
We apply the estimate following~\eqref{loc:mixed-column} with~$G_T^{1/2}\le Ck$ and use~$d\le\sqrt\delta\sqrt d$ for~$0<d<\delta$. Combining the resulting estimate with the interior bound gives
\begin{equation}\label{loc:morrey-chem}
 \|DU\|_{L^2((0,\delta);L^\infty_\omega)}\le Ck\sqrt\delta,\qquad
 \|DU\|_{L^6(K_*)}\le Ck .
\end{equation}
The first estimate holds up to the full collar width. As~$d/\vartheta\asymp1$, this gives the layer bound in~\eqref{loc:layer-initial}. At zero, \eqref{axis:initial} gives~$\|x(0)\|_{H^2}+\|x(0)\|_{C^1}\le C\sqrt e$, hence~$\|DU(0)\|_2\le C\sqrt e$. This proves the second bound.\endgroup{}

\begingroup\RevisionInk{}Let~$\mathcal E=\|d^{m/2}b_U\|_2^2$ and~$N=\|d^m b_U\|_2^2$. Test~\eqref{eq:enthalpy-damping} by~$d^m b_U$ and split~$\mathcal E$ at depth~$\delta$ using~\eqref{loc:layer-initial}. Since~$\Lambda\ge c d^m$,
\begin{equation*}
 \mathcal E'+cN\le C\|R_U\|_2^2,\qquad
 \mathcal E\le\delta^{-m}N+C k^2\delta^{m+1}.
\end{equation*}
The source~$C\|R_U\|_2^2$ satisfies the integral hypothesis of Lemma~\ref{lem:forced-decay} by~\eqref{loc:shellrhs}. As~$d/\vartheta\asymp1$, \eqref{eq:forced-decay} gives~\eqref{loc:pressure-tail}.\endgroup{}

\begingroup\RevisionInk{}For~$I=[b,b+\Delta]\cap[0,T]$, $0\le b\le T$, $\Delta\ge1$, write~$D_{b,\Delta}=\min(\Delta,t_0+b)$. Then~$\int_I E_*(t)\,dt\le C E_*(b)D_{b,\Delta}$ by monotonicity and direct integration on~$[b,\infty)$. Interpolate the two terms of~\eqref{loc:pressure-tail} on~$I\times B$ with~$\theta=2/m$, so~$2m-2=(1-\theta)2m+\theta m$. This gives
\begin{equation*}
 \int_I\|d^{m-1}D_a U\|_2^2\,dt
 \le C_M E_*(b)^{1-\theta}\left(\int_I E_*(t)\,dt\right)^\theta
 \le C_M' E_*(b)D_{b,\Delta}^{2/m}.
\end{equation*}\endgroup{}
Since~$AW=\iota P_a-G_\chi$ and the moments of~$W$ vanish, the physical equation is
\begin{equation*}
 -\operatorname{div}\sigma(Dw)=\rho P_a^p-\rho\nabla U^p
 \quad\text{on }O\,,\qquad \sigma(Dw)n_O=0\quad\text{on }\partial O\,.
\end{equation*}
The force satisfies~$(\rho\nabla U^p)\circ\chi=(\bar R/J)F^{-\top}D_aU$. Thus~\eqref{loc:physical-lame} and~$\bar R\asymp d^{m-1}$ give
\begin{equation*}
 \|w\|_{H^2(\Omega(t))}^2
 \le C_M\big(\|d^{m-1}D_aU\|_2^2+\|P_a\|_H^2+\|W\|_{H^1}^2\big)\,.
\end{equation*}
\begingroup\RevisionInk{}By~\eqref{loc:kinetictail} and~\eqref{eq:energy-tail}, the last two terms have integral at most~$C_M E_*(b)$ on~$I$. As~$D_{b,\Delta}\ge1$, we conclude that\endgroup{}
\begin{equation}\label{eq:pressure-window}
 \int_I\big(\|d^{m-1}D_aU\|_2^2+\|w\|_{H^2(\Omega(t))}^2\big)\,dt
 \le C_M E_*(b)D_{b,\Delta}^{2/m}\,.
\end{equation}
For dyadic~$A\ge1$ let~$I_A=[0,T]\cap\{A\le1+t<2A\}$. On a nonempty~$I_A$ take~$b=A-1$ and~$\Delta=A$. Since~$E_*(A-1)\le k^2 A^{-p}$ and~$p-2/m=1-1/m$, \eqref{loc:pressure-tail} and~\eqref{eq:pressure-window} give
\begin{equation}\label{eq:uncommuted-return}
 \begin{aligned}
 \|d^m DU\|_{L^2(I_A\times B)}^2&\le C_M k^2 A^{-p}\,,\\
 \|\bar R DU\|_{L^2(I_A\times B)}^2&\le C_M k^2 A^{-(1-1/m)}\,.
 \end{aligned}
\end{equation}

\medskip
\noindent\emph{Step 6. The physical velocity.}
\begingroup\RevisionInk{}The same elliptic estimate in Step~5 applies at every~$t\ge1/2$ in the interval. Indeed, the proof of Proposition~\ref{loc:accel} gives~$\iota P_a=AZ$ and~$\|P_a(t)\|_H^2\le C_M E_*(t)$ for the continuous representative, so~\eqref{eq:force-definition} gives the equation pointwise in time. As~$m-1\ge m/2$, \eqref{loc:pressure-tail} and~\eqref{eq:H1-velocity} bound the remaining squared norms by~$C_M E_*(t)$. The maps in Step~1 give a uniform~$H^2\hookrightarrow L^\infty$ embedding, proving~\eqref{loc:physicalsup}.\endgroup{}
\end{proof}
\subsubsection{Uniform control of the velocity gradient on unit intervals}

We use a local gradient estimate for both the velocity and the elliptic response to the restoring force. For a scalar pressure in divergence form, subtracting the pressure at the center of each ball makes the contributions of the annuli summable.

Fix~$O=\Omega(t)$ with the uniform charts of Step~1 of Proposition~\ref{loc:gradpressure}. On~$H^1(O;\mathbb R^3)$ let~$\mathcal S_O$ denote the inverse associated with the coercive form
\begin{equation*}
 (w,z)\longmapsto\int_O\big(\sigma(Dw):Dz+w\cdot z\big)\,dy\,.
\end{equation*}
Korn's inequality gives a uniform bound from the dual space into~$H^1$. We work on the full space because the balls used for localization may have centers off the axis. The tensor source~$\operatorname{div}_N M$ acts by
\begin{equation*}
 \langle\operatorname{div}_N M,z\rangle=-\int_O M:Dz\,dy
 \qquad\big(M\in L^2(O;\mathbb R^{3\times3})\big)\,.
\end{equation*}
This definition retains the boundary term for~$z$ of nonzero trace.

Choose a common chart radius~$0<R_c\le1$. Write~$B_R^O(y)=B_R(y)\cap O$ and set
\begin{align*}
 \mathfrak b_R(f)&=\sup_{y\in\overline O}\|f\|_{L^2(B_R^O(y))}\,,\qquad
 \mathfrak c_R(f)=\sup_{y\in\overline O}\|f\|_{L^1(B_R^O(y))}\,,\\
 \mathfrak d(f)&=\|f\|_{2,O}+\sum_R R^{-1/2}\mathfrak b_R(f)\,,\\
 \mathfrak n(f)&=\|f\|_{2,O}+\sup_{0<R\le R_c}R^{-1}\mathfrak b_R(f)\,.
\end{align*}
The sum runs over~$R=2^{-j}R_c$, $j\ge0$. For a continuous scalar function~$u$ on~$\overline O$ write~$\omega_u(R)=\sup_{|x-y|\le R}|u(x)-u(y)|$.

\begin{lemma}[Local estimates for the Lam\'e system]\label{lem:local-lame}
Let~$\mathfrak d(f)<\infty$ and~$u\in C^\alpha(\overline O)$ for some~$0<\alpha<1$. Then
\begin{align}
 &\|D\mathcal S_O(f+\operatorname{div}_N(u\,\mathrm{Id}))\|_\infty\notag\\
 &\quad\le C_s\left(\|f\|_1+\|u\|_\infty+
 \sum_R\left[\min\big\{R^{-2}\mathfrak c_R(f),R^{-1/2}\mathfrak b_R(f)\big\}
              +\omega_u(R)\right]\right)\,.\label{eq:patch-sum}
\end{align}
In particular, every weak solution of~$-\operatorname{div}\sigma(Dv)=f$ with zero traction satisfies
\begin{align}
 \|Dv\|_\infty&\le C_s\big(\mathfrak d(f)+\|v\|_{H^1(O)}\big)\,,\label{eq:annuli-gradient}\\
 \|Dv\|_\infty&\le C_s\big(\mathfrak n(f)+\|v\|_{H^1(O)}\big)\,.\label{eq:morrey-lame}
\end{align}
\end{lemma}

\begin{proof}
To estimate solutions with no source near the center of a ball, we use the pointwise estimate following Theorem~1.5 in~\cite[p.~658, (1-22)]{Shen}. Let~$D_R$ be a boundary patch of size~$R$ centered at~$y_0\in\partial O$ with physical boundary portion~$\Gamma_R$. We denote the smaller concentric patch by~$D_{cR}$, where~$0<c<1$ is fixed. For an equation with body force~$F_1$ and traction~$g_1$ on~$\Gamma_R$, scaling the estimate on a unit patch gives
\begin{equation}\label{eq:r4-shen-patch}
 \begin{aligned}
 \|Dw\|_{L^\infty(D_{cR})}
 &\le C_s\big(R^{-5/2}\|w\|_{L^2(D_R)}
       +R^{1-3/p_1}\|F_1\|_{L^{p_1}(D_R)}\\
 &\hspace{22mm}{}+\|g_1\|_{L^\infty(\Gamma_R)}
       +R^{\alpha_1}[g_1]_{C^{\alpha_1}(\Gamma_R)}\big)\,.
 \end{aligned}
\end{equation}
Under the change of variables~$y=y_0+Rz$, the rescaled field~$w(y_0+Rz)$ has body force~$R^2F_1(y_0+Rz)$ and traction~$Rg_1(y_0+Rz)$. The volume element acquires the factor~$R^3$, and the gradient scales by~$R$. The comparison maps above give boundary graphs with uniform~$C^{1,1/2}$ bounds after rescaling. We take~$p_1=6>3$ and~$\alpha_1=1/4<1/2$. The constant Lam\'e tensor is smooth and periodic, has the elasticity symmetries and is positive definite on symmetric matrices by~$\mu>0$ and~$\lambda+2\mu/3>0$. These are the coefficient hypotheses for the pointwise estimate. On balls in the interior we use the corresponding interior estimate. For example, on the unit ball the interior~$W^{2,6}$ estimate on two nested balls, preceded by the interior~$H^2$ estimate and~$H^2\hookrightarrow L^6$, gives the same bound without the traction terms.

For each~$y\in\overline O$ we may take the data on~$B_R^O(y)$ and estimate the gradient on~$B_{cR}^O(y)$ for some fixed~$c>0$. Indeed, if~$y$ lies at distance at least~$\epsilon R$ from the boundary, use an interior ball of radius~$\epsilon R$. Otherwise use a graph centered at a nearest boundary point. By the uniform graph bounds, the chart can be chosen inside~$B_R(y)$ so that its smaller patch contains~$B_{cR}^O(y)$ for~$\epsilon$ and then~$c$ sufficiently small.

Let~$w$ solve the homogeneous shifted Lam\'e equation on~$B_R^O(y)$, with zero traction on the physical boundary in that ball. We claim that
\begin{equation}\label{eq:att-homogeneous}
 \|w\|_{L^\infty(B_{cR}^O(y))}+R\|Dw\|_{L^\infty(B_{cR}^O(y))}
 \le C_s R^{-3/2}\|w\|_{L^2(B_R^O(y))}\,.
\end{equation}
Test with~$\zeta^2 w$, where~$\zeta$ is supported in~$B_R(y)$, equals one on~$B_{R/2}(y)$ and satisfies~$|D\zeta|\le C/R$. Positivity on symmetric matrices and Young's inequality give
\begin{equation*}
 \int_O\zeta^2\big(|\operatorname{sym}Dw|^2+|w|^2\big)\,dy
 \le C\int_O |D\zeta|^2|w|^2\,dy\,.
\end{equation*}
Korn's inequality on~$\zeta w$ and Sobolev embedding yield~$\|\zeta w\|_6\le C_s R^{-1}\|w\|_{L^2(B_R^O(y))}$. In~\eqref{eq:r4-shen-patch} or its interior version use the body force~$-w$ on the smaller patch. The contribution of this term is at most~$C_sR^{-1/2}\|w\|_{L^2(B_R^O(y))}$. This proves the gradient bound after reducing~$c$. The mean on the smaller patch and the gradient bound give the estimate for~$w$.

Fix~$y\in\overline O$. For a body force~$f_R\in L^2(O)$ supported outside~$B_{R/2}(y)$ we have
\begin{equation}\label{eq:att-separated}
 \|D\mathcal S_O f_R\|_{L^\infty(B_{c_0R}^O(y))}
 \le C_s R^{-2}\|f_R\|_{1,O}
\end{equation}
for a fixed~$c_0>0$. To see this, take~$g_0$ of unit~$L^2$ norm supported in~$B_{R/4}^O(y)$. By coercivity and Sobolev embedding, $\|\mathcal S_Og_0\|_{H^1}\le C_s\|g_0\|_{6/5}\le C_sR$. Every ball of radius~$R/8$ centered on~$\operatorname{supp}f_R$ is disjoint from~$\operatorname{supp}g_0$. Thus by~\eqref{eq:att-homogeneous},
\begin{equation*}
 \|\mathcal S_Og_0\|_{L^\infty(\operatorname{supp}f_R)}
 \le C_s R^{-1/2}\|\mathcal S_Og_0\|_6\le C_s R^{1/2}\,.
\end{equation*}
By self-adjointness, $\|\mathcal S_O f_R\|_{L^2(B_{R/4}^O(y))}\le C_s R^{1/2}\|f_R\|_1$. The gradient bound in~\eqref{eq:att-homogeneous} gives~\eqref{eq:att-separated}.

The contribution of~$f$ on the annulus~$R/2<|\cdot-y|<R$ to the gradient is therefore at most~$C_sR^{-2}\mathfrak c_R(f)$. The second bound in the minimum in~\eqref{eq:patch-sum} follows since~$\mathfrak c_R(f)\le C R^{3/2}\mathfrak b_R(f)$. The part outside~$B_{R_c}(y)$ contributes at most~$C_s\|f\|_1$. To sum, take the average of~$|D\mathcal S_O f|$ on~$B_r^O(y)$ for~$r<c_0R_c$. Retain the annuli with~$c_0R\ge r$. The remaining source~$f_*$ is supported in the ball of the first omitted radius~$R\asymp r$. As~$|B_r^O(y)|\ge c_s r^3$, its contribution to the average is at most
\begin{equation*}
 C_s r^{-3/2}\|\mathcal S_O f_*\|_{H^1}
 \le C_s r^{-3/2}\|f_*\|_{6/5}
 \le C_s R^{-1/2}\mathfrak b_R(f)\longrightarrow0\,.
\end{equation*}
Here we used~$\mathfrak d(f)<\infty$. Lebesgue differentiation proves~\eqref{eq:patch-sum} for~$u=0$. In particular, $\|D\mathcal S_O l\|_\infty\le C_s\|l\|_6$ since~$\mathfrak b_R(l)\le C R\|l\|_6$.

For the tensor part separate the constant value at~$y$. Put~$l(x)=-u(y)x/(2\mu+3\lambda)$. Since~$\sigma(Dl)=-u(y)\mathrm{Id}$, the weak equation gives
\begin{equation*}
 \mathcal S_O\operatorname{div}_N(u(y)\mathrm{Id})=l-\mathcal S_O l\,.
\end{equation*}
Its gradient is bounded by~$C_s\|u\|_\infty$ by the estimate for~$l$ just proved. Restrict~$(u-u(y))\mathrm{Id}$ to each annulus before applying~$\operatorname{div}_N$. The solution~$w_R$ for this tensor satisfies
\begin{equation*}
 \|w_R\|_{H^1}\le C_s R^{3/2}\omega_u(R)\,,\qquad
 \|Dw_R\|_{L^\infty(B_{c_0R}^O(y))}
 \le C_s R^{-3/2}\|w_R\|_6\le C_s\omega_u(R)
\end{equation*}
by coercivity and~\eqref{eq:att-homogeneous}. The exterior tensor contributes at most~$C_s\|u\|_\infty$ by the same estimates at fixed radius. For the innermost ball the first bound, multiplied by~$C_s r^{-3/2}$ as above, gives~$C_s\omega_u(R)\to0$. This proves~\eqref{eq:patch-sum}.

Finally, write~$v=\mathcal S_O(f+v)$ and use~$\mathfrak d(v)\le C_s\|v\|_6$. This gives~\eqref{eq:annuli-gradient}. Since~$\mathfrak b_R(f)\le R\mathfrak n(f)$ and~$\sum_R R^{1/2}<\infty$, we have~$\mathfrak d(f)\le C_s\mathfrak n(f)$. This proves~\eqref{eq:morrey-lame}.
\end{proof}

\begin{proposition}\label{prop:morrey-kinetic}
Fix a reference star satisfying~\eqref{eq:gapfront}. There exists~$k_0>0$ such that every strong solution on~$[0,T]$ with data~\eqref{eq:data} for which~\eqref{loc:stronggeometry} holds and~$e\le k^2\le k_0^2$ satisfies
\begin{equation*}
 M\le C_s(k^2+e)
\end{equation*}
for~$M$ in~\eqref{eq:rolling-M}. The constant is independent of~$T$.
\end{proposition}

\begin{proof}
The case~$e=0$ follows from uniqueness. Let~$e>0$. We first estimate the restoring force at every radius. We then use the acceleration bound away from the initial time and the local existence estimate near zero.

\medskip
\noindent\emph{Step 1. The force from the density.}
\begingroup\RevisionInk{}Set~$O=\Omega(t)$ and~$b=\rho\nabla U^p$ on~$O$. We claim that~$\mathfrak n(b)\le C_s k$.\endgroup{}

For~$E_R=\chi^{-1}(B_R^O(y))$ we have~$\operatorname{diam}E_R\le C_s R$. Hence~$E_R$ has angular area at most~$C_sR^2$ on every collar sphere. By~\eqref{loc:morrey-chem} and H\"older's inequality on~$K_*$,
\begin{equation*}
 \|D_aU\|_{2,E_R}^2\le C_s R^2
 \left(\int_{\rm collar}\|D_aU(d,\cdot)\|_\infty^2\,dd
                 +\|D_aU\|_{L^6(K_*)}^2\right)\le C_s k^2R^2\,.
\end{equation*}
Since~$b\circ\chi=(\rho\circ\chi)F^{-\top}D_a U$ and~$\rho\circ\chi\asymp d^{m-1}$, this proves the claim by a finite cover at radius~$R_c$.

To integrate the force bound in time, we also use the decay of the weighted gradient of~$U$. Put~$\mathfrak p=\|d^m D_aU\|_2$. On~$E_R$, H\"older's inequality gives
\begin{align}
 \|d^{m-1}D_aU\|_{2,E_R}
 &\le\|D_aU\|_{2,E_R}^{1/m}\mathfrak p^{1-1/m}\,,\notag\\
 \mathfrak b_R(b)&\le C_s\min\big\{kR,(kR)^{1/m}\mathfrak p^{1-1/m}\big\}\,.\label{eq:force-on-balls}
\end{align}
If~$\mathfrak p=0$, then~$b=0$. Otherwise split the series at~$R=\mathfrak p/k$. Since~$1/m<1/2$, the two geometric sums satisfy
\begin{align}
 \mathfrak d(b)&\le C_s\left(
 k\sum_{R\le\mathfrak p/k}R^{1/2}
 +k^{1/m}\mathfrak p^{1-1/m}
       \sum_{R>\mathfrak p/k}R^{1/m-1/2}\right)
 \le C_s'\sqrt{k\mathfrak p}\,.\label{eq:annuli-minimum}
\end{align}
If~$\mathfrak p/k\ge R_c$, only the first sum occurs. The term~$\|b\|_2$ is included by the same finite cover.

\medskip
\noindent\emph{Step 2. The acceleration and the continuity argument.}
\begingroup\RevisionInk{}For~$0\le S\le T$ suppose~$M_S\le1$ in~\eqref{eq:kinfront}. Propositions~\ref{prop:instant-velocity}--\ref{loc:gradpressure} apply on~$[0,S]$ with fixed constants by~\eqref{eq:wet-comparison}, \eqref{eq:force-lift}, \eqref{eq:weak-lyapunov} and the initial bounds. Use the zero-traction equation of Step~5 in Proposition~\ref{loc:gradpressure} with load~$\rho P_a^p-b$. At almost every positive time~$\mathfrak d(\rho P_a^p)\le C_s\|\rho P_a^p\|_6\le C_s\|P_a\|_V$. Hence~\eqref{eq:annuli-gradient} and~\eqref{eq:annuli-minimum} give\endgroup{}
\begin{equation*}
 \|D_aW\|_\infty^2\le C_s\big(J_1^2+\|P_a\|_V^2+k\mathfrak p\big)\,.
\end{equation*}

Take~$0<\tau\le1$ in the common interval of Lemma~\ref{loc:entry} on which the initial bound for~$G_\tau+M_\tau$ holds. For~$\tau/2\le u\le S$ apply~\eqref{eq:load-window} on~$[u-\tau/2,S]$ with~$\delta=\tau/2$. By~\eqref{loc:kinetictail}, \eqref{eq:rolling-product}, and~$E_*(u-\tau/2)\le 2^p E_*(u)$,
\begin{align}
 \int_u^S\|P_a\|_V^2\,dv
 &\le \frac{C_s}\tau\int_{u-\tau/2}^u\|P_a\|_H^2\,dv
     +C_s\int_{u-\tau/2}^S\ell^2J_1^2\,dv
 \le C_{s,\tau} E_*(u)\,.\label{eq:positive-load-tail}
\end{align}
If~$0\le u<\tau/2$, the initial estimate bounds the integral of~$\|D_aW\|_\infty^2$ from~$u$ to~$\min(\tau/2,S)$ by~$C_s e\le C_s' E_*(u)$. If~$S>\tau/2$, we apply~\eqref{eq:positive-load-tail} on~$[\tau/2,S]$. The choice of~$\tau$ depends only on the reference star.

Apply~\eqref{eq:tail-powers} to~$\mathfrak p^2$ with~$r=1/2$, using~\eqref{loc:pressure-tail}. For every~$0\le u\le S$ we obtain
\begin{align}
 \int_u^S\|D_aW\|_\infty^2\,dv
 &\le C_s\left(E_*(u)+k\int_u^S\mathfrak p(v)\,dv\right)\notag\\
 &\le C_s'\big(E_*(u)+k\sqrt{(t_0+u)E_*(u)}\big)
 \le C_s''k^2(t_0+u)^{-1/(2m)}\,.\label{eq:velocity-gradient-tail}
\end{align}
In particular, $M_S\le C_s k^2$ whenever~$M_S\le1$.

\begingroup\RevisionInk{}Splitting each unit interval at~$S$ gives~$0\le M_{S'}-M_S\le\int_S^{S'}\|D_aW\|_\infty^2\,dv$ for~$S\le S'\le T$. Hence~$M_S$ is continuous by~\eqref{loc:anisotropic}. Since~$M_0=0$, choosing~$C_s k_0^2<1/2$ excludes a first crossing of one. Thus~$M_T\le C_s k^2$ and~\eqref{eq:positive-load-tail}, \eqref{eq:velocity-gradient-tail} hold with~$S=T$.\endgroup{}
\end{proof}
\begin{proof}[Completion of the proof of Theorem~\ref{thm:main}]
Lemma~\ref{loc:entry}, Proposition~\ref{axis:reduction}, and the estimates following Corollary~\ref{loc:logtime} give the common existence interval~$[0,\tau]$ and the bound on~$G_\tau+M_\tau$. The corollary gives the logarithmic lower bound for~$T_{\max}$. When~$e=0$, uniqueness identifies the solution in rotating coordinates with the equilibrium.

Suppose~$0<e\le e+G_T\le k^2\le k_0^2$. We have~\eqref{loc:stronggeometry} with~$C_s k$ in place of~$k$, where~$C_s\ge1$. This replaces~$t_0$ by~$C_s^{2/p}t_0$, so the two functions~$E_*$ are comparable. Take~$k_0$ small enough for the preceding estimates to apply with this change. The initial energy estimate following~\eqref{eq:physical-dissip} gives~$Y(0)\le C_s e$. Proposition~\ref{axis:reduction} gives~$W\in C_t V$ and~$\|W(0)\|_V^2\le C_s e$. By~\eqref{eq:wet-comparison}, \eqref{eq:force-lift}, and~\eqref{eq:weak-lyapunov}, Proposition~\ref{prop:bulk-decay} gives~\eqref{eq:main-rate}.

\begingroup\RevisionInk{}Proposition~\ref{prop:morrey-kinetic} yields~$M_T\le C_s(e+k^2)$ on this same interval. Thus~\eqref{eq:H1-velocity} and~\eqref{loc:physicalsup} hold with fixed constants, the latter for~$1\le t\le T$.\endgroup{}

\begingroup\RevisionInk{}The first part of Appendix~\ref{app:rates} follows from the estimates on finite intervals in Sects.~\ref{sec:physical-observables} and~\ref{sec:amplitude}. Indeed, \eqref{eq:wet-comparison} and~\eqref{eq:main-rate} give~\eqref{eq:obs-internal}. Together with~\eqref{loc:actual} and~\eqref{loc:stronggeometry} this gives the density and moment bounds by Propositions~\ref{pr:obs-basic} and~\ref{pr:obs-holder}. With~$M_\Gamma,A_\Gamma$ as in Appendix~\ref{app:rates}, Lemma~\ref{round:boundarytrace} gives~$M_\Gamma\le C_s k$. Thus~\eqref{eq:amplitude-distance} (using~\eqref{eq:amplitude} with~$r=m+1$) gives the volume bound and bounds both Hausdorff distances and the supremum of the surface height by~$C_s A_\Gamma$. The bounds for the normals and curvatures follow from~\eqref{eq:obs-curvature}.

On~$\Omega(t)$, the first part of Proposition~\ref{pr:obs-flow} and~\eqref{eq:H1-velocity} bound~$u-\omega_*Ly$ by~$C_s E_*^{1/2}$ in~$L^a$ for~$1\le a\le6$, extending to~$a\le\infty$ for~$t\ge1$ by~\eqref{loc:physicalsup}. For the zero extensions use the sharper volume bound above in place of~\eqref{eq:obs-momvol}. The additional term is at most~$C_s(k^{m-1}E_*)^{1/(ar)}$ for every finite~$a\ge1$.\endgroup{}
\end{proof}

\section{The viscous response and unweighted force estimates}\label{round:response}

\begingroup\RevisionInk{}We first estimate the angular derivatives of the velocity and the force. To estimate the displacement, we solve the coupled viscous and gyroscopic equation on the full vector space and then take the meridional component of its solution. The order of these operations matters since rotation couples the meridional and azimuthal velocities.

At depth~$d$ the relaxation kernel~$d^m e^{-td^m}$ has unit mass and relaxes on the time scale~$d^{-m}$. To prove~\eqref{eq:I}, we combine a scalar equation along each material ray with an interior estimate for the pressure. In Sect.~\ref{round:pressure}, we prove~\eqref{eq:II} on dyadic time intervals and estimate the initial terms by~\eqref{pul:material-gravity} and~\eqref{eq:true-inertial-five}. The bound~\eqref{delay:front} lets us split~$F_t$ into a term with a common integrable majorant and a term bounded by~$C_s k d^m e^{-c_0td^m}$. We use this decomposition to estimate the displacement and the enthalpy near the free surface.\endgroup{}

On the interval of existence in Theorem~\ref{thm:main}, we set~$k^2=e+G_T$ and~$f=\bar R F^{-\top}DU$, where~$U$ is defined by~\eqref{eq:chemical-center}. We work on the fixed outer collar~$S=\{0<d<h_c\}$ of~\eqref{eq:geometryfront} and compact axisymmetric interior regions~$K_F,K_1$ with positive-density neighborhoods compactly contained in the interior of~$K_*$. Each region contains a central ball and~$K_F$ overlaps~$S$ so that~$K_F\cup S$ covers the interior of~$B$. For~$r=R_*-d$ put
\begin{equation*}
 J_0 f(r,\omega)=r^{-2}\int_r^{R_*}v^2 f(v,\omega)\,dv\,.
\end{equation*}
Define
\begin{align*}
 D_T&=\int_0^T\big(E_3(W)^2+\|DW\|_\infty^2\big)\,dt\,,\\
 \bar Q_T&=\int_0^T\big(\|f\|_{L^2_dH^2_\omega(S)}^2+
                \|f\|_{H^2(K_F)}^2+\|f\|_{H^1(K_1)}^2\big)\,dt\,,\\
 D_{2,T}&=\int_0^T\|\partial_d J_0 f\|_{L^2_d H^2_\omega(S)}^2\,dt\,.
\end{align*}

For each~$\epsilon>0$, if~$k$ is sufficiently small, we prove
\begin{equation}\tag{I}\label{eq:I}
 \begin{aligned}
 D_T&\le C_0(e+\bar Q_T)\,,\\
 \bar Q_T+D_{2,T}&\le C_{s,\epsilon}e+\epsilon G_T+
              (\epsilon+C_s k^2)(D_T+\bar Q_T)\,.
 \end{aligned}
\end{equation}
We prove~\eqref{eq:I} and deduce the unweighted dissipation bound~\eqref{eq:truepositive} in the proof of Theorem~\ref{thm:unweightednew}.

\subsection{Angular dissipation and interior estimates for the force}\label{sec:attack-kinetic}

\begingroup\RevisionInk{}The force~$f$ is measured per unit reference volume. To obtain the force~$f^p$ per unit physical volume, we use the change of variables~$dy=J\,da$. Hence
\begin{equation*}
 f^p=(f/J)\circ\chi^{-1}=\rho\nabla\Theta,\qquad
 \Theta=H_0'(\rho)+\Phi-c_*=\Theta_\chi\circ\chi^{-1}-c_*
\end{equation*}
with~$c_*$ constant. Use separate cutoffs for~$K_F$ and~$K_1$. On the interval of Theorem~\ref{thm:main} with~$k^2=e+G_T$ sufficiently small write\endgroup{}
\begin{equation*}
 \|z\|_{A^j}^2=\sum_{|I|\le j}\|\mathcal R_I z\|_{L^2(B)}^2\,,\qquad
 E_j(z)^2=\sum_{|I|\le j}\|\mathcal R_I z\|_{H^1(B)}^2\,.
\end{equation*}
We sum over all ordered products, including the identity. We also use~$E_j$ for the space of~$H^1$ fields with finite norm~$E_j(\cdot)$. Componentwise rotations and simultaneous rotations on coordinates and vector components give equivalent norms. Individual differentiated fields need not be axisymmetric.

\begin{proposition}\label{prop:attack-kinetic}
Under the preceding assumptions,
\begin{gather}
 D_T\le C_s\left(e+\int_0^T\big(\|f\|_{A^2}^2+\|f\|_{H^1(K_F)}^2\big)\,dt\right)
       \le C_0(e+\bar Q_T)\,,\label{eq:attack-kinetic}\\
 \sum_{K'\in\{K_F,K_1\}}\int_0^T
       \big(\|f\|_{H^2(K')}^2+\|W\|_{H^3(K')}^2\big)\,dt
 \le C_s e\,.\label{eq:attack-core}
\end{gather}
These estimates hold in the full angular and depth norms. The constants depend only on the reference star, the fixed interior regions and their neighborhoods, uniformly in~$T$ and in the truncation parameters.
\end{proposition}

\begin{proof}
\begingroup\RevisionInk{}The conclusion for~$e=0$ follows from uniqueness. We assume that~$e>0$.\endgroup{}

\paragraph{Finiteness of the force integral.}
\begingroup\RevisionInk{}On the collar, $\chi\in C_t\mathcal X$ gives~$F\in L^\infty_t L^2_dH^3_\omega$ and, by commuting~$d\partial_d$ and two rotations through~$D\chi$,
\begin{equation*}
 dF\in L^\infty_t H^1_dH^2_\omega,\qquad dDF\in L^\infty_t L^2_dH^2_\omega .
\end{equation*}
The derivative of~$\bar R^\gamma$ is~$O(d^{m-1})$ through two angular derivatives. The remaining pressure terms have the form~$d^{m-2}(dC_1(F))(dDF)$ up to fixed multipliers, where~$C_1$ is a smooth tensor function on the compact range of~$F$. At each depth, the chain rule and~$\|\nabla_\omega F\|_4^2\le C\|F\|_\infty\|F\|_{H^2_\omega}$ give
\begin{equation*}
 d\|C_1(F)\|_{H^2_\omega}\le C_s(d+\|dF\|_{H^2_\omega}).
\end{equation*}
On each fixed existence interval the radial trace bound makes this uniform in~$d$. Since~$H^2(S^2)$ is an algebra and~$m>2$, the product lies in~$L^2_dH^2_\omega$. For the Newton term use the simultaneous rotations of Lemma~\ref{loc:entry}. One second increment in~$L^2$ or two first increments in~$L^4$ reduce the respective kernels of orders~$-3,-4$ to order~$-2$. Interior~$H^4$ regularity of~$\chi$ and the Poisson estimate now give~$\bar Q_T<\infty$. Proposition~\ref{axis:reduction} and~\eqref{loc:anisotropic} give~$D_T<\infty$, and~$\partial_dJ_0f=f+2J_0f/r$ gives~$D_{2,T}<\infty$ on the collar. All three integrals are continuous in~$T$.\endgroup{}

\subsubsection{A spatial estimate for the integral of the velocity gradient}

Use the symmetric operator~$A$ of Proposition~\ref{prop:instant-velocity} with the two current mass moments and set~$j_H=\iota$, $G[\phi]=\int_B f\cdot\phi\,da$ and~$g=\|G\|_{V'}$ on the equivariant space. We denote the corresponding fields by
\begin{equation*}
 X_a=A^{-1}G\,,\qquad Z_a=W+X_a\,,\qquad j_HP_a=AZ_a\,.
\end{equation*}
The subscript distinguishes them from the response including rotation below. Since the moments of~$W$ vanish, $AW=j_HP_a-G$. Axial averaging extends this identity to all vector tests. In physical coordinates the resulting equation and natural boundary condition are
\begin{equation}\label{eq:attack-body}
 -\operatorname{div}\sigma(Dw)=\rho(P_a\circ\chi^{-1})-f^p
 \quad\text{in }\Omega(t)\,,\qquad \sigma(Dw)n=0\quad\text{on }\partial\Omega(t)\,.
\end{equation}
Here and below~$w=W\circ\chi^{-1}$.

Put~$J_1^2=\|W\|_{H^1}^2+g^2$, $L_\infty=\|DW\|_\infty$ and~$L_z z=e_z\times z$. Theorem~\ref{thm:main}, \eqref{eq:H1-velocity}, and~\eqref{eq:velocity-gradient-tail} give
\begin{equation}\label{eq:angular-inputs}
 \int_0^T J_1^2\,dt+\sup_{[0,T]}J_1^2\le C_s e\,,\qquad
 \int_0^T L_\infty^2\,dt\le C_s k^2\,.
\end{equation}
\begingroup\RevisionInk{}In particular, $\int_0^T(1+L_\infty)^2J_1^2\,dt\le C_s e$. Taking~$b=0$ in~\eqref{eq:rolling-product} also bounds the squared~$L^2_tH$ norms of~$(Z_a)_t,P_a$ by~$C_s e$.\endgroup{}
For~$\tau$ in the proof of Proposition~\ref{prop:morrey-kinetic} and~$T\ge\tau/2$, take~$S=T$ and~$u=\tau/2$ in~\eqref{eq:positive-load-tail} to obtain
\begin{equation}\label{eq:attack-pivot}
 \int_{\tau/2}^T\|P_a\|_{H^1}^2\,dt\le C_s E_*(\tau/2)\le C_s e\,.
\end{equation}

Extend~$f^p$ by zero and put~$B_f=\|f\|_{A^2}+\|f\|_{H^1(K_F)}$. For~$0<r\le1$ we have
\begin{equation}\label{eq:attack-morrey}
 \|f^p\|_{L^2(B_r(y))}\le C r B_f\,,\qquad
 \int_{B_r(y)}|f^p|\,dx\le C r^{5/2}B_f\,.
\end{equation}
\begingroup\RevisionInk{}On a central ball in~$K_F$ use~$H^1\hookrightarrow L^6$ and the Jacobian bounds. Outside a smaller ball, $\chi^{-1}(B_r(y))$ meets each sphere in angular area~$O(r^2)$ by uniform bi-Lipschitz continuity. Thus~$H^2(S^2)\hookrightarrow L^\infty$ and radial integration give the first bound, and Cauchy--Schwarz the second in~\eqref{eq:attack-morrey}. Hence~$\mathfrak n(f^p)\le C B_f$. The other load in~\eqref{eq:attack-body} has~$L^6$ norm at most~$C_s\|P_a\|_{H^1}$ and satisfies the same Morrey bound with this constant. Applying~\eqref{eq:morrey-lame} gives\endgroup{}
\begin{equation}\label{eq:integrated-grad-input}
 \|DW\|_\infty\le C\big(\|W\|_{H^1}+B_f+\|P_a\|_{H^1}\big)\,.
\end{equation}

\begingroup\RevisionInk{}Squaring~\eqref{eq:integrated-grad-input} and integrating over~$[\tau/2,T]$ when this interval is nonempty, we bound the last term by~\eqref{eq:attack-pivot}. The initial estimate after Corollary~\ref{loc:logtime} covers~$[0,\min(T,\tau)]$. Hence\endgroup{}
\begin{equation}\label{eq:lipschitz-body}
 \int_0^T\|DW\|_\infty^2\,dt\le C_s\left(e+\int_0^T B_f^2\,dt\right)\,.
\end{equation}

\subsubsection{Angular derivatives and transport in the azimuthal direction}

Let~$H_r=L^2(B,R_0\,da)$ and~$v=b_s^{1/2}W$. Denote the componentwise rotations by~$T_i=(e_i\times a)\cdot D_a$ and their ordered products by~$T_I$. They are generated by rotations preserving~$R_0\,da$. In particular~$T_i^*=-T_i$ on this space. Write
\begin{equation*}
 K_j=\sum_{|I|\le j}\|T_Iv\|_{H_r}^2\,,\qquad
 \|u\|_{H_r,A^j}^2=\sum_{|I|\le j}\|T_Iu\|_{H_r}^2\,.
\end{equation*}
Multiplication by~$b_s^{\pm1/2}$ is bounded for these norms and the corresponding~$H^1$ norms by the assumptions on~$b_s$. Test the original equation on~$b_s^{-1/2}\phi$. Then the mass term is~$(v_t,\phi)_{H_r}$ and the principal form is~$a_\chi(b_s^{-1/2}v,b_s^{-1/2}\phi)$. The equation holds for all vector tests by axial averaging.

\paragraph{The angular product at the axis.}
In the complex transverse notation of Proposition~\ref{axis:reduction}, write~$W_+=a_+ h$ and~$\chi_+=a_+ q$ with~$q$ real and~$0<c\le q\le C$. In this calculation~$h$ denotes the transverse scalar coefficient. Then
\begin{equation*}
 (\Omega_\chi L_zW)_+=i a_+ q^{-1}h\,\operatorname{Im} h\,,\qquad
 (\Omega_\chi L_zW)_3=0\,,\qquad \|h\|_\infty\le L_\infty\,.
\end{equation*}
\begingroup\RevisionInk{}The intertwining identity~\eqref{axis:intertwine} and the bounded multiplier~$b_s^{-1/2}$ give
\begin{equation*}
 \int_0^{R_*}\|h(r,\cdot)\|_{H^i(S^4)}^2r^4R_0(r)\,dr\le C_s K_i\qquad(0\le i\le3),
\end{equation*}
where~$W_+=r\sin\vartheta\,e^{i\phi}h$ supplies the extra~$r^2$.

We claim~$\sup_r\|q(r,\cdot)\|_{H^{5/2}(S^4)}\le C_s$. Away from the center, Step~1 of Proposition~\ref{axis:reduction} applied to~$\chi_+$ and~$\partial_r(rq)=q+r\partial_rq$ bounds~$q$ in~$L^2_rH^4\cap H^1_rH^3$ by~$C_{s,r_0}E_3(\chi)$ on~$r\ge r_0$. The trace lies in~$H^{7/2}$ by the one-dimensional trace inequality on each mode and Cauchy--Schwarz. Near the center use the interior~$H^3$ comparison of the same step on the five-dimensional ball of radius~$4r_0$. Interpolation on fixed annuli gives, for~$0<R\le r_0$,
\begin{equation*}
 \|q(R\,\cdot)\|_{H^3(1/2<|z|<2)}
 \le C\big(\|q\|_\infty+R^{1/2}\|D^3q\|_{L^2(R/4<|z|<4R)}\big)\le C_s .
\end{equation*}
Taking the trace at~$|z|=1$ proves the claim. Since~$q\ge c$ and~$5/2>4/2$, $q^{-1}$ acts boundedly on~$H^i(S^4)$ for~$i\le2$. The usual product bound for~$h\operatorname{Im}h$ is~$C\|h\|_\infty\|h\|_{H^i}$, using~$\|\nabla h\|_4^2\le C\|h\|_\infty\|h\|_{H^2}$ at order two. Integrating in~$r$ gives\endgroup{}
\begin{equation}\label{eq:azimuth-bound}
 \|\Omega_\chi L_zW\|_{H_r,A^i}\le C L_\infty K_i^{1/2}\,,\qquad 0\le i\le2\,.
\end{equation}

\paragraph{The differentiated viscous form.}
For~$I=(i,I')$ of length~$1\le j\le3$, transfer~$T_i$ to the test in the two volume forces. Since rotations are tangent to~$\partial B$ and preserve both~$da$ and~$R_0\,da$,
\begin{align*}
 |(T_I(b_s^{1/2}\Omega_\chi L_zW),\phi)_{H_r}|
 &\le C L_\infty K_{j-1}^{1/2}\|\phi\|_{H^1}\,,\\
 |\langle T_I(b_s^{-1/2}f),\phi\rangle|
 &\le C\|f\|_{A^{j-1}}\|\phi\|_{H^1}\,.
\end{align*}
The Coriolis term pairs to zero against~$T_I v$, since~$L_z$ is skew and commutes with~$T_i$. The term with~$\varpi'$ is bounded in~$H_r$ after differentiation by~$C|\varpi'|\|b_s^{1/2}\chi\|_{H_r,A^3}\le C_s\|W\|_H$.

\begingroup\RevisionInk{}For a matrix~$Q$ we set~$C(F)Q=(\det F)\sigma(QF^{-1})F^{-\top}$. Write~$B=C(F)-C(F_s)$ for the variation of the tensor in~$a_\chi$. Smooth composition on each sphere gives~$\|B\|_\infty+\|B\|_{A^3}\le C_s k$. Hence
\begin{equation*}
 \|B DW\|_{A^j}\le C(\|B\|_\infty\|DW\|_{A^j}+\|B\|_{A^j}L_\infty)
 \le C_s k(E_j(W)+L_\infty).
\end{equation*}
Indeed for a split~$(i,j-i)$ use spherical interpolation between~$L^\infty$ and~$H^j$ with exponents~$2j/i,2j/(j-i)$, then radial H\"older and Young. Derivatives on~$b_s^{-1/2}$ use~$\|W\|_\infty\le C(\|W\|_{H^1}+L_\infty)$. The fixed part of the commutator contains at most~$j-1$ velocity rotations since~$[T_i,D_a]$ is a constant matrix times~$D_a$. It follows that the norm of the commutator is at most~$C_s(E_{j-1}(W)+kE_j(W)+k(L_\infty+\|W\|_{H^1}))$ in~$(H^1)'$.\endgroup{}

Korn's inequality for~$b_s^{-1/2}T_Iv$ leaves an~$L^2$ term bounded by~$C E_{j-1}(W)^2$, because the leftmost rotation is a first derivative with bounded coefficients. Test by~$T_Iv$, use Young's inequality and take~$k$ small enough to absorb~$Ck^2 E_j(W)^2$. Summing and adding the lower-order inequalities with fixed weights yields
\begin{align*}
 K_j(t)+c\int_0^t E_j(W)^2\,ds
 &\le C_s e+C_s\int_0^t\big(E_{j-1}(W)^2+\|f\|_{A^{j-1}}^2
             +k^2 L_\infty^2+L_\infty^2K_{j-1}\big)\,ds\,.
\end{align*}
The strong solution has continuous mass traces and~$T_Iv\in L^2_t H^1$ by Proposition~\ref{axis:reduction}. Taking angular differences on the fixed radial measure as in Lemma~\ref{loc:entry} justifies the energy identity. Write
\begin{equation*}
 \mathcal K_j=\sup_{0\le t\le T}K_j(t)+\int_0^T E_j(W)^2\,dt\,.
\end{equation*}
\begingroup\RevisionInk{}By~\eqref{eq:korn-residual} and~\eqref{eq:physical-dissip}, $\mathcal K_0\le C_s e$. For~$1\le j\le3$, \eqref{eq:angular-inputs} bounds~$\int_0^T L_\infty^2 K_{j-1}\,dt$ by~$C_s k^2\mathcal K_{j-1}$. Taking the supremum for the mass term and~$t=T$ for the integral yields\endgroup{}
\begin{equation}\label{eq:angular-recursion}
 \mathcal K_j\le C_s\left(e+\mathcal K_{j-1}
             +\int_0^T\|f\|_{A^{j-1}}^2\,dt+k^2\int_0^T L_\infty^2\,dt\right)\,.
\end{equation}

\begingroup\RevisionInk{}For~$j=1$ use~\eqref{eq:pressure-window} with~$b=0$, $\Delta=\max(1,T)$ to obtain~$\int_0^T\|f\|_2^2\,dt\le C_s e t_0^{2/m}=C_s k^2(e/k^2)^{(m-1)/(m+1)}\le C_s k^2$. Thus~\eqref{eq:angular-inputs} gives~$\mathcal K_1\le C_s k^2$. For the force bound iterate~\eqref{eq:angular-recursion} with~\eqref{eq:lipschitz-body} at all three orders, obtaining\endgroup{}
\begin{equation}\label{eq:angular-levels}
 \mathcal K_1\le C_s k^2\,,\qquad
 \mathcal K_3+\int_0^T L_\infty^2\,dt
 \le C_s\left(e+\int_0^T B_f^2\,dt\right)\,.
\end{equation}
Since~$K_F$ and the collar cover~$B$ and the~$H^2(K_F)$ norm controls two angular derivatives there, this proves~\eqref{eq:attack-kinetic}.

\paragraph{A quadratic estimate for the azimuthal term.}
We will also use
\begin{equation}\label{eq:attack-gyroprime}
 \int_0^T\sum_{|I|\le3}
 \|\mathcal R_I(\bar R\Omega_\chi L_zW)\|_{(H^1)'}^2\,dt\le C_s e D_T\,.
\end{equation}
Let~$P_\tau=\mathrm{Id}-P_m$. Since~$P_\tau W=(\operatorname{Im} h)L_z a$, its contraction with~$D_a W$ is~$(\operatorname{Im} h)L_zW$ by equivariance. The azimuthal field~$\bar R q^{-1}P_\tau W$ is divergence free by integration in the azimuthal angle, as in~\eqref{eq:weak-lyapunov}. Thus
\begin{equation*}
 \bar R\Omega_\chi L_zW=\operatorname{Div}(\bar R q^{-1}W\otimes P_\tau W)\,.
\end{equation*}
Here divergence acts on the second slot, which has zero normal flux. To estimate three rotations of this tensor we need~$q$ in~$A^3$ with respect to ordinary three-dimensional volume.

\begingroup\RevisionInk{}On either polar cap~$y=(\omega_1,\omega_2)\in D=\{|y|<r_1\}$, $r_1<1$, let~$B_s(y)=\chi_\perp(sy,\pm s\sqrt{1-|y|^2})=syq_s(y)$. Integrate~$\partial_t(t^2q_s(ty))=t(\operatorname{div}B_s)(ty)/s$ to obtain
\begin{equation*}
 q_s(y)=s^{-1}\int_0^1t(\operatorname{div}B_s)(ty)\,dt,\qquad
 \|D_y^j q_s\|_{L^2(D)}
 \le Cs^{-1}\|D_y^{j+1}B_s\|_{L^2(D)}\int_0^1t^j\,dt
 \quad(0\le j\le3).
\end{equation*}
Here the change of variables under dilation gives the factor~$t^{-1}$ in~$L^2(D)$. Each derivative of order~$j+1$ is a sum of smooth multiples of rotation products of lengths~$1$ to~$j+1$. Division by~$s$ converts the outer rotation to an ordinary derivative with bounded coefficients. Off the caps divide directly by~$s\sin\vartheta$, using~$|\chi_\perp|\le Cs$ at order zero. Integrating against~$s^2\,ds$ and using~$E_3(\chi)\le C_s$ and~$q\ge c$ gives~$\|q^{\pm1}\|_{A^3}\le C_s$.

Put~$T_w=W\otimes P_\tau W$, $w_1=\|W\|_{H^1}$. For~$u=W,P_\tau W$ and~$i=|I|\le3$, spherical interpolation in~$L^4$, radial H\"older and~$H^1(B)\hookrightarrow L^4(B)$ give
\begin{equation*}
 \|T_Iu\|_{L^4(B)}\le C_s w_1^{1-i/3} E_3(W)^{i/3}.
\end{equation*}
Reflection preserves the ball and conjugates rotations into their span. Thus~$\|T_w\|_{A^3}\le Cw_1 E_3(W)$ by the product rule. Averaging on balls of radius~$r$ intersected with~$B$ and using~$H^1\hookrightarrow L^6$ gives~$\|W\|_\infty\le C(r^{-1/2}w_1+rL_\infty)$. Optimizing up to a fixed radius yields~$\|T_w\|_\infty\le C(w_1^2+w_1^{4/3}L_\infty^{2/3})\le Cw_1(w_1+L_\infty)$. The preceding product estimate with radial~$R_0$ now gives
\begin{equation*}
 \|\bar R q^{-1}T_w\|_{A^3}\le C_s w_1(E_3(W)+w_1+L_\infty).
\end{equation*}
Weak divergence commutes with simultaneous rotations of both slots by change of variables in the pairing with~$D\phi$, preserving zero flux. Constant spin matrices give only lower orders. Squaring the resulting~$(H^1)'$ bound and integrating with~$\sup w_1^2\le C_s e$ proves~\eqref{eq:attack-gyroprime}.\endgroup{}

\subsubsection{A pressure and velocity estimate on each interior region}

\begingroup\RevisionInk{}To prove~\eqref{eq:attack-core}, fix~$K'\in\{K_F,K_1\}$ and choose an axisymmetric cutoff~$0\le\psi_0\le1$ supported in its positive-density neighborhood and equal to one near~$K'$. Set~$\psi=\psi_0\circ\chi^{-1}$. Then~$D\psi$ is bounded and~$D_t\psi=0$ for~$D_t=\partial_t+w\cdot\nabla$, since azimuthal transport is tangent to its levels. On this neighborhood~$\rho\circ\chi=\bar R/J$ and the uniform~$H^3$ and Jacobian bounds on~$\chi$ control~$\rho,a=1/\rho$ in~$H^2$ (use~$\|D(\bar R/J)\|_3\|D^2\chi\|_6$ for the mixed term). Interior Poisson regularity gives~$V_\rho$ bounded in~$H^4$ on a slightly smaller neighborhood. Thus~$\Theta,c^2=P'(\rho)$ are bounded in~$H^2$ on the support.\endgroup{}

Let~$\mathcal L w=\operatorname{div}\sigma(Dw)$ and~$\ell=\|\nabla w\|_{L^\infty(\Omega(t))}$. The momentum equation and the enthalpy equation in physical coordinates are
\begin{align*}
 D_t w&=a\mathcal L w-\nabla\Theta-2\varpi L_z w-\varpi'L_z y\,,\\
 D_t\Theta&=-c^2\operatorname{div}w+D_t\Phi\,.
\end{align*}
In fact~$(D_tw)\circ\chi=W_t+\Omega_\chi L_zW$ by equivariance, and~$D_t H_0'(\rho)=-P'(\rho)\operatorname{div}w$. Write~$w_\alpha=\partial^\alpha w$ and~$\theta_\alpha=\partial^\alpha\Theta$ for a Cartesian multi-index~$\alpha$. For~$|\alpha|=2,3$ the derivatives of the affine field~$L_z y$ vanish. Hence
\begin{align*}
 D_tw_\alpha &=a\mathcal L w_\alpha-\nabla\theta_\alpha-2\varpi L_z w_\alpha+R_\alpha\,,\\
 D_t\theta_\alpha &=-c^2\operatorname{div}w_\alpha+S_\alpha\,,\\
 R_\alpha&=[\partial^\alpha,a]\mathcal L w-[\partial^\alpha,w\cdot\nabla]w\,,\\
 S_\alpha&=\partial^\alpha D_t\Phi-[\partial^\alpha,c^2]\operatorname{div}w
                 -[\partial^\alpha,w\cdot\nabla]\Theta\,.
\end{align*}

\paragraph{Weighted interpolation.}
Fix~$\kappa=12$ and set~$b=\psi^\kappa$. Define
\begin{align*}
 X&=\|bD^4w\|_2\,,\qquad U_3=\|bD^3w\|_2\,,\qquad H_3=\|bD^3\Theta\|_2^2\,,\\
 E_h&=\frac12\sum_{|\alpha|=3}\int b^2\rho\big(|w_\alpha|^2+c^{-2}|\theta_\alpha|^2\big)\,dy
 \asymp U_3^2+H_3\,.
\end{align*}
All physical integrals in this calculation are over~$\Omega(t)$ unless indicated otherwise. The constants below are independent of higher norms outside the support of~$\psi$.

We keep track of the Lipschitz bound of the cutoff so that the same argument applies on regions approaching the surface. Let~$O\subset\mathbb R^3$ be open, $0\le\psi\le1$ a compactly supported Lipschitz function in~$O$, and~$L=1+\|D\psi\|_\infty$. In this interpolation estimate take any fixed integer~$n\ge4$ and~$r=2,3,4$. For~$u\in H^r_{\rm loc}(O)\cap L^2(O)$ set~$A_0=\|u\|_{2,O}$ and~$X_r=\|\psi^n D^r u\|_{2,O}$. If~$2\le p'\le\infty$, $j\in\{0,\ldots,r-1\}$ and~$\theta=(j+3/2-3/p')/r<1$, then
\begin{equation}\label{eq:attack-GN}
 \|\psi^qD^ju\|_{p',O}\le C(X_r+L^r A_0)^\theta A_0^{1-\theta}\,,
 \qquad q\ge n\theta\,.
\end{equation}
\begingroup\RevisionInk{}Since~$0\le\psi\le1$ it suffices to take~$q=n\theta$. The cases~$A_0=0$ and~$\theta=0$ are immediate, so assume~$A_0,\theta>0$. Extend~$\psi$ by zero and let~$\Lambda=(L^r+X_r/A_0)^{1/r}$, $R=c_n\psi^{n/r}/\Lambda$. Since~$n\ge r$ and~$\Lambda\ge L$, choose~$c_n$ so~$\operatorname{Lip}R\le1/20$ and~$\psi\asymp\psi(y)$ on~$B_{4R(y)}(y)$ for~$\psi(y)>0$. Cover this positive set by~$B_i=B_{R(y_i)}(y_i)$ so that the concentric balls of one fifth the radius are pairwise disjoint. Lipschitz continuity makes intersecting radii comparable, giving bounded overlap. Unit-ball interpolation and Sobolev embedding ($p'\le6$ if~$j=r-1$) rescale to
\begin{equation*}
 \|\psi^{n\theta}D^ju\|_{p',B_i}
 \le C\Lambda^{r\theta}\big(\|u\|_{2,B_i}
               +\Lambda^{-r}\|\psi^nD^ru\|_{2,B_i}\big)
\end{equation*}
since~$\psi(y_i)^{n\theta}R(y_i)^{-r\theta}=C_n\Lambda^{r\theta}$. Take the square sum, which dominates~$\ell^{p'}$ even at infinity, and use~$\Lambda^{-r}X_r\le A_0$. This proves~\eqref{eq:attack-GN} uniformly in~$O,L,q$.\endgroup{}

Return to~$n=\kappa=12$ and the transported cutoff, for which~$L\le C_s$. Taking~$u=Dw$ with~$r=2$ in the first line below and~$r=3$ in the second gives
\begin{align*}
 \|\psi^{\kappa-1}D^2w\|_2+\|bD^2w\|_3&\le C(U_3+w_1)\,,\\
 \|\psi^{\kappa-1}D^3w\|_2&\le \epsilon X+C_\epsilon w_1\,.
\end{align*}
For~$\psi^{\kappa-1}D^2w$ in~$L^\infty$, $bD^3w$ in~$L^3$ and~$bD^3w$ in~$L^4$, the powers of~$X$ in~\eqref{eq:attack-GN} are~$5/6,5/6,11/12$, respectively. In the first case~$\kappa-1\ge5\kappa/6$.

\paragraph{The third derivatives.}
\begingroup\RevisionInk{}Test at~$|\alpha|=3$ by~$b^2\rho w_\alpha$ and~$b^2\rho c^{-2}\theta_\alpha$. All boundary terms vanish since the cutoff is supported in the interior. The pressure terms combine to~$\int\nabla(b^2\rho)\cdot w_\alpha\,\theta_\alpha\,dy$, bounded by
\begin{equation*}
 C\big(\|\psi^{\kappa-1}D^3w\|_2+\|D\rho\|_6\|bD^3w\|_3\big)\sqrt{H_3}.
\end{equation*}
Since~$\rho a=1$, integration by parts and Korn's inequality for the zero extension of~$bw_\alpha$ give
\begin{equation*}
 \sum_{|\alpha|=3}\int b^2 w_\alpha\cdot\mathcal L w_\alpha\,dy
 \le-cX^2+C\|\psi^{\kappa-1}D^3w\|_2^2,
\end{equation*}
the error coming from~$w_\alpha\otimes Db$.

For the commutator with three derivatives on~$a$, move one derivative onto~$b^2\rho\,\mathcal Lw\cdot w_\alpha$. The four resulting terms correspond to the derivative falling on~$b,\rho,\mathcal Lw,w_\alpha$, respectively. Using~$\|D^2a\|_2\le C_s$, we bound them by constant multiples of
\begin{equation*}
 \|\psi^{\kappa-1}D^2w\|_\infty U_3,\quad
 \|D\rho\|_6\|bD^2w\|_\infty\|bD^3w\|_3,\quad
 \|bD^3w\|_4^2,\quad \|bD^2w\|_\infty X.
\end{equation*}
With one or two derivatives on~$a$ use~$\|Da\|_6X\|bD^3w\|_3$ or~$\|D^2a\|_2\|bD^3w\|_4^2$. The largest power of~$X$ is~$\max(2\cdot11/12,1+5/6)=11/6$, so~\eqref{eq:attack-GN} and Young's inequality give~$\epsilon X^2+C_\epsilon w_1^2$ in each case.\endgroup{}

For the transport commutator we put all three factors in~$L^3$. With~$u=Dw$, $r=3$ and~$\widehat X=X+L^3 w_1$, \eqref{eq:attack-GN} gives
\begin{equation*}
 \|\psi^{4i-2} D^i w\|_3\le C_s\widehat X^{(2i-1)/6} w_1^{(7-2i)/6}\,,
 \qquad i=1,2,3\,.
\end{equation*}
The three derivative orders are~$i,4-i,3$. Their sum is seven, so the sum of the required powers of~$\psi$ is~$4\cdot7-6=22\le2\kappa$. Since~$\rho$ is bounded, each integral after testing is bounded by a fixed multiple of
\begin{align}
 \int b^2|D^i w|\,|D^{4-i}w|\,|D^3w|\,dy
 &\le C_s\widehat X^{11/6}w_1^{7/6}\notag\\
 &\le\epsilon X^2+C_s'\epsilon^{-11}(1+L^6)w_1^2
 \qquad(0<\epsilon<1)\,.\label{eq:core-advection}
\end{align}
Here we used~$\|Dw\|_2\le C_s w_1$, Young's inequality with exponents~$12/11$ and~$12$, and~$w_1^{14}+w_1^3\le C_s w_1^2$ by~\eqref{eq:angular-inputs}.

\begingroup\RevisionInk{}Pair first and second derivatives of~$\Theta,c^2$ in~$L^6,L^2$ with~$bD^3w,bD^2w$ in~$L^3,L^\infty$, respectively, and the test in~$L^2$. At third order use~$D^3c^2=(\gamma-1)D^3(\Theta-\Phi)$, giving~$C\ell H_3+C\|D^3\Phi\|_6\|bDw\|_3\sqrt{H_3}$. The kinetic weight is transported by mass conservation, while~$D_t(c^{-2})=(\gamma-1)c^{-2}\operatorname{div}w$ contributes at most~$C\ell H_3$. Also~$D_tb=0$ and~$L_z w_\alpha\cdot w_\alpha=0$.\endgroup{}

\paragraph{The material derivative of the potential.}
We first record an estimate for the Laplace and Lam\'e operators. Let~$\mathcal A$ be~$\Delta$ on scalars or~$\mathcal L$ on vectors. Suppose that~$\mathcal A v=\operatorname{div}G$ weakly in~$O$, with~$v\in H^1_{\rm loc}(O)$ and~$G\in L^2_{\rm loc}(O)$. For the cutoff in~\eqref{eq:attack-GN} and each fixed~$q\ge1$,
\begin{equation}\label{eq:interior-divergence-test}
 \|\psi^q Dv\|_2\le C_q\big(\|\psi^q G\|_2+L\|\psi^{q-1}v\|_2\big)\,.
\end{equation}
\begingroup\RevisionInk{}Indeed, for~$\zeta=\psi^q$ testing~$\mathcal A v=\operatorname{div}(\mathbb A Dv)$ by~$\zeta^2v$ gives
\begin{equation*}
 \int_O\mathbb A D(\zeta v):D(\zeta v)\,dy
 =\int_O\big[G:D(\zeta^2v)+\mathbb A(v\otimes D\zeta):(v\otimes D\zeta)\big]\,dy .
\end{equation*}
Use coercivity on~$H^1_0(O)$ (Korn on the zero extension for vectors), $|D\zeta|\le qL\psi^{q-1}$ and Cauchy--Schwarz.

In this calculation we write~$Z=\partial_t V_\rho$ in the rotating frame and extend~$J_w=\rho w$ by zero. Differentiating~$\int_B\varphi(\chi)\,dm$ gives~$\int_{\mathbb R^3}J_w\cdot\nabla\varphi\,dy$ for compactly supported smooth tests, since the azimuthal flux pairs to zero. Hence~$\Delta Z=-4\pi\operatorname{div}J_w$ and Plancherel gives~$\|DZ\|_2\le4\pi\|J_w\|_2\le C_s w_1$. In the interior, where~$J_w\in H^2_{\rm loc}$ and~$Z\in H^3_{\rm loc}$, we apply~\eqref{eq:interior-divergence-test} successively to~$DZ,D^2Z$ with~$q=\kappa-1,\kappa$ and obtain\endgroup{}
\begin{align}
 \|\psi^{\kappa-1}D^2 Z\|_2
 &\le C_s\big(\|\psi^{\kappa-1}DJ_w\|_2+L w_1\big)\,,\notag\\
 \|bD^3 Z\|_2
 &\le C_s\big(\|bD^2J_w\|_2+L\|\psi^{\kappa-1}DJ_w\|_2+L^2 w_1\big)\,.\label{eq:interior-time-potential}
\end{align}
\begingroup\RevisionInk{}We bound the first derivative of the mass flux by~$C_s w_1$ using~$\|D\rho\|_6\|w\|_3+\|\rho\|_\infty\|Dw\|_2$. At order two the bounded~$H^2$ norm of~$\rho$ leaves~$\|bD^2w\|_2,\|bDw\|_3,\|bw\|_\infty$, with exponents~$1/3,1/6,3/8$ in~\eqref{eq:attack-GN} (use~$u=w$, $r=4$ for the last). For~$bD^3(w\cdot\nabla V_\rho)$ the same three factors and~$\|bD^3w\|_2$ suffice by the interior~$H^4$ bound for~$V_\rho$. At order two use the pairs~$(2,\infty),(2,\infty),(3,6)$ as the velocity order decreases. The centrifugal gradient is affine, and the time derivative~$-\varpi\varpi'|y_\perp|^2$ is bounded by~$C|\varpi'|\le Cw_1$ at order two and vanishes at order three. Thus~\eqref{eq:attack-GN} gives\endgroup{}
\begin{equation}\label{eq:core-potential}
 \|bD^jD_t\Phi\|_2\le\epsilon X+C_\epsilon w_1\,,\qquad j=2,3\,.
\end{equation}
Collecting the estimates yields, for any sufficiently small~$\eta>0$,
\begin{equation}\label{eq:core-pure}
 E_h'+c_0 X^2\le \eta H_3+C_\eta\big[w_1^2+\ell^2(E_h+w_1^2)\big]\,.
\end{equation}
Indeed~$C\ell H_3\le\eta H_3/4+C_\eta\ell^2E_h$. The transport commutator is controlled by~\eqref{eq:core-advection}. In the other products with~$\sqrt{H_3}$ use Young's inequality with the remaining share of~$\eta H_3$, then~\eqref{eq:attack-GN} with~$\epsilon$ small enough depending on~$\eta$ to absorb the terms in~$X^2$.

\paragraph{The mixed energy and the estimate for the pressure.}
Define
\begin{equation*}
 C_h=\sum_{|\alpha|=2}\int b^2 w_\alpha\cdot\nabla\theta_\alpha\,dy\,.
\end{equation*}
For each summand~$C_{h,\alpha}$, transport of volume and~$[D_t,\nabla]\theta_\alpha=-(Dw)^\top\nabla\theta_\alpha$ give
\begin{align}
 C_{h,\alpha}'+\int b^2|\nabla\theta_\alpha|^2\,dy
 &=\int b^2(a\mathcal Lw_\alpha-2\varpi L_z w_\alpha+R_\alpha)
                                      \cdot\nabla\theta_\alpha\,dy\notag\\
 &\quad+\int\operatorname{div}(b^2w_\alpha)
             (c^2\operatorname{div}w_\alpha-S_\alpha)\,dy\notag\\
 &\quad+\int b^2\big[(\operatorname{div}w)w_\alpha-Dw\,w_\alpha\big]
                                      \cdot\nabla\theta_\alpha\,dy\,.\label{eq:interior-mixed-test}
\end{align}
In the second line the boundary term vanishes since~$b$ is supported in the interior. We distribute the cutoff by writing~$\operatorname{div}(b^2w_\alpha)=b(b\operatorname{div}w_\alpha+2Db\cdot w_\alpha)$. The norm of the parenthesis is at most~$C(U_3+\|\psi^{\kappa-1}D^2w\|_2)$. The commutators of order two satisfy
\begin{align*}
 \|bS_\alpha\|_2
 &\le \|bD^2 D_t\Phi\|_2
       +C\big(\|b Dw\|_\infty+\|bD^2w\|_3\big)\,,\\
 \|bR_\alpha\|_2
 &\le C\big(\|Da\|_6\|bD^3w\|_3+\|D^2a\|_2\|bD^2w\|_\infty
                       +\ell\|bD^2w\|_2\big)\,.
\end{align*}
The first line pairs~$D^2c^2,D^2\Theta$ in~$L^2$ with~$bDw$ and~$Dc^2,D\Theta$ in~$L^6$ with~$bD^2w$. By~\eqref{eq:attack-GN} and~\eqref{eq:core-potential} all terms on the right except the last term in the second line are bounded by~$\epsilon X+C_\epsilon w_1$. Also~$\|bD^2w\|_2\le C(U_3+w_1)$. Thus the advection terms are bounded by~$C\ell(U_3+w_1)\sqrt{H_3}$, the Coriolis term by~$C(U_3+w_1)\sqrt{H_3}$ and the principal viscosity by~$CX\sqrt{H_3}$. Since~$\sum_{|\alpha|=2}\|b\nabla\theta_\alpha\|_2^2\asymp H_3$, Young's inequality gives
\begin{equation*}
 C_h'+c_1H_3\le C_1 X^2+C\big[w_1^2+\ell^2(E_h+w_1^2)\big]\,.
\end{equation*}
Choose~$\delta>0$ with~$\delta C_1<c_0/2$. Since~$|C_h|\le C(U_3+w_1)\sqrt{H_3}$ we can further decrease~$\delta$ so that
\begin{equation*}
 \tfrac34 E_h-Cw_1^2\le E_h+\delta C_h\le\tfrac54 E_h+Cw_1^2\,.
\end{equation*}
Now take~$\eta<\delta c_1/2$ in~\eqref{eq:core-pure} and add the two differential inequalities with weights~$1,\delta$. The initial local~$H^4$ displacement and~$H^3$ velocity have squared norms bounded by~$C_s e$. In this initial estimate only, we write~$\chi_0=\chi(0)$ and denote the initial Jacobian by~$J_0=\det D\chi_0$. On the fixed interior neighborhood the maps~$\chi_0,\Psi_s$ and the segment joining them take values in a compact subset of the reference star. The identity
\begin{equation*}
 (\rho(0)-s)\circ\chi_0=\bar R(J_0^{-1}-J_s^{-1})-
                              (s\circ\chi_0-s\circ\Psi_s)
\end{equation*}
and the~$H^3$ product and composition bounds give~$\|\rho(0)-s\|_{H^3}\le C_s\sqrt e$ on its physical image. For the global difference, \eqref{eq:wet-comparison} and the initial energy bound give~$\|\rho(0)-s\|_2\le C_s\sqrt e$. The Newton kernel is locally square integrable and the supports are bounded. Thus~$\|V_{\rho(0)-s}\|_\infty\le C_s\sqrt e$. The interior Poisson estimate gives the corresponding local~$H^3$ bound for the potential difference. The equilibrium chemical potential is constant there, so~$E_h(0)\le C_s e$. Integrating gives
\begin{equation*}
 E_h(t)+c\int_0^t(X^2+H_3)\,dv
 \le C_s e+C_s\int_0^t\ell^2 E_h\,dv
\end{equation*}
by~\eqref{eq:angular-inputs}, since~$\ell\le C_s L_\infty$ and~$w_1\le J_1$. The factor in Gronwall's inequality is at most~$\exp(C_s k^2)$. Substitution of the resulting supremum bound gives
\begin{equation}\label{eq:core-closed}
 \sup_{0\le t\le T}E_h(t)+\int_0^T(X^2+H_3)\,dt\le C_s e\,.
\end{equation}

\begingroup\RevisionInk{}To justify these tests on a fixed finite interval, use the ordinary derivatives in~\eqref{eq:data}, which give~$w\in C_tH^3\cap L^2_tH^4$ and~$\rho\in C_tH^3$ locally in the moving interior. On smaller cylinders we convolve in space with a standard mollifier~$J_\varepsilon$. For~$u\in C_tL^2$ the commutator~$[w\cdot\nabla,J_\varepsilon]u$ is bounded in~$L^2$ by~$C\ell\|u\|_2$, using the velocity increment against the differentiated kernel and the divergence term. Smooth approximation and~$\ell\in L^1_t$ give convergence to zero in~$L^1_tL^2$. The time product rule follows from~$\partial_t\rho=-\operatorname{div}(\rho w)\in C_t H^2_{\rm loc}$ and~$\partial_t b=-w\cdot Db$. Since~$a,b^2\rho$ multiply~$H^1$ boundedly there, the regularized principal viscosity and pressure gradients converge in~$L^2_tH^{-1}$ against tests converging in~$L^2_tH^1_0$. The mixed test uses the same duality for~$\nabla D_t\theta_\alpha$ at~$|\alpha|=2$. The preceding product bounds and a finite covering yield the integral identities and absolute continuity of~$E_h,C_h$. Only~$\int_0^T\ell^2\,dt$ enters~\eqref{eq:core-closed}.\endgroup{}

\paragraph{The lower derivatives and the return to material coordinates.}
\begingroup\RevisionInk{}On fixed-radius balls~$D\subset\{\psi=1\}$ put~$p=\nabla\Theta$. For~$\phi\in H^1_0(D)$ extend~$z=(J/\bar R)(\phi\circ\chi)$ by zero. The interior~$H^2$ bound for~$J/\bar R$ gives~$\|z\|_{H^1}\le C_s\|\phi\|_{H^1}$. Averaging the vector field over axial rotations gives~$\int_D p\cdot\phi\,dy=G[\Pi_{\rm ax}z]$, where the projection denotes this average. Subtracting an axial translation leaves the pairing unchanged. Thus
\begin{equation*}
 \|p\|_{H^2(D)}\le C_s(\|D^2p\|_{2,D}+\|p\|_{H^{-1}(D)})
 \le C_s'(\|D^2p\|_{2,D}+g).
\end{equation*}
The first inequality follows by Poincar\'e twice after removing the affine part with matching mean and mean gradient, then by norm equivalence on affine functions. Uniform bi-Lipschitz bounds give a bounded number of such balls covering~$\chi(K')$ with a positive margin. Equations~\eqref{eq:core-closed} and~\eqref{eq:energy-tail} now control~$p$ in~$L^2_tH^2$ and, by interpolation with~$w_1$, $w$ in~$L^2_tH^3$ there.

Pull back~$f=\bar R(p\circ\chi)$ and~$W=w\circ\chi$. The mixed terms of orders two and three are bounded by
\begin{equation*}
 C_s\big((\|Dp\|_3+\|D^2w\|_3)\|D^2\chi\|_6+\|Dw\|_\infty\|D^3\chi\|_2\big).
\end{equation*}
Use the interior~$H^3$ bounds for~$\chi$ and~$H^3\hookrightarrow W^{1,\infty}$ for~$w$ on the larger set to obtain~\eqref{eq:attack-core}.\endgroup{}
\end{proof}
\subsection{The viscous response with rotation}\label{attack:force}

We now include the gyroscopic term in the inverse. Use the full real spaces~$H=L^2(B,dm;\mathbb R^3)$ and~$V=H^1(B;\mathbb R^3)$ and write~$\langle jv,u\rangle=(v,u)_H$. For simultaneous rotations let~$A_i(f)=\|f\|_{A^i}$ and retain~$E_i$ from Sect.~\ref{sec:attack-kinetic}. Put
\begin{equation*}
 B(f)=A_2(f)+\|f\|_{H^1(K_1)}\,,\qquad
 P_3(l)=\sum_{|I|\le3}\|\mathcal R_I l\|_{V'}\,,\qquad
 g_x=\|x\|_{C^1}+E_3(x)+\|x\|_{H^3(K_*)}\,.
\end{equation*}
The set~$K_1$ contains a central ball with a fixed positive margin. We pair a volume force~$f$ against~$da$. In particular, for the conservative force the entire density~$\bar R$ is included in~$f=\bar R F^{-\top}DU$. Throughout this subsection we assume the geometric bound of Theorem~\ref{thm:main}. Constants are independent of the terminal time and the angular and radial truncations.

Let~$\Pi_{\rm rig,\chi}$ be the~$H$-orthogonal projection onto~$\{c+S\chi:c\in\mathbb R^3,\ S^\top=-S\}$ and let~$Q_\chi=\mathrm{Id}-\Pi_{\rm rig,\chi}$. With any fixed basis~$r_i(\chi)$ of these six profiles and~$\mathcal G_{ij}=(r_i(\chi),r_j(\chi))_H$,
\begin{equation*}
 \Pi_{\rm rig,\chi}v=\sum_{i,j=1}^6r_i(\chi)(\mathcal G^{-1})_{ij}(v,r_j(\chi))_H\,.
\end{equation*}
The reference Gram matrix is positive definite, since an affine rigid field vanishing on the star is zero. The inverse remains uniformly bounded for small~$g_x$. Define
\begin{equation}\label{eq:full-gyro-form}
 M_\chi=a_\chi+j\Pi_{\rm rig,\chi}+2\varpi j Q_\chi L Q_\chi\,,\qquad
 Ly=e_z\times y\,,\qquad M_s=M_{\Psi_s}\,.
\end{equation}
For operators and coefficients depending on~$\chi$, the subscript~$s$ denotes evaluation at~$\chi=\Psi_s$ with~$\varpi=\omega_*$. Since~$Q_\chi$ is orthogonal in~$H$ and~$L$ is skew, the last term has zero diagonal pairing. Korn's inequality with all six rigid directions gives
\begin{equation*}
 \langle M_\chi v,v\rangle=a_\chi(v,v)+\|\Pi_{\rm rig,\chi}v\|_H^2\ge c_s\|v\|_V^2\,.
\end{equation*}
An equivalent fixed positive form on the rigid subspace gives the same coercivity if the same normalization is used at the current and reference maps.

On equivariant fields only the two directions~$e_z,L\chi$ can have nonzero moments. We have~$Q_\chi W=W$, $(LW,e_z)_H=0$ and~$(LW,L\chi)_H=I'/2$. Hence
\begin{equation*}
 2\varpi Q_\chi LQ_\chi W=2\varpi LW-\frac{\varpi I'}{I}L\chi
 =2\varpi LW+\varpi'L\chi\,.
\end{equation*}
Substituting this identity into~\eqref{loc:actual} gives
\begin{equation}\label{eq:full-material}
 jW_t+M_\chi W=-f-j\Omega_\chi LW\,.
\end{equation}
For the conservative force set~$X=M_\chi^{-1}f$ and~$Z=P_m X$. The inverse acts on the full vector space. The axial rotation action commutes with~$M_\chi$, so an equivariant load has an equivariant response by uniqueness. Since the gyroscopic term may couple the meridional and azimuthal components even for meridional data, we project onto the meridional component after inversion.

\begin{lemma}[The viscous response on a moving domain]\label{attack:fullinverse}
For every equivariant volume force~$f$ with~$B(f)<\infty$, the field~$X=M_\chi^{-1}f$ satisfies
\begin{equation*}
 E_3(X)+\|X\|_{W^{1,\infty}}\le C_s B(f)\,,\qquad
 E_3(X-M_s^{-1}f)\le C_s g_x B(f)\,.
\end{equation*}
\end{lemma}

\begin{proof}
We first establish the fixed inverse estimate
\begin{equation}\label{eq:reference-inverse-angular}
 E_3(M_s^{-1}l)\le C_s P_3(l)\,,\qquad P_3(f)\le C A_2(f)\,.
\end{equation}
\begingroup\RevisionInk{}Let~$\mathcal U_g v(a)=g v(g^{-1}a)$ for~$g\in SO(3)$, with the dual action on~$V'$. The conjugates~$\mathcal U_g M_s\mathcal U_g^{-1}$ are uniformly coercive by isometry and have bounded differences through order three in~$\mathcal L(V,V')$. Only~$F_s,b_s$, matrix factors, rigid profiles and Gram inverses enter these differences, since~$R_0$ is radial. Write~$\tau$ for the rotation action and~$\delta=(\tau-\mathrm{Id})/t$ with~$g=\exp(tS)$. Then\endgroup{}
\begin{equation}\label{eq:rotation-inverse-rule}
 \delta(AB)=(\delta A)B+(\tau A)\delta B\,,\qquad
 \delta(A^{-1})=-(\tau A)^{-1}(\delta A)A^{-1}\,.
\end{equation}
\begingroup\RevisionInk{}The product rule also holds on fields. In the rotated equation for~$u=M_s^{-1}l$, each difference falling on the operator leaves at most~$i-1$ on~$u$ at order~$i$. Conjugation only changes the axis. Induction by coercivity and weak passage to the limit give the first bound in~\eqref{eq:reference-inverse-angular}. The second follows by moving the outermost rotation to the test at order three, using tangency and skew spin.

For the moving inverse, $\|X\|_V\le C\|f\|_2$ by coercivity. The physical traction problem for~$X^p=X\circ\chi^{-1}$ has zero traction and load
\begin{equation*}
 (f/J)\circ\chi^{-1}-\rho\big((\Pi_{\rm rig,\chi}+2\varpi Q_\chi L Q_\chi)X\big)\circ\chi^{-1}.
\end{equation*}
Repeat~\eqref{eq:attack-morrey} with~$K_1$ in place of~$K_F$ for the first term. The second has~$L^6$ norm at most~$C\|X\|_V$. Thus~\eqref{eq:morrey-lame} on the domain of~\eqref{loc:physical-lame} and averaging give~$\|X\|_{W^{1,\infty}}\le C B(f)$.\endgroup{}

We compare the two principal tensors. Write~$P=D_a x$,
\begin{equation*}
 C(F)Q=(\det F)\sigma(QF^{-1})F^{-\top}\,,\qquad
 D_1=C(F)-C(F_s)=\int_0^1D_F C(F_s+tP)[P]\,dt\,.
\end{equation*}
The identity~$D_a(\mathcal U_gx)=gP(g^{-1}a)g^{-1}$ gives~$A_3(P)\le E_3(x)$ with the corresponding action on matrices. All the matrices~$F_s+tP$ lie in a compact subset of the invertible matrices.

\begingroup\RevisionInk{}For a tensor~$b$ put~$M_0=\|b\|_\infty$ and~$M_i=\max_{|I|=i}\|\mathcal R_I b\|_{6/i}$ for~$1\le i\le3$. For~$v=\mathcal R_i u$, skew-adjointness and metric compatibility of the spin give
\begin{equation*}
 \|v\|_p^p\le(p-1)\int |u|\,|v|^{p-2}|\mathcal R_i v|\,da .
\end{equation*}
Taking~$(p,u)=(6,b),(3,\mathcal R_j b)$ yields~$M_1^2\le C M_0M_2$, $M_2^2\le C M_1M_3$, hence~$M_i\le C M_0^{1-i/3}M_3^{i/3}$ for~$i=1,2$. Similarly~$p=4$ gives~$\|\mathcal R_i b\|_4^2\le C M_0 A_2(b)$. In~$D_1$ each term contains~$P$ or a derivative thereof. Using~$(3,6)$ for orders~$2+1$ and~$(6,6,6)$ for~$1+1+1$ yields\endgroup{}
\begin{align}
 \|D_1\|_\infty+A_3(D_1)&\le C_s g_x\,,\notag\\
 A_3(D_1D_a X)&\le C\big(\|D_1\|_\infty E_3(X)+A_3(D_1)\|DX\|_\infty\big)\,.\label{eq:inverse-tensor-product}
\end{align}
\begingroup\RevisionInk{}The second estimate follows from the same interpolation and Young's inequality. For the lower orders expand the Gram formula with~$\mathcal G_\chi^{-1}-\mathcal G_s^{-1}=\mathcal G_\chi^{-1}(\mathcal G_s-\mathcal G_\chi)\mathcal G_s^{-1}$. Profiles and moments against unit~$H$ vectors are bounded through two rotations in~$L^2(dm)$, with a factor~$g_x$ for differences. In~\eqref{eq:full-gyro-form} expand~$\omega_* Q_s L Q_s-\varpi Q_\chi L Q_\chi$ one factor at a time, where~$Q_s=Q_{\Psi_s}$. Since~$|\varpi-\omega_*|=|J_*||I-I_s|/(II_s)\le C_s\|x\|_H$ and~$[\mathcal R_i,L]$ is constant, these terms applied to~$X$ are bounded by~$C_sg_x E_3(X)$ in the norm with up to two rotations in~$H$. Multiplication by~$\bar R=b_sR_0$ gives the same bound in~$L^2(da)$. Move the third rotation to the test as in~\eqref{eq:reference-inverse-angular}. Together with~\eqref{eq:inverse-tensor-product} this yields\endgroup{}
\begin{equation}\label{eq:full-operator-difference}
 P_3((M_s-M_\chi)X)\le C_s g_x\big(E_3(X)+\|X\|_{W^{1,\infty}}\big)\,.
\end{equation}
The principal difference acts by pairing~$-D_1D_aX$ with~$D_a v$. This weak form includes the normal stress of the difference. The calculation applies to any field~$X$ of finite~$E_3$ and~$W^{1,\infty}$ norms.

\begingroup\RevisionInk{}For finiteness first approximate~$x$ in~$\mathcal X$ by smooth equivariant meridional displacements as in Lemma~\ref{loc:entry}. Convergence in~$C^1$ and~$E_3$ keeps charts and coercivity uniform. The proof of~\eqref{eq:reference-inverse-angular} gives finite~$E_3(X)$ for each approximant, initially with a map-dependent bound. Now~$M_sX=f+(M_s-M_\chi)X$, the uniform gradient bound and~\eqref{eq:full-operator-difference} give~$E_3(X)\le C_s B(f)+C_s g_x E_3(X)$. Absorb with~$C_sg_x<1/2$ and use the same identity for the difference. Convergence of the forms in~$\mathcal L(V,V')$ gives strong convergence in~$V$ by coercivity. Apply weak lower semicontinuity to the angular norms.\endgroup{}
\end{proof}

\subsubsection{The density variation and the constrained inverse}

We compare the chemical potential with the linearized force on the reference star. Put
\begin{equation*}
 Cv=-\operatorname{div}_a(\bar R F_s^{-1}v)\,,\qquad
 H_s^{\rm den}=\frac{h'(s\circ\Psi_s)}{J_s}\,,\qquad R_s=|(\Psi_s)_\perp|^2\,.
\end{equation*}
Thus~$Cv$ is the density variation per unit reference volume and~$H_s^{\rm den}$ is the weight for its squared norm. For a density~$q$ define
\begin{align*}
 L_s q&=H_s^{\rm den} q+N_s q+J_*^2 I_s^{-3}R_s\int_B R_s q\,da\,,\\
 N_s q(a)&=-\int_B\frac{q(b)}{|\Psi_s(a)-\Psi_s(b)|}\,db\,.
\end{align*}
For~$q^p=(q/J_s)\circ\Psi_s^{-1}$ the change of variables gives
\begin{align*}
 \int_{\Omega_s}h'(s)|q^p|^2\,dy&=\int_B H_s^{\rm den}|q|^2\,da\,,\\
 \int_{\Omega_s}(1,y_3,|y_\perp|^2)q^p\,dy
 &=\int_B(1,(\Psi_s)_3,R_s)q\,da\,.
\end{align*}
The Newton form is preserved by the same substitution. Thus~\eqref{eq:gapfront} makes the symmetric form of~$L_s$ coercive on
\begin{equation*}
 \mathcal D_s=\left\{q\in L^2(B,H_s^{\rm den}\,da)\ \text{axisymmetric}:
                 \int_B q\,da=\int_B(\Psi_s)_3 q\,da=0\right\}\,.
\end{equation*}
For centered meridional displacements define
\begin{equation*}
 \langle\mathscr H_s z,v\rangle=\int_B (L_s C z)Cv\,da\,,\qquad
 K_s z=P_mM_s^{-1}\mathscr H_s z\,.
\end{equation*}
Here~$v$ may be any vector test. In fact~$C$ maps~$V$ continuously into the weighted density space, since near the boundary
\begin{equation*}
 H_s^{\rm den}|Cv|^2\le C_s\big(d^m|Dv|^2+d^{m-2}|v|^2\big)\,.
\end{equation*}
Since~$\bar R$ vanishes on~$\partial B$, testing the divergence against~$1$ and~$\Psi_s$ gives
\begin{equation}\label{eq:density-moments}
 \int_B Cv\,da=0\,,\qquad
 \int_B\Psi_s Cv\,da=\int_B v\,dm\,.
\end{equation}
Indeed~$D_a\Psi_s F_s^{-1}=\mathrm{Id}$, and~$\bar R F_s^{-1}v$ has zero trace for~$v\in V$. Thus~$Cz\in\mathcal D_s$ for a centered equivariant field~$z$. Equivariant azimuthal tests have zero density variation by integration in the azimuthal angle, so~$\mathscr H_s z$ has no azimuthal component.

For the variation with respect to the displacement, write~$\Theta[x]=\Theta_{\Psi_s+x}$ as in~\eqref{eq:chemical-center}. For a smooth direction~$v$, the Eulerian density derivative at equilibrium is~$(Cv/J_s)\circ\Psi_s^{-1}$. The derivative from evaluation at the moving point is~$v\cdot(\nabla(h(s)+\Phi_s)\circ\Psi_s)=0$. The inertia derivative is~$\int_B R_s Cv\,da$, so
\begin{equation*}
 \Theta'[0]v=L_s Cv\,,\qquad L_s C e_z=0\,.
\end{equation*}
The last identity follows by axial translation of the entire equilibrium, which preserves the moment of inertia and the values of the material chemical potential. The first identity extends in the weighted dual by density.

\begin{lemma}[A constrained lift of the density]\label{attack:lift}
Let~$G_0(v)=E_3(v)+\|v\|_{W^{1,\infty}}$. On a small ball in the space of centered equivariant meridional fields with finite~$G_0$ norm, there is a fixed~$C^2$ map~$x\mapsto a(x)$ into the centered equivariant meridional space with norm~$E_3$ such that, for~$z=x-a(x)$ and some scalars~$c_0,c_1$,
\begin{equation}\label{eq:chemical-lift}
 \Theta[x]-\Theta[0]=L_s C z+c_0+c_1(\Psi_s)_3\,.
\end{equation}
For arbitrary centered equivariant meridional directions~$v,w$ with finite~$G_0$ norms,
\begin{align*}
 E_3(a(x))&\le C_s G_0(x)^2\,,\\
 E_3(Da(x)[v])&\le C_s G_0(x)G_0(v)\,,\\
 E_3(D^2a(x)[v,w])&\le C_s G_0(v)G_0(w)\,.
\end{align*}
The value of~$K_s z$ is independent of the choice of lift with the same density.
\end{lemma}

\begin{proof}
We first solve the constrained density equation for the quadratic remainder in the chemical potential. We then construct a right inverse of~$C$ with three angular derivatives and specify the orthogonal choice of lift.

\medskip
\noindent\emph{Step 1. The quadratic remainder.}
Write~$R=\Theta[x]-\Theta[0]-L_sCx=H_s^{\rm den}R_0 f_0+\psi$, separating the enthalpy remainder from the effective potential remainder. Since~$h(s\circ\Psi_s)/(H_s^{\rm den}R_0)=b_s/(\gamma-1)$, we have
\begin{equation*}
 f_0=\frac{b_s}{\gamma-1}\left[\det(\mathrm{Id}+Dx F_s^{-1})^{1-\gamma}
 -1-(1-\gamma)\operatorname{tr}(Dx F_s^{-1})\right]\,.
\end{equation*}
Taylor's formula and the angular interpolation used in~\eqref{eq:inverse-tensor-product} give~$A_3(f_0)\le C_sG_0(x)^2$. Each term of its first derivative contains at least one factor from~$x$ and one from the direction. The second derivative contains a factor from each direction.

\begingroup\RevisionInk{}For~$\psi$ take scalar rotations in~$E_3$. Its Newton gradient contains~$F^\top$ times the integral against~$dm(b)$ of~$k(\chi(a)-\chi(b))$, $k(y)=y/|y|^3$. A shape derivative produces one kernel derivative and one increment~$v(a)-v(b)$. Rotate both points simultaneously. Only~$b_s$ is differentiated in the mass, while the increments involve~$\mathcal R^i u$ for a map or direction~$u$. Here the superscript indicates the length of an ordered product of simultaneous rotations, including the constant spin terms. With~$B_y=B\cap(B-y)$, convexity and the interpolation in~\eqref{eq:inverse-tensor-product} give
\begin{equation*}
 \|\mathcal R^i u(\cdot+y)-\mathcal R^i u\|_{L^{6/i}(B_y)}
 \le |y|\|D\mathcal R^iu\|_{6/i}\le C_s|y|G_0(u),\qquad
 0\le i\le3,\qquad 6/0=\infty .
\end{equation*}
Here~$D$ intertwines the vector and matrix actions. For~$j$ increments the factors~$|y|^j$ reduce~$|D^j k|\le C_s|y|^{-2-j}$ to order~$-2$ (order~$-1$ without the gradient). The angular orders, including that on~$F^\top$, sum to at most three, so H\"older gives~$L^2(B_y)$. Truncating the gradient formula at~$|y|=\varepsilon$ preserves rotations and omits~$O(\varepsilon)$. The centrifugal term uses bounded moments and~$I$ bounded away from zero.

Thus for~$\mathcal F(x)=(f_0,\psi)$, $\|(f_0,\psi)\|_*=A_3(f_0)+E_3(\psi)$,
\begin{equation*}
 \|D^2\mathcal F(x)[v,w]\|_*\le C_sG_0(v)G_0(w).
\end{equation*}
By the same cancellation, a third shape derivative introduces one additional factor~$G_0(u)$. For Lipschitz directions one can first average the perturbation and directions under simultaneous rotations against a smooth central approximate identity on~$SO(3)$. This preserves axial symmetry and meridional parity. Subtract the axial mass mean to restore centering. These averages converge in~$E_3$ and uniformly in value, with bounded Lipschitz norms. The increment majorant identifies the shape variations in distributions, and weak lower semicontinuity gives the same bounds. Integrate the kernel identities along segments, first against smooth tests and then in the stated norms by duality. The third variation gives local Lipschitz continuity of~$D^2\mathcal F$, and~$\mathcal F(0)=D\mathcal F(0)=0$ gives the lower-order bounds.\endgroup{}

\medskip
\noindent\emph{Step 2. The constrained density.}
Set~$b=\|\mathcal F(x)\|_*$. Solve on~$\mathcal D_s$ the variational equation
\begin{equation*}
 \int_B(L_s q)u\,da=-\int_B R u\,da\qquad(u\in\mathcal D_s)\,.
\end{equation*}
The norm of the functional is at most~$C_s b$ since~$\sqrt{H_s^{\rm den}}R_0$ and~$(H_s^{\rm den})^{-1/2}$ are bounded. By coercivity the solution is unique, with~$\|\sqrt{H_s^{\rm den}}q\|_2\le C_s b$. The annihilator of the two constraints gives
\begin{equation}\label{eq:lift-density}
 L_s q=-R+c_0+c_1(\Psi_s)_3\,,\qquad
 q=-R_0 f_0+(H_s^{\rm den})^{-1}\psi_1\,,
\end{equation}
where
\begin{equation*}
 \psi_1=-\psi-N_s q-J_*^2 I_s^{-3}R_s\int_B R_s q\,da+c_0+c_1(\Psi_s)_3\,.
\end{equation*}
\begingroup\RevisionInk{}Pair the first equation with two smooth axisymmetric unit-integral tests supported near distinct interior heights. Their distinct height moments give an invertible system, whence~$|c_0|+|c_1|\le C_s b$.

For~$0\le i\le3$, $E_i(N_s q)\le C_s A_i(q)$ by the simultaneous rotations in Step~1. All differentiated increments of the fixed~$\Psi_s$ are~$O(|a-b|)$, leaving kernels of orders~$-1,-2$ before and after one spatial derivative. Since~$(H_s^{\rm den})^{-1}\asymp d^{m-2}$ has bounded angular derivatives through order three and~$R_0$ is radial, \eqref{eq:lift-density} and~$A_{i+1}(\psi_1)\le C E_i(\psi_1)$ imply
\begin{equation*}
 A_{i+1}(q)\le C_s(b+E_i(\psi_1))\le C_s'(b+A_i(q)),\qquad 0\le i\le2 .
\end{equation*}
Starting with~$\|q\|_2\le C_s b$ and applying the Newton estimate once more gives~$A_3(q)+E_3(\psi_1)\le C_s b$.\endgroup{}

\medskip
\noindent\emph{Step 3. A right inverse of the density variation.}
Let~$T_s=F_s/b_s$. Direct substitution gives
\begin{equation*}
 C(T_s w)=-\operatorname{div}_a(\bar R F_s^{-1}T_s w)
         =-\operatorname{div}_a(R_0 w)=:C_{\rm rad} w\,.
\end{equation*}
We first account for the second term in~\eqref{eq:lift-density}. In the collar write~$r=|a|$, $d=R_*-r$, $p=r^2R_0$ and~$H=R_0^{1/(m-1)}$. Define
\begin{equation*}
 \beta=\frac{r^2(H_s^{\rm den})^{-1}}{\partial_d(r^2R_0)}
 =\frac{J_s^{\gamma-1} b_s^{2-\gamma}}
 {K\gamma\big((m-1)H_d-2H/r\big)}\,,
\end{equation*}
where~$K$ is the pressure constant. Indeed~$R_0=H^{m-1}$ and~$(H_s^{\rm den})^{-1}=J_s^{\gamma-1}b_s^{2-\gamma}R_0^{2-\gamma}/(K\gamma)$. The denominator is bounded below on a sufficiently thin fixed collar since~$H(0)=0$ and~$H_d(0)>0$. The radial equilibrium equation bounds~$H_{dd}$ there. The reference assumptions therefore bound~$\beta$ and its angular derivatives through order three in~$W^{1,\infty}$.

Use the radial vector~$w_0=\beta\psi_1 n_a$ near the boundary and multiply it by a fixed cutoff vanishing farther inside. Where this cutoff is one,
\begin{equation*}
 C_{\rm rad}w_0=\frac{1}{r^2}\partial_d(p\beta\psi_1)
 =(H_s^{\rm den})^{-1}\psi_1+R_0\partial_d(\beta\psi_1)\,.
\end{equation*}
Thus~$q-C_{\rm rad}w_0=R_0 f_1$ with~$A_3(f_1)\le C_s b$. In fact~$f_1=-f_0-\partial_d(\beta\psi_1)$ where the cutoff is one. In the transition region~$R_0$ is bounded below and the additional term contains only the first derivative of a fixed radial cutoff. The total residual has integral zero since~$R_0w_0$ has zero boundary flux.

\begingroup\RevisionInk{}The zero mean removes the correction in~\eqref{eq:weighted-div-lift}. By~\eqref{eq:weighted-div-angular} the zero-trace meridional solution of~$C_{\rm rad}Z_{f_1}=R_0 f_1$ given there satisfies~$E_3(Z_{f_1})\le C_s A_3(f_1)\le C_s' b$. Thus~$a_0=T_s(w_0+Z_{f_1})$ depends linearly on the source pair, with~$Ca_0=q$ and~$E_3(a_0)\le C_s b$. By~\eqref{eq:density-moments}, $\int_B a_0\,dm=\int_B\Psi_s q\,da=0$ by axial symmetry and the height constraint. Subtracting~\eqref{eq:lift-density} from~$L_s Cx$ gives~\eqref{eq:chemical-lift} for~$x-a_0$.\endgroup{}

\medskip
\noindent\emph{Step 4. Orthogonality to the density kernel.}
We choose the lift orthogonal to the kernel of the density variation with respect to the Schur form defined below. For the angular estimates we first construct the projection on the full vector space. Write~$M_s=D_*+G_*$, where~$D_*=a_s+j\Pi_{\rm rig,\Psi_s}$ and~$G_*=2\omega_* j Q_{\Psi_s}L Q_{\Psi_s}$. Define
\begin{equation}\label{eq:full-schur}
 \mathbb S_s=D_*-G_*D_*^{-1}G_*\,,\qquad
 M_s^{-1}=(\mathrm{Id}-D_*^{-1}G_*)\mathbb S_s^{-1}\,.
\end{equation}
The second identity follows by multiplication. Since~$D_*$ is symmetric and coercive and~$G_*^*=-G_*$, we have
\begin{equation*}
 \langle\mathbb S_s v,v\rangle
 =\langle D_*v,v\rangle+\langle G_*v,D_*^{-1}G_*v\rangle\asymp\|v\|_V^2\,.
\end{equation*}
Both operators commute with axial rotations. Reflection in a meridian plane preserves~$D_*$ and changes the sign of~$G_*$. Hence on equivariant fields the meridional and azimuthal blocks satisfy
\begin{equation*}
 M_s=\begin{pmatrix}D_m&B\\-B^*&D_\tau\end{pmatrix}\,,\qquad
 A_s^{\rm Sch}=D_m+BD_\tau^{-1}B^*\,.
\end{equation*}
The inverse~$D_\tau^{-1}$ is the restriction of~$D_*^{-1}$ to azimuthal loads by the same symmetries. In particular~$A_s^{\rm Sch}$ is the restriction of~$\mathbb S_s$ to meridional fields. For a meridional force the term with~$D_*^{-1}G_*$ in~\eqref{eq:full-schur} is azimuthal.

With respect to the usual inner product of~$V$ on the reference ball, let~$P_{\mathcal N}$ be the orthogonal projection onto
\begin{equation*}
 \mathcal N=\{w\in V:\operatorname{div}(R_0 w)=0\}\,,\qquad
 T_s\mathcal N=\ker C\,.
\end{equation*}
Let~$A_R$ be the Riesz operator of~$T_s^*\mathbb S_s T_s$ in this inner product. Put
\begin{equation}\label{eq:full-schur-projection}
 \begin{aligned}
 A_{\mathcal N}&=P_{\mathcal N}A_RP_{\mathcal N}+\mathrm{Id}-P_{\mathcal N}\,,\\
 \Pi_{\ker C}^{\rm Sch}
 &=T_s A_{\mathcal N}^{-1} P_{\mathcal N} A_R T_s^{-1}\,.
 \end{aligned}
\end{equation}
\begingroup\RevisionInk{}Since~$T_s$ is an isomorphism on~$V$, $A_{\mathcal N}$ is coercive. For~$w=T_s^{-1}v$ put~$u=A_{\mathcal N}^{-1}P_{\mathcal N}A_Rw$. Applying~$\mathrm{Id}-P_{\mathcal N}$ gives~$u\in\mathcal N$ and testing by~$y\in\mathcal N$ gives~$\langle\mathbb S_s(T_su-v),T_s y\rangle=0$. All factors preserve axial symmetry and meridional parity, giving the desired projection with centered image by~\eqref{eq:density-moments}.

By radiality of~$R_0$, the round projection~$P_{\mathcal N}$ commutes with simultaneous rotations and reflections. The round Riesz map intertwines rotations, and~$T_s^{\pm1}$ have bounded~$W^{1,\infty}$ coefficients through three angular derivatives. Apply the difference argument of~\eqref{eq:reference-inverse-angular} to~$D_*,G_*$, then~\eqref{eq:rotation-inverse-rule} to~$D_*^{-1},A_{\mathcal N}^{-1}$ and the product in~\eqref{eq:full-schur-projection}. Weak passage to the limit gives\endgroup{}
\begin{equation}\label{eq:schur-angular-projection}
 E_i(\Pi_{\ker C}^{\rm Sch}v)\le C_s E_i(v)\qquad(0\le i\le3)\,.
\end{equation}

Finally, take~$a(x)=(\mathrm{Id}-\Pi_{\ker C}^{\rm Sch})a_0$. Then~$Ca(x)=q$, the center condition is preserved and~\eqref{eq:chemical-lift} still holds. All operations after Step~1 are fixed bounded linear maps. Thus~\eqref{eq:schur-angular-projection} and the bounds on~$\mathcal F$ and its derivatives give the three estimates of the lemma. Two lifts with the same density differ by a field annihilated by~$K_s$.
\end{proof}

\begin{proposition}[Comparison of the two responses]\label{attack:mobility}
Let~$x$ be the displacement at any time on the interval of Theorem~\ref{thm:main}, let~$z=x-a(x)$ be defined by Lemma~\ref{attack:lift}, and set~$Z=P_mM_\chi^{-1}f$. Then
\begin{equation}\label{attack:mob}
 E_3(Z-K_sz)+E_3\big((\mathrm{Id}-Da(x))Z-K_sz\big)\le C_s g_x B(f)\,.
\end{equation}
The integral in time of the square of the left side is at most~$C_s\sup_{[0,T]}g_x^2\,\bar Q_T$.
\end{proposition}

\begin{proof}
By~$\chi-\Psi_s\in C_t\mathcal X$ and the force estimates in the proof of Proposition~\ref{prop:attack-kinetic}, $B(f)$ is finite at each time. In~\eqref{eq:chemical-lift}, $\Theta[x]$ belongs to~$H^1$ at each time by the strong solution regularity. For a test~$v\in V$ integrate~$(L_s Cz)Cv$ by parts. The boundary term contains the zero trace of~$\bar R$. Since~$F^{-\top}D\Theta[x]=f/\bar R$ in the interior and~$D(\Psi_s)_3=F_s^\top e_z$, we obtain
\begin{align*}
 \mathscr H_s z&=\bar R F_s^{-\top}D\big(\Theta[x]-\Theta[0]-c_0-c_1(\Psi_s)_3\big)\\
 &=T^\top f-c_1\bar R e_z\,,\qquad T^\top=F_s^{-\top}F^\top\,.
\end{align*}
Symmetry and~$L_s Ce_z=0$ give~$\langle\mathscr H_s z,e_z\rangle=0$. Also~$\int_B f\cdot e_z\,da=0$ by the zero pressure trace, antisymmetry of the internal Newton force and the vanishing axial component of the centrifugal force. Therefore, with~$D_2=T^\top-\mathrm{Id}$,
\begin{equation*}
 c_1\int_B dm=\int_B(D_2 f)\cdot e_z\,da\,,\qquad
 |c_1|\le C_s g_x\|f\|_2\,.
\end{equation*}

\begingroup\RevisionInk{}To bound~$P_3(D_2 f)$, let~$i=1,2,3$ rotations fall on~$D_2$ and~$3-i$ on~$f$. On an annulus separated from the center, pair the factors on each sphere in~$(L^\infty,L^2),(L^4,L^4),(L^2,L^\infty)$, respectively. Sobolev embedding and radial Cauchy--Schwarz bound each product in~$L^1_rL^2_\omega$ by
\begin{equation*}
 C\|D_2\|_{L^2_rH^3_\omega}\|f\|_{L^2_rH^2_\omega}\le C_s g_x A_2(f).
\end{equation*}
The test is in~$L^\infty_rL^2_\omega$ by trace. On a central ball in~$K_1$ use H\"older exponents~$(6,2,3),(3,2,6),(2,6,3)$ for the two factors and the test, respectively, by the rotation interpolation of Lemma~\ref{attack:fullinverse} and~$H^1(K_1)\hookrightarrow L^6$ locally. For~$i=0$ move one rotation to the test or to~$D_2$, using~$\|D_2\|_\infty\le C_s g_x$ or the case~$i=1$. Radial cutoffs produce no boundary term. The same bounds cover lower orders without transfer.

Thus~$P_3(D_2f)+P_3(c_1\bar R e_z)\le C_s g_x B(f)$. By~\eqref{eq:reference-inverse-angular} and Lemma~\ref{attack:fullinverse},
\begin{equation*}
 E_3(X-M_s^{-1}\mathscr H_s z)\le E_3(X-M_s^{-1}f)+C_s P_3(f-\mathscr H_s z)\le C_s' g_x B(f).
\end{equation*}
Reflection is bounded on these norms and testing~$M_\chi X=f$ by~$e_z$ gives~$(X,e_z)_H=0$. Hence~$Z$ is centered and~$G_0(Z)\le C_s B(f)$. Lemma~\ref{attack:lift} bounds~$E_3(Da(x)[Z])$ by~$C_s g_x B(f)$, proving~\eqref{attack:mob}. Integrate the square using~$\int_0^T B(f)^2\,dt\le C_s\bar Q_T$ since~$K_F$ and the collar cover~$B$.\endgroup{}
\end{proof}

\subsubsection{The time derivative of the momentum correction}\label{sec:attack-drift}

Set~$B_\chi=\Pi_{\rm rig,\chi}+2\varpi Q_\chi LQ_\chi$, so~$M_\chi=a_\chi+jB_\chi$. In this calculation~$V=P_mW$ denotes the meridional velocity. We write~$H^1(B;\mathbb R^3)$ for the test space when both occur. Introduce the full fields~$e_I,b_I$ and the meridional field~$E$ by
\begin{equation*}
 e_I=M_\chi^{-1}jW\,,\qquad
 b_I=-M_\chi^{-1}\big(M_\chi'[V]e_I+j\Omega_\chi LW\big)\,,\qquad
 E=P_m e_I\,.
\end{equation*}
Here~$M_\chi'[V]$ is the derivative in the map direction~$V$ with both test fields fixed. Differentiating~$M_\chi e_I=jW$ and using~\eqref{eq:full-material} gives
\begin{equation}\label{eq:momentum-correction}
 M_\chi e_I'=jW_t-M_\chi'[V]e_I=M_\chi(b_I-W-X)\,,\qquad e_I'=b_I-W-X\,.
\end{equation}
This identity in~$H^1(B)$ follows by time differences of the inverse, since~$\chi\in H^1_t C^1$ and~$W_t\in L^2_t H$ on each finite interval.

Write~$\Lambda_0=1-\Delta_{\rm rot}=1-\sum_i\mathcal R_i^2$ for simultaneous rotations on the round ball, and put
\begin{align*}
 B_i(W)&=\|\Lambda_0^{i/2}W\|_{L^2(R_0\,da)}\,,\qquad
 U_1=G_0(W)\,,\qquad w_1=\|W\|_{H^1}\,,\\
 N_e&=B_2(W)+w_1\,,\qquad P_T=e+\sqrt{eD_T}\,.
\end{align*}
\begingroup\RevisionInk{}Since~$|\mathcal R^j\bar R|\le C_s R_0$ for~$j\le2$ and~$D\bar R$ is bounded on~$K_1$, Lemma~\ref{attack:fullinverse} gives~$G_0(e_I)\le C_s B(\bar R W)\le C_s' N_e$. For~$i=2,4$ we have~$B_i(W)\le C_s E_{i-1}(W)$ by treating the outer rotation as one ordinary derivative plus spin. Hence~\eqref{eq:angular-levels} gives~$\int_0^T B_2(W)^2\,dt\le C_s k^2$. Alternatively integrate~$B_2(W)^2\le B_0(W)B_4(W)$ by Cauchy--Schwarz to get~$C_s\sqrt{eD_T}$ since~$\int_0^T w_1^2\,dt\le C_s e$. Together with~$\|W\|_\infty\le C(w_1+\|DW\|_\infty)$ and Proposition~\ref{axis:reduction} at time zero this proves\endgroup{}
\begin{equation}\label{eq:comp-initial}
 \int_0^T N_e^2\,dt\le C_s\min(P_T,k^2)\,,\qquad
 \int_0^T U_1^2\,dt\le C_s D_T\,,\qquad N_e(0)\le C_s\sqrt e\,.
\end{equation}

In this subsection use~$C=C_\chi$ for the material stress tensor~$C(F)$ in the proof of Lemma~\ref{attack:fullinverse}, so~$a_\chi(u,v)=\int_B C Du:Dv\,da$. Define
\begin{align*}
 h_\chi&=|\chi_\perp|/|a_\perp|\,,\qquad W_\tau=P_\tau W\,,\qquad
 T_a=\bar R h_\chi^{-1}W\otimes W_\tau\,,\\
 S&=C'[V]De_I-T_a\,,\qquad k_e=B_\chi'[V]e_I\,.
\end{align*}
The derivative~$C'[V]$ is taken through~$F$ in direction~$DV$. For~$n=a/|a|$, equivariance gives~$\operatorname{Div}T_a=\bar R\Omega_\chi LW$ and~$T_an=0$ on each material sphere. We have
\begin{align}
 A_3(T_a)+\|T_a\|_\infty&\le C_s w_1 U_1\,,\qquad
 \|\Omega_\chi LW\|_{H^1}\le C_s\|DW\|_\infty w_1\,,\label{eq:comp-conv}\\
 A_3(S)+\|S\|_\infty+A_2(\bar R k_e)&\le C_s U_1 N_e\,.\label{eq:comp-source}
\end{align}
\begingroup\RevisionInk{}The polar cap and product bounds following~\eqref{eq:attack-gyroprime} apply directly to~$T_a$ with~$q=h_\chi$. The second bound in~\eqref{eq:comp-conv} follows as in~\eqref{loc:accelrhs} since~$LW=DW\,La$ off the axis. Use~\eqref{eq:inverse-tensor-product} for~$D_F C(F)[DV]De_I$, with~$\|D_F C(F)\|_\infty+A_3(D_F C(F))\le C_s$, $G_0(V)\le C U_1$ and~$G_0(e_I)\le C_s N_e$. For~$k_e$ differentiate the Gram formula as in~\eqref{eq:full-operator-difference}. Each differentiated profile or moment replaces~$r_i(\chi)$ by~$S_iV$ for a constant skew matrix~$S_i$ or zero. Use~$D(\mathcal G^{-1})[V]=-\mathcal G^{-1}D\mathcal G[V]\mathcal G^{-1}$ and~$|D\mathcal G[V]|+|\varpi'|\le C_s\|V\|_H$ in both gyroscopic projections. This gives~$A_2(\bar R k_e)\le C_sU_1N_e$ as required in~\eqref{eq:comp-source}.\endgroup{}

\begin{proposition}\label{prop:material-drift}
Under the hypotheses of Theorem~\ref{thm:main}, take~$k^2=e+G_T$ sufficiently small. Then
\begin{align}
 \left(\int_0^T G_0(b_I)\,dt\right)^2
 &\le C_s\big(D_T\min(P_T,k^2)+e^2\big)\notag\\
 &\le C_s\big(D_TP_T+e(e+\bar Q_T)\big)\,.\label{eq:comp-drift}
\end{align}
The same right side bounds~$\|S_R\|_{L^1(0,T;\mathcal H_0)}^2$, where~$S_R$ is given in~\eqref{eq:comp-normal} and, on the fixed collar,
\begin{equation*}
 \mathcal H=H^1_d H^2(S^2)\,,\qquad
 \mathcal H_0=\{q\in\mathcal H:q|_{d=0}=0\}\,.
\end{equation*}
\end{proposition}
\begin{proof}
We estimate the angular derivatives and recover the ordinary normal derivative from the stress. Near the center we instead use interior regularity in physical coordinates.

\medskip
\noindent\emph{Step 1. The stress on an annulus.}
\begingroup\RevisionInk{}In the equation for~$b_I$, $-\int_B\operatorname{Div}T_a\cdot\phi\,da=\int_B T_a:D\phi\,da$ since~$T_an=0$. Combining this term with~$-C'[V]De_I$ gives, for~$T_1=C Db_I+S$,\endgroup{}
\begin{equation}\label{eq:drift-stress}
 \int_B T_1:D\phi\,da=-(B_\chi b_I+k_e,\phi)_H\qquad(\phi\in H^1(B;\mathbb R^3))\,.
\end{equation}
In particular~$\operatorname{Div}T_1=\bar R(B_\chi b_I+k_e)$ and~$T_1n=0$ in the weak normal trace sense. Testing the equation by~$b_I$ and using~\eqref{eq:comp-source} gives~$\|b_I\|_{H^1}\le C U_1N_e$. In~\eqref{eq:full-operator-difference} use~$\|b_I\|_\infty\le C(\|b_I\|_2+\|Db_I\|_\infty)$ on the ball. Apply~\eqref{eq:reference-inverse-angular} to~$M_s b_I=(M_s-M_\chi)b_I+M_\chi b_I$. Transfer the outermost rotation of~$\bar R k_e$ to the test at order three. This gives
\begin{equation}\label{eq:comp-high}
 E_3(b_I)\le C_s U_1N_e+C_sg_x\big(E_3(b_I)+\|Db_I\|_\infty\big)\,.
\end{equation}

On~$r_0\le r\le R_*$ with fixed~$r_0>0$, let~$q=T_1n$ and~$\Pi_n=\mathrm{Id}-n\otimes n$. Decomposing each row into a radial and a tangential part gives
\begin{equation}\label{eq:annular-stress}
 q_r=\bar R(B_\chi b_I+k_e)-\frac{2}{r}q
                     -\frac1r\operatorname{div}_{S^2}(T_1\Pi_n)\,.
\end{equation}
\begingroup\RevisionInk{}By~\eqref{eq:inverse-tensor-product} and~\eqref{eq:comp-source}, $\|T_1\|_{L^2_rH^3_\omega}\le C_s B_*$, where
\begin{equation*}
 B_*=U_1N_e+E_3(b_I)+g_x\|Db_I\|_\infty .
\end{equation*}
The surface divergence in~\eqref{eq:annular-stress} takes one angular derivative of the stress, so it suffices to estimate two angular derivatives of the body force. Thus~$\|q\|_{L^2_rH^3_\omega}+\|q_r\|_{L^2_rH^2_\omega}\le C_s B_*$. Integrating against~$r^2\phi$ away from~$r_0$ and subtracting~\eqref{eq:drift-stress} leaves~$R_*^2\int_{S^2}q(R_*)\cdot\phi(R_*)\,d\omega=0$, so the trace vanishes. Both~$q$ and~$Db_I\Pi_n$ are bounded pointwise by~$C_s B_*$ via~$H^1_rH^2_\omega\hookrightarrow L^\infty$, using~$E_3(b_I)$ for the tangential columns. For~$\xi=F^{-\top}n$,
\begin{equation*}
 J(\mu|\xi|^2\mathrm{Id}+(\mu+\lambda)\xi\otimes\xi)\partial_n b_I
 =q-Sn-(C[Db_I\Pi_n])n .
\end{equation*}
Uniform positivity and~\eqref{eq:comp-source} give~$\|Db_I\|_{\infty,\{r\ge r_0\}}\le C_s B_*$.\endgroup{}

\medskip
\noindent\emph{Step 2. A neighborhood of the center.}
\begingroup\RevisionInk{}Choose two nested larger concentric balls interior to~$K_F\cap K_1$, with physical images~$O_1\Subset O_2$ and uniform positive distances between the successive boundaries. For~$u^p=u\circ\chi^{-1}$ write~$M_4=\|W^p\|_{H^3(O_2)}$. The composition estimates used to prove~\eqref{eq:attack-core}, applied to the uniformly~$H^3$ inverse maps, give~$\int_0^T M_4^2\,dt\le C_s e$. Reflection preserves both regions, so~$\|V^p\|_{H^3(O_2)}\le C M_4$. Coercivity gives~$\|e_I\|_{H^1}\le C_s w_1$. The load~$\rho(W^p-(B_\chi e_I)^p)$ satisfies the same bound in~$H^1(O_2)$ by the rigid projection formula and~$H^2\cdot H^1\subset H^1$. Thus~$\|e_I^p\|_{H^3(O_1)}\le C_s w_1$. Differentiating the principal form at fixed material tests gives the physical stress\endgroup{}
\begin{equation*}
 (\operatorname{div}V^p)\sigma(De_I^p)
 -\sigma(De_I^p DV^p)-\sigma(De_I^p)(DV^p)^\top\,.
\end{equation*}
The terms come from differentiating~$J$, $De_I F^{-1}$ and the inverse transpose on the test, respectively. Since~$H^2$ is an algebra in three dimensions the~$H^2(O_1)$ norm of this tensor is at most~$C_s w_1M_4$. In the central ball we estimate the convection as a volume force. By~\eqref{eq:comp-conv} the~$H^1(O_1)$ norm of~$\rho(\Omega_\chi LW)^p$ is at most~$C_s\|DW\|_\infty w_1$. The terms~$\rho(B_\chi b_I+k_e)^p$ are bounded there in~$H^1$ by~$C_sU_1N_e$ using the rigid profiles, the bound on~$\|b_I\|_{H^1}$ and the derivative of the Gram matrix. The interior~$H^3$ estimate on the smaller ball and Sobolev embedding now give
\begin{equation*}
 \|Db_I\|_{\infty,\{r\le r_0\}}\le C_s(U_1N_e+w_1M_4)\,.
\end{equation*}

Combining the two regions, first absorb~$C_sg_x\|Db_I\|_\infty$ in the annular estimate with the central bound included. Then insert the resulting inequality in~\eqref{eq:comp-high} and reduce the geometric threshold to absorb~$C_sg_x E_3(b_I)$. It follows that
\begin{equation}\label{eq:drift-pointwise}
 G_0(b_I)\le C_s(U_1N_e+w_1M_4)\,.
\end{equation}
\begingroup\RevisionInk{}Before absorption approximate~$\chi,W$ at almost every time as in Lemma~\ref{attack:fullinverse}, preserving equivariance and meridional parity of~$\chi$. For each smooth approximant~\eqref{eq:comp-source} and the rotation differences first give finite~$E_3(b_I)$. Bounded angular derivatives of its tensor give~$\|C Db_I\|_{L^2_r H^3_\omega}\le C_{\rm app}E_3(b_I)$, so the normal equation and interior estimate yield finite~$\|Db_I\|_\infty$ without absorption. Now apply the uniform bounds. Convergence of the data in~$C^1,E_3$ and the interior norms gives convergence of the coefficients, sources and~$e_I$ in the variational equations. Coercivity identifies the weak limit of~$b_I$ and lower semicontinuity gives~\eqref{eq:drift-pointwise}.

By Cauchy--Schwarz, \eqref{eq:comp-initial} and~\eqref{eq:energy-tail}, the two products in~\eqref{eq:drift-pointwise} have squared~$L^1_t$ norms bounded by~$C_s D_T\min(P_T,k^2)$ and~$C_s e^2$, respectively. This proves~\eqref{eq:comp-drift}.\endgroup{}

\begingroup\RevisionInk{}For the collar product rule up to~$t=0$, $C\in H^1_tL^\infty$ and~$e_I\in C_tH^1$. By~\eqref{eq:momentum-correction} and the coefficient and Gram formulas, $\|e_I'\|_{H^1}\le C_s(\|W_t\|_H+\|V\|_{W^{1,\infty}}\|e_I\|_{H^1})\in L^2(0,T)$. Thus~$C De_I\in H^1_t L^2$ on each finite interval.\endgroup{}

\medskip
\noindent\emph{Step 3. The normal component of the stress.}
On each material sphere put
\begin{equation*}
 j_A=|\operatorname{cof}F\,n|\,,\quad N=\frac{\operatorname{cof}F\,n}{j_A}\,,\quad
 \nu=2\mu+\lambda\,,\quad m_\chi=\frac{\gamma N}{\nu j_A}\,,\quad c_J=\frac{2\mu\gamma}{\nu}\,.
\end{equation*}
Here~$j_A$ is the area Jacobian of the restriction of~$\chi$, and~$j_{A,s}$ is the corresponding reference quantity. Define
\begin{equation*}
 R=\gamma\log(J/J_s)-c_J\log(j_A/j_{A,s})\,,\qquad
 R^\sharp=R+DR[E]\,.
\end{equation*}
In this formula~$D$ applied to a function of the map denotes its shape derivative. For~$B_u=Du F^{-1}$, the determinant and cofactor formulas give
\begin{align*}
 D\log J[u]&=\operatorname{tr} B_u\,,\qquad
 D\log j_A[u]=\operatorname{tr}B_u-N\cdot B_uN\,,\\
 DR[u]&=\frac{\gamma}{\nu}\big(\lambda\operatorname{tr}B_u+2\mu N\cdot B_uN\big)
       =m_\chi\cdot(C Du)n\,.
\end{align*}
In the last identity~$(C Du)n=j_A\sigma(B_u)N$. For an equivariant azimuthal field reflection changes the sign of the field and preserves the scalar contraction. The contraction is therefore zero. Differentiating this identity along a meridional variation gives the same cancellation for the coefficient derivative. Thus~$DR[E]=DR[e_I]$ and~$DR[X]=DR[Z]$. Differentiating~$R^\sharp$ and inserting~\eqref{eq:momentum-correction} cancels~$DR[V]$ with~$DR[W]$. Since~$T_a n=0$,
\begin{align}
 (R^\sharp)'+DR[Z]
 &=S_R=Dm_\chi[V]\cdot(C De_I)n +m_\chi\cdot T_1n\,.\label{eq:comp-normal}
\end{align}
\begingroup\RevisionInk{}Apply~\eqref{eq:annular-stress} also to~$C De_I$, with zero traction and divergence~$\bar R(B_\chi e_I-W)$. Using~\eqref{eq:comp-source} for~$T_1$ gives
\begin{equation*}
 \|(C De_I)n\|_{\mathcal H_0}\le C_s N_e,\qquad
 \|T_1n\|_{\mathcal H_0}\le C_s(G_0(b_I)+U_1N_e).
\end{equation*}
The two tangent columns determine~$j_A,N$ by their oriented cross product and are controlled in~$\mathcal H$ by~$E_3(\chi)$, their variations by~$E_3(V)$. Since~$\mathcal H$ is an algebra by radial trace and spherical multiplication, $\|m_\chi\|_{\mathcal H}\le C_s$ and~$\|Dm_\chi[V]\|_{\mathcal H}\le C_s U_1$. Thus~\eqref{eq:comp-normal} bounds~$\|S_R\|_{\mathcal H_0}$ by~$C_s(G_0(b_I)+U_1N_e)$. Apply~\eqref{eq:comp-drift} and~$\|U_1N_e\|_{L^1_t}^2\le C_s D_T\min(P_T,k^2)$ by~\eqref{eq:comp-initial}.\endgroup{}
\end{proof}

\paragraph{A scalar functional of both velocity components.}
Recall the radial primitive~$J_0 g(r)=r^{-2}\int_r^{R_*}s^2g(s)\,ds$ on the fixed collar. For a full vector field~$u$, before taking either reflection projection, define
\begin{equation}\label{eq:comp-one-form}
 \mathcal L_\chi[u]=m_\chi\cdot J_0\left\{\bar R B_\chi u-
   r^{-1}\operatorname{div}_{S^2}\big[(C_\chi Du)\Pi_n\big]\right\}\,.
\end{equation}
Here~$J_0g(R_*)=0$ and~$\partial_r J_0g=-g-2J_0g/r$. Thus~$J_0:L^2_d H^2_\omega\to\mathcal H_0$ is bounded. The divergence term uses three angular derivatives of the stress. The estimates for~$C(F)-C(F_s)$ in~\eqref{eq:inverse-tensor-product}, the tangent columns in Step~3 and~\eqref{eq:comp-source} imply
\begin{align*}
 \|\mathcal L_s[u]\|_{\mathcal H_0}&\le C_s E_3(u)\,,\\
 \|(\mathcal L_\chi-\mathcal L_s)[u]\|_{\mathcal H_0}
 &\le C_s g_x G_0(u)\,,\\
 \|D\mathcal L_\chi[V]e_I\|_{\mathcal H_0}&\le C_s U_1N_e\,.
\end{align*}
Indeed, in the last bound differentiation inside~$J_0$ gives~$\bar R k_e$ and the angular divergence of~$C'[V]De_I$, whose required norms are bounded by~\eqref{eq:comp-conv} and~\eqref{eq:comp-source}. The outer derivative uses~$Dm_\chi[V]$. For the difference bound the same expansion uses~$\|m_\chi-m_s\|_{\mathcal H}\le C_s g_x$ and the differences of the two tensors and lower-order profiles.

For a tensor~$T$ and a full field~$u$, put
\begin{equation*}
 \mathscr D T=r^{-1}\operatorname{div}_{S^2}(T\Pi_n)\,,\qquad
 A_\chi u=\bar R B_\chi u-\mathscr D(C_\chi Du)\,.
\end{equation*}
Thus~$\mathcal L_\chi[u]=m_\chi\cdot J_0(A_\chi u)$. If~$Tn$ has zero outer trace, integration of~$r^{-2}\partial_r(r^2Tn)=\operatorname{Div}T-\mathscr D T$ gives
\begin{equation*}
 Tn=J_0(\mathscr D T-\operatorname{Div}T)\,.
\end{equation*}
The identity holds first in distributions on the annulus. When the two divergences belong to~$L^2$, $r^2 Tn$ has a radial~$H^1$ representative with values in~$L^2(S^2)$ and the weak normal trace fixes its integration constant. Applying this formula to the stresses of~$X,e_I,W$, all with zero traction, gives
\begin{align}
 (C_\chi DX)n&=J_0(f-A_\chi X)\,,\notag\\
 (C_\chi De_I)n&=J_0(\bar R W-A_\chi e_I)\,,\notag\\
 (C_\chi DW)n&=-J_0(A_\chi W+\bar R W_t+f+\bar R\Omega_\chi LW)\,.\label{eq:three-radial-stresses}
\end{align}
The last line follows from~\eqref{eq:full-material}. We use it in~$L^2$ since~$\bar R W_t\in L^2_tL^2$. The first two identities give
\begin{align*}
 DR[Z]+\mathcal L_\chi[X]&=m_\chi\cdot J_0 f\,,\\
 DR[E]+\mathcal L_\chi[e_I]&=m_\chi\cdot J_0(\bar R W)\,.
\end{align*}

Define the corrected scalar by
\begin{align*}
 \mathcal Y&=R^\sharp+\mathcal L_\chi[e_I]+\mathcal L_s[x]\\
 &=R+m_\chi\cdot J_0(\bar R W)+\mathcal L_s[x]\,.
\end{align*}
We differentiate the second expression in~$L^2$. Indeed~$m_\chi\in H^1_t\mathcal H$ by the estimates for the tangential columns, $J_0(\bar R W)\in H^1_tL^2$ and~$\mathcal L_s[x]\in H^1_t\mathcal H_0$. Also~$R'=DR[V]=m_\chi\cdot(C_\chi DW)n$ by reflection. Substituting the last line of~\eqref{eq:three-radial-stresses} cancels~$m_\chi\cdot J_0(\bar R W_t)$ before taking any angular derivatives. Since~$V=W-P_\tau W$, we obtain
\begin{equation}\label{eq:comp-y}
 \begin{aligned}
 \mathcal Y'+m_\chi\cdot J_0 f&=F_1+F_2\,,\\
 F_1&=Dm_\chi[V]\cdot J_0(\bar R W)
                   -m_\chi\cdot J_0(\bar R\Omega_\chi LW)\,,\\
 F_2&=-(\mathcal L_\chi-\mathcal L_s)[W]-\mathcal L_s[P_\tau W]\,.
 \end{aligned}
\end{equation}

\begingroup\RevisionInk{}The collar bounds~$r\ge c$, $R_0^2\le C_s R_0$ and the angular bounds on~$b_s$ imply~$\|J_0(\bar R u)\|_{\mathcal H_0}\le C_s\|\bar R u\|_{L^2_dH^2_\omega}\le C_s'\|u\|_{H_r,A^2}$. Moreover~$K_2^{1/2}\asymp_s B_2(W)$ by skew-adjointness in~$H_r$, $[\Lambda_0,\mathcal R_i]=0$, and bounded multiplication by~$b_s^{\pm1/2}$. Thus~\eqref{eq:azimuth-bound} at~$i=2$ and the estimate of~$Dm_\chi[V]$ give\endgroup{}
\begin{align}
 \|F_1\|_{\mathcal H_0}&\le C_s\big(E_3(W)+\|DW\|_\infty\big)B_2(W)\,,\notag\\
 \left(\int_0^T\|F_1\|_{\mathcal H_0}\,dt\right)^2
 &\le C_s D_T\min\big(\sqrt{eD_T},k^2\big)\,.\label{eq:direct-scalar-source}
\end{align}
The second line uses Cauchy--Schwarz and the two integral estimates for~$B_2(W)^2$ preceding~\eqref{eq:comp-initial}.

The same source can be written in terms of the stress~$T_1$. Since~$\mathscr D T_a=\operatorname{Div}T_a=\bar R\Omega_\chi LW$ by~$T_a n=0$, \eqref{eq:annular-stress} gives
\begin{align*}
 T_1 n&=-J_0\big(A_\chi b_I+DA_\chi[V]e_I+\bar R\Omega_\chi LW\big)\,,\\
 DA_\chi[V]e_I&=\bar R k_e-\mathscr D(C'[V]De_I)\,.
\end{align*}
Insert this and the second line of~\eqref{eq:three-radial-stresses} into~\eqref{eq:comp-normal}. The two terms involving~$A_\chi e_I$ and~$DA_\chi[V]e_I$ combine into~$-D\mathcal L_\chi[V]e_I$. This yields
\begin{equation}\label{eq:scalar-stress-source}
 F_1=S_R+D\mathcal L_\chi[V]e_I+\mathcal L_\chi[b_I]\,.
\end{equation}
\begingroup\RevisionInk{}The three terms in~\eqref{eq:scalar-stress-source} obey a common bound. By Proposition~\ref{prop:material-drift} their squared~$L^1(0,T;\mathcal H_0)$ norms are at most\endgroup{}~$C_s(D_T\min(P_T,k^2)+e^2)$. Indeed, the pointwise estimates for~$\mathcal L_\chi$ give~$C_s U_1N_e$ and~$C_s G_0(b_I)$ for the second and third terms, respectively. The first term in~$F_2$ has squared~$L^2(0,T;\mathcal H_0)$ norm at most~$C_s(\sup_{[0,T]}g_x^2)D_T$. In the second term of~$F_2$ the fixed viscosity and the rigid projection preserve toroidal parity. Their contractions with the meridional~$m_s$ vanish. Only the gyroscopic term remains, and its fixed profiles give
\begin{equation*}
 \|\mathcal L_s[P_\tau W]\|_{\mathcal H_0}\le C_s B_2(W)\,,\qquad
 \int_0^T\|\mathcal L_s[P_\tau W]\|_{\mathcal H_0}^2\,dt\le C_sP_T\,.
\end{equation*}
At~$t=0$, \eqref{axis:initial} gives~$\|J_0(\bar R W(0))\|_{\mathcal H_0}\le C_s B_2(W(0))\le C_s'\sqrt e$. By~\eqref{eq:comp-initial} and the bound on the initial displacement, $\|\mathcal L_\chi[e_I]+\mathcal L_s[x]\|_{\mathcal H_0}\le C_s\sqrt e$ at the same time. Both corrections have zero surface trace. Since~$B(f)\in L^2(0,T)$, also~$m_\chi\cdot J_0 f\in L^2(0,T;\mathcal H_0)$. The second representation of~$\mathcal Y$ is continuous in~$L^2$. Integrating~\eqref{eq:comp-y} in this space and using the bounds on all three terms gives~$\mathcal Y-\mathcal Y(0)\in W^{1,1}(0,T;\mathcal H_0)$. Thus~$\mathcal Y$ has the trace of~$R(0)$ from the initial~$C^1$ map.
\subsection{The initial value and the time integral of the restoring response}\label{sec:newtransfer}

\begingroup\RevisionInk{}We use the moving mass correction of Sect.~\ref{sec:attack-drift} with the restoring operator~$K_s$ at equilibrium. The resulting evolution equation also yields the dyadic estimate in Sect.~\ref{sec:ageweights}. Put~$k^2=e+G_T$ and recall that~$\int_0^T B(f)^2\,dt\le C_s\bar Q_T$ by the interior overlap.\endgroup{}

\begin{proposition}\label{prop:fixedtransfer}
On every interval of Theorem~\ref{thm:main} with~$k^2=e+G_T$ sufficiently small,
\begin{equation}\label{eq:strongrestoring}
 \int_0^T\big(E_3(K_s z)^2+E_3(Z)^2\big)\,dt
 \le C_s\big(e+\sqrt{eD_T}\big)+C_s k^2(D_T+\bar Q_T)\,.
\end{equation}
For every~$\epsilon>0$ the right side is at most~$C_{s,\epsilon}e+\epsilon D_T+C_s k^2(D_T+\bar Q_T)$.
\end{proposition}

\begin{proof}
We extend the two fixed forms to the full vector space and estimate the resolvent through three angular derivatives. We then apply the resulting time convolution estimate to the corrected displacement.

\medskip
\noindent\emph{Step 1. A positive extension of the density form.}
Write~$S=A_s^{\rm Sch}$ on the meridional space and use~$\mathbb S_s$ from~\eqref{eq:full-schur} on all of~$V$. We complexify the spaces with scalar products linear in the first variable. On centered meridional fields~$K_s=S^{-1}\mathscr H_s$. To differentiate in all angular directions we extend both forms to the full space before taking inverses.

Put~$w_0=h'(R_0)$ and~$\mathcal Y_0=L^2(B,w_0\,da)$. In this proof, we denote by~$\mathcal H$ the bounded self-adjoint operator given by
\begin{equation*}
 (\mathcal H q,u)_{\mathcal Y_0}=\int_B(L_s q)\overline u\,da\,,\qquad
 \mathcal H=H_s^{\rm den}/w_0+J_c\,.
\end{equation*}
The first term is a multiplier bounded above and below by positive constants. The operator~$J_c$ is compact. Indeed, after conjugation by~$\sqrt{w_0}$ the Newton kernel is bounded by~$C_s|a-b|^{-1}\in L^2(B\times B)$, since~$w_0^{-1/2}$ is bounded. The inertia term has rank at most one. Write
\begin{equation*}
 m_0(q)=\int_B q\,da\,,\qquad m_3(q)=\int_B(\Psi_s)_3 q\,da\,,\qquad
 M=\int_B dm\,.
\end{equation*}

For an axisymmetric density with~$m_0(q)=0$, set~$q_c=q-M^{-1}m_3(q)Ce_z$. By~\eqref{eq:density-moments}, $m_3(Ce_z)=M$ and~$q_c\in\mathcal D_s$. Since~$L_s Ce_z=0$, the spectral bound~\eqref{eq:gapfront} on the real and imaginary parts gives
\begin{equation*}
 (\mathcal H q,q)_{\mathcal Y_0}+|m_3(q)|^2
 =(\mathcal H q_c,q_c)_{\mathcal Y_0}+|m_3(q)|^2
 \asymp_s\|q\|_{\mathcal Y_0}^2\,.
\end{equation*}
To allow nonzero mass, fix an axisymmetric~$q_*\in C_c^\infty(B)$ of integral one. Apply the bound to~$q-m_0(q)q_*$ and estimate the cross term by half the lower bound and~$C_s|m_0(q)|^2$. Thus adding~$c_{\rm mass}|m_0(q)|^2$ with~$c_{\rm mass}$ sufficiently large gives coercivity on all axisymmetric densities.

The axisymmetric subspace and its orthogonal complement reduce~$\mathcal H$ and~$J_c$. Let~$J_\perp$ denote the restriction of~$J_c$ to the zero-mean subspace in the azimuthal variable and take~$H_s^{\rm den}/w_0\ge c_0>0$. In this subspace choose a finite-dimensional space~$F$ invariant under axial rotations, meridional reflection and complex conjugation, with orthogonal projection~$P_F$ such that
\begin{equation*}
 \|J_\perp-P_FJ_\perp P_F\|\le c_0/2\,.
\end{equation*}
Indeed, the functions~$\varphi/w_0$ with~$\varphi\in C_c^\infty(B)$ of zero azimuthal mean and finite azimuthal Fourier series span a dense subspace. Orthogonality to them forces all nonzero azimuthal coefficients to vanish in distributions. Each such function generates a finite-dimensional invariant space. Take increasing sums with dense union. Strong convergence of the projections is uniform on the compact closure of the image of the unit ball under~$J_\perp$, and self-adjointness gives the other side of the approximation. Orthonormalization preserves the representation~$p_i=\varphi_i/w_0$ of the basis vectors.

Define~$\mathcal H_+$ on~$\mathcal Y_0$ by polarization of
\begin{align}
 (\mathcal H_+ q,q)_{\mathcal Y_0}
 &=(\mathcal H q,q)_{\mathcal Y_0}+|m_3(q)|^2+c_{\rm mass}|m_0(q)|^2
                    +\|J_\perp\|\|P_F q\|_{\mathcal Y_0}^2\,.\label{eq:positive-density-extension}
\end{align}
On the second subspace the compact term is bounded below by~$-\|J_\perp\|\|P_F q\|_{\mathcal Y_0}^2-(c_0/2)\|q\|_{\mathcal Y_0}^2$. Hence~$\mathcal H_+\ge c_s\mathrm{Id}$ on the full space. When either argument belongs to~$\mathcal D_s$, the added terms vanish.

The ordered rotation differences of~$\mathcal H_+$ through order three are bounded on~$\mathcal Y_0$. The pressure ratio has this regularity by the reference assumptions. In the Newton kernel each derivative of~$|y|^{-1}$ is paired with a difference of two rotated reference positions, bounded by~$C_s|a-b|$. Thus the same square integrable bound applies after conjugation by~$\sqrt{w_0}$. The inertia and moment profiles and the functions~$\varphi_i$ have bounded angular derivatives. The radial weight is invariant.

\medskip
\noindent\emph{Step 2. A uniform estimate for the resolvent.}
Use~$T_s$ from Lemma~\ref{attack:lift} and write
\begin{equation}\label{eq:round-restoring}
 D_0w=CT_sw=-\operatorname{div}(R_0w)\,,\qquad
 \widehat A_s=T_s^*\mathbb S_s T_s\,,\qquad
 K_+=\widehat A_s^{-1}D_0^*\mathcal H_+D_0\,.
\end{equation}
Here~$\langle D_0^*q,w\rangle=(q,D_0w)_{\mathcal Y_0}$. The map~$D_0:V\to\mathcal Y_0$ intertwines the simultaneous rotations on vectors and the scalar rotations on densities. It is bounded since~$R_0\sqrt{w_0}=O(d^{m/2})$ and~$|R_0'|\sqrt{w_0}=O(d^{(m-2)/2})$ in the collar, even when~$w_0$ is not integrable. By Step~4 of Lemma~\ref{attack:lift}, $\widehat A_s$ and its inverse have three bounded rotation differences. Thus~$K_+$ is bounded on~$E_i$ for~$0\le i\le3$.

For~$z_0\ne0$, $\phi=\arg z_0$ and~$|\phi|\le3\pi/4$, equip~$V$ with the norm
\begin{equation*}
 \|w\|_{z_0}^2=|z_0|\|w\|_V^2+\|D_0w\|_{\mathcal Y_0}^2\,.
\end{equation*}
Denote this Hilbert space by~$V_{z_0}$. The map~$J_{z_0}w=(|z_0|^{1/2}w,D_0w)$ is an isometry into~$V\oplus\mathcal Y_0$ and intertwines rotations. Consequently the Riesz operator~$\mathbb B_{z_0}$ of~$\mathfrak B_{z_0}=z_0\widehat A_s+D_0^*\mathcal H_+D_0$ in~$V_{z_0}$ satisfies
\begin{align*}
 \mathbb B_{z_0}&=J_{z_0}^*\operatorname{diag}(e^{i\phi}A_R,\mathcal H_+)J_{z_0}\,,\\
 \operatorname{Re}\big(e^{-i\phi/2}(\mathbb B_{z_0}w,w)_{z_0}\big)
 &\ge c_s\cos(3\pi/8)\|w\|_{z_0}^2\,,
\end{align*}
where~$A_R$ is the round Riesz operator of~$\widehat A_s$ in~$V$. All three rotation differences act only on the diagonal operators, with bounds independent of~$z_0$.

\begingroup\RevisionInk{}Put~$\|w\|_{\mathcal H_i(z_0)}=\|\Lambda_0^{i/2}w\|_{z_0}$. Since rotations act unitarily on~$V_{z_0}$, the preceding coercivity bound also holds for the conjugates of~$\mathbb B_{z_0}$. Applying~\eqref{eq:rotation-inverse-rule} successively through order three and using the ordered rotation identity following~\eqref{axis:intertwine}, we obtain
\begin{equation*}
 \|\mathbb B_{z_0}^{-1} f_0\|_{\mathcal H_i(z_0)}
 \le C_s\|f_0\|_{\mathcal H_i(z_0)}
 \qquad(i=0,1,2,3)
\end{equation*}
uniformly in~$z_0$. The Riesz representative of~$\widehat A_s v$ in~$V_{z_0}$ is~$J_{z_0}^*(|z_0|^{-1/2}A_R v,0)$. Since~$J_{z_0}$ intertwines rotations and~$A_R$ has bounded rotation differences through order three, we have
\begin{equation*}
 \|\mathfrak B_{z_0}^{-1}\widehat A_s v\|_{\mathcal H_i(z_0)}
 \le C_s |z_0|^{-1/2}E_i(v)\,.
\end{equation*}\endgroup{}
Returning to~$V$ gives~$E_i(u)\le C|z_0|^{-1/2}\|u\|_{\mathcal H_i(z_0)}$. Since~$(z_0+K_+)^{-1}=\mathfrak B_{z_0}^{-1}\widehat A_s$, we conclude that
\begin{equation}\label{eq:full-sector-resolvent}
 \|z_0(z_0+K_+)^{-1}\|_{E_i\to E_i}\le C_s\qquad(0\le i\le3)\,.
\end{equation}

We now impose the physical constraints on the resolvent equation. Axial rotations and meridional reflection preserve the two forms, so uniqueness preserves the equivariant meridional space. For a centered field~$v$ in this space put~$u=(z_0+K_+)^{-1}T_s^{-1}v$. The equation with test~$T_s^{-1}e_z$ reads
\begin{equation*}
 (z_0+M)m_3(CT_su)=(v,e_z)_H=0\,.
\end{equation*}
Indeed~$S(y,e_z)=(y,e_z)_H=m_3(Cy)$, $L_sCe_z=0$ and~$m_3(Ce_z)=M$. Only the center term of~\eqref{eq:positive-density-extension} contributes to the density pairing. Since~$-M$ lies outside the sector, $T_su$ is centered. On this space~$T_sK_+T_s^{-1}=S^{-1}\mathscr H_s=K_s$ by~\eqref{eq:full-schur} and~\eqref{eq:density-moments}. Using~$T_s^{\pm1}$ on~$E_3$ in~\eqref{eq:full-sector-resolvent} gives
\begin{equation}\label{eq:sector-resolvent}
 \|z_0(z_0+K_s)^{-1}\|_{E_3\to E_3}\le C_s\qquad
 (z_0\ne0\,,\ |\arg z_0|\le3\pi/4)\,.
\end{equation}
The same restriction gives boundedness of~$K_s$ on each~$E_i$, $0\le i\le3$.

\medskip
\noindent\emph{Step 3. Two estimates in time.}
\begingroup\RevisionInk{}For~$t\ge1$ deform the Cauchy contour for~$e^{-tK_s}$ to the rays~$\arg z_0=\pm3\pi/4$ joined on the right at radius~$1/t$. By~\eqref{eq:sector-resolvent} the complementary sector contains the spectrum of~$-K_s$ and the outer arc vanishes by exponential decay. Since~$K_s(z_0+K_s)^{-1}=\mathrm{Id}-z_0(z_0+K_s)^{-1}$,
\begin{equation*}
 \|e^{-tK_s}\|_{E_3\to E_3}+t\|K_se^{-tK_s}\|_{E_3\to E_3}
 \le C_s\left(1+\int_{1/t}^\infty e^{-ctr}(r^{-1}+t)\,dr\right)\le C_s'.
\end{equation*}
For~$0\le t\le1$ use the exponential series for bounded~$K_s$. Thus~$\|K_s e^{-tK_s}\|\le C_s/(1+t)$ for all~$t\ge0$. The argument applies to~$K_+$ on each~$E_i$ by~\eqref{eq:full-sector-resolvent}.\endgroup{}

\begingroup\RevisionInk{}For the Fourier transform in time we use~$\widehat v(\tau)=(2\pi)^{-1/2}\int_{\mathbb R}e^{-it\tau}v(t)\,dt$. Extend centered meridional~$F\in L^2(0,T;E_3)$ by zero and let~$u=(\mathbf1_{t>0}K_s e^{-tK_s})*F$ on~$\mathbb R$. For~$\epsilon>0$ the Fourier multiplier from~$e^{-\epsilon t}F$ to~$e^{-\epsilon t}u$ is~$K_s(\epsilon+i\tau+K_s)^{-1}$, uniformly bounded by~\eqref{eq:sector-resolvent}. Plancherel and monotone convergence as~$\epsilon\downarrow0$ give\endgroup{}
\begin{equation}\label{eq:fixed-time-convolution}
 \int_0^T E_3(u(t))^2\,dt\le C_s\int_0^T E_3(F(t))^2\,dt\,.
\end{equation}
\begingroup\RevisionInk{}Write~$\mathcal K(t)=\mathbf1_{t\ge0}K_se^{-tK_s}$. Since~$\|\mathcal K(t)\|\le C_s/(1+t)$ for~$t>0$, Minkowski gives
\begin{equation*}
 \|\mathcal K(\cdot)v_0+\mathcal K*H_1\|_{L^2_t E_3}
 \le C_s\big(E_3(v_0)+\|H_1\|_{L^1_t E_3}\big).
\end{equation*}\endgroup{}

\medskip

\begingroup\RevisionInk{}\noindent\emph{Step 4. The momentum correction.}
Let~$u=z=x-a(x)$, $q=P_m W=x'$, $E=P_m e_I$, $b=P_m b_I$, $A_h=\mathrm{Id}-Da(x)$ and~$d_h=A_h E$. By~\eqref{eq:full-gyro-form}, $\langle M_\chi v,e_z\rangle=(v,e_z)_H$. Testing the defining equations for~$e_I$ and~$b_I$ preceding~\eqref{eq:momentum-correction} against~$e_z$ gives~$(E,e_z)_H=(b,e_z)_H=0$, since~$(W,e_z)_H=0$, the azimuthal product has zero axial component, and~$\langle M_\chi'[q]v,e_z\rangle=0$. By~\eqref{eq:momentum-correction}, $E'=b-q-Z$ in~$H^1$. Hence~$u'=A_h q$ and~$d_h'=A_h E'-D^2a(x)[q,E]$ give
\begin{equation}\label{eq:ageactual}
 \begin{aligned}
 (u+d_h)'+K_s(u+d_h)&=H_1+H_2+K_s d_h\,,\\
 H_1&=A_h b-D^2a(x)[q,E]\,,\qquad H_2=K_su-A_h Z\,.
 \end{aligned}
\end{equation}

To justify the chain rule, only finiteness on~$[0,T]$ is needed. By Proposition~\ref{prop:attack-kinetic} and its proof, $D_T,\bar Q_T<\infty$. Thus~$W,e_I,X,b_I$ have integrable~$G_0$ norms by Lemma~\ref{attack:fullinverse}, \eqref{eq:comp-initial} and~\eqref{eq:comp-drift}. They are spatially~$C^1$ almost everywhere in time. Indeed this holds for~$W$ by the strong class. For~$e_I,X$ use Step~1 of Proposition~\ref{prop:material-drift} with~$S=0$ and loads~$\bar R W,f$ in~$L^2_rH^2_\omega$ away from the center. Traction and tangential columns belong to~$H^1_rH^2_\omega$, so normal matrix inversion gives a continuous last column. For~$b_I$ the additional stress~$S=C'[q]De_I-T_a$ is now continuous, including on the axis by equivariance. At the center use interior~$H^3$ regularity with~$H^1$ loads and Step~2 of the same proposition.

The intersection~$C^1(\overline B)\cap E_3$ with norm~$G_0$ is separable. Measurability follows from the variational equations in~$H^1$, rotation differences and gradient averages at a countable dense set. Integrating~$q,b-q-Z$ there from any good time recovers the continuous~$H^1$ representatives of~$x,E$ even at zero. Lemma~\ref{attack:lift} therefore gives~\eqref{eq:ageactual} in~$E_3$. By the same lemma, \eqref{eq:comp-initial} and~\eqref{eq:drift-pointwise},
\begin{equation*}
 E_3(u(0)+d_h(0))\le C_s\sqrt e,\qquad
 E_3(d_h)\le C_s N_e,\qquad E_3(H_1)\le C_s(U_1 N_e+w_1 M_4).
\end{equation*}
Variation of constants gives the common formula
\begin{equation*}
 K_su=\mathcal K(t)(u(0)+d_h(0))+\mathcal K*H_1
       +\mathcal K*(H_2+K_s d_h)-K_s d_h .
\end{equation*}
By Cauchy--Schwarz as in~\eqref{eq:comp-drift}, $\|H_1\|_{L^1_tE_3}^2\le C_s(k^2D_T+e^2)$. Also~$\|d_h\|_{L^2_tE_3}^2\le C_sP_T$ and~\eqref{attack:mob} bounds the squared~$L^2_tE_3$ norms of~$H_2,Z-K_su$ by~$C_sk^2\bar Q_T$. Step~3 and boundedness of~$K_s$ now give~\eqref{eq:strongrestoring}. Use Young's inequality on~$\sqrt{eD_T}$ for the last assertion.\endgroup{}
\end{proof}
\subsection{Velocity gradients and angular regularity}
\label{sec:full-kinetic}

Let~$[0,T]$ be an interval of Theorem~\ref{thm:main} and set
\begin{equation*}
 k^2=e+G_T\le k_0^2\,,\qquad p=1+\frac1m\,,\qquad c=1-\frac1m\,.
\end{equation*}
The following bound uses only geometric smallness and the lower-order estimates of Theorem~\ref{thm:main}. The constants are independent of~$D_T$ and~$\bar Q_T$. We prove that for every~$\eta>0$,
\begin{equation}\label{eq:full-lip-new}
 \int_0^T\big(\|D_aW\|_\infty^2+\|w\|_{H^2(\Omega(t))}^2+\|f\|_2^2\big)\,dt
        \le C_{s,\eta} e+\eta G_T\,.
\end{equation}
\begingroup\RevisionInk{}Here~$w=W\circ\chi^{-1}$. Assume~$e>0$ by uniqueness and set~$t_0=(k^2/e)^{1/p}$.\endgroup{}

\paragraph{The acceleration and the pressure gradient.}
\begingroup\RevisionInk{}For~$X_a,Z_a,P_a,J_1,g$ from~\eqref{eq:attack-body}--\eqref{eq:angular-inputs}, the sum of the squared~$L^2_t$ norms of~$P_a,Z_a^p,J_1$ in~$H,H^2(\Omega(t)),\mathbb R$, respectively, over~$[b,T]$ is bounded by~$C_s E_*(b)$ by~\eqref{loc:kinetictail} and~\eqref{eq:energy-tail}. For~$\tau$ from~\eqref{eq:attack-pivot}, \eqref{eq:positive-load-tail} also gives\endgroup{}
\begin{equation}\label{eq:att-accel}
 \int_b^T\|P_a\|_{H^1}^2\,dt\le C_s E_*(b)\qquad(\tau/2\le b\le T)\,.
\end{equation}

Recall that~$I_A=\{t\in[0,T]:A\le1+t<2A\}$ for dyadic~$A\ge1$. On every nonempty~$I_A$, \eqref{loc:pressure-tail} of Proposition~\ref{loc:gradpressure} and~$t_0\ge1$ give
\begin{equation}\label{eq:att-shell}
 \sup_{I_A}\|d^{m/2}DU\|_2^2+\int_{I_A}\|d^mDU\|_2^2\,dt
 \le C_s E_*(A-1)\le C_s k^2 A^{-p}\,.
\end{equation}
By~$f^p=(f/J)\circ\chi^{-1}$ and~$\bar R\asymp d^{m-1}$ we have~$\|f^p\|_2^2=\int_B|f|^2/J\,da\asymp\|f\|_2^2\le C_s\|d^{m-1}D_aU\|_2^2$. In~\eqref{eq:pressure-window} take~$\Delta\ge\max(1,T-b)$ and use~$p-2/m=c$. Since the constant is now fixed by Theorem~\ref{thm:main},
\begin{equation}\label{eq:att-critical}
 \int_b^T\big(\|d^{m-1}D_a U\|_2^2+\|w\|_{H^2(\Omega(t))}^2\big)\,dt
 \le C_s k^2(t_0+b)^{-c}\,.
\end{equation}
\begingroup\RevisionInk{}On~$I_A$ this is~$O_s(k^2 A^{-c})$, as illustrated by the model profile~$\partial_d U=k e^{-td^m}$ on a layer of thickness~$H_A=A^{-1/m}$ over a full late interval, since~$A H_A^{2m-1}=A^{-c}$. Pointwise~$\|f(t)\|_2^2\le C_s E_*(t)$ by~$m>2$ and~\eqref{loc:pressure-tail}. At~$b=0$, $k^2 t_0^{-c}=e t_0^{2/m}\le e t_0=(k^2)^{1/p}e^{1-1/p}$ gives the last two terms of~\eqref{eq:full-lip-new} by Young.\endgroup{}

\paragraph{The velocity and the response including rotation.}
\begingroup\RevisionInk{}In~\eqref{eq:full-gyro-form} write~$X_f=M_\chi^{-1}f$, $Z_f=P_mX_f$, $S=C_\chi DZ_f$ and~$B_\chi=\Pi_{\rm rig,\chi}+2\varpi Q_\chi LQ_\chi$. Axial averaging preserves the pairing and contracts~$H^1$, so coercivity gives~$\|X_f\|_{H^1}\le C_s g$. As in Lemma~\ref{attack:fullinverse}, on~$O=\Omega(t)$,
\begin{equation*}
 w=\mathcal S_O(w+\rho P_a^p-f^p),\qquad
 X_f^p=\mathcal S_O(X_f^p-\rho(B_\chi X_f)^p+f^p),\qquad f^p=\rho\nabla U^p .
\end{equation*}
The Gram formula and Sobolev embedding bound the loads excluding~$f^p$ in~$L^6$ by~$C_s(J_1+\|P_a\|_V)$ and~$C_s g$, respectively, when~$P_a\in V$. Use~$\|D\mathcal S_O l\|_\infty\le C_s\|l\|_6$ on these terms. By~\eqref{eq:patch-sum} and~\eqref{eq:annuli-minimum}, $\|D\mathcal S_O f^p\|_\infty^2\le C_s\mathfrak d(f^p)^2\le C_s' k\mathfrak p(t)$ with~$\mathfrak p(t)=\|d^mD_aU(t)\|_2$. Pull back, using bounded~$C_\chi$ and commutation of reflection with~$\chi^{-1}$, to obtain\endgroup{}
\begin{align}
 \mathcal R_f(t)&:=\|D_a X_f\|_\infty^2+\|D_a Z_f\|_\infty^2+\|S\|_\infty^2
 \le C_s\big(g^2+k\mathfrak p(t)\big)\le C_s' k^2\,,\label{eq:response-slice}\\
 \|D_aW\|_\infty^2&\le C_s\big(J_1^2+\|P_a\|_V^2+k\mathfrak p(t)\big)
       \quad\text{for almost every }t>0\,.\notag
\end{align}
The last inequality in~\eqref{eq:response-slice} uses~\eqref{eq:H1-velocity} and~$\mathfrak p(t)\le C_s\|d^{m/2}D_a U\|_2\le C_s' k$.

Write~$\mathcal G=\|D_aW\|_\infty^2+\mathcal R_f$ and~$\delta_*=(p-1)/2=1/(2m)$. We use~\eqref{eq:velocity-gradient-tail} for the velocity and integrate the first bound in~\eqref{eq:response-slice} for the stress and the two responses. By~\eqref{eq:energy-tail}, \eqref{loc:pressure-tail}, and~\eqref{eq:tail-powers} with~$r=1/2$,
\begin{align}
 \int_b^T\mathcal G\,dt
 &\le C_s\left(E_*(b)+k\int_b^T\mathfrak p(t)\,dt\right)
 \le C_s' k^2(t_0+b)^{-\delta_*}\,.\label{eq:stress-gradient-tail}
\end{align}
At~$b=0$ the last term is~$C_s' k^2(e/k^2)^{\delta_*/p}$. By Young's inequality and~$k^2=e+G_T$ this is bounded by~$C_{s,\eta}e+\eta G_T$. Combining this bound with the estimates for~$w$ and~$f$ above, with~$\eta/2$ in each, proves~\eqref{eq:full-lip-new}.

\paragraph{The chemical potential and the gravitational field.}
We need the following bounds for the material chemical potential and its product with the density. Let~$v=(\rho\circ\chi)U$. We claim that
\begin{equation}\label{eq:att-static}
 \|v\|_{L^2_dH^3_\omega}+\|\partial_d v\|_{L^2_d L^\infty_\omega}
      \le C_s k\quad\text{on the collar}\,.
\end{equation}

\begingroup\RevisionInk{}The enthalpy increment is~$H_s D_J$ with~$H_s=h(s)\circ\Psi_s$ and~$D_J=(J_s/J)^{1/(m-1)}-1$. By~\eqref{eq:inverse-tensor-product}, $\|D_J\|_\infty+A_3(D_J)\le C_s k$. The chain rule gives~$|DD_J|\le C_s(|D(F-F_s)|+k|DF_s|)$, so~$\|\sqrt d\,\partial_d D_J\|_{L^2_d L^\infty_\omega}\le C_s k$ by the estimate following~\eqref{loc:mixed-column}. As~$H_s\asymp d$ with bounded derivative, $\|\partial_d(H_s D_J)\|_{L^2_dL^\infty_\omega}\le C_s k$.\endgroup{}

For~$u_\Phi=\Phi\circ\chi-\Phi_s\circ\Psi_s$, the same increment estimate as in Step~1 of Lemma~\ref{attack:lift} gives
\begin{equation}\label{eq:potential-increments}
 \|u_\Phi\|_{C^1}+E_3(u_\Phi)
 +\|(\nabla\Phi)\circ\chi-(\nabla\Phi_s)\circ\Psi_s\|_{A^3}\le C_s k\,.
\end{equation}
Indeed, integrate the first variation along~$\Psi_s+\theta x$. Each integrand has one factor from~$x$. For the field kernel the increment~$|x(a)-x(b)|\le C_s k|a-b|$ leaves the majorant~$C_s k|a-b|^{-2}$. The same power holds in~$L^2(B\cap(B-y))$ at fixed~$y=b-a$ after three simultaneous rotations, by the exponents~$6/i$ for an increment of angular order~$i$. The factor~$F^\top$ in the gradient of the potential obeys the same product bound. The change in the interior mean is at most~$C_s k$.

For the estimates of the Newtonian field we also need extensions of the maps to the whole space. Extend~$x$ by reflection across the sphere and a smooth cutoff. Extend~$\Psi_s-\mathrm{Id}$ by a bounded~$C^5$ extension with compact support. For example, in the exterior collar one may use the sum of its values at radii~$R_*-j(r-R_*)$, $1\le j\le6$, with weights~$c_j$ satisfying~$\sum_{j=1}^6 c_j(-j)^i=1$ for~$0\le i\le5$, and then cut off. The extended maps~$\Psi_s$ and~$\chi=\Psi_s+x$ are small Lipschitz perturbations of the identity. Both are bi-Lipschitz on~$\mathbb R^3$. The~$L^\infty$ and~$A^3$ bounds on the gradients of the perturbations are preserved up to a fixed factor.

The enthalpy and potential estimates, including the normalization of the mean, give~$\|U\|_\infty+\|U\|_{A^3}\le C_s k$ on~$B$ and~$\|\partial_d U\|_{L^2_dL^\infty_\omega}\le C_s k$ on the collar. Apply the product rule to~$v=(\bar R/J)U$. The angular bound follows by multiplication on each sphere. For the normal derivative use
\begin{equation*}
 |D(\rho\circ\chi)|\le C_s\big(d^{m-2}+d^{m-1}|DF|\big)\,,\qquad
 \|\sqrt d\,DF\|_{L^2_dL^\infty_\omega}\le C_s\,.
\end{equation*}
Since~$m>2$, both coefficients on the right of the first inequality are bounded in~$L^2_dL^\infty_\omega$. This proves~\eqref{eq:att-static}.

\paragraph{Angular estimates for the force and the response.}
Set~$\Lambda=\Lambda_0^{1/2}$ on the round ball, with simultaneous rotations on all vector or tensor indices. For~$0\le\sigma\le3$ use the norms
\begin{equation*}
 E_\sigma(u)=\|\Lambda^\sigma u\|_{H^1}\,,\quad
 \|u\|_{\mathcal A^\sigma}=\|\Lambda^\sigma u\|_2\,,\quad
 P_\sigma(l)=\|\Lambda^\sigma l\|_{(H^1)'}\,.
\end{equation*}
\begingroup\RevisionInk{}Rotations act unitarily on the full test space~$H^1(B;\mathbb R^3)$ and its dual. At integer orders skew symmetry and commutation with~$\Lambda_0$ give equivalence with the ordered derivative norms. In particular, the spectral~$E_3$ used here for interpolation is equivalent to the norm in~\eqref{eq:geometryfront}. Put~$h_b=b_s^{1/2}$ and~$l=h_b^{-1}f$. Multiplication by~$h_b^{\pm1}$ is bounded in all three scales by the product rule and the angular~$W^{1,\infty}$ bounds for~$b_s$ at integer orders, then by duality and interpolation.\endgroup{}

We estimate the force, the elliptic response and the chemical potential together. Put
\begin{align*}
 \mathcal B_\sigma^2&=E_\sigma(X_f)^2+\|(DZ_f,S,\bar R U)\|_{\mathcal A^\sigma}^2\,,\\
 \widetilde{\mathcal B}_\sigma^2&=P_\sigma(l)^2+\mathcal B_\sigma^2\,.
\end{align*}
Since~$P_0(f)\le C g$ by axial averaging, coercivity and~\eqref{eq:force-lift} imply~$\widetilde{\mathcal B}_0\le C_s g$.

\emph{Order three.}
\begingroup\RevisionInk{}Subtract the equilibrium force on the same test. By Piola and zero pressure trace,
\begin{equation*}
 f=\operatorname{Div}\big(P(\bar R/J)\operatorname{cof}F-P(\bar R/J_s)\operatorname{cof}F_s\big)
 +\bar R\big((\nabla\Phi)\circ\chi-(\nabla\Phi_s)\circ\Psi_s\big)
\end{equation*}
in the weak pairing on~$H^1$. Factor~$K R_0^\gamma$ from the tensor and apply~\eqref{eq:inverse-tensor-product} to~$b_s^\gamma,J^{-\gamma}$ and the cofactor. Its~$\mathcal A^3$ norm is~$O_s(k)$ and the gradient intertwines simultaneous rotations. For the volume term use~\eqref{eq:potential-increments} through order two and transfer one rotation to the test as in~\eqref{eq:reference-inverse-angular}. Thus~$P_3(f)\le C_s k$.

At each time, the quantity~$B(f)$ is finite by the bounds for~$dDF,dF$ in Proposition~\ref{prop:attack-kinetic}. Hence~$E_3(X_f)$ is finite by Lemma~\ref{attack:fullinverse} at that time. By~\eqref{eq:response-slice} and coercivity, $\|X_f\|_{W^{1,\infty}}\le C_s k$. Apply~\eqref{eq:reference-inverse-angular} and~\eqref{eq:full-operator-difference} to obtain~$E_3(X_f)\le C_s k+C_s k E_3(X_f)$. Absorb for small~$k_0$. Reflection and~\eqref{eq:inverse-tensor-product} give~$\|S\|_{\mathcal A^3}\le C_s(E_3(Z_f)+k\|DZ_f\|_\infty)\le C_s' k$. With~$\|\bar R U\|_{\mathcal A^3}\le C_s k$ on the ball from the proof of~\eqref{eq:att-static}, this proves~$\widetilde{\mathcal B}_3\le C_s k$.\endgroup{}

\emph{Order one.}
\begingroup\RevisionInk{}Write~$R_i=(e_i\times a)\cdot D_a$, $S_i v=-e_i\times v$ and~$\mathcal R_i=R_i+S_i$, differentiating~$Q^{-1}u(Qa)$. The interpolation preceding~\eqref{eq:inverse-tensor-product} gives~$\|R_i F\|_6+\|R_i C_\chi\|_6\le C_s$, since the spin terms are bounded. For~$u=u^p\circ\chi$ with~$u^p\in H^2(O)$,
\begin{equation*}
 D\mathcal R_i u=(D^2 u^p\circ\chi)[F,R_i\chi]+(D u^p\circ\chi)D(R_i\chi)+S_i Du .
\end{equation*}
Here~$F,R_i\chi$ are bounded and~$D(R_i\chi)$ is~$R_i F$ plus a constant matrix multiple of~$F$. Thus the middle term and~$(R_i C_\chi)Du$ cost at most~$C_s\|D u^p\|_{L^3(O)}$ in~$L^2$. By density and the uniform physical Sobolev inequality,\endgroup{}
\begin{equation}\label{eq:one-rotation-physical}
 E_1(u)+\|C_\chi Du\|_{\mathcal A^1}\le C_s\|u^p\|_{H^2(O)}\,.
\end{equation}
For~$u=W$, \eqref{eq:att-critical} now gives~$\int_b^T E_1(W)^2\,dt\le C_s k^2(t_0+b)^{-c}$. For~$u=X_f,Z_f$ use~\eqref{loc:physical-lame} and reflection to obtain
\begin{equation*}
 \|Z_f^p\|_{H^2(O)}\le\|X_f^p\|_{H^2(O)}\le C_s\big(\|f\|_2+g\big)\,.
\end{equation*}
The scalar term follows from~$F^\top f=\bar R DU$. Since~$R_0$ is radial,
\begin{equation}\label{eq:att-scalar-rotation}
 \begin{aligned}
 R_0 R_i U&=b_s^{-1}(R_i\chi)\cdot f\,,\\
 R_i(\bar R U)&=(R_ib_s) R_0 U+(R_i\chi)\cdot f\,.
 \end{aligned}
\end{equation}
Finally, transfer a rotation in~$\mathcal R_i l$ to the test, using tangency at the boundary and~$\|\mathcal R_i\varphi\|_2\le C\|\varphi\|_{H^1}$. This gives~$P_1(l)\le C_s\|f\|_2$. Thus~$\widetilde{\mathcal B}_1\le C_s(\|f\|_2+g)$.

\emph{Interpolation.}
Put~$p_0=p$, $p_1=c$. The three estimates, \eqref{eq:energy-tail} and~\eqref{eq:att-critical} give
\begin{equation}\label{eq:att-force-endpoints}
 \int_b^T\widetilde{\mathcal B}_i^2\,dt
 \le C_s k^2(t_0+b)^{-p_i}\quad(i=0,1)\,,\qquad
 \sup_{[0,T]}\widetilde{\mathcal B}_3\le C_s k\,.
\end{equation}
\begingroup\RevisionInk{}At~$b=A-1$ we may replace~$t_0+b$ by~$A$. For~$i\le\sigma\le3$ put~$r=(3-\sigma)/(3-i)$ and~$\delta_i(\sigma)=(1+p_i)r-1$. H\"older with spectral weights~$(1+n(n+1))^\sigma$ gives~$\widetilde{\mathcal B}_\sigma\le\widetilde{\mathcal B}_i^r\widetilde{\mathcal B}_3^{1-r}$, with endpoints read directly. A second application on~$I_A$ bounds the squared integral norm by~$C_s(k^2 A^{-p_i})^r(k^2 A)^{1-r}=C_s k^2 A^{-\delta_i(\sigma)}$. In particular, $i=0$ gives\endgroup{}
\begin{equation}\label{eq:att-subtop}
 \int_{I_A}\mathcal B_\sigma^2\,dt\le C_s k^2 A^{-p+(1+p)\sigma/3}
 \qquad(0\le\sigma\le3)\,.
\end{equation}

\subsection{Pressure relaxation near the vacuum boundary}\label{sec:newcausal}

Fix an interval~$[0,T]$ of Theorem~\ref{thm:main}. In this subsection write~$(K*v)(t)=\int_0^t K(t-u)v(u)\,du$. Write~$\Sigma=S^2$ and use~$0<d<h_c$ in a fixed collar. For a reference pressure~$\bar p$ and a relaxation rate~$\lambda_d$ set
\begin{equation*}
 \bar p=d^m p_c(d,\omega)\,,\qquad
 \lambda_d=d^m l_c(d,\omega)\,,\qquad K_d(t)=\exp(-t\lambda_d)\quad(t\ge0)\,.
\end{equation*}
The fixed profiles~$p_c,l_c$ have positive lower bounds and belong to~$\mathcal H$ below. For example, one may take~$\bar p$ to be the reference pressure and~$\lambda_d$ to be a positive constant multiple of~$\bar p$. Recall the spaces
\begin{align*}
 \mathcal H&=H^1((0,h_c);H^2(\Sigma))\,,\qquad
 \mathcal H_0=\{u\in\mathcal H:u|_{d=0}=0\}\,,\\
 \|u\|_{\mathcal T}^2&=\int_0^{h_c}
     \big(\|\partial_d u\|_{H^2(\Sigma)}^2+d^{-2}\|u\|_{H^2(\Sigma)}^2\big)\,dd\,.
\end{align*}
By Hardy's inequality~$\mathcal T$ is~$\mathcal H_0$ with an equivalent norm. The trace at~$d=0$ is a spatial trace.

\begin{lemma}[Pressure response with initial data]\label{lem:causalexact}
Let~$A:E_3\to\mathcal H_0$ be a fixed bounded linear map. With the inverse in Lemma~\ref{attack:fullinverse} and the correction in~\eqref{eq:momentum-correction}, put~$E=P_m e_I$, $Z=P_m X$, $b=P_m b_I$ and
\begin{equation*}
 \mathfrak H_d q=q-\lambda_d K_d*q\,.
\end{equation*}
For~$0\le a\le t\le T$ the continuous representatives satisfy
\begin{align}
 \mathfrak H_d(-Ax)(t)
 &=K_d(t-a)\big(\mathfrak H_d(-Ax)(a)-AE(a)\big)+AE(t)\notag\\
 &\quad+\int_a^t K_d(t-v)\big(AZ(v)-Ab(v)-\lambda_d AE(v)\big)\,dv\,.\label{eq:causalreal}
\end{align}
Moreover,
\begin{equation}\label{eq:causalzero}
 \|\bar p K_d*(AZ)\|_{L^2(0,T;\mathcal T)}\le C\|A\|\|Z\|_{L^2(0,T;E_3)}\,.
\end{equation}
The other terms in~$\bar p \mathfrak H_d(-Ax)$ in~\eqref{eq:causalreal} with~$a=0$ have combined~$L^2(0,T;\mathcal T)$ norm at most
\begin{equation*}
 C\|A\|\big(E_3(x(0)+E(0))+\|E\|_{L^2(0,T;E_3)}+\|b\|_{L^1(0,T;E_3)}\big)\,.
\end{equation*}
The constants depend only on the collar, $m$, the two profile norms and their positive lower bounds.
\end{lemma}

\begin{proof}
\begingroup\RevisionInk{}By Step~4 of Proposition~\ref{prop:fixedtransfer}, $x,E\in W^{1,1}(0,T;E_3)$ and~$E'=b-x'-Z$. For~$q=-Ax$, convolution differentiation in~$\mathcal H_0$ gives
\begin{equation*}
 (\partial_t+\lambda_d)\mathfrak H_d q=q'=AZ-Ab+(AE)',\qquad \mathfrak H_d q(0)=q(0).
\end{equation*}
Solving from~$a$ and integrating~$(AE)'$ by parts gives~\eqref{eq:causalreal} since~$\partial_v K_d(t-v)=\lambda_d K_d(t-v)$. The initial coefficient is~$-A(x(0)+E(0))$ at~$a=0$. At~$a>0$ the history in~$\mathfrak H_d(-Ax)(a)$ still starts at zero.\endgroup{}

\begingroup\RevisionInk{}For inputs extended by zero in time, the kernel~$\bar p K_d(t)\mathbf1_{t>0}e^{-\varepsilon t}$, $\varepsilon>0$, has multiplier
\begin{equation*}
 M_\varepsilon=\frac{d^m p_c}{\varepsilon+i\tau+d^m l_c}.
\end{equation*}
Write~$B_\Sigma=H^2(\Sigma)$, $L(d)=\|(\partial_d p_c,\partial_d l_c)\|_{B_\Sigma}$, $a_\tau=\varepsilon+|\tau|$ and~$u_\tau=d^m/(a_\tau+d^m)$. The denominator has modulus at least~$c(a_\tau+d^m)$. Hence\endgroup{}
\begin{align}
 \|M_\varepsilon\|_{B_\Sigma}&\le C u_\tau\,,\qquad
 \|\partial_d M_\varepsilon\|_{B_\Sigma}
      \le C u_\tau\big(d^{-1}+L(d)\big)\,.\label{eq:causal-multiplier}
\end{align}
\begingroup\RevisionInk{}Indeed~$Q_\varepsilon=(\varepsilon+i\tau+d^m l_c)^{-1}$ satisfies~$\|d^m Q_\varepsilon\|_{B_\Sigma}\le C u_\tau$ by differentiating twice in angle and using~$H^1(\Sigma)\hookrightarrow L^4(\Sigma)$ on first derivatives. The algebra property of~$B_\Sigma$ gives the second estimate from
\begin{equation*}
 \partial_d M_\varepsilon=\frac{m}{d}M_\varepsilon(1-d^m l_c Q_\varepsilon)
 +d^m Q_\varepsilon(\partial_d p_c-M_\varepsilon\partial_d l_c).
\end{equation*}\endgroup{}

\begingroup\RevisionInk{}For~$z\in\mathcal H_0$, multiplication in~$B_\Sigma$, Hardy's inequality for~$z/d$ and~$\sup_d\|z(d)\|_{B_\Sigma}\le\sqrt{h_c}\|\partial_d z\|_{L^2_d B_\Sigma}$ for the~$L(d)$ term give~$\|M_\varepsilon z\|_{\mathcal T}\le C\|z\|_{\mathcal H}$. For a depth-independent~$z\in B_\Sigma$ and smooth cutoff~$\eta_0$ the same calculation gives
\begin{equation*}
 \|\eta_0 M_\varepsilon z\|_{\mathcal T}^2
 \le C\|z\|_{B_\Sigma}^2
 \left(\int_0^{h_c}\frac{d^{2m-2}}{(a_\tau+d^m)^2}\,dd
       +\min(1,a_\tau^{-2})\right)
 \le C' a_\tau^{-1/m}\|z\|_{B_\Sigma}^2
\end{equation*}
by scaling~$d=a_\tau^{1/m}y$, with constants also depending on~$\eta_0$. In both cases apply Plancherel. On each bounded time interval the kernel~$\bar p K_d(t)\mathbf1_{t>0}$ without the extra damping belongs to~$L^1_t\mathcal H_0$ by the algebra property and the exponential series. Thus the damped outputs converge in~$L^2_t\mathcal T$ there by Young's inequality. In~$\dot H^{-r}(\mathbb R;B_\Sigma)$ we use the squared Fourier weight~$|\tau|^{-2r}$. Since~$a_\tau^{-1/m}\le|\tau|^{-1/m}$ almost everywhere, the contribution of a surface input to the output norm is bounded by~$C\|v\|_{\dot H^{-1/(2m)}(\mathbb R;B_\Sigma)}$ whenever this norm is finite. For the zero-trace input we obtain\endgroup{}
\begin{equation}\label{eq:causal-zero-general}
 \|\bar p K_d*v\|_{L^2(0,T;\mathcal T)}
 \le C\|v\|_{L^2(0,T;\mathcal H_0)}\,.
\end{equation}
Taking~$v=AZ$ proves~\eqref{eq:causalzero}.

\begingroup\RevisionInk{}The exponential has~$B_\Sigma$ norm bounded by a polynomial in~$td^m$ times~$e^{-ctd^m}$. A depth derivative introduces the factor~$Ctd^m(d^{-1}+L(d))$ and may increase the degree of the polynomial. Changing variables to~$td^m$ in the squared time integral gives a factor~$d^{-m}$. Thus for~$z\in\mathcal H$,\endgroup{}
\begin{align}
 \|\bar p K_d(\cdot)z\|_{L^2(0,\infty;\mathcal T)}^2
 &\le C\int_0^{h_c}\big((d^{m-2}+d^m L(d)^2)\|z\|_{B_\Sigma}^2
                   +d^m\|\partial_d z\|_{B_\Sigma}^2\big)\,dd\notag\\
 &\le C\|z\|_{\mathcal H}^2\,.\label{eq:causal-initial}
\end{align}
Here~$m>1$ and~$\mathcal H\hookrightarrow C_d B_\Sigma$. By time translation and Minkowski's inequality this also bounds~$\bar p K_d*v$ by~$C\|v\|_{L^1(0,T;\mathcal H)}$, which applies to~$Ab$. Finally multiplication by~$\bar p$ or~$\lambda_d$ maps~$\mathcal H$ boundedly to~$\mathcal H_0$. This controls~$\bar p AE(t)$ and permits~$v=\lambda_d AE$ in~\eqref{eq:causal-zero-general}. The estimates give the stated bound.
\end{proof}

\subsubsection{The surface value and low temporal frequencies}

Let~$n_\chi$ be the outward unit normal and~$j_\chi$ the surface area Jacobian in the material parametrization. Put
\begin{equation*}
 g_\chi=(\nabla V_\rho-\varpi^2 y_\perp)\circ\chi\big|_{\partial B}\,,\qquad
 f_\Gamma=\log\frac{n_\chi\cdot g_\chi}{n_s\cdot g_s}
        +(c_J-1)\log\frac{j_\chi}{j_s}\,,\qquad c_J=\frac{2\mu\gamma}{2\mu+\lambda}\,.
\end{equation*}
The subscript~$s$ denotes the reference quantities. The normal effective gravity stays positive by~\eqref{eq:hydrostatic}, the small~$C^1$ change of the map and the Newton increment estimate. Recall that~$D_T=\int_0^T(E_3(W)^2+\|D_aW\|_\infty^2)\,dt$. We consider the contribution of~$f_\Gamma$ with a fixed smooth cutoff~$\eta_0(d)$ satisfying~$\eta_0(0)=1$.

\begin{proposition}\label{prop:face-wave}
On the interval of Theorem~\ref{thm:main}, for every~$\delta>0$,
\begin{equation}\label{eq:facecost}
 \big\|\eta_0\bar p\big(K_d(t)f_\Gamma(0)+K_d*\partial_t f_\Gamma\big)
 \big\|_{L^2(0,T;\mathcal T)}^2
 \le C_{s,\delta} e+\delta(G_T+D_T)\,.
\end{equation}
The constants are independent of~$T$.
\end{proposition}

\begin{proof}
We estimate the shape derivative at two angular orders. The combination of an integrable low-order norm and a square-integrable high-order norm then controls the low temporal frequencies of the surface motion.

\medskip
\noindent\emph{Step 1. The effective gravity at the surface.}
For a variation~$V$ of the map put~$H(V)=E_3(V)+\|DV\|_\infty+\|V\|_{H^1}$. We show
\begin{equation}\label{eq:face-gravity-variation}
 \|Dg_\chi[V]\|_{H^{1/2}(\Sigma)}\le C_s\|V\|_{H^1}\,,\qquad
 \|Dg_\chi[V]\|_{H^{5/2}(\Sigma)}\le C_s H(V)\,.
\end{equation}
\begingroup\RevisionInk{}We use the independent Newton field estimates in Steps~2 and~3 of Lemma~\ref{lem:newregular} below. Those steps use only the extended maps, the fixed mass and the div--curl equations. By~\eqref{eq:field-annular} and~\eqref{eq:field-trace} at~$(a,b)=(4,3)$, the Newton field and its first variation have~$H^{7/2}$ traces bounded by~$C_s$ and~$C_s H(V)$, respectively.

For the low norm let~$h=D_\chi g_N[V]$ in the notation of that lemma. Differentiating the material kernel gives
\begin{equation*}
 h(a)=\int_B D^2(-|\cdot|^{-1})(\chi(a)-\chi(y))[V(a)-V(y)]\,dm(y).
\end{equation*}
Extend~$V$ by reflection and cutoff as in Step~2, bounded also in~$H^1$. The formula is justified for Lipschitz directions by the integrable bound~$C_s\|DV\|_\infty|a-y|^{-2}$. On a fixed annulus around the boundary, set~$y=a+z$. The kernel is bounded by~$C_s|z|^{-3}$ while~$\|V(\cdot+z)-V\|_2\le |z|\|DV\|_2$. Minkowski on the bounded range of~$z$ therefore bounds~$\|h\|_2$ there by~$C_s\|V\|_{H^1(B)}$. On the same annulus the differentiated divergence and curl equations of Step~2 bound the trace and skew part of~$Dh F^{-1}$ in~$L^2$ by~$C_s\|V\|_{H^1(B)}$, since~$Dg_N$ is bounded by~\eqref{eq:field-annular}. Apply~\eqref{eq:field-divcurl} at~$q=2$ to~$(\xi h)\circ\chi^{-1}$ with~$\xi$ supported there and equal to one near~$\partial B$. The cutoff term uses the preceding~$L^2$ bound. Pull back, take the~$H^{1/2}$ trace and extend by density.

The centrifugal variation is~$-\varpi^2 V_\perp-2\varpi D\varpi[V]\chi_\perp$, where~$D\varpi[V]=-2\varpi(\chi_\perp,V)_H/I$. It satisfies both bounds by the ordinary and angular trace theorems. The segment identities for the Newton field in Step~3 of Lemma~\ref{lem:newregular} and this moment formula justify the chain rule for~$V=P_mW$ and along segments of maps.\endgroup{}

\medskip
\noindent\emph{Step 2. Two time norms of the surface derivative.}
In a local oriented orthonormal frame~$\tau_1,\tau_2$ on the material boundary the variation of the oriented area vector is
\begin{equation*}
 D(j_\chi n_\chi)[V]=D_{\tau_1}V\times D_{\tau_2}\chi
                     +D_{\tau_1}\chi\times D_{\tau_2}V\,.
\end{equation*}
\begingroup\RevisionInk{}Write~$L_V=D(j_\chi n_\chi)[V]$. Then~$Dj_\chi[V]=n_\chi\cdot L_V$ and~$Dn_\chi[V]=j_\chi^{-1}(\mathrm{Id}-n_\chi\otimes n_\chi)L_V$. The traces above bound~$g_\chi$ in~$H^{5/2}$. Thus\endgroup{}
\begin{equation*}
 Df_\Gamma[V]=\frac{Dn_\chi[V]\cdot g_\chi+n_\chi\cdot Dg_\chi[V]}
                       {n_\chi\cdot g_\chi}
                  +(c_J-1)\frac{Dj_\chi[V]}{j_\chi}\,.
\end{equation*}
By Step~1, the trace theorem and the two positive lower bounds, the coefficients are bounded in~$H^{5/2}(\Sigma)$. Such coefficients multiply~$H^u(\Sigma)$ boundedly for~$|u|\le5/2$, by Sobolev multiplication and duality. Thus
\begin{align*}
 \|Df_\Gamma[V]\|_{H^{-1/2}}&\le C_s\|V\|_{H^1}\,,\qquad
 \|Df_\Gamma[V]\|_{H^{5/2}}\le C_s H(V)\,.
\end{align*}
The loss of one surface derivative in the first estimate comes from~$D_\tau V$. Integration along the segment of maps gives~$\|f_\Gamma\|_{L^\infty_t H^{5/2}}\le C_s\sqrt{G_T}$ and~$\|f_\Gamma(0)\|_{H^{5/2}}\le C_s\sqrt e$, since~$f_\Gamma$ vanishes at the reference map. Along the solution~$V=P_mW$ gives~$\|f_\Gamma'\|_{L^2_t H^{5/2}}\le C_s\sqrt{D_T}$.

Set~$k^2=e+G_T$, $b_0=1/(m+1)$ and choose
\begin{equation*}
 \max(0,1-m/3)\le s_1<b_0\,,\qquad u_1=-\tfrac12+3s_1\,.
\end{equation*}
For~$2<m<3$ the gap is~$m(m-2)/(3(m+1))>0$, and for~$m\ge3$ it is~$b_0$. Interpolating the two output norms gives
\begin{equation*}
 \|f_\Gamma'(t)\|_{H^{u_1}}\le C_s\|W(t)\|_{H^1}^{1-s_1}H(W(t))^{s_1}\,.
\end{equation*}
For~$e>0$ take~$t_0=(k^2/e)^{1/p}$ and put~$r=(1-s_1)/(2-s_1)$. For~$s_1>0$, by H\"older's inequality with exponents~$2/s_1$ and~$2/(2-s_1)$,
\begin{equation*}
 \left(\int_0^T\|f_\Gamma'\|_{H^{u_1}}\,dt\right)^2
 \le C_s D_T^{s_1}\left(\int_0^T(\|W\|_{H^1}^2)^r\,dt\right)^{2-s_1}\,.
\end{equation*}
Here~$\int_0^T H(W)^2\,dt\le C_s D_T$ by definition. The condition~$(p+1)r>1$ is equivalent to~$p(1-s_1)>1$, which holds since~$s_1<b_0$. By~\eqref{eq:energy-tail} and~\eqref{eq:tail-powers}, the last factor is at most~$C_{s,s_1}(k^2)^{1-s_1}t_0^{1-p(1-s_1)}=C_{s,s_1} t_0 e^{1-s_1}$. For~$s_1=0$ the same bound follows directly from~\eqref{eq:velocity-length} and Step~2. Thus
\begin{equation}\label{eq:surface-mixed-time}
 L_{s_1}^2:=\|f_\Gamma'\|_{L^1(0,T;H^{u_1})}^2
 \le C_{s,s_1} t_0 e^{1-s_1} D_T^{s_1}
 = C_{s,s_1}(k^2)^{1/p}e^{b_0-s_1}D_T^{s_1}\,.
\end{equation}
At~$s_1=0$ the factor~$D_T^{s_1}$ is omitted. For~$e=0$ the surface value is identically zero.

\medskip
\noindent\emph{Step 3. A negative Sobolev norm in time.}
Write~$F=f_\Gamma$ in this step and extend it constantly beyond each endpoint. Then~$F'$ extends by zero with no endpoint masses. Put~$r_0=1/(2m)$ and
\begin{equation*}
 \lambda_*=\frac{m-3+3s_1}{6(m-1)}\,,\qquad
 a_*=\tfrac52-3\lambda_*\,,\qquad \xi=2a_*-(\tfrac52+u_1)\,.
\end{equation*}
Then~$0\le\lambda_*<1/6$ and~$\xi>0$. We choose the time increment proportional to~$N^\xi$ at frequency~$N$ so that~$2a_*-2r_0\xi=4$, the weight exponent for the squared~$H^2$ norm. Write~$B_F=\|F\|_{L^\infty_tH^{5/2}}$ and~$A_*=\|F'\|_{L^2_tH^{a_*}}$. By Step~2 and~\eqref{eq:energy-tail}, $\|F'\|_{L^2_tH^{-1/2}}^2\le C_s\min(e,D_T)$. Interpolation in angle and H\"older's inequality in time give
\begin{equation}\label{eq:surface-angular-saving}
 A_*^2\le C_s\min(e,D_T)^{\lambda_*}D_T^{1-\lambda_*}\,.
\end{equation}
For~$\lambda_*=0$ use the high-order estimate directly. If~$D_T=0$ the surface value is constant in time.

\begingroup\RevisionInk{}For absolutely continuous Hilbert-valued~$g$ and~$t<v$, let~$l=|g(v)-g(t)|>0$ and project onto the unit increment direction in the real inner product, obtaining~$q$. Then
\begin{equation*}
 \int_t^v |g|\,|g'|\,dw\ge\int_t^v|q|\,|q'|\,dw
 \ge\int_{q(t)}^{q(t)+l}|x|\,dx\ge l^2/4,
\end{equation*}
and the bound holds for~$l=0$ as well.\endgroup{}

Let~$g_n$ be the projection of~$F$ onto the spherical harmonics of degree~$n$, including all multiplicities, and put~$N_n=(1+n(n+1))^{1/2}$. We use spectral Sobolev norms. Integrating the preceding inequality in~$t$ and also applying Cauchy--Schwarz to the increment gives
\begin{equation*}
 \|g_n(\cdot+y)-g_n\|_{L^2_t}^2
 \le\min\left\{y^2\|g_n'\|_{L^2_t}^2,\,
          4|y|\int_{\mathbb R}|g_n|\,|g_n'|\,dt\right\}\,.
\end{equation*}
Here~$|\cdot|$ is the norm in~$L^2(\Sigma)$. Use a different time increment~$y=hN_n^\xi$ for each degree. For any finite cutoff~$J$ this gives
\begin{align*}
 S_J(h)&=\sum_{n=0}^J N_n^{2a_*-2\xi}
   \|g_n(\cdot+hN_n^\xi)-g_n\|_{L^2_t}^2\\
 &\le\min\left\{h^2 A_*^2,\,4|h| B_F L_{s_1}\right\}\,.
\end{align*}
Indeed, for the second bound use~$2a_*-\xi=5/2+u_1$ and apply Cauchy--Schwarz before integration in time. We have
\begin{equation*}
 \sum_{n=0}^J N_n^{5/2+u_1}|g_n(t)|\,|g_n'(t)|
 \le\|F(t)\|_{H^{5/2}}\|F'(t)\|_{H^{u_1}}\,.
\end{equation*}

We use the homogeneous norm with squared Fourier weight~$|\tau|^{-2r_0}$. The increment equals the multiplier~$(e^{iy\tau}-1)/(i\tau)$ applied to~$g_n'$, also when the two end values of~$g_n$ differ. By Plancherel and the substitution~$v=hN_n^\xi|\tau|$,
\begin{align*}
 \int_{\mathbb R}|h|^{-3+2r_0}S_J(h)\,dh
 &=c_{r_0}\sum_{n=0}^J N_n^{2a_*-2r_0\xi}
      \|g_n'\|_{\dot H^{-r_0}}^2\\
 &\le C_m (A_*^2)^{1-2r_0}(B_F L_{s_1})^{2r_0}\,.
\end{align*}
Here~$c_{r_0}=\int_{\mathbb R}|v|^{-3+2r_0}|e^{iv}-1|^2\,dv$ is positive and finite. For the inequality with positive norms split the integral at~$|h|=4B_F L_{s_1}/A_*^2$ and integrate the powers~$-1+2r_0$ near zero and~$-2+2r_0$ at infinity. Both integrals converge since~$0<r_0<1/2$. If any of the three norms vanishes, $F'=0$. Since~$2a_*-2r_0\xi=4$, monotone convergence gives
\begin{align}
 \|f_\Gamma'\|_{\dot H^{-r_0}(\mathbb R;H^2(\Sigma))}^2
 &\le C_m(A_*^2)^{1-2r_0}(B_F L_{s_1})^{2r_0}\notag\\
 &\le C_s D_T^{1-2r_0}G_T^{r_0}(L_{s_1}^2)^{r_0}\,.\label{eq:surface-negative}
\end{align}
In the last line we used~$\min(e,D_T)\le D_T$.

\medskip
\noindent\emph{Step 4. Integration in depth.}
\begingroup\RevisionInk{}Apply the surface multiplier estimate after~\eqref{eq:causal-multiplier} to~$f_\Gamma'$ extended by zero. Since~$2r_0=1/m$, \eqref{eq:surface-negative} and~\eqref{eq:surface-mixed-time} give\endgroup{}
\begin{equation}\label{eq:surface-mixed-product}
 \|\eta_0\bar p K_d*f_\Gamma'\|_{L^2_t\mathcal T}^2
 \le C_{s,s_1} D_T^{1-r_0(2-s_1)}(k^2)^{r_0(1+1/p)} e^{r_0(b_0-s_1)}\,.
\end{equation}
The three exponents sum to one and the exponent on~$e$ is positive. Since~$k^2=e+G_T$, Young's inequality with any prescribed tolerance and~\eqref{eq:causal-initial} applied to~$\eta_0 f_\Gamma(0)$ give~\eqref{eq:facecost}.

\end{proof}

\subsection{Recovery of the force from a scalar normal component}\label{sec:newscalar}

We first estimate the tangential component of the force in terms of a dual norm computed at the reference deformation gradient. To recover the normal component, we need one depth derivative of a scalar function. For the same chemical potential~$U$ put
\begin{equation*}
 f=\bar R F^{-\top}DU\,,\qquad f_s^\flat=\bar R F_s^{-\top}DU\,,\qquad
 P_3(f_s^\flat)\asymp\sum_{|I|\le3}\|\mathcal R_I f_s^\flat\|_{(H^1)'}\,.
\end{equation*}
The tests range over all vector fields in~$H^1(B)$. On the fixed collar~$S=\{0<d<h_c\}$ write
\begin{equation*}
 C=J_0 f\,,\qquad n=\frac{\operatorname{cof}F\,n_a}{|\operatorname{cof}F\,n_a|}\,,\qquad
 \Pi=\mathrm{Id}-n\otimes n\,,\qquad c=n\cdot C\,,
\end{equation*}
where~$J_0$ is the primitive used in~\eqref{eq:comp-one-form} and~$n_a=a/|a|$. Under the geometry of Theorem~\ref{thm:main},
\begin{equation}\label{eq:scalarreduction}
 \begin{aligned}
 \|\Pi f\|_{L^2_d H^2_\omega(S)}
 &\le C_s P_3(f_s^\flat)\,,\\
 \|f\|_{L^2_d H^2_\omega(S)}+\|\partial_d C\|_{L^2_d H^2_\omega(S)}
 &\le C_s\big(P_3(f_s^\flat)+\|\partial_d c\|_{L^2_d H^2_\omega(S)}\big)\,,\\
 P_3(f_s^\flat)&\le C_s\big(E_3(K_s z)+g_x B(f)\big)\,.
 \end{aligned}
\end{equation}
The last line uses the notation of Proposition~\ref{attack:mobility}.

\begin{proof}
For an equivariant meridional load~$l$, write~$Y=M_s^{-1}l$. The azimuthal equation in the proof of Lemma~\ref{attack:lift} gives~$P_\tau Y=D_\tau^{-1}B^*P_mY=-D_*^{-1}G_*P_mY$. The bounds on the rotation differences of~$D_*^{-1}$ and~$G_*$ used to prove~\eqref{eq:schur-angular-projection} therefore give~$E_3(P_\tau Y)\le C_s E_3(P_mY)$. Differentiating the fixed form on all tests gives~$P_3(M_sY)\le C_s E_3(Y)$. Together with~\eqref{eq:reference-inverse-angular} and boundedness of the reflection this proves
\begin{equation}\label{eq:fixed-force-dual}
 P_3(l)\asymp E_3(M_s^{-1}l)\asymp E_3(P_m M_s^{-1}l)\,.
\end{equation}
By Proposition~\ref{attack:mobility} and its proof, $f_s^\flat=\mathscr H_s z+c_1\bar R e_z$, $P_m M_s^{-1}\mathscr H_s z=K_s z$ and~$|c_1|\le C_s g_x\|f\|_2$. Thus~$P_3(f_s^\flat)\le C_s(E_3(K_s z)+|c_1|)$, which gives the last line of~\eqref{eq:scalarreduction}.

For~$|I|\le3$ let~$U_I=R_I U$, with~$U_\varnothing=U$. Each~$U_I$ belongs to~$L^2(B)$ by the proof of~\eqref{eq:att-static}. Since~$DR_i=\mathcal R_iD$ on scalars and~$R_0$ is radial,
\begin{equation*}
 R_0 D U_I=\mathcal R_I(b_s^{-1}F_s^\top f_s^\flat)\,,\qquad
 \|R_0 D U_I\|_{H^{-1}(B)}\le C_s P_3(f_s^\flat)\,.
\end{equation*}
Indeed, the identity holds on compactly supported tests. The angular derivatives of~$b_s^{-1}F_s^\top$ through order three are~$W^{1,\infty}$ multipliers, so the product rule gives the bound on~$H^1_0(B)$.

For a test~$v\in H^1_0(B)$, we have~$\langle R_0 D U_I,v\rangle=-\int_B U_I\operatorname{div}(R_0v)\,da$ by density in~$H^1_0(B)$, since~$R_0\in W^{1,\infty}$. This uses only the trace of the test.

Take~$l=R_0 U_I$ on~$B$ in~\eqref{eq:weighted-div-lift}. For~$|I|\ge1$, integration of the outermost rotation gives~$\int_B R_0^2 U_I\,da=0$ by radiality. For~$I=\varnothing$ we have~$\int_B\zeta U\,da=0$ by~\eqref{eq:chemical-center}. In either case,
\begin{equation*}
 \|R_0 U_I\|_2^2
 =\int_B U_I b\,da
 =\langle R_0 D U_I,Z_l\rangle
 \le C_s P_3(f_s^\flat)\|R_0 U_I\|_2\,.
\end{equation*}
Summation and the relation~$da=r^2\,dd\,d\omega$ with~$r\asymp1$ on~$S$ give
\begin{equation}\label{eq:scalar-positive-words}
 \|R_0U\|_{\mathcal A^3(B)}+
 \|R_0U\|_{L^2_d H^3_\omega(S)}
 \le C_s P_3(f_s^\flat)\,.
\end{equation}

Let~$T$ have columns~$F\tau_1,F\tau_2$ for a local orthonormal tangent frame on the material sphere. Then~$\Pi=T(T^\top T)^{-1}T^\top$ and
\begin{equation*}
 \Pi f=\frac{b_s}{r}\,T(T^\top T)^{-1}R_0\nabla_\Sigma U
\end{equation*}
in the corresponding components. The columns are bounded in~$H^1_dH^2_\omega$ by~\eqref{loc:mixed-column} and~$E_3(\chi)$. The metric matrix is uniformly positive. Its inverse has the same regularity, so the~$H^2(\Sigma)$ product estimate and~\eqref{eq:scalar-positive-words} give the first inequality of~\eqref{eq:scalarreduction}.

For~$v=\Pi C$ differentiation of the radial primitive yields
\begin{equation*}
 \partial_d C=f+2C/r\,,\qquad
 \partial_d v=\Pi f+2v/r+(\partial_d\Pi)(v+cn)\,,\qquad v(0)=c(0)=0\,.
\end{equation*}
We have~$\sup_d\|c\|_{H^2}\le\sqrt{h_c}\,\|\partial_d c\|_{L^2_dH^2}$ and~$\|\partial_d\Pi\|_{L^2_dH^2}\le C_s$. We apply Gronwall's inequality with the integrable coefficient~$C_s(1+\|\partial_d\Pi\|_{H^2})$ and obtain
\begin{equation*}
 \|v\|_{L^\infty_dH^2}+\|\partial_d v\|_{L^2_dH^2}
 \le C_s\big(\|\Pi f\|_{L^2_dH^2}+\|\partial_d c\|_{L^2_dH^2}\big)\,,
\end{equation*}
where the derivative estimate follows by substitution in the equation. Now use~$C=v+cn$ and~$f=\partial_d C-2C/r$ for the second bound.
\end{proof}

\paragraph{The scalar normal component.}
\begingroup\RevisionInk{}Write~$\Pi_a=\mathrm{Id}-n_a\otimes n_a$, $j=|\operatorname{cof}F\,n_a|$, $j_s=|\operatorname{cof}F_s\,n_a|$, $P_{\rm ref}=K\bar R^\gamma$, $\pi=P_{\rm ref}J^{-\gamma}$ and~$g=(\nabla\Phi)\circ\chi$. By Piola the pressure force is~$\operatorname{Div}T$ with~$T=\pi\operatorname{cof}F$. Use the radial identity preceding~\eqref{eq:three-radial-stresses}. Since~$\pi=0$ at the surface, the only endpoint term in~$J_0\operatorname{Div}T$ is~$-Tn_a=-\pi jn$. Thus\endgroup{}
\begin{equation}\label{eq:normalobservable}
 \begin{aligned}
 C&=-\pi jn+J_0\big\{r^{-1}\operatorname{div}_\Sigma
              (\pi\operatorname{cof}F\,\Pi_a)+\bar R g\big\}\,,\\
 \Psi_\chi&=\frac{n\cdot J_0\big\{r^{-1}\operatorname{div}_\Sigma
              (\pi\operatorname{cof}F\,\Pi_a)+\bar Rg\big\}}{P_{\rm ref}}\,,\\
 c&=P_{\rm ref}(\Psi_\chi-jJ^{-\gamma})
   =P_{\rm ref}\Psi_\chi(1-e^{-\ell_\pi})\,,\qquad
 \ell_\pi=\log\frac{\Psi_\chi}{j J^{-\gamma}}\,.
 \end{aligned}
\end{equation}
Here~$\operatorname{div}_\Sigma$ acts on the tangential input of the tensor. The first identity follows in distributions by testing the weak Piola identity with smooth functions and integrating in~$r$. The last equality for~$c$ holds wherever~$\Psi_\chi>0$.

At the reference star~$f=0$, so~$\Psi_{\rm ref}=j_sJ_s^{-\gamma}$. To compute the trace write~$\bar R=d^{m-1}b_m$ and~$P_{\rm ref}=d^m p_c$. The pressure term in the numerator divided by~$P_{\rm ref}$ tends to zero in~$H^2(\Sigma)$, since
\begin{equation*}
 \left\|d^{-m}\int_0^d y^m B(y)\,dy\right\|_{H^2}
 \le C\sqrt d\,\|B\|_{L^2_dH^2_\omega}\,,
\end{equation*}
where~$B$ contains one tangential derivative of the normalized pressure tensor. Its~$L^2_d H^2_\omega$ bound follows from~$F\in L^2_d H^3_\omega\cap L^\infty$ by the product estimate in~\eqref{eq:inverse-tensor-product}. In the gravitational term set~$y=vd$ in the primitive. The factor~$v^{m-1}$ integrates to~$1/m$, and the remaining factors are continuous at the boundary in~$H^2(\Sigma)$ by Lemma~\ref{lem:newregular} and its proof below. Hence
\begin{equation*}
 \Psi_\chi(0,\omega)=
 \frac{b_m(0,\omega)}{m p_c(0,\omega)}\,n_\chi\cdot g_\chi\,,\qquad
 \frac{\Psi_\chi(0,\omega)}{\Psi_{\rm ref}(0,\omega)}
 =\frac{n_\chi\cdot g_\chi}{n_s\cdot g_s}\,.
\end{equation*}
Since~$n_s\cdot g_s$ is bounded below, the uniform bounds for the perturbations of~$n$ and~$g$ ensure positivity at the surface. On the whole fixed collar Lemma~\ref{lem:newregular} gives~$\|\Psi_\chi-\Psi_{\rm ref}\|_\infty\le C_s k$ under~\eqref{loc:stronggeometry}. Thus~$\ell_\pi$ is defined there for small~$k$. With~$R=\gamma\log(J/J_s)-c_J\log(j/j_s)$ we have
\begin{equation*}
 \ell_\pi-R=\log(\Psi_\chi/\Psi_{\rm ref})+(c_J-1)\log(j/j_s)\,,\qquad
 (\ell_\pi-R)|_{d=0}=f_\Gamma\,.
\end{equation*}
Proposition~\ref{prop:face-wave} therefore estimates the contribution of the trace by~\eqref{eq:facecost}.

On the collar write~$n=N$, $j=j_A$ and set~$\mathcal P_\chi[u]=J\sigma(Du F^{-1})F^{-\top}$ and~$m_\chi=\gamma n/((2\mu+\lambda)j)$. The normal strain identity in the proof of~\eqref{eq:comp-normal} is~$DR[u]=m_\chi\cdot\mathcal P_\chi[u]n_a$.

\subsection{The unweighted estimate for the force and velocity}\label{sec:newpositive}

Fix the collar with the overlap specified in~\eqref{eq:geometryfront}. We begin with unweighted bounds for the depth derivatives of the coefficients in the normal component of the force. The depth derivative of the volume Jacobian enters with the factor~$\sqrt d$. The constants are uniform in time and in the angular and depth truncations.

\begin{lemma}[Regularity of the coefficients in the normal component]\label{lem:newregular}
Let~$\mathcal H=H^1_d H^2_\omega$ on the collar. For~$B(\chi)=j,n,\Psi_\chi$ in~\eqref{eq:normalobservable} and~$G_0(x)$ small,
\begin{align*}
 \|B(\chi)-B(\Psi_s)\|_{\mathcal H}&\le C_s G_0(x)\,,\\
 \|D^i B(\chi)[v_1,\ldots,v_i]\|_{\mathcal H}
 &\le C_s\prod_{\ell=1}^i G_0(v_\ell)\qquad(i=1,2)\,.
\end{align*}
The directions are those of Lemma~\ref{attack:lift}. At the reference map the first derivative extends to a bounded linear map from~$E_3$ to~$\mathcal H$.
\end{lemma}

\begin{proof}
In a local orthonormal frame, \eqref{loc:mixed-column} writes the depth derivative of each tangent column as a tangential derivative of the radial column plus a bounded frame term. Thus two more rotations require only~$E_3$. Since~$\mathcal H$ is an algebra and the cross product has length bounded away from zero, the asserted bounds follow for~$j$ and~$n$. We estimate the two parts of~$\Psi_\chi$ separately.

\medskip
\noindent\emph{Step 1. The pressure part of the primitive.}
Write~$r(d)=R_*-d$, $P_{\rm ref}=d^m p_c$ and~$A_\chi=J^{-\gamma}\operatorname{cof}F$. Apart from multiplication by~$n/(r^2 p_c)$ and contraction, the pressure contribution is
\begin{equation*}
 \mathcal I b(d)=d^{-m}\int_0^d y^m b(y)\,dy\,,\qquad
 b=r\operatorname{div}_\Sigma(p_c A_\chi\Pi_a)\,.
\end{equation*}
The first depth derivative and the first three angular derivatives of~$p_c=K(\bar R/d^{m-1})^\gamma$ and its reciprocal, including the corresponding mixed derivatives, are bounded by the fixed mass assumptions. For~$A_\chi$ and its variations use the product estimate in~\eqref{eq:inverse-tensor-product}, with one factor~$Dv_i$ for each direction. The mixed orders~$2+1$ and~$1+1+1$ have exponents~$(3,6)$ and~$(6,6,6)$. Thus~$b$ and its variations are bounded in~$L^2_dH^2_\omega$ with a factor~$G_0(v_i)$ per direction. At~$F_s$ the coefficients of the first variation of~$A_\chi$ are fixed, so~$E_3(v)$ suffices. Setting~$y=ud$ gives
\begin{equation*}
 \mathcal I b(d)=d\int_0^1 u^m b(ud)\,du\,,\qquad
 \partial_d\mathcal I b(d)=b(d)-m\int_0^1 u^m b(ud)\,du\,.
\end{equation*}
Since~$\|b(u\,\cdot)\|_{L^2_dH^2_\omega}\le u^{-1/2}\|b\|_{L^2_dH^2_\omega}$, both expressions are bounded in~$L^2_dH^2_\omega$. This proves the pressure estimates including the derivative of the normalization.

\medskip
\noindent\emph{Step 2. The effective gravitational field.}
Write~$g_N=(\nabla V_\rho)\circ\chi$. Extend~$\chi$ as in the proof of~\eqref{eq:att-static}, the directions by reflection and a fixed radial cutoff, and~$\bar R$ by zero. These extensions preserve the bounds on~$E_3$ and the Lipschitz norms of the perturbations. The extended map is uniformly bi-Lipschitz.

To take angular derivatives use a product~$Q$ of one-parameter rotations and consider
\begin{equation*}
 \chi_Q(a)=Q^{-1}\chi(Qa)\,,\qquad \bar R_Q(a)=\bar R(Qa)\,,\qquad
 g_{N,Q}(a)=Q^{-1}g_N(Qa)\,.
\end{equation*}
Changing the source variable gives the last formula for the field associated with~$\chi_Q,\bar R_Q$. We also vary~$\chi$ in the directions~$v_i$ before conjugation. Let~$I$ denote an ordered list of~$j\le3$ rotation derivatives and at most three shape derivatives, each with its own parameter. Only the rotations act on~$\bar R$.

With~$F=D\chi$ the field satisfies
\begin{equation*}
 \operatorname{skew}(Dg_N F^{-1})=0\,,\qquad
 \operatorname{tr}(Dg_N F^{-1})=4\pi\bar R/J\,.
\end{equation*}
These are the curl and divergence equations in physical space. After differentiation set~$g_I=(g_N)_I$ and
\begin{equation*}
 B_I=\sum_{\varnothing\ne L\subseteq I}Dg_{I\setminus L}(F^{-1})_L\,.
\end{equation*}
The sum includes~$L=I$ for~$I\ne\varnothing$ and counts subsets of positions, with the induced orders on both factors. With~$\operatorname{skew}M=(M-M^\top)/2$ we have in physical coordinates
\begin{align*}
 \operatorname{skew}D(g_I\circ\chi^{-1})&=-(\operatorname{skew} B_I)\circ\chi^{-1}\,,\\
 \operatorname{div}(g_I\circ\chi^{-1})&=
 \big(4\pi(\bar R/J)_I-\operatorname{tr} B_I\big)\circ\chi^{-1}\,.
\end{align*}
The operators~$\partial_i\partial_j\Delta^{-1}$ are the Hessian operators used in the proof of~\eqref{loc:potentialrate}, divided by~$4\pi$. Thus for a decaying field~$u$ the identity~$\Delta u=\nabla\operatorname{div}u-\operatorname{curl}\operatorname{curl}u$ gives
\begin{equation}\label{eq:field-divcurl}
 \|Du\|_q\le C_q\big(\|\operatorname{div}u\|_q+\|\operatorname{skew} Du\|_q\big)
 \qquad(1<q<\infty)\,.
\end{equation}
For the Newton field the separated kernel gives~$g_I=O_s(|a|^{-2})$ and~$Dg_I=O_s(|a|^{-3})$ at infinity for normalized directions, so the inversion has no harmonic polynomial. Write~$M_I=\prod_i G_0(v_i)$, with the product over the shape directions in~$I$. We first prove
\begin{equation}\label{eq:field-mixed}
 \|Dg_I\|_{L^{p_j}(\mathbb R^3)}\le C_s M_I\,,\qquad
 p_j=6/(1+j)\,,\quad 0\le j\le3\,.
\end{equation}
Normalize the directions and start with~$\rho\in L^6$ for~$I=\varnothing$. A differentiated coefficient~$(F^{-1})_L$ or~$(J^{-1})_L$ with~$l$ rotations is bounded in~$L^{6/l}$ by the product calculation in~\eqref{eq:inverse-tensor-product}, with~$6/0=\infty$. The mass and its angular derivatives are bounded with fixed support. For every product in~$B_I$ we have
\begin{equation*}
 \frac{1}{p_{j-l}}+\frac l6=\frac{1}{p_j}\,.
\end{equation*}
The field carries fewer derivatives even for~$l=0$, since then~$L$ contains a shape derivative. Induction on~$|I|$ using~\eqref{eq:field-divcurl} with~$q=6,3,2,3/2$ proves~\eqref{eq:field-mixed}. The values on a fixed exterior annulus are bounded by the separated kernel. Poincar\'e's inequality with the mean on that annulus thus bounds~$g_I$ in~$W^{1,p_j}$ on every fixed ball.

For this argument first smooth the extended perturbations, directions and zero-extended mass by radial convolution. It commutes with rotations and preserves the uniform bounds. As in Step~1 of Lemma~\ref{attack:lift}, each shape derivative of the field kernel adds one inverse power of~$|a-y|$ and one Lipschitz increment. The majorant~$C_s|a-y|^{-2}$ identifies the distributional limits of the shape variations and hence of their rotations. In the equations on the labels, coefficients of positive angular order~$l$ converge strongly in~$L^{6/l}$ by convolution in these finite exponents and the product rule. The bounded factors of angular order zero converge almost everywhere along a subsequence. Pair these factors with compactly supported tests and use the weak convergence of the gradients in~\eqref{eq:field-mixed}. The differentiated equations therefore hold on the full extended domain, including across the sphere of reflection. The Sobolev chain rule gives the physical equations.

\medskip
\noindent\emph{Step 3. One more angular derivative in the collar.}
Let~$A$ be a fixed annulus containing the closed collar and separated from the center. Take~$\xi\in C_c^\infty(A)$ equal to one on the collar. We prove
\begin{equation}\label{eq:field-annular}
 \|\xi Dg_I\|_{L^{q_j}}\le C_s M_I\,,\qquad
 q_j=6/j\quad(1\le j\le3)\,,\qquad q_0=\infty\,.
\end{equation}
For~$j=0$ let~$h=g_I$. Applying~\eqref{eq:field-mixed} through two rotations gives~$h\in H^1_r H^2_\omega\cap L^2_r H^3_\omega$ on~$A$, since the last rotation is a first derivative with bounded coefficients there. More generally, on a fixed radial interval let~$h_n=\Delta_n h$ be the dyadic angular components defined in Sect.~\ref{sec:layer-norms}, including the lowest modes. For fixed~$a,b\ge0$ the interval trace inequality gives
\begin{equation}\label{eq:field-trace}
 \sum_n n^{a+b}\sup_r\|h_n(r)\|_{2,\omega}^2
 \le C_s\|h\|_{L^2_r H^a_\omega}\|h\|_{H^1_r H^b_\omega}
\end{equation}
by Cauchy--Schwarz with weights~$n^a$ and~$n^b$. The same estimate on the tails of the angular sum gives continuity in~$H^{(a+b)/2}_\omega$. At~$(a,b)=(3,2)$ we obtain~$\|Dh\Pi_a\|_\infty\le C_s M_I$ since~$H^{3/2}(S^2)\hookrightarrow L^\infty(S^2)$. To recover the radial column put~$Q=F^{-1}$ and use
\begin{align*}
 Dh Q&=(Dh\Pi_a)Q+\partial_r h\otimes Q^\top n_a\,,\\
 |u|^2|v|^2&=|\operatorname{tr}(u\otimes v)|^2+2|\operatorname{skew}(u\otimes v)|^2\,.
\end{align*}
Here~$|Q^\top n_a|\ge c_s$. The divergence and curl equations bound the trace and skew part of~$Dh Q$ in~$L^\infty(A)$ by induction on the number of shape derivatives, since every term of~$B_I$ now contains a field with fewer such derivatives and a bounded coefficient. This proves the case~$j=0$.

For~$j\ge1$ apply~\eqref{eq:field-divcurl} to~$(\xi g_I)\circ\chi^{-1}$. The extra term in its gradient is~$g_I\otimes Q^\top D\xi$ in the labels. It belongs to~$L^{q_j}$ by~$W^{1,p_j}(A)\hookrightarrow L^{q_j}(A)$. In~$\xi B_I$ put the same cutoff on each field gradient. The identity~$1/q_{j-l}+l/6=1/q_j$ gives~\eqref{eq:field-annular} by the induction of Step~2. The double Riesz transforms in~\eqref{eq:field-divcurl} agree on~$L^{p_j}\cap L^{q_j}$ by density. Thus we may estimate the same gradient in~$L^{q_j}$ once its divergence and curl have that exponent.

\begingroup\RevisionInk{}Consequently the Newton field and its first three shape variations belong to~$H^1_d H^3_\omega\cap L^2_d H^4_\omega$ on the collar, with norm at most~$C_s M_I$ for pure shape derivatives. Taking~$(a,b)=(4,3)$ in~\eqref{eq:field-trace} gives continuous~$H^{7/2}_\omega$ traces. The centrifugal term~$-(J_*/I)^2\chi_\perp$ has the same bounds directly by the quadratic formula for~$I$. Integrating the third variation along segments gives continuity of the first two derivatives in operator norm. These identities hold first for the kernels and then in the indicated spaces by the estimates above.\endgroup{}

\medskip
\noindent\emph{Step 4. The linearization at the reference star.}
We need the first variation with only~$E_3(v)$ on the right. At~$\chi=\Psi_s$, the gradients~$Dg_I$ for at most two rotations and no shape derivatives are bounded on the whole space. Indeed, the zero extension of~$\bar R$ and its first two angular derivatives are Lipschitz, and the reference coefficients have bounded mixed derivatives of these orders. For any fixed~$3<p<\infty$, induction gives divergence and curl sources in~$W^{1,p}$ with fixed compact support. Applying~\eqref{eq:field-divcurl} to the field and its physical difference quotients gives~$Dg_I\in W^{1,p}\hookrightarrow C^{0,1-3/p}$ after the fixed change of variables.

\begingroup\RevisionInk{}Now include one shape direction, still with at most two rotations as required for~$H^1_dH^2_\omega$. If it occurs in~$(F^{-1})_L$, this factor has~$L^2$ norm at most~$C_s E_3(v)$ and the other factor is bounded by the preceding argument. If it occurs in~$Dg_{I\setminus L}$, the coefficient is fixed and bounded. Since~$(\bar R/J)_I$ also has~$L^2$ norm at most~$C_s E_3(v)$, induction using~\eqref{eq:field-divcurl} with~$q=2$ gives the same bound for~$Dg_I$. On the separated annulus the direction occurs only at the source. Both observation derivatives act on the smooth kernel, giving a bound by~$C_s\|v\|_2$. The centrifugal variation uses~$v$ and its first moment. This proves the linear estimate for smooth directions, and density gives the extension.\endgroup{}

Finally the normalized gravitational primitive equals
\begin{equation*}
 \frac{J_0(\bar R g)}{P_{\rm ref}}
 =\frac{1}{r(d)^2 p_c(d)}\int_0^1 u^{m-1} r(ud)^2 b_m(ud)g(ud)\,du\,,
 \qquad b_m=\bar R/d^{m-1}\,.
\end{equation*}
An ordinary depth derivative on the integrand adds a factor~$u$, and rescaling in~$L^2_d$ gives~$u^{-1/2}$. Both powers are integrable with~$u^{m-1}$. Combining the product bounds with Steps~1--4 and contracting with~$n$ proves the assertions for~$\Psi_\chi$. The difference estimates follow by integration along~$\Psi_s+\theta x$.
\end{proof}

\begin{theorem}[Unweighted dissipation]\label{thm:unweightednew}
For each~$\delta>0$ there exist~$g_s>0$ and~$C_{s,\delta}$ such that, on any interval~$[0,T]$ of strong existence in Theorem~\ref{thm:main} with~$e+G_T\le g_s^2$,
\begin{equation}\label{eq:truepositive}
 D_T+\bar Q_T+D_{2,T}\le C_{s,\delta}e+\delta G_T\,,\qquad
 D_{2,T}=\int_0^T\|\partial_d C\|_{L^2_dH^2_\omega(S)}^2\,dt\,.
\end{equation}
Here~$C=J_0 f$. The fixed interior regions for~$\bar Q_T$ and the collar cover the ball with overlap inside the region of controlled~$H^3$ geometry. The data threshold may depend on~$\delta$.
\end{theorem}

\begin{proof}
We derive a scalar equation for the normal force. Lemma~\ref{lem:causalexact} controls the part of the source with zero surface trace, and Proposition~\ref{prop:face-wave} controls the trace itself. The vector estimate~\eqref{eq:scalarreduction} and the kinetic estimate will then give~\eqref{eq:truepositive}.

Set~$k^2=e+G_T$. For~$e=0$ the conclusion follows from uniqueness, so let~$e>0$. All three integrals are finite by the proof of Proposition~\ref{prop:attack-kinetic}. We shall use the first-order bound in~\eqref{eq:angular-levels} for the factor multiplying~$D_T$ in~\eqref{eq:comp-drift}.

\medskip
\noindent\emph{Step 1. The scalar equation.}
Let~$V=x'$ and take~$E,b,Z$ as in Lemma~\ref{lem:causalexact}. With~$\ell_\pi$ from~\eqref{eq:normalobservable} put
\begin{align*}
 H_\chi&=(c_J-1)\log(j/j_s)+\log(\Psi_\chi/\Psi_{\rm ref})\,,&
 R&=\gamma\log(J/J_s)-c_J\log(j/j_s)\,,\\
 \ell_\pi&=R+H_\chi\,,&
 I_\chi&=DR[E]+\mathcal L_\chi[e_I]=m_\chi\cdot J_0(\bar R W)\,,\\
 Y_c&=\mathcal Y=R+I_\chi+\mathcal L_s[x]\,,&
 \zeta&=\ell_\pi-Y_c=H_\chi-\mathcal L_s[x]-I_\chi\,.
\end{align*}
Here~$x$ is meridional, and the functional~$\mathcal L_\chi$ in~\eqref{eq:comp-one-form} acts on the full field~$e_I$. Write
\begin{align*}
 \nu&=2\mu+\lambda\,,\qquad
 \lambda_d=\frac{\gamma P_{\rm ref}\Psi_{\rm ref}}{\nu j_s}\,,\qquad
 b_{\rm rel}=\frac{\Psi_\chi j_s}{\Psi_{\rm ref} j}\,,\\
 p_\chi&=m_\chi\cdot C=\frac{\gamma c}{\nu j}
                   =\lambda_d b_{\rm rel}(1-e^{-\ell_\pi})\,.
\end{align*}
The profiles~$P_{\rm ref}/d^m$ and~$\lambda_d/d^m$ satisfy the hypotheses of Lemma~\ref{lem:causalexact}. Since~$C=J_0f$, \eqref{eq:comp-y} gives~$Y_c'+p_\chi=F_1+F_2$. We use the two representations of~$F_1$ in~\eqref{eq:comp-y} and~\eqref{eq:scalar-stress-source}. With time norms on~$(0,T)$ and~$P_T=e+\sqrt{eD_T}$, \eqref{eq:direct-scalar-source}, \eqref{eq:comp-drift} and the estimates following~\eqref{eq:scalar-stress-source} give
\begin{equation}\label{eq:stronginputs}
 \begin{aligned}
 \|F_1\|_{L^1_t\mathcal H_0}^2
 &\le C_s D_T\min\big(\sqrt{eD_T},k^2\big)\,,\\
 \|b\|_{L^1_t E_3}^2
 &\le C_s\big(D_T\min(P_T,k^2)+e^2\big)\,,\\
 \|F_2\|_{L^2_t\mathcal H_0}^2
 &\le C_s(P_T+k^2D_T)\,,\\
 \|I_\chi\|_{L^2_t\mathcal H_0}^2+\|E\|_{L^2_t E_3}^2
 &\le C_s P_T\,.
 \end{aligned}
\end{equation}
For the last line use~$\|I_\chi\|_{\mathcal H_0}\le C_s B_2(W)$ and~$E_3(E)\le C_s N_e$ with~\eqref{eq:comp-initial}. The sum of the first two bounds is at most~$C_s(k^2 D_T+e^2)$. Thus the factor multiplying~$D_T$ is small independently of~$D_T$. For terms linear in~$P_T$ we can use~$C_s P_T\le C_{s,\epsilon}e+\epsilon D_T$ for every~$\epsilon>0$. We retain the mixed powers until the final absorption.

\medskip
\noindent\emph{Step 2. The nonlinear pressure remainder.}
Set
\begin{equation*}
 u=1-e^{-\ell_\pi}\,,\qquad z_0=P_{\rm ref}u=c/\Psi_\chi\,,\qquad
 \mathrm{Rem}=P_{\rm ref}(\ell_\pi-b_{\rm rel}u)\,.
\end{equation*}
Since~$P_{\rm ref}$ is time independent and~$Y_c=\ell_\pi-\zeta$,
\begin{equation}\label{eq:forcedscalar}
 (P_{\rm ref}Y_c)' +\lambda_d P_{\rm ref}Y_c
   = P_{\rm ref}(F_1+F_2)-\lambda_d P_{\rm ref}\zeta+\lambda_d\mathrm{Rem}\,.
\end{equation}
At each fixed time we claim
\begin{equation}\label{eq:remainderslice}
 \|\mathrm{Rem}\|_{\mathcal T}
        +\|P_{\rm ref}\ell_\pi-z_0\|_{\mathcal T}
 \le C_s k\|\partial_d C\|_{L^2_dH^2_\omega}\,.
\end{equation}
Put~$B_\Sigma=H^2(\Sigma)$ and~$M_C=\|\partial_d C\|_{L^2_d B_\Sigma}$. Since~$C|_{d=0}=0$ and~$z_0=n\cdot C/\Psi_\chi$, Hardy's inequality and Lemma~\ref{lem:newregular} give
\begin{equation*}
 \|z_0\|_{\mathcal T}\le C_s M_C\,,\qquad
 \|z_0(d)\|_{B_\Sigma}\le C_s\sqrt d\,M_C\,,\qquad
 \|1-b_{\rm rel}\|_{\mathcal H}\le C_s k\,.
\end{equation*}
Recall~$D_J=(J_s/J)^{1/(m-1)}-1$ from the proof of~\eqref{eq:att-static}. Then~$u=1-b_{\rm rel}^{-1}(1+D_J)^m$. The weighted derivative bound there and~$\|1-b_{\rm rel}\|_{\mathcal H}\le C_s k$ give
\begin{equation*}
 \|u\|_\infty+\|\sqrt d\,\partial_d u\|_{L^2_d L^\infty_\omega}\le C_s k\,.
\end{equation*}

Let~$L_p(d)=\|\partial_d p_c(d)\|_{B_\Sigma}$. Dividing~$z_0$ by~$P_{\rm ref}=d^m p_c$ and differentiating on~$d>0$ gives
\begin{equation*}
 d^m\|u(d)\|_{B_\Sigma}\le C_s\|z_0(d)\|_{B_\Sigma}\,,\qquad
 d^m\|\partial_d u\|_{B_\Sigma}\le C_s\big(\|\partial_d z_0\|_{B_\Sigma}
                       +(d^{-1}+L_p)\|z_0\|_{B_\Sigma}\big)\,.
\end{equation*}
For~$Q(u)=-\log(1-u)-u$ we have~$Q(0)=Q'(0)=0$. The product and composition estimates on each sphere yield
\begin{align*}
 \|P_{\rm ref}Q(u)\|_{B_\Sigma}
 &\le C_s k\|z_0\|_{B_\Sigma}\,,\\
 \|\partial_d(P_{\rm ref}Q(u))\|_{B_\Sigma}
 &\le C_s k\big(\|\partial_d z_0\|_{B_\Sigma}
                 +(d^{-1}+L_p)\|z_0\|_{B_\Sigma}\big)
     +C_s\|\partial_d u\|_\infty\|z_0\|_{B_\Sigma}\,.
\end{align*}
To bound~$Q'(u)\partial_d u$ use~$\|Q'(u)\|_\infty\le C_s k$ in the term with two derivatives of~$\partial_d u$. The second term uses~$\|Q'(u)\|_{B_\Sigma}\le C_s\|u\|_{B_\Sigma}$. The last term has~$L^2_d$ norm at most
\begin{equation*}
 C_s\|\sqrt d\,\partial_d u\|_{L^2_d L^\infty_\omega}
 \sup_d d^{-1/2}\|z_0(d)\|_{B_\Sigma}\le C_s k M_C\,.
\end{equation*}
Use~$z_0/d\in L^2_d B_\Sigma$ for the singular coefficient and~$L_p\in L^2_d$ for the other coefficient. These computations apply on~$d\ge\delta>0$ first. The bounds are independent of~$\delta$, and the value estimate gives zero boundary trace in the limit. This proves~\eqref{eq:remainderslice} since
\begin{equation*}
 P_{\rm ref}\ell_\pi-z_0=P_{\rm ref}Q(u)\,,\qquad
 \mathrm{Rem}=P_{\rm ref}Q(u)+(1-b_{\rm rel})z_0\,.
\end{equation*}

\medskip
\noindent\emph{Step 3. The homogeneous solution.}
\begingroup\RevisionInk{}It follows from~\eqref{axis:initial}, \eqref{eq:comp-initial}, and the trace argument following~\eqref{eq:scalar-stress-source} that~$I_\chi(0),\mathcal L_s[x(0)]$ have~$\mathcal H_0$ norm at most~$C_s\sqrt e$, and integrating~\eqref{eq:comp-y} gives zero trace for~$Y_c(t)-Y_c(0)$. For~$R_{\rm in}=R|_{t=0}$, continuous up to the boundary by the initial~$C^1$ bound, we use\endgroup{}
\begin{equation}\label{eq:initial-scalar-graph}
 \|R_{\rm in}\|_{L^2_d B_\Sigma}
 +\|d\partial_d R_{\rm in}\|_{L^2_d B_\Sigma}
 +\sup_d \sqrt d\,\|R_{\rm in}(d)\|_{B_\Sigma}\le C_s\sqrt e\,.
\end{equation}
\begingroup\RevisionInk{}Indeed Proposition~\ref{axis:reduction} controls the conormal derivatives through order three of~$P=D(\chi(0)-\Psi_s)$. On~$h/2<d<h$ put~$d=hy$. Since~$y\partial_y=d\partial_d$, the~$H^3$ norm of~$P(hy,\omega)$ on the fixed cylinder is at most~$C h^{-1/2}\sum_{j+|I|\le3}\|(d\partial_d)^j\mathcal R_I P\|_{L^2(h/2<d<h)}$. Write~$R_{\rm in}=\mathcal F(hy,\omega,P)$, with~$\mathcal F(hy,\omega,0)=0$ and bounded coefficient derivatives on the fixed cylinder. The order-three product terms with derivative splits~$2+1$ and~$1+1+1$ use~$(3,6)$ and~$(6,6,6)$ in space. Interpolating between~$L^\infty$ and~$H^3$ bounds them by~$C_s(\|P\|_\infty+\|P\|_\infty^2)\|P(h\,\cdot,\cdot)\|_{H^3}$. Thus the same linear bound holds for~$R_{\rm in}(hy,\omega)$, with an additional~$C_s\|P\|_\infty$ from fixed coefficients. Take the trace in~$H^1_yB_\Sigma$ for the supremum in~\eqref{eq:initial-scalar-graph} and sum the squares weighted by~$h$ for the integrals.

Apply the first bound in~\eqref{eq:causal-initial} on~$d>\varepsilon$ and let~$\varepsilon\downarrow0$. For~$R_{\rm in}$ the terms without~$L(d)^2$ contribute at most~$C_s e$ by~\eqref{eq:initial-scalar-graph} since~$m>2$. The remaining term uses~$\sup_d d^m\|R_{\rm in}(d)\|_{B_\Sigma}^2\le C_s e$. Adding the two initial corrections gives~$\|P_{\rm ref}K_d(t)Y_c(0)\|_{L^2_t\mathcal T}\le C_s\sqrt e$.\endgroup{}

\medskip
\noindent\emph{Step 4. The history of the pressure.}
Solve~\eqref{eq:forcedscalar} from time zero and add~$P_{\rm ref}\zeta$. With the time operator~$\mathfrak H_d$ of Lemma~\ref{lem:causalexact} this gives
\begin{equation}\label{eq:scalar-history}
 \begin{aligned}
 P_{\rm ref}\ell_\pi
 &=P_{\rm ref}K_d(t)Y_c(0)+P_{\rm ref}K_d*(F_1+F_2)\\
 &\quad+\lambda_d K_d*\mathrm{Rem}+P_{\rm ref}\mathfrak H_d\zeta\,.
 \end{aligned}
\end{equation}
The identity holds first in~$L^2$ by~\eqref{eq:comp-y} and the definition of~$\mathfrak H_d$. For the second term use~\eqref{eq:causal-initial} and Minkowski's inequality on~$F_1$ and~\eqref{eq:causal-zero-general} on~$F_2$. Its squared~$L^2_t\mathcal T$ norm is bounded by~$C_s(P_T+k^2D_T)$ by~\eqref{eq:stronginputs}. With~$\bar p=\lambda_d$, \eqref{eq:causal-zero-general} makes~$\lambda_d K_d*$ bounded on~$L^2_t\mathcal T$. Thus~\eqref{eq:remainderslice} bounds the squared norm of the third term by~$C_s k^2 D_{2,T}$.

For the last term let~$\Gamma$ denote the trace at~$d=0$, $P_*=\mathrm{Id}-\eta_0\Gamma$, and~$D H|_{\Psi_s}$ the derivative of~$\chi\mapsto H_\chi$ at the reference map. Since~$H_{\Psi_s}=0$, $\Gamma H_\chi=f_\Gamma$ and~$\Gamma\mathcal L_s[x]=0$, we have
\begin{equation*}
 \zeta=-I_\chi+\eta_0 f_\Gamma+q_{\rm nl}-Ax\,,\qquad
 q_{\rm nl}=P_*(H_\chi-D H|_{\Psi_s}[x])\,,\qquad
 A=P_*(\mathcal L_s-D H|_{\Psi_s})\,.
\end{equation*}
We treat the four terms separately.
\begin{enumerate}
\item The contribution of~$I_\chi$ is bounded by~$C_s\|I_\chi\|_{L^2_t\mathcal H_0}$, using multiplication by~$P_{\rm ref}$ and boundedness of~$\lambda_d K_d*$ on~$L^2_t\mathcal T$.
\item Since~$\mathfrak H_d f_\Gamma=K_d(t)f_\Gamma(0)+K_d*f_\Gamma'$, estimate~\eqref{eq:facecost} of Proposition~\ref{prop:face-wave} applies with~$\bar p=P_{\rm ref}$. The initial term has squared norm at most~$C_s e$. Denote the squared norm of~$\eta_0 P_{\rm ref}K_d*f_\Gamma'$ by~$B_\Gamma$. Its mixed bound is~\eqref{eq:surface-mixed-product}.
\item The map~$P_*:\mathcal H\to\mathcal H_0$ is bounded. Lemma~\ref{lem:newregular} and Taylor's formula on the initial segment give~$\|q_{\rm nl}(0)\|_{\mathcal H_0}\le C_s e$. Along the solution,
\begin{equation*}
 \|\partial_t q_{\rm nl}\|_{\mathcal H_0}
 \le C_s G_0(x)G_0(V)\,,\qquad
 \int_0^T\|\partial_t q_{\rm nl}\|_{\mathcal H_0}^2\,dt\le C_s k^2 D_T\,.
\end{equation*}
The chain rule holds since~$x\in H^1_t\mathcal X$ and~$\mathcal X$ embeds into the space with norm~$G_0$. Apply~\eqref{eq:causal-initial} and~\eqref{eq:causal-zero-general} to the initial value and derivative, respectively. This contributes at most~$C_s(e^2+k^2D_T)$ to the squared norm.
\item The fixed derivative in Lemma~\ref{lem:newregular} and the estimate for~$\mathcal L_s$ show that~$A:E_3\to\mathcal H_0$ is bounded. Lemma~\ref{lem:causalexact}, in particular~\eqref{eq:causalzero}, gives
\begin{align*}
 \|P_{\rm ref}\mathfrak H_d(-Ax)\|_{L^2_t\mathcal T}^2
 &\le C_s\big(E_3(x(0)+E(0))^2+\|E\|_{L^2_t E_3}^2\\
 &\hspace{15mm}{}+\|b\|_{L^1_t E_3}^2+\|Z\|_{L^2_t E_3}^2\big)\\
 &\le C_s\big(P_T+k^2(D_T+\bar Q_T)\big)\,,
\end{align*}
by~\eqref{axis:initial}, \eqref{eq:comp-initial}, \eqref{eq:stronginputs} and~\eqref{eq:strongrestoring}.
\end{enumerate}
Together with Step~3 these estimates prove
\begin{equation*}
 \|P_{\rm ref}\ell_\pi\|_{L^2_t\mathcal T}^2
 \le C_s\big(P_T+B_\Gamma+k^2(D_T+\bar Q_T+D_{2,T})\big)\,.
\end{equation*}

\medskip
\noindent\emph{Step 5. Recovery of the force and absorption of the geometric errors.}
\begingroup\RevisionInk{}Since~$c=\Psi_\chi z_0$ with~$z_0=P_{\rm ref}\ell_\pi-P_{\rm ref}Q(u)$ and multiplication by~$\Psi_\chi$ preserves~$\mathcal T$, \eqref{eq:remainderslice} gives the same bound as in Step~4 for~$\|\partial_d c\|_{L^2_t L^2_d H^2_\omega}^2$. Apply~\eqref{eq:scalarreduction} and~\eqref{eq:strongrestoring} on the collar with~$\int_0^T g_x^2 B(f)^2\,dt\le C_s k^2\bar Q_T$, and~\eqref{eq:attack-core} on~$K_F,K_1$. We obtain\endgroup{}
\begin{equation}\label{eq:unweighted-mixed}
 \bar Q_T+D_{2,T}
 \le C_s\big(P_T+B_\Gamma+k^2(D_T+\bar Q_T+D_{2,T})\big)\,.
\end{equation}
\begingroup\RevisionInk{}Absorb~$C_s k^2D_{2,T}$ by reducing~$k_0$. Apply Young's inequality to~$P_T=e+\sqrt{eD_T}$ and use~\eqref{eq:facecost}, choosing tolerances after fixing the constants in~\eqref{eq:unweighted-mixed}. This gives the second line of~\eqref{eq:I}. Combining this inequality with~\eqref{eq:attack-kinetic}, we obtain for~$H=D_T+\bar Q_T+D_{2,T}$
\begin{equation*}
 H\le C_0e+(1+C_0)\big(C_{s,\epsilon}e+\epsilon G_T+(\epsilon+C_sk^2)H\big).
\end{equation*}
Take~$(1+C_0)C_s k_0^2\le1/4$ and then~$(1+C_0)\epsilon\le\min(1/4,\delta/2)$. Absorption proves~\eqref{eq:truepositive}.\endgroup{}
\end{proof}

\section{Pressure relaxation and time-weighted angular estimates}\label{round:pressure}

Along a material ray the damping coefficient in the pressure equation is comparable to~$d^m$. The transition between slow and fast relaxation therefore occurs near~$(1+t)d^m=1$. We estimate the traction on both sides of this layer to obtain a time weight for three angular derivatives.

\begin{theorem}[A time weight for the angular response]\label{thm:superfront}
Fix~$2<m<4$. Under the hypotheses of Theorem~\ref{thm:main}, put~$k^2=e+G_T$ and let
\begin{equation*}
 X=M_\chi^{-1}f\,,\qquad f=\bar R F^{-\top}DU\,,\qquad
 Z=P_m X\,,\qquad \mathsf S=C_\chi D_a Z\,.
\end{equation*}
There are~$1-1/m<z<1$ and~$k_{s,z}>0$ such that, if~$k\le k_{s,z}$, then for every nonempty~$I_A=[0,T]\cap\{A\le1+t<2A\}$ with dyadic~$A\ge1$,
\begin{equation}\tag{II}\label{eq:II}
 \|X\|_{L^2(I_A;E_3)}
  +\|(D_a Z,\mathsf S,\bar R U)\|_{L^2(I_A;\mathcal A^3)}
 \le C_{s,z} k A^{-z/2}\,.
\end{equation}
On the collar, including the fixed overlap with the interior, the~$\mathcal A^3$ norm is equivalent to the~$L^2_d H^3_\omega$ norm. The constant is independent of~$A$ and~$T$.
\end{theorem}

We use the traction identity~\eqref{mid:volterra} to remove the normal pressure derivative from the velocity estimate. The resulting estimates on each layer involve the third-order angular norm of the response. Since this norm occurs with a factor~$k$ in the estimate for the force difference, we can absorb it in the proof of Corollary~\ref{cor:supertrue}.

\subsection{The pressure along a material ray}\label{coll:section}

In a fixed collar let~$d$ increase inwards and let~$\theta\in S^2$ be the material direction~$a/|a|$, also denoted by~$\omega$ below. Recall that~$F=D\chi$, $J=\det F$ and~$F_t=D(P_mW)$ in the meridional coordinates. Write~$\rho_m=\bar R/J$, $\pi=K\rho_m^\gamma$ and~$\nu=\lambda+2\mu$. In the pressure estimates~$P$ will denote the difference~$\pi-q$, where
\begin{equation*}
 \phi=\Phi\circ\chi\,,\qquad \Phi(y)=V_\rho(y)-\tfrac12\varpi^2|y_\perp|^2\,,\qquad
 q(t,d,\theta)=-\int_0^d\rho_m(t,u,\theta)\partial_u\phi(t,u,\theta)\,du\,.
\end{equation*}
Here~$\phi_s=\Phi_s\circ\Psi_s$ and~$\rho_{m,s}=s\circ\Psi_s$. At the reference star~$-\partial_d\phi_s=\partial_d h(\rho_{m,s})$ is positive at the surface by~\eqref{eq:hydrostatic} and the physical vacuum condition. By~\eqref{eq:potential-increments} and the moment formula for~$\varpi$, the difference~$\partial_d(\phi-\phi_s)$ is bounded by~$C_s k$. Thus~$-\partial_d\phi$ has positive upper and lower bounds on a fixed collar. Since~$\rho_m\asymp d^{m-1}$ and~$\gamma(m-1)=m$, both~$q$ and~$\pi$ are comparable to~$d^m$ there.

\paragraph{Evolution of the pressure difference.}
Recall that~$U=h(\rho_m)+\phi-c(t)$ with the normalization~\eqref{eq:chemical-center}. Put
\begin{equation*}
 P=\pi-q\,,\qquad A_v=F_tF^{-1}\,,\qquad B=\nu\operatorname{tr} A_v-P\,.
\end{equation*}
Then
\begin{equation}\label{coll:physicalode}
 \partial_d P=\rho_m\partial_d U\,,\qquad
 (\partial_t+\gamma\pi/\nu)P=-(\gamma\pi/\nu)B-\partial_t q\,.
\end{equation}
In fact~$\partial_d\pi=\rho_m\partial_d h(\rho_m)$ and~$\partial_d q=-\rho_m\partial_d\phi$. Also~$\partial_t\log J=\operatorname{tr} A_v$ gives
\begin{align*}
 \partial_t\rho_m&=-\rho_m\operatorname{tr} A_v\,,\qquad
 \partial_t\pi=-\gamma\pi\operatorname{tr} A_v=-\frac{\gamma\pi}{\nu}(B+P)\,,\\
 \partial_t q&=\int_0^d \rho_m
 \big(\operatorname{tr} A_v\,\partial_y\phi-\partial_y\partial_t\phi\big)\,dy\,.
\end{align*}
The time derivative in the integral is justified by~$F_t\in L^2_t L^\infty$, the uniform bounds on~$\partial_y\phi$ and~\eqref{loc:potentialrate} for~$D\partial_t\phi$. On a compact time interval the integrand belongs to~$L^1$ in time, depth and angle. Hence the identities hold in distributions and give absolutely continuous time representatives for almost every ray and depth. Both~$\pi$ and~$q$ vanish at~$d=0$.

On each ray put~$a_{\rm ray}=\gamma\pi/\nu$ and~$K_{\rm ray}(t,s)=\exp(-\int_s^t a_{\rm ray}(u,d,\theta)\,du)$. Equation~\eqref{coll:physicalode} gives
\begin{equation*}
 P(t)=K_{\rm ray}(t,0)P(0)-\int_0^t K_{\rm ray}(t,s)\big(a_{\rm ray}B+\partial_s q\big)(s)\,ds\,.
\end{equation*}
At equilibrium~$\pi_s=q_s$ since their depth derivatives agree and both vanish at the surface. We have~$|\rho_m-\rho_{m,s}|\le C_s k d^{m-1}$ by the Jacobian formula. By the mean value theorem~$|\pi-\pi_s|\le C_s d|\rho_m-\rho_{m,s}|$. Subtraction in the integral for~$q$ and the bound on~$\partial_d(\phi-\phi_s)$ now give~$|P|\le C_s k d^m$. The initial term is therefore bounded by~$C_s k d^m e^{-c t d^m}$. The work identity~\eqref{eq:radial-pressure-paper} is spatial. The integral above also involves~$\partial_t q$ and the flux~$B$. The trace of~$A_v$ leaves its trace-free part undetermined. To recover the tangential trace from the divergence and the traction, let~$N$ be the outward unit normal at fixed depth and~$\Pi_\chi=\mathrm{Id}-N\otimes N$. The constitutive law gives
\begin{equation*}
 2\mu\,\Pi_\chi:A_v=\nu\operatorname{tr} A_v-N\cdot\sigma(A_v)N\,.
\end{equation*}

\subsection{Variation of the field along a material ray}\label{sec:actualpulse}

Take~$T<T_{\max}$ and~$e+G_T\le k^2\le k_0^2$. Fix a sufficiently small collar width~$0<D\le\min\{1,h_c\}$. Put~$v=\partial_t\chi=P_mW$, $v^p=v\circ\chi^{-1}$ and~$b=\partial_d\chi$ for~$0<d<D$. With~$g=(\nabla\Phi)\circ\chi$ we have~$\partial_d\phi=g\cdot b$, so~$q=-\int_0^d\rho_m\,g\cdot b\,dy$ at fixed material angle. We keep~$N$ and~$\Pi_\chi$ as above and write~$\alpha=m-1$. Use~\eqref{eq:energy-tail} with lower limit~$A-1$ for the first estimate below and~\eqref{eq:force-lift} and~\eqref{eq:H1-velocity} for the second. The constants are uniform by Theorem~\ref{thm:main}. We obtain
\begin{equation*}
 \|v\|_{L^2(I_A;H^1)}\le C_s k A^{-p/2}\,,\qquad
 \|R_0U(t)\|_2\le C_s k(1+t)^{-p/2}\,.
\end{equation*}
In fact~$E_*(t)\le k^2(1+t)^{-p}$ when~$e>0$, and~$e=0$ gives the stationary solution in rotating coordinates.

\subsubsection{The Newtonian field and the mass flux}

In this calculation~$x$ denotes a physical point. Define~$L=\partial_t\Phi$ with~$x$ held fixed. Its centrifugal part is~$-\varpi\varpi'|x_\perp|^2$, where
\begin{equation*}
 I'=2\int_B\chi_\perp\cdot v_\perp\,dm\,,\qquad \varpi'=-J_* I'/I^2\,.
\end{equation*}

\begingroup\RevisionInk{}For the Newton part set~$H(x)=-|x|^{-1}$ and~$f_v=\mathbf1_{\Omega(t)}\rho v^p$. As in the proof of~\eqref{eq:interior-time-potential}, differentiation of the mass pushforward against~$\varphi\in C_c^\infty$ gives~$\int_B\nabla\varphi(\chi)\cdot v\,dm=\int f_v\cdot\nabla\varphi\,dx$. Here we use just the meridional flux, since the azimuthal part pairs to zero. Thus~$\rho_t=-\operatorname{div}f_v$ on the whole space and~$L_N=-\sum_i(\partial_i H)*(f_v)_i$. Put~$O=\Omega(t)$ and~$d_p=d\circ\chi^{-1}$. For small~$h>0$, $\rho_m=\bar R/J$ and~\eqref{eq:lift-geometry} give\endgroup{}
\begin{equation}\label{eq:rho-shell-grad}
 \|D\rho_m\|_{L^2_dL^\infty_\omega(h/2<d<2h)}
 \le C_s h^{\alpha-1/2}
 \big(1+\|\sqrt d\,DF\|_{L^2_dL^\infty_\omega(h/2<d<2h)}\big)
 \le C_s' h^{\alpha-1/2}\,.
\end{equation}
Here the derivative of~$\bar R$ is~$O(h^{\alpha-1})$. Take two physical points~$y,y'$ with~$d_p(y)=h$ and~$r=|y-y'|\le c h$, where~$c>0$ is small. Their material depths and angles differ by at most~$C_s r$. For~$r>0$, choose~$d'\in[h,h+r]$ where the angular gradient of~$\rho_m$ has supremum at most~$C_s h^{\alpha-1/2}r^{-1/2}$. Such a slice exists by~\eqref{eq:rho-shell-grad}. Move both material points radially to depth~$d'$ and join their angles by a short arc. Cauchy--Schwarz along each radial segment and the gradient bound on the arc give
\begin{equation}\label{eq:rho-shell-difference}
 |\rho(y)-\rho(y')|\le C_s h^{\alpha-1/2}r^{1/2}\,.
\end{equation}
The radial estimates first hold on almost every ray and extend by continuity. On a fixed interior region use~$\rho_m\in H^2$ and the uniform bi-Lipschitz bound. The regions overlap, so~$c$ can be chosen small enough that one of these arguments applies to every pair with~$r\le ch$. For more distant pairs take the larger depth as~$h$ and use~$|\rho|\le C_s h^\alpha$ at both points. Across the boundary use~$d_p(y)\le C_s r$ at the interior point. Thus the zero extension of~$\rho$ has uniformly bounded~$C^{1/2}$ norm.

At almost every time~$W\in\mathcal X\subset C^1$ by~\eqref{loc:anisotropic}. Hence~$f_v$ is also~$C^{1/2}$ after extension by zero. We estimate its norm below using the equation for~$W$. Write~$\widehat y=y/|y|$. In the sense of distributions,
\begin{equation}\label{eq:newton-local-term}
 D^2H=\operatorname{pv}K_2+\frac{4\pi}{3}\mathrm{Id}\,\delta_0\,,\qquad
 K_2(y)=|y|^{-3}\big(\mathrm{Id}-3\widehat y\otimes\widehat y\big)\,.
\end{equation}
Indeed, differentiating~$y_i/|y|^3$ outside a ball of radius~$\epsilon$ gives the ordinary kernel and a boundary integral tending to the test value at zero times~$\int_{S^2}\omega_i\omega_j\,d\omega=4\pi\delta_{ij}/3$. The mean of~$K_2$ on each sphere vanishes. For a~$C^{1/2}$ function supported in a fixed ball, subtract its value at the center of integration on~$|y|<1$. The remaining radial integral there is bounded by a constant times~$\int_0^1 r^{-1/2}\,dr$. Outside the unit ball use the~$L^1$ norm. This gives a continuous representative of the convolution with~$D^2H$ and bounds its supremum by a constant times the~$C^{1/2}$ norm. In particular, $\|D^2 V_\rho\|_\infty\le C_s$.

For the Sobolev trace, sum the squares in~\eqref{eq:rho-shell-grad} over the collar to obtain~$\|D\rho_m\|_{L^2_d L^\infty_\omega}\le C_s$. In the interior~$\|D\rho_m\|_3\le C_s$. Therefore
\begin{equation}\label{eq:flux-trace-density}
 \|v D\rho_m\|_2
 \le C_s\big(\|v\|_{L^\infty_d L^2_\omega(\mathrm{collar})}+\|v\|_{L^6(B)}\big)
 \le C_s\|v\|_{H^1}\,.
\end{equation}
Since~$\rho_m=O(d^\alpha)$ and the radial~$L^2_\omega$ trace of~$v$ is bounded, the trace of~$\rho_m v$ vanishes. Thus~$f_v\in H^1(\mathbb R^3)$ after composition and extension by zero. The Fourier multiplier of convolution with~$D^2H$ is bounded. Hence~$\nabla L_N\in H^1(\mathbb R^3)$ and its trace agrees with the restriction of the continuous representative just obtained.

We denote the contribution of the Eulerian time derivative to the normalized ray integral by
\begin{equation*}
 G_E(t,d,\omega)=d^{-m}\int_0^d\rho_m(t,y,\omega)
              \partial_y\big(L(t,\chi(t,y,\omega))\big)\,dy\,.
\end{equation*}

\subsubsection{The time integral of the velocity supremum}

We apply the physical Lam\'e equation on balls whose radius depends on the size of the force and the velocity at the time of the estimate. Let~$w=W\circ\chi^{-1}$ in rotating coordinates and~$\eta_m=1/[m(2m+3)]$. For each nonempty~$I_A$ we show
\begin{equation}\label{pul:value-gain}
 \|w\|_{L^2(I_A;L^\infty(\Omega(t)))}\le C_s k A^{-1/2-\eta_m}\,,\qquad
 \int_{I_A}\|w\|_\infty\,dt\le C_s k A^{-\eta_m}\,.
\end{equation}
The proof uses only the geometric hypothesis and the low-order estimates in the proof of Theorem~\ref{thm:main}. By uniqueness the conclusion holds for~$e=0$. We assume that~$e>0$.

For the symmetric correction~$P_a$ of~\eqref{eq:attack-body}, set
\begin{align*}
 f_c&=\rho\nabla(h(\rho)+\Phi)\,,\qquad f_i=-\rho(P_a\circ\chi^{-1})\,,\\
 P_a&=-W_t-\Omega_\chi L_zW-2\varpi L_zW-\varpi'L_z\chi\,,\qquad L_z u=e_z\times u\,.
\end{align*}
For almost every~$t$ we have~$\operatorname{div}\sigma(Dw)=f_c+f_i$ and~$\sigma(Dw)n_{\Omega(t)}=0$. The sign of~$f_i$ corresponds to writing the divergence on the left. Let~$d_p=d\circ\chi^{-1}$. We have
\begin{equation}\label{pul:source-budget}
 \|w\|_{L^2(I_A;H^1)}+\|f_i\|_{L^2(I_A;L^2)}
   +\|d_p f_c\|_{L^2(I_A;L^2)}\le C_s k A^{-p/2}\,.
\end{equation}
To make the dependence on the initial data explicit, we set
\begin{equation*}
 a_v(t)=k^{-2}\big(\|W\|_{H^1}^2+\|P_a\|_H^2+\|d^m D_aU\|_2^2\big)\,.
\end{equation*}
Since~$\|f_i\|_2^2\le\|\rho\|_\infty\|P_a\|_H^2$ and~$(d_p f_c)\circ\chi=d\rho_m F^{-\top}D_aU$, we have
\begin{align*}
 \|w\|_{H^1(\Omega(t))}^2+\|f_i\|_2^2+\|d_p f_c\|_2^2&\le C_s k^2 a_v(t)\,,\\
 \int_b^T a_v(t)\,dt&\le C_s(t_0+b)^{-p}\qquad(0\le b\le T)\,.
\end{align*}
The second line follows from~\eqref{eq:energy-tail}, \eqref{loc:kinetictail} and~\eqref{loc:pressure-tail} with the uniform bound on~$M_T$. Taking~$b=A-1$ gives~\eqref{pul:source-budget}.

For a layer~$W_h=(h/2,h]$ in the collar, at each time,
\begin{equation}\label{pul:force-static}
 \|f_c\circ\chi\|_{L^2_d L^\infty_\omega(W_h)}\le C_s k h^{m-1/2}\,.
\end{equation}
\begingroup\RevisionInk{}Apply~\eqref{loc:morrey-chem} with outer depth~$h$ and restrict to~$W_h$. This gives
\begin{equation}\label{eq:ray-static-gradient}
 \|DU\|_{L^2_d L^\infty_\omega(W_h)}\le C_s k\sqrt h\,.
\end{equation}
Since~$f_c\circ\chi=\rho_m F^{-\top}DU$ and~$\rho_m\le C_s h^{m-1}$ there, this proves~\eqref{pul:force-static}.\endgroup{}

After pullback to the fixed ball, separability of~$H^1(B)$ gives a set of full measure in time on which the weak equation with natural traction holds for all tests. The quantities~$a_v(t)$ and~$\|w(t)\|_\infty=\|W(t)\|_\infty$ are measurable by the material regularity. Fix such a time and set~$O=\Omega(t)$. For every~$y_0\in\overline O$ and every~$R$ below a uniform chart radius, we claim that
\begin{equation}\label{pul:scaled-lame}
 |w(y_0)|\le C_s\big(R^{-1/2}\|w\|_{H^1(O)}
              +R^{1/2}\|f_c+f_i\|_{L^2(O\cap B_{C_1R}(y_0))}\big)\,.
\end{equation}
\begingroup\RevisionInk{}Set~$\widetilde w(y)=w(y_0+Ry)$. The rescaled load is~$R^2(f_c+f_i)(y_0+Ry)$ and traction remains zero. Apply the local proof of~\eqref{loc:natural-H2} on this unit patch. The~$H^{7/2}$ boundary trace gives uniform~$C^2$ graphs, hence uniformly Lipschitz coefficients after scaling. We estimate the tangential difference quotients by a cutoff argument and Korn's inequality. The uniform positivity of the normal matrix then gives the second normal derivative. Interior patches allow all differences. Thus the smaller-patch~$H^2$ norm is bounded by the larger-patch~$H^1$ norm plus the rescaled~$L^2$ load, uniformly in~$t,R,y_0$. By~$H^2\hookrightarrow C^0$ and scaling back,
\begin{equation*}
 |w(y_0)|\le C_s\big(R^{-3/2}\|w\|_{2,\mathrm{loc}}+R^{-1/2}\|Dw\|_{2,\mathrm{loc}}
                +R^{1/2}\|f_c+f_i\|_{2,\mathrm{loc}}\big).
\end{equation*}
Use~$\|w\|_{2,\mathrm{loc}}\le CR\|w\|_{6,O}$ to obtain~\eqref{pul:scaled-lame}.\endgroup{}

For an interior point~$y$ put~$h=d_p(y)$. The ball~$B_{2ch}(y)$ lies inside~$O$ and has~$d_p\asymp h$ for~$c>0$ sufficiently small. Keeping the~$C^{1/2}$ seminorm in the rescaled~$H^2$ estimate, we obtain, with~$B_v=k\sqrt{a_v(t)}$,
\begin{align}
 \|w\|_{\infty,B_{ch}(y)}+h^{1/2}[w]_{C^{1/2}(B_{ch}(y))}
 &\le C_s h^{-1/2}\big(\|w\|_{H^1(O)}+\|d_p f_c\|_2+h\|f_i\|_2\big)\notag\\
 &\le C_s' h^{-1/2}B_v\,.\label{eq:interior-cap-velocity}
\end{align}
The same estimate holds for~$v^p$, since~$2v^p(y)=w(y)+S w(Sy)$ for reflection~$S$ across a meridian plane and~$d_p(Sy)=d_p(y)$. The formula involves no division by the distance to the axis.

For~$r=|y-y'|\le ch$, use~\eqref{eq:rho-shell-difference} and~\eqref{eq:interior-cap-velocity} to obtain
\begin{align*}
 |f_v(y)-f_v(y')|
 &\le \rho(y)|v^p(y)-v^p(y')|+|v^p(y')|\,|\rho(y)-\rho(y')|\\
 &\le C_s B_v\big(h^\alpha h^{-1}+h^{-1/2}h^{\alpha-1/2}\big)r^{1/2}
 \le C_s' B_v r^{1/2}\,.
\end{align*}
In the last step we used~$\alpha>1$. For the other pairs in~$O$ take~$h$ to be the larger depth and use~$|f_v|\le C_s h^{\alpha-1/2}B_v$ at both points. This bound also applies across the boundary since the depth of the interior point is at most~$C_s r$. By~\eqref{eq:newton-local-term} and the formula for~$\varpi'$,
\begin{equation}\label{eq:flux-half}
 \|f_v\|_{C^{1/2}(\mathbb R^3)}+\|\nabla L_N\|_{L^\infty(\mathbb R^3)}
 +\|\nabla L\|_{L^\infty(O)}\le C_s B_v\,.
\end{equation}

We next estimate~$\|w\|_\infty$ up to the free surface. If~$d_p(y_0)>C_2 R$ with~$C_2$ sufficiently large, then~$d_p\ge c R$ on the larger patch and the~$L^2$ norm of~$f_c$ there is bounded by~$C_s R^{-1}\|d_p f_c\|_2$. Otherwise the patch lies in~$d_p<C_3 R$ and its preimage meets each material sphere in a cap of area at most~$C_s R^2$ by uniform bi-Lipschitz continuity. Using~\eqref{pul:force-static} on these caps gives
\begin{equation*}
 \|f_c\|_{2,\mathrm{loc}}^2\le C_s k^2 R^2
       \sum_{h\le 2C_3 R}^{\rm dyadic}h^{2m-1}
 \le C_s k^2 R^{2m+1}\,.
\end{equation*}
Fix a chart radius~$R_c\le1$ so small that these layers lie in the collar whenever~$R\le R_c$. Take the supremum over~$y_0$ in~\eqref{pul:scaled-lame} at the fixed time. In the interior case use the bound on~$d_p f_c$, and in the boundary case use the cap estimate just proved. This yields
\begin{equation*}
 \|w\|_\infty^2\le C_s k^2\big(R^{-1}a_v+R^{2m+2}\big)
       \qquad(0<R\le R_c)\,.
\end{equation*}
Put~$\lambda_v=1/(2m+3)$. If~$0<a_v\le1$, take~$R=R_c a_v^{\lambda_v}$, for which the powers of~$a_v$ agree. If~$a_v>1$, take~$R=R_c$. Since~$W=0$ at~$a_v=0$, we obtain
\begin{equation*}
 \|w\|_\infty^2\le C_s k^2\big(a_v+a_v^{1-\lambda_v}\big)\,.
\end{equation*}
For~$I=[b,b+\Delta]\cap[0,T]$ with~$\Delta\ge1$ and~$0\le b\le T$, H\"older's inequality and~$E_*(b)\le \Delta k^2$ give
\begin{align*}
 \int_I\|w\|_\infty\,dt
 &\le C_s\sqrt\Delta\big(E_*(b)+(\Delta k^2)^{\lambda_v}E_*(b)^{1-\lambda_v}\big)^{1/2}\\
 &\le C_s k^{\lambda_v}E_*(b)^{(1-\lambda_v)/2} \Delta^{(1+\lambda_v)/2}\,.
\end{align*}
For the whole interval from~$b$ to~$T$, apply~\eqref{eq:tail-powers} with~$r=1-\lambda_v$. Since~$(p+1)(1-\lambda_v)=2+2\eta_m$ and~$t_0\ge1$,
\begin{equation}\label{eq:velocity-sup-tail}
 \int_b^T\|w(t)\|_\infty^2\,dt
 \le C_s k^2\big((t_0+b)^{-p}+(t_0+b)^{-1-2\eta_m}\big)
 \le C_s' k^2(t_0+b)^{-1-2\eta_m}\,.
\end{equation}
At~$b=A-1$ this gives the first bound in~\eqref{pul:value-gain}. The second follows by Cauchy--Schwarz since~$|I_A|\le A$. Applying~\eqref{eq:tail-powers} to~$\|w\|_\infty^2$ with exponent~$1+2\eta_m$ in place of~$p$ and~$r=1/2$ gives~$C_s k(t_0+b)^{-\eta_m}$ for the integral of~$\|w\|_\infty$. As~$\eta_m/p=1/[(m+1)(2m+3)]$, this reads
\begin{equation}\label{pul:data-velocity}
 \int_b^T\|w\|_\infty\,dt
 \le C_s k(e/k^2)^{1/[(m+1)(2m+3)]}(1+b/t_0)^{-\eta_m}\,.
\end{equation}

We now estimate the material derivative of the field. First we record the time integrability of a spatial H\"older norm of the velocity. Proposition~\ref{prop:morrey-kinetic} gives~$\|Dw\|_{L^2(I_A;L^\infty)}\le C_s k A^{1/2}$ by summing over unit intervals. Uniform bi-Lipschitz continuity allows us to interpolate the supremum and the Lipschitz seminorm on the fixed ball. The meridional projection is an average with reflection and preserves the corresponding estimates. Hence for~$0<\beta_0<\eta_m/(1+\eta_m)$,
\begin{align*}
 \int_{I_A}\|v^p\|_{C^{\beta_0}}\,dt
 &\le C_s A^{1/2}\|w\|_{L^2_tL^\infty}^{1-\beta_0}
   \big(\|w\|_{L^2_tL^\infty}+\|Dw\|_{L^2_tL^\infty}\big)^{\beta_0}\\
 &\le C_{s,\beta_0} k A^{-\eta_m+\beta_0(1+\eta_m)}\,,
\end{align*}
where the time norms are over~$I_A$.

Put~$H_\Phi=(D^2\Phi)\circ\chi$. The weak chain rule proved in Step~2 of Proposition~\ref{loc:gradpressure} gives
\begin{equation*}
 g_t=(\nabla L)\circ\chi+H_\Phi v\,.
\end{equation*}
For the Newton part take the same physical cutoff in both convolutions in~\eqref{eq:newton-local-term}. Their local terms add to~$(4\pi/3)(\rho v^p-f_v)\circ\chi=0$. Changing variables in the remaining integral gives
\begin{equation*}
 \partial_t\big((\nabla V_\rho)\circ\chi\big)(a)
 =\int_B K_2(\chi(a)-\chi(a'))[v(a)-v(a')]\,dm(a')\,.
\end{equation*}
\begingroup\RevisionInk{}Differentiate first with the fixed material cutoff~$|a-a'|\ge\epsilon$. The omitted field is~$O_s(\epsilon)$ by integration of~$|a-a'|^{-2}$. The differentiated integrand is bounded by $C_s\|v^p\|_{C^{\beta_0}}|a-a'|^{\beta_0-3}$, so the derivative error is at most $C_{s,\beta_0}\epsilon^{\beta_0}\|v^p\|_{C^{\beta_0}}$ uniformly in~$a$, and tends to zero in~$L^1_t L^\infty$. The truncated integrals are measurable in~$C(\overline B)$ by continuity in~$a$ and measurability at each fixed label. Their uniform limits at almost every time give the stated~$C(\overline B)$-valued time derivative, with initial trace fixed by continuity of the material field.\endgroup{}

\begingroup\RevisionInk{}The centrifugal contribution to~$g_t$ is bounded by~$C_s(\|v\|_\infty+\|v\|_H)$. By~\eqref{eq:flux-half} and~$\|H_\Phi\|_\infty\le C_s$, $\|g_t\|_\infty\le C_s(B_v+\|w\|_\infty)$. Thus~\eqref{eq:velocity-sup-tail} holds also with~$\|g_t\|_\infty$ in place of~$\|w\|_\infty$, since~$\int_b^T B_v^2\,dt\le C_s k^2(t_0+b)^{-p}$ and~$p>1+2\eta_m$. Apply~\eqref{eq:tail-powers} with exponent~$1+2\eta_m$ and~$r=1/2$ to get~$\int_b^T\|g_t\|_\infty\,dt\le C_s k(t_0+b)^{-\eta_m}$. Then~\eqref{eq:tail-weight} gives, for~$0\le\delta_m<\eta_m$,\endgroup{}
\begin{align}
 \int_0^T(1+t)^{\delta_m}\|\partial_t[(\nabla\Phi)\circ\chi]\|_\infty\,dt
 &\le C_s k\int_0^\infty(t_0+t)^{\delta_m-\eta_m-1}\,dt\notag\\
 &\le C_{s,\delta_m}k(e/k^2)^{(\eta_m-\delta_m)/p}
 \le C_{s,\delta_m}k\,.\label{pul:material-gravity}
\end{align}
Both~\eqref{pul:material-gravity} and~\eqref{pul:value-gain} use only the lower-order estimates of Theorem~\ref{thm:main} and its proof.

\subsubsection{The normal pressure term in the velocity gradient}

Decompose the physical gradient of the meridional velocity by
\begin{equation*}
 A_v=(Dv^p)\circ\chi=F_t F^{-1}=E+\nu^{-1}P\,N\otimes N\,.
\end{equation*}
\begingroup\RevisionInk{}Here~$E$ vanishes at equilibrium and~$a=a_{\rm ray}/d^m=\gamma\pi/(\nu d^m)$ has fixed positive lower and upper bounds. In the formula for~$q_t$ after~\eqref{coll:physicalode}, use~$b_t=A_v b$ and the weak chain rule~$g_t=(\nabla L)\circ\chi+H_\Phi v$ from~\eqref{pul:material-gravity}. Since~$\partial_y\phi=g\cdot b$,
\begin{equation*}
 q_t=\int_0^d\rho_m\left(g\cdot\big[(\operatorname{tr}E)\mathrm{Id}-E+\nu^{-1}P\Pi_\chi\big]b-g_t\cdot b\right)\,dy .
\end{equation*}
Use~$P_t=-\gamma\pi\operatorname{tr}A_v-q_t$ and~$\partial_y(L\circ\chi)=((\nabla L)\circ\chi)\cdot b$ to obtain\endgroup{}
\begin{equation}\label{pul:actual-ode}
 \begin{aligned}
 (\partial_t+a d^m)P&=d^m(G_E+G_V+G_S-\mathcal R P)\,,\\
 G_V&=d^{-m}\int_0^d\rho_m (H_\Phi v)\cdot b\,dy\,,\\
 G_S&=-\gamma\pi d^{-m}\operatorname{tr} E
  -d^{-m}\int_0^d\rho_m\,g\cdot[(\operatorname{tr}E)\mathrm{Id}-E]b\,dy\,,\\
 (\mathcal R P)(d)&=\frac1{\nu d^m}\int_0^d
        \rho_m P\,(\Pi_\chi g)\cdot(\Pi_\chi b)\,dy\,.
 \end{aligned}
\end{equation}
In particular~$G_E+G_V=d^{-m}\int_0^d\rho_m g_t\cdot b\,dy$. The projection in~$\mathcal R$ comes from~$\mathrm{Id}-N\otimes N$, and the minus sign from~$-q_t$. Since~$d^{-m}\int_0^d\rho_m\,dy\le C_s$, we have~$\|G_S\|_\infty\le C_s\|E\|_\infty$.

\paragraph{The chemical potential at the surface.}
Let~$u_\Phi=\phi-\phi_s$ and~$B_0(t,\omega)=U(t,0,\omega)=u_\Phi(t,0,\omega)+c_*-c(t)$. By~\eqref{eq:potential-increments},
\begin{equation}\label{pul:angularnewton}
 \|u_\Phi\|_\infty+
 \sum_{|I|\le3}\|\mathcal R_I D_a u_\Phi\|_{L^2(B)}\le C_s k\,.
\end{equation}
On the collar this bounds~$u_\Phi$ in~$H^1_d H^3_\omega\cap L^2_d H^4_\omega$. By~\eqref{eq:field-trace} with~$(a,b)=(4,3)$ and~$|c(t)-c_*|\le C_s k$, we have~$\|B_0\|_{H^{7/2}}\le C_s k$. Since~$B_0=U_\Gamma$, the surface estimate~\eqref{eq:surface-chemical} gives
\begin{equation*}
 \|B_0(t)\|_{L^{m+1}(S^2)}^{m+1}
 \le C_s k^{m-1}\mathcal L(t)\le C_s k^{m+1}A^{-p}\quad(t\in I_A)\,.
\end{equation*}
Indeed, by~\eqref{eq:weak-lyapunov} and~\eqref{eq:main-rate} we have~$\mathcal L(t)\le C_s e(1+t/t_0)^{-p}\le C_s k^2(1+t)^{-p}$ for~$e>0$, since~$t_0\ge1$ and~$e t_0^p=k^2$. For~$e=0$ the solution is the rigid rotation. As~$p/(m+1)=1/m$, we obtain
\begin{equation}\label{eq:sharp-surface-Lq}
 \|B_0(t)\|_{L^{m+1}(S^2)}\le C_s k A^{-1/m}\qquad(t\in I_A)\,.
\end{equation}

\paragraph{The tangential component of the field.}
Let~$r=R_*-d$, $\Pi=\mathrm{Id}-n_a\otimes n_a$ with~$n_a=a/|a|$, and~$k_t=(F\Pi)^\top g$. Here the subscript~$t$ indicates the tangential component. The argument of this field denotes depth when time is fixed. In a Cartesian frame~$k_t=r^{-1}\nabla_\Sigma\phi$, where~$\nabla_\Sigma$ denotes the gradient on the unit sphere. In particular~$k_t(0)=R_*^{-1}\nabla_\Sigma B_0$. Splitting at angular frequency~$L\ge1$, we obtain by Bernstein's inequality and~\eqref{eq:sharp-surface-Lq}
\begin{align*}
 \|k_t(0)\|_\infty
 &\le C_s L^{1+2/(m+1)}\|B_0\|_{m+1}
                +C_s\sum_{n>L}n^2\|(B_0)_n\|_2\\
 &\le C_s k\big(L^{1+2/(m+1)}A^{-1/m}+L^{-3/2}\big)\,.
\end{align*}
For the last inequality use~$\sum_{n>L}n^{-3}\le C L^{-3}$ on the dyadic bands and the~$H^{7/2}$ bound. Take~$L=A^{2(m+1)/[m(5m+9)]}$. Since~$k_t-k_{t,s}=r^{-1}\nabla_\Sigma u_\Phi$, the~$L^2_d L^\infty_\omega$ norm of its depth derivative is at most~$C_s k$ by~\eqref{pul:angularnewton} and~$H^2(S^2)\hookrightarrow L^\infty$. Integration from~$d=0$, where~$k_{t,s}=0$, gives
\begin{equation}\label{eq:sharp-tangent-field}
 |k_t(d)-k_{t,s}(d)|\le C_s k\big(\sqrt d+A^{-\beta}\big)\,,\qquad
 \beta=\frac{3(m+1)}{m(5m+9)}\,.
\end{equation}
At equilibrium~$|k_{t,s}(d)|\le C_s d$ by the hydrostatic identity and the bounds on~$H_s/d$, with~$H_s=h(s)\circ\Psi_s$. The singular values of~$F\Pi$ on the tangent plane are bounded below by~$c_s$. As~$\beta>1/(4m)$, on any sufficiently thin collar we conclude that
\begin{equation}\label{pul:coefficient}
 |\Pi_\chi g(t,d,\omega)|
 \le C_s\min\{D+k,\sqrt d+(1+t)^{-1/(4m)}\}
 \qquad(0<d<D)\,.
\end{equation}

\subsubsection{A time moment on a collar of nonincreasing width}
Let~$0<R(t)\le D\le1$ be nonincreasing. At time~$t$ take the following norms over~$0<d\le R(t)$ and the sphere,
\begin{equation*}
 M_2(t)=\|P(t)\|_{L^2_d L^\infty_\omega}\,,\qquad M_\infty(t)=\|P(t)\|_\infty\,.
\end{equation*}
All suprema here are essential suprema. They are measurable by taking sections of the level sets. By~\eqref{eq:sharp-tangent-field} and the bound for~$k_{t,s}$,
\begin{equation*}
 |\Pi_\chi g|\le C_s\big(\sqrt d+k(1+t)^{-\beta}\big)\,,\qquad
 \beta=\frac{3(m+1)}{m(5m+9)}>\frac1{4m}\,.
\end{equation*}
In~$\mathcal R P$ use~$\rho_m\le C_s d^{m-1}$ and
\begin{equation*}
 d^{-m}\int_0^d y^{m-1/2}\|P(t,y)\|_\infty\,dy
 \le(2m)^{-1/2}M_2(t)\,.
\end{equation*}
Thus~$\|\mathcal R P(t)\|_\infty\le C_s(M_2(t)+k(1+t)^{-\beta}M_\infty(t))$.

Suppose the right side of the equation for~$P$ in~\eqref{pul:actual-ode} is bounded in absolute value by~$d^m j(t)$ on this region, where
\begin{equation}\label{eq:pressure-feedback}
 0\le j(t)\le C_s\big(j_{\rm in}(t)+M_2(t)+k(1+t)^{-\beta}M_\infty(t)\big)
\end{equation}
and~$j_{\rm in}\ge0$. Put~$\|b\|_{1,\sigma}=\int_0^T(1+t)^\sigma|b(t)|\,dt$. We claim that for sufficiently small~$D$ and~$k$,
\begin{equation}\label{eq:pressure-weight}
 \|j\|_{1,\sigma}\le C_s\big(k+\|j_{\rm in}\|_{1,\sigma}\big)
 \qquad(0\le\sigma\le1/(4m))\,.
\end{equation}
The coefficient in~\eqref{eq:pressure-feedback} is independent of~$D$. For finite~$T$, the left side is finite whenever the right side is finite, by~$|P|\le C_s k d^m$ after~\eqref{coll:physicalode}.

If~$d\le R(t)$, the same depth lies in the region for all~$0\le v\le t$. Apply the solution formula after~\eqref{coll:physicalode} using a fixed lower bound~$a\ge c_{\rm d}>0$ in~\eqref{pul:actual-ode}. With~$\kappa_d(u)=d^m e^{-c_{\rm d}u d^m}$ for~$u\ge0$, this gives
\begin{equation}\label{eq:pressure-envelope}
 |P(t,d,\omega)|\le C_s k\kappa_d(t)+\int_0^t\kappa_d(t-v)j(v)\,dv\,.
\end{equation}
\begingroup\RevisionInk{}Scaling~$y=ud^m$ for~$uD^m>1$, using~$\kappa_d\le d^m$ otherwise, and maximizing over~$d^m\le1$ give
\begin{equation*}
 \|\kappa_\cdot(u)\|_{L^2(0,D)}\le C_s D^{m+1/2}(1+uD^m)^{-1-1/(2m)},
 \qquad \|\kappa_\cdot(u)\|_{L^\infty(0,D)}\le C_s(1+u)^{-1}.
\end{equation*}
Take depth norms in~\eqref{eq:pressure-envelope}. For~$t=v+u$ use~$1+t\le(1+v)(1+u)$ and~$(1+t)^{-\beta}\le(1+u)^{-\beta}$. Minkowski and Tonelli give
\begin{equation*}
 D^{m\sigma-1/2}\|M_2\|_{1,\sigma}+
 \|(1+t)^{-\beta}M_\infty\|_{1,\sigma}\le C_s(k+\|j\|_{1,\sigma}).
\end{equation*}
After scaling the first integral by~$y=uD^m$, the two integrands decay with powers~$\sigma-1-1/(2m)$ and~$\sigma-1-\beta$, respectively, both uniformly below~$-1$. In~\eqref{eq:pressure-feedback} the coefficient of~$\|j\|_{1,\sigma}$ is therefore at most~$C_s(D^{1/4}+k)$. Choose~$D$ and then~$k$ to make this at most~$1/2$, proving~\eqref{eq:pressure-weight}.\endgroup{}

For~$W_h=(h/2,h]$ let~$P_h(t)=\|P(t)\|_{L^\infty(W_h\times S^2)}$. On~$h\le R(t)$ the kernel in~\eqref{eq:pressure-envelope} is bounded throughout~$W_h$ by~$h^m e^{-2^{-m}c_{\rm d}u h^m}$. The same computation with the weight~$(1+t h^m)^\sigma$ gives
\begin{equation}\label{eq:pressure-layer-moment}
 \sup_{0<h\le D}\int_{\{t\in[0,T]:\,h\le R(t)\}}
   (1+t h^m)^\sigma P_h(t)\,dt\le C_s\big(k+\|j\|_{1,\sigma}\big)\,,
\end{equation}
since~$1+t h^m\le(1+v)(1+u h^m)$ and~$\int_0^\infty(1+y)^\sigma e^{-2^{-m}c_{\rm d}y}\,dy$ is bounded.

For the comparison of forces in Sect.~\ref{sec:actualsubcritical}, we subtract the hydrostatic identity at the same material label. With~$D_J=(J_s/J)^{1/(m-1)}-1$ as in the proof of~\eqref{eq:att-static}, we obtain
\begin{equation}\label{eq:material-U-split}
 U=d Q+u_\Phi(d)-u_\Phi(0)+B_0\,,\qquad Q=(H_s/d)D_J\,.
\end{equation}
\begingroup\RevisionInk{}The fixed multiplier~$H_s/d$ has three bounded angular derivatives, so~$\|Q\|_{\mathcal A^3}\le C_s k$.\endgroup{}

\subsubsection{High angular frequencies of a Piola coefficient}

Let~$n=a/|a|$ point outwards and~$T_s=F_s/b_s$. Since~$b=\partial_d\chi=-Fn$ and~$f=\bar R F^{-\top}D U$, we have
\begin{equation*}
 P_d=\rho_m U_d=b\cdot f/J\,,\qquad
 f=-(\operatorname{cof} F)n P_d+\bar R F^{-\top}(\mathrm{Id}-n\otimes n)DU\,.
\end{equation*}
By Proposition~\ref{attack:mobility} and its proof, for~$u=x-a(x)$,
\begin{equation*}
 T_s^\top(f-\mathscr H_su)
 =T_s^\top f-R_0 DU+c_1 R_0 D(\Psi_s)_3\,.
\end{equation*}
Since~$R_0=J\rho_m/b_s$, in~$T_s^\top f-(J/b_s)\rho_m DU$ the radial part is~$-C P_d$, where
\begin{equation*}
 C=\frac{F_s^\top[(\operatorname{cof}F)n-(\operatorname{cof}F_s)n]-(J-J_s)n}{b_s}\,.
\end{equation*}
Here we used~$F_s^\top\operatorname{cof} F_s=J_s\mathrm{Id}$. Angular multiplication gives~$\|C\|_\infty+\|C\|_{\mathcal A^3}\le C_s k$ on the collar at every time. In the estimates below~$C$ may be any jointly measurable coefficient with this bound.

We use smooth angular cutoffs, including all fixed angular factors in the coefficient before projecting. For example, take a smooth even function~$\psi$ supported in~$(-1,1)$ and equal to one near zero, with multiplier~$\psi((j+1/2)/L)$ on degree~$j$. The operator is bounded uniformly for~$L\ge1$ on every~$L^q$, $1\le q\le\infty$. To see this, use the rotation average with class kernel
\begin{equation*}
 K_L(\theta)=\sum_{j\ge0}(2j+1)\psi((j+1/2)/L)
           \frac{\sin((j+1/2)\theta)}{\sin(\theta/2)}\qquad(0\le\theta\le\pi)\,.
\end{equation*}
The character formula and orthogonality give the multiplier. The bound by~$C L^3$ follows by termwise estimation. For~$\theta\ge L^{-1}$ extend the numerator sum to the half-integers by oddness of~$v\psi(v/L)$ and sum by parts four times. The fourth differences have~$\ell^1$ norm~$O(L^{-2})$, so~$|K_L(\theta)|\le C L^{-2}\theta^{-5}$. For the normalized Haar measure~$dg$ and the rotation angle~$\theta(g)$, integration against a constant times~$\sin^2(\theta/2)\,d\theta$ gives
\begin{equation}\label{eq:rotation-moment}
 \int_{SO(3)}|K_L(g)|\theta(g)^\alpha\,dg
 \le C\left(L^3\int_0^{1/L}v^{2+\alpha}\,dv
       +L^{-2}\int_{1/L}^\pi v^{\alpha-3}\,dv\right)
 \le C_\alpha L^{-\alpha}\qquad(0\le\alpha\le1)\,.
\end{equation}
This calculation also applies to even smooth functions supported in a fixed annulus with uniformly bounded derivatives through order four. The bound for one angular derivative of the cutoff is~$C L$ by the one-dimensional Bernstein inequality on each rotation orbit. These bounds apply to scalars and the simultaneous tensor action. The cutoffs commute with radial derivatives and intertwine the simultaneous gradient. Low cutoffs at scales below one can be taken to be zero.

For dyadic~$N\ge1$ let~$C_{\ge\kappa N}$ denote the complementary high frequencies for a small fixed~$\kappa>0$. Take a test~$z_N$ in an angular band of size~$N$ with~$\|z_N\|_{H^1}\le1$. For a measurable part~$H$ of the collar define
\begin{equation*}
 B_{N,H}=N^3\int_H(C_{\ge \kappa N}\cdot z_N)P_d\,da\,.
\end{equation*}
The bounds are uniform over these tests, which may depend measurably on time. The supremum at each frequency can be taken over a countable dense set. The proofs use~$|P_d|\le C_s|f|$, so they also apply to any component of~$f$.

\paragraph{The shallow region.}
Let~$c_{\rm ang}=1-1/m$. Put~$D_A=A^{-1/m+\xi}$ for~$0<\xi<1/[2m(5m-2)]$. With depth intervals restricted to the collar, we claim
\begin{equation}\label{pul:shload}
 \begin{aligned}
 \left(\sum_N\|B_{N,\{d<D_A\}}\|_{L^2(I_A)}^2\right)^{1/2}
     &\le C_s k^2 A^{-v_{\rm sh}/2}\,,\\
 v_{\rm sh}&=c_{\rm ang}+\frac1{6m}-\frac{(5m-2)\xi}{3}>c_{\rm ang}\,.
 \end{aligned}
\end{equation}
On the fixed collar, angular localization gives~$\|z_N\|_2\le C N^{-1}$. The interval trace estimate, followed by Bernstein's inequality, gives
\begin{equation}\label{eq:unit-band-trace}
 \sup_d\|z_N(d)\|_{2,\omega}\le C N^{-1/2}\,,\qquad
 \sup_d\|z_N(d)\|_{4,\omega}\le C\,.
\end{equation}
\begingroup\RevisionInk{}Indeed the first norm squared is bounded by~$C\|z_N\|_2(\|z_N\|_2+\|\partial_d z_N\|_2)$. For~$H\subset\{d<L\}$ in the collar,\endgroup{}
\begin{equation}\label{eq:shallow-pair}
 \|B_{N,H}\|_{L^2(I_A)}
 \le C_s k^2\min\{N^{5/2}L^{1/2} A^{-c_{\rm ang}/2},
                      N^{-1/2}A^{1/2}L^{m-1/2}\}\,.
\end{equation}
\begingroup\RevisionInk{}For the first bound use~$\|C_{\ge\kappa N}\|_\infty\le C_s k$, \eqref{eq:unit-band-trace}, Cauchy--Schwarz in depth and~\eqref{eq:att-critical}. For the second use~$\|C_{\ge\kappa N}\|_2\le C_s k N^{-3}$ and~$|I_A|\le A$. Indeed by~\eqref{eq:ray-static-gradient} and~$\bar R\asymp d^{m-1}$,
\begin{equation*}
 \|f\|_{L^2_dL^\infty_\omega(d<L)}\le C_s k
 \Big(\sum_{h\le2L}^{\rm dyadic}h^{2m-1}\Big)^{1/2}\le C_s' k L^{m-1/2}.
\end{equation*}
For~$u=L^{1/2}A^{-c_{\rm ang}/2}$ and~$v=A^{1/2}L^{m-1/2}$ split the dyadic square sum at~$N_*=(v/u)^{1/3}$. Then
\begin{equation*}
 \sum_N\min(u^2N^5,v^2N^{-1})
 \le C(u^2N_*^5+v^2/N_*)=2C u^{1/3}v^{5/3}
\end{equation*}
even if~$N_*<1$. At~$L=D_A$, $u^{1/6}v^{5/6}=A^{(5-c_{\rm ang})/12}D_A^{(5m-2)/6}=A^{-v_{\rm sh}/2}$, proving~\eqref{pul:shload}.\endgroup{}

Let~$v_n$ be a test in the angular band of frequency~$n$ with~$\|v_n\|_{H^1}\le1$, $a$ a matrix coefficient, and~$a_i$ its dyadic bands. On any radial subinterval of the collar apply~\eqref{eq:unit-band-trace} and H\"older's inequality in angle with exponents~$2,4,4$. At each time this gives
\begin{equation}\label{eq:high-coeff-dual}
 n^3|\langle a_{\ge\kappa n} f,v_n\rangle|
 \le C_s\|f\|_{L^2_d L^4_\omega}
           \sum_{i\gtrsim n}(n/i)^3 i^3\|a_i\|_2\,.
\end{equation}
The sum is bounded in~$\ell^2_n$ by~$C\|a\|_{\mathcal A^3}$ by discrete Young's inequality, since~$\sum_{j\ge0}2^{-3j}<\infty$. A further bounded multiplier, even if it depends on~$n$, contributes only its supremum.

\subsection{The time-weighted estimate with the moving mass correction}\label{sec:ageweights}

\begingroup\RevisionInk{}Use~$u=x-a(x)$, $d_h,H_1,H_2$ and~$\mathcal K$ from Step~4 of Proposition~\ref{prop:fixedtransfer}. Set~$Y_f=P_mM_s^{-1}f$ and~$\|v\|_{\mathcal Z_z}=\sup_A A^{z/2}\|v\|_{L^2(I_A;E_3)}$. For~$0<z\le2p/3<1$ we claim\endgroup{}
\begin{equation}\label{eq:ageduhamel}
 \|K_su\|_{\mathcal Z_z}\le C_{s,z}\big(k+\|H_2\|_{\mathcal Z_z}\big)\,.
\end{equation}

\begingroup\RevisionInk{}By~\eqref{eq:energy-tail}, $\|w_1\|_{L^2(I_A)}\le C_s k A^{-p/2}$. Interpolate~$B_2(W)$ between~$B_1(W)\le C_s w_1$ and~$B_4(W)\le C_s E_3(W)$ with powers~$2/3,1/3$. Since~$\|U_1\|_{L^2_t}+\|M_4\|_{L^2_t}\le C_s k$ by~\eqref{eq:truepositive} and~\eqref{eq:attack-core}, the pointwise bounds following~\eqref{eq:ageactual} give
\begin{align*}
 \|G_0(e_I)\|_{L^2(I_A)}+\|d_h\|_{L^2(I_A;E_3)}
 &\le C_s\|N_e\|_{L^2(I_A)}\le C_s' k A^{-p/3},\\
 \|H_1\|_{L^1(I_A;E_3)}&\le C_s k^2 A^{-p/3}.
\end{align*}
In particular~$\|H_1\|_{L^1_t E_3}\le C_s k^2$ and a weight~$(1+t)^{z/2}$ is allowed here for~$z<2p/3$.

Apply the variation formula following~\eqref{eq:ageactual} on~$I_A$. For inputs on~$I_A,I_{A/2}$ when present, Step~3 of Proposition~\ref{prop:fixedtransfer} bounds the output in~$L^2(I_A;E_3)$ by the local~$L^1$ norm of~$H_1$ and~$L^2$ norm of~$F=H_2+K_s d_h$. For earlier~$I_B$ the delay is at least~$A/2$, so~$\|\mathcal K(t-v)\|\le C_s/A$. The initial value and the contribution of~$H_1$ from these earlier intervals are together bounded by~$C_s(k+k^2)A^{-1/2}$. The corresponding contribution of~$F$ is at most
\begin{equation*}
 C_s A^{-1/2}\sum_{B\le A/4}\sqrt B\,\|F\|_{L^2(I_B;E_3)}
 \le C_{s,z} A^{-z/2}\|F\|_{\mathcal Z_z}
\end{equation*}
since~$z<1$. Here the initial term at~$A=1$ uses boundedness of the kernel. As~$K_s$ is bounded on~$E_3$, multiplication by~$A^{z/2}$ and then supremum over~$A$ prove~\eqref{eq:ageduhamel}, including~$z=2p/3$.\endgroup{}

\paragraph{A bound for the gradient of the response.}
A term in~$H_2$ contains the ordinary gradient of~$X$. For every
\begin{equation*}
 c_{\rm ang}<z\le\min\{1-1/(2m),3p/4\}
\end{equation*}
there is a nonnegative function~$l_X$ such that
\begin{equation}\label{eq:lipXweighted}
 \|DX\|_\infty\le C_s E_3(X)+l_X(t)\,,\qquad
 \|l_X\|_{L^2(I_A)}\le C_{s,z} k A^{-z/2}\,.
\end{equation}
The range is nonempty since~$3p/4-c_{\rm ang}=(7-m)/(4m)>0$.

\begingroup\RevisionInk{}On the annulus put~$g=\zeta[(DX^p)\circ\chi]$ with~$X^p=X\circ\chi^{-1}$ and a radial cutoff~$\zeta$ equal to zero near the center and one outside a small ball. Put~$W_0=\|g\|_2$, $D_1=\|\partial_dg\|_2$, $H_3=\|g\|_{L^2_dH^3_\omega}$. At dyadic size~$n$, depth trace and spherical Bernstein give~$\|g_n\|_\infty\le C n(t_n+\sqrt{D_1t_n})$ with~$t_n=\min(W_0,n^{-3}H_3)$. Summing the two geometric series on either side of~$(H_3/W_0)^{1/3}$ for~$W_0>0$ gives
\begin{equation*}
 \|g\|_\infty\le C H_3^{1/3}(W_0^{2/3}+D_1^{1/2}W_0^{1/6})
 \le\epsilon H_3+C_\epsilon(W_0+W_0^{1/4}D_1^{3/4}).
\end{equation*}
In~$g=\zeta DX F^{-1}$ split off~$F_s^{-1}$. Angular multiplication gives~$H_3\le C_s E_3(X)+C_s k\|g\|_\infty$, allowing absorption for small~$k$.

For the traction problem of Lemma~\ref{attack:fullinverse} use coercivity and the order-zero estimate in~\eqref{eq:att-subtop} to get~$\|W_0\|_{L^2(I_A)}\le C_s k A^{-p/2}$. By~\eqref{loc:physical-lame} and~\eqref{eq:att-critical}, we have
\begin{equation*}
 \|D_1\|_{L^2(I_A)}\le C_s\|\,\|f\|_2+\|X\|_{H^1}\|_{L^2(I_A)}
 \le C_s' k A^{-c_{\rm ang}/2}
\end{equation*}
since differentiating the composed gradient introduces one bounded factor~$F$. Thus the squared time norm of~$W_0^{1/4}D_1^{3/4}$ decays with exponent~$p/4+3c_{\rm ang}/4=1-1/(2m)$ by H\"older's inequality.\endgroup{}

\begingroup\RevisionInk{}At the center take three nested material balls interior to~$K_F$ with physical images~$O_0\Subset O_1\Subset O_2$, the smallest covering~$\{\zeta\ne1\}$ with a positive margin in material coordinates. As in~\eqref{eq:attack-core}, uniform~$H^3$ coordinate bounds preserve the~$H^2$ product estimates. Thus~\eqref{eq:att-shell} and Theorem~\ref{thm:unweightednew} control~$(f/J)\circ\chi^{-1}$ on~$O_2$ in~$L^2_tL^2$ by~$C_s k A^{-p/2}$ and in~$L^2_tH^2$ by~$C_s k$, with time restricted to~$I_A$. By the formula for the rigid projection, the other load~$\rho(B_\chi X)^p$ is bounded by~$C_s\|X\|_H$ in~$L^2$ and~$C_s(\|X\|_H+\|X^p\|_{H^2(O_1)})$ in~$H^2(O_1)$. Applying interior estimates successively gives
\begin{equation*}
 \|X^p\|_{L^2(I_A;H^2(O_1))}\le C_s k A^{-p/2},\qquad
 \|X^p\|_{L^2(I_A;H^4(O_0))}\le C_s k .
\end{equation*}
For~$v$ localized by a uniformly smooth interior cutoff in~$O_0$, split the Fourier integral at~$M=(\|v\|_{H^4}/\|v\|_{H^2})^{1/2}$ if~$v\ne0$. Cauchy--Schwarz gives
\begin{equation*}
 \|Dv\|_\infty\le C(M^{1/2}\|v\|_{H^2}+M^{-3/2}\|v\|_{H^4})
 \le C'\|v\|_{H^2}^{3/4}\|v\|_{H^4}^{1/4}.
\end{equation*}
Such cutoffs cover the remaining region by uniform separation. By H\"older's inequality in time, the squared norm decays with exponent~$3p/4$. Since~$DX=((DX^p)\circ\chi)F$, combine the regions to get~\eqref{eq:lipXweighted} with~$l_X=(\|DX\|_\infty-C_s E_3(X))_+$ for large fixed~$C_s$.\endgroup{}

The change in the viscous form in~\eqref{eq:full-operator-difference} therefore contributes a multiple of~$k E_3(X)$ and a remainder with exponent greater than~$c_{\rm ang}$. We next treat the change in the conservative force, for which tests with nonzero trace require a separate estimate.

\subsection{Comparison of forces on the reference ball}\label{sec:actualsubcritical}

Write~$\|v\|_{A,V}=\|v\|_{L^2(I_A;V)}$ for a spatial norm~$V$. Put~$c=1-1/m$. In this comparison, we write~$z$ for the corrected displacement~$u=x-a(x)$ of Sect.~\ref{sec:ageweights}. We use~$f=\bar R F^{-\top}DU$, $Y_f=P_mM_s^{-1}f$ and~$\mathscr H_s z=C^*L_s Cz$ as in Proposition~\ref{attack:mobility}. We derive the estimates for the scalar chemical potential and for tests with nonzero boundary trace that we use in Sect.~\ref{sec:upgraderealcov}. Throughout this comparison~$k^2=e+G_T$.

\paragraph{Fixed coordinates and angular projections.}
Both~$f$ and~$\mathscr H_s z$ are equivariant meridional loads, so~\eqref{eq:fixed-force-dual} applies to each. Since~$T_s^{\pm1}$ and their angular derivatives through order three are~$W^{1,\infty}$ multipliers, the product rule on the dual gives~$P_3(T_s^\top l)\asymp P_3(l)$. We first transform the tests and then decompose them in angular frequency. The difference to be estimated in these coordinates is
\begin{equation}\label{eq:fixed-cotangent}
 T_s^\top(f-\mathscr H_s z)=b_s^{-1}(F_s^\top-F^\top)f+c_1R_0D(\Psi_s)_3\,,
 \qquad |c_1|\le C_s k\|f\|_2\,.
\end{equation}
For the first term we can also use~$b_s^{-1}(F_s^\top-F^\top)f=a R_0DU$ with~$a=(F_s^\top-F^\top)F^{-\top}$. Both matrix coefficients have~$\mathcal A^3$ and uniform norms bounded by~$C_s k$.

For dyadic~$n\ge1$ let~$v_n$ range over the unit ball of~$H^1$ in an angular band of size~$n$, including the lowest degrees for~$n=1$. By the spectral decomposition of simultaneous rotations on the round~$H^1$ space,
\begin{equation}\label{eq:angular-dual-array}
 P_3(l)^2\asymp\sum_n n^6\sup_{v_n}|\langle l,v_n\rangle|^2\,.
\end{equation}
Indeed on each band~$\Lambda_0^{3/2}$ is comparable to~$n^3$, and the spectral projections are orthogonal on~$H^1$ and on its dual. Fixed enlargements of the bands have bounded overlap. The suprema may be taken independently at each time. Products of scalar harmonics of degrees~$i,j$ have degrees between~$|i-j|$ and~$i+j$ by harmonic decomposition and orthogonality. Passing from simultaneous to componentwise rotations changes degrees by at most the tensor rank. Hence for a sufficiently small fixed~$\kappa>0$ a band test times any of the finite products below of factors of frequencies~$<\kappa n$ remains in an enlarged band of size~$n$. A bounded number of lowest bands can be included together.

We use the smooth angular projections defined before~\eqref{pul:shload}, with all fixed angular factors included in the coefficient before projection.

\paragraph{The scalar estimate.}
Let~$f_s^\flat=\bar R F_s^{-\top}DU=\mathscr H_s z+c_1\bar R e_z$. We have
\begin{equation}\label{eq:subchemical}
 \|R_0 U\|_{\mathcal A^3}\le C_s\big(E_3(K_s z)+k\|f\|_2+\|R_0 U\|_2\big)\,.
\end{equation}
In fact, \eqref{eq:scalar-positive-words} and~\eqref{eq:fixed-force-dual} give~$\|R_0 U\|_{\mathcal A^3}\le C_s(E_3(K_s z)+|c_1|)$. Using~\eqref{eq:fixed-cotangent} proves~\eqref{eq:subchemical} even without the last term. We also have~$\|R_0U\|_{A,2}\le C_s k A^{-p/2}$ by~\eqref{eq:force-lift} and~\eqref{eq:energy-tail} with~$b=A-1$, and~$\|f\|_{A,2}\le C_s k A^{-c/2}$ by~\eqref{eq:att-critical}.

\paragraph{Low frequencies of the coefficient and zero boundary trace.}
Use a smooth radial partition into the interior ball and the collar with fixed overlap. In the interior use~$b_s^{-1}(F_s^\top-F^\top)f$. Its coefficient is bounded by~$C_s k$ in~$H^2$ there. Its low projection multiplies~$H^1$ tests with norm~$C_s k$, by the~$L^\infty$ and~$W^{1,3}$ bounds. The transformed test stays in an enlarged band. Hence~\eqref{eq:angular-dual-array} and~\eqref{eq:fixed-force-dual} give a joint bound~$C_s k E_3(Y_f)$ at each time.

On the collar split~$v_n$ into a field~$v_n^0$ with zero trace and the cutoff Poisson extension of its trace, given below. Both have bounded~$H^1$ norm. For the zero trace term use~$a R_0 DU$ from~\eqref{eq:fixed-cotangent}, including the partition cutoff in~$a$. Write~$w_n=a_{<\kappa n}^\top v_n^0$. Integration by parts gives
\begin{equation*}
 \int_B R_0 DU\cdot w_n\,da
 =-\int_B R_0 U\big(\operatorname{div}w_n+(D\log R_0)\cdot w_n\big)\,da\,.
\end{equation*}
The outer trace of~$v_n^0$ is zero and the cutoff vanishes at the inner edge. In fact
\begin{equation*}
 \|v_n^0(d)\|_{2,\omega}\le C\sqrt d\,,\qquad
 \|d^{-1}v_n^0\|_2\le C\|\partial_d v_n^0\|_2
\end{equation*}
by the fundamental theorem of calculus and Hardy's inequality. Thus the term containing~$D\log R_0=O(1/d)$ has test norm at most~$C_s k$. The depth derivative of the coefficient contributes at most
\begin{equation*}
 C\|\sqrt d\,\partial_d a_{<\kappa n}\|_{L^2_d L^\infty_\omega}\le C_s k
\end{equation*}
by~\eqref{loc:stronggeometry} and~\eqref{loc:mixed-column}. The angular derivative contributes at most~$C_s kn\|v_n^0\|_2\le C_s k$, and the derivative on the test gives the same bound. These estimates justify the identity by approximation with zero-trace tests. Each resulting scalar test is supported in an enlarged angular band. Summation by bounded overlap gives~$C_s k\|R_0 U\|_{\mathcal A^3}$ at each time.

\paragraph{Tests with nonzero trace.}
By~\eqref{eq:unit-band-trace} the boundary trace of a unit band test has~$L^2_\omega$ norm at most~$C n^{-1/2}$. For data~$l$ in that band with~$\|l\|_2\le1$, write~$E_n l=\zeta(d)e^{-d(1-\Delta_\Sigma)^{1/2}}l$ componentwise, where~$\zeta=1$ near zero and its support lies where the collar partition function equals one. The bounds are uniform for every measurable choice of~$l(t)$ with~$\|l(t)\|_2\le1$. We have
\begin{equation*}
 \|E_n l(d)\|_{2,\omega}+n^{-1}\|D E_n l(d)\|_{2,\omega}
 \le C e^{-c_Pnd}\,,\qquad \|E_n l\|_{H^1}\le C\sqrt n\,.
\end{equation*}
The componentwise Poisson operator commutes with simultaneous rotations. Thus~$v=n^{-1/2}E_n l$ is a test in the given band with uniformly bounded~$H^1$ norm. In~\eqref{eq:angular-dual-array} the factor~$n^3$ on~$v$ gives~$n^{5/2}$ on~$E_n l$.

Let~$n_a=a/|a|$, $n_F=(\operatorname{cof}F)n_a$, $n_{F,s}=(\operatorname{cof}F_s)n_a$, $j=|n_F|$, and~$N=n_F/j$. Here~$P_d=\partial_d P=R_0(b_s/J)U_d$ by the definition of~$q$. Write~$\Pi_a=\mathrm{Id}-n_a\otimes n_a$. The Piola comparison in~\eqref{eq:fixed-cotangent}, apart from the axial term, is
\begin{align*}
 T_s^\top f-R_0 DU&=-C_P P_d+R_0(F_s^\top F^{-\top}-\mathrm{Id})\Pi_a DU\,,\\
 C_P&=b_s^{-1}\big(F_s^\top(n_F-n_{F,s})-(J-J_s)n_a\big)\,.
\end{align*}
We separate the terms that require angular integration by parts from those estimated directly against~$f$. Write
\begin{align*}
 G&=R_0\Pi_a DU=r^{-1}\nabla_\Sigma(R_0 U)=b_s^{-1}\Pi_a F^\top f\,,\\
 B_F&=F_s^\top F^{-\top}-\mathrm{Id}\,,\qquad
 m_F=n_F/j^2\,,\qquad b_F=b_s F^{-1}m_F\,.
\end{align*}
Since~$m_F\cdot n_F=1$, the normal component of the force gives
\begin{equation}\label{eq:trace-normal-split}
 P_d=-m_F\cdot f+b_F\cdot G\,.
\end{equation}
Write~$<$ for the smooth angular cutoff at~$\kappa n$ and~$>$ for its complement. We first estimate~$(B_F)_<G-(C_*)_<P_d$ for any vector coefficient~$C_*$ satisfying
\begin{equation}\label{eq:trace-reg-input}
 \|C_*\|_\infty+\|\partial_d C_*\|_{L^2_dL^\infty_\omega}\le C_s k\,.
\end{equation}
Apply~\eqref{eq:trace-normal-split} after projecting~$C_*$. We obtain
\begin{align}
 (B_F)_<G-(C_*)_<P_d&=L_n+H_n\,,\notag\\
 L_n&=\big((B_F)_<-(C_*)_<\otimes(b_F)_<\big)G
                       +(C_*)_<\big((m_F)_<\cdot f\big)\,,\notag\\
 H_n&=(C_*)_<\big((m_F)_>\cdot f-(b_F)_>\cdot G\big)\,.\label{eq:trace-two-cutoffs}
\end{align}
Here~$G$ retains the full tangential derivative. Put~$A_n=(B_F)_<-(C_*)_<\otimes(b_F)_<$ and~$w_n=(m_F)_<((C_*)_<\cdot v)$. Integration by parts on each sphere gives
\begin{equation*}
 \int_B L_n\cdot v\,da
 =\langle f,w_n\rangle
  -\int_B R_0U\,r^{-1}\operatorname{div}_\Sigma(\Pi_a A_n^\top v)\,da\,.
\end{equation*}
The tests vanish at the inner edge of the collar by the cutoff in~$E_n$. Since~$m_F$ depends only on the tangential columns of~$F$, its depth derivative is bounded in~$L^2_dL^\infty_\omega$ by~\eqref{loc:mixed-column}. The low cutoffs preserve this bound and~\eqref{eq:trace-reg-input}. The angular derivatives of the low coefficients contribute at most a factor~$C n$. Consequently
\begin{align*}
 \|w_n\|_{H^1}+\|r^{-1}\operatorname{div}_\Sigma(\Pi_a A_n^\top v)\|_2
 &\le C_s k\big(n\|v\|_2+\|Dv\|_2+\sup_d\|v(d)\|_{2,\omega}\big)\\
 &\le C_s'k\,.
\end{align*}
Both tests remain in a fixed enlargement of band~$n$ by the choice of~$\kappa$. Bounded overlap,~\eqref{eq:angular-dual-array}, and~\eqref{eq:fixed-force-dual} now give at each time
\begin{equation}\label{eq:trace-low-bound}
 \left(\sum_n n^6\sup_l\left|\int_B L_n\cdot v\,da\right|^2\right)^{1/2}
 \le C_s k\big(E_3(Y_f)+\|R_0 U\|_{\mathcal A^3}\big)\,.
\end{equation}

\paragraph{A Poisson test on one layer.}
Let~$a$ be supported in angular frequencies below a sufficiently small multiple of~$n$, and let~$\Theta_h$ be a smooth radial cutoff supported on~$d\asymp h$ with~$|\Theta_h|+h|\Theta_h'|\le C$. Include its support in a fixed enlargement of~$W_h$. On this enlargement write
\begin{equation*}
 M_h(a)=\|a\|_\infty+\sqrt h\,\|\partial_d a\|_{L^2_dL^\infty_\omega}\,,\qquad
 b_h=r^2 R_0\Theta_h\,a\cdot E_n l\,.
\end{equation*}
Here~$Q=(H_s/d)D_J$ as in~\eqref{eq:material-U-split}. At fixed time,
\begin{equation*}
 \int b_h U_d\,dd
 =-\int (\partial_d b_h)U\,dd
 =\int\big(-d(\partial_d b_h)Q+b_h\partial_d u_\Phi\big)\,dd\,.
\end{equation*}
For the last equality use~$U=dQ+u_\Phi+c_*-c(t)$ and integrate only the derivative of~$dQ$ by parts. There are no endpoint terms. Since~$R_0\le C_s h^{m-1}$ and~$|R_0'|\le C_s h^{m-2}$, the bounds on the Poisson extension give
\begin{equation*}
 \|b_h\|_2+\|d\partial_d b_h\|_2
 \le C_s h^{m-1/2}(1+nh)e^{-c_Pnh} M_h(a)\,.
\end{equation*}
The derivative on~$a$ contributes~$h^m\|\partial_d a\|_{L^2_dL^\infty_\omega}$. The two tests stay in an enlarged angular band of size~$n$. The projections of~$Q,\partial_d u_\Phi$ to this band have~$L^2$ norm at most~$C_s k n^{-3}$ by~\eqref{pul:angularnewton} and the bound on~$Q$. Thus
\begin{equation}\label{eq:poisson-layer-test}
 n^{5/2}\sup_l\left|\int b_h U_d\,dd\,d\omega\right|
 \le C_s k n^{-1/2} h^{m-1/2}(1+nh)e^{-c_Pnh}M_h(a)\,.
\end{equation}
The normalization is~$n^3$ times the boundary trace factor~$n^{-1/2}$.

\paragraph{Return to the moving operator.}
We return to the notation~$u=x-a(x)$ and use~$z$ for the decay exponent. For every fixed finite~$T$ the fields~$K_su,Y_f,K_su-Y_f,H_2$ have finite~$\mathcal Z_\sigma$ norms for~$0\le\sigma\le1$. Indeed, $u=x-a(x)$ is bounded in~$E_3$ by Lemma~\ref{attack:lift}, and~$K_s$ is bounded there. For~$Y_f,Z$ and~$Da(x)[Z]$ use~\eqref{eq:fixed-force-dual}, Lemma~\ref{attack:fullinverse} and the unweighted estimates of Theorem~\ref{thm:unweightednew}. Only finitely many intervals~$I_A$ are involved.

To obtain uniform estimates we keep the small coefficient~$g_x$ in the comparison between the two operators. Since~$M_s X=f+(M_s-M_\chi)X$, \eqref{eq:reference-inverse-angular} and~\eqref{eq:full-operator-difference} yield
\begin{equation*}
 E_3(X-M_s^{-1}f)\le C_s g_x\big(E_3(X)+\|DX\|_\infty\big)\,.
\end{equation*}
Here~$\|X\|_\infty\le C(\|X\|_2+\|DX\|_\infty)$. Take~$z_X=1-1/(2m)<3p/4$ for~$l_X$ in~\eqref{eq:lipXweighted}. By~\eqref{eq:fixed-force-dual} and~\eqref{eq:lipXweighted}, and since~$g_x\le C_s k$, we may absorb the term~$C_s k E_3(X)$ to obtain
\begin{align}
 E_3(X)&\le C_s\big(E_3(Y_f)+g_x l_X\big)\,,\label{eq:return-X}\\
 E_3(Y_f-Z)+E_3(Da(x)[Z])
 &\le C_s g_x\big(E_3(Y_f)+l_X\big)\,.\label{eq:return-Z}
\end{align}
For the second line use boundedness of the meridional projection and~$E_3(Da(x)[Z])\le C_s G_0(x)G_0(Z)$ from Lemma~\ref{attack:lift}. Splitting the stress coefficient into its reference value and its difference, angular multiplication and~\eqref{eq:lipXweighted} give
\begin{equation}\label{eq:stress-return}
 \|\mathsf S\|_{\mathcal A^3}\le C_s\big(E_3(Z)+g_x\|DZ\|_\infty\big)
 \le C_s'\big(E_3(X)+g_x l_X\big)\,.
\end{equation}

\subsection{Spatial derivatives of the inertial correction}\label{sec:kinetic-hessian}

On the equivariant space write~$H=L^2_{\rm ax}(B,dm;\mathbb R^3)$, $V=H^1_{\rm ax}(B;\mathbb R^3)$ and let~$j_H:H\to V'$ be the mass embedding. Recall~$J_1^2=\|W\|_V^2+\|G_\chi\|_{V'}^2$. In this subsection~$A$ denotes the symmetric augmented operator in Proposition~\ref{loc:accel}. We denote the symmetric correction by~$Z_a$ and the correction including the gyroscopic term by~$Y$. Thus
\begin{align*}
 X_a&=A^{-1}G_\chi\,,& Z_a&=W+X_a\,,& j_H P_a&=A Z_a\,,\\
 X&=M_\chi^{-1}f\,,& Y&=W+X\,,& Z&=P_m X\,.
\end{align*}
Here~$G_\chi$ is the functional represented by~$f$, and~$v^p=v\circ\chi^{-1}$. Assume first that~$e>0$ so that~$t_0$ and~$E_*$ are defined by~\eqref{eq:decay-scales}. On the physical domains~$\Omega(t)$ we have
\begin{align}
 \sup_{b\le t\le T}\|Y^p(t)\|_{H^2}^2+
 \int_b^T\|Y^p(t)\|_{W^{2,6}}^2\,dt
 &\le C_s E_*(b)\qquad(1\le b\le T)\,,\label{eq:true-inertial-six}\\
 \int_b^T\big(\|D^2Y^p\|_5+\|DY^p\|_\infty\big)\,dt
 &\le C_s\sqrt{e t_0}(1+b/t_0)^{-1/(2m)}\notag\\
 &\le C_s k(1+b)^{-1/(2m)}
                \qquad(0\le b\le T)\,.\label{eq:true-inertial-five}
\end{align}
Near the initial time we use the time-weighted bound
\begin{equation}\label{eq:initial-Y-H2}
 \sup_{0<t\le\min(1,T)} t\|Y^p(t)\|_{H^2}^2\le C_s e\,.
\end{equation}
For~$e=0$ all these fields vanish by uniqueness.

\begin{lemma}[The natural traction estimate]\label{lem:traction-fixed-third}
Let~$O_*=\Omega_s$ with its fixed~$C^5$ atlas and~$O=\Xi(O_*)$ with~$\|\Xi-\mathrm{Id}\|_{C^2(\overline O_*)}$ sufficiently small. Write
\begin{equation*}
 S(Dw)=2\mu\operatorname{sym}Dw+\lambda(\operatorname{div}w)\mathrm{Id}\,.
\end{equation*}
For~$q=2,5,6$ let~$f\in L^q(O;\mathbb R^3)$ and~$T\in W^{1,q}(O;\mathbb R^{3\times3})$. If~$w\in H^1(O;\mathbb R^3)$ satisfies, for~$\delta=0$ or~$1$,
\begin{equation*}
 \int_O\big(S(Dw):D\varphi+\delta w\cdot\varphi\big)\,dy
 =\int_O\big(f\cdot\varphi+T:D\varphi\big)\,dy
 \qquad(\varphi\in H^1(O;\mathbb R^3))\,,
\end{equation*}
then~$w\in W^{2,q}(O)$ and
\begin{equation*}
 \|w\|_{W^{2,q}(O)}\le C_{s,q}
   \big(\|f\|_{L^q(O)}+\|T\|_{W^{1,q}(O)}+\|w\|_{H^1(O)}\big)
\end{equation*}
uniformly in~$\Xi$.
\end{lemma}

\begin{proof}
For~$\delta=0$ integration by parts gives the body force~$F=f-\operatorname{div}T$ and traction~$g=Tn$, with~$n$ the outward normal. The boundary datum lies in~$W^{1-1/q,q}$. For the general theory of elliptic boundary systems see Agmon, Douglis, and Nirenberg~\cite{ADN}. We prove the estimate for this tensor and track the dependence on the domain.

\medskip
\noindent\emph{Step 1. The half-space.}
Start with a smooth compactly supported field on the closed half-space~$z\ge0$, writing~$y'$ for the tangential variables. Extend~$F$ by zero and solve in the whole space for~$w_F$. The symbol of~$-\operatorname{div} S(D\,\cdot\,)$ is
\begin{equation*}
 \mu|\xi|^2\mathrm{Id}+(\lambda+\mu)\xi\otimes\xi\,.
\end{equation*}
It is positive for~$\xi\ne0$. The multiplier for each second derivative of the inverse is homogeneous of degree zero and smooth on the unit sphere, so~$\|D^2w_F\|_q\le C_q\|F\|_q$ by the Fourier multiplier theorem. The traction of~$w_F$ has homogeneous~$W^{1-1/q,q}$ seminorm at most~$C_q\|F\|_q$ by the trace inequality applied to~$Dw_F$. To verify the homogeneous estimate, bound a tangential increment of length~$r$ at zero by two normal integrals from zero to~$r$ and a tangential increment at height~$r$. With~$a(z)=\|D^2w_F(\cdot,z)\|_q$ the resulting seminorm to the power~$q$ is at most
\begin{equation*}
 C_q\int_0^\infty r^{-q}\left[\left(\int_0^r a(z)\,dz\right)^q+r^q a(r)^q\right]dr
 \le C_q'\|D^2 w_F\|_q^q
\end{equation*}
by Hardy's inequality.

Choose~$w_F$ by the inverse symbol. Since the extended force belongs to~$L^1\cap L^2$, Plancherel gives
\begin{equation*}
 \|Dw_F\|_2^2\le C\left(\|F\|_1^2\int_{|\xi|<1}|\xi|^{-2}\,d\xi+\|F\|_2^2\right)<\infty\,.
\end{equation*}
Thus on each nonzero tangential frequency annulus the projection of~$w-w_F$ lies in~$L^2$. This excludes the exponentially growing solutions, including those with a linear factor in~$z$. For the remaining homogeneous equation take a tangential Fourier frequency~$\xi'=\rho\tau$ with~$\rho>0$, $|\tau|=1$, and set~$d_\tau=(i\tau,-1)$. The divergence is harmonic, so each component satisfies the biharmonic equation. A decaying mode with boundary displacement~$a$ is therefore
\begin{equation*}
 e^{-\rho z}(a+\rho z b)\,,\qquad
 b=\frac{\lambda+\mu}{\lambda+3\mu}\,d_\tau(d_\tau\cdot a)\,.
\end{equation*}
Indeed the bilinear dot product in the Fourier expression gives~$d_\tau\cdot b=0$ by harmonicity of the divergence. Substitution gives~$2\mu b=(\lambda+\mu)d_\tau(d_\tau\cdot a+b_3)$, yielding the formula since~$(d_\tau)_3=-1$. The traction at zero with normal~$-e_3$ is~$\rho M(\tau)a$. In the transverse direction~$M$ acts by~$\mu$. On the plane spanned by~$(\tau,0)$ and~$e_3$, substitution into~$-S(Dw)e_3$ gives
\begin{equation*}
 M|_{\operatorname{span}\{(\tau,0),e_3\}}
 =\frac{2\mu}{\lambda+3\mu}
 \begin{pmatrix}\lambda+2\mu&-i\mu\\ i\mu&\lambda+2\mu\end{pmatrix}\,.
\end{equation*}
The two eigenvalues are~$2\mu$ and~$2\mu(\lambda+\mu)/(\lambda+3\mu)$. Both are positive by~$\lambda+2\mu/3>0$. Thus~$M^{-1}$ is smooth and bounded on the unit circle.

Let~$g_j$ be a smooth dyadic band of the remaining traction at~$|\xi'|\asymp2^j$. The formula with~$a=\rho^{-1}M(\tau)^{-1}\widehat g_j$ bounds the~$L^q_{y'}$ norm of second derivatives at height~$z$ by~$C 2^j e^{-c2^j z}\|g_j\|_q$. In fact on the rescaled fixed annulus the symbol and its first four derivatives are bounded by this multiplier factor, after decreasing~$c$ to absorb polynomials in~$2^j z$. Integration by parts in frequency bounds the~$L^1$ norm of the convolution kernel. On~$2^{-l-1}<z\le2^{-l}$ the~$L^q$ norm of the sum is at most
\begin{equation*}
 C\sum_{j\in\mathbb Z}2^{(j-l)/q} e^{-c'2^{j-l}}\,
                        2^{j(1-1/q)}\|g_j\|_q\,.
\end{equation*}
The first two factors are summable in~$j-l$. For the Schwartz kernel~$K$ of a smooth annular Fourier cutoff we have~$\int K=0$, and its dilates~$K_j(y')=2^{2j}K(2^j y')$ satisfy
\begin{equation*}
 \sum_j 2^{j(q-1)}|K_j(y')|\le C_q |y'|^{-q-1}
\end{equation*}
by rapid decay. Writing the convolution with an increment of the traction and applying H\"older's inequality now bounds~$\sum_j 2^{j(q-1)}\|g_j\|_q^q$ by its homogeneous trace seminorm to the power~$q$. Discrete Young's inequality proves the desired second derivative bound. The calculation applies first away from zero tangential frequency. The estimates give convergence of the second derivatives in~$L^q$ as the frequency range increases. A difference supported at zero tangential frequency would be a polynomial in~$y'$ and must vanish in~$L^q$. This proves the half-space estimate. Interior patches require only the whole-space multiplier.

\medskip
\noindent\emph{Step 2. Localization and weak solutions on the fixed domain.}
Rotate and flatten the boundary of~$O_*$ with identity differential at the center of each chart. On sufficiently small patches the differences in the principal coefficients in the body and boundary operators are at most~$\epsilon$ in supremum norm. For the boundary term~$B\operatorname{Tr}Dw$ the difference quotient formula gives
\begin{equation*}
 \|B\operatorname{Tr}Dw\|_{W^{1-1/q,q}}
 \le C\epsilon\|w\|_{W^{2,q}}+C_\epsilon\|\operatorname{Tr}Dw\|_q\,,
\end{equation*}
since~$B$ is Lipschitz. The last trace is bounded by~$\eta\|w\|_{W^{2,q}}+C_\eta\|w\|_{W^{1,q}}$ for every~$\eta>0$ by interpolation. In the body the first derivative terms are bounded by~$C_\epsilon\|w\|_{W^{1,q}}$, as are the terms from the cutoffs including their boundary traces. First choose~$\epsilon$ small in the local estimate and then~$\eta$ small enough for absorption. Sum over a finite partition of unity and interpolate~$W^{1,q}$ between~$L^q$ and~$W^{2,q}$. The remaining~$L^q$ norm is bounded by~$C\|w\|_{H^1}$ for~$2\le q\le6$. The shift~$\delta w$ has the same bound.

For the shifted problem Korn's inequality gives coercivity on~$H^1$. Approximate~$f,T$ by smooth data in the indicated norms. By~\eqref{loc:natural-H2} transported through~$\Psi_s$, the corresponding weak solutions lie in~$H^2(O_*)$. To reach~$H^3$, apply the tangential difference quotient argument of that estimate to one tangential derivative in a flattened chart. In the weak equation with principal tensor~$C$, differentiation adds the tensor source~$-(\partial_{\rm tan}C)Dw\in H^1$. The differentiated smooth data and cutoff terms give a body force in~$L^2$ and a tensor in~$H^1$. This controls~$D\partial_{\rm tan}^2 w$ with the natural traction. In the interior equation differentiate first tangentially to recover~$\partial_{\rm tan}\partial_{zz} w$ and then normally to recover~$\partial_{zzz} w$. The normal matrix is invertible as in~\eqref{loc:natural-H2}. Interior patches use differences in all directions.

In particular the approximants lie in~$W^{2,6}$ by~$H^1\hookrightarrow L^6$ applied to their second derivatives. The a priori estimate, extended to~$W^{2,q}$ fields by density, applies to differences. The energy estimate and convergence of the data give a~$W^{2,q}$ limit, identified with the weak solution by uniqueness. For~$\delta=0$ put the given~$w\in L^q$ on the right of the shifted equation.

\medskip
\noindent\emph{Step 3. Uniformity under changes of domain.}
\begingroup\RevisionInk{}Pull the shifted weak problem back by~$\Xi$ as in~\eqref{loc:physical-lame}. For~$v=w\circ\Xi$, $J_\Xi=\det D\Xi$, the stress and mass errors are
\begin{equation*}
 A_1 Dv=J_\Xi S(Dv(D\Xi)^{-1})(D\Xi)^{-\top}-S(Dv),\qquad a_0v=(J_\Xi-1)v .
\end{equation*}
The data norms change by bounded factors. By Step~2 and coercivity the shifted solution operator applied to these errors, including the traction of~$A_1 Dv$, has norm on~$W^{2,q}(O_*)$ at most $C_{s,q}(\|A_1\|_{W^{1,\infty}}+\|a_0\|_\infty)\le C'_{s,q}\|\Xi-\mathrm{Id}\|_{C^2}<1/2$. Use the Neumann series and weak uniqueness. For~$\delta=0$ apply the same shift as on~$O_*$.\endgroup{}
\end{proof}

\paragraph{The mass acceleration at positive times.}
In the notation of~\eqref{eq:corrected-mass}, let~$b_a=(X_a)_t-2\varpi LW-\varpi^\prime L\chi-\Omega_\chi LW$. By~\eqref{eq:attack-body} and the calculation preceding~\eqref{eq:attack-pivot},
\begin{align*}
 j_H P_a&=A Z_a\,,\qquad j_H(Z_a)_t+A Z_a=j_H b_a\,,\\
 (j_H P_a)_t+A P_a&=A'Z_a+A b_a\,,\qquad
 \|A'Z_a+A b_a\|_{V'}\le C_s\ell J_1\,,\quad \ell=1+\|DW\|_\infty\,.
\end{align*}
In~\eqref{eq:load-evolution} of Sect.~\ref{round:energy}, the fields~$Z$ and~$f$ are the present~$Z_a$ and~$b_a$, respectively. This gives the last equation. The time averages there give~$P_a\in C([b,T];H)\cap L^2(b,T;V)$ for every~$0<b<T$. Thus~$j_H P_a=A Z_a$ holds in~$V'$ at every positive time by continuity.

By~\eqref{loc:kinetictail} and~\eqref{eq:rolling-product},
\begin{equation}\label{eq:mass-acc-tail}
 \int_b^T\big(\|P_a\|_H^2+\ell^2 J_1^2\big)\,dt\le C_s E_*(b)\qquad(0\le b\le T)\,.
\end{equation}
For~$1\le b\le T$ apply~\eqref{eq:load-window} on~$[b-1/2,T]$ with~$\delta=1/2$. Since~$E_*(b-1/2)\le 2^p E_*(b)$, we obtain
\begin{equation}\label{eq:mass-acc-positive}
 \sup_{b\le t\le T}\|P_a(t)\|_H^2+\int_b^T\|P_a\|_V^2\,dt\le C_s E_*(b)\,.
\end{equation}

For~$t_*=\min(1,T)>0$, take~$[r,u]=[0,t_*]$ and~$\delta=t_*$ in~\eqref{eq:load-window}. The weight is now~$\psi(v)=v$ throughout the interval. By~\eqref{eq:mass-acc-tail},
\begin{equation}\label{eq:mass-acc-initial}
 \sup_{0<t\le t_*}t\|P_a(t)\|_H^2+
 \int_0^{t_*}t\|P_a\|_V^2\,dt\le C_s e\,.
\end{equation}
This argument requires only the given initial velocity.

\paragraph{The physical elliptic equations.}
Recall~$M_\chi=a_\chi+j_H B_\chi$ with~$B_\chi=\Pi_{\rm rig,\chi}+2\varpi Q_\chi L Q_\chi$. The symmetric and gyroscopic problems have the same force~$G_\chi$. By the two moment identities for~$X_a$ and~\eqref{eq:corrected-load}, we have~$a_\chi X_a=G_\chi$ and~$a_\chi Z_a=j_H P_a$. Subtract the equation for~$X_a$ from~$M_\chi X=G_\chi$ and use~$Y=Z_a+(X-X_a)$ to obtain
\begin{equation*}
 a_\chi(X-X_a)=-j_H B_\chi X\,,\qquad
 a_\chi Y=j_H(P_a-B_\chi X)\,.
\end{equation*}
Axial averaging gives both identities for arbitrary tests. After the change of variables the tractions vanish and the body forces are~$-\rho(B_\chi X)^p$ and~$\rho(P_a-B_\chi X)^p$, respectively. Coercivity of~$A$ and~$M_\chi$ gives~$\|X\|_V+\|X_a\|_V+\|Y\|_V\le C_s J_1$. The projections in~$B_\chi$ are uniformly bounded on~$V$ since the rigid profiles have bounded~$V$ norms and their mass Gram matrix has a uniformly bounded inverse. By Sobolev embedding and~$\chi_\#dm=\rho\,dy$,
\begin{equation*}
 \|\rho(B_\chi X)^p\|_6\le C_s J_1\,,\qquad
 \|\rho P_a^p\|_2^2\le\|\rho\|_\infty\|P_a\|_H^2\,,\qquad
 \|\rho P_a^p\|_6\le C_s\|P_a\|_V\,.
\end{equation*}
To apply Lemma~\ref{lem:traction-fixed-third}, extend the~$H^{7/2}$ boundary displacement along the fixed normals of~$\Gamma_s$ and use a cutoff as in~\eqref{loc:physical-lame}. Its~$C^2$ norm is bounded by~$C_s k$ by Lemma~\ref{round:boundarytrace}. Only this extension of the trace is used for the change of domain.

Apply Lemma~\ref{lem:traction-fixed-third} with~$\delta=0$ and zero tensor source. We take~$q=6$ for the difference and~$q=2,6$ for~$Y$. This gives
\begin{align*}
 \|(X-X_a)^p\|_{W^{2,6}}&\le C_s J_1\,,\\
 \|Y^p\|_{H^2}&\le C_s(J_1+\|P_a\|_H)\,,\qquad
 \|Y^p\|_{W^{2,6}}\le C_s(J_1+\|P_a\|_V)\,.
\end{align*}
The estimate for the difference holds at every time. The~$H^2$ bound for~$Y^p$ holds at every positive time by continuity of~$P_a$ in~$H$, and the~$W^{2,6}$ bound holds at almost every time since it requires~$P_a\in V$. Inserting~\eqref{eq:mass-acc-positive}, \eqref{eq:mass-acc-initial}, and the pointwise and integrated bounds for~$J_1^2$ proves~\eqref{eq:true-inertial-six} and~\eqref{eq:initial-Y-H2}.

\paragraph{Integrability in time.}
Let~$3<q<6$ and choose~$\theta$ by~$1/q=(1-\theta)/2+\theta/6$. Interpolate each derivative through order two in~$L^q$ and use H\"older's inequality with the time weight to obtain
\begin{align*}
 \int_0^{t_*}\|Y^p\|_{W^{2,q}}\,dt
 &\le C_s\left(\int_0^{t_*}\|Y^p\|_{H^2}^2\,dt\right)^{(1-\theta)/2}
      \left(\int_0^{t_*}t\|Y^p\|_{W^{2,6}}^2\,dt\right)^{\theta/2}
      \left(\int_0^1t^{-\theta}\,dt\right)^{1/2}\\
 &\le C_{s,q}\sqrt e\,.
\end{align*}
The last bound uses~\eqref{eq:mass-acc-tail} and~\eqref{eq:mass-acc-initial}. For~$q=5$ we have~$\theta=9/10$. On~$1\le v\le T$ the volumes of the physical domains are uniformly bounded, so~\eqref{eq:true-inertial-six} gives~$\int_v^T\|Y^p\|_{W^{2,q}}^2\,dt\le C_s E_*(v)$. By~\eqref{eq:tail-powers} with~$r=1/2$,
\begin{equation*}
 \int_b^T\|Y^p\|_{W^{2,q}}\,dt
 \le C_{s,q} k(t_0+b)^{-1/(2m)}\qquad(1\le b\le T)\,.
\end{equation*}
For~$b<1$ the initial bound suffices up to~$t_*=\min(1,T)$, since~$\sqrt e\le C k(t_0+b)^{-1/(2m)}$ by~\eqref{eq:tail-scale} and~$t_0\ge1$. If~$T>1$ add the estimate starting at~$1$. Now use~\eqref{eq:tail-scale} and the uniform embedding~$W^{2,5}\hookrightarrow W^{1,\infty}$ to obtain~\eqref{eq:true-inertial-five}.

\subsection{Pressure and traction throughout the collar}\label{sec:mid-pressure}

Let~$p=1+1/m$, $c=1-1/m$ and~$H_A=A^{-1/m}$. Recall~$W_h=(h/2,h]$ and~$\|v\|_{A,B}=\|v\|_{L^2(I_A;B)}$. In the present notation the quantity defined before~\eqref{eq:att-subtop} satisfies~$\mathcal B_3^2=E_3(X)^2+\|(D_aZ,\mathsf S,\bar R U)\|_{\mathcal A^3}^2$. In the following pressure estimates~$\mathcal N$ denotes a scalar. We set
\begin{equation}\label{eq:angular-unknown}
 B_\sigma=\sup_A A^{\sigma/2}\|\mathcal B_3\|_{L^2(I_A)}
 \quad(0\le\sigma\le1)\,,\qquad
 \mathcal N=k+\sqrt{k B_c}\,.
\end{equation}
By~\eqref{eq:att-subtop} both quantities are finite for fixed~$T$, with bounds that may depend on~$T$. For the pressure~$P=\pi-q$ and the force in a fixed collar~$0<d<D$, we prove
\begin{align}
 \left\|\sup_{0<d<h}\|P(d)\|_{4,\omega}\right\|_{L^2(I_A)}
 &\le C_s\mathcal N A^{-1/2}\min\{1,(h/H_A)^m\}\,,\label{mid:ray}\\
 \|f\|_{A,L^2_d L^4_\omega(W_h)}
 &\le C_s\min\{k\sqrt A\,h^{m-1/2},\mathcal N A^{-1/2}h^{-1/2}\}
                              \label{mid:force}
\end{align}
for~$0<h\le D$. All depth suprema may be taken as essential suprema. The coefficients to be absorbed depend only on~$D$, $k$ and the fixed star. Write
\begin{align*}
 n&=a/|a|\,,\qquad r=R_*-d\,,\qquad \Pi=\mathrm{Id}-n\otimes n\,,\\
 u&=(\operatorname{cof}F)n\,,\quad j_0=|u|\,,\quad N=u/j_0\,,\quad
 b_0=u/j_0^2\,,\quad \Pi_\chi=\mathrm{Id}-N\otimes N\,.
\end{align*}
Thus~$n$ points outwards and~$d$ increases inwards.

\paragraph{The inertial correction on a dyadic interval.}
Take~$Y=W+X$, $Z=P_mX$, $V=P_mW$ and~$j_w=\|W\|_{H^1}+\|G_\chi\|_{(H^1)'}$. Axial averaging identifies the dual norm here with the equivariant one. By~\eqref{eq:H1-velocity} and~\eqref{eq:energy-tail},
\begin{equation*}
 \sup_{I_A}j_w+\|j_w\|_{L^2(I_A)}\le C_s k A^{-p/2}\,.
\end{equation*}
The estimates of Sect.~\ref{sec:kinetic-hessian} give
\begin{equation}\label{mid:hess}
 \|Y^p\|_{A,H^2}+ A^{-1/2}\int_{I_A}\|D^2 Y^p\|_4\,dt\le C_s k A^{-p/2}\,.
\end{equation}
\begingroup\RevisionInk{}For~$A\ge2$ apply~\eqref{eq:true-inertial-six} at~$b=A-1$ with~$L^6\hookrightarrow L^4$ and Cauchy--Schwarz in time. For~$A=1$ use~\eqref{eq:mass-acc-tail} and the elliptic estimate for the first term, then the time interpolation of Sect.~\ref{sec:kinetic-hessian} at~$q=4$ for the second ($\theta=3/4$, $\int_0^1 t^{-3/4}\,dt=4$). Meridian reflection preserves the domain, so~\eqref{mid:hess} also holds for~$(P_mY)^p$.\endgroup{}

\paragraph{Recovery of the velocity gradient from the traction.}
Set~$S=C_\chi DZ$, $Q=Sn$ and~$\ell=\bar R P_m(B_\chi X)$. Since the viscous form preserves the meridional subspace and~$f$ has no toroidal component, the meridional equation is
\begin{equation*}
 \int_B S:D\varphi\,da=\int_B(f-\ell)\cdot\varphi\,da\,.
\end{equation*}
This holds for all vector tests by axial averaging and reflection. The Gram terms and the gyroscopic matrix give~$\|\ell\|_{L^2_d L^4_\omega}\le C_s j_w$ on the collar by~$H^1\hookrightarrow L^6$ and coercivity. Write~$f_T=\bar R F^{-\top}\Pi DU$. Since~$P_d=\rho_m U_d$,
\begin{equation*}
 f=-uP_d+f_T\,,\qquad
 \operatorname{div}_a S=-Q_d+2Q/r+r^{-1}\operatorname{div}_\Sigma(S\Pi)=\ell-f\,.
\end{equation*}
For the corrected traction~$Q_*=Q+uP$ we therefore obtain
\begin{equation}\label{mid:volterra}
 \begin{aligned}
 (\partial_d-2/r)Q_*&=r^{-1}\operatorname{div}_\Sigma(S\Pi)+f_T-\ell
                        +(u_d-2u/r)P\,,\\
 Q_*(0)&=0\,.
 \end{aligned}
\end{equation}
The radial equation holds in distributions. Since~$S$ has one angular derivative in~$L^2$ and~$f,\ell\in L^2$ at almost every time, $Q\in H^1_d L^2_\omega$ on the collar. Integration against~$r^2\varphi$ identifies its outer trace with zero by the variational equation, as in~\eqref{eq:annular-stress}. We have~$|P(d)|\le C_s k d^m$ by the comparison after~\eqref{coll:physicalode}. Thus~$Q_*(0)=0$. The factor~$2/r$ comes from~$\partial_d r^2=-2r$.

\paragraph{Angular interpolation and the trace of the tangential columns.}
Interpolate between the order-zero estimate of~\eqref{eq:att-subtop} and the definition of~$B_c$. For~$0\le s_1\le3$ the spectral theorem and H\"older's inequality on the same~$I_A$ give
\begin{equation*}
 \|\mathcal B_{s_1}\|_{L^2(I_A)}
 \le C_s k^{1-s_1/3} B_c^{s_1/3} A^{-t(s_1)/2}\,,\qquad
 t(s_1)=p-\frac{2s_1}{3m}\,.
\end{equation*}
At the endpoints take the corresponding norm directly. For~$s_1\le3/2$ the coefficient is at most~$C_s\mathcal N$, by considering~$B_c\le k$ and~$B_c>k$ separately. In particular~$\sigma_1=t(1)=1+1/(3m)$ and~$t(3/2)=1$.

On a fixed collar wider than~$0<d<D$, the matrix~$DZ\Pi=r^{-1}\nabla_\Sigma Z$ satisfies
\begin{equation}\label{eq:traction-columns}
 \partial_d(DZ\Pi)=r^{-2}\nabla_\Sigma Z+r^{-1}\nabla_\Sigma\partial_d Z\,,\qquad
 \|DZ\Pi\|_{H^1}\le C_s E_1(Z)\,.
\end{equation}
Indeed~$\partial_d Z=-DZ n$, so one angular derivative of~$DZ$ controls both terms. The surface derivatives act componentwise in a Cartesian frame. By~\eqref{eq:field-trace} with~$(a,b)=(1,0)$, $H^1$ controls~$L^\infty_d H^{1/2}_\omega$. Restricting the trace to~$d<D$ and using~$H^{1/2}(S^2)\hookrightarrow L^4(S^2)$ yields
\begin{equation}\label{eq:mid-tangent}
 \|DZ\Pi\|_{A,L^\infty_d L^4_\omega}\le C_s\|Z\|_{A,E_1}
 \le C_s\mathcal N A^{-\sigma_1/2}\,,
\end{equation}
since the meridional projection is bounded on~$E_1$. For the differentiated stress use the same sphere embedding at each depth. For~$f_T$ use
\begin{equation*}
 f_T=r^{-1}F^{-\top}\big(\nabla_\Sigma(\bar R U)
                           -(\nabla_\Sigma\log b_s)\bar R U\big)
\end{equation*}
since~$R_0$ is radial. It suffices to estimate the angular derivative of the product~$\bar R U$. Thus
\begin{equation}\label{eq:mid-div}
 \|(r^{-1}\operatorname{div}_\Sigma(S\Pi),f_T)\|_{A,L^2_d L^4_\omega}
 \le C_s\mathcal N A^{-1/2}\,.
\end{equation}

Multiply~\eqref{mid:volterra} by~$r^2$ and integrate in depth. With~$r(y)=R_*-y$ this gives~$Q_*=Q^0+\mathcal V P$, where
\begin{align*}
 Q^0(d)&=\frac1{r(d)^2}\int_0^d r(y)^2
    \big(r^{-1}\operatorname{div}_\Sigma(S\Pi)+f_T-\ell\big)(y)\,dy\,,\\
 (\mathcal V P)(d)&=\frac1{r(d)^2}\int_0^d r(y)^2(u_y-2u/r)(y)P(y)\,dy\,.
\end{align*}
By Cauchy--Schwarz, \eqref{eq:mid-div} and the estimate for~$\ell$,
\begin{align}
 \left\|\sup_{d<h}\|Q^0(d)\|_4\right\|_{L^2(I_A)}
  &\le C_s\mathcal N\sqrt h\,A^{-1/2}\,,\notag\\
 \|(\mathcal V P)(t,d)\|_4
  &\le C_s\int_0^d (1+\|u_y(t,y)\|_\infty)\|P(t,y)\|_4\,dy\,.\label{mid:vp}
\end{align}
Here~$\|u_d\|_{L^2_d L^\infty_\omega}\le C_s$ since~$u$ depends only on the tangent columns of~$F$ and these belong to~$H^1_d H^2_\omega$ by~\eqref{loc:mixed-column}. The same bound holds for the derivatives of~$b_0$ and the inverse of~$F\Pi$ between the two tangent spaces.

\paragraph{The normal pressure block.}
For a material field~$v$ put~$L_v=(D v^p)\circ\chi$. The two tangential columns give~$B=L_Z\Pi_\chi=(DZ\Pi)(F\Pi)^\dagger$, where the inverse is extended by zero in the normal direction. To recover~$a=L_Z N$ write~$L_Z=B+a\otimes N$ and~$Q=j_0\sigma(L_Z)N$. Then
\begin{equation*}
 \mathcal D_N a=Q/j_0-\sigma(B)N\,,\qquad
 \mathcal D_N=\mu\mathrm{Id}+(\lambda+\mu)N\otimes N\,.
\end{equation*}
The eigenvalues are~$\mu,\mu,\nu$. Denote the resulting linear reconstruction by~$\mathcal L(B,Q)$. Since~$u=j_0 N$, we have~$\mathcal L(0,-uP)=-P N\otimes N/\nu$. Substituting~$Q=Q^0+\mathcal V P-uP$ into~$L_V=L_{P_mY}-L_Z$ gives
\begin{equation}\label{eq:mid-recovery}
 \begin{aligned}
 L_V&=P N\otimes N/\nu+E^0+E^1[P]\,,\\
 E^0&=L_{P_mY}-\mathcal L(B,Q^0)\,,\qquad
 E^1[P]=-\mathcal L(0,\mathcal V P)\,.
 \end{aligned}
\end{equation}
The coefficients of~$\mathcal L$ are uniformly bounded. Hence~$\|E^1[P](d)\|_4\le C_s\|(\mathcal V P)(d)\|_4$. For the other term we have
\begin{equation}\label{mid:g}
 \left\|\sup_{d<h}\|E^0(d)\|_4\right\|_{L^2(I_A)}
 \le C_s\mathcal N g_A(h)\,,\qquad
 g_A(h)=A^{-\sigma_1/2}+\sqrt h\,A^{-1/2}\,.
\end{equation}
Indeed~$\|L_{P_mY}\|_{H^1}\le C_s\|Y^p\|_{H^2}$ by reflection and the bi-Lipschitz change of variables. The trace used in~\eqref{eq:mid-tangent} and~\eqref{mid:hess} give~$C_s k A^{-p/2}$ for this term. As~$p>\sigma_1$, it suffices to apply~\eqref{eq:mid-tangent} to~$B$ and~\eqref{mid:vp} to~$Q^0$.

\paragraph{The time equation on each ray.}
Recall~$b=\partial_d\chi$, $g=(\nabla\Phi)\circ\chi$ and~$a=\gamma\pi/(\nu d^m)\asymp1$. With~$E=E^0+E^1[P]$ from~\eqref{eq:mid-recovery}, combine~$G_E+G_V$ in~\eqref{pul:actual-ode} to obtain
\begin{align}
 (\partial_t+a d^m)P
  &=-\gamma\pi\operatorname{tr}E
     +\int_0^d\rho_m\big(g_t\cdot b+g\cdot(E-(\operatorname{tr}E)\mathrm{Id})b\big)\,dy\notag\\
  &\quad-\nu^{-1}\int_0^d\rho_m P(\Pi_\chi g)\cdot(\Pi_\chi b)\,dy\,.\label{mid:evol}
\end{align}
The normal part~$PN\otimes N/\nu$ of~$L_V$ gives both the damping on the left and the last integral on the right. We use
\begin{equation}\label{eq:mid-field-rate}
 \left\|\sup_{0<d<D}\|g_t(d)\|_4\right\|_{L^2(I_A)}\le C_s k A^{-p/2}\,,\qquad
 \|\Pi_\chi g\|_{L^\infty(d<D)}\le C_s(D+k)\,.
\end{equation}
\begingroup\RevisionInk{}For the first bound use~$g_t=(\nabla L)\circ\chi+((D^2\Phi)\circ\chi)V$ from the proof of~\eqref{pul:material-gravity}. By~\eqref{eq:flux-trace-density} the zero extension~$f_V=\mathbf1_{\Omega(t)}\rho V^p$ has~$H^1$ norm at most~$C_s j_w$. The Newton part of~$\nabla L$ has the same bound by the bounded Hessian multiplier in~\eqref{eq:newton-local-term}. After composition with~$\chi$, apply~\eqref{eq:field-trace} with~$(a,b)=(1,0)$ and~$H^{1/2}(S^2)\hookrightarrow L^4(S^2)$ on a fixed collar. Apply this trace also to~$V$, using~$\|D^2\Phi\|_\infty\le C_s$ and~$|\varpi'|\le C_s\|V\|_H$ for the centrifugal variation. This gives~$\|g_t\|_{L^\infty_dL^4_\omega}\le C_s j_w$. Integrate on~$I_A$ and use~\eqref{pul:coefficient} for the second bound.\endgroup{}

\paragraph{A pressure estimate uniform in depth.}
For a field~$v$ let~$[v]_h(t)=\operatorname*{ess\,sup}_{0<d<h}\|v(t,d)\|_{4,\omega}$. Set
\begin{equation*}
 P_*=[P]_D\,,\qquad
 \mathfrak M=\sup_A A^{1/2}\|P_*\|_{L^2(I_A)}\,.
\end{equation*}
The bound~$|P|\le C_s k d^m$ gives finiteness for fixed~$T$. Divide the right side of~\eqref{mid:evol} by~$d^m$ and call the result~$R$. At each time,
\begin{equation*}
 [R]_D\le F_0+C_s(\sqrt D+D+k)P_*\,,\qquad
 F_0=C_s([E^0]_D+[g_t]_D)\,.
\end{equation*}
Indeed~$d^{-m}\int_0^d\rho_m\,dy\le C_s$ and the integrand in the last term contains~$\Pi_\chi g$, of size~$C_s(D+k)$ by~\eqref{eq:mid-field-rate}. For~$E^1$ use~\eqref{mid:vp} and~$\int_0^h\|u_y\|_\infty\,dy\le C_s\sqrt h$ to get
\begin{equation*}
 [E^1[P]]_h\le C_s [\mathcal V P]_h\le C_s'\sqrt h\,[P]_h\qquad(0<h\le D\le1)\,.
\end{equation*}
By~\eqref{mid:g} and~\eqref{eq:mid-field-rate}, $\|F_0\|_{L^2(I_A)}\le C_s\mathcal N A^{-1/2}$.

For~$A\ge2$ start at~$t_1=A/2-1$. On~$I_A$ the initial term is bounded by~$C_s k d^m e^{-c_0 A d^m}\le C_s' k/A$. Extend~$R_A=\mathbf1_{I_{A/2}\cup I_A} [R]_D$ by zero to the real line. The remaining term at depth~$d$ has angular~$L^4$ norm at most the convolution of~$R_A$ with~$v e^{-c_0 v t}\mathbf1_{\{t>0\}}$ for~$v=d^m$ and a fixed~$c_0>0$. The following bound holds simultaneously for all~$v>0$,
\begin{align*}
 \int_0^\infty v e^{-c_0 v s}R_A(t-s)\,ds
 &=\int_0^\infty c_0 v^2 e^{-c_0 v r}\int_0^r R_A(t-s)\,ds\,dr\\
 &\le c_0^{-1} M^-R_A(t)\,,\qquad
 M^-R_A(t)=\sup_{r>0}\frac1r\int_0^r R_A(t-s)\,ds\,.
\end{align*}
Here Tonelli's theorem applies since~$R_A\ge0$. The one-sided maximal function is bounded by twice the centered maximal function. Thus the Hardy--Littlewood maximal inequality on~$L^2(\mathbb R)$ gives
\begin{align*}
 A^{1/2}\|P_*\|_{L^2(I_A)}
 &\le C_s k+C_s A^{1/2}\|R_A\|_{L^2(\mathbb R)}\\
 &\le C_s'\mathcal N+C_s'(\sqrt D+D+k)\mathfrak M\,.
\end{align*}
For~$A=1$ use the pointwise bound on~$P$. All constants are uniform below a fixed collar width. Take the supremum in~$A$, then choose~$D$ and next the smallness threshold for~$k$ so that the coefficient of~$\mathfrak M$ is at most~$1/2$. This gives~$\mathfrak M\le C_s\mathcal N$.

For~$h\le D$ take the smaller of this bound and~$\|[P]_h\|_{L^2(I_A)}\le C_s k\sqrt A\,h^m$ to obtain~\eqref{mid:ray}. Since~$Q=Q^0+\mathcal V P-uP$, \eqref{mid:vp}, \eqref{eq:mid-recovery} and~\eqref{mid:g} give
\begin{equation}\label{mid:stress}
 \|[Q]_h\|_{L^2(I_A)}+\|[L_V]_h\|_{L^2(I_A)}
 \le C_s\mathcal N\big(g_A(h)+ A^{-1/2}\min\{1,(h/H_A)^m\}\big)\,.
\end{equation}
For~$A\ge2$ the same bounds hold on~$I_{A/2}$ with~$A$ replaced by~$A/2$. For later use observe that for~$0\le\eta\le1/2$,
\begin{equation}\label{eq:mid-eta}
 A^{-1/2}\min\{1,(h/H_A)^m\}
 \le A^{-1/2}(h/H_A)^{1/2-\eta}
 =\sqrt h\,A^{-c/2}(h/H_A)^{-\eta}\,.
\end{equation}

\paragraph{The ordinary derivative of the chemical potential.}
Write~$B=\Phi\circ\chi$, $H=h(\rho_m)$ for the enthalpy, $\ell_J=\log J$ and~$\mathcal T_Z=\operatorname{tr}(L_Z\Pi_\chi)$. Since~$b_0\cdot Q=N\cdot\sigma(L_Z)N=\nu\operatorname{tr} L_Z-2\mu\mathcal T_Z$ and~$(\ell_J)_t=\operatorname{tr} L_V$,
\begin{equation*}
 \partial_d\big((\ell_J)_t-P/\nu\big)
 =\partial_d\big[(\operatorname{div}(P_mY)^p)\circ\chi\big]
    -\nu^{-1}\partial_d\big(b_0\cdot Q+P+2\mu\mathcal T_Z\big)\,.
\end{equation*}
Use the equation for~$Q$ preceding~\eqref{mid:volterra}. Its only term containing~$U_d$ is~$-u P_d$. Since~$b_0\cdot u=1$, the derivative of the scalar traction satisfies
\begin{equation}\label{mid:scalarderivative}
 (b_0\cdot Q+P)_d=(b_0)_d\cdot Q+
 b_0\cdot\big(2Q/r+r^{-1}\operatorname{div}_\Sigma(S\Pi)+f_T-\ell\big)\,.
\end{equation}
Only the tangential columns of~$F$ are differentiated in depth in~$(b_0)_d$ and in~$\partial_d(F\Pi)^\dagger$. Both derivatives belong to~$L^2_d L^\infty_\omega$ uniformly in time. Use~\eqref{mid:stress} for~$Q$ and~\eqref{eq:mid-tangent} for~$DZ\Pi$ in their products with these derivatives. By~\eqref{eq:traction-columns} and~$H^{1/2}(S^2)\hookrightarrow L^4(S^2)$,
\begin{equation*}
 \|\partial_d(DZ\Pi)\|_{A,L^2_d L^4_\omega}
 \le C_s\|Z\|_{A,E_{3/2}}\le C_s\mathcal N A^{-1/2}\,.
\end{equation*}
Hence~$\mathcal T_Z=\operatorname{tr}((DZ\Pi)(F\Pi)^\dagger)$, \eqref{eq:mid-div} and~\eqref{mid:scalarderivative} give
\begin{equation}\label{eq:traction-depth-bound}
 \|\partial_d(b_0\cdot Q+P)\|_{A,L^2_d L^4_\omega}
 +\|\partial_d\mathcal T_Z\|_{A,L^2_d L^4_\omega}
 \le C_s\mathcal N A^{-1/2}\,.
\end{equation}

Fix~$0<h\le D$ and put~$w_h=hU_d/H$ on~$W_h$. Since~$U=H+B-c(t)$ and~$H_t=-H(\ell_J)_t/(m-1)$,
\begin{align*}
 (U_d)_t
 &=-\frac{U_d-B_d}{m-1}(\ell_J)_t-\frac H{m-1}\partial_d(\ell_J)_t+B_{dt}\,,\\
 (w_h)_t&=\frac hH\big((U_d)_t+U_d(\ell_J)_t/(m-1)\big)\,.
\end{align*}
The terms with~$U_d(\ell_J)_t$ cancel. Insert~$P_d=\rho_m U_d$ to obtain
\begin{equation}\label{mid:ordinary}
 \left(\partial_t+\frac{H\rho_m}{(m-1)\nu}\right)w_h
 =-\frac{h}{m-1}\partial_d\big((\ell_J)_t-P/\nu\big)
    +\frac hH\big(B_d(\ell_J)_t/(m-1)+B_{dt}\big)\,.
\end{equation}
The damping coefficient is precisely~$\gamma\pi/\nu$ since~$H\rho_m=(m-1)\gamma\pi$. On each positive layer~$H\asymp h$. The differentiations hold first in distributions. The formula for~$\partial_d(\ell_J)_t$ preceding~\eqref{mid:scalarderivative} has locally integrable terms by~\eqref{mid:hess}, \eqref{eq:traction-depth-bound} and~$P_d=\rho_m U_d$. Moreover~$B_{dt}=g\cdot L_V b+g_t\cdot b$ lies in~$L^1_t L^2(W_h\times S^2)$ by~\eqref{mid:stress} and~\eqref{eq:mid-field-rate}. Thus~$U_d$ has an absolutely continuous~$L^2$ representative there. The product rule follows since~$H,H^{-1}$ have bounded values and integrable time derivatives in~$L^\infty$ on every such layer. Continuity of~$U$ in distributions identifies the starting value of~$U_d$ with the derivative of the corresponding trace of~$U$.

For~$A\ge4$ start at~$t_1=A/2-1\ge1$ and put~$J_A=I_{A/2}\cup I_A$. The derivative of the composed divergence involves just one column of~$F$. By reflection, change of variables and~\eqref{eq:true-inertial-six},
\begin{align*}
 \|\partial_d[(\operatorname{div}(P_mY)^p)\circ\chi]\|_{L^2(J_A;L^2_d L^4_\omega)}
 &\le C_s\|Y^p\|_{L^2(J_A;W^{2,6})}\\
 &\le C_s k A^{-p/2}\,.
\end{align*}
Here~$L^6$ controls~$L^2_d L^4_\omega$ on the fixed collar. Let~$R_1=\partial_d((\ell_J)_t-P/\nu)$ and~$R_2=B_d(\ell_J)_t/(m-1)+B_{dt}$. By~\eqref{eq:traction-depth-bound} and the last inequality for~$R_1$, and by~$B_d=g\cdot b$, \eqref{mid:stress} and~\eqref{eq:mid-field-rate} for~$R_2$,
\begin{equation*}
 \|R_1\|_{L^2(J_A;L^2_d L^4_\omega)}
 +\|R_2\|_{L^2(J_A;L^\infty_d L^4_\omega)}
 \le C_s\mathcal N A^{-1/2}\,.
\end{equation*}

Since~$\bar R|U_d|\le C_s h^{m-1}|w_h|$, multiply the solution formula for~\eqref{mid:ordinary} by~$h^{m-1}$. By~\eqref{eq:ray-static-gradient}, the initial term in~$L^2(I_A;L^2_d L^4_\omega(W_h))$ is bounded by
\begin{equation*}
 C_s k\sqrt A\,h^{m-1/2}e^{-c_0 A h^m}\le C_s' k A^{-1/2} h^{-1/2}\,.
\end{equation*}
The two source terms are bounded by convolution of~$C_s(|R_1|+h^{-1}|R_2|)$, restricted to~$J_A$, with~$h^m e^{-c_0t h^m}\mathbf1_{\{t>0\}}$. The kernel has~$L^1$ norm~$1/c_0$. For~$R_2$ use~$\|R_2\|_{L^2_dL^4_\omega(W_h)}\le\sqrt h\,[R_2]_h$. Young's inequality gives a bound~$C_s\mathcal N A^{-1/2}h^{-1/2}$. Together with~\eqref{eq:mid-div} this proves the second bound in~\eqref{mid:force} for~$A\ge4$. The first follows from~\eqref{eq:ray-static-gradient} at every scale. It implies the second for~$A=1,2$ because~$Ah^m\le2$.

\begingroup\RevisionInk{}Fix~$0<\xi<1/m$ and put~$D_A=A^{-1/m+\xi}$. On~$D_A\le d\le D$ the dyadic square sum is bounded by~$C_s\mathcal N^2 A^{-1}\sum_{h\ge D_A}h^{-1}\le C_s'\mathcal N^2 A^{-c-\xi}$. For~$d>D$, $r\ge r_0>0$, interpolate~$\|f\|_{A,2}\le C_{s,D}k A^{-p/2}$ with~$\|f\|_{A,\mathcal A^2}\le C_s k$ to angular order~$1/2$ and use~$H^{1/2}(S^2)\hookrightarrow L^4(S^2)$. Thus on any fixed annulus reaching the surface,\endgroup{}
\begin{equation}\label{mid:high}
 \|f\|_{A,L^2_dL^4_\omega(d\ge D_A)}
 \le C_{s,r_0}\mathcal N A^{-z_d/2}\,,\qquad
 z_d=\min\{c+\xi,3p/4\}>c\,.
\end{equation}
Sum down to~$H_A$ to obtain the exponent~$c$ for the square. For~$h\le H_A$ the first bound in~\eqref{mid:force} gives a sum of squares bounded by~$C_s k^2 A H_A^{2m-1}=C_s k^2 A^{-c}$. This proves~$\|f\|_{A,L^2_d L^4_\omega}\le C_{s,r_0}\mathcal N A^{-c/2}$ on the entire annulus.

\subsection{The force difference above the critical decay exponent}\label{sec:upgraderealcov}

Return to the tests in Sect.~\ref{sec:actualsubcritical}. Write~$H=A^{-1/m}$ and denote the fixed width in~\eqref{mid:ray} by~$D_c$. With~$D_c$ fixed, choose the cutoff in~$E_n l$ supported in~$d<D_c$. By~\eqref{mid:ray} and~\eqref{mid:force},
\begin{equation}\label{eq:uperr-input}
 \|P\|_{A,L^\infty_d L^4_\omega(d<D_c)}
 +\sup_{H\le h\le D_c}\sqrt h\,\|f\|_{A,L^2_d L^4_\omega(W_h)}
 \le C_s\mathcal N A^{-1/2}\,,
\end{equation}
where we omit the second term if~$H>D_c$. Multiplication by~$h^{-1/2}$ gives the factor~$A^{-c/2}(h/H)^{-1/2}$ on the right. With~$z_{\rm disp}=x-a(x)$ we will prove, for~$z$ in the range specified below,
\begin{equation}\label{eq:uperr-output}
 \|K_s z_{\rm disp}-Y_f\|_{A,E_3}
 \le C_s k\big(\|K_s z_{\rm disp}\|_{A,E_3}+\|Y_f\|_{A,E_3}\big)
                     +C_{s,z} k\mathcal N A^{-z/2}\,.
\end{equation}
We use a primitive quadratic in~$P$ when testing the radial part against the extension of the boundary value.

\paragraph{The interior, low angular degrees and the axial term.}
\begingroup\RevisionInk{}In the interior apply the argument of~\eqref{eq:high-coeff-dual} with exponents~$2,3,6$ for coefficient, force and test. Interpolating~$\|f\|_{A,2}\le C_s k A^{-p/2}$ with~$\|f\|_{A,H^2}\le C_s k$ to~$H^{1/2}\hookrightarrow L^3$ gives the decay exponent~$3p/4>c$ for the squared norm. The contribution of the low frequencies of the coefficient is bounded by~$C_s k E_3(Y_f)$ as in Sect.~\ref{sec:actualsubcritical}.

For bounded angular degrees, split the depth integral at~$H$. The static estimate below~$H$ and the Cauchy--Schwarz inequality with weight~$d$ above it give on the annulus
\begin{equation*}
 \|f\|_{A,L^1_d L^2_\omega}
 \le C_s k\left(\sqrt A\sum_{h\le2H}h^m+H^{-1/2}A^{-p/2}\right)\le C_s' k A^{-1/2}.
\end{equation*}
The tests are uniformly bounded there by~\eqref{eq:unit-band-trace} and Bernstein. Together with the interior~$L^2$ estimate this gives~$C_s k^2 A^{-1/2}$ for the first term of~\eqref{eq:fixed-cotangent} in the time and dual norms at these degrees. The formula for~$c_1$ in Proposition~\ref{attack:mobility} gives\endgroup{}
\begin{align}
 \|c_1\|_{L^2(I_A)}
 &\le C_s k\big(\|f\|_{A,L^1_d L^2_\omega(\mathrm{annulus})}
                       +\|f\|_{A,L^2(\mathrm{interior})}\big)
 \le C_s k^2 A^{-1/2}\,.\label{eq:axial-block}
\end{align}
Use~\eqref{eq:axial-block} for~$|c_1|$ in the proof of~\eqref{eq:subchemical}. Since~$p>1$, we obtain
\begin{equation}\label{eq:subchemical-strong}
 \|R_0 U\|_{A,\mathcal A^3}
 \le C_s\big(\|K_s z_{\rm disp}\|_{A,E_3}+k A^{-p/2}+k^2 A^{-1/2}\big)\,.
\end{equation}

\paragraph{High frequencies and a localized test.}
Fix~$0<\xi<1/[2m(5m-2)]$ and put~$D=A^{-1/m+\xi}$. A high coefficient of~$\mathcal A^3$ norm at most~$C_s k$, paired with~$f$ on~$d>D$, contributes at most~$C_{s,\xi} k\mathcal N A^{-z_d/2}$ by~\eqref{eq:high-coeff-dual} and~\eqref{mid:high}. On~$d<D$ use~\eqref{pul:shload} if its uniform norm is also at most~$C_s k$. Both estimates allow a bounded multiplier on~$f$. They also apply when the coefficient has size~$C_s$ and another factor has uniform size~$C_s k$.

We need an estimate for the entire coefficient in a pairing supported on~$d\lesssim L$. Suppose~$a$ has this support and satisfies
\begin{equation*}
 \|a\|_\infty+\|a\|_{\mathcal A^3}
   +\sup_h\sqrt h\|\partial_d a\|_{L^2_d L^\infty_\omega(W_h)}\le C_s k\,.
\end{equation*}
Include all factors in~$a$ before projection, in particular~$b_s/J$ when passing from~$P_d$ to~$R_0 U_d$. Multiplication by a smooth cutoff at scale~$L$ preserves the bound. We claim
\begin{equation}\label{eq:up-min}
 n^{5/2}\left\|\sup_l\left|\int_B R_0 U_d\,a\cdot E_n l\,da\right|\right\|_{L^2(I_A)}
 \le C_s k^2\min\{n^{5/2}\sqrt L\, A^{-c/2},n^{-1/2}\sqrt A\,L^{m-1/2}\}\,.
\end{equation}
\begingroup\RevisionInk{}For the high part apply~\eqref{eq:shallow-pair} to~$n^{-1/2}E_n l$ since~$R_0U_d=b_s^{-1}(\partial_d\chi)\cdot f$. The first bound uses only the coefficient supremum and applies unchanged to the low part. For its second bound sum~\eqref{eq:poisson-layer-test} with~$M_h(a_<)\le C_s k$, using~$\sum_{h\lesssim L} h^{m-1/2}(1+nh)e^{-c_P nh}\le C_s L^{m-1/2}$ and~$|I_A|\le A$. The same dyadic square sum as in~\eqref{pul:shload}, now at depth~$L$, gives for~\eqref{eq:up-min} the bound\endgroup{}
\begin{equation}\label{eq:up-min-sum}
 C_s k^2 A^{(5-c)/12}L^{(5m-2)/6}\,.
\end{equation}
In particular, for~$L\asymp D$ this has squared exponent~$v_{\rm sh}=c+1/(6m)-(5m-2)\xi/3>c$.

\paragraph{A regular part of the pressure integral.}
Let~$T=F\Pi_a$ act on the material tangent plane, and use~$n_F,j,N$ of Sect.~\ref{sec:actualsubcritical}. Since~$N\cdot Fn_a=J/j$, there is a unique tangent vector~$v$ such that
\begin{equation*}
 Fn_a/J=N/j+Tv\,,\qquad v=T^\dagger(Fn_a/J-N/j)\,.
\end{equation*}
Here~$T^\dagger$ inverts~$T$ on the physical tangent plane. Define~$h_g=N\cdot g/j$, $k_t=T^\top g$, $g=(\nabla\Phi)\circ\chi$ and~$b_m=\bar R/d^{m-1}$. Since~$\partial_d\chi=-Fn_a$, the definition of~$q$ gives
\begin{equation}\label{eq:q-normalized}
 q_d=d^{m-1}a_q\,,\qquad
 \frac q{d^m}=H_m a_q\,,\qquad
 a_q=b_m(h_g+v\cdot k_t)\,,\qquad
 H_m a(d)=\int_0^1 t^{m-1}a(td)\,dt\,.
\end{equation}
Use the subscript~$s$ for the corresponding reference quantities. By~\eqref{loc:mixed-column}, \eqref{pul:angularnewton} and the field estimates in the proof of Lemma~\ref{lem:newregular}, the differences of~$T,g,j,N,h_g,k_t$ from their reference values are bounded by~$C_s k$ in~$\mathcal A^3\cap H^1_d H^2_\omega$. For~$g$ use the field difference in~\eqref{eq:potential-increments} and the first variation on the collar in~\eqref{eq:field-annular}. The formula for~$v$ and~\eqref{loc:stronggeometry} give
\begin{equation*}
 \|v-v_s\|_\infty+\|v-v_s\|_{\mathcal A^3}
 +\|\sqrt d\,\partial_d(v-v_s)\|_{L^2_d L^\infty_\omega}\le C_s k\,.
\end{equation*}
The depth weight is needed for the normal column of~$F$. At the reference surface the field is normal, so~$|k_{t,s}|\le C_s d$.

The bound~\eqref{eq:sharp-tangent-field} applies to~$k_t$ since~$T^\top g=r^{-1}\nabla_\Sigma\phi$. We use its depth and time factors separately.

\paragraph{Removal of a quadratic term near the boundary.}
Put~$L_A=A^{-2\beta}$. First consider~$A$ large enough that~$4L_A$ and~$2D$ lie in the fixed collar. Let~$\zeta_1$ be a smooth cutoff equal to one on~$[0,1]$ and zero on~$[2,\infty)$, and let~$\zeta_2$ vanish on~$[0,2]$ and equal one on~$[4,\infty)$. Set
\begin{align*}
 a_r&=b_m(v-v_s)\cdot(k_t-k_{t,s})\,,\qquad
 a_0^q=a_q-\zeta_1(d/L_A)a_r\,,\\
 q_b/d^m&=H_m a_0^q+\zeta_2(d/L_A)H_m\big(\zeta_1(\cdot/L_A)a_r\big)\,.
\end{align*}
The last term restores the omitted integral for~$d\ge4L_A$. We claim that
\begin{equation}\label{eq:q-regular-slope}
 \left\|\partial_d\left(\frac{q_b-q_s}{d^m}\right)\right\|_{L^2_d L^\infty_\omega}
 \le C_s k\,.
\end{equation}
To verify this, expand
\begin{equation*}
 a_0^q-a_{q,s}=b_m\big(h_g-h_{g,s}+(v-v_s)\cdot k_{t,s}
       +v_s\cdot(k_t-k_{t,s})\big)+(1-\zeta_1(d/L_A))a_r\,.
\end{equation*}
The derivative of~$v-v_s$ is multiplied in the first product by~$O(d)$ and in the last term, on~$d\ge L_A$, by at most~$C_s k\sqrt d$ by~\eqref{eq:sharp-tangent-field}. All other coefficient derivatives obey the unweighted bound, and the derivative of the cutoff contributes at most~$C_s k^2 A^{-\beta}/\sqrt{L_A}=C_s k^2$. Thus~$\|\partial_d(a_0^q-a_{q,s})\|_{L^2_d L^\infty_\omega}\le C_s k$. Differentiation under~$H_m$ gives a factor~$t$, so the same bound after averaging follows from~$\int_0^1 t^{m-1/2}\,dt<\infty$.

For~$d\ge2L_A$ the omitted average is~$d^{-m}a_*(\omega)$ with
\begin{equation*}
 a_*=\int_0^{2L_A} y^{m-1}\zeta_1(y/L_A)a_r(y)\,dy\,,\qquad
 \|a_*\|_\infty\le C_s k^2 L_A^m A^{-\beta}\,.
\end{equation*}
Its restored depth derivative has norm at most
\begin{equation*}
 C_s\|a_*\|_\infty\left(L_A^{-m-1/2}
            +\left(\int_{2L_A}^\infty d^{-2m-2}\,dd\right)^{1/2}\right)
 \le C_s k^2\,.
\end{equation*}
This proves~\eqref{eq:q-regular-slope}. By Minkowski's inequality~$H_m$ has norm at most~$\int_0^1t^{m-3/2}\,dt$ on~$\mathcal A^3$. The radial cutoffs thus give bounds of order~$k$ in~$\mathcal A^3$ and~$L^\infty$ for both~$(q-q_s)/d^m$ and~$(q_b-q_s)/d^m$. For~$a=a_q-a_{q,s}$ we have~$(q-q_s)/d^m=H_m a$. Since~$\sqrt d\,t=\sqrt t\sqrt{td}$, changing variables from~$d$ to~$td$ gives
\begin{equation*}
 \|\sqrt d\,\partial_d H_m a\|_{L^2_d L^\infty_\omega}
 \le \int_0^1 t^{m-1}\,dt\,\|\sqrt d\,\partial_d a\|_{L^2_d L^\infty_\omega}
 \le C_s k\,.
\end{equation*}
Here the last bound follows from~\eqref{eq:q-normalized} and the weighted derivative estimate for~$v-v_s$. To justify differentiation, truncate at~$t=\varepsilon$. The omitted integral tends uniformly to zero, and the factor for its weighted derivative is at most~$\varepsilon^m/m$.

Define
\begin{equation*}
 J_q=\bar R(K/q)^{1/\gamma}\,,\qquad J_g=\bar R(K/q_b)^{1/\gamma}\,.
\end{equation*}
The normalized pressures stay in a fixed positive compact interval because~$q_s=\pi_s$ and the changes are uniformly small. Since~$m/\gamma=m-1$, we can write~$J_q=b_m(K/(q/d^m))^{1/\gamma}$ and likewise for~$J_g$. Both~$J_g-J_s$ and~$J_q-J_g$ have~$\mathcal A^3$ and uniform norms at most~$C_s k$. Their depth derivatives satisfy
\begin{equation*}
 \|\partial_d(J_g-J_s)\|_{L^2_d L^\infty_\omega}
 +\|\sqrt d\,\partial_d(J_q-J_g)\|_{L^2_d L^\infty_\omega}\le C_s k\,,
 \qquad J_q-J_g=0\quad(d\ge4L_A)\,.
\end{equation*}
For the finitely many smaller~$A$, estimate~\eqref{eq:uperr-output} follows from~$E_3(K_s z_{\rm disp}-Y_f)\le C_s g_x B(f)$ in the proof of Proposition~\ref{attack:mobility} and~$\int_0^T B(f)^2\,dt\le C_s k^2$.

\paragraph{The three Jacobian differences.}
% 5B | Zero-trace tests | original line 6995
\begingroup\RevisionInk{}For the zero-trace test~$v_n^0$ use $aR_0DU$ from~\eqref{eq:fixed-cotangent}, with the fixed radial partition included in~$a$. For~$a_{<\kappa n}$ the integration by parts in Sect.~\ref{sec:actualsubcritical} gives $C_s k\|R_0U\|_{A,\mathcal A^3}$ in the norm of~\eqref{eq:angular-dual-array} after taking the time norm. Indeed, the depth derivative of the coefficient is paired with~$\|v_n^0(d)\|_{2,\omega}\le C\sqrt d$, and the logarithmic derivative of~$R_0$ is controlled by Hardy's inequality. For the tangential term, Bernstein's inequality gives $\|\nabla_\Sigma a_{<\kappa n}\|_\infty\|v_n^0\|_2
 \le C_s kn\|v_n^0\|_2\le C_s k$.
The term with a derivative on the test is bounded by~$C_s k\|Dv_n^0\|_2$. The resulting scalar tests stay in a fixed enlargement of band~$n$. Use~\eqref{eq:subchemical-strong} for the scalar factor in the low-frequency bound. For~$a_{\ge\kappa n}$ write~$R_0DU=b_s^{-1}F^\top f$. The test~$v_n^0$ has uniformly bounded~$H^1$ norm and remains in the same band. Use~\eqref{pul:shload} on~$d<D$ and
\eqref{eq:high-coeff-dual} with~\eqref{mid:high} on~$d>D$.
The two contributions together are bounded by
\begin{equation*}
 C_s k^2 A^{-v_{\rm sh}/2}
 +C_{s,\xi}k\mathcal N A^{-z_d/2}.
\end{equation*}\endgroup{}
For the Poisson extension split
\begin{equation*}
 J-J_s=(J_g-J_s)+(J_q-J_g)+(J-J_q)\,.
\end{equation*}
\begingroup\RevisionInk{}The tangential term and the regular normal part sum to~$B_F G-C_gP_d$, with
\begin{equation*}
 C_g=b_s^{-1}\big(F_s^\top(n_F-n_{F,s})-(J_g-J_s)n_a\big).
\end{equation*}
By~\eqref{eq:q-regular-slope} and the bounds for~$J_g-J_s$, $C_g$ satisfies~\eqref{eq:trace-reg-input} and~$\|C_g\|_{\mathcal A^3}\le C_s k$. Apply~\eqref{eq:trace-two-cutoffs} with~$C_*=C_g$ and estimate~$L_n$ on the whole collar by~\eqref{eq:trace-low-bound} before splitting in depth. The remaining terms are
\begin{equation*}
 (B_F)_>G-(C_g)_>P_d+(C_g)_<\big((m_F)_>\cdot f-(b_F)_>\cdot G\big).
\end{equation*}
Since~$G,P_d$ are bounded matrix multiples of~$f$, the high coefficient bounds preceding~\eqref{eq:up-min} give the same two contributions as for the high part of the zero-trace test, in~$L^2(I_A;\ell^2_n)$. For the high parts of~$m_F,b_F$ use~$\|(C_g)_<\|_\infty\le C_s k$.\endgroup{}

For~$J_q-J_g$ convert~$P_d$ to~$R_0 U_d$ including the factor~$b_s/J$ before taking any angular cutoff. The supported coefficient satisfies the hypotheses of~\eqref{eq:up-min-sum} with~$L=4L_A$. Its squared exponent is
\begin{equation*}
 v_r=\frac{c-5}6+\frac{(5m-2)2\beta}3
     =c+\frac{(5m-7)(2m-3)}{6m(5m+9)}>c\,.
\end{equation*}
For the part of~$J-J_q$ multiplied by~$\zeta_1(d/D)$ the same estimate applies with~$L=2D$, giving exponent~$v_{\rm sh}>c$. Indeed~$\pi/d^m$ and~$q/d^m$ have the required angular and weighted depth derivative bounds, and~$J-J_q$ vanishes at the reference state.

\paragraph{The quadratic pressure term.}
It remains to estimate~$(J-J_q)P_d$ on the support of~$1-\zeta_1(d/D)$. Use~\eqref{eq:radial-pressure-paper} with~$(\pi_p,q_p,P_1)=(\pi,q,P)$. Writing~$G(v)=(K/v)^{1/\gamma}$ and~$\mathcal Q=Q_p$, we have
\begin{equation}\label{eq:ray-quadratic}
 (J-J_q)P_d=\mathcal Q_d-\frac{\bar R_d}{\bar R}\mathcal Q
           -\bar R\big(G(\pi)-G(q)-G'(q)P\big)q_d\,.
\end{equation}
Here~$\mathcal Q=\bar R\int_q^\pi(G(v)-G(q))\,dv$. The lower limit is the same~$q$ that occurs in~$P=\pi-q$.

Put~$\widehat q=q/d^m$, $R_P=P/d^m$ and~$v_\theta=\widehat q+\theta R_P$ for~$0\le\theta\le1$ in Taylor's formula. The segment~$v_\theta$ stays in a fixed positive compact interval. Since~$\bar R=d^{m-1}b_m$, $m/\gamma=m-1$ and~$q_d=d^{m-1}a_q$, we have
\begin{align*}
 \mathcal Q&=d^m K_0 R_P^2\,,&
 K_0&=b_m\int_0^1(1-\theta)G'(v_\theta)\,d\theta\,,\\
 \frac{\bar R_d}{\bar R}\mathcal Q&=d^{m-1} K_1 R_P^2\,,&
 K_1&=\big(m-1+d\,\partial_d\log b_m\big)K_0\,,\\
 \bar R\big(G(\pi)-G(q)-G'(q)P\big)q_d&=d^{m-1} K_2 R_P^2\,,&
 K_2&=b_m a_q\int_0^1(1-\theta)G''(v_\theta)\,d\theta\,.
\end{align*}
The factors~$K_i$ are bounded in~$L^\infty\cap\mathcal A^3$ by~\eqref{eq:q-normalized} and angular multiplication. In~$K_1$, the first three angular derivatives of~$\partial_d b_m$ are bounded since~$b_m=b_s(R_0^{1/(m-1)}/d)^{m-1}$ and the radial quotient has bounded derivative. Since~$\pi/d^m=K(b_m/J)^\gamma$ and~$\pi_s=q_s$, we have~$\|R_P\|_{L^\infty\cap\mathcal A^3}\le C_s k$. Thus~$|\mathcal Q|\le C_s k^2 d^m$.

Integrate~$\mathcal Q_d$ by parts against~$r^2(1-\zeta_1(d/D))(n_a/b_s)\cdot E_n l$ on~$0<d<D_c$. This test vanishes near both ends. A derivative on the cutoff is bounded by~$C/d$, and
\begin{equation*}
 \|E_n l(d)\|_4+d\|\partial_d E_n l(d)\|_4
 \le C_s n^{1/2}(1+nd)e^{-c_Pnd}\le C_s' n^{1/2}
\end{equation*}
by angular Bernstein. The fixed multipliers~$r^2n_a/b_s$ and~$d\,\partial_d(r^2n_a/b_s)$ have three bounded angular derivatives. Include them in~$K_i$. Thus the pairings have weight~$d^{m-1}$ and two factors~$T_P=K_iR_P$ and~$R_P$ satisfying
\begin{equation*}
 \|V\|_{\mathcal A^3}\le C_s k\,,\qquad
 \|V(d)\|_4\le C_s d^{-m}\|P(d)\|_4\qquad(V=T_P,R_P)\,.
\end{equation*}

At fixed time define~$a_n(V)=n^3\|V_{>\kappa n}\|_{L^2(D<d<D_c)}$, including the sphere in the norm. For the smooth high-frequency cutoff,
\begin{equation}\label{eq:dyadic-high-square}
 \sum_n a_n(V)^2\le C\sum_i\|V_i^{\rm band}\|_2^2\sum_{n\lesssim i}n^6
 \le C'\|V\|_{\mathcal A^3}^2\,,
\end{equation}
where~$V_i^{\rm band}$ are dyadic angular projections. The low frequencies of~$T_P$ times those of~$R_P$ are orthogonal to the extension, apart from the bounded degrees already estimated. In the other two terms~$(T_P)_> R_P+(T_P)_<(R_P)_>$ put the high factor in~$L^2$ and the other in~$L^4_\omega$. The low cutoff is uniformly bounded on~$L^4_\omega$. Write~$\mathfrak q_n(t)$ for the supremum of the absolute pairing with unit boundary data, including the factor~$n^{5/2}$. Since~$n^{5/2}n^{1/2}=n^3$ and~$d^{m-1}d^{-m}=d^{-1}$, Cauchy--Schwarz in depth gives
\begin{equation*}
 \mathfrak q_n(t)\le C_s\big(a_n(T_P)+a_n(R_P)\big)
 \left(\int_D^{D_c}\frac{\|P(t,d)\|_4^2}{d^2}\,dd\right)^{1/2}\,.
\end{equation*}
Here the pairing is zero if~$D\ge D_c$. First take the square sum in~$n$ by~\eqref{eq:dyadic-high-square}, then the time norm by~\eqref{eq:uperr-input}. We obtain
\begin{equation*}
 \|(\mathfrak q_n)\|_{L^2(I_A;\ell^2)}
 \le C_s k D^{-1/2}\|P\|_{A,L^\infty_d L^4_\omega(d<D_c)}
 \le C_s' k\mathcal N A^{-(c+\xi)/2}\,.
\end{equation*}
The supremum on each band can be taken over a countable dense subset of the unit sphere, so it is measurable and the tests may depend on time. All estimates are uniform in finite angular truncations. The regular part in~\eqref{eq:trace-low-bound} was tested on the whole collar before the depth split.

Combining the estimates by~\eqref{eq:angular-dual-array} and using~\eqref{eq:subchemical-strong} gives~\eqref{eq:uperr-output} whenever
\begin{equation}\label{eq:strict-exponents}
 c<z<\min\{1,3p/4,v_r,v_{\rm sh}\}\,,\qquad z\le c+\xi\,.
\end{equation}
For example, take~$\xi=1/(24m^2)$ and~$z=c+\xi$. Then~$2m(5m+1)\xi<1$ gives~$z<v_{\rm sh}$, and~$4m(5m-7)(2m-3)>5m+9$ gives~$z<v_r$. The latter inequality holds at~$m=2$ and the difference is increasing for~$m\ge2$.

\begin{corollary}\label{cor:supertrue}
On the interval of Theorem~\ref{thm:main} with sufficiently small~$k$, estimate~\eqref{eq:II} holds for a fixed~$z>c=1-1/m$.
\end{corollary}
\begin{proof}
Use~$z_X=1-1/(2m)$ as in~\eqref{eq:return-X}. For~$z$ as in~\eqref{eq:strict-exponents} we have~$z-c<v_{\rm sh}-c<1/(6m)$. This is smaller than both~$2p/3-c=(5-m)/(3m)$ and~$z_X-c=1/(2m)$. Put
\begin{equation*}
 w=\|K_s z_{\rm disp}\|_{\mathcal Z_z}\,,\qquad y=\|Y_f\|_{\mathcal Z_z}\,,\qquad
 r=\|K_s z_{\rm disp}-Y_f\|_{\mathcal Z_z}\,.
\end{equation*}
For fixed~$T$ these norms are finite, as observed before~\eqref{eq:return-X}. We first compare the norm~$B_z$ defined in~\eqref{eq:angular-unknown} with~$w$ and~$y$. Since~$\sup_A A^{z/2}\|l_X\|_{L^2(I_A)}\le C_s k$, \eqref{eq:return-X} and~\eqref{eq:return-Z} give
\begin{equation*}
 \|X\|_{\mathcal Z_z}\le C_s(y+k^2)\,,\qquad
 \|H_2\|_{\mathcal Z_z}\le r+C_s k(y+k)\,.
\end{equation*}
For the second bound we used~$H_2=K_s z_{\rm disp}-Y_f+(Y_f-Z)+Da(x)[Z]$. Apply~\eqref{eq:stress-return} and boundedness of the projection to the two mechanical terms with~$Z$. For~$\bar R U=b_s R_0U$ use~\eqref{eq:subchemical-strong}, keeping the exponent one from the axial term in~\eqref{eq:axial-block}. Since~$z<1<p$, this gives
\begin{equation*}
 B_z\le C_s(k+w+y)\,,\qquad
 \mathcal N\le k+\sqrt{k B_z}\le (3k+B_z)/2\,.
\end{equation*}
By~\eqref{eq:uperr-output}, the triangle inequality and~\eqref{eq:ageduhamel}, respectively,
\begin{align*}
 r&\le C_{s,z} k(w+y+\mathcal N)\le C_{s,z}' k(k+w+y)\,,\\
 y&\le w+r\,,\qquad w\le C_{s,z}(k+r+ky)\,.
\end{align*}
Substituting the first bound in the last two gives~$w+y\le C_{s,z} k+C_{s,z} k(w+y)$. Choose~$k$ small after fixing~$z$ so the last coefficient is at most~$1/2$. It follows that
\begin{equation}\label{eq:angular-closure}
 w+y+B_z\le C_{s,z} k\,,\qquad r+\|H_2\|_{\mathcal Z_z}\le C_{s,z} k^2
\end{equation}
uniformly in~$T$. This proves~\eqref{eq:II}. In particular~$\mathcal N\le C_{s,z} k$. Hence the last term in~\eqref{eq:uperr-output} is bounded by~$C'_{s,z} k^2 A^{-z/2}$. We can also replace~$\mathcal N$ by~$C_{s,z} k$ in~\eqref{mid:ray}, \eqref{mid:stress}, \eqref{mid:force} and~\eqref{mid:high}. By~\eqref{eq:mid-eta}, for~$0\le\eta\le1/2$ the resulting pressure bound is at most~$C_{s,z} k\sqrt h\,A^{-c/2}(h/H_A)^{-\eta}$. For~$h\ge H_A$ the same bound without~$\sqrt h$ holds for the force in~\eqref{mid:force}, since~$(h/H_A)^{-1/2}\le(h/H_A)^{-\eta}$.
\end{proof}

\subsection{A common time bound for pressure relaxation}\label{sec:common-ray}

For~$z$ in~\eqref{eq:strict-exponents}, $0<z-c<1/(6m)$ and~$p-c=2/m$. Thus
\begin{equation*}
 3m<q_1=\frac6{p-z}<4m\,,\qquad
 \upsilon=\frac{q_1}{2m}\in(3/2,2)\,,\qquad
 \delta_*=\frac1{2m}-\frac3{2q_1}=\frac{z-c}4>0\,.
\end{equation*}
We prove that there exist~$\delta,c_0>0$ and a nonnegative function~$j_{\rm abs}$ of time alone such that, for almost every~$t$ and all labels in the collar~$0<d\le D_0$,
\begin{equation}\label{delay:front}
 |F_t(t,d,\omega)|\le j_{\rm abs}(t)+C_s k d^m e^{-c_0td^m}\,,\qquad
 \int_0^T(1+t)^\delta j_{\rm abs}(t)\,dt\le C_s k\,.
\end{equation}
Here~$F_t=DV=L_V F$, $V=P_mW$. We use the spatially continuous representative of~$DV$ supplied by the strong solution class for almost every time. Thus the essential supremum estimate extends to all labels at each such time. Let~$L(t)=D_0(1+t)^{-1/q_1}$ and choose~$D_0$ small enough that~$d\le8D_0$ lies in the collar of Sect.~\ref{sec:mid-pressure}. We will reduce~$D_0$ once more to estimate the terms involving~$P$.

\paragraph{Angular estimates on the two regions.}
On~$I_A$ put~$N_*=A^{1/q_1}$ and~$h_*=2^{-1/q_1}D_0/N_*$. Then~$h_*\le L(t)\le D_0/N_*$. Interpolation as in Sect.~\ref{sec:mid-pressure}, now using~\eqref{eq:II} at order three and~\eqref{eq:att-subtop} at order zero, gives
\begin{equation}\label{eq:time-angular-interp}
 \|X\|_{A,E_\sigma}+\|Z\|_{A,E_\sigma}+
 \|(S,\bar R U)\|_{A,L^2_d H^\sigma_\omega}\le C_s k A^{-p/2+\sigma/q_1}
 \qquad(0\le\sigma\le3)\,,
\end{equation}
where~$S=C_\chi DZ$ as in~\eqref{mid:volterra}. Take all angular norms on a fixed annulus reaching the surface. Write~$n_a$ for the outward radial unit vector, $\Pi_a=\mathrm{Id}-n_a\otimes n_a$ and~$Q=Sn_a$. In these estimates a subscript~$n$ denotes the angular band at dyadic frequency~$n$, so in particular~$Q_n=\Delta_n Q$. For dyadic~$n\ge1$ put~$w=k A^{-p/2}$ and~$a_n=\min\{1,(N_*/n)^3\}$. Applying the two endpoint estimates to the angular bands gives
\begin{equation*}
 \|(X_n,Z_n)\|_{A,H^1}+\|(Q_n,S_n,(\bar R U)_n)\|_{A,2}\le C_s w a_n\,.
\end{equation*}
Multiplication by~$n_a$ intertwines the corresponding simultaneous rotations. A fixed enlargement of a band leaves the bound unchanged up to a constant. We will use
\begin{equation}\label{eq:angular-band-sum}
 \sum_n n^b a_n^\theta\le C_{b,\theta} N_*^b\qquad(0<b<3\theta)\,,
\end{equation}
obtained by summing the powers~$b$ and~$b-3\theta$ below and above~$N_*$.

First consider~$h_*\le d\le D_0$. Let~$\zeta_A$ equal one there, with support in~$h_*/2<d<2D_0$ and~$|\zeta_A'|\le C_{D_0}N_*$. By~\eqref{eq:att-shell} and the bound on~$\ell$ preceding~\eqref{mid:volterra}, $\|df\|_{A,2}+\|\ell\|_{A,2}\le C_s w$. In the equation for~$Q_d$ preceding~\eqref{mid:volterra} the spherical divergence contributes at most~$C_s n w a_n$. On the support of~$\zeta_A$, $d^{-1}\le C_{D_0} N_*$. Since~$na_n\le N_*$,
\begin{equation*}
 \|\partial_d(\zeta_A Q_n)\|_{A,2}
 \le C_{s,D_0} w(N_* a_n+n a_n+N_*)\le C'_{s,D_0}wN_*\,.
\end{equation*}
The one-dimensional trace inequality for a compactly supported function, angular Bernstein and Cauchy--Schwarz in time give
\begin{equation*}
 \|\zeta_A Q_n\|_{A,L^\infty}
 \le C_s n\|\zeta_A Q_n\|_{A,2}^{1/2}
            \|\partial_d(\zeta_A Q_n)\|_{A,2}^{1/2}
 \le C_{s,D_0}w n\sqrt{N_* a_n}\,.
\end{equation*}
For~$v=X,Z$ use~\eqref{eq:field-trace} with~$(a,b)=(1,0)$ on a single band to obtain~$\sup_d\|v_n(d)\|_{2,\omega}\le C_s n^{-1/2}\|v_n\|_{H^1}$. By Bernstein and~\eqref{eq:angular-band-sum},
\begin{align*}
 \|\zeta_A Q\|_{A,L^\infty}+\|DZ\Pi_a\|_{A,L^\infty}
 &\le C_{s,D_0}w\sum_n\big(n\sqrt{N_*a_n}+n^{3/2}a_n\big)
 \le C'_{s,D_0}w N_*^{3/2}\,,\\
 \|X\|_{A,L^\infty}+\|\ell\|_{A,L^\infty}
 &\le C_s w\sum_n n^{1/2}a_n\le C_s' w N_*^{1/2}\,.
\end{align*}
The mass moments in~$\ell$ use the order-zero bound. The estimates for~$DZ\Pi_a,X,\ell$ hold on the entire annulus. The reconstruction of~$L_Z$ preceding~\eqref{eq:mid-recovery} and~$\sqrt A\,wN_*^{3/2}=k A^{-\delta_*}$ now give
\begin{equation}\label{delay:deep}
 \int_{I_A}\big(\|L_Z\|_{L^\infty(h_*\le d\le D_0)}
       +\|F_t\|_{L^\infty(h_*\le d\le D_0)}\big)\,dt
 \le C_{s,D_0}k A^{-\delta_*}\,.
\end{equation}
Indeed~$F_t=(L_{P_mY}-L_Z)F$ and~\eqref{eq:true-inertial-five} at~$b=A-1$ bounds the integral of~$\|L_{P_mY}\|_\infty$ by~$C_s k A^{-1/(2m)}$.

On~$d\le8L(t)$ we estimate~$Q^0$ in~\eqref{eq:mid-recovery}. As in~\eqref{eq:mid-div}, differentiate~$\bar R U$ tangentially before multiplying by~$r^{-1}F^{-\top}$. For this derivative and the divergence of~$S\Pi_a$, one angular derivative and Bernstein each contribute a factor~$n$. Hence
\begin{equation*}
 \|(r^{-1}\operatorname{div}_\Sigma(S\Pi_a),f_T)\|_{A,L^2_dL^\infty_\omega}
 \le C_s w\sum_n n^2 a_n\le C_s' wN_*^2\,.
\end{equation*}
Integration in depth contributes at most~$\sqrt{8D_0/N_*}$ by Cauchy--Schwarz. The term with~$\ell$ satisfies the same estimate by its supremum bound. Thus the time integral of the supremum of~$Q^0$ in this region is at most~$C_s\sqrt A\,wN_*^{3/2}=C_s k A^{-\delta_*}$. The other terms in~$E^0$ were estimated on the entire collar. By~\eqref{pul:material-gravity} and summation over~$I_A$, for~$0<\delta_1<\min(\delta_*,\eta_m)$,
\begin{equation}\label{eq:regular-moving}
 \int_0^T(1+t)^{\delta_1} j_r(t)\,dt\le C_s k\,,\qquad
 j_r(t)=\sup_{0<d\le8L(t),\,\omega}|E^0(t,d,\omega)|+\|g_t(t)\|_\infty\,.
\end{equation}
The last norm is over the entire star. The constants in the time integrals may depend on the fixed exponents.

\paragraph{A common bound on the shrinking collar.}
Take~$R(t)=\min\{D_0,4L(t)\}$ in~\eqref{eq:pressure-feedback}. Write~$d^m\mathcal S$ for the right side of~\eqref{mid:evol} and put
\begin{equation*}
 j_{\rm src}(t)=j_r(t)+
 \sup_{0<d\le R(t),\,\omega}\big(|E^1[P](t,d,\omega)|+|\mathcal S(t,d,\omega)|\big)\,.
\end{equation*}
In the formula for~$\mathcal V P$ preceding~\eqref{mid:vp}, take the angular supremum and apply Cauchy--Schwarz in depth. The uniform bound for~$\|u_d\|_{L^2_d L^\infty_\omega}$ gives
\begin{equation*}
 \sup_{0<d\le R(t),\,\omega}|E^1[P]|
 \le C_s\int_0^{R(t)}(1+\|u_y\|_\infty)\|P(t,y)\|_\infty\,dy\le C_s' M_2(t)\,.
\end{equation*}
All integrals in~\eqref{mid:evol} stay in the same region and~$d^{-m}\int_0^d\rho_m\,dy\le C_s$. The last integral divided by~$d^m$ is~$-\mathcal R P$. Thus~\eqref{eq:pressure-feedback} holds with~$j=j_{\rm src}$ and~$j_{\rm in}=j_r$. By~\eqref{eq:regular-moving} and~\eqref{eq:pressure-weight}, for sufficiently small~$D_0$ and~$k$,
\begin{equation}\label{eq:common-source-weight}
 \int_0^T(1+t)^{\delta_2}j_{\rm src}(t)\,dt\le C_s k
 \qquad(0<\delta_2<\min\{\delta_1,1/(4m)\})\,.
\end{equation}
The preceding angular estimates give the required bound for~$j_r$.

\begingroup\RevisionInk{}For~$0<h\le D_0$, \eqref{eq:pressure-layer-moment} gives~$\int_{I(h)}P_h\,dt\le C_s k$ on~$I(h)=\{t\in[0,T]:h\le4L(t)\}$. For~$y\le h$, restrict the depth integral in~$\mathcal V P$ to~$(0,y)$ and sum over~$l=2^{-i}y$, $i\ge0$. Since~$I(h)\subset I(l)$,
\begin{equation*}
 \int_{I(h)}\sup_{d\le y,\,\omega}|E^1[P]|\,dt
 \le C_s\sum_l\sqrt l\int_{I(l)}P_l\,dt\le C_s' k\sqrt y .
\end{equation*}
Split~\eqref{eq:pressure-envelope} at~$t/2$. Use~\eqref{eq:common-source-weight} on the early part and~$\kappa_d(t-v)\le C_s/(1+t-v)$ on the late part. For all~$d\le R(t)$,
\begin{equation*}
 |P|\le C_s k d^m e^{-c_{\rm d}td^m/2}+C_s j_\ell(t),\qquad
 j_\ell(t)=\int_{t/2}^t\frac{j_{\rm src}(v)}{1+t-v}\,dv .
\end{equation*}
Reversing the order of integration, with~$v\le t\le\min(2v,T)$, bounds~$\|j_\ell\|_{1,\delta}$ by~$2^\delta\int_0^T(1+v)^\delta\log(1+v)j_{\rm src}(v)\,dv\le C_{s,\delta} k$ for~$0<\delta<\delta_2$. The first term has supremum~$O_s(k/(1+t))$, so~$\int_{I_A}M_\infty(t)\,dt\le C_s k$, also controlling the supremum over all~$h\le\min\{D_0,2L(t)\}$.\endgroup{}

Finally, let~$j_d(t)=\sup_{L(t)\le d\le D_0,\,\omega}|F_t(t,d,\omega)|$. By~\eqref{delay:deep}, $h_*\le L(t)$ and~$\delta<\delta_*$, we have~$\|j_d\|_{1,\delta}\le C_s k$. On~$d\le L(t)$ use~\eqref{eq:mid-recovery} in~$F_t=L_V F$. Taking~$j_{\rm abs}=C_s(j_{\rm src}+j_\ell)+j_d$ proves~\eqref{delay:front} with~$c_0=c_{\rm d}/2$.

For later use let~$b_1=j_{\rm abs}(t)$, $b_2=C_s k d^m e^{-c_0td^m}$. The measurable tensors~$F_t^{(i)}=b_i F_t/(b_1+b_2)$, taken to be zero when the denominator vanishes, sum to~$F_t$ and satisfy~$|F_t^{(i)}|\le b_i$. Their scalar multipliers are independent of angle.

\paragraph{Variation on each fixed layer.}
We refine the dependence on the initial data. For every~$\epsilon>0$,
\begin{equation}\label{delay:fixedvariation}
 \left(\sup_{0<h\le D_0}\int_0^T
        \|F_t(t)\|_{L^\infty(W_h\times S^2)}\,dt\right)^2
 \le C_{s,\epsilon}e+\epsilon G_T\,.
\end{equation}
Fix~$S>1$ and let~$\varepsilon>0$. By~\eqref{eq:full-lip-new}, reflection and Cauchy--Schwarz,
\begin{equation*}
 \int_0^{\min(S,T)}\|F_t\|_\infty\,dt
 \le C_{s,S,\varepsilon}\sqrt e+C_s\sqrt{S\varepsilon}\sqrt{G_T}\,.
\end{equation*}
When~$S<T$ this and the initial bound control~$\|F(S)-F_s\|_\infty$. The displacement has zero mass mean, so~$\|\chi(S)-\Psi_s\|_\infty\le C_s\|F(S)-F_s\|_\infty$ by integrating differences in the ball. The pointwise pressure bound at the same time is
\begin{equation*}
 \sup_{0<d\le D_0,\,\omega}\frac{|P(S,d,\omega)|}{d^m}
 \le C_s\|\chi(S)-\Psi_s\|_{W^{1,\infty}}\,.
\end{equation*}
Indeed~$\pi/d^m=K(b_m/J)^\gamma$ and~$q/d^m$ is given by~\eqref{eq:q-normalized}. The evaluated Newton field changes by at most~$C_s\|D(\chi-\Psi_s)\|_\infty$ by the Lipschitz increment estimate for the kernel. The change in inertia is bounded by~$C_s\|\chi-\Psi_s\|_\infty$. At the reference state the two normalized pressures agree.

For~$t\ge S$ and~$d\le L(t)$ start~\eqref{eq:pressure-envelope} at~$S$ with the preceding initial bound. On~$W_h$ the initial term is at most~$C_s\|\chi(S)-\Psi_s\|_{W^{1,\infty}} h^m e^{-c_1(t-S)h^m}$. The integral term is bounded by the convolution of~$\mathbf1_{[S,T]}j_{\rm src}$ with~$h^m e^{-c_1t h^m}\mathbf1_{\{t>0\}}$, whose integral is~$1/c_1$ for a fixed~$c_1>0$. Use~\eqref{eq:mid-recovery} here and~$j_d$ on the rest of the layer. By~\eqref{eq:common-source-weight} and the moment of~$j_d$,
\begin{equation*}
 \int_S^T\|F_t\|_{L^\infty(W_h\times S^2)}\,dt
 \le C_s\|\chi(S)-\Psi_s\|_{W^{1,\infty}}+C_s k(1+S)^{-\delta}\,.
\end{equation*}
Combining the two intervals, squaring and using~$k^2=e+G_T$ gives the upper bound
\begin{equation*}
 C_{s,S,\varepsilon}e+C_s\big(S\varepsilon+(1+S)^{-2\delta}\big)G_T\,.
\end{equation*}
First choose~$S$ so the last term from the time tail has coefficient at most~$\epsilon/2$. Next choose~$\varepsilon$ so that~$C_s S\varepsilon\le\epsilon/2$. If~$T\le S$ the initial interval alone suffices. This proves~\eqref{delay:fixedvariation}.

\section{The geometry of the collar and the positive core}\label{round:geometry}

\begingroup\RevisionInk{}Under the geometric assumptions of Theorem~\ref{thm:main}, we estimate the displacement gradient and the weighted depth derivative of its normal column. Write~$x=\chi-\Psi_s$, $F=D_a\chi$, $L_z v=e_z\times v$ and~$\nu=2\mu+\lambda$. In Sect.~\ref{round:forward} we estimate the displacement in the interior.

\subsection{Displacement and velocity at a common time}\endgroup{}
We work on~$[0,T]$ under the geometric bound of Theorem~\ref{thm:main}. If~$e=0$, the displacement and the residual velocity vanish by uniqueness. Otherwise put~$k^2=e+G_T$, $\lambda_0=e/k^2\in(0,1]$ and~$L_x=\sup_{t\le T}\|x(t)\|_{H^1}$. Since~$x_t=P_mW$, we have
\begin{equation}\label{att:length}
 L_x\le C_s\sqrt{e t_0}=C_s k\lambda_0^{1/(2(m+1))}\,.
\end{equation}
\begingroup\RevisionInk{}Indeed~\eqref{axis:initial} and~\eqref{eq:velocity-length} bound the initial norm and integrated speed by~$C_s\sqrt e$ and~$C_s\sqrt{e t_0}$, respectively, with~$t_0=\lambda_0^{-1/p}\ge1$ and~$1-1/p=1/(m+1)$.

We shall use the following observation. If~$\phi$ is bounded and tends uniformly to zero as its argument tends to zero, then~$k^2\phi(\lambda_0)\le C_{s,\eta} e+\eta G_T$. Indeed choose~$\lambda_*$ so that~$\phi\le\eta$ below~$\lambda_*$ and use~$k^2\le e/\lambda_*$ above it.\endgroup{}

\begingroup\RevisionInk{}At each fixed time we apply the smooth dyadic projections~$P_N$ to the Cartesian components of the displacement. The product of the two norms in~\eqref{eq:field-trace} with~$(a,b)=(j+1,j)$, $j=3,0$, is bounded by~$C_s E_j(x)^2$. Hence on the fixed collar we have\endgroup{}
\begin{equation}\label{eq:cell-trace}
 \sum_N N^7\sup_d\|P_N x(d)\|_2^2\le C_s k^2\,,\qquad
 \sum_N N\sup_d\|P_N x(d)\|_2^2\le C_s L_x^2\,.
\end{equation}

\begingroup\RevisionInk{}Since~$dm=b_sR_0\,da$ with~$b_s\asymp_s1$, $B_2(W)^2$ in Sect.~\ref{sec:attack-drift} is equivalent to~$\sum_{|I|\le2}\|\mathcal R_IW\|_{L^2(dm)}^2$. We claim\endgroup{}
\begin{equation}\label{eq:entry-velocity}
 B_2(W(t))+\|W(t)\|_{H^1}\le C_s E_*(t)^{1/2}\qquad(0\le t\le T)\,.
\end{equation}
\begingroup\RevisionInk{}We intersect each of the following time intervals with~$[0,T]$. Up to the time~$\tau\le1$ in Lemma~\ref{loc:entry}, we integrate~$\eta_t=u$ and use~\eqref{loc:small} together with the change of variables in~\eqref{axis:initial} for~$\eta(t),u(t)$. This gives~$\|W(t)\|_{\mathcal Y}\le C_s\sqrt e$ with~$E_*(t)\ge2^{-p}e$. On~$[\tau,1]$, \eqref{eq:attack-body} and~\eqref{loc:physical-lame} give
\begin{equation*}
 \|w(t)\|_{H^2}\le C_s(\|P_a(t)\|_H+\|f(t)\|_2+\|W(t)\|_{H^1})\le C_{s,\tau}\sqrt e
\end{equation*}
by~\eqref{eq:mass-acc-initial}, \eqref{loc:pressure-tail} and~\eqref{eq:H1-velocity}. Indeed~$P_a$ is continuous in~$H$ at positive times by the proof of~\eqref{eq:load-window}, and~$\|f\|_2\le C_s\|d^{m/2}DU\|_2$ since~$m>2$. For~$t\ge1$ use~$\|w\|_{H^2}\le C_s E_*(t)^{1/2}$ from~\eqref{loc:physicalsup}. In~$W=w\circ\chi$, two angular derivatives pair~$D^2w$ with bounded first derivatives or~$Dw\in L^6$ with~$D_\omega^2\chi\in H^1\hookrightarrow L^3$, proving~\eqref{eq:entry-velocity}.\endgroup{}

\subsection{Four angular derivatives of the effective gravitational field}

Let~$g_\chi=(\nabla\Phi)\circ\chi$ and~$g_s=(\nabla\Phi_s)\circ\Psi_s$, including the centrifugal terms. The change in the body force is~$\bar R(g_\chi-g_s)$. We estimate one more angular derivative of the field difference than of~$F$. More precisely, on the fixed collar we have
\begin{equation}\label{run:gravityfour}
 \|g_\chi-g_s\|_{L^2_d H^4_\omega}\le C_s k\,.
\end{equation}
\begingroup\RevisionInk{}By Step~3 of Lemma~\ref{lem:newregular}, the first variation is bounded by~$C_s G_0(x)$ in~$L^2_dH^4_\omega\cap H^1_d H^3_\omega$ along~$\Psi_s+\theta x$, including the centrifugal term. Integrate in~$\theta$ and use~\eqref{eq:field-trace} with~$(4,3)$ and~$G_0(x)\le C_s k$ to obtain~\eqref{run:gravityfour} and\endgroup{}
\begin{equation}\label{eq:gravity-gradient-four}
 \|D_a(g_\chi-g_s)\|_{L^2_d H^3_\omega}
    +\sup_d\|(g_\chi-g_s)(d)\|_{H^{7/2}_\omega}\le C_s k\,.
\end{equation}

\subsection{The depth derivative of the material shear}
\label{sec:direct-shear}

On the fixed collar~$0<d<D=h_c$ write~$\mathcal B=L^2_dL^\infty_\omega$ and~$\mathcal B(E)=L^2(E;L^\infty_\omega)$ for a set of depths~$E$. Recall~$n=n_a$, $\mathsf T=F\Pi_a$, $j=|\operatorname{cof}F\,n|$ and~$N=(\operatorname{cof}F)n/j$. Set
\begin{equation*}
 \mathsf T^+=(\mathsf T^\top\mathsf T)^{-1}\mathsf T^\top\,,\qquad
 v=\mathsf T^+Fn\,,\qquad Fn=\mathsf T v+(J/j)N\,,
\end{equation*}
where the inverse acts on~$n^\perp$. The reference value is~$v_s=\mathsf T_s^+ F_s n$. With this convention the tangent vector in~\eqref{eq:q-normalized} is~$v/J$. We prove, for every~$\eta>0$ and sufficiently small~$k$,
\begin{equation}\label{shear:entire}
 \sup_{t\le T}\Big(\|v-v_s\|_\infty+
    \|\sqrt d\,\partial_d(v-v_s)\|_{\mathcal B}\Big)^2
 \le C_{s,\eta}e+\eta G_T\,.
\end{equation}
\begingroup\RevisionInk{}The constants are independent of~$T$. Take~$e>0$ by uniqueness.\endgroup{}

\paragraph{The shear equation.}
Let~$V=P_m W=\chi_t$, $L_V=DVF^{-1}$ and~$S_V=C_\chi DV$. We now use the traction~$Q_V=S_V n=j\sigma(L_V)N$ of the meridional velocity. The traction~$Q$ of~$Z$ enters~\eqref{mid:volterra} through~$Q_*=Q+uP$. The balance laws for~$Q_V$ and~$Q$ have opposite signs for~$f$, in agreement with~$V=P_mY-Z$. Reflection in a meridian plane preserves~$\chi$, the viscosity tensor and~$f$. Apply the meridional projection to~\eqref{loc:actual} and use~$\partial_r=-\partial_d$ to obtain
\begin{align}
 (Q_V)_d&=2Q_V/r+r^{-1}\operatorname{div}_{\mathbb S^2}(S_V\Pi_a)
            -f-\bar R P_m(W_t+\mathfrak b)\,,\label{shear:q}\\
 \mathfrak b&=2\varpi L_zW+\varpi'L_z\chi+\Omega_\chi L_zW\,.\notag
\end{align}
\begingroup\RevisionInk{}Here the meridional projection acts on the full product~$\Omega_\chi L_zW$. Differentiating~$\mathsf T^\top(Fn-\mathsf T v)=0$ with~$F_t=L_VF$ gives\endgroup{}
\begin{equation}\label{eq:material-shear-evolution}
 v_t=(J/j)\mathsf T^+(L_V+L_V^\top)N=B Q_V\,,\qquad
 B=\frac{J}{\mu j^2}\mathsf T^+\,.
\end{equation}
Since~$\mathsf T^+N=0$, the term~$P N\otimes N/\nu$ in~\eqref{eq:mid-recovery} makes no contribution to~$v_t$.

For~$d\le L(t)$, the remaining terms in~\eqref{eq:mid-recovery} are bounded by~$C_s j_{\rm src}(t)$. For~$L(t)\le d\le D_0$ use~$j_d(t)$ from the proof of~\eqref{delay:front}. On~$D_0\le d<D$ repeat the proof of~\eqref{delay:deep} with a fixed cutoff~$\zeta$ equal to one there and supported in~$D_0/2<d<D+\epsilon<R_*$. In particular we estimate~$Q_n=\Delta_n(C_\chi DZ\,n_a)$ before recovering~$DV$. Since~$|\zeta'|+1/d$ is bounded on the support, the differentiated traction equation gives
\begin{equation*}
 \|\partial_d(\zeta Q_n)\|_{A,2}
 \le C_s k A^{-p/2}(1+n a_n)\,,\qquad
 a_n=\min(1,(n/N_*)^{-3})\,,\qquad N_*=A^{1/q_1}\,.
\end{equation*}
The trace estimate in the proof of~\eqref{delay:deep} now gives a sum bounded by
\begin{equation*}
 C_s k A^{-p/2}\sum_n \big(n\sqrt{a_n}+n^{3/2}a_n\big)
 \le C_s' k A^{-p/2}N_*^{3/2}
\end{equation*}
by~\eqref{eq:angular-band-sum}. The tangential columns have the same bound by~\eqref{eq:time-angular-interp} and the trace estimate for~$Z$. Use the reconstruction preceding~\eqref{eq:mid-recovery} for~$L_Z$, then~$DV=(L_{P_mY}-L_Z)F$ and~\eqref{eq:true-inertial-five} for~$L_{P_mY}$. With the factor~$\sqrt A$ for the time integral, we obtain
\begin{equation}\label{eq:shear-fixed-annulus}
 \int_{I_A}\|DV\|_{L^\infty(D_0\le d<D)}\,dt
 \le C_s k A^{-1/(2m)+3/(2q_1)}\,.
\end{equation}
Since~$q_1>3m$, there is a fixed~$\delta>0$ such that for every~$S>1$,
\begin{equation*}
 \int_0^T\|v_t\|_\infty\,dt
 \le C_s\sqrt S\left(\int_0^{\min(S,T)}\|DW\|_\infty^2\,dt\right)^{1/2}
       +C_s k(1+S)^{-\delta}\,.
\end{equation*}
To estimate the tail, we use~\eqref{eq:common-source-weight} and sum~\eqref{delay:deep} and~\eqref{eq:shear-fixed-annulus} over the dyadic intervals meeting~$[S,T]$. Put~$L_h=\int_0^T\|DV\|_{L^\infty(W_h\times\mathbb S^2)}\,dt$ for the dyadic layers~$W_h$ of the collar. By~\eqref{delay:fixedvariation} and the same argument on the positive annulus,
\begin{equation}\label{eq:shear-time-length}
 \left(\int_0^T\|v_t\|_\infty\,dt\right)^2+\sup_h L_h^2
 \le C_{s,\eta}e+\eta G_T\,.
\end{equation}
For layers crossing~$D_0$ use~$W_h\cap(0,D_0)\subset W_{D_0}$ and~\eqref{eq:shear-fixed-annulus} above~$D_0$. First take~$S$ large and then the coefficient of~$G_T$ in~\eqref{eq:full-lip-new} small compared with~$\eta/S$. This proves the bound for~$v-v_s$ in~\eqref{shear:entire} since the initial difference is bounded by~$C_s\sqrt e$.
\begingroup\RevisionInk{}\paragraph{Uniform control of the gradient.}
On the collar integrate~$F_t$ on each fixed layer before taking the supremum over layers. By~\eqref{eq:shear-time-length} and~\eqref{axis:initial}, $\sup_t\|F-F_s\|_{L^\infty(d<D)}\le C_s\sqrt e+\sup_h L_h$. On a neighborhood of the complement compactly contained in~$\operatorname{int} K_*$, cutoff interpolation between~\eqref{att:length} and~\eqref{eq:geometryfront} gives a~$C^1$ bound of~$C_s L_x^{1/8}k^{7/8}$ via~$H^{11/4}$. Since the displacement has zero mass mean, its supremum is bounded by a constant times the supremum of its gradient. Taking the coefficients of the geometric bound sufficiently small, we obtain
\begin{equation}\label{eq:wholechartfirst}
 \sup_{t\le T}\|x(t)\|_{C^1}^2\le C_{s,\eta}e+\eta G_T\qquad(\eta>0)\,.
\end{equation}\endgroup{}
\paragraph{Terms integrable on each layer.}
\begingroup\RevisionInk{}By~\eqref{eq:material-shear-evolution},
\begin{equation*}
 B_d Q_V=(J_d/J)v_t+J\partial_d\big(\mathsf T^+/(\mu j^2)\big)Q_V .
\end{equation*}
Since~$\sup_t\|\sqrt d\,J_d/J\|_{\mathcal B}\le C_s$ by~\eqref{loc:stronggeometry} and~\eqref{loc:mixed-column}, the first term with weight~$\sqrt d$ is bounded by~$C_s\int_0^T\|v_t\|_\infty\,dt$ in~$L^1_t\mathcal B$. The mixed column identity bounds the second by~$C_s(1+|\Omega F|)|DV|$, where~$\Omega$ denotes the three rotations on Cartesian components. This also bounds curvature and derivatives of coefficients and frames in~$B r^{-1}\operatorname{div}_{\mathbb S^2}(S_V\Pi_a)$. For each such term~$Z_0$,\endgroup{}
\begin{equation}\label{eq:shear-shell-product}
 \int_0^T\|\sqrt d\, Z_0\|_{\mathcal B(W_h)}\,dt
 \le C_s\sqrt h\,L_h\sup_t\|1+|\Omega F|\|_{\mathcal B(W_h)}
 \le C_s'\sqrt h\,L_h\,.
\end{equation}
In the last step use~$H^2(\mathbb S^2)\hookrightarrow L^\infty(\mathbb S^2)$ and~\eqref{eq:geometryfront}. Squaring and summing the bounds for the integrals over the layers gives at most~$C_s(\sum_h h)\sup_h L_h^2$.

\paragraph{Time derivatives in the stress and inertia.}
The remaining angular terms are of type~$B_1\Omega DV$. The acceleration gives~$-B\bar R P_m W_t$. In both cases the integrand is~$B_1\partial_t Z_1$, with
\begin{equation*}
 Z_1=\Omega(F-F_s)\quad\hbox{or}\quad Z_1=\bar R P_m W\,,
 \qquad |B_1|\le C_s\,,\qquad |\partial_t B_1|\le C_s|DV|\,.
\end{equation*}
The last bound follows from~$F_t=DV$ and the smooth dependence on~$F$ of all the coefficients occurring here. For any~$0<\epsilon<1$, interpolation of~\eqref{att:length} with~\eqref{eq:geometryfront} gives
\begin{align}
 \sup_t\|F-F_s\|_{\mathcal A^{2+\epsilon}}
 &\le C_s L_x^{(1-\epsilon)/3}k^{(2+\epsilon)/3}
 \le C_s' k\lambda_0^{(1-\epsilon)/[6(m+1)]}\,.\label{eq:shear-interpolated}
\end{align}
The embedding of~$H^{1+\epsilon}(\mathbb S^2)$ into~$L^\infty$ and the observation following~\eqref{att:length} give the required bound for the first choice of~$Z_1$ in~$\mathcal B$. For the second choice we use~$\|\bar R P_m W\|_{\mathcal B}\le C_s B_2(W)$ and~\eqref{eq:entry-velocity}. In either case
\begin{equation*}
 \sup_{t\le T}\|Z_1(t)\|_{\mathcal B}^2\le C_{s,\eta} e+\eta G_T\,.
\end{equation*}

For later use let~$0\le t_1\le t\le T$ and let~$K(t,u)$ be either one or~$\exp(-\int_u^t a(v)\,dv)$, with~$c_s d^m\le a(v,d,\omega)\le C_s d^m$. Integration by parts in~$u$ gives
\begin{align}
 \int_{t_1}^t K B_1\partial_u Z_1\,du
 &=\big[K B_1 Z_1\big]_{u=t_1}^{u=t}
   -\int_{t_1}^t K(\partial_u B_1)Z_1\,du\notag\\
 &\quad-\int_{t_1}^t (\partial_u K) B_1 Z_1\,du\,.\label{eq:shear-time-integral}
\end{align}
\begingroup\RevisionInk{}On~$W_h$ use~\eqref{eq:shear-shell-product} with~$|Z_1|$ in place of~$1+|\Omega F|$ and~$|\partial_u K|\le C_s h^m e^{-c_s(t-u)h^m}$, of bounded time integral. Thus the weighted~$\mathcal B(W_h)$ norm of all terms is at most~$C_s\sqrt h(1+L_h)\sup_u\|Z_1(u)\|_{\mathcal B}$. Sum the squares using~$\sum_h h<\infty$, keeping the time supremum outside the depth norm.\endgroup{}

\paragraph{The lower-order terms and the tangential force.}
From~\eqref{loc:actual}, $|\varpi'|\le C_s\|W\|_H$ and~$|\Omega_\chi|\le C_s\|DW\|_\infty$. Therefore
\begin{align*}
 \int_0^T\|\bar R P_m\mathfrak b\|_{\mathcal B}\,dt
 &\le C_s\int_0^T(\|w\|_\infty+\|W\|_H)\,dt\\
 &\quad+C_s\|DW\|_{L^2_tL^\infty}\|w\|_{L^2_tL^\infty}\,.
\end{align*}
The first line is bounded by~$C_s k(\lambda_0^{1/[(m+1)(2m+3)]}+\lambda_0^{1/[2(m+1)]})$ by~\eqref{pul:data-velocity} and~\eqref{eq:velocity-length}. Use~\eqref{eq:full-lip-new} and the uniform physical~$H^2$ embedding in the second line. The square of the resulting bound is at most~$C_{s,\eta}e+\eta G_T$.

\begingroup\RevisionInk{}For~$\tau_i=e_i\times n$, $\Omega_i=r\tau_i\cdot D$ put~$b_i=\bar R\Omega_i U=r(F\tau_i)\cdot f$ and~$f_T=\bar R F^{-\top}\Pi_a DU$. Then~$|B f|+|f_T|\le C_s\sum_i|b_i|$ since~$\mathsf T^\top F^{-\top}=\Pi_a=\sum_i\tau_i\otimes\tau_i$. By~\eqref{eq:att-shell}, $d\bar R\le C_s d^m$ gives~$\|d b_i\|_{A,2}\le C_s k A^{-p/2}$. Write~$b_i=\Omega_i(\bar R U)-(\Omega_i\log b_s)\bar R U$ in~\eqref{eq:II} to get~$\|b_i\|_{A,\mathcal A^2}\le C_s k A^{-z/2}$. In~\eqref{loc:normal-column} put~$d$ on the low norm, giving~$\|\sqrt d\,b_i\|_{\mathcal B}^2\le C\|d b_i\|_2\|b_i\|_{\mathcal A^2}$ at each time. Thus
\begin{equation*}
 \int_{I_A}\|\sqrt d\, b_i\|_{\mathcal B}\,dt
 \le C\sqrt A\,\|d b_i\|_{A,2}^{1/2}\|b_i\|_{A,\mathcal A^2}^{1/2}
 \le C_s k A^{-(p+z-2)/4}.
\end{equation*}
Since~$p+z>2$, the sum over~$A\ge A_0$ is bounded by~$C_s k A_0^{-(p+z-2)/4}$. On the preceding intervals, $|b_i|\le C_s|f|$ and the angular Sobolev embedding give the bound~$C_s\sqrt{A_0\bar Q_T}$. Choose~$A_0$ large and then the tolerance in~\eqref{eq:truepositive} small. This yields\endgroup{}
\begin{equation}\label{eq:shear-tangent-body}
 \left(\int_0^T\|\sqrt d\, f_T\|_{\mathcal B}\,dt\right)^2
 +\left(\int_0^T\|\sqrt d\, B f\|_{\mathcal B}\,dt\right)^2
 \le C_{s,\eta}e+\eta G_T\,.
\end{equation}

Finally integrate~$\partial_d(B Q_V)$ from zero to~$t$ using~\eqref{shear:q} and~\eqref{eq:shear-time-integral} with~$K=1$. The initial value satisfies~$\|\sqrt d\,\partial_d(v(0)-v_s)\|_{\mathcal B}\le C_s\sqrt e$ by the smooth Gram formula, \eqref{axis:initial}, \eqref{loc:mixed-column} and~\eqref{loc:normal-column}. Adding the preceding bounds with smaller tolerances proves~\eqref{shear:entire}.

We first obtain these identities in the sense of distributions in space and time on compact annuli of positive depth. There~$F_t=DV$, $\Omega F_t=\Omega DV$ and~$\bar R W_t$ are locally square integrable, with the initial traces supplied by the strong solution. The coefficients are absolutely continuous in time on almost every ray, so~\eqref{eq:shear-time-integral} follows from the scalar product rule componentwise. The bounds are independent of the lower depth cutoff. Taking increasing unions of annuli in the squared depth integrals and using the continuous material traces gives the estimates at every time.

\paragraph{Damping of the normal component.}
Let~$H$ and~$H_s$ be the material enthalpies, $\rho_m=\bar R/J$, $g=(\nabla\Phi)\circ\chi$ and~$b=\partial_d\chi=-Fn$. Set
\begin{equation*}
 R=\gamma\log(J/J_s)-c_J\log(j/j_s)\,,\qquad
 c_J=2\mu\gamma/\nu\,,\qquad b_N=N/j\,.
\end{equation*}
The determinant and area identities preceding~\eqref{eq:comp-normal} give
\begin{equation*}
 R_t=\frac{\gamma}{\nu}\big(\lambda\operatorname{tr}L_V+2\mu N\cdot L_V N\big)
      =\frac{\gamma}{\nu} b_N\cdot Q_V\,.
\end{equation*}
Recall~$P=\pi-q$ and~$P_d=\rho_m U_d$. The decomposition~$f=-jNP_d+f_T$ preceding~\eqref{mid:volterra} gives~$b_N\cdot f=-P_d+b_N\cdot f_T$. Hence~\eqref{shear:q} implies
\begin{align}
 (R_d)_t&=\frac{\gamma}{\nu} P_d+\mathcal R\,,\label{eq:height-time}\\
 \mathcal R&=\frac{\gamma}{\nu}\left((b_N)_d\cdot Q_V+
 b_N\cdot\left(\frac{2Q_V}{r}+\frac{\operatorname{div}_{\mathbb S^2}(S_V\Pi_a)}r
           -f_T-\bar R P_m(W_t+\mathfrak b)\right)\right).\notag
\end{align}
For either kernel of~\eqref{eq:shear-time-integral} we have
\begin{equation}\label{eq:height-remainder}
 \sup_{0\le t_1\le t\le T}
 \left\|\sqrt d\int_{t_1}^t K(t,u)\mathcal R(u)\,du\right\|_{\mathcal B}^2
 \le C_{s,\eta}e+\eta G_T\,.
\end{equation}
Indeed~$b_N$ depends only on the two tangent columns. Thus~$|(b_N)_d|\le C_s(1+|\Omega F|)$, $|(b_N)_t|\le C_s|DV|$. Estimate~\eqref{eq:shear-shell-product} applies to the first two products and the derivatives of the stress coefficients. For~$\Omega DV$ and~$\bar R P_m W_t$ use~\eqref{eq:shear-time-integral}, and for~$f_T$ and~$\bar R P_m\mathfrak b$ use their absolute integrals above.

Since~$H=H_s(J_s/J)^{1/(m-1)}$ and~$U_d=H_d+g\cdot b$, differentiation gives
\begin{align}
 (R_d)_t+aR_d&=\mathcal R+\mathcal F\,,\qquad
 a=\frac{\rho_m H}{(m-1)\nu}\asymp d^m\,,\label{eq:height-damping}\\
 \mathcal F&=\frac{\gamma\rho_m}{\nu}
  \left(\frac{H}{H_s}(H_s)_d+g\cdot b\right)
          -c_J a\,\partial_d\log(j/j_s)\,.\notag
\end{align}
Here~$\gamma\partial_d\log(J/J_s)=R_d+c_J\partial_d\log(j/j_s)$ accounts for both the damping and the last term.

To estimate the area derivative, differentiate the smooth function~$\log j$ of the two tangent columns, subtract its reference derivative and use~\eqref{loc:mixed-column}. For a fixed~$0<\epsilon<1$ this gives
\begin{align}
 &\|\partial_d(\mathsf T-\mathsf T_s)\|_{\mathcal B}
 +\|\partial_d(N-N_s)\|_{\mathcal B}
 +\|\partial_d\log(j/j_s)\|_{\mathcal B}\notag\\
 &\qquad\le C_s\big(\|F-F_s\|_\infty+\|F-F_s\|_{\mathcal A^{2+\epsilon}}\big)
 \le (C_{s,\eta}e+\eta G_T)^{1/2}\label{eq:height-tangent}
\end{align}
\begingroup\RevisionInk{}uniformly by~\eqref{eq:shear-interpolated} and~\eqref{eq:wholechartfirst}. The kernel estimate in the proof of~\eqref{eq:potential-increments} gives~$\|g-g_s\|_\infty\le C_s\|x\|_{C^1}$.\endgroup{}
To recover the normal column use
\begin{equation}\label{eq:normal-column-recovery}
 Fn=\mathsf T v+\frac{J_s}{j_s}
     \exp(R/\gamma)(j/j_s)^{c_J/\gamma-1}N\,.
\end{equation}
On an annulus~$d_0\le d\le D$, the direct estimate contains a factor~$d_0^{-1}$ which diverges as~$d_0\downarrow0$. Indeed, estimating the first term of~$\mathcal F/a$ by~$C_s\|x\|_{C^1}/d$ gives the divergent integral~$\int_0^D d^{-1}\,dd$ in the square of the weighted norm. We use the decay of the pressure difference to obtain an estimate on the entire collar.

\paragraph{The critical weight at the free surface.}
We prove
\begin{equation}\label{shear:allheight}
 \sup_{t\le T}\|\sqrt d\,R_d(t)\|_{\mathcal B}^2
 +\sup_{t\le T}\|\sqrt d\,\partial_d[(F-F_s)n](t)\|_{\mathcal B}^2
 \le C_{s,\eta}e+\eta G_T\,.
\end{equation}
The term with~$\partial_d\log(j/j_s)$ in~\eqref{eq:height-damping} already has the required regularity. To estimate the other term we separate the pressure difference~$P$ from a difference of inward averages.

Recall~$H=m\pi/\rho_m$ and~$q_d=-\rho_m g\cdot b$. Put~$L_0=\partial_d\log(H_s/d)$, which is bounded by the reference profile assumptions. At equilibrium~$q_s=\pi_s$ and~$m\pi_s(1/d+L_0)-(q_s)_d=0$. Thus
\begin{align}
 \rho_m\left(\frac H{H_s}(H_s)_d+g\cdot b\right)
 &=m\pi(1/d+L_0)-q_d\notag\\
 &=\frac{mP}d+\frac{m(q-q_s)}d-(q-q_s)_d
                 +m(\pi-\pi_s)L_0\,.\label{shear:subtract}
\end{align}
We have~$|\pi-\pi_s|\le C_s k d^m$ by the determinant formula. We claim that for some~$\beta,\sigma>0$,
\begin{equation}\label{shear:osc}
 \left|d^{1-m}\left(\frac{m(q-q_s)}d-(q-q_s)_d\right)\right|
 \le C_s k\big(d^\beta+(1+t)^{-\sigma}\big)\,.
\end{equation}

\begingroup\RevisionInk{}By~\eqref{eq:q-normalized} and~$Fn=\mathsf T v+(J/j)N$,
\begin{equation*}
 a_q=d^{1-m}q_d=b_m\left(\frac{N\cdot g}{j}+\frac vJ\cdot k_t\right),
 \qquad b_m=\bar R/d^{m-1},\qquad k_t=\mathsf T^\top g
\end{equation*}
where~$t$ on~$k_t$ denotes the tangent component. With~$\Delta a_q=a_q-a_{q,s}$ the expression in~\eqref{shear:osc} before taking absolute values is~$m\int_0^1 y^{m-1}(\Delta a_q(yd)-\Delta a_q(d))\,dy$.

For~$h_\Delta=b_m(N\cdot g/j-N_s\cdot g_s/j_s)$, \eqref{loc:mixed-column}, \eqref{eq:geometryfront} and~\eqref{eq:gravity-gradient-four} give~$\|\partial_d h_\Delta\|_{\mathcal B}\le C_s k$ by the product rule. Indeed, the differences of the tangential columns and of the fields are~$O_s(k)$ in the supremum norm, and their depth derivatives are~$O_s(k)$ in~$\mathcal B$. Thus the increment of this term is bounded by~$C_s k\sqrt d$. In the second term the difference of~$v/J$ is multiplied by~$k_{t,s}=O_s(d)$, so the product is bounded by~$C_s k d$. The remaining term~$b_m(v/J)\cdot(k_t-k_{t,s})$ is bounded by~$C_s k(\sqrt d+(1+t)^{-\sigma})$ at all depths up to~$d$ by~\eqref{eq:sharp-tangent-field} from the surface trace of~$U$ and~\eqref{eq:sharp-surface-Lq}, with~$\sigma=3(m+1)/(m(5m+9))$. Hence~\eqref{shear:osc} holds with~$\beta=1/2$ using no depth derivative of~$v/J$.\endgroup{}

\paragraph{The normalized pressure at depths greater than~$L(t)$.}
For any fixed~$C_0>0$ we prove that, for some~$\sigma'>0$,
\begin{equation}\label{shear:deepP}
 \frac{|P(t,d,\omega)|}{d^m}\le C_{s,C_0} k(1+t)^{-\sigma'}
 \qquad\big(C_0(1+t)^{-1/q_1}\le d<D\big)\,,
\end{equation}
where~$q_1=6/(p-z)>3m$ is the exponent of Sect.~\ref{sec:common-ray}. Let~$U_P=P/d^m$. Since~$P(t,0)=0$ and~$P_d=\rho_m U_d$, Cauchy--Schwarz and~\eqref{eq:att-shell} give
\begin{align}
 \|U_P(t,d)\|_{2,\omega}
 &\le C_s d^{-m}\left(\int_0^d y^{m-2}\,dy\right)^{1/2}
           \|y^{m/2}U_y\|_{L^2((0,d)\times\mathbb S^2)}\notag\\
 &\le C_s' k(1+t)^{-p/2}d^{-(m+1)/2}\,.\label{eq:height-pressure-low}
\end{align}
For the high angular frequencies we use the two estimates
\begin{equation}\label{eq:height-pressure-high}
 \|U_P(t)\|_{\mathcal A^3}\le C_s k\,,\qquad
 \|\partial_d U_P(t)\|_{\mathcal B(W_h)}\le C_s k h^{-1/2}\,.
\end{equation}
\begingroup\RevisionInk{}For~\eqref{eq:height-pressure-high} use smooth composition with~$J$ for~$(\pi-\pi_s)/d^m$ and apply~\eqref{eq:geometryfront}, \eqref{run:gravityfour} to the three angular derivatives of~$\Delta a_q$. As in the estimate of~$H_m$ after~\eqref{eq:q-regular-slope}, averaging~$\Delta a_q$ is bounded by~$\int_0^1 y^{m-3/2}\,dy$ in~$\mathcal A^3$ and~$1/m$ in supremum. Thus~$\|(q-q_s)/d^m\|_{\mathcal A^3}+\|U_P\|_\infty\le C_s k$. Apply~\eqref{eq:ray-static-gradient} to~$\partial_d U_P=d^{-m}\rho_m U_d-mU_P/d$.

On~$W_h$ let~$U_n=\Delta_n U_P$. By~\eqref{eq:height-pressure-high}, Bernstein and~\eqref{eq:rotation-moment}, the~$\mathcal B(W_h)$ norms of~$U_n,\partial_d U_n$ are at most~$C_s k n^{-2},C_s k h^{-1/2}$. Averaging~$|U_n|^2$ in depth and integrating its derivative gives~$\|U_n\|_\infty\le C_s k(h^{-1/2}n^{-2}+h^{-1/4}n^{-1})$. Sum above~$M$ with~$h\asymp d$ and use~\eqref{eq:height-pressure-low} below~$M$. On the range in~\eqref{shear:deepP},
\begin{equation*}
 \|U_P(t,d)\|_\infty\le C_{s,C_0}k\left(M(1+t)^{-p/2+(m+1)/(2q_1)}
 +(1+t)^{1/(2q_1)}M^{-2}+(1+t)^{1/(4q_1)}M^{-1}\right).
\end{equation*}
Take~$M\asymp(1+t)^{1/(2q_1)}$. Since~$2p q_1>2m+5$ by~$q_1>3m$, this gives~$\sigma'=1/(4q_1)$.\endgroup{}

\paragraph{Integration up to the vacuum boundary.}
Set~$\Lambda=\sup_{t\le T}\|x(t)\|_{C^1}$ and fix~$0<b_*<\min(\delta_2,\sigma,\sigma',1)$, with~$\delta_2$ from~\eqref{eq:common-source-weight}. We first record the pressure estimate for any~$0\le S\le t\le T$,
\begin{align}
 |U_P(t,d,\omega)|
 &\le C_s\big(\|x(S)\|_{C^1}+k(1+S)^{-b_*}\big)
          e^{-c_s(t-S)d^m}+C_s k(1+t)^{-b_*}\,.\label{shear:allP}
\end{align}
For~$d\le L(t)=D_0(1+t)^{-1/q_1}$ integrate~\eqref{mid:evol} at this fixed label. The static comparison in the proof of~\eqref{delay:fixedvariation} bounds the initial term by~$C_s\|x(S)\|_{C^1}e^{-c_s(t-S)d^m}$. In the source integral divide the interval at~$(t+S)/2$. On the first part use~$e^{-c_s(t-u)d^m}\le e^{-c_s(t-S)d^m/2}$, and on the second use~$1+u\ge(1+t)/2$. The bound~\eqref{eq:common-source-weight} for~$j_{\rm src}$ gives the two terms with~$k$, after decreasing~$c_s$. For~$d>L(t)$ apply~\eqref{shear:deepP} with~$C_0=D_0$. For~$S\ge2$ the coefficient~$\|x(S)\|_{C^1}$ in~\eqref{shear:allP} can also be bounded by~$C_{s,S,\varepsilon}\sqrt e+C_s\sqrt{S\varepsilon G_T}$ by~\eqref{eq:full-lip-new} as in the proof of~\eqref{delay:fixedvariation}.

Write~$\mathcal F_1=\mathcal F+c_J a\,\partial_d\log(j/j_s)$. The determinant formula, the bound on~$g-g_s$ after~\eqref{eq:height-tangent} and the cancellation at equilibrium give~$|\mathcal F_1|\le C_s d^{m-1}\Lambda$. On the other hand, \eqref{shear:subtract}, \eqref{shear:osc} with~$\beta=1/2$ and~\eqref{shear:allP} with~$S=0$ yield
\begin{equation*}
 |\mathcal F_1|\le C_s k d^{m-1}
       \big(e^{-c_s t d^m}+\sqrt d+(1+t)^{-b_*}\big)\,.
\end{equation*}
Here~$|\pi-\pi_s|\le C_s k d^m$ and~$\Lambda\le k$. Taking the geometric mean retains both the small factor from~\eqref{eq:wholechartfirst} and a positive power of depth or time.

Let~$\theta=b_*/2$ and~$K(t,u)=\exp(-\int_u^t a(v)\,dv)$. Choose~$c>0$ below the exponential rates in the bound on~$K$ and the geometric mean. For~$y=t d^m$, the three resulting terms satisfy
\begin{equation}\label{eq:height-integral}
 \left|\int_0^t K(t,u)\mathcal F_1(u)\,du\right|
 \le \frac{C_s\sqrt{k\Lambda}}d
          \big(y e^{-cy}+d^{1/4}+d^{m\theta}\big)\,.
\end{equation}
\begingroup\RevisionInk{}Indeed the product of exponentials is at most~$e^{-ctd^m}$ and the kernel~$d^m K$ has bounded mass. For the time power set~$s=u d^m$ and bound~$\int_0^y e^{-c(y-s)}s^{-\theta}\,ds\le(1-\theta)^{-1}+c^{-1}$ by splitting at one. Thus, for each fixed~$t>0$, the square of the~$\mathcal B$ norm of the convolution multiplied by~$\sqrt d$ is bounded by
\begin{equation*}
 C_s k\Lambda\left(\frac1m\int_0^\infty y e^{-2cy}\,dy
             +\int_0^D(d^{-1/2}+d^{2m\theta-1})\,dd\right)\le C_s' k\Lambda\,.
\end{equation*}
We have made the change of variables to~$y$ only in the first integral. At the initial time the convolution vanishes.\endgroup{}

\begingroup\RevisionInk{}Integrate~\eqref{eq:height-damping} from zero. The weighted initial norm is at most~$C_s\sqrt e$ by~\eqref{axis:initial}, \eqref{loc:normal-column} and~\eqref{loc:mixed-column}, using~$E_3(x(0))$ for tangent columns. For the area term use
\begin{equation*}
 \sup_{d,\omega}\sqrt d\,a(u)K(t,u)\le C_s\sup_{0<d<D}d^{m+1/2}e^{-c_s(t-u)d^m}
 \le C_s'(1+t-u)^{-1-1/(2m)}
\end{equation*}
by scaling~$(t-u)d^m$ for~$t-u\ge1$ and bounded depth otherwise. Its finite time integral and Minkowski give~$C_s\sup_u\|\partial_d\log(j/j_s)(u)\|_{\mathcal B}$, controlled by~\eqref{eq:height-tangent}. On~$W_h$ the kernel is at most~$C_s h^{m+1/2}e^{-c_s(t-u)h^m}$, gaining~$\sqrt h$ on integration. Use~\eqref{eq:height-remainder} with~$t_1=0$ for~$\mathcal R$. For the bound following~\eqref{eq:height-integral}, Young and~\eqref{eq:wholechartfirst} with reduced tolerance give~$C_s k\Lambda\le\varepsilon k^2/2+C_{s,\varepsilon}\Lambda^2\le C_{s,\varepsilon}'e+\varepsilon G_T$ for any~$\varepsilon>0$. This proves the first bound of~\eqref{shear:allheight}. Differentiate~\eqref{eq:normal-column-recovery} and subtract at equilibrium. Use this bound, \eqref{shear:entire} and~\eqref{eq:height-tangent} for differentiated differences and~$C_s\Lambda$ for the others, reducing tolerances by the fixed reconstruction constants.\endgroup{}

\subsection{A pointwise bound for the velocity gradient on the ball}
\label{r4:envsection}

On the interval of Theorem~\ref{thm:main} take~$k^2=e+G_T$ sufficiently small. Let~$V=P_m W=\chi_t$ and~$C=C_\chi=C(F)$. With~$\kappa(t,d)=d^m e^{-c_0 t d^m}$ as in~\eqref{delay:front}, there exist a nonnegative scalar function~$J_a$ of time alone and~$\delta>0$ such that for almost every time, simultaneously at all material labels,
\begin{equation}\label{d3:global-gradient}
 \begin{aligned}
 |D_aV|+|C_t|&\le J_a(t)+ C_s k\,\mathbf 1_{\rm collar}\kappa(t,d)\,,\\
 \int_0^T(1+t)^\delta J_a(t)\,dt&\le C_s k\,.
 \end{aligned}
\end{equation}
\begingroup\RevisionInk{}Let~$O_+$ be a fixed neighborhood of~$K_*$ compactly contained in~$B$, as in Sect.~\ref{round:forward}. Take~$J_a=C_s(j_{\rm abs}+j_++j_c)$, using~\eqref{delay:front} up to~$D_0$, $j_+=\sup_{D_0\le d<h_c,\omega}|D_aV|$, and~$j_c=C_s\|w\|_{H^3(\chi(O_+))}$ on~$K_*$ and a slightly larger neighborhood by interior embedding. Since~$C_t=DC(F)[D_aV]$, this covers~$B$. The last two time integrals over~$I_A$ are bounded by~$C_s k A^{-1/(2m)+3/(2q_1)}$ and~$C_s\sqrt{AE_*(A-1)}\le C_s k A^{(1-p)/2}$ by~\eqref{eq:shear-fixed-annulus} and~\eqref{eq:fullcoretail}. Sum dyadically with~$\delta>0$ below the exponent in~\eqref{delay:front} and both decay powers. This proves~\eqref{d3:global-gradient}.\endgroup{}

\section{Stresses and traces on a material collar}\label{sec:collar-tools}

\begingroup\RevisionInk{}\subsection{Angular cutoffs and smooth coefficients}
\begin{lemma}\label{lem:r5-formed-pressure}
Smooth low-frequency angular cutoffs~$S_j$ and their dyadic differences~$\Delta_j$ for simultaneous rotations act boundedly on~$L^\infty$ uniformly in~$j$. Let~$C_{\ge j}=(\mathrm{Id}-S_j)C$ denote the smooth high-frequency tail of a coefficient~$C$. Then
\begin{equation}\label{eq:fixed-coefficient-tail}
 \|\Delta_j C\|_\infty+\|C_{\ge j}\|_\infty
 \le C_q j^{-q}\sum_{|I|\le q}\|\mathcal R_I C\|_\infty\qquad(q=3,4)
\end{equation}
\end{lemma}
\begin{proof}
The first assertion is~\eqref{eq:rotation-moment} with exponent zero. Write~$\Lambda=1-\sum_i\mathcal R_i^2$. The rescaled annular symbols of~$j^{2r}\Delta_j\Lambda^{-r}$, $r=1,2$, have uniformly bounded derivatives through order four. Hence the absolute integrals of their kernels are uniformly bounded. Apply this to~$\Lambda^2 C$ for~$q=4$. For~$q=3$ apply the case~$r=1$ to~$\Lambda C$, subtracting its value at the identity rotation. On high bands the kernel has zero mean and first moment~$O(j^{-1})$. The lowest bands are bounded directly. Dyadic summation gives the tail.
\end{proof}\endgroup{}

\begingroup\RevisionInk{}\subsection{The reference pressure form}
Use~$O_b=\{0<d<b\}$ on the collar and let~$V_b$ consist of~$H^1(O_b;\mathbb R^3)$ fields with zero trace at~$d=b$, free at~$d=0$. Take~$\chi^\#=\Psi_s$, $\rho^\#=s$ and~$H^\#=h(s)$.\endgroup{}
Write~$\Omega_b^\#=\chi^\#(O_b)$, $p^\#=P(\rho^\#)$ and put~$u^p=u\circ(\chi^\#)^{-1}$ in this paragraph. For~$u,\phi\in H^1(O_b;\mathbb R^3)$ define
\begin{equation*}
 b^\#(u,\phi)=\int_{\Omega_b^\#}h'(\rho^\#)
            \operatorname{div}(\rho^\#u^p)
            \operatorname{div}(\rho^\#\phi^p)\,dy\,.
\end{equation*}
For~$u\in H^1(O_b;\mathbb R^3)$ and~$\phi\in V_b$, the pressure form in physical variables satisfies
\begin{equation}\label{eq:pressure-positive}
 \begin{aligned}
 &\int_{\Omega_b^\#}p^\#
       \big((\gamma-1)\operatorname{div}u^p\operatorname{div}\phi^p+
                      \operatorname{tr}(Du^p D\phi^p)\big)\,dy\\
 &\qquad=b^\#(u,\phi)
          +\int_{\Omega_b^\#}\rho^\# D^2 H^\#[u^p,\phi^p]\,dy\,.
 \end{aligned}
\end{equation}
\begingroup\RevisionInk{}Write~$U=u^p$, $V=\phi^p$ and suppress superscripts on~$p,\rho,H$. By~$Dp=\rho DH$ and~$\rho^2 h'(\rho)=\gamma p$, the integrand on the right of~\eqref{eq:pressure-positive} minus that on the left equals
\begin{equation*}
 \operatorname{div}\big(U(Dp\cdot V)+p(U\operatorname{div}V-(U\cdot\nabla)V)\big).
\end{equation*}
Indeed~$D^2p=\rho D^2H+h'(\rho)D\rho\otimes D\rho$ and the terms in~$U\cdot\nabla\operatorname{div}V$ cancel. For smooth fields with~$V$ zero near the inner boundary the flux vanishes, since~$p,Dp$ vanish on the stellar surface by~$p\propto H^m$ and~$m>2$. The divergence theorem applies with~$H,p\in W^{2,\infty}$.

For a general test field we introduce a cutoff in the material layer~$b-\epsilon<d<b$. Since the trace on the inner boundary vanishes, we have $\epsilon^{-2}\int_{b-\epsilon}^b\|\phi\|_2^2\,dd\le C\int_{b-\epsilon}^b\|\partial_d\phi\|_2^2\,dd\to0$. Extend and smooth on the physical Lipschitz domain, keeping the test away from the inner boundary and imposing no restriction on the trial field. Since~$\rho^\#\asymp d^{m-1}$, $h'(\rho^\#)\asymp d^{2-m}$ and~$|D_y\rho^\#|\le C_s d^{m-2}$, for every~$u\in H^1(O_b)$,\endgroup{}
\begin{equation}\label{eq:pressure-square-bound}
 0\le b^\#(u,u)\le C_s\int_{O_b}\big(d^m|Du|^2+d^{m-2}|u|^2\big)\,da\,.
\end{equation}
The other terms of~\eqref{eq:pressure-positive} are also continuous in~$H^1$. This proves the identity with the required traces.

\begingroup\RevisionInk{}\section{Interior estimates at fixed positive depth}\label{round:forward}
For~$0<h<h_c$, set~$B_h=\{d>h\}$ and~$\Omega_h(t)=\chi(t,B_h)$. Let~$O_+$ be a fixed neighborhood of~$K_*$ compactly contained in~$B$. Constants may depend on these fixed sets. We shall obtain
\begin{align}
 \int_b^T \|w(t)\|_{H^3(\chi(t,O_+))}^2\,dt
     &\le C_s E_*(b)\qquad(0\le b\le T)\,,\label{eq:fullcoretail}\\
 \sup_{0\le t\le T}\|x(t)\|_{H^3(K_*)}
     &\le C_s\sqrt{e t_0}
      = C_s k (e/k^2)^{1/(2(m+1))}\,.\label{eq:fullcoregeo}
\end{align}
We also estimate three angular derivatives of~$W$ on every~$B_h$. By uniqueness the solution coincides with the reference motion if~$e=0$. Hence we may assume that~$e>0$. The proof uses the assumed uniform~$H^3$ bound on~$\chi$ only on~$K_*$. Fix~$h$ small enough to cover~$O_+$, decreasing it further for interior estimates. Write~$C$ for constants depending on~$s,h$ but independent of~$T$. We require no further smallness of~$k$ depending on~$h$.

\subsection{Second derivatives of the pressure}
Take a radial material cutoff~$0\le\psi\le1$, equal to one on~$B_h$, with support in~$O=B_{h/2}$, and~$b_0=\psi^l$, $l\ge4$. Transport sets and cutoffs by~$\chi$ in physical norms and write~$q^a=q\circ\chi$. Temporarily write~$b=b_0$. Each coefficient~$c=D_a^2\chi,D_aJ,D_a\rho^a$ is bounded in~$L^6$ on a central ball compactly inside~$K_*$, and in~$L^2_dL^\infty_\omega$ on overlapping collar annuli covering the remaining support. On these annuli, the bound for two normal derivatives follows from~\eqref{loc:stronggeometry} at positive depth. Since the radii are bounded below, one rotation controls a tangential derivative of~$D_a\chi$, and two more suffice for the embedding~$H^2_\omega\hookrightarrow L^\infty_\omega$. The determinant formula and~$\rho^a=\bar R/J$ give the other bounds, stable under bounded matrix factors. Use the bounded Jacobian for physical integrals.

For each~$\eta>0$ we have in either set of coordinates
\begin{align}
 \|b c q\|_2&\le\eta\|b Dq\|_2+C_{s,h,\eta}\|\psi^{l-1}q\|_2\,,\label{eq:attack-seam-mult}\\
 \|\psi^{l-1}Dq\|_2&\le\eta\|bD^2q\|_2+C_{s,h,\eta}\|q\|_{L^2(O)}\,.\label{eq:attack-seam-interp}
\end{align}
In both regions~$\|bcq\|_2^2\le C_{s,h}\|bq\|_2\|bq\|_{H^1}$. On each annulus use~$c\in L^2_dL^\infty_\omega$ and the interval trace inequality for~$bq$ in~$L^2_\omega$ (the pullback uses only~$F$). In the center use~$c\in L^6$ and interpolate~$L^3$ between~$L^2$ and~$L^6$. A fixed partition on the overlap, $|Db|\le C_{s,h}\psi^{l-1}$ and Young give~\eqref{eq:attack-seam-mult}. For~\eqref{eq:attack-seam-interp} use~\eqref{eq:attack-GN} with~$(n,r,j,p')=(l,2,1,2)$ and Young. Both cutoffs are uniformly Lipschitz and~$l-1\ge l\theta=l/2$.

\paragraph{Second derivatives in the two coordinate systems.}
For a scalar or Cartesian vector field~$q$ we have
\begin{equation}\label{eq:attack-seam-chart}
 \begin{aligned}
 \|bD_a^2q^a\|_2&\le C_{s,h}(\|bD_y^2q\|_2+\|q\|_{L^2(O)})\,,\\
 \|bD_y^2q\|_2&\le C_{s,h}(\|bD_a^2q^a\|_2+\|q\|_{L^2(O)})\,.
 \end{aligned}
\end{equation}
In~$D_a^2 q^a=(D_y^2q)^a[F,F]+(D_y q)^a D_a^2\chi$ the weighted last term is bounded in~$L^2$ by~$\epsilon\|bD_y^2 q\|_2+C_{s,h,\epsilon}\|q\|_{L^2(O)}$ by~\eqref{eq:attack-seam-mult} then~\eqref{eq:attack-seam-interp}, choosing their parameters successively. For the reverse bound in~\eqref{eq:attack-seam-chart}, apply~$F^{-1}$ twice and absorb for small~$\epsilon$. No~$D^3\chi$ outside~$K_*$ is used.
\paragraph{Comparison pressure.}
Choose~$c_h>0$ below both material enthalpies~$H=h(\rho)^a$ and~$H_s=h(s)\circ\Psi_s$ throughout~$O$ by the Jacobian bounds and positivity. Here~$h(\cdot)$ denotes the enthalpy law. Extend~$p_h=P\circ h^{-1}$ from~$[c_h,\infty)$ smoothly to the real line with strictly positive derivative, constant derivative below~$c_h/2$. With the mean~$c$ in~\eqref{eq:chemical-center} set
\begin{equation*}
 \widehat p=p_h(c-\Phi),\qquad \widehat\rho=p_h'(c-\Phi),\qquad
 \sigma=P(\rho)-\widehat p,\qquad F_e=\nu\operatorname{div}w-\sigma .
\end{equation*}
Since~$p_h'(H)=\rho^a$, the mean value theorem and~\eqref{eq:force-lift} give~$\|(\sigma,\rho-\widehat\rho)\|_{2,O}\le C\|U\|_{2,O}\le Cg$, $g=\|G_\chi\|_{V'}$. The arguments of the extended pressure law remain in a compact interval. Hence~$\widehat p,\widehat\rho$ are uniformly bounded in physical~$W^{2,\infty}(O)$ by the Hessian estimate following~\eqref{eq:newton-local-term}. This construction also covers~$c-\Phi\le0$. Since~$\nabla\widehat p=-\widehat\rho\nabla\Phi$, the physical equation~\eqref{eq:attack-body} and its divergence give
\begin{equation}\label{eq:core-matched-flux}
 \mathcal L w=\nabla\sigma+f_e\,,\qquad
 \Delta F_e=\operatorname{div}f_e\,,\qquad
 f_e=(\rho-\widehat\rho)\nabla\Phi-\rho P_a^p\,.
\end{equation}
Put~$A=\|b_0 D_a^2\sigma^a\|_2$, $w_1=\|W\|_{H^1}$ and~$L_0=\|P_a\|_{H^1}+w_1+g$. Then~$\|f_e\|_{2,O}+\|F_e\|_{2,O}\le C L_0$. The map~$p_h'\circ p_h^{-1}$ has bounded derivatives on the relevant compact range, hence~$|D(\rho-\widehat\rho)|\le C(|D\sigma|+|\sigma|)$. Use~\eqref{eq:attack-seam-mult} for~$P_a^p D\rho$ and~\eqref{eq:attack-seam-interp}--\eqref{eq:attack-seam-chart} for~$D\sigma$. Thus~$\|b_0 D f_e\|_2+\|\psi^{l-1}D\sigma\|_2\le\epsilon A+C_\epsilon L_0$. Apply~\eqref{eq:interior-divergence-test} to~$\partial_i F_e,F_e$ with powers~$l,l-1$ and to~$\partial_{ij} w,\partial_i w$ with the same powers. For~$G_e=\nabla\sigma+f_e$, the latter equations have divergence data~$\partial_jG_e\otimes e_i,G_e\otimes e_i$ respectively. The lower test bounds~$\psi^{l-1}D^2w$ and only the higher one uses~$\|b_0 D^2\sigma\|_2\le C(A+g)$. Transferring by~\eqref{eq:attack-seam-chart} gives
\begin{equation}\label{eq:fullcoreell}
 \begin{aligned}
 &\|b_0D_y^2F_e\|_2+\|b_0D_a^2F_e^a\|_2
   +\|b_0D_y^2w\|_2+\|b_0D_a^2W\|_2\\
 &\hspace{30mm}\le \epsilon A+C_{s,h,\epsilon} L_0\,,\\
 &\|b_0D_y^3w\|_2\le C_{s,h}(A+L_0)\,.
 \end{aligned}
\end{equation}

\paragraph{Time derivative of the comparison pressure.}
For~$V^p=(P_m W)\circ\chi^{-1}$ put
\begin{equation*}
 B=\widehat\rho(\Phi_t+V^p\cdot\nabla\Phi-c')\,,
\end{equation*}
where~$\Phi_t$ is evaluated at fixed physical position. By~$\widehat\rho=p_h'(c-\Phi)$ we have~$\partial_t\widehat p^a=-B^a$. We prove
\begin{equation}\label{eq:fullcore-rate}
 \|b_0D_a^2 B^a\|_2\le \epsilon A+C_{s,h,\epsilon} L_0\,.
\end{equation}

By~\eqref{eq:flux-trace-density} for~$1,P_mW$, the zero extensions of~$\rho,J_v=\rho V^p$ have no surface measure in their first derivatives and satisfy $\|\rho\|_{H^1}\le C_{s,h}$, $\|J_v\|_{H^1}+\|J_v\|_{6/5}\le C_{s,h} w_1$ on~$\mathbb R^3$ by bounded support. As in~\eqref{eq:interior-time-potential}, $\rho_t=-\operatorname{div}J_v$ since azimuthal flux has zero divergence. The Fourier formula~$\widehat{\partial_t V_\rho}=4\pi i\xi\cdot\widehat J_v/|\xi|^2$ gives~$\|\partial_t V_\rho\|_2\le C\|J_v\|_{6/5}$ by dual Sobolev, and Plancherel controls the next two derivatives by~$C\|J_v\|_{H^1}$ and~$D_y^3V_\rho$ by~$C\|D_y\rho\|_2$. Since~$|\varpi'|\le C_{s,h} w_1$ and the centrifugal polynomial has degree two, $\|\Phi_t\|_{H^2(O)}\le C_{s,h} w_1$ and~$\|D_y^3\Phi\|_{2,O}\le C_{s,h}$.

In the mass formula for~$V_\rho\circ\chi$, the differentiated kernel is bounded by~$C_{s,h}\|D_aW(t)\|_\infty/|a-a'|$, integrable in~$dm(a')\,dt$ on finite intervals. Differentiating the two points gives~$(V^p\cdot\nabla V_\rho)^a$ and~$(\partial_t V_\rho)^a$ by the mass flux formula. Thus~\eqref{eq:chemical-center} gives
\begin{equation}\label{eq:interior-chemical-rate}
 c'=\int_B\zeta\big(-P'(\rho)\operatorname{div}w+
                       \Phi_t+V^p\cdot\nabla\Phi\big)^a\,da\,,
 \qquad |c'|\le C_{s,h} w_1\,.
\end{equation}
Here the enthalpy derivative follows from~$h'(\rho)=P'(\rho)/\rho$ and the material mass equation. For this estimate the local bounds on~$\Phi_t$ apply on a bounded set containing the image of~$\operatorname{supp}\zeta$ as well.

In~$b_0 D_y^2(V^p\cdot\nabla\Phi)$ the only term requiring a separate estimate is $b_0 V^p D_y^3\Phi$. The sum of the norms of the other terms is bounded by~$C_{s,h}(\|b_0 D_y^2V^p\|_2+w_1)$. Now~\eqref{eq:attack-GN} with~$(n,r,j,p',\theta)=(l,2,0,\infty,3/4)$ bounds~$\|b_0V^p\|_\infty$ by the same quantity up to a constant, and~\eqref{eq:fullcoreell} applies by reflection invariance. The lower~$H^1(O)$ norm of the transport term is bounded by~$C_{s,h} w_1$. Multiply by~$\widehat\rho\in W^{2,\infty}(O)$ and use~\eqref{eq:attack-seam-chart} with~$\|B\|_{2,O}\le C_{s,h} w_1$ to obtain~\eqref{eq:fullcore-rate}.
\paragraph{Damping.}
Write~$B^a=-\partial_t\widehat p^a$, $Q_e=\sigma^a+F_e^a=\nu(\operatorname{div}w)^a$ and~$\alpha_e=\gamma P(\rho)^a/\nu\ge c'_h>0$. The azimuthal velocity has zero divergence and annihilates axisymmetric scalars. Both identities hold off the axis by differentiation in the azimuthal angle and hence almost everywhere by the local strong regularity. Since~$\chi_t=P_m W$ and~$\rho^a J=\bar R$, we have
\begin{equation}\label{eq:pressure-material-rate}
 \partial_t\log J=\operatorname{tr}(F^{-1}F_t)=Q_e/\nu\,,\qquad
 \partial_t\sigma^a=-\alpha_e Q_e+B^a\,.
\end{equation}
Write~$z_{ij}=\partial_{ij}\sigma^a$ for the nine ordered pairs of material derivatives. Differentiating twice and using~$\alpha_e=(\gamma/\nu)(\sigma^a+\widehat p^a)$ gives
\begin{align}
 z_{ij}'+\alpha_e z_{ij}
 &=-\gamma Q_e z_{ij}/\nu+R_{ij}\,,\notag\\
 R_{ij}&=-\alpha_e\partial_{ij}F_e^a+\partial_{ij}B^a
       -\partial_i\alpha_e\,\partial_jQ_e-\partial_j\alpha_e\,\partial_iQ_e
       -\frac\gamma\nu Q_e\partial_{ij}\widehat p^a\,.\label{eq:pressure-hessian}
\end{align}
The first term on the right is the logarithmic derivative of~$J^{-\gamma}$ times~$z_{ij}$. Hence
\begin{equation}\label{eq:pressure-hessian-weight}
 (J^\gamma z_{ij})'+\alpha_e J^\gamma z_{ij}=J^\gamma R_{ij}\,.
\end{equation}
These identities hold in~$L^2$ on compact positive time intervals since the local solution has~$\chi\in H^1_tH^4$ in the interior, the mass formula controls~$P(\rho)^a$ there and~\eqref{eq:fullcore-rate} controls the comparison derivative. By~\eqref{eq:fullcoreell}, $\|Q_e\|_{2,O}\le Cw_1$ and~$\|b_0 D_a^2Q_e\|_2\le C(A+L_0)$. In~\eqref{eq:pressure-hessian}, $D_a\alpha_e,D_a^2\widehat p^a$ are bounded terms plus bounded multiples of~$D_aJ,D_a^2\chi$. Apply~\eqref{eq:attack-seam-mult} to~$Q_e,D_aQ_e$ with small tolerance, then~\eqref{eq:attack-seam-interp} with still smaller tolerance. Together with~\eqref{eq:fullcoreell} and~\eqref{eq:fullcore-rate} this gives~$\sum_{ij}\|b_0 R_{ij}\|_2\le\epsilon A+C_\epsilon L_0$. Test~\eqref{eq:pressure-hessian-weight} with~$b_0^2J^\gamma z_{ij}$ and sum. Absorbing at fixed~$h$ yields
\begin{equation*}
 (A_J^2)'+a A_J^2\le C L_0^2,\qquad A_J=\|b_0J^\gamma D_a^2\sigma^a\|_2\asymp A,\quad a>0 .
\end{equation*}

\paragraph{Initial interval and tails.}
Up to~$\min(\tau,T)$ with~$\tau$ in~\eqref{eq:attack-pivot}, \eqref{loc:small} and Proposition~\ref{axis:reduction} give~$\|x\|_{H^4}+\|W\|_{H^3}\le C\sqrt e$ on every fixed larger interior ball by unweighting~\eqref{eq:data}. Thus~$\|w\|_{H^3(O)}\le C\sqrt e$ by composition. For~$Z=V_\rho\circ\chi$, $Z_s=V_s\circ\Psi_s$, $A_F=JF^{-1}F^{-\top}$, both material Poisson equations have source~$4\pi\bar R$, so
\begin{equation*}
 \operatorname{Div}(A_{F_s}D(Z-Z_s))=\operatorname{Div}((A_{F_s}-A_F)DZ).
\end{equation*}
Here~$\|Z-Z_s\|_\infty\le C\sqrt e$ by the mass kernel and~$\|DZ\|_{H^2}\le C$ by the whole-space bounds above and composition. The flux on the right is~$O(\sqrt e)$ in~$H^2$ by multiplication, giving the same bound for~$Z-Z_s$ in~$H^3(O)$ by interior elliptic regularity. The centrifugal difference satisfies this bound by the inertia formula. Use~$H=H_s(J_s/J)^{\gamma-1}$ and~$H_s+\Phi_s\circ\Psi_s=c_*$ to get~$\|\Theta\|_{H^3(O)}+|c-c_*|\le C\sqrt e$, with~$\Theta=h(\rho)+\Phi-c_*$ and the same argument on the support of the chemical mean. Hence~$A\le C\sqrt e$ by composition with~$p_h$.

We shall apply the following differential inequality to the pressure and velocity estimates. Suppose that~$Y\ge0$ is absolutely continuous, satisfies~$Y'+aY\le rY+f$ with~$a>0$, $r,f\ge0$ and~$\int r\le C$, and obeys~$Y(u_0)\le Ce$ and~$\int_b^T f\le C E_*(b)$ for~$u_0\le b\le T$, where~$0\le u_0\le1$. Then
\begin{equation}\label{eq:interior-tail-transfer}
 \sup_{b\le t\le T}Y(t)+\int_b^T Y\,dt\le C' E_*(b).
\end{equation}
Indeed the propagator is bounded by~$C'e^{-a(t-u)}$. For~$b\ge2u_0$ split at~$b/2$. The supremum and the time integral are both bounded by~$C_a(e\,e^{-ab/2}+E_*(b/2))\le C'_a E_*(b)$ by Tonelli and~$t_0\ge1$. For~$b<2u_0$ use~$E_*(b)\ge3^{-p}e$.

By~\eqref{eq:positive-load-tail} and~\eqref{eq:energy-tail}, $\int_b^T L_0^2\le C E_*(b)$ for~$b\ge\tau$. Apply~\eqref{eq:interior-tail-transfer} to~$A_J^2$ from~$\tau$ with~$r=0$. Including the initial interval and using~\eqref{eq:fullcoreell} proves~\eqref{eq:fullcoretail} and~$\sup_t A(t)^2\le Ce$. Thus~$\sigma$ is uniformly bounded in physical~$H^2$ on~$\Omega_h$ by~\eqref{eq:attack-seam-chart} and interpolation. By positivity and composition so are~$\rho,1/\rho,P'(\rho),\Theta$.

\subsection{The velocity and its time integral}
By~\eqref{eq:fullcoretail} we can use~\eqref{eq:tail-powers} with~$r=1/2$ at every starting time. This gives
\begin{equation}\label{eq:core-velocity-length}
 \int_b^T\|w(t)\|_{H^3(\chi(t,O_+))}\,dt
 \le C_s k(t_0+b)^{-1/(2m)}
 \le C_s\sqrt{e t_0}\qquad(0\le b\le T)\,.
\end{equation}
For~$D_a^3(w\circ\chi)$ on~$K_*$, use bounded~$F$ on the leading term,~\eqref{eq:attack-seam-mult} on~$D_a^2\chi(D_y^2w)^a$ and interior embedding for~$(D_yw)^a D_a^3\chi$. By~\eqref{eq:geometryfront} and reflection this bounds~$\|P_mW\|_{H^3(K_*)}$ by~$C_s\|w\|_{H^3(\chi(O_+))}$. Integrating~$x_t=P_mW$ from~\eqref{axis:initial} gives~\eqref{eq:fullcoregeo}.

To gain a further derivative in the angular estimate, use the tests of~\eqref{eq:core-pure} and~\eqref{eq:interior-mixed-test} with the transported cutoff~$\psi^{12}$. Their coefficient hypotheses hold on a larger region by the preceding uniform~$H^2$ bounds applied at smaller fixed depth and interior Poisson regularity for~$V_\rho$ in~$H^4$. With the notation of those tests, take~$J_h=E_h+\delta C_h$ with~$\delta$ small as before~\eqref{eq:core-closed}, then take~$\eta<\delta c_1/2$ in~\eqref{eq:core-pure}. With~$\ell=\|D_yw\|_\infty$ this yields
\begin{equation*}
 |J_h-E_h|\le E_h/4+Cw_1^2,\qquad
 J_h'+c_2(X^2+H_3)\le C\ell^2 E_h+C(1+\ell^2)w_1^2 .
\end{equation*}
Since~$E_h\lesssim X^2+H_3+w_1^2$ by~\eqref{eq:attack-GN}, for some~$a>0$
\begin{equation*}
 J_h'+a(J_h+X^2+H_3)\le C\ell^2 J_h^++C(1+\ell^2)w_1^2 .
\end{equation*}
The initial bound gives~$|J_h(0)|\le Ce$. By~\eqref{eq:entry-velocity}, \eqref{eq:energy-tail} and~$\int_0^T\ell^2\le C_s D_T\le C_s$, the last source has integral at most~$C E_*(b)$ on~$[b,T]$. Multiply by~$\mathbf1_{J_h>0}$ and apply~\eqref{eq:interior-tail-transfer} to~$J_h^+$. Integrate the signed inequality as well, using~$J_h^-\le C w_1^2$ both at~$T$ and under the integral. This yields~$\int_b^T(X^2+H_3)\le C E_*(b)$, hence~$\int_b^T\|w\|_{H^4(\Omega_h)}^2\le C E_*(b)$ by~\eqref{eq:attack-GN}.

Write~$E_3(W;B_h)$ for the ordered rotation norm restricted to~$B_h$. When we apply three scalar rotations to~$D_a W=(D_yw)^a F$, the coefficient of~$(D_y^{r+1}w)^a$ belongs to~$L^{6/(3-r)}$. Indeed~$j$ rotations of~$F$ lie in~$L^{6/j}$ by the interpolation before~\eqref{eq:inverse-tensor-product}, and~$j\ge1$ rotations of~$\chi$ cost only~$j-1$ on~$F$. Pair with~$L^2,L^3,L^\infty$ for~$r=3$, $r=2$ and~$r\le1$, respectively, using interior embedding on a slightly larger fixed set. Commuting gradients and adding spin matrices gives only lower orders. Thus, using~\eqref{eq:tail-powers} with~$r=1/2$,
\begin{align}
 \int_b^T E_3(W;B_h)^2\,dt&\le C_{s,h}E_*(b)\qquad(0\le b\le T),\label{eq:depth-fixed-tail}\\
 \int_0^T E_3(W;B_h)\,dt&\le C_{s,h}\sqrt{e t_0}.\label{eq:depth-fixed-length}
\end{align}\endgroup{}
\section{Tests preserving the reference mass}\label{round:null}

The pressure depends on the displacement through the density. To recover the part of the displacement which leaves the density unchanged to first order, we transport the tests by the current meridional map. The cancellation of the conservative force then gives a bound for the viscous pairing on each angular band. We estimate each layer separately since the times of maximal deformation may differ from one layer to another.

\subsection{Angular bands on individual layers}\label{sec:layer-norms}

Throughout this section and the next one we work on a strong solution interval~$[0,T]$ of Theorem~\ref{thm:main}, with~$k^2=e+G_T$ sufficiently small. We may take~$e>0$ by uniqueness for the reference motion. Fix a dyadic~$d_c>0$ so small that the collar estimates hold on~$0<d<4d_c$. Use~$W_h=\{h/2<d<h\}$ for dyadic~$h\le d_c$, and write~$\|\cdot\|_h$ for the~$L^2(W_h,da)$ norm. This norm is uniformly equivalent to the norm with measure~$dd\,d\omega$. Let~$\Delta_n$ be smooth dyadic differences of low-frequency cutoffs for simultaneous rotations, with the lowest degrees in~$\Delta_1$ and~$\sum_n\Delta_n=\mathrm{Id}$. We use the appropriate scalar, vector or tensor action in each slot. Put
\begin{align}
 P&=D_a x=F-F_s\,,\qquad Q_n=n^3\Delta_n\,,\qquad V_n=Q_n x\,,\notag\\
 M_n&=\sup_{0\le t\le T}\|V_n(t)\|_{H^1(B)}\,,\qquad
 u_{nh}=\sup_{0\le t\le T}\|D_a V_n(t)\|_h\,,\notag\\
 M^2&=\sum_n M_n^2\,,\qquad
 \mathfrak U^2=M^2+\sum_{n,h}u_{nh}^2\,.\label{eq:layer-norms}
\end{align}
\begingroup\RevisionInk{}For fixed~$T$ integrate~$x_t=P_mW$ before taking each supremum in~\eqref{eq:layer-norms}. Since~$D_a Q_n x=Q_n P$, Minkowski, layer disjointness and angular almost orthogonality give
\begin{equation*}
 \mathfrak U\le C_s\left(E_3(x(0))+\int_0^T E_3(W)\,dt\right)
 \le C_s(\sqrt e+\sqrt{T D_T}).
\end{equation*}
We also have~$\sup_n M_n\le C_s k$ by~\eqref{eq:geometryfront}. To bound~$\mathfrak U$ uniformly in time, we use the momentum equation.\endgroup{}

We record two estimates for fixed frequency and depth cutoffs. For every~$N_*\ge1$ and~$a>0$ with~$a<d_c$,
\begin{align}
 \sum_{n\le N_*}\left(M_n^2+\sum_h u_{nh}^2\right)
 +\sum_n\sup_{t\le T}\|V_n(t)\|_{H^1(B_a)}^2
 &\le C_{s,N_*,a}\,e t_0\,,\qquad B_a=\{d>a\}\,.\label{eq:layer-fixed}
\end{align}
For the finitely many low frequencies it suffices to use the bound for the time integral of~$\|W\|_{H^1}$ in the proof of~\eqref{att:length}. On~$B_a$ we use~\eqref{eq:depth-fixed-length}. In particular the square root of the left side is bounded by~$C_{s,N_*,a,\eta}\sqrt e+\eta k$ for every~$\eta>0$, since~$\sqrt{e t_0}=k\lambda_0^{1/(2(m+1))}$. We will reduce~$\eta$ when adding finitely many such bounds or multiplying them by fixed constants.

\paragraph{Products on a layer.}
For each~$h,n$ define
\begin{align}
 a_h&=\sum_i i^{-2}u_{ih}\,,\qquad
 s_{nh}=\sum_i 2^{-\frac12|\log_2(n/i)|}u_{ih}\,,\qquad
 \varepsilon_{nh}=(k+n^{-1/2})s_{nh}\,.\label{eq:layer-envelope}
\end{align}
Bernstein's inequality on the sphere gives~$\sup_t\|P(t)\|_{L^2_d L^\infty_\omega(W_h)}\le C_s a_h$. We have~$n^{-1/2}a_h\le s_{nh}$ by comparison of the coefficients. In sequence norms~$s$ and~$\varepsilon$ denote the arrays~$(s_{nh})$ and~$(\varepsilon_{nh})$, respectively. Convolution in the dyadic index yields
\begin{equation}\label{eq:layer-small-sum}
 \|s\|_{\ell^2_{n,h}}\le C\mathfrak U\,,\qquad
 \left(\sum_{n>N,h}\varepsilon_{nh}^2\right)^{1/2}
 \le C(k+N^{-1/2})\mathfrak U\,.
\end{equation}

Let~$G(C,P)$ be a smooth tensor function with~$G(C,0)=0$, where the fixed coefficients~$C$ have four bounded angular derivatives. We use the simultaneous rotation actions of the tensor indices. Constants may depend on these fixed coefficients, the tensor function and the cutoffs. Before composing with spectral truncations we extend the function off the compact input range by a smooth cutoff. We use the factorization of~$G$ by~$P$ from Taylor's formula, twice if~$G_P(C,0)=0$, so the extension has the same vanishing properties. For a smooth low frequency cutoff~$S_{\epsilon n}$ at a fixed sufficiently small multiple of~$n$,
\begin{align}
 n^3\sup_t\|(\mathrm{Id}-S_{\epsilon n})G(C,P)\|_h
 &\le C_{s,\epsilon}s_{nh}\,,\notag\\
 \sup_t\|Q_n G(C,P)-G_P(C,0)Q_n P\|_h
 &\le C_s\varepsilon_{nh}\,.\label{eq:layer-taylor}
\end{align}
The first bound has the additional factor~$k$ if~$G_P(C,0)=0$. The estimates hold for fixed enlargements of the bands with corresponding constants.

\begingroup\RevisionInk{}We telescope~$G(C,P)$ along the smooth dyadic truncations of~$(C,P)$, starting at zero. At scale~$i$ the increment is~$A_i\Delta_i P+B_i\Delta_i C$, with coefficients obtained by averaging first derivatives along the cutoff segment. Put~$p(d)=\|P(d)\|_{\infty,\omega}$. Through order~$q=6$ the angular derivatives of~$A_i,B_i$ are bounded by~$C_s i^q,C_s i^q p(d)$, respectively. Indeed~$G_C$ contains a factor~$P$, and~$\|\mathcal R^j S_iP(d)\|_{\infty,\omega}\le C_j i^j p(d)$. If~$G_P(C,0)=0$ both bounds gain~$C_s k$. With~$\|\Delta_i C\|_\infty\le C_s i^{-4}$ by~\eqref{eq:fixed-coefficient-tail}, the product bounds of orders zero and six give
\begin{equation*}
 C_{s,\epsilon}\sum_i(n/i)^3\min\{1,(i/n)^6\}(u_{ih}+i^{-1}a_h)
 \le C'_{s,\epsilon}(s_{nh}+n^{-1}a_h)\le C''_{s,\epsilon}s_{nh}
\end{equation*}
for the first line of~\eqref{eq:layer-taylor}. Only truncated inputs are differentiated six times. Boundedness and convergence of the cutoffs give the limit in~$L^2(W_h)$.\endgroup{}

\begingroup\RevisionInk{}Apply the first bound with the extra~$k$ to~$G-G_P(C,0)P$. Here~$\Delta_n S_{\epsilon n}=0$ except on finitely many low bands, where the remainder costs~$C_s k a_h\le C_s' k s_{nh}$. Put~$A=G_P(C,0)$ and~$A_l=S_{\epsilon n}A$. Only~$i\asymp n$ enter~$[\Delta_n,A_l]P$ by angular support, so the first kernel moment gives~$n^3\|[\Delta_n,A_l]P\|_h\le C_s n^{-1}\sum_{i\asymp n}u_{ih}$. For~$A-A_l$, \eqref{eq:fixed-coefficient-tail} gives~$O_s(n^{-4})$ in~$L^\infty$, hence the two commutator terms cost~$C_s(n^{-1}a_h+n^{-4}u_{nh})$. Since~$n^{-1/2}a_h\le s_{nh}$, the linear error is~$O_s(n^{-1/2}s_{nh})$, proving~\eqref{eq:layer-taylor}.\endgroup{}

\subsection{A transported test and the momentum identity}
\label{sec:new3kernel}
On the interval of Theorem~\ref{thm:main} assume that~$e+G_T=k^2$ is sufficiently small. Write~$V=H^1(B;\mathbb R^3)$, $H=L^2(B,dm;\mathbb R^3)$ and set~$\mathsf C(F)=C(F)$, $\mathsf C_s=\mathsf C(F_s)$, and~$\mathsf C_\chi=\mathsf C(F)$. Let~$a_s$ denote the reference viscosity form,
\begin{equation*}
 a_s(v,q)=\int_B\mathsf C_s D_a v:D_a q\,da\,.
\end{equation*}
\begingroup\RevisionInk{}Put
\begin{equation*}
 T_s=F_s/b_s,\qquad
 \mathcal N=\{y\in V:\operatorname{div}(R_0y)=0\text{ in }B\}.
\end{equation*}
Then~$C(T_sy)=-\operatorname{div}(R_0y)$, since~$\bar R F_s^{-1}T_s=R_0\mathrm{Id}$. Multiplication by~$T_s^{\pm1}$ is bounded on~$V$. Radiality of~$R_0$ makes the closed subspace~$\mathcal N$ invariant under the simultaneous orthogonal action. We use~$M_\chi=a_\chi+jB_\chi$, $X=M_\chi^{-1}f$ and~$Z=P_m X$ as above. The equivariance of~$X$ follows from uniqueness and axial symmetry.\endgroup{}

\begin{lemma}[Cancellation of the conservative force]\label{kn:transport}
Let~$y\in\mathcal N$ have finite angular spectrum. Then~$Fy/b_s$ and~$T_s y$ belong to~$V$ and have zero mass mean. For the conservative force acting on vector tests,
\begin{equation}\label{eq:null-transport}
 G_\chi[Fy/b_s]=0\,,\qquad Fy/b_s-T_s y=(F-F_s)y/b_s\,.
\end{equation}
\end{lemma}
\begin{proof}
\begingroup\RevisionInk{}In the collar~$F\in H^1\cap L^\infty$ and~$y$ is bounded by the radial trace and finite angular spectrum. Near the center use~$D_a F\in L^6$, $y\in L^3$. Thus~$Fy/b_s,T_s y\in V$ by the product rule and~$b_s^{-1}\in W^{1,\infty}$.

For~$l=U,\chi_i,(\Psi_s)_i$ test~$\operatorname{div}(R_0y)=0$ with~$\zeta_\delta l\in H^1_0(B)$, where~$\zeta_\delta$ is zero for~$d<\delta$, one for~$d>2\delta$, with derivative bounded by~$C/\delta$. Then
\begin{equation*}
 \left|\int_B\zeta_\delta R_0 y\cdot D_a l\,da\right|
 =\left|\int_B R_0 l\,y\cdot D_a\zeta_\delta\,da\right|
 \le C_s\delta^{m-1}\sup_d\|y\cdot n_a\|_{2,\omega}\sup_d\|l\|_{2,\omega}
\end{equation*}
with suprema on the collar. This tends to zero, and~$R_0D_aU\in L^2$ by~\eqref{loc:pressure-tail} and~$2m-2\ge m$. Thus~$G_\chi[Fy/b_s]=\int_B R_0y\cdot D_aU\,da=0$ for the full chemical potential, including gravity and the centrifugal term at~$\varpi=J_*/I$. The other choices give the zero means. For~$T_s y$ only the~$H^1$ trace bound was needed, so the mean vanishes for all~$y\in\mathcal N$. Subtraction gives the second identity in~\eqref{eq:null-transport}.\endgroup{}
\end{proof}

In the estimates below we prescribe~$\eta>0$ before choosing the upper bound on~$k$. The constants are independent of~$T$ and the angular and depth truncations.

\paragraph{The meridional test.}
Take a finite dyadic set~$\mathcal D$ and for each~$n\in\mathcal D$ a time-independent field~$y_n\in\mathcal N$ with~$\|y_n\|_V\le1$. We first suppose that every~$y_n$ is supported in~$\{d\le d_c\}$, allowing nonzero tangential trace at the free surface. Its angular degrees lie in a fixed enlargement of the dyadic band~$n$ for simultaneous rotations. The lowest band may contain degree zero. We specify the projection of the labels before applying the momentum equation.

Let~$\mathcal U_R y(a)=R y(R^{-1}a)$ for an orthogonal matrix~$R$. Write~$R_\theta$ for rotation about~$e_z$, and~$J_m$ for reflection in a meridian plane. Put
\begin{equation}\label{eq:null-sector}
 \mathcal P_m y=\tfrac12(\mathrm{Id}+\mathcal U_{J_m})
                  \frac1{2\pi}\int_0^{2\pi}\mathcal U_{R_\theta}y\,d\theta\,.
\end{equation}
\begingroup\RevisionInk{}The axial average imposes equivariance and reflection removes swirl. Radiality of~$R_0$ and invariance of the angular Casimir make~$\mathcal P_m$ a contraction in~$V$ preserving~$\mathcal N$, radial support and bands. By the same symmetries of~$x$ and the fixed coefficients, $a_s(x,T_s y_n)=a_s(x,T_s\mathcal P_m y_n)$. We therefore replace only the test~$y_n$ by its projection.\endgroup{}

Define
\begin{equation*}
 \Phi_n=T_s y_n\,,\qquad c=(F_s-F)/b_s\,,\qquad
 w_n=(S_{<c_0n}c)y_n\,,\qquad q_n=\Phi_n-w_n\,.
\end{equation*}
Here~$S_{<c_0n}$ is a smooth low-frequency cutoff for the simultaneous action on the two matrix slots, with fixed~$c_0$ small compared with the lower angular support of the enlarged bands. Since~$F,F_s$ arise from meridional maps, $q_n$ is meridional. Before localizing in time or depth, we apply Lemma~\ref{kn:transport} to obtain
\begin{equation}\label{eq:null-force-difference}
 G_\chi[q_n]=G_\chi[(c-S_{<c_0n}c)y_n]\,,\qquad
 q_n=Fy_n/b_s+(c-S_{<c_0n}c)y_n\,.
\end{equation}

\paragraph{The two endpoints of the momentum identity.}
Let~$V_m=P_m W=x_t$ and~$T_{\rm ph}=\bar R h_\chi^{-1}W\otimes P_\tau W$. Define the functional
\begin{equation*}
 R_t(q)=-(W_t,q)_H-(B_\chi W,q)_H+\int_B T_{\rm ph}:D_a q\,da\,.
\end{equation*}
We have~$\operatorname{Div}T_{\rm ph}=\bar R\Omega_\chi L_zW$ and~$T_{\rm ph}n_a=0$ at every radius by~\eqref{eq:comp-conv}. Integration by parts therefore gives the term~$+\int_B T_{\rm ph}:D_a q\,da$ in~$R_t(q)$. In the full equation~\eqref{eq:full-material} test with a meridional~$q\in V$. Reflection gives~$a_\chi(P_\tau W,q)=-a_\chi(P_\tau W,q)=0$, so that
\begin{equation}\label{eq:null-momentum}
 a_\chi(V_m,q)+G_\chi[q]=R_t(q)\,.
\end{equation}
The term~$B_\chi W$ involves all three velocity components since the gyroscopic operator couples the azimuthal component to the meridional equation.

\begingroup\RevisionInk{}In~$a_s(V_m,\Phi_n)$ split~$\Phi_n=w_n+q_n$. Integrate the first pairing by parts in time. In the second add and subtract~$a_\chi(V_m,q_n)$ and use~\eqref{eq:null-momentum} and~\eqref{eq:null-force-difference}. For~$\tau\in[0,T]$ this gives\endgroup{}
\begin{align}
 a_s(x(\tau),\Phi_n)
 &=a_s(x(0),\Phi_n)+[a_s(x,w_n)]_0^\tau
                   -\int_0^\tau a_s(x,\partial_t w_n)\,dt\notag\\
 &\quad+\int_0^\tau\!\int_B(\mathsf C_s-\mathsf C_\chi)
                   D_a V_m:D_a q_n\,da\,dt\notag\\
 &\quad+\int_0^\tau R_t(q_n)\,dt
       -\int_0^\tau G_\chi[(c-S_{<c_0n}c)y_n]\,dt\,.\label{eq:new3-null-id}
\end{align}
Since~$\partial_t q_n=-\partial_t w_n$, the acceleration term is
\begingroup\RevisionInk{}\begin{equation}\label{kn:massends}
 -\int_0^\tau(W_t,q_n)_H\,dt
       =-[(W,q_n)_H]_0^\tau-\int_0^\tau(W,\partial_t w_n)_H\,dt\,.
\end{equation}\endgroup{}
Thus~$\partial_t w_n$ enters both the viscous and the mass pairings with a negative sign.

\begingroup\RevisionInk{}For fixed~$n$, Proposition~\ref{axis:reduction} gives~$x\in H^1_tH^2$ and~$W\in H^1_t H$. The cutoff maps annular~$H^1$ into the algebra~$H^1_dH^j_\omega$ for~$j>1$, so~$w_n\in H^1_t V$ by the finite spectrum of~$y_n$. Separability gives the weak equation simultaneously for all tests almost everywhere in time, and Hilbert space product rules justify both endpoints. The radial cutoff in Lemma~\ref{kn:transport} imposes no restriction on the tangential trace in~\eqref{eq:null-momentum}.\endgroup{}

\paragraph{The radial component of the labels.}

\begingroup\RevisionInk{}Write~$y_n=y_n^r n_a+y_n^\top$. Angular localization and the interval trace give~$n\|y_n\|_2+\|D_a y_n\|_2\le C$ and~$\sup_d\|y_n(d)\|_{2,\omega}\le C_s n^{-1/2}$. In particular~$r^2R_0y_n^r$ has zero boundary trace. Integrate the weighted divergence in~$d$ to get
\begin{equation*}
 r^2R_0 y_n^r(d)=\int_0^d r(v)R_0(v)\operatorname{div}_{\mathbb S^2}y_n^\top(v)\,dv.
\end{equation*}
Bernstein bounds the divergence in~$L^2_\omega$ by~$C_s\sqrt n$. Combining~$\int_0^d R_0(v)\,dv\le C_s d R_0(d)$ with the trace bound gives\endgroup{}
\begin{align}
 \sup_{d\in W_h}\|y_n^r(d)\|_{2,\omega}
 &\le C_s\sqrt h\,m_n(h)\,,\qquad
 m_n(h)=\min\big(\sqrt{nh},(nh)^{-1/2}\big)\,,\label{eq:null-radial}\\
 \sum_h m_n(h)^2&\le
       \sum_{nh\le1}nh+\sum_{nh>1}(nh)^{-1}\le C\,.\notag
\end{align}
For a field~$y$ in the enlarged band define
\begin{equation}\label{eq:local-label}
 d_{nh}(y)=\|D_a y\|_h+n\|y\|_h+
              h^{-1/2}\sup_{d\in W_h}\|y^r(d)\|_{2,\omega}\,.
\end{equation}
Here~$d\in W_h$ means~$h/2<d<h$. For~$y\in\mathcal N$ the bound~\eqref{eq:null-radial}, after normalization, gives~$\sum_h d_{nh}(y)^2\le C_s\|y\|_V^2$. We will also use
\begin{equation}\label{eq:local-label-four}
 \sup_{d\in W_h}\|y^r(d)\|_{4,\omega}\le C_s d_{nh}(y)\,.
\end{equation}
Indeed Bernstein's inequality gives~$C_s\sqrt n$ times the~$L^2_\omega$ norm. For~$nh\le1$ apply~\eqref{eq:local-label}. For~$nh\ge1$ the interval trace inequality yields
\begin{equation*}
 \sup_{W_h}\|y^r(d)\|_{2,\omega}^2
 \le C_s\big(h^{-1}\|y\|_h^2+\|y\|_h\|\partial_d y\|_h\big)
 \le C_s' n^{-1} d_{nh}(y)^2\,.
\end{equation*}
The angular projections used in~\eqref{eq:null-sector} and the smooth cutoffs on band~$n$ are bounded in~$d_{nh}$, since the radial contraction is equivariant.

\paragraph{The moving test on each layer.}
Let~$P=F-F_s=D_a x$, $\beta=-1/b_s$ and~$c=\beta P$. Write~$U_T=c\Pi_a$ and~$U_r=c n_a$. We use the componentwise spherical gradient~$D_\omega$ with the outward material normal~$n_a$. From~$P\Pi_a=r^{-1}D_\omega x$ and~$P n_a=-\partial_d x$ we get
\begin{equation}\label{eq:null-tangent-column}
 \partial_d U_T=r^{-1}(U_T-D_\omega U_r)
                 +(\partial_d\beta)P\Pi_a
                 +r^{-1}(P n_a)\otimes D_\omega\beta\,.
\end{equation}
Contraction with~$n_a$ and~$\Pi_a$ intertwines the simultaneous actions, and~$\partial_d$ commutes with the angular cutoffs. Put~$S_n=S_{<c_0n}$. By~\eqref{eq:geometryfront}, the bounded cutoff kernels and~\eqref{eq:null-tangent-column},
\begin{align*}
 \|S_n c\|_\infty&\le C_s k\,,\qquad
 \|D_\omega S_n c\|_\infty+\|\partial_d S_n U_T\|_\infty\le C_s n k\,,\\
 \|\sqrt d\,\partial_d S_n U_r\|_{L^2_dL^\infty_\omega}
 &\le C_s\big(\|\sqrt d\,\partial_d(Pn_a)\|_{L^2_d L^\infty_\omega}
                       +\|P\|_\infty\big)\le C_s' k\,.
\end{align*}
For~$D_\omega U_r$ use the angular derivative of the low-frequency kernel, whose absolute integral is at most~$C_s n$. The last line follows from~$\partial_d U_r=\beta\partial_d(P n_a)+(\partial_d\beta)P n_a$. Multiplying this estimate on~$W_h$ by~$\sqrt{2/h}\sup_{W_h}\|y_n^r\|_{2,\omega}$ bounds the only term containing the derivative of the normal column. Thus
\begin{align}
 \|D_a w_n(t)\|_h+n\|w_n(t)\|_h
 &\le C_s k d_{nh}(y_n)\,,\label{eq:null-test-layers}\\
 n\|\partial_t w_n(t)\|_h
 &\le C_s\|D_a V_m(t)\|_\infty d_{nh}(y_n)\,.\label{eq:null-test-values}
\end{align}
The product rule for angular degrees and the small support of~$S_n$ put~$w_n,\partial_t w_n$ and their gradients in fixed enlargements of band~$n$.

\paragraph{Pairings with stresses and volume forces.}
Let~$\widetilde\Delta_n$ be a smooth cutoff equal to one on these enlargements and on the angular support of~$y_n$. For a stress~$A$ and a body force~$g$ use the quantities
\begin{align*}
 q_{j,nh}(g)&=n^j\|\widetilde\Delta_n g\|_h\,,\\
 \mathcal L_{nh}(A,g)
 &=q_{3,nh}(A,T_s^\top A)
    +q_{2,nh}((D_aT_s)^*A,g,T_s^\top g)\,,
\end{align*}
where~$((D_aT_s)^*A)_i=A:D_a(T_s e_i)$ and a tuple denotes the sum of the component norms. We use~$(\cdot,\cdot)_2$ for the volume pairing of tensors of the same rank. By the product rule in~$D_a(T_s y_n)$ and~\eqref{eq:null-test-layers},
\begin{align}
 n^3\big(|(A,D_a q_n)_2|+|(g,q_n)_2|\big)
 &\le C_s\sum_h\mathcal L_{nh}(A,g)d_{nh}(y_n)\,,\notag\\
 \|\mathcal L(A,g)\|_{\ell^2_{n,h}}
 &\le C_s\big(\|A\|_{\mathcal A^3}+\|g\|_{\mathcal A^2}\big)\,.\label{eq:null-pairings}
\end{align}
\begingroup\RevisionInk{}The first bound holds for~$\Phi_n$ alone, and for~$w_n$ alone with an extra factor~$k$. Indeed, transfer the fixed coefficients to~$A,g$ and insert~$\widetilde\Delta_n$. Terms with~$y_n$ gain~$n^{-1}$ by~\eqref{eq:local-label}. Angular almost orthogonality gives the second bound since~$T_s,D_aT_s$ have three bounded angular derivatives. Here~$\mathcal A^j$ denotes the angular~$L^2$ norm of order~$j$ on the collar.\endgroup{}

\paragraph{The mass endpoints.}
We need a bound for each band and layer before selecting the time. Put~$m_{nh}=\sup_{t\le T}\mathcal L_{nh}(0,\bar R W(t))$. Then, for every~$\eta>0$,
\begin{equation}\label{eq:layer-mass}
 \|(m_{nh})\|_{\ell^2_{n,h}}\le C_{s,\eta}\sqrt e+\eta k\,.
\end{equation}
Indeed, applying~\eqref{eq:angular-levels} and~\eqref{eq:truepositive} with~$\delta=1$, we obtain
\begin{equation}\label{eq:layer-third-mass}
 \sup_{t\le T} B_3(W(t))^2
 \le C_s(e+D_T+\bar Q_T)\le C_s' k^2\,,
\end{equation}
\begingroup\RevisionInk{}where~$B_3$ denotes the third-order angular norm in~$L^2(dm)$ up to equivalence. To pass from~$K_3$ to~$B_3(W)^2$, use the equivalence of rotation norms and boundedness of multiplication by~$b_s^{\pm1/2}$ through three angular derivatives in~$L^2(R_0\,da)$. Since~$\bar R=b_sR_0$ and~$R_0\asymp h^{m-1}$, \eqref{eq:entry-velocity} at order two and~\eqref{eq:layer-third-mass} at order three give~$m_{nh}\le C_s h^{(m-1)/2}\min(\sqrt e,k/n)$. Sum~$h^{m-1}$ and choose~$N$ with~$C_s(\sum_{n>N}n^{-2})^{1/2}\le\eta$. The first bound on~$n\le N$ completes~\eqref{eq:layer-mass}.\endgroup{}

\paragraph{The lower-order term in the momentum equation.}
It remains to estimate~$(B_\chi W,q_n)_H$ in~$R_t(q_n)$. We prove the time estimate
\begin{equation}\label{eq:null-velocity-body}
 \int_b^T\big(\|\bar R W\|_{\mathcal A^2}^2
            +\|\bar R B_\chi W\|_{\mathcal A^2}^2\big)\,dt
 \le C_s E_*(b)\qquad(0\le b\le T)\,.
\end{equation}
\begingroup\RevisionInk{}Put~$d_p=\operatorname{dist}(\cdot,\partial\Omega(t))$ in the fluid. By~\eqref{eq:attack-body}, $\mathcal L(\partial_i w)=\operatorname{div}((f^p-\rho P_a^p)\otimes e_i)$ with~$f^p=\rho\nabla_y(U\circ\chi^{-1})$. Use~\eqref{eq:interior-divergence-test} with~$q=1$ and~$\psi=(d_p-\delta)_+/C_s$ for~$C_s$ above the diameter and one. Sum over~$i$ and let~$\delta\downarrow0$ by monotone convergence. Since~$d_p\circ\chi\asymp d$ and~$\rho\circ\chi\le C_s d^{m-1}$,
\begin{equation*}
 \|d_pD_y^2 w\|_2\le C_s(\|d^m D_aU\|_2+\|P_a\|_H+w_1),
 \qquad
 \int_b^T(\|d_pD_y^2 w\|_2^2+w_1^2)\,dt\le C_s E_*(b)
\end{equation*}
by~\eqref{loc:pressure-tail}, \eqref{eq:mass-acc-tail} and~\eqref{eq:energy-tail}.

Differentiate~$W=w\circ\chi$ twice in angle as in~\eqref{eq:entry-velocity}, now retaining~$\bar R$. The Hessian term costs~$C_s\|d_pD_y^2w\|_2$ since~$\bar R\le C_s d_p\circ\chi$ and~$D_a\chi$ is bounded. In the other product, the second angular derivative of~$\chi$ is bounded on the annulus by~\eqref{eq:cell-trace} and in~$L^3$ on the core, where interior Sobolev embedding on nested neighborhoods gives~$\|(D_yw)^a\|_6\le C_s(\|d_pD_y^2w\|_2+w_1)$. Angular derivatives through order two of~$\bar R$ are~$O_s(\bar R)$. This proves~\eqref{eq:null-velocity-body} for~$\bar R W$, hence also for~$\bar R B_\chi W$ by~$B_\chi W=2\varpi L_z W+\varpi'L_z\chi$ before~\eqref{eq:full-material}, since~$|\varpi'|\le C_s\|W\|_H$ and~$|\varpi|+\|\bar R L_z\chi\|_{\mathcal A^2}\le C_s$.

For the time integral of the two norms after~$S\ge1$, Cauchy--Schwarz on~$I_A$ costs~$C_s k A^{(1-p)/2}$. Summing from~$A\ge(1+S)/2$ gives~$C_s k(1+S)^{-(p-1)/2}$. On~$[0,T]$ split at~$t_0$ and then at~$2^j t_0$ as in~\eqref{eq:depth-fixed-length} to obtain~$C_s\sqrt{e t_0}$.\endgroup{}

We can now take the absolute value of each integrated term of~$R_t(q_n)$ in~\eqref{kn:massends} and~\eqref{eq:null-momentum}. Define
\begin{align*}
 r_{nh}&=2m_{nh}+\int_0^T\mathcal L_{nh}(T_{\rm ph},\bar R B_\chi W)\,dt\\
 &\quad+\int_0^T\|D_a V_m(t)\|_\infty q_{2,nh}(\bar R W(t))\,dt\,.
\end{align*}
Using~\eqref{eq:null-test-values} in the last integral and~\eqref{eq:null-pairings} in the others gives
\begin{align}
 n^3\left|\int_0^\tau R_t(q_n)\,dt\right|
 &\le C_s\sum_h r_{nh}d_{nh}(y_n)\,,\notag\\
 \|(r_{nh})\|_{\ell^2_{n,h}}
 &\le C_{s,\eta}\sqrt e+\eta k\,.\label{eq:null-momentum-remainder}
\end{align}
For the second line use Minkowski's inequality and
\begin{align*}
 \int_0^T\|T_{\rm ph}\|_{\mathcal A^3}\,dt
 &\le C_s\|W\|_{L^2_t H^1}\|G_0(W)\|_{L^2_t}
 \le C_s'\sqrt e\, k\,,\\
 \int_0^T B_2(W)\|D_a V_m\|_\infty\,dt
 &\le C_s\|B_2(W)\|_{L^2_t}\|D_a W\|_{L^2_t L^\infty}
 \le C_s' k^2
\end{align*}
\begingroup\RevisionInk{}by~\eqref{eq:comp-conv}, \eqref{eq:energy-tail}, \eqref{eq:comp-initial} and~\eqref{eq:truepositive}. Take a smaller tolerance in~\eqref{eq:layer-mass} and in the estimate for~$\sqrt{e t_0}$, then decrease the upper bound on~$k$.\endgroup{}

\subsection{A local estimate for the viscous pairing}\label{sec:kernel-local}

On each layer, the spatial supremum of the velocity gradient is integrable in time. To use this fact for the derivative of the moving test, we need an estimate for the second normal derivative of~$V_m$. The radial component of a mass-preserving test vanishes at the outer boundary. We use the rate at which this component vanishes to estimate the terms containing the second normal derivative.

\begin{lemma}\label{lem:kernel-local}
For each~$\eta>0$ there are~$C_{s,\eta}$ and~$k_{s,\eta}>0$ such that if~$k\le k_{s,\eta}$, there are nonnegative numbers~$b_{nh}$ satisfying
\begin{align}
 |a_s(V_n(t),T_s y)|&\le\sum_{h\le d_c} b_{nh}d_{nh}(y)\,,\notag\\
 \|(b_{nh})\|_{\ell^2_{n,h}}&\le C_{s,\eta}\sqrt e+\eta k+C_s k\mathfrak U\,.\label{eq:kernel-local}
\end{align}
The first inequality holds simultaneously for~$0\le t\le T$ and all~$y\in\mathcal N$ supported in~$\{d\le d_c\}$ with angular spectrum in a fixed enlargement of band~$n$. The constants may depend on the enlargement and are independent of~$T$ and of the frequency and depth cutoffs.
\end{lemma}
\begin{proof}
We first estimate the two coefficients which multiply the radial component of the test, namely~$f$ and~$\partial_d^2V_m$. We then use the momentum identity~\eqref{eq:new3-null-id} before summing in depth. In the last step we commute the angular cutoff through the reference form.

\medskip
\noindent\emph{Step 1. The time integral on a layer.}
Put~$\kappa_c(t,d)=d^m e^{-ctd^m}$ and~$\ell=\bar R P_m B_\chi X$. Recall~$Y=W+X$, $Z=P_m X$, $S=\mathsf C_\chi D_a Z$ and~$V_m=P_mW$. The projection~$P_m$ on an equivariant field is an average of two isometries, the identity and a reflection. By~$Z=P_mY-V_m$, \eqref{d3:global-gradient} and~\eqref{eq:true-inertial-five}, on the exterior annulus there exist~$c_1,a_1>0$ and a nonnegative function~$j_1$ such that
\begin{align}
 |F_t|+|D_a Z|+|S|
 &\le j_1(t)+C_s k\kappa_{c_1}(t,d)\,,\notag\\
 \int_b^T j_1(t)\,dt&\le C_s k(1+b)^{-a_1}\qquad(0\le b\le T)\,.\label{eq:local-rates}
\end{align}
Indeed take~$j_1=C_s(J_a+\|D_y Y^p\|_\infty)$ and use the uniform bound on~$F$ to estimate the material gradient by the physical gradient. The first inequality holds for almost every time on all layers. Multiplying these fields by bounded matrices and then applying a smooth angular low frequency cutoff preserves the bound up to a fixed constant, by the kernel estimate in Lemma~\ref{lem:r5-formed-pressure}.

The equation~$M_\chi X=f$ gives~$f=-\operatorname{Div} S+\ell$ in the meridional component. We will use the following bounds with~$\mathrm{col}=\{0<d<d_c\}$.

\begingroup\RevisionInk{}We write~$D_{\rm tan} Z=D_a Z\Pi_a$. For~$H_*=(S,D_a Z,\bar R U)$ put~$\|v\|_{h,j}=\|v\|_{L^2_d L^j_\omega(W_h)}$. Choose~$1-1/m<z'<z$ in~\eqref{eq:II} so close to the lower endpoint that~$q=6/(p-z')$ satisfies~$q(p-1)/2>3/2$. Fix~$3/2<\sigma<\min(2,q(p-1)/2)$. Apply~\eqref{eq:time-angular-interp} with order-three exponent weakened to~$z'$. At order zero use~\eqref{eq:att-subtop} and~\eqref{eq:force-lift} with~$\bar R=b_sR_0$. Cauchy--Schwarz in time gives
\begin{equation*}
 \int_{I_A}\!\big(E_\sigma(X)+E_\sigma(Z)+
 \|H_*\|_{L^2_d H^\sigma_\omega(\mathrm{col})}\big)\,dt
 \le C_s k A^{(1-p)/2+\sigma/q}.
\end{equation*}
The exponent is negative by the choice of the angular order. As in~\eqref{eq:null-radial}, the radial trace of a field in band~$j$ is bounded by~$C_s j^{-1/2}$ times its~$H^1$ norm. Bernstein's inequality gives a factor~$j$ for the supremum norm and another factor~$j$ for a tangential derivative. Since~$\sum_j j^{3-2\sigma}<\infty$ over dyadic~$j$, the collar suprema of~$X$ and~$D_{\rm tan}Z$ are bounded by~$C_s(E_\sigma(X)+E_\sigma(Z))$. The rigid coefficients in~$B_\chi X$ cost~$C_s\|X\|_H$ by the uniform Gram bound. Summing over~$A$ and using~$H^{1/2}(\mathbb S^2)\hookrightarrow L^4(\mathbb S^2)$ gives
\begin{equation}\label{eq:local-mixed}
 \int_0^T\!\big(\|D_{\rm tan} Z\|_{\infty,\rm col}+\|\ell\|_{\infty,\rm col}
   +\|(H_*,D_\omega H_*,(D_y^2(P_mY)^p)\circ\chi)\|_{h,4}\big)\,dt\le C_s k .
\end{equation}
The last term uses~\eqref{eq:true-inertial-five}, reflection symmetry of the physical domain, the lower Jacobian bound and the embedding of~$L^5$ into~$L^2_d L^4_\omega$ on the collar.\endgroup{}

\medskip
\noindent\emph{Step 2. The normal force and the derivative of the traction.}
We show that on each~$W_h$ there are nonnegative functions~$R_h,G_h$ such that
\begin{align}
 |f|+|\partial_d^2 V_m|&\le R_h+G_h\,,\notag\\
 \int_0^T\big(\sqrt h\,\|R_h\|_{h,\infty}+\|G_h\|_{h,4}\big)\,dt
 &\le C_s k\,.\label{eq:local-force}
\end{align}
The force has the decomposition
\begin{equation*}
 f=-F^{-\top}n_a f_{\rm ord}+f_T\,,\qquad
 f_{\rm ord}=\bar R U_d\,,\qquad
 f_T=F^{-\top}\bar R\Pi_a D_a U\,.
\end{equation*}
Keep the notation of~\eqref{mid:ordinary}, with~$b=\partial_d\chi$, $B=\Phi\circ\chi$, $g=(\nabla\Phi)\circ\chi$ and~$H$ the enthalpy of~$\rho_m=\bar R/J$. Here we denote the pressure difference in that equation by~$p_1$, the velocity by~$V_m=P_mY-Z$, and write~$L_V=(D_y V_m^p)\circ\chi$. Set~$Q=S n_a$, $j N=(\operatorname{cof} F)n_a$ and~$b_N=N/j$. In~\eqref{mid:scalarderivative} the coefficient of~$(p_1)_d$ is~$1-b_N\cdot jN=0$. Thus
\begin{align*}
 \partial_d(\operatorname{tr}L_V-p_1/\nu)
 &= (D_y\operatorname{div}_y(P_mY)^p)^a\cdot b
      -\nu^{-1}\partial_d(b_N\cdot Q+p_1+2\mu\mathcal T_Z)\,,\\
 \mathcal T_Z&=\operatorname{tr}\big((D_a Z\Pi_a)(F\Pi_a)^\dagger\big)\,.
\end{align*}
The derivative of the last inverse on the image tangent plane is bounded by~$C_s|\partial_d(F\Pi_a)|$. Also,
\begin{equation*}
 \partial_d(D_a Z\Pi_a)=r^{-2}D_\omega Z-r^{-1}D_\omega(D_a Z\,n_a)\,,\qquad
 |f_T|\le C_s\big(|D_\omega(\bar R U)|+|\bar R U|\big)\,,
\end{equation*}
where the last bound uses~$|D_\omega\log\bar R|\le C_s$ at positive depth.

On~$W_h$ set~$w=hU_d/H$, $\lambda_h=h^m$ and~$\kappa_h(t)=\lambda_h e^{-c\lambda_h t}$ for a sufficiently small fixed~$c>0$. The damping in~\eqref{mid:ordinary} is~$\gamma\pi/\nu\asymp\lambda_h$, $B_{dt}=g_t\cdot b+g\cdot b_t$ and~$h|f_{\rm ord}|=\bar R H|w|\le C_s\lambda_h |w|$. To separate the terms on its right side according to their angular regularity, put
\begin{align*}
 J^{(0)}&=|B_{dt}|+|B_d|\,|\operatorname{tr}L_V|+
                   h\big((1+|\partial_d b_N|)|Q|+|\ell|\big)\\
 &\quad+h(1+|\partial_d(F\Pi_a)|)|D_{\rm tan} Z|\,,\\
 J^{(1)}&=|D_\omega(S\Pi_a)|+|D_\omega D_a Z|+
            |D_\omega(\bar R U)|+|\bar R U|+|D_a Z|\,,\\
 J^{(2)}&=|(D_y^2(P_mY)^p)\circ\chi|\,.
\end{align*}
The time integrating factor at a fixed material label gives
\begingroup\RevisionInk{}\begin{equation}\label{eq:local-ordinarysource}
 \begin{aligned}
 h |f_{\rm ord}(t)|&\le C_s\kappa_h(t)|w(0)|\\
 &\quad+C_s\int_0^t\kappa_h(t-s)
                 \big(J^{(0)}+hJ^{(1)}+hJ^{(2)}\big)(s)\,ds\,.
 \end{aligned}
\end{equation}\endgroup{}
The time regularity established after~\eqref{mid:ordinary} holds on each positive layer. Fubini's theorem gives the equation along almost every label. The initial value satisfies
\begin{equation*}
 \|w(0)\|_{L^2_d L^\infty_\omega(W_h)}\le C_s\sqrt{eh}\,.
\end{equation*}
Indeed apply the calculation of~\eqref{eq:ray-static-gradient} at time zero. In the derivative of~$H-H_s$ the roughest term is bounded by~$C_s h\|\partial_d(P n_a)(0)\|_{L^2_d L^\infty_\omega(W_h)}\le C_s'\sqrt{eh}$ by~\eqref{axis:initial} and~\eqref{loc:normal-column}. The stationary enthalpy and potential gradients cancel.

For the terms grouped in~$J^{(0)}$ we have
\begingroup\RevisionInk{}\begin{equation}\label{eq:local-regular-rate}
 \|J^{(0)}(t)\|_{h,\infty}\le C_s\sqrt h\big(j_0(t)+k\kappa_h(t)\big)\,,\qquad
\int_0^T j_0(t)\,dt\le C_s k .
\end{equation}
Take~$j_0=\|g_t\|_\infty+j_1+\|D_{\rm tan} Z\|_{\infty,\rm col}+\|\ell\|_{\infty,\rm col}$, using~\eqref{pul:material-gravity}, \eqref{eq:local-rates} and~\eqref{eq:local-mixed}. Since~$b_t=-F_t n_a$ and~$g,b,B_d$ are bounded, $|B_{dt}|+|\operatorname{tr}L_V|+|Q|\le C_s(j_0+k\kappa_h)$ for~$c\le2^{-m}c_1$. The depth derivatives of~$b_N$ and~$F\Pi_a$ have bounded~$\|\cdot\|_{h,\infty}$ as after~\eqref{mid:scalarderivative}. Indeed~$b_N$ depends only on tangent columns and~\eqref{loc:mixed-column} bounds~$\|\partial_d(P\Pi_a)\|_{h,\infty}$ by~$C_s E_3(x)$. Their factor~$h\le C_s\sqrt h$ gives the first bound of~\eqref{eq:local-regular-rate}.\endgroup{}

By~\eqref{eq:local-mixed} we have~$\int_0^T\|(J^{(1)},J^{(2)},f_T)\|_{h,4}\,dt\le C_s k$. In~\eqref{eq:local-ordinarysource}, take
\begin{align*}
 R_h^0&=C_s h^{-1}\big(\kappa_h|w(0)|+\kappa_h*J^{(0)}\big)\,,\\
 G_h^0&=C_s\big(\kappa_h*(J^{(1)}+J^{(2)})+|f_T|\big)\,,
\end{align*}
where the convolution is in positive time. Since~$\|\kappa_h\|_1=1/c$, Minkowski's inequality on this single layer gives
\begin{equation*}
 |f|\le R_h^0+G_h^0\,,\qquad
 \int_0^T\big(\sqrt h\,\|R_h^0\|_{h,\infty}+\|G_h^0\|_{h,4}\big)\,dt
 \le C_s\big(\sqrt e+k\big)\,.
\end{equation*}

\paragraph{The derivative of the normal traction.}
We define
\begin{equation*}
 L_\chi v=\{\mathsf C_\chi(v\otimes n_a)\}n_a\,,\qquad
 T_\chi(H)=\{\mathsf C_\chi(H\Pi_a)\}n_a\,.
\end{equation*}
Since~$F^{-\top}n_a=(j/J)N$ and~$J,j\asymp1$, the constitutive law gives the uniformly positive matrix
\begin{equation*}
 L_\chi=J\big(\mu|F^{-\top}n_a|^2\mathrm{Id}
     +(\mu+\lambda)(F^{-\top}n_a)\otimes(F^{-\top}n_a)\big)
     =(j^2/J)(\mu\Pi_\chi+\nu N\otimes N)\,.
\end{equation*} The traction of~$Z$ and its derivative are
\begin{align*}
 Q&=-L_\chi\partial_d Z+T_\chi(D_{\rm tan} Z)\,,\\
 Q_d&=2Q/r+r^{-1}\operatorname{div}_\Sigma(S\Pi_a)+f-\ell
\end{align*}
by the equation preceding~\eqref{mid:volterra}. Hence
\begingroup\RevisionInk{}\begin{equation}\label{eq:local-normalblock}
 \begin{aligned}
 L_\chi\partial_d^2Z
 & =-(\partial_d L_\chi)\partial_d Z+
              (\partial_d T_\chi)(D_{\rm tan} Z)+T_\chi(\partial_d D_{\rm tan} Z)\\
 &\quad-2Q/r-r^{-1}\operatorname{div}_\Sigma(S\Pi_a)-f+\ell\,.
 \end{aligned}
\end{equation}\endgroup{}
Here~$\partial_d T_\chi$ differentiates only the coefficients. These equalities hold first on open subannuli of positive depth. In fact on each finite strong interval~$D_y^2Y^p\in L^1_t L^5$ and~$D_yY^p\in L^1_t L^\infty$ by~\eqref{eq:true-inertial-five}. Composing with~$\chi$ gives~$D_a^2Y\in L^1_t L^2$ since~$D_a^2\chi\in L^\infty_t L^2$. The order-zero bound for~$Y=W+X$ follows from the strong norm of~$W$ and~\eqref{eq:att-subtop} on the finite interval. Thus~$Z=P_mY-V_m\in L^1_t H^2$ and~$D_a Z\in L^1_t L^\infty$ by~\eqref{loc:anisotropic} for~$W$. It follows by the product rule that~$S\in L^1_t H^1$. Hence~\eqref{eq:local-normalblock} holds in the sense of weak derivatives and almost everywhere, without any condition on the traction at intermediate depths.

The terms containing derivatives of the coefficients in this identity satisfy
\begin{equation*}
 \sqrt h\,\|(\partial_d L_\chi,\partial_d T_\chi,\partial_d^2\chi)\|_{h,\infty}
 \le C_s(h+k)\,.
\end{equation*}
Indeed the reference derivatives are bounded, and~$\|\partial_d(P\Pi_a)\|_{h,\infty}+\sqrt h\|\partial_d(Pn_a)\|_{h,\infty}\le C_s k$ by~\eqref{loc:mixed-column} and~\eqref{eq:geometryfront}. For~$\partial_d D_{\rm tan} Z$ use the formula above for~$\partial_d(D_a Z\Pi_a)$. Set
\begin{equation*}
 \rho_h(t)=j_0(t)+j_1(t)+k\kappa_h(t)\,,\qquad
 \int_0^T \rho_h(t)\,dt\le C_s k\,.
\end{equation*}
By~\eqref{eq:local-rates} the terms with a differentiated coefficient, as well as~$Q$ and~$\ell$, are bounded by~$C_s(1+|\partial_d F|)\rho_h$. The other derivatives of~$S$ and~$D_a Z$ occur in~\eqref{eq:local-mixed}. Finally
\begin{equation*}
 \partial_d^2 V_m=(D_y^2(P_mY)^p)^a[b,b]
              +(D_y(P_mY)^p)^a\partial_d^2\chi-\partial_d^2Z\,.
\end{equation*}
Thus~\eqref{eq:local-force} follows from~\eqref{eq:local-normalblock} by taking
\begin{align*}
 R_h&=C_s\big(R_h^0+(1+|\partial_d F|)\rho_h\big)\,,\\
 G_h&=C_s\big(G_h^0+|H_*|+|D_\omega H_*|+|(D_y^2(P_mY)^p)^a|\big)\,.
\end{align*}

\medskip
\noindent\emph{Step 3. The moving test and the conservative force.}
Let~$y_n$ be as in~\eqref{eq:new3-null-id}. If a scalar or tensor~$g$ satisfies the bound~$|g|\le R_h+G_h$, then
\begin{equation}\label{eq:local-product}
 \int_0^T\|y_n^r S_n g\|_h\,dt
 \le C_s k d_{nh}(y_n)\,.
\end{equation}
In fact the absolute kernel of~$S_n$ is bounded on~$L^\infty_\omega$ and~$L^4_\omega$ uniformly in~$n$. Use~$\sup_{W_h}\|y_n^r\|_{2,\omega}\le\sqrt h\,d_{nh}(y_n)$ with~$R_h$ and~\eqref{eq:local-label-four} with~$G_h$, then integrate~\eqref{eq:local-force}. The estimate holds also with the identity in place of~$S_n$ and with a bounded factor multiplying~$g$ before projection.

We first deduce
\begin{equation}\label{eq:local-test-variation}
 \int_0^T\|D_a\partial_t w_n\|_h\,dt
 \le C_s k d_{nh}(y_n)\,.
\end{equation}
In~$\partial_t w_n=(S_n(\beta F_t))y_n$ the derivative on~$y_n$ gives~$C_s\rho_h\|D_a y_n\|_h$. An angular derivative of the low frequency coefficient gives~$C_s n\rho_h\|y_n\|_h$ by the kernel estimate. For the depth derivative of the tangential columns apply~\eqref{eq:null-tangent-column} with~$P$ replaced by~$F_t$, placing the angular derivative on the cutoff kernel. In the remaining term the derivative falls on~$-\beta\partial_d V_m$ and is multiplied by~$y_n^r$. The derivative of~$\beta$ is bounded and~\eqref{eq:local-product} applies to~$\partial_d^2 V_m$. This gives~\eqref{eq:local-test-variation}.

For the force in~\eqref{eq:new3-null-id} separate~$(\mathrm{Id}-S_n)U_r\,y_n^r$ and~$(\mathrm{Id}-S_n)U_T\,y_n^\top$, with~$U_r,U_T$ defined above~\eqref{eq:null-tangent-column}. By~\eqref{eq:layer-taylor} and~\eqref{eq:local-product} with~$g=f$ the integral of the absolute value of the first pairing on~$W_h$, multiplied by~$n^3$, is at most~$C_s k s_{nh}d_{nh}(y_n)$.

For the second pairing set~$\mathscr C_{in}=(\mathrm{Id}-S_n)\Delta_i U_T$, so that~$i\gtrsim n$. We claim
\begin{equation}\label{eq:local-tangent-bands}
 i^3\sup_t\|\mathscr C_{in}\|_h+
 i^2\sup_t\|D_a\mathscr C_{in}\|_h\le C_s s_{ih}\,.
\end{equation}
The first term and the angular derivatives follow from the four fixed angular derivatives of~$\beta$ and~\eqref{eq:layer-taylor}. For the depth derivative use~\eqref{eq:null-tangent-column}. The term with~$D_\omega U_r$ has the angular factor~$i$ by equivariance of the spherical gradient. If a derivative falls on~$\beta$, the remaining fixed coefficient~$A$ has three bounded angular derivatives. Split~$A$ at~$\epsilon i$. The low frequencies give~$C_s i^{-1}\sum_{j\asymp i}u_{jh}$ after multiplication by~$i^2$, and the high frequencies give~$C_s i^{-1} a_h$ by~\eqref{eq:fixed-coefficient-tail} with~$q=3$. Both contributions are bounded by~$C_s s_{ih}$. This proves~\eqref{eq:local-tangent-bands}.

\begingroup\RevisionInk{}At fixed~$n$, multiplication by~$y_n^\top$ preserves collar~$H^1$ since~$y_n^\top$ is bounded, $D_a y_n^\top\in L^2_d L^\infty_\omega$ and~$H^1\hookrightarrow L^\infty_d L^2_\omega$. Thus~$\phi_i=\mathscr C_{in}y_n^\top$ have summable~$H^1$ norms by~\eqref{eq:local-tangent-bands} and~\eqref{eq:layer-small-sum}, and vanish at~$d_c$. Test~$M_\chi X=f$ on the whole ball before splitting $(f,\phi_i)_2=(S,D_a\phi_i)_2+(\ell,\phi_i)_2$ into layers. Thus the traction on the intermediate spheres does not enter the identity. Since~$|S|+|\ell|\le C_s\rho_h$ and~$\int_0^T\rho_h\,dt\le C_s k$, the layer contribution~$n^3\int_0^\tau\int_{W_h}(|S|\,|D_a\phi_i|+|\ell|\,|\phi_i|)\,da\,dt$ is bounded by
\begin{equation*}
 C_s k n^3 s_{ih}(i^{-2}\|y_n\|_h+i^{-3}\|y_n\|_{H^1(W_h)})
 \le C_s' k\big((n/i)^2+(n/i)^3\big)s_{ih}d_{nh}(y_n)
\end{equation*}
by~\eqref{eq:local-tangent-bands}. Since~$s_{ih}\le\max(i/n,n/i)^{1/2}s_{nh}$, summing over~$i\gtrsim n$ costs~$C_s k s_{nh}d_{nh}(y_n)$.\endgroup{}

\medskip
\noindent\emph{Step 4. The viscosity difference and the endpoints.}
\begingroup\RevisionInk{}For~$C=\mathsf C_s-\mathsf C_\chi$ put~$C_{<i}=S_{\epsilon i}C$ with fixed small~$\epsilon$. On each output band use the exact identity
\begin{align}
 \Delta_i(C F_t)&=\partial_t A_i+H_i,\qquad A_i=\Delta_i(C_{<i}P),\notag\\
 H_i&=\Delta_i\big((C-C_{<i})F_t-(\partial_t C_{<i})P\big).
 \label{eq:local-visc-primitive}
\end{align}
Both tensors have spectrum in band~$i$. Put~$r_h^*(t)=j_1(t)+k\sup_{W_h}\kappa_{c_1}(t,d)$. Then
\begin{equation}\label{eq:local-stress-bands}
 i^3\|A_i(t)\|_h\le C_s k s_{ih},\qquad
 i^3\|H_i(t)\|_h\le C_s r_h^*(t)s_{ih},\qquad
 \int_0^T r_h^*(t)\,dt\le C_s k.
\end{equation}
Indeed~$i^3\|C-C_{<i}\|_h\le C_s s_{ih}$ by~\eqref{eq:layer-taylor}. In the low products only~$P$ at degrees comparable to~$i$ contributes, including bounded degrees in the lowest bands. The cutoff factors are bounded by~$C_s k$ and~$C_s r_h^*$ respectively by~\eqref{eq:local-rates}, since~$C_t=-D_F\mathsf C(F)[F_t]$. The last estimate follows by integrating~$h^m e^{-2^{-m}c_1th^m}$. Put~$A=\sum_i A_i$. Summing~\eqref{eq:local-visc-primitive} and integrating by parts gives
\begin{equation*}
 \int_0^\tau(\partial_t A,D_a q_n)_2\,dt
   =[(A,D_a q_n)_2]_0^\tau+\int_0^\tau(A,D_a\partial_t w_n)_2\,dt .
\end{equation*}
For justification on the finite interval, $P\in H^1_t\mathcal A^3$, $C\in H^1_t L^\infty$. The low product defining~$A$ is bounded from~$L^\infty\times\mathcal A^3$ to~$\mathcal A^3$ by bounded band overlap. Thus~$A\in H^1_t L^2$, and the partial sums for~$\sum_i H_i$ converge in~$L^2_t L^2$ by the identity.\endgroup{}

\begingroup\RevisionInk{}For~$i\gtrsim n$, the pairing of~$H_i$ with~$D_a q_n$ and the endpoints of~$A_i$ cost~$C_s k(n/i)^3s_{ih}d_{nh}(y_n)$ on~$W_h$ after multiplication by~$n^3$, by~\eqref{eq:null-test-layers} and~\eqref{eq:local-stress-bands}. For~$i\ll n$, the pairing with~$D_a w_n$ vanishes by spectral support. In~$D_a(T_s y_n)$ only frequencies of~$T_s$ or~$D_aT_s$ above a fixed multiple of~$n$ contribute. The two tails in the supremum norm are bounded by~$C_s n^{-4}$ and~$C_s n^{-3}$, respectively, by~\eqref{eq:fixed-coefficient-tail}. The second is paired with~$y_n$ and gains~$n^{-1}$. Thus the low frequency contributions sum to at most\endgroup{}
\begin{equation*}
 C_s k n^{-1}\sum_{i\ll n}i^{-3}s_{ih}d_{nh}(y_n)
 \le C_s' k s_{nh}d_{nh}(y_n)\,.
\end{equation*}
The same calculation for the sum over~$i\gtrsim n$ uses~$\sum_{i\gtrsim n}(n/i)^3 s_{ih}\le C s_{nh}$.

Adding the integral from the preceding product rule to the term containing the time derivative of the test in~\eqref{eq:new3-null-id}, we obtain
\begingroup\RevisionInk{}\begin{equation}\label{eq:local-test-derivative}
\int_0^\tau(A-\mathsf C_s P,D_a\partial_t w_n)_2\,dt .
\end{equation}
By the support of the differentiated test only bands comparable to~$n$ enter the first slot. On~$W_h$ their~$L^2$ norm times~$n^3$ is at most~$C_s s_{nh}$ by~\eqref{eq:local-stress-bands} and~\eqref{eq:layer-taylor}. Thus~\eqref{eq:local-test-variation} gives the same bound~$C_s k s_{nh}d_{nh}(y_n)$ for the layer contribution. Applying~\eqref{eq:null-test-layers} to the endpoints of~$a_s(x,w_n)$ gives this bound as well.\endgroup{}

\medskip
\noindent\emph{Step 5. The fixed coefficients.}
Define~$p_{nh}=\mathcal L_{nh}(\mathsf C_s P(0),0)$. By~\eqref{eq:null-pairings}, $\|p\|_{\ell^2}\le C_s\sqrt e$. Combining the estimates just proved with~\eqref{eq:null-momentum-remainder} gives
\begin{equation}\label{eq:local-before-commutation}
 n^3|a_s(x(\tau),T_s y_n)|
 \le C_s\sum_h (p_{nh}+r_{nh}+k s_{nh})d_{nh}(y_n)\,.
\end{equation}
We took absolute values only after cancelling the conservative force or applying the product rule to the original tests. Thus the traction on the intermediate spheres does not enter the estimate. By the Cauchy--Schwarz inequality in~$h$, the majorants are summable over the entire collar.

Apply~\eqref{eq:local-before-commutation} to~$y_n=\Delta_n^* y$. These labels belong to~$\mathcal N$ since~$R_0$ is radial, and~$d_{nh}(y_n)\le C_s d_{nh}(y)$. The difference between~$a_s(V_n,T_s y)$ and~$n^3 a_s(x,T_s y_n)$ consists of commutators of~$Q_n$ with the two fixed maps
\begin{equation*}
 A[P]=T_s^\top\mathsf C_s P\,,\qquad
 B[P]=(D_aT_s)^*\mathsf C_s P\,,
\end{equation*}
paired respectively with~$D_a y$ and~$y$. The first commutator has~$L^2(W_h)$ norm at most~$C_s n^{-1/2}s_{nh}$ by the linear case of~\eqref{eq:layer-taylor}. For the second map the low frequencies of~$B$ give at most~$C_s\sum_{i\asymp n} u_{ih}$ by the angular support rule, and the tail above~$\epsilon n$ gives~$C_s(a_h+n^{-3}u_{nh})$ by the three bounded angular derivatives. The factor~$n^{-1}$ from~$y$ therefore gives the same bound for this pairing after multiplication by~$d_{nh}(y)$.

For~$n>N$ we may thus take
\begin{equation*}
 b_{nh}=C_s\big(p_{nh}+r_{nh}+\varepsilon_{nh}\big)\,.
\end{equation*}
\begingroup\RevisionInk{}For~$n\le N$ take~$b_{nh}=C_s u_{nh}$ directly. For the high-frequency tail use~$\|P\|_\infty+M_i\le C_s k$, giving~$u_{ih}\le C_s k\min(1,i^3\sqrt h)$. Splitting at~$h=i^{-6}$ and convolving by~\eqref{eq:layer-envelope} yields
\begin{equation*}
 \|(u_{ih})_h\|_{\ell^2}\le C_s k\sqrt{1+\log i},\qquad
 \|(s_{nh})_h\|_{\ell^2}\le C_s' k\sqrt{1+\log n}.
\end{equation*}
Choose~$N$ with~$C_s(\sum_{n>N}n^{-1}(1+\log n))^{1/2}\le\eta/3$ in the dyadic sum. Apply~\eqref{eq:layer-fixed} with this fixed~$N$, \eqref{eq:null-momentum-remainder} with reduced tolerance and~\eqref{eq:layer-small-sum} to~$k s_{nh}$. This proves~\eqref{eq:kernel-local} by homogeneity.\endgroup{}
\end{proof}

\section{Recovery of the displacement}\label{round:shells}

\begingroup\RevisionInk{}The density variation and the viscous pairing on its kernel control complementary parts of the displacement. We construct one right inverse for all three depth ranges. It corrects a tangential test near the surface, gives a spectral gap on deep layers and recovers the displacement from a density estimate at intermediate depths.

\subsection{A right inverse on angular bands}\label{sec:den-quotient}
In this section we put~$\mathcal T=T_s^{-1}=b_s F_s^{-1}$. On a collar~$0<d<D$ let
\begin{equation*}
 r=R_*-d,\qquad p_0=r^2 R_0,\qquad \phi=r^{-2}p_0'\,,
\end{equation*}\endgroup{}
where a prime denotes differentiation in~$d$. The radial reference enthalpy~$h(R_0)$ has a simple zero and bounded second derivative, as in Lemma~\ref{attack:lift}. Thus~$h(R_0)=c_0 d+O(d^2)$ and~$\partial_d h(R_0)=c_0+O(d)$ with~$c_0>0$. Since~$R_0$ is a constant multiple of~$h(R_0)^{m-1}$, for~$D$ small we have
\begin{equation*}
 R_0\asymp d^{m-1}\,,\qquad
 \frac{\phi}{R_0}=\frac{p_0'}{p_0}=\frac{m-1}{d}+O(1)\,,\qquad
 h'(R_0)\asymp d^{2-m}\,.
\end{equation*}
\begingroup\RevisionInk{}In particular~$\phi>0$. We work within this collar, decreasing~$d_c$ if necessary. With~$w=w^r n_a+w^\top$, $\partial_r=-\partial_d$, define
\begin{equation}\label{den:radial}
 \mathcal Q w=-R_0^{-1}\operatorname{div}(R_0 w)
 =\frac{(p_0 w^r)'}{p_0}-r^{-1}\operatorname{div}_S w^\top
 =\frac{\phi}{R_0}w^r+(w^r)'-r^{-1}\operatorname{div}_S w^\top .
\end{equation}
The first term of the last expression need not be square integrable at zero depth. All these operations intertwine simultaneous rotations. For large~$n$ let~$\mathbb P_n$ be the orthogonal projection onto a fixed enlargement of band~$n$ on each tensor rank. Its degrees are comparable to~$n$ and include all products of band~$n$ with coefficients of degree at most~$\epsilon_0 n$, for a fixed sufficiently small~$\epsilon_0>0$.

Let~$O=\{a<d<b\}$ with~$0\le a<b\le d_c$ and~$b-a\ge1/n$. For a trace~$p=\mathbb P_n p$ at~$b$ there is a linear extension in this band, supported on~$b-1/(2n)\le d\le b$, with
\begin{equation}\label{eq:fixed-extension}
 \mathcal Q\mathscr E_b p=0,\qquad (\mathscr E_b p)(b)=p,\qquad
 \|\mathscr E_b p\|_{H^1(O)}\le C_s\sqrt n\,\|p\|_{2,\omega}.
\end{equation}
Choose smooth~$\rho,\theta$ on~$[0,\infty)$ supported in~$[0,1/2)$, with~$\rho(0)=1$, $\theta(0)=0$, $\int\rho=0$, $\int\theta=1$. For~$s'=n(b-d)$ set
\begin{align*}
 rR_0 y^\top&=r(b)R_0(b)\rho(s')p^\top
       -n p_0(b)\theta(s')\nabla_S(-\Delta_S)^{-1}p^r,\\
 p_0 y^r&=\int_a^d r(v)R_0(v)\operatorname{div}_S y^\top(v)\,dv .
\end{align*}
Then~$y=\mathscr E_b p$ has the prescribed trace by the two integral conditions and positivity of the angular degrees. On the support~$R_0\asymp R_0(b)$, $|R_0'/R_0|\le C_s n$. On this band the gradient of the inverse spherical Laplacian has operator norm at most~$C_s/n$, and the spherical divergence has operator norm at most~$C_s n$. Thus~$\|y(d)\|_{2,\omega}+n^{-1}\|y'(d)\|_{2,\omega}\le C_s\|p\|_{2,\omega}$, proving~\eqref{eq:fixed-extension}.

For~$f=\mathbb P_n f\in L^2(O)$ there is a linear right inverse in this band satisfying
\begin{equation}\label{eq:fixed-right-inverse}
 \mathcal Q\mathscr R_O f=f,\qquad
 (\mathscr R_O f)|_{d=a,b}=0,\qquad
 \|\mathscr R_O f\|_{H^1(O)}\le C_s\|f\|_{2,O}.
\end{equation}
Extend~$f$ by zero for~$d<a$ and use~\eqref{eq:angular-poisson-lift} up to depth~$b$, with~$\pi=p_0$ and input~$f$. Its solution~$v$ has zero trace at~$a$. The estimates there are independent of~$a,b$ by the bound~$p_0(y)/p_0(d)\le C_s(y/d)^{m-1}$ for~$y\le d$ and unit mass of~$\lambda e^{-\lambda d}$ on the half-line. Thus~$\|v'\|_2+n\|v\|_2\le C_s\|f\|_2$. The interval trace inequality on~$(b-1/n,b)$ gives
\begin{equation*}
 n\|v(b)\|_{2,\omega}^2\le C_s(\|v'\|_{2,O}^2+n^2\|v\|_{2,O}^2).
\end{equation*}
Subtract~$\mathscr E_b(v(b))$ to obtain~\eqref{eq:fixed-right-inverse}.\endgroup{}
\subsection{The equation on an angular band}\label{sec:layer-momentum}

We estimate~$\mathfrak U$ in~\eqref{eq:layer-norms}. A single form of the momentum equation will be used in three regions. When~$nh$ is small, integration in depth gives a scalar equation for the compression and Lemma~\ref{lem:kernel-local} gives the two remaining components. When~$nh$ is large, the pressure form has a spectral gap on the orthogonal complement of its kernel on a slightly larger layer. For the intermediate values of~$nh$, we estimate the density over a time interval of length at most~$A n^m$ preceding the observation. All three arguments use the viscosity and the density variation of the fixed reference star.

\paragraph{The primitive of the viscous stress.}
\begingroup\RevisionInk{}Use the cutoff of~\eqref{eq:local-visc-primitive}. Put~$B=\mathsf C_\chi-\mathsf C_s$, $B_{<n}=S_{\epsilon n}B$ and\endgroup{}
\begin{align*}
 Y_n&=Q_n[(\mathsf C_s+B_{<n})P]\,,\qquad
 m_n^v=Q_n(\bar R P_mW)\,,\\
 E_n^v&=Q_n\big[(\partial_t B_{<n})P-(B-B_{<n})P_t\big]\,,\qquad
 T_n^v=Q_n T_{\rm ph}^m\,,\\
 g_n&=Q_n[\bar R(g_\chi-g_s)]\,,\qquad
 l_n=Q_n(\bar R P_m B_\chi W)\,,\\
 \mathsf P_n&=Q_n(-\pi\operatorname{cof}F+\pi_s\operatorname{cof}F_s)\,.
\end{align*}
Here~$T_{\rm ph}^m=\mathcal P_m T_{\rm ph}$, where~$\mathcal P_m$ acts on tensors as in~\eqref{eq:null-sector}. The field~$g_\chi$ includes the centrifugal term. For any time-independent vector test~$\varphi\in H^1(B)$ supported in~$\{d\le d_c\}$,
\begin{align}
 \frac{d}{dt}\big\{(Y_n,D_a\varphi)_2+(m_n^v,\varphi)_2\big\}
       +(\mathsf P_n,D_a\varphi)_2
 &= (E_n^v+T_n^v,D_a\varphi)_2
       -(g_n+l_n,\varphi)_2\,.\label{eq:layer-momentum}
\end{align}
Indeed, subtract hydrostatic balance from~\eqref{eq:null-momentum}, using the Piola formula for the pressure. Test by~$\mathcal P_m Q_n^*\varphi$ with the axial average and reflection in~\eqref{eq:null-sector} and transfer the projection to the coefficients. All projections commute with the gradient under simultaneous rotations. The identity
\begin{equation*}
 Q_n(\mathsf C_\chi P_t)=\partial_t Y_n-E_n^v
\end{equation*}
\begingroup\RevisionInk{}is~\eqref{eq:local-visc-primitive} with~$C=-B$. These differentiations hold in distributions in time, with continuous primitives on the finite strong solution interval. In particular~$P\in H^1_t L^2$ and~$B\in H^1_t L^\infty$ by Proposition~\ref{axis:reduction} and~\eqref{loc:anisotropic}, and~$W\in H^1_t H$ gives continuity of the mass term. The tests can have arbitrary outer trace. Here~$\mathcal P_m$ acts on a matrix field~$A$ by averaging~$R A(R^{-1}a)R^\top$ as in~\eqref{eq:null-sector}.\endgroup{}

Denote the derivative at~$F_s$ of the negative pressure stress by~$\mathsf L_s$. In particular
\begin{align}
 \mathsf L_s[A]:D
 &=J_s\pi_s\big\{(\gamma-1)\operatorname{tr}(AF_s^{-1})\operatorname{tr}(DF_s^{-1})
                +\operatorname{tr}(AF_s^{-1}DF_s^{-1})\big\}\,.\label{eq:layer-linear-pressure}
\end{align}
\begingroup\RevisionInk{}Here~$A,D$ are matrices. Since~$\pi_s=P_{\rm ref}J_s^{-\gamma}$, the right side equals~$d^m$ times a bilinear form in~$A$ and~$D$ whose coefficients depend smoothly on~$F_s$ and~$P_{\rm ref}/d^m$. With~$\varepsilon_{nh},s_{nh}$ from~\eqref{eq:layer-envelope} and~$j_1,c_1$ from~\eqref{eq:local-rates} we have\endgroup{}
\begin{align}
 \sup_t\big(\|Y_n-\mathsf C_s D_a V_n\|_h
       +h^{-m}\|\mathsf P_n-\mathsf L_s[D_a V_n]\|_h\big)
 &\le C_s\varepsilon_{nh}\,,\notag\\
 \|E_n^v(t)\|_h
 &\le C_s s_{nh}\big(j_1(t)+k\sup_{W_h}\kappa_{c_1}(t,d)\big)\,.\label{eq:layer-errors}
\end{align}
\begingroup\RevisionInk{}For the pressure use~\eqref{eq:layer-taylor} with the fixed factors~$(F_s,P_{\rm ref}/d^m)$, which have four bounded angular derivatives. Its linear case bounds the commutator with~$\mathsf C_s$ by~$C_s n^{-1/2}s_{nh}$. The remaining two terms are~$-n^3 A_n$ in~$Y_n$ and~$n^3 H_n$ in~$E_n^v$, controlled by~\eqref{eq:local-stress-bands}.\endgroup{}

\paragraph{The volume terms and the time integral.}
For the momentum and the change in the effective body force on each angular band, we have
\begin{equation}\label{eq:layer-bodies}
 \sup_t\|m_n^v\|_h\le C_s k h^{(m-1)/2}\,,\qquad
 \sup_t\|g_n\|_h\le C_s k h^{m-1/2}\,.
\end{equation}
The first estimate follows from~\eqref{eq:layer-third-mass}. For the second apply~\eqref{eq:gravity-gradient-four} on each sphere and integrate in depth, using~$\bar R=b_s R_0$. The remaining terms have integrable norms. Put~$\mathcal O_c=\{0<d<d_c\}$ and for~$O\subset\mathcal O_c$ write
\begin{equation*}
 f_n(O)=\int_0^T\big(\|T_n^v\|_{2,O}+n^{-1}\|l_n\|_{2,O}\big)\,dt\,.
\end{equation*}
The factor~$n^{-1}$ will come from either a test in an enlarged band or the length of the radial interval. Minkowski's inequality and angular almost orthogonality give
\begin{align}
 \left(\sum_n f_n(\mathcal O_c)^2\right)^{1/2}
 &\le C_s\int_0^T\big(\|T_{\rm ph}\|_{\mathcal A^3}
                     +\|\bar R B_\chi W\|_{\mathcal A^2}\big)\,dt
 \le C_s'\sqrt{e t_0}\,.\label{eq:layer-integrable}
\end{align}
We used the estimates in the proof of~\eqref{eq:null-momentum-remainder}. Also~$\sum_h f_n(W_h)^2\le f_n(\mathcal O_c)^2$ by Minkowski's inequality.

We estimate the time integral of~$E_n^v$ first on a single layer and then on a collar. On each layer we have
\begin{equation}\label{eq:layer-visc-time}
 \int_0^T\|E_n^v\|_h\,dt\le C_s k s_{nh}
\end{equation}
by~$\sup_{W_h}\kappa_{c_1}\le h^m\exp(-2^{-m}c_1 t h^m)$. For the collar estimate let~$O_b=\{0<d<b\}$ with~$0<b\le d_c/2$, and let~$I\subset[0,T]$ be an interval. Then
\begin{align}
 \int_I\|E_n^v\|_{2,O_b}\,dt
 &\le C_s k\big(1+\log(2+|I|b^m)\big)
                  \left(\sum_{h\le2b}s_{nh}^2\right)^{1/2}\,.\label{eq:layer-visc-window}
\end{align}
Indeed the layers meeting~$O_b$ have~$h\le2b$. Sum the squares in~\eqref{eq:layer-errors} at fixed~$t$ and use~$\sup_{d<2b}\kappa_{c_1}\le C_s\min(b^m,t^{-1})$. This decreasing upper bound has its largest integral over an interval of length~$|I|$ when the left endpoint is zero.

\subsection{Wavelengths longer than the depth}\label{sec:fixed-shallow}

For~$0<\delta<1/4$ let
\begin{equation*}
 U_-=\left(\sum_{nh\le\delta} u_{nh}^2\right)^{1/2}\,.
\end{equation*}
All layer sums refer to~$h\le d_c$. We prove that, for every~$\eta>0$ and sufficiently small~$k$,
\begin{equation}\label{eq:fixed-shallow}
 U_-\le C_s\sqrt\delta\,M+C_{s,\eta}\sqrt e+\eta(k+\mathfrak U)\,.
\end{equation}
The constants and the threshold on~$k$ are independent of~$\delta$.

\paragraph{Normal traction.}
Write~$Z_n^r=D_a V_n n_a$, $\xi_s=F_s^{-\top}n_a$ and~$\Pi_a=\mathrm{Id}-n_a\otimes n_a$. In this subsection the superscript in~$Z_n^r$ denotes the normal column, which is vector valued. Throughout the estimates of this subsection we take~$nh\le\delta$. We use
\begin{equation}\label{eq:fixed-shallow-trace}
 \|D_a V_n(t)\Pi_a\|_h+n\|V_n(t)\|_h
 \le C_s\sqrt{nh}\,M_n\,.
\end{equation}
Indeed, the angular spectral gap gives~$n\|V_n\|_{2,\mathcal O_c}\le C_s M_n$. For the lowest band the same bound follows from the term of order zero in the Sobolev norm. The one-dimensional trace estimate gives~$\sup_d\|V_n(d)\|_{2,\omega}\le C_s n^{-1/2}M_n$ in the collar. The tangential derivative is bounded on each sphere by~$C_s n\|V_n(d)\|_{2,\omega}$.

Define the operators
\begin{align*}
 \mathcal I_r g(d)&=r(d)^{-2}\int_0^d r(y)^2 g(y)\,dy\,,\\
 \mathcal D A&=\mathcal I_r[r^{-1}\operatorname{div}_{\mathbb S^2}(A\Pi_a)]\,,
 &\mathcal N_r A&=A n_a-\mathcal D A\,.
\end{align*}
For~$A$ in band~$n$ and any vector field~$g$ we have
\begin{align}
 \|\mathcal D A\|_h+n\|\mathcal I_r g\|_h
 &\le C_s nh\sum_{l\le h}\sqrt{l/h}\,(\|A\|_l+\|g\|_l)\,.\label{eq:inner-sum}
\end{align}
In fact the angular divergence gives a factor~$C_s n$, and integration over~$W_l$ followed by the~$L^2$ norm on~$W_h$ gives~$C_s\sqrt{lh}$. The operator~$(\mathcal H a)_{nh}=\sum_{l\le h}\sqrt{l/h}\,a_{nl}$ has~$\ell^2$ norm at most~$(1-2^{-1/2})^{-1}$ by dyadic convolution.

For the quantity~$Y_n^r$ defined below, integration of~\eqref{eq:layer-momentum} in depth gives
\begin{align}
 Y_n^r&=\mathcal N_r Y_n+\mathcal I_r m_n^v\,,\notag\\
 \partial_t Y_n^r+\mathcal N_r\mathsf P_n
 &=\mathcal N_r(E_n^v+T_n^v)-\mathcal I_r(g_n+l_n)\,.\label{eq:fixed-traction}
\end{align}
To verify the integration constant, test first in time. Let~$A=\partial_t Y_n+\mathsf P_n-E_n^v-T_n^v$ and~$g=\partial_t m_n^v+g_n+l_n$ denote the resulting stress and volume term after testing against the same compactly supported smooth time function. The weak equation with a spatial test~$\eta(d)\psi(\omega)$ reads
\begin{equation*}
 -\int_0^{d_c}\eta'\langle r^2 A n_a,\psi\rangle_\omega\,dd
 =\int_0^{d_c}\eta
     \langle r\operatorname{div}_{\mathbb S^2}(A\Pi_a)-r^2g,\psi\rangle_\omega\,dd\,.
\end{equation*}
For each smooth~$\psi$ the right side defines an~$L^1$ derivative of the radial pairing. Since~$\eta$ vanishes near~$d_c$, the boundary term after integration by parts is the trace of the radial pairing at zero multiplied by~$\eta(0)$. The latter value is arbitrary, so the trace of the pairing vanishes. Hence~$\mathcal N_r A+\mathcal I_r g=0$ by density in the angular variable. This proves~\eqref{eq:fixed-traction} in time distributions. Its right side and the pressure term belong to~$L^1(0,T;L^2(W_h))$ for fixed~$h,n,T$, giving the absolutely continuous representative of~$Y_n^r$.

The normal matrices of the two linear stresses are explicit. With~$\mathsf A_s z=(\mathsf C_s(z\otimes n_a))n_a$,
\begin{align*}
 \mathsf A_s z&=J_s\big(\mu|\xi_s|^2 z+(\mu+\lambda)(\xi_s\cdot z)\xi_s\big)\,,\\
 \mathsf L_s[z\otimes n_a]n_a&=\gamma J_s\pi_s(\xi_s\cdot z)\xi_s\,.
\end{align*}
The second equality follows by testing~\eqref{eq:layer-linear-pressure} against~$v\otimes n_a$. Set
\begin{align*}
 q_n^r&=\xi_s\cdot Y_n^r\,,\qquad a_s^r=\nu J_s|\xi_s|^2\,,\qquad
 \lambda_s^r=\gamma\pi_s/\nu\,,\\
 D_n^r&=q_n^r-a_s^r\,\xi_s\cdot Z_n^r\,,\\
 G_n^r&=\xi_s\cdot\big(\mathsf L_s[Z_n^r\otimes n_a]n_a-\mathcal N_r\mathsf P_n
                                      -\mathcal I_r g_n\big)\,,\\
 F_n^r&=\xi_s\cdot\big(\mathcal N_r(E_n^v+T_n^v)-\mathcal I_r l_n\big)\,.
\end{align*}
It follows that
\begin{equation}\label{eq:fixed-compression}
 \partial_t q_n^r+\lambda_s^r q_n^r
       =\lambda_s^r D_n^r+G_n^r+F_n^r\,,
 \qquad c_s h^m\le\lambda_s^r\le C_s h^m\quad\hbox{on }W_h\,.
\end{equation}

Let~$f_{nh}=f_n(W_h)$ and~$\widetilde{\mathcal H}=\mathrm{Id}+\mathcal H$. Equations~\eqref{eq:layer-errors}, \eqref{eq:layer-bodies}, \eqref{eq:layer-visc-time}, \eqref{eq:fixed-shallow-trace} and~\eqref{eq:inner-sum} yield
\begin{align}
 \sup_t(\|D_n^r\|_h+h^{-m}\|G_n^r\|_h)
 &\le C_s\big(\sqrt{nh}\,M_n+(\widetilde{\mathcal H}\varepsilon)_{nh}
                            +k\sqrt h\big)\,,\notag\\
 \int_0^T\|F_n^r\|_h\,dt
 &\le C_s\big(\widetilde{\mathcal H}(k s+f)\big)_{nh}\,.\label{eq:fixed-shallow-errors}
\end{align}
For the first line the tangential columns give~$\sqrt{nh}\,M_n$. The two integrals~$\mathcal D Y_n$ and~$h^{-m}\mathcal D\mathsf P_n$ are bounded by~$C_s nh(M_n+(\mathcal H\varepsilon)_{nh})$ since~$\sum_{l\le h}\sqrt{l/h}\,\|D_a V_n(t)\|_l\le C M_n$ and~$l^m\le h^m$. The mass term is bounded by~$C_s k h^{(m+1)/2}$ and the gravitational integral by~$C_s k h^{m+1/2}$ before division by~$h^m$. In the second line integrate~\eqref{eq:inner-sum} term by term. The integral of~$l_n$ in depth supplies the factor~$nh$ multiplying~$n^{-1}\|l_n\|_l$.

Use~$a_s^r\asymp1$ and solve~\eqref{eq:fixed-compression} with its integrating factor. The kernel~$h^m e^{-c_s h^m t}$ has integral~$1/c_s$. Bound~$q_n^r(0)$ by~$C_s\|D_a V_n(0)\|_h+\|D_n^r(0)\|_h$. We thus obtain
\begin{align}
 \sup_t\|\xi_s\cdot Z_n^r(t)\|_h
 &\le C_s\big(\|D_a V_n(0)\|_h+\sqrt{nh}\,M_n+k\sqrt h
                   +(\widetilde{\mathcal H}(\varepsilon+f))_{nh}\big)\,.\label{eq:fixed-normal}
\end{align}

\paragraph{A tangential test with zero weighted divergence.}
\begingroup\RevisionInk{}Take~$2/n<d_c$. For~$B_n^*=(\sum_l b_{nl}^2)^{1/2}$ with~$b$ from Lemma~\ref{lem:kernel-local}, we claim
\begin{equation}\label{eq:fixed-tangent}
 \|\mathbb P_n(\Pi_a T_s^\top\mathsf A_s Z_n^r)\|_h
 \le C_s\big(\sqrt{nh}\,M_n+b_{nh}+nh B_n^*\big).
\end{equation}
Take any tangential~$p=\mathbb P_n p$ on~$W_h$ with~$\|p\|_h\le1$, extended by zero. Set~$O=\{0<d<2/n\}$ and
\begin{equation*}
 y_0(d)=\int_d^{2/n}p(v)\,dv,\qquad y=y_0-\mathscr R_O\mathcal Q y_0 .
\end{equation*}
The field~$y_0$ is tangential, supported at~$d\le h$, with~$\|y_0\|_2\le C_s h$ and~$-y_0'=p$. Thus~$\|\mathcal Q y_0\|_2\le C_s nh$ by~\eqref{den:radial}. By~\eqref{eq:fixed-right-inverse} the zero extension of~$y$ belongs to~$\mathcal N$ and
\begin{equation*}
 \|D_a(T_s y)-(T_s p)\otimes n_a\|_2\le C_s nh,\qquad
 \left(\sum_l d_{nl}(y-y_0)^2\right)^{1/2}\le C_s nh .
\end{equation*}
For the second estimate the correction has zero outer trace. For its radial component~$v$ the interval trace inequality gives
\begin{equation*}
 \sum_l l^{-1}\sup_{W_l}\|v(d)\|_{2,\omega}^2
 \le C_s(\|v/d\|_2^2+\|v'\|_2^2)\le C_s'\|v'\|_2^2
\end{equation*}
by Hardy's inequality, and the value term follows from the angular gap. Also~$d_{nl}(y_0)\le\mathbf1_{\{l=h\}}+C_s n\|y_0\|_l$. Apply~\eqref{eq:kernel-local} and Cauchy--Schwarz in~$l$. Replacing~$D_a(T_s y)$ by its leading term changes the pairing by at most~$C_s nh M_n$. The contribution of the tangential columns of~$D_a V_n$ is bounded by~$C_s\sqrt{nh}\,M_n$ by~\eqref{eq:fixed-shallow-trace}. The remaining pairing is~$\int_{W_h}\mathsf A_s Z_n^r\cdot T_s p\,da$. Taking the supremum over~$p$ proves~\eqref{eq:fixed-tangent}, since~$\Pi_a$ commutes with~$\mathbb P_n$.\endgroup{}

\paragraph{Recovery of the normal column.}
We have~$T_s^\top\xi_s=n_a/b_s$ and therefore
\begin{equation*}
 \Pi_a T_s^\top\mathsf A_s z=\mu J_s|\xi_s|^2\Pi_a T_s^\top z\,.
\end{equation*}
The restriction of~$T_s$ to~$n_a^\perp$ is an isomorphism onto~$\xi_s^\perp$ with uniformly bounded inverse. Thus~$|z|\le C_s(|\xi_s\cdot z|+|\Pi_a T_s^\top\mathsf A_s z|)$. In the second expression with~$z=Z_n^r$ the part outside~$\mathbb P_n$ is bounded in~$L^2(W_h)$ by~$C_s n^{-1}\|Z_n^r\|_h$, by cutting off the fixed coefficient at~$\epsilon_0 n$ and estimating its tail. Absorb it for large~$n$ and apply~\eqref{eq:fixed-normal} and~\eqref{eq:fixed-tangent}.

For~$n>N$ sum the resulting bounds and~\eqref{eq:fixed-shallow-trace} in~$\ell^2$ after taking the time supremum on each layer. The two geometric sums which involve the threshold are
\begin{equation*}
 \sum_{h\le\delta/n}nh\le2\delta\,,\qquad
 \sum_{n>N}\sum_{h\le\delta/n}h\le C\delta/N\,.
\end{equation*}
\begingroup\RevisionInk{}The contribution of the correction in~\eqref{eq:fixed-tangent} is bounded by~$C_s\delta\|(b_{nh})\|_{\ell^2}$ since~$\sum_{h\le\delta/n}(nh)^2\le 2\delta^2$. By~\eqref{eq:layer-integrable}, \eqref{eq:layer-small-sum} and~\eqref{eq:kernel-local}, the~$\ell^2$ norm over~$n>N$, $nh\le\delta$ is at most\endgroup{}
\begin{equation*}
 C_s\sqrt\delta\,M+C_{s,\epsilon}\sqrt e+C_s(\epsilon+N^{-1/2})k+
                  C_s(k+N^{-1/2})\mathfrak U
\end{equation*}
for arbitrary~$\epsilon>0$ and sufficiently small~$k$. Here the initial values have squared sum at most~$C_s e$ by~\eqref{axis:initial}. Choose~$\epsilon$ small, then~$N$ large and then~$k$ small in terms of~$\eta$. For~$n\le N$ use~\eqref{eq:layer-fixed} with the remaining tolerance. This proves~\eqref{eq:fixed-shallow}.

\subsection{The pressure form on an enlarged band}\label{sec:layer-form}

For the remaining wavelengths we use the change of variables~$v=T_s z$ since the operator~$C(T_s z)=-\operatorname{div}(R_0z)$ preserves the angular spectrum. Let~$O$ be one of the two regions
\begin{equation*}
 G_h=\{h/4<d<2h\}\quad(2h\le d_c,\ nh\ge1)\,,
 \qquad O_b=\{0<d<b\}\quad(2b\le d_c,\ nb\ge1)\,.
\end{equation*}
\begingroup\RevisionInk{}Write~$R=h$ or~$R=b$, respectively. On~$G_h$ take a radial~$\zeta$ with compact support in~$G_h$, equal to one on~$W_h$ and with~$|D_a\zeta|\le C/h$. On~$O_b$ take~$\zeta=1$. For large~$n$ let~$\mathcal V_{n,O}$ be the subspace of~$H^1(O;\mathbb R^3)$ with~$\mathbb P_n z=z$ and zero trace at each artificial boundary. The trace at the stellar surface is free. Define\endgroup{}
\begin{align}
 (z,u)_a&=a_s(T_s z,T_s u)\,,\qquad
 \mathcal Q z=-R_0^{-1}\operatorname{div}(R_0z)\,,\notag\\
 (K z,u)_a&=\int_O H_s^{\rm den} R_0^2\,\mathcal Q z\,\mathcal Q u\,da
              =:\mathcal B_O(T_s z,T_s u)\,.\label{eq:fixed-density-form}
\end{align}
Here~$a_s$ is restricted to~$O$, and~$K=K_{n,O}$ denotes the operator in this scalar product. The form~$\mathcal B_O(v,\varphi)=\int_O H_s^{\rm den} Cv\,C\varphi\,da$ is also defined for fields with nonzero traces. The weight~$H_s^{\rm den}R_0^2$ is comparable to~$d^m$.

Zero extension through the artificial boundaries and Korn's inequality on the fixed ball show that~$\|z\|_a\asymp\|z\|_{H^1(O)}$, uniformly in~$n,O$. Indeed~$T_s z$ vanishes on a fixed central ball after extension, and multiplication by~$T_s^{\pm1}$ preserves~$H^1$. On the enlarged band the spectral gap in angle gives~$n\|z\|_{2,O}\le C_s\|D_a z\|_{2,O}$. For arbitrary~$v\in H^1(O)$, \eqref{eq:fixed-density-form} and the radial weight give
\begin{equation}\label{eq:layer-form-bound}
 \mathcal B_O(v,v)^{1/2}
 \le C_s R^{m/2}\big(\|D_a v\|_{2,O}+R^{-1}\|v\|_{2,O}\big)\,.
\end{equation}
This follows from~$|D_a\log R_0|\le C_s/d$ and~$m>2$. Since~$nR\ge1$, the operator~$K$ is bounded, nonnegative and self-adjoint, with~$\|K\|\le C_s R^m$. For~$\varphi$ with zero artificial traces the pressure identity~\eqref{eq:pressure-positive} at the reference star reads
\begin{align}
 (\mathsf L_s[D_a v],D_a\varphi)_{2,O}
 &=\mathcal B_O(v,\varphi)
   +\int_{\Psi_s(O)}s\,D_y^2 h(s)[v^p,\varphi^p]\,dy\,.\label{eq:layer-pressure-form}
\end{align}
Here~$v^p=v\circ\Psi_s^{-1}$ and the same convention applies to~$\varphi$. In fact~$(\operatorname{div}_y(sv^p))\circ\Psi_s=-Cv/J_s$. The boundary calculation is the one in~\eqref{eq:pressure-positive}, with the test first vanishing near both artificial boundaries on~$G_h$. The last integral has absolute value at most~$C_s R^{m-1}\|v\|_{2,O}\|\varphi\|_{2,O}$ by the bounded Hessian of the equilibrium enthalpy.

\paragraph{Projection and trace.}
Set~$v_n=\mathbb P_n\mathcal T V_n$ and~$U_n(O)=\sup_t\|D_a V_n(t)\|_{2,O}$. For each~$t$,
\begin{equation}\label{eq:layer-projection}
 \|D_a(T_s v_n-V_n)\|_{2,O}+n\|T_s v_n-V_n\|_{2,O}
 \le C_s n^{-1} U_n(O)\,.
\end{equation}
To see this, subtract the low frequencies of~$\mathcal T$ in~$(\mathrm{Id}-\mathbb P_n)(\mathcal T V_n)$. The product with the low frequencies lies in the enlarged band. The remaining coefficient and its gradient are bounded by~$C_s n^{-1}$ and~$C_s$, respectively, by the fixed angular regularity. Use~$\|V_n\|_{2,O}\le C_s n^{-1}U_n(O)$ and the commutation of the projection with~$D_a$.

\begingroup\RevisionInk{}On~$G_h$ put~$\ell=0$. On~$O_b$ take~$\ell=\mathscr E_b(v_n(b))$ from~\eqref{eq:fixed-extension}, continuous in time in~$H^1(O_b)$ by the trace theorem and continuity of~$V_n$ in~$H^1$. Then~$z=\zeta v_n-\ell\in\mathcal V_{n,O}$. For~$u\in\mathcal V_{n,O}$ set~$\varphi=\zeta T_s u$, extended by zero. Define~$D_n^v\in\mathcal V_{n,O}$ by\endgroup{}
\begin{equation}\label{eq:fixed-primitive}
 (z-D_n^v,u)_a=(Y_n,D_a\varphi)_{2,O}+(m_n^v,\varphi)_{2,O}\,.
\end{equation}
We have~$\|D_a\varphi\|_{2,O}+n\|\varphi\|_{2,O}\le C_s\|u\|_a$ since~$nR\ge1$. In~\eqref{eq:layer-momentum} this gives
\begin{align}
 (z-D_n^v)' +Kz&=F_n^p+F_n^i\,,\label{eq:layer-evolution}\\
 (F_n^p,u)_a&=(Kz,u)_a-(\mathsf P_n,D_a\varphi)_{2,O}-(g_n,\varphi)_{2,O}\,,\notag\\
 (F_n^i,u)_a&=(E_n^v+T_n^v,D_a\varphi)_{2,O}-(l_n,\varphi)_{2,O}\,.\notag
\end{align}
The prime in~\eqref{eq:layer-evolution} denotes a time derivative. Only the difference~$z-D_n^v$ needs to be differentiated.

\paragraph{Errors in the two forms.}
For an array~$a_{nl}$ use~$[a]_n(O)=(\sum_{W_l\cap O\ne\varnothing} a_{nl}^2)^{1/2}$, counting intersections of positive measure. Put
\begin{equation*}
 \beta_{n,O}=
 \begin{cases}
 (nh)^{-1}&\text{on }G_h\,,\\
 0&\text{on }O_b\,.
 \end{cases}
\end{equation*}
Then, with~$\|\ell\|_{H^1(O)}$ taken at the indicated time,
\begin{align}
 \|D_n^v(t)\|_a
 &\le C_s\left([\varepsilon]_n(O)+\beta_{n,O}U_n(O)
                +\|\ell(t)\|_{H^1(O)}+\frac{k R^{(m-1)/2}}n\right)\,,\notag\\
 R^{-m}\|F_n^p(t)\|_a
 &\le C_s\left([\varepsilon]_n(O)+\beta_{n,O}U_n(O)
                       +\frac{k}{n\sqrt R}\right)\,.\label{eq:layer-form-errors}
\end{align}
Here~$n^{-1}U_n(O)\le[\varepsilon]_n(O)$ follows from~\eqref{eq:layer-envelope}. For the first line insert~$\mathsf C_s D_a V_n$ in~\eqref{eq:fixed-primitive} and use~\eqref{eq:layer-errors}. Move~$\zeta$ from the test to~$V_n$. The difference~$a_s(V_n,\zeta T_s u)-a_s(\zeta V_n,T_s u)$ enters~$(D_n^v,u)_a$ with a minus sign. It equals
\begin{equation*}
 \int_O\mathsf C_s D_a V_n:(T_s u\otimes D_a\zeta)\,da
 -\int_O\mathsf C_s(V_n\otimes D_a\zeta):D_a(T_s u)\,da\,.
\end{equation*}
The two integrals are bounded by~$C_s\beta_{n,O}U_n(O)\|u\|_a$. We then apply~\eqref{eq:layer-projection} and subtract the contribution of the trace extension~$\ell$. The mass term follows by summing~\eqref{eq:layer-bodies} on the intersecting layers and using the factor~$n^{-1}$ from the test.

For the pressure replace~$\mathsf P_n$ by~$\mathsf L_s[D_a V_n]$ and apply~\eqref{eq:layer-pressure-form}. After division by~$R^m$ the last integral contributes at most~$C_s(n^2R)^{-1}U_n(O)\|u\|_a$. In the density form use
\begin{equation*}
 C(\zeta v)=\zeta Cv-\bar R(F_s^{-1}v)\cdot D_a\zeta\,.
\end{equation*}
By~\eqref{eq:layer-form-bound} and~$\sqrt{H_s^{\rm den}}\,\bar R\le C_s R^{m/2}$ the two cutoff terms together are at most~$C_s R^m\beta_{n,O}U_n(O)\|u\|_a$. Use~\eqref{eq:layer-projection} once more. The trace correction contributes zero to this form since~$C(T_s\ell)=0$. The remaining volume integral is at most~$C_s k n^{-1} R^{m-1/2}\|u\|_a$ by~\eqref{eq:layer-bodies}. This proves~\eqref{eq:layer-form-errors}. The integrable terms satisfy
\begin{align}
 \|F_n^i(t)\|_a
 &\le C_s\big(\|E_n^v(t)\|_{2,O}+\|T_n^v(t)\|_{2,O}
                          +n^{-1}\|l_n(t)\|_{2,O}\big)\,.\label{eq:layer-form-integrable}
\end{align}

\paragraph{Evolution between two times.}
For~$S(t)=e^{-tK}$, $0\le t_1\le t_2\le T$ and~$l=t_2-t_1$, the integrated equation is
\begin{align}
 z(t_2)&=S(l)z(t_1)+D_n^v(t_2)-S(l)D_n^v(t_1)\notag\\
 &\quad+\int_{t_1}^{t_2} S(t_2-t)
                 \big(F_n^p+F_n^i-KD_n^v\big)(t)\,dt\,.\label{eq:layer-duhamel}
\end{align}
Indeed~$z-D_n^v$ is absolutely continuous by~\eqref{eq:layer-evolution}. Apply the product rule to~$S(t_2-t)(z-D_n^v)(t)$. The spectral theorem gives
\begin{equation}\label{eq:layer-kernel}
 \|S(t)\|\le1\,,\quad
 \|K^{1/2}S(t)\|\le C t^{-1/2}\,,\quad
 \|K S(t)\|\le C_s\min(R^m,t^{-1})\qquad(t>0)
\end{equation}
by maximizing~$\lambda^{1/2}e^{-t\lambda}$ and~$\lambda e^{-t\lambda}$ on~$[0,C_s R^m]$.

\begingroup\RevisionInk{}\paragraph{The kernel on either region.}
Let~$\mathsf P$ be the orthogonal projection onto~$\ker K=\ker\mathcal Q$ in~$\mathcal V_{n,O}$ with the scalar product~$(\cdot,\cdot)_a$. For both regions
\begin{equation}\label{eq:fixed-kernel}
 \|\mathsf P z(t)\|_a
 \le C_s\big([b]_n(O)+(n^{-1}+\beta_{n,O})U_n(O)+\|\ell(t)\|_{H^1(O)}\big).
\end{equation}
Indeed for~$u\in\ker K$ of unit norm put~$v=\mathscr R_O\mathcal Q(\zeta u)$ and~$y=\zeta u-v$. By~\eqref{eq:fixed-right-inverse} and~$\mathcal Q(\zeta u)=-D_a\zeta\cdot u$ we have~$\|v\|_{H^1(O)}\le C_s\beta_{n,O}$. Thus~$y\in\mathcal N$ after zero extension, $\mathbb P_n y=y$ and~$\sum_l d_{nl}(y)^2\le C_s$ by~\eqref{eq:local-label}. Moving~$\zeta$ as in~\eqref{eq:layer-form-errors} and using~\eqref{eq:layer-projection} gives
\begin{equation*}
 |(z,u)_a-a_s(V_n,T_s y)|
 \le C_s\big((n^{-1}+\beta_{n,O})U_n(O)+\|\ell\|_{H^1(O)}\big).
\end{equation*}
Apply~\eqref{eq:kernel-local} to~$y$ and take the supremum over~$u$.

\subsection{Wavelengths shorter than the depth}\label{sec:fixed-deep}\endgroup{}

For~$L\ge1$ write
\begin{equation*}
 U_+(L)=\left(\sum_{nh\ge L}u_{nh}^2\right)^{1/2}\,.
\end{equation*}
We prove that, for every~$\theta>0$, there is~$L_0=L_0(s,\theta)$ such that for all~$L\ge L_0$ and every~$\eta>0$,
\begin{equation}\label{eq:fixed-deep}
 U_+(L)\le\theta M+C_{s,\theta,\eta}\sqrt e+\eta(k+\mathfrak U)
\end{equation}
if~$k$ is sufficiently small in terms of~$s,\theta,\eta$. We use the same inverse of the weighted divergence to estimate the positive part of~$K$ and to correct a cutoff in a test belonging to its kernel.

\begingroup\RevisionInk{}\paragraph{The positive part of the pressure form.}
Put~$\mathsf P^\perp=\mathrm{Id}-\mathsf P$. On~$G_h$, $\mathcal Q z$ is square integrable and remains in the enlarged band. For~$\mathsf P z=0$ take~$v=\mathscr R_{G_h}\mathcal Q z$. Since~$v-z\in\ker K$, \eqref{eq:fixed-right-inverse} gives\endgroup{}
\begin{equation*}
 \|z\|_a\le\|v\|_a\le C_s\|\mathcal Q z\|_{2,G_h}
               \le C_s h^{-m/2}(Kz,z)_a^{1/2}\,.
\end{equation*}
Consequently~$\|\mathsf P^\perp S(t)\|\le e^{-c_s h^m t}$ and~$\|K S(t)\|\le C_s h^m e^{-c_s h^m t}$. For~$z=\zeta v_n$ apply~$\mathsf P^\perp$ to~\eqref{eq:layer-duhamel} with~$t_1=0$. Integration of these two exponential bounds yields
\begin{align}
 \sup_{t\le T}\|\mathsf P^\perp z(t)\|_a
 &\le C_s\left(\|z(0)\|_a+\sup_t\|D_n^v\|_a
        +h^{-m}\sup_t\|F_n^p\|_a+\int_0^T\|F_n^i\|_a\,dt\right)\,.\label{eq:fixed-positive}
\end{align}

\paragraph{Summation over the enlarged layers.}
On~$W_h$ we have~$T_s z=T_s v_n$. By~\eqref{eq:layer-projection}, \eqref{eq:fixed-positive}, \eqref{eq:fixed-kernel} and~\eqref{eq:layer-form-errors},
\begin{align}
 u_{nh}
 &\le C_s\big(\|D_a V_n(0)\|_{2,G_h}+[b]_n(G_h)
            +[\varepsilon]_n(G_h)+ f_n(G_h)\big)\notag\\
 &\quad+C_s\left(\frac{U_n(G_h)}{nh}+\frac{k}{n\sqrt h}\right)\,.\label{eq:fixed-deep-point}
\end{align}
Here~$\|z(0)\|_a\le C_s\|D_a V_n(0)\|_{2,G_h}$ by the angular gap and~$nh\ge1$. For the integral of~$F_n^i$ we used~\eqref{eq:layer-form-integrable}, \eqref{eq:layer-visc-time} and the bounded number of layers meeting~$G_h$.

\begingroup\RevisionInk{}For~$n>N$, $nh\ge L$ and~$2h\le d_c$, use~$U_n(G_h)\le M_n$ before summation. Then
\begin{equation*}
 \sum_{h\ge L/n}(nh)^{-2}\le C/L^2,\qquad
 \sum_{n>N}\sum_{h\ge L/n}(n^2 h)^{-1}\le C/(NL).
\end{equation*}
The regions~$G_h$ have bounded overlap. By Minkowski's inequality we may also use this property to sum the squares of~$f_n(G_h)$. Apply~\eqref{eq:layer-fixed} with~$a=d_c/4$ to the excluded layers and low frequencies. By~\eqref{eq:layer-small-sum}, \eqref{eq:kernel-local} and~\eqref{eq:layer-integrable} we obtain for any~$\epsilon>0$
\begin{equation*}
 U_+(L)\le C_s L^{-1}M+C_s(k+N^{-1/2})\mathfrak U
       +C_{s,N,\epsilon}\sqrt e+C_s(\epsilon+N^{-1/2})k .
\end{equation*}
Choose~$L_0$ with~$C_s/L_0\le\theta$, then~$\epsilon$ small, $N$ large in terms of~$\eta$ and finally~$k$ small. This proves~\eqref{eq:fixed-deep}.\endgroup{}

\subsection{Depths comparable to one wavelength}\label{sec:fixed-middle}

We prove that for~$0<\delta<1/4$, $L\ge1$ and every~$\eta>0$,
\begin{equation}\label{eq:fixed-middle}
 M\le C_s\big(U_-+U_+(L)\big)+C_{s,\delta,L,\eta}\sqrt e
                                  +\eta(k+\mathfrak U)
\end{equation}
\begingroup\RevisionInk{}if~$k$ is sufficiently small in terms of~$s,\delta,L,\eta$. The coefficient of the outer sums is independent of~$\delta,L$.

\paragraph{A fixed inner trace.}
Take~$A\ge1$, $K_0>4L$ and~$n>N$ with~$4K_0/N<d_c$. Fix the unique dyadic~$b\in[K_0/n,2K_0/n)$, and take~$O=O_b$, $\ell=\mathscr E_b(v_n(b))$, $z=v_n-\ell$. Define
\begin{equation*}
 D_n^*=\|V_n(0)\|_{H^1(B)}+B_n^*+
 \Big(\sum_h\varepsilon_{nh}^2\Big)^{1/2}+ f_n(\mathcal O_c)+k n^{-1/2}.
\end{equation*}
The trace inequality on~$(b-1/n,b)\subset W_b$, the angular gap and~\eqref{eq:fixed-extension} give
\begin{align}
 \|\ell(t)\|_{H^1(O_b)}
 &\le C_s\sqrt n\,\|v_n(t,b)\|_{2,\omega}
 \le C_s'\|D_a V_n(t)\|_b
 \le C_s''(K_0^{-1}M_n+D_n^*) .\label{eq:fixed-trace-bound}
\end{align}
The last inequality uses~\eqref{eq:fixed-deep-point} at~$h=b$, where~$U_n(G_b)\le M_n$, $nb\ge K_0$ and~$2b\le d_c$. The trace bound in terms of the gradient on the single layer already gives~$\|z(t)\|_a\le C_s\|V_n(t)\|_{H^1(B)}$, in particular at the initial time.

\paragraph{The density at the observation time.}
Set
\begin{equation*}
 a_n=\max\{h\le d_c:nh\le\delta,\ h\text{ dyadic}\},\qquad
 J_n=\sup_{\tau\le T}\|\mathcal Q z(\tau)\|_{2,\{a_n/2<d<b\}} .
\end{equation*}\endgroup{}
Thus~$\delta/(2n)<a_n\le\delta/n$. The operator~$\mathcal Q$ on this restricted region admits two bounds. For~$u\in\mathcal V_{n,O_b}$,
\begin{align}
 \|\mathcal Q u\|_{2,\{a_n/2<d<b\}}
 &\le C_s(n/\delta)^{m/2}\|K^{1/2}u\|_a\,,\notag\\
 \|\mathcal Q u\|_{2,\{a_n/2<d<b\}}
 &\le C_s(1+\delta^{-1})\|u\|_a\,.\label{eq:fixed-two-density}
\end{align}
The first follows from~\eqref{eq:fixed-density-form}. The second follows from~$|\partial_d\log R_0|\le C_s n/\delta$ on the region and~$n\|u\|_2\le C_s\|u\|_a$.

\begingroup\RevisionInk{}Fix~$\tau\le T$, $t_1=\max(0,\tau-A n^m)$ and~$l=\tau-t_1$ in~\eqref{eq:layer-duhamel}. For~$t_1>0$ the first bound of~\eqref{eq:fixed-two-density} and~\eqref{eq:layer-kernel} give
\begin{equation*}
 \|\mathcal Q S(l)z(t_1)\|_{2,\{a_n/2<d<b\}}
 \le C_s(n/\delta)^{m/2}(A n^m)^{-1/2}M_n
 =C_s\delta^{-m/2}A^{-1/2}M_n .
\end{equation*}
For~$t_1=0$, including~$\tau=A n^m$, contraction and the second bound give~$C_{s,\delta}\|V_n(0)\|_{H^1(B)}$.

Put~$\Lambda=1+\log(2+A(2K_0)^m)$. From~\eqref{eq:layer-form-errors} and~\eqref{eq:fixed-trace-bound},
\begin{align*}
 \sup_t\|D_n^v(t)\|_a&\le C_s(K_0^{-1}M_n+D_n^*),\\
 l\sup_t\|F_n^p(t)\|_a&\le C_s A(2K_0)^m D_n^* .
\end{align*}
The extension contributes nothing to~$F_n^p$ since~$\mathcal Q\ell=0$. By~\eqref{eq:layer-form-integrable} and~\eqref{eq:layer-visc-window}, $\int_{t_1}^\tau\|F_n^i\|_a\,dt\le C_s\Lambda D_n^*$. Finally
\begin{equation*}
 \int_0^{A n^m}\|K S(u)\|\,du
 \le C_s\int_0^{A n^m}\min\big((2K_0/n)^m,u^{-1}\big)\,du
 \le C_s'\Lambda .
\end{equation*}
Thus~\eqref{eq:layer-duhamel} gives
\begin{equation}\label{eq:fixed-window-error}
 \|z(\tau)-S(l)z(t_1)\|_a
 \le C_s\Lambda K_0^{-1}M_n+C_{s,A,K_0}D_n^* .
\end{equation}
Use the second bound of~\eqref{eq:fixed-two-density} on this difference and take the supremum over~$\tau$ on the fixed band. We obtain
\begin{equation}\label{eq:fixed-density-sum}
 J_n\le C_s\big(\delta^{-m/2}A^{-1/2}
       +(1+\delta^{-1})\Lambda K_0^{-1}\big)M_n
       +C_{s,\delta,A,K_0}D_n^* .
\end{equation}\endgroup{}

\paragraph{From density to displacement.}
\begingroup\RevisionInk{}Primes now denote differentiation with respect to depth. Write~$z=z(\tau)$, $g=R_0\mathcal Q z$ and~$u_n^-=(\sum_{h\le a_n}u_{nh}^2)^{1/2}$. On~$0<d<a_n$ the trace correction vanishes. The formula for~$v_n$ and the angular gap on each layer give~$\|D_a z\|_{2,d<a_n}+n\|z\|_{2,d<a_n}\le C_s u_n^-$. To isolate the singular part of~$\mathcal Q z$, put~$u=\chi_0 z^r$, where~$\chi_0$ equals one on~$d\le a_n/2$ and zero on~$d\ge a_n$, with~$|\chi_0'|\le C/a_n$. By~\eqref{den:radial},
\begin{equation*}
 \sigma=(z^r)'-r^{-1}\operatorname{div}_S z^\top,\qquad
 (g-\phi u)/R_0=\chi_0\sigma+(1-\chi_0)\mathcal Q z .
\end{equation*}
On~$a_n/2\le d\le a_n$ we have~$\phi/R_0\asymp1/d$, hence~$|\chi_0' z^r|\le C_s|(\phi/R_0)z^r|=C_s|\mathcal Q z-\sigma|$. Consequently, uniformly in~$\delta$,\endgroup{}
\begin{align}
 \|u'\|_{2,O_b}+n\|u\|_{2,O_b}
       +\|(g-\phi u)/R_0\|_{2,O_b}
 &\le C_s\left(u_n^-+\|\mathcal Q z\|_{2,\{a_n/2<d<b\}}\right)\,.\label{eq:fixed-trial}
\end{align}
In particular the derivative of the cutoff introduces no factor~$\delta^{-1}$ in front of~$u_n^-$.

\begingroup\RevisionInk{}In particular~$f=\mathcal Q(z-u n_a)=(g-\phi u)/R_0-u'$ is square integrable. The field~$v=u n_a+\mathscr R_{O_b} f$ has zero trace at~$b$, belongs to the enlarged band and satisfies~$\mathcal Q v=\mathcal Q z$. By~\eqref{eq:fixed-right-inverse} and~\eqref{eq:fixed-trial},
\begin{equation*}
 \|\mathsf P^\perp z\|_a\le\|v\|_a\le C_s(u_n^-+J_n).
\end{equation*}
Combine this with~\eqref{eq:fixed-kernel}, \eqref{eq:fixed-trace-bound} and~\eqref{eq:layer-projection}. Since~$b>L/n$ and~$v_n=z+\ell$,
\begin{equation}\label{eq:fixed-recover}
 \sup_{\tau\le T}\|V_n(\tau)\|_{H^1(d<L/n)}
 \le C_s\big(u_n^-+J_n+D_n^*+(K_0^{-1}+n^{-1})M_n\big) .
\end{equation}

\paragraph{Choice of the constants.}
The angular gap controls~$V_n$ on the remaining collar layers, all with~$nh\ge L$. Use~\eqref{eq:layer-fixed} on the core and on~$n\le N$. Summing~\eqref{eq:fixed-recover} after~\eqref{eq:fixed-density-sum} yields
\begin{align*}
 M&\le C_0(U_-+U_+(L))
    +C_0\big(\delta^{-m/2}A^{-1/2}+(1+\delta^{-1})\Lambda K_0^{-1}+N^{-1}\big)M\\
  &\quad+C_{s,\delta,A,K_0}\|(D_n^*)_{n>N}\|_{\ell^2}+C_{s,N}\sqrt{e t_0}.
\end{align*}
Here~$C_0$ depends only on the star and the fixed cutoffs. For arbitrary~$\epsilon>0$, by~\eqref{eq:layer-small-sum}, \eqref{eq:kernel-local}, \eqref{eq:layer-integrable} and~\eqref{axis:initial},
\begin{equation*}
 \|(D_n^*)_{n>N}\|_{\ell^2}
 \le C_{s,\epsilon}\sqrt e+C_s\big((\epsilon+N^{-1/2})k
                       +(k+N^{-1/2})\mathfrak U\big)
\end{equation*}
for sufficiently small~$k$, using~$\sqrt{e t_0}\le C_{s,\epsilon}\sqrt e+\epsilon k$. First take~$A$ large, then~$K_0>4L$ large, so that the first two coefficients of~$M$ are each at most~$1/6$ since~$\Lambda=O_{s,A}(1+\log K_0)$. With~$C_{s,\delta,A,K_0}$ now fixed, take~$\epsilon$ small and~$N$ large so that~$C_0/N\le1/6$ and~$C_{s,\delta,A,K_0} C_s(\epsilon+N^{-1/2})\le\eta/8$. Use~\eqref{eq:layer-fixed} with tolerance reduced to give~$C_{s,N}\sqrt{e t_0}\le C_{s,N,\eta}\sqrt e+\eta k/8$. Finally decrease the upper bound on~$k$ so all preceding estimates hold and~$C_{s,\delta,A,K_0} C_s k\le\eta/8$. Absorbing~$M/2$ proves~\eqref{eq:fixed-middle}.\endgroup{}

\subsection{The sum of the separate time suprema}\label{sec:separate-layers}

\begin{theorem}[Displacement on the angular bands and layers]\label{thm:separate-layers}
Assume the reference star and data hypotheses of Theorem~\ref{thm:main}. For each~$\eta>0$ there are constants~$C_{s,\eta}$ and~$k_{s,\eta}>0$ such that on every strong solution interval~$[0,T]$ in the original labels with~$k^2=e+G_T\le k_{s,\eta}^2$,
\begin{align}
 &\sum_n n^6\sup_{t\le T}\|\Delta_n x(t)\|_{H^1(B)}^2
  +\sum_{n,h} n^6\sup_{t\le T}\|\Delta_n D_a x(t)\|_h^2
 \le C_{s,\eta}e+\eta G_T\,.\label{eq:separate-layers}
\end{align}
Here~$x=\chi-\Psi_s$ and the depths are the dyadic~$h\le d_c$. The constants are independent of~$T$, the upper frequency cutoff and the smallest retained depth.
\end{theorem}
\begin{proof}
\begingroup\RevisionInk{}The left side is~$\mathfrak U^2$ by~\eqref{eq:layer-norms}, finite on each interval. Take~$e>0$ by uniqueness. Let~$C_1\ge1$ dominate the coefficients of~$\sqrt\delta\,M$ in~\eqref{eq:fixed-shallow} and~$U_-+U_+(L)$ in~\eqref{eq:fixed-middle}. Choose~$0<\delta<1/4$ and~$\theta>0$ with~$C_1(C_1\sqrt\delta+\theta)\le1/2$, then fix~$L\ge L_0(s,\theta)$ in~\eqref{eq:fixed-deep}. For~$U_o=U_-+U_+(L)$ the three estimates with tolerance~$\epsilon$ give
\begin{equation*}
 U_o\le(C_1\sqrt\delta+\theta)M+C_{s,\epsilon}\sqrt e+2\epsilon(k+\mathfrak U),
 \qquad M\le C_1 U_o+C_{s,\epsilon}\sqrt e+\epsilon(k+\mathfrak U).
\end{equation*}
Absorb~$M/2$ after substitution to get~$M+U_o\le C'_{s,\epsilon}\sqrt e+C_2\epsilon(k+\mathfrak U)$ with~$C_2$ independent of~$\epsilon$.

For each~$n$, at most~$J=2+\lceil\log_2(L/\delta)\rceil$ intermediate layers remain. Each has~$u_{nh}\le M_n$, so~$\mathfrak U\le(1+\sqrt J)M+U_o$. With~$C_3=(1+\sqrt J)C_2$ choose~$C_3\epsilon\le1/2$ and~$8C_3^2\epsilon^2\le\eta$, then impose the three smallness thresholds on~$k$. Absorption gives~$\mathfrak U\le C''_{s,\epsilon}\sqrt e+2C_3\epsilon k$. Square and use~$k^2=e+G_T$ to obtain~\eqref{eq:separate-layers}.\endgroup{}
\end{proof}

\subsection{Improvement of the geometric bound}\label{sec:geometry-improvement}

On an arbitrary finite interval of strong existence, we combine the estimates on individual layers with the bounds for the material gradient, the displacement in the interior and the weighted normal derivative.

\begin{theorem}[Displacement at a common time]\label{thm:closedgeometry}
Assume the reference star and data hypotheses of Theorem~\ref{thm:main}. For every~$\eta>0$ there exist~$C_{s,\eta},k_{s,\eta}>0$ such that on each strong solution interval~$[0,T]$ in the original labels with~$k^2=e+G_T\le k_{s,\eta}^2$,
\begin{equation}\label{final3:raw}
 \sup_{0\le\tau\le T} E_3(\chi(\tau)-\Psi_s)^2\le C_{s,\eta}e+\eta G_T\,.
\end{equation}
The constants are independent of~$T$, the upper angular frequency cutoff and the smallest retained depth.
\end{theorem}
\begin{proof}
\begingroup\RevisionInk{}The angular norm equivalence gives $E_3(x(\tau))^2\le C_0\sum_n\|V_n(\tau)\|_{H^1(B)}^2
\le C_0 M^2\le C_0\mathfrak U^2$ at every common time~$\tau$.
Use~\eqref{eq:separate-layers} with tolerance~$\eta/C_0$.\endgroup{}
\end{proof}

\begin{lemma}\label{lem:geometry-improvement}
Under the reference star and data hypotheses of Theorem~\ref{thm:main}, there are constants~$\kappa>0$ and~$C_s$ depending only on the reference star and the viscosity coefficients such that on every finite interval~$[0,T]$ of strong existence in the original labels,
\begin{equation}\label{eq:layer-improvement}
 e+G_T\le\kappa^2\qquad\Longrightarrow\qquad e+G_T+\mathfrak U^2\le C_s e\,.
\end{equation}
\end{lemma}
\begin{proof}
The case~$e=0$ follows from uniqueness. Assume~$e>0$. On~$[0,T]$ put~$k^2=e+G_T$. For any~$\delta_i>0$, $1\le i\le4$, and all sufficiently small~$k$, we have
\begin{equation}\label{eq:global-four}
 \begin{aligned}
 \sup_{t\le T}E_3(x(t))^2
     &\le C_{s,\delta_1}e+\delta_1 G_T\,,\\
 \sup_{t\le T}\|x(t)\|_{C^1(\overline B)}^2
     &\le C_{s,\delta_2}e+\delta_2 G_T\,,\\
 \sup_{t\le T}\|x(t)\|_{H^3(K_*)}^2
     &\le C_{s,\delta_3}e+\delta_3 G_T\,,\\
 \sup_{t\le T}
 \big\|\sqrt d\,\partial_d[(F-F_s)n_a](t)\big\|_{L^2_dL^\infty_\omega}^2
     &\le C_{s,\delta_4}e+\delta_4 G_T\,.
 \end{aligned}
\end{equation}
\begingroup\RevisionInk{}The first two lines follow from~\eqref{final3:raw} and~\eqref{eq:wholechartfirst}. For the third, square~\eqref{eq:fullcoregeo} and use Young's inequality,
\begin{equation*}
 C_s e t_0=C_s(k^2)^{m/(m+1)}e^{1/(m+1)}
 \le\delta_3 k^2+C_s'\delta_3^{-m}e\,.
\end{equation*}
The last line follows from the second term on the left of~\eqref{shear:allheight} on the full collar.

Take each tolerance equal to~$1/8$ in~\eqref{eq:global-four}, using the norms of~\eqref{eq:geometryfront}, allowing for fixed equivalence constants. Fix the frequency and depth thresholds accordingly. Choose~$\kappa$ below the resulting four bounds on~$k$, the thresholds of Theorems~\ref{thm:main} and~\ref{thm:unweightednew}, and~$\varepsilon_{\rm cont}$ of Proposition~\ref{loc:restart}. For~$e+G_T\le\kappa^2$ sum the four suprema to obtain\endgroup{}
\begin{equation}\label{eq:global-improvement}
 G_T\le C_*e+\tfrac12G_T\,,\qquad
 e+G_T\le M_* e\,,\qquad M_*=1+2C_*\,,
\end{equation}
where~$C_*$ is the sum of the four fixed constants multiplying~$e$. Neither~$C_*$ nor~$\kappa$ depends on~$T$. Decrease~$\kappa$ if necessary so that~\eqref{eq:separate-layers} holds with tolerance one. Then~$\mathfrak U^2\le C_s e+G_T\le(C_s+2C_*)e$, which proves~\eqref{eq:layer-improvement}.
\end{proof}

\section{Global continuation and convergence}\label{round:global}

\subsection{Continuation in the original labels}

\begin{proof}[Proof of Theorem~\ref{thm:globalclosure}]
\begingroup\RevisionInk{}The case~$e=0$ follows from Theorem~\ref{thm:main}. For~$e>0$ take~$\kappa,M_*$ from the proof of Lemma~\ref{lem:geometry-improvement}. Theorem~\ref{thm:main} gives~$G_\tau\le C_{\rm loc}e$ on a fixed initial interval. First choose~$k_0$ small enough for Theorem~\ref{thm:main},~\eqref{eq:fullcoretail} and~\eqref{pul:value-gain}, and so that~$G_T\le k_0^2$ ensures~$\sup_{t\le T}\|\chi(t)-\Psi_s\|_{C^1}<\varepsilon_{\rm cont}$ and a uniform bound on~$F^{-1}$. Then choose~$e_s$ below the local data threshold with
\begin{equation*}
 \max(1+C_{\rm loc},M_*)e_s<\kappa^2/2,\qquad M_*e_s\le k_0^2\,.
\end{equation*}
By Proposition~\ref{axis:reduction},~$x\in C_t\mathcal X$ on compact existence intervals. Thus the running maximum~$G_T$ defined in~\eqref{eq:geometryfront} is continuous by~\eqref{loc:anisotropic} and~\eqref{loc:normal-column}, the latter applied to~$x(t)-x(t')$. At a first time with~$e+G_T=\kappa^2$,~\eqref{eq:global-improvement} would give~$e+G_T\le M_*e<\kappa^2/2$. Hence this improved bound holds up to the maximal time~$T_*$.

If~$T_*<\infty$, the choice of~$k_0$ ensures that~$\sup_{t<T_*}\|\chi(t)-\Psi_s\|_{C^1}<\varepsilon_{\rm cont}$ and~$F^{-1}$ is uniformly bounded. Since~$(\nabla_y w)\circ\chi=D_a W F^{-1}$, covering~$[0,T]$ by unit intervals and a possible shorter remainder gives, by~\eqref{eq:kinfront} and Theorem~\ref{thm:main},
\begin{equation*}
 \int_0^T\|\nabla_y w\|_\infty^2\,dt
 \le C_s\lceil T_*\rceil M_T\le C_s'\lceil T_*\rceil (1+M_*)e\qquad(T<T_*).
\end{equation*}
Letting~$T\uparrow T_*$, we may apply Proposition~\ref{loc:restart} to extend the solution in the original labels beyond its maximal time, a contradiction. Local uniqueness on overlaps gives global uniqueness. Now take~$k^2=M_*e$ in Theorem~\ref{thm:main} on every finite interval. Since~$t_0=M_*^{1/p}$ is fixed and~$1+t/t_0\ge(1+t)/t_0$, monotone convergence in the nonnegative tail integrals of~\eqref{eq:main-rate} gives~\eqref{final3:alltime} together with~\eqref{eq:global-improvement}. The same substitution gives the Eulerian bounds. For the material limits in Appendix~\ref{app:rates}, apply the two-time estimates of Corollary~\ref{r4:maps} below with~$M=M_*$ and let the later time tend to infinity. These estimates require only the finite-interval bounds just established.\endgroup{}
\end{proof}

\subsection{Density, the free surface and the material limit}
\label{sec:physical-observables}

We first give the estimates on a finite interval used in the proof of Theorem~\ref{thm:main}. Let~$Q$ be a fixed ball containing both stars and a tubular neighborhood of the reference boundary~$\Gamma_s=\partial\Omega_s$. Extend both densities by zero and put~$q=\rho-s$. We use the mass identity~$\chi(t)_\#dm=\rho(t,y)\,dy$ and the bound
\begin{equation}\label{eq:obs-internal}
 D_s(t)=\int_Q\big(H_0(\rho)-H_0(s)-h(s)q\big)\,dy\le C_s E_*(t)\,,
 \qquad H_0(z)=\frac{K}{\gamma-1}z^\gamma\,,
\end{equation}
which follows from~\eqref{eq:wet-comparison} and the energy estimate in~\eqref{eq:main-rate}. For~$e>0$ use the function~$E_*$ in Theorem~\ref{thm:main}. For~$e=0$ the solution is the reference motion, and we set~$E_*=0$ without defining~$t_0$. The arguments below use only these hypotheses and the indicated geometric and velocity bounds. In particular the constants are independent of the length of the interval.

\begin{proposition}[Mass moments and support]\label{pr:obs-basic}
Suppose~$\|\chi(t)-\Psi_s\|_{C^1(\overline B)}\le k\le k_0$ with~$k_0$ sufficiently small. Let~$b$ be the outward normal height of~$\partial\Omega(t)$ over~$\Gamma_s$, and put~$r=m+1$. Then
\begin{align}
 \|q\|_{L^a(Q)}&\le C_s E_*^{1/2}\qquad(1\le a\le2)\,,\label{eq:obs-L2}\\
 \|q\|_{L^a(Q)}&\le C_s k^{1-2/a}E_*^{1/a}\qquad(2\le a\le\infty)\,,\label{eq:obs-weak-Lp}\\
 |I-I_s|+|\varpi-\omega_*|&\le C_s E_*^{1/2}\,,\notag\\
 \int_{\Gamma_s}|b|^r\,dS&\le C_s E_*\,,\qquad
 |\Omega(t)\triangle\Omega_s|\le C_s E_*^{1/r}\,.\label{eq:obs-momvol}
\end{align}
Here~$1/\infty=0$ and the endpoint in~\eqref{eq:obs-weak-Lp} is~$C_s k$. The sum~$D_H$ of the Hausdorff distances of the two boundaries and of the two closed fluid domains satisfies
\begin{equation}\label{eq:obs-lip-haus}
 D_H\le C_s k^{2/(r+2)}E_*^{1/(r+2)}\,.
\end{equation}
\end{proposition}
\begin{proof}
\begingroup\RevisionInk{}The bound~$J\ge c_s$ gives~$0\le\rho,s\le C_s$. Since~$H_0''(z)=K\gamma z^{\gamma-2}\ge c_s$ for~$0<z\le C_s$, Taylor's inequality gives a quadratic lower bound for the relative internal energy at positive densities. This bound extends to zero by continuity. Together with~\eqref{eq:obs-internal} it gives~\eqref{eq:obs-L2} on the bounded ball~$Q$. Test against~$|y_\perp|^2$ and use~$I\ge I_s/2$ and~$\varpi=J_*/I$.

In this section and the next, let~$\delta_{\rm out}$ be the outward signed distance and~$\pi_s$ the nearest projection onto~$\Gamma_s$. The map~$Y_*=\pi_s\circ\chi|_{\partial B}$ is a diffeomorphism with area Jacobian comparable to one by~$C^1$ proximity to~$\Psi_s|_{\partial B}$. Thus~$b=(\delta_{\rm out}\circ\chi)\circ Y_*^{-1}$ has~$C^1$ norm at most~$C_s k$. In normal coordinates~$y=z+\ell n_s(z)$ the symmetric difference lies between~$0$ and~$b(z)$, with bounded volume distortion. On a normal segment occupied only by the reference star, the relative energy density is~$Ks^\gamma\asymp_s|\ell|^m$. On a segment occupied only by the moving star, it is~$H_0(\rho)\asymp_s(b-\ell)^m$. Indeed, the function~$\delta_{\rm out}-b\circ\pi_s$ is uniformly Lipschitz and vanishes on the moving surface, so the distance there is comparable to~$|b-\ell|$ by comparison along the normal. Use the bi-Lipschitz mass formula and~$(m-1)\gamma=m$. Integration gives~$\int|b|^r\,dS\le C_sD_s$ and~$|\Omega(t)\triangle\Omega_s|\le C_s\|b\|_1$.

On the fluid,~$|q\circ\chi|\le\bar R|J^{-1}-J_s^{-1}|+|s\circ\Psi_s-s\circ\chi|\le C_s k$ by the Lipschitz zero extension of~$s$. In the part of the reference star outside the moving domain we have~$s\le C_s k^{m-1}$. Interpolation gives~\eqref{eq:obs-weak-Lp}. For~$A=\|b\|_\infty>0$, a disk of radius~$c_s A/k$ about an extremum has~$|b|\ge A/2$, so~$A^{r+2}\le C_s k^2 E_*$. Following normal segments gives~$D_H\le 2A$, also for~$A=0$.\endgroup{}
\end{proof}

\begin{proposition}[Surface regularity and the distance between the stars]
\label{pr:obs-trace}
Under the assumptions of Proposition~\ref{pr:obs-basic} put~$v=(\chi-\Psi_s)|_{\partial B}$ and~$r=m+1$. If~$\|v\|_{H^{7/2}(\partial B)}\le M_\Gamma\le1$, then
\begin{equation}\label{eq:obs-sharp-trace}
 D_H\le C_s M_\Gamma^{4/(5r+4)}E_*^{5/(5r+4)}\,.
\end{equation}
If~$E_3(\chi-\Psi_s)\le M$, the trace norm is bounded by~$C_s M$.
\end{proposition}
\begin{proof}
\begingroup\RevisionInk{}The trace assertion is Lemma~\ref{round:boundarytrace}. Put~$f=b\circ Y_*=\delta_{\rm out}\circ\chi|_{\partial B}$. Proposition~\ref{pr:obs-basic} gives~$\|f\|_\infty=\|b\|_\infty$ and~$L_r^r=\|f\|_r^r\le C_s\|b\|_{L^r(\Gamma_s)}^r$. Since~$\nabla\delta_{\rm out}=n_s\circ\pi_s$ is~$C^4$ on the tube,
\begin{equation*}
 f=v\cdot\int_0^1\nabla\delta_{\rm out}(\Psi_s+\theta v)\,d\theta,
 \qquad \|f\|_{H^{7/2}}\le C_s M_\Gamma .
\end{equation*}
Indeed~$H^{7/2}$ on the sphere is an algebra. For~$Z=\Psi_s+\theta v$, three derivatives of the integrand give products of derivatives of~$Z$ of orders~$(3),(2,1),(1,1,1)$ with Lipschitz coefficients. These lie in~$H^{1/2}$ since~$DZ\in W^{1,\infty}$, $D^2Z\in H^{3/2}$ and Lipschitz multipliers preserve~$H^{1/2}$.

In fixed surface patches a smooth frequency cutoff at~$N\ge1$ and Bernstein's inequality give, for~$j=0,1,2$ and~$a\in[r,\infty]$,
\begin{equation*}
 \|D^j f\|_\infty\le C_s\left(N^{j+2/a}\|f\|_a+
 \Big(\sum_{\lambda>N}\lambda^{2j-5}\Big)^{1/2}\|f\|_{H^{7/2}}\right)
 \le C_s'\left(N^{j+2/a}\|f\|_a+N^{j-5/2} M_\Gamma\right).
\end{equation*}
Here~$\lambda$ is dyadic and the high frequencies use Cauchy--Schwarz. For~$j=0,a=r$ take~$N\asymp\max(1,(M_\Gamma/L_r)^{2r/(5r+4)})$ when~$L_r>0$. Since~$L_r\le C_s M_\Gamma$, this gives, also when~$f=0$,
\begin{equation}\label{eq:obs-interpolation}
 D_H\le 2\|b\|_\infty\le C_s M_\Gamma^{4/(5r+4)}
 \left(\int_{\Gamma_s}|b|^r\,dS\right)^{5/(5r+4)}.
\end{equation}
Now use~\eqref{eq:obs-momvol}.\endgroup{}
\end{proof}

\begin{proposition}[Density regularity across the vacuum boundary]
\label{pr:obs-holder}
Assume the hypotheses of Proposition~\ref{pr:obs-basic} and uniform bounds for~$E_3(\chi-\Psi_s)$, $\|\chi\|_{H^3(K_*)}$ on the core overlapping the collar, and
\begin{equation*}
 \|\sqrt d\,\partial_d(Fn_a)\|_{L^2_dL^\infty_\omega}
       \qquad\text{on the collar}\,,\qquad F=D_a\chi\,,\quad n_a=a/|a|\,.
\end{equation*}
Then the zero extensions satisfy~$\|q\|_{C^{0,1/2}(\mathbb R^3)}\le C$ and
\begin{equation}\label{eq:obs-density}
 \|q\|_{L^a(\mathbb R^3)}\le C E_*^{1/8+3/(4a)}
               \qquad(2\le a\le\infty)\,.
\end{equation}
Here~$C$ may depend on the stated uniform bounds.
\end{proposition}
\begin{proof}
\begingroup\RevisionInk{}On the core~$v=\rho\circ\chi=\bar R/J$ is bounded in~$H^2\hookrightarrow C^{0,1/2}$ by composition since~$F\in H^2$ and~$J\ge c_s$. On the collar, $\bar R=R_0 b_s$ gives $\|\bar R(d)\|_{H^3_\omega}\le C_s d^{m-1}$ and~$|\partial_d\bar R|\le C_s d^{m-2}$. The angular bound gives~$F\in L^2_dH^3_\omega$ since simultaneous rotations conjugate~$F$ by fixed matrices. On each sphere $\|J^{-1}\|_{H^3_\omega}\le C(1+\|F\|_{H^3_\omega})$ by the tame composition inequality with~$F$ bounded and~$J\ge c_s$. Thus~$v\in L^2_dH^3_\omega$.

For tangential~$\tau$ constant on rays, \eqref{loc:mixed-column} gives~$\partial_d(F\tau)=-D_\tau(Fn_a)+|a|^{-1}F\tau$ in~$L^2_dH^2_\omega$. Combining this with the normal column hypothesis yields~$\sqrt d\,\partial_dF\in L^2_dL^\infty_\omega$. Consequently,
\begin{equation*}
 |\partial_d v|\le C(d^{m-2}+d^{m-3/2}|\sqrt d\,\partial_d F|),
 \qquad
 \|\partial_d v\|_{L^2_dL^\infty_\omega}
 +\|\nabla_\omega v\|_{L^2_dL^\infty_\omega}\le C
\end{equation*}
by~$m>2$ and spherical Sobolev embedding.

Cauchy--Schwarz on rays gives the radial half-H\"older modulus up to the endpoints. For small angular separation~$h$, choose~$d'$ in an adjacent interval of length~$h$ with~$\|\nabla_\omega v(d')\|_\infty\le C h^{-1/2}$. Comparison along the two rays and then on this sphere bounds the difference by~$2C h^{1/2}+C h^{1/2}$. For larger separations we use the uniform bound. The overlapping core estimate and the Lipschitz inverse chart transfer this modulus to the fluid. Extending by zero preserves it by comparison at the first boundary point of a segment leaving the fluid. The same holds for~$s$.

If~$A=\|q\|_\infty>0$, then~$|q|\ge A/2$ on a ball of radius~$cA^2$ about a maximum. Thus~$A^8\le C\|q\|_2^2\le C' E_*$ with the stated dependence on the uniform bounds. Interpolating with~\eqref{eq:obs-L2} yields~\eqref{eq:obs-density}.\endgroup{}
\end{proof}

Combining~\eqref{eq:obs-weak-Lp} with~\eqref{eq:obs-density} on a strong solution interval with~$e+G_T\le k^2\le k_0^2$ gives, for~$b_a=1/8+3/(4a)$,
\begin{equation}\label{obs:two-density}
 \|q(t)\|_a\le C_s\min\big\{k^{1-2/a}E_*(t)^{1/a},\,E_*(t)^{b_a}\big\}
               \qquad(2\le a\le\infty)\,.
\end{equation}

\begin{proposition}[Eulerian velocity and limiting mass transport]
\label{pr:obs-flow}
Assume the hypotheses of Proposition~\ref{pr:obs-basic}, including the mass identity and~\eqref{eq:obs-internal}. Let~$u_s(y)=\omega_* Ly$ and~$W=(u-\varpi Ly)\circ\chi$, where~$Ly=e_z\times y$ and~$r=m+1$. If~$\|W(t)\|_{H^1(B)}\le C_s E_*(t)^{1/2}$, then for~$1\le a\le6$,
\begin{align}
 \|u-u_s\|_{L^a(\Omega(t))}&\le C_s E_*^{1/2}\,,\notag\\
 \|{\bf1}_{\Omega(t)}u-{\bf1}_{\Omega_s}u_s\|_{L^a(Q)}
     &\le C_s\big(E_*^{1/2}+E_*^{1/(ar)}\big)\,.\label{eq:obs-totvelocity}
\end{align}
Suppose these hypotheses hold for all~$t\ge0$, $\chi$ is locally absolutely continuous in~$H^1(B)$ with~$\chi_t=P_m W$, and the integral bound for~$\|W\|_{H^1}$ in~\eqref{eq:main-rate} holds with upper limit~$\infty$ and a fixed~$t_0$ for~$e>0$. Then~$\chi(t)$ converges in~$H^1(B)$ and uniformly on~$\overline B$ to a bi-Lipschitz map~$\chi_\infty$ satisfying
\begin{align}
 \|\chi(t)-\chi_\infty\|_{H^1(B)}
    &\le C_s\sqrt{e t_0}(1+t/t_0)^{-1/(2m)}\,,\label{eq:obs-map}\\
 (\chi_\infty)_\#dm&=s\,dy\,,\qquad
 \chi_\infty(\overline B)=\overline{\Omega_s}\,.\notag
\end{align}
For~$e=0$ the error in~\eqref{eq:obs-map} is zero.
\end{proposition}
\begin{proof}
\begingroup\RevisionInk{}Change variables in~$u-u_s=W\circ\chi^{-1}+(\varpi-\omega_*)Ly$. The bounded Jacobian, $H^1(B)\hookrightarrow L^6(B)$ and Proposition~\ref{pr:obs-basic} give the first bound. For the zero extensions add~$\|u_s\|_{L^\infty(Q)}|\Omega(t)\triangle\Omega_s|^{1/a}$ and use~\eqref{eq:obs-momvol} to obtain~\eqref{eq:obs-totvelocity}.

Integrating~$\chi_t=P_mW$, with~$P_m$ bounded on~$H^1$ by reflection, gives Cauchy convergence in~$H^1$ and~\eqref{eq:obs-map} for~$e>0$. At~$e=0$ the meridional map is constant. The bi-Lipschitz constants are uniform since the perturbation changes distances by at most~$k|a-a'|$. Thus Arzel\`a--Ascoli and uniqueness of the~$H^1$ limit give uniform convergence and a bi-Lipschitz limit.

Pass to the limit in~$\int_B\varphi(\chi)\,dm=\int_Q\varphi\rho\,dy$ for continuous~$\varphi$ on~$\overline Q$, using~\eqref{eq:obs-L2} at~$a=1$. This identifies the limiting measure. Its support equals the compact image~$\chi_\infty(\overline B)$ since~$dm$ is positive on every nonempty relatively open subset of~$\overline B$.\endgroup{}
\end{proof}

\begin{corollary}[Convergence of the material maps]\label{r4:maps}
Fix~$M\ge1$ and admissible data with~$Me\le k_0^2$, where~$k_0$ is sufficiently small for Theorem~\ref{thm:main}, \eqref{eq:fullcoretail} and~\eqref{pul:value-gain}. Let~$[0,T]$ be a strong solution interval starting at the initial time with~$e+G_T\le Me$. For~$0\le\sigma<3$ set
\begin{equation*}
 E_\sigma(v)=\left\|\left(1-\sum_{j=1}^3\mathcal R_j^2\right)^{\sigma/2}
                      v\right\|_{H^1(B)}\,,
 \qquad E_0(v)=\|v\|_{H^1(B)}\,,
\end{equation*}
where the rotations act on both labels and vector components. At integer orders this spectral norm is equivalent to the corresponding norm of ordered derivatives. We retain the ordered derivative definition of~$E_3$ in~\eqref{eq:geometryfront}. Write~$X_{\rm phys}$ for the inertial particle map, and put
\begin{equation*}
 \eta(t)=e^{-\theta(t)L}X_{\rm phys}(t)\,,\qquad
 \theta(0)=0\,,\qquad \theta'(t)=J_*/I(t)\,.
\end{equation*}
For~$0\le t\le t'\le T$ and~$f=\chi(t')-\chi(t)$ we have
\begin{align}
 \|f\|_\infty&\le C_{s,M}\sqrt e(1+t)^{-5/(12m)}\,,\label{r4:mapuniform}\\
 E_\sigma(f)+\|f|_{\partial B}\|_{H^{\sigma+1/2}}
     &\le C_{s,M,\sigma}\sqrt e(1+t)^{-(1-\sigma/3)/(2m)}
                        \qquad(0\le\sigma<3)\,,\label{r4:mapangular}\\
 \|\eta(t')-\eta(t)\|_\infty
     &\le C_{s,M}\sqrt e(1+t)^{-1/[m(2m+3)]}\,.\label{r4:maprotating}
\end{align}
The full solution has the regularity specified after~\eqref{eq:data} on each compact interval. The uniform bound on~$E_3$ holds for~$x=\chi-\Psi_s$. If the same hypotheses hold for every~$T$, the three estimates hold with~$t'=\infty$. The map~$\chi_\infty$ is bi-Lipschitz onto~$\overline{\Omega_s}$ and satisfies~$(\chi_\infty)_\#dm=s\,dy$. The limit~$\eta_\infty\colon\overline B\to\overline{\Omega_s}$ is an equivariant homeomorphism with~$(\eta_\infty)_\#dm=s\,dy$.
\end{corollary}
\begin{proof}
For~$e=0$ both maps are constant in time in the rotating frame. Take~$e>0$ and~$k^2=e+G_T\le Me$, so~$1\le t_0\le M^{1/p}$. The estimates for the meridional map use the velocity integral in~$H^1$ and the angular bound on the displacement. For~$\eta$ we estimate the full residual velocity, including its azimuthal component.

\medskip
\noindent\emph{Step 1. Uniform convergence of the meridional map.}
By~$f=\int_t^{t'}P_m W\,ds$ and~\eqref{eq:main-rate},
\begin{equation}\label{eq:maps-input}
 E_0(f)\le C_{s,M}\sqrt e(1+t)^{-1/(2m)}\,,\qquad E_3(f)\le 2\sqrt{G_T}\,.
\end{equation}
\begingroup\RevisionInk{}Apply the trace argument of~\eqref{eq:cell-trace} to~$f$, with the same radial cutoff and componentwise angular projections. It uses only~$E_0,E_3$, giving $\sum_j j^{2l+1}\sup_d\|P_j f(d)\|_2^2\le C_s E_l(f)^2$ for~$l=0,3$. By spherical Bernstein and Cauchy--Schwarz below and above dyadic~$N\ge1$,
\begin{equation*}
 \|f\|_{L^\infty(\mathrm{collar})}
 \le C_s\big(N^{1/2}E_0(f)+N^{-5/2}E_3(f)\big)
 \le C_s' E_0(f)^{5/6}E_3(f)^{1/6}
\end{equation*}
on taking~$N\asymp(E_3/E_0)^{1/3}$ if~$f\ne0$. Here the dyadic sums are~$\sum_{j\le N} j$ and~$\sum_{j>N} j^{-5}$.

On~$K_*\Subset O_+$ in~\eqref{eq:fullcoretail}, the inverse Lipschitz bound permits Sobolev embedding on fixed-radius balls inside~$\chi(s,O_+)$. Thus~$\|P_mW\|_{L^\infty(K_*)}\le C_s\|w\|_{H^3(\chi(s,O_+))}$. By~\eqref{eq:core-velocity-length} the time integral is bounded by~$C_s k(t_0+t)^{-1/(2m)}$. Together with~\eqref{eq:maps-input} this proves~\eqref{r4:mapuniform}.\endgroup{}

\medskip
\noindent\emph{Step 2. Angular norms and surface traces.}
\begingroup\RevisionInk{}On simultaneous rotation degree~$j$, summing squared~$H^1$ norms over ordered words of length~$l$ gives~$\lambda_j^l\|f_j\|_{H^1}^2$, where~$\lambda_j=j(j+1)$. This follows by skew-adjointness and commutation of the Casimir with each generator. Since~$(1+\lambda)^3\le 2\sum_{l=0}^3\lambda^l$ for~$\lambda\ge0$, H\"older's inequality in this decomposition gives
\begin{equation*}
 E_\sigma(f)\le 2^{\sigma/6}E_0(f)^{1-\sigma/3}E_3(f)^{\sigma/3}.
\end{equation*}
As in Lemma~\ref{round:boundarytrace}, the trace commutes with the rotation action and hence with its spectral projections. Apply the~$H^1$ trace theorem to~$(1-\sum_i\mathcal R_i^2)^{\sigma/2}f$, first for finite angular sums. Simultaneous rotation degrees differ from scalar degrees by at most one, so this bounds the trace in~$H^{\sigma+1/2}$ by~$C_\sigma E_\sigma(f)$. Completion and~\eqref{eq:maps-input} give~\eqref{r4:mapangular}.\endgroup{}

\medskip
\noindent\emph{Step 3. The full particle map.}
\begingroup\RevisionInk{}By Proposition~\ref{axis:reduction}, $\eta_t=w\circ\eta$. Apply~\eqref{pul:data-velocity} with~$b=t$ and~$\eta_m=1/[m(2m+3)]$ to obtain~\eqref{r4:maprotating},
\begin{equation*}
 \|\eta(t')-\eta(t)\|_\infty
 \le\int_t^{t'}\|w(s)\|_\infty\,ds
 \le C_s k(t_0+t)^{-\eta_m}.
\end{equation*}

For a global trajectory these bounds give Cauchy convergence. Taking~$k^2=Me$ in Theorem~\ref{thm:main} gives a common~$t_0=M^{1/p}$ and the infinite velocity integral by monotone convergence. Proposition~\ref{pr:obs-flow} identifies~$\chi_\infty$. Weak compactness in~$E_3$ and strong~$H^1$ convergence give~$E_3(\chi_\infty-\Psi_s)\le C_{s,M}\sqrt e$. The same measure and support argument as in that proposition applies to~$\eta_\infty$ since axisymmetry gives~$\eta(t)_\#dm=\rho(t,y)\,dy$ and~$\eta$ converges uniformly.

For injectivity put~$\pi(y)=(|y_\perp|,y_3)$ and~$R_\phi=e^{\phi L}$. Equivariance and~$\pi\eta=\pi\chi$ from Proposition~\ref{axis:reduction} pass to the limits. Thus~$\eta_\infty(a)=\eta_\infty(b)$ implies~$\chi_\infty(b)=R_\phi\chi_\infty(a)=\chi_\infty(R_\phi a)$ for some~$\phi$, whence~$b=R_\phi a$. On the axis this suffices. Off the axis injectivity of~$\chi_\infty$ on the orbit forces~$\chi_\infty(a)$, and hence~$\eta_\infty(a)$, off the axis. The latter is fixed by~$R_\phi$, so~$R_\phi=I$. This proves injectivity and hence the homeomorphism by compactness.\endgroup{}
\end{proof}

The rate for~$\eta$ uses the phase~$\theta(t)=\int_0^t J_*/I(s)\,ds$. The bound~$|\varpi-\omega_*|\le C_{s,M}\sqrt e(1+t)^{-p/2}$ does not by itself imply convergence of~$\theta(t)-\omega_*t$, since~$p/2<1$. The proof of injectivity above uses no bound on the spatial derivatives of the limiting azimuthal phase.
\subsection{Surface amplitude and the enthalpy along reference normals}\label{sec:amplitude}
The integral of the relative internal energy across the layer between the two boundaries gives~\eqref{eq:obs-momvol}. To recover the dependence on the initial amplitude, we also use the fluid on the inner side of this layer. The same enthalpy difference will enter the energy lower bound in Sect.~\ref{round:sharp}.

\begin{proposition}\label{prop:amplitude}
Under the reference assumptions of Theorem~\ref{thm:main}, let~$X=\chi\circ\Psi_s^{-1}$ carry~$s\,dy$ to~$\rho\,dy$ and satisfy~$\|X-\mathrm{Id}\|_{C^1(\overline{\Omega_s})}\le C_s k$ with~$0<k\le k_0$ sufficiently small. For the outward height~$b$ of the current surface over~$\Gamma_s$ we have
\begin{equation}\label{eq:amplitude}
 \int_{\Gamma_s}|b|^{\alpha+2}\,dS\le C_s k^\alpha D_s\,.
\end{equation}
\end{proposition}
\begin{proof}
Put~$U_s=c_*-\Phi_s$ on the two sides of~$\Gamma_s$. It equals~$h(s)$ inside and is negative just outside by~\eqref{eq:hydrostatic}. Extend~$s$ by zero. For~$z\in\Gamma_s$ and inward depth~$0\le u\le u_0$ use the reference normal coordinates
\begin{equation}\label{surf:signed}
 \begin{aligned}
 y&=z-u n_s(z)\,,\\
 D(u,z)&=h(\rho(X(y)))-U_s(X(y))\,,\qquad A(z)=D(0,z)\,.
 \end{aligned}
\end{equation}
The mass formula~$\rho(X(y))\det DX(y)=s(y)$ and the polytropic law give
\begin{equation}\label{surf:push}
 D(u,z)=U_s(y)\big((\det DX(y))^{1-\gamma}-1\big)
                         +\Phi_s(X(y))-\Phi_s(y)\,.
\end{equation}
We first show for a fixed small~$u_0>0$ that
\begin{equation}\label{surf:tube}
 \int_{\Gamma_s}\int_0^{u_0}u^{m-2}|D(u,z)|^2\,du\,dS(z)\le C_s D_s\,.
\end{equation}

\begingroup\RevisionInk{}Since~$\rho(X(y))\asymp_s u^{m-1}$, changing variables to~$x=X(y)$ bounds the left side by
\begin{equation*}
 C_s\int_{\Omega(t)}\rho^{2-\gamma}|h(\rho)-U_s|^2\,dx .
\end{equation*}
Adding and subtracting~$h(s)$, we bound the first contribution by~$C_s D_s$ using~\eqref{eq:chemical-scalar}. The second is supported on the normal segments occupied only by the moving star, where~$|U_s|\le C_s\ell$ at outward distance~$\ell$. As in Proposition~\ref{pr:obs-basic}, each contributes at most $C_s\int_0^b(b-\ell)^{m-2}\ell^2\,d\ell\le C_s'b^{m+1}$, controlled by the relative energy on that segment.\endgroup{}

\begingroup\RevisionInk{}By Proposition~\ref{pr:obs-basic}, $P_X=\pi_s\circ X|_{\Gamma_s}$ is a diffeomorphism with area Jacobian comparable to one. The positive outward derivative of~$\Phi_s$ gives~$|A(z)|\asymp_s|b(P_X(z))|\le C_s k$. Moreover~\eqref{surf:push} yields~$|D(u,z)-A(z)|\le C_s ku$. Indeed~$U_s(y)=O(u)$, the determinant factor differs from one by~$O(k)$ and~$\|\nabla(\Phi_s\circ X-\Phi_s)\|_\infty\le C_s k$ by the bounded Hessian of~$\Phi_s$ (differentiate once on the Newton kernel and once on the Lipschitz zero extension of~$s$).

Choose~$c>0$ fixed and small. Then~$|D|\ge |A|/2$ for~$0\le u\le c|A|/k\le u_0$. Integrating~$u^{m-2}|D|^2$ there gives a lower bound~$c_s k^{1-m}|A|^{m+1}$. Use~\eqref{surf:tube}, change variables by~$P_X$ and recall~$\alpha=m-1$ to get~\eqref{eq:amplitude}.\endgroup{}
\end{proof}

With~$r=m+1=\alpha+2$, \eqref{eq:obs-internal}, \eqref{eq:amplitude} and~\eqref{eq:obs-interpolation} give
\begin{align}
 |\Omega(t)\triangle\Omega_s|&\le C_s(k^{m-1}E_*)^{1/r}\,,\notag\\
 D_H+\|b\|_\infty
    &\le C_s M_\Gamma^{4/(5r+4)}(k^{m-1}E_*)^{5/(5r+4)}\,.\label{eq:amplitude-distance}
\end{align}
\begingroup\RevisionInk{}By the first line, the symmetric difference in~\eqref{eq:obs-totvelocity} contributes at most~$C_s(k^{m-1}E_*)^{1/(ar)}$. For~$e>0$, $k^2\le Me$ and~$M_\Gamma\le C_s k$, insert~$k^{m-1}E_*\le C_{s,M} e^{r/2}(1+t)^{-p}$ in~\eqref{eq:amplitude-distance}. Both bounds then contain the factor~$\sqrt e$ since~$(2+5r/2)/(5r+4)=1/2$, with time exponents~$p/r=1/m$ for volume and~$5p/(5r+4)$ for distance and height.\endgroup{}

\begin{corollary}[The unit normal and mean curvature of the free surface]
\label{r5:surface-geometry}
Under the hypotheses of Propositions~\ref{pr:obs-basic} and~\ref{pr:obs-trace} let~$y_t(z)=z+b(t,z)n_s(z)$ parametrize~$\partial\Omega(t)$ over~$\Gamma_s$. Write~$n_t$ for the outward unit normal and~$\mathcal H_t$ for the mean of the two principal curvatures, with the same outward orientation on both surfaces. For~$A=\|b(t)\|_\infty$ we have
\begin{align}
 \|n_t\circ y_t-n_s\|_{L^\infty(\Gamma_s)}
   &\le C_s M_\Gamma^{2/5} A^{3/5}\,,\notag\\
 \|\mathcal H_t\circ y_t-\mathcal H_s\|_{L^\infty(\Gamma_s)}
   &\le C_s M_\Gamma^{4/5} A^{1/5}\,.\label{eq:obs-curvature}
\end{align}
Under Theorem~\ref{thm:globalclosure} put~$r=m+1$ and~$v=5p/(5r+4)$. Then for every~$t\ge0$,
\begin{align*}
 \|n_t\circ y_t-n_s\|_{L^\infty(\Gamma_s)}
      &\le C_s\sqrt e(1+t)^{-3v/5}\,,\\
 \|\mathcal H_t\circ y_t-\mathcal H_s\|_{L^\infty(\Gamma_s)}
      &\le C_s\sqrt e(1+t)^{-v/5}\,.
\end{align*}
\end{corollary}
\begin{proof}
\begingroup\RevisionInk{}For~$A=\|b\circ Y_*\|_\infty>0$, take~$a=\infty$ and~$N\asymp\max(1,(M_\Gamma/A)^{2/5})$ in the derivative estimate of Proposition~\ref{pr:obs-trace}. Since~$A\le C_s M_\Gamma$ and~$Y_*^{-1}$ has uniformly bounded~$C^2$ norm by the trace bound and nondegeneracy of its Jacobian, the chain rule gives
\begin{equation*}
 \|b\|_{C^j}\le C_s M_\Gamma^{2j/5} A^{1-2j/5}\qquad(j=1,2).
\end{equation*}

For~$y_t=z+b n_s$ the oriented unit normal is a smooth function of the first derivatives in regular charts. With~$g_{ij}=\partial_i y_t\cdot\partial_j y_t$, the outward mean curvature is~$-\tfrac12 g^{ij}(n_t\circ y_t)\cdot\partial_{ij}y_t$. The metric is uniformly positive by~$C^1$ closeness. Subtracting the corresponding expressions at~$b=0$ bounds the two differences by~$C_s\|b\|_{C^1}$ and~$C_s\|b\|_{C^2}$, respectively. This gives~\eqref{eq:obs-curvature}, including~$A=0$. On the global trajectory~\eqref{final3:alltime}, Lemma~\ref{round:boundarytrace} and~\eqref{eq:amplitude-distance} give~$M_\Gamma\le C_s\sqrt e$ and~$A\le C_s\sqrt e(1+t)^{-v}$, proving the rates.\endgroup{}
\end{proof}

\section{Surface transport and sharp energy decay}\label{round:sharp}

\begingroup\RevisionInk{}We prove sharp decay of the excess energy for small dilations~$a=1+\delta$ with initial angular speed~$J_*/(a^2 I_s)$. If the surface height is comparable to~$\sqrt e$, \eqref{eq:amplitude} and~\eqref{eq:wet-comparison} suffice. Otherwise we use the enthalpy slope and~\eqref{delay:front} on a layer of depth~$b_0(1+t)^{-1/m}$. The resulting lower bound also covers the data of Corollary~\ref{cor:attack-surface-charge} when~$c_J\ne1$. Constants with subscript~$s$ may depend on~$\mu,\lambda$.\endgroup{}

\subsection{Transport of the physical vacuum slope}\label{sec:attack-slope}
We now compute the change in the inward enthalpy slope along the free surface. We work first on a compact interval~$[0,T]$ of the original strong solution. The constants in the regularity assertions at this stage can depend on that interval.

For~$a=(R_*-d)\omega$ and~$a_0=R_*\omega$ write
\begin{equation*}
 \beta_\rho(t,\omega)
    =\lim_{d\downarrow0}
     \frac{h(\rho(t,\chi(t,a)))}{\operatorname{dist}(\chi(t,a),\partial\Omega(t))}\,.
\end{equation*}
Let~$j_\chi$ be the area Jacobian of~$\chi|_{\partial B}$ relative to~$dS_a$ on the material sphere. The slope exists, is positive and continuous on~$[0,T]\times\mathbb S^2$, and satisfies
\begin{equation}\label{eq:attack-slope-law}
 \log\frac{\beta_\rho(t,\omega)}{\beta_\rho(0,\omega)}
   =(1-c_J)\log\frac{j_\chi(t,\omega)}{j_\chi(0,\omega)}\,,
 \qquad c_J=\frac{2\mu\gamma}{2\mu+\lambda}\,.
\end{equation}
When~$\lambda=2\mu(\gamma-1)$, or equivalently~$c_J=1$, the slope is constant along each boundary particle.

\begingroup\RevisionInk{}\paragraph{The two Jacobians in the original labels.}
Write~$F_\eta=D\eta$, $J_\eta=\det F_\eta$ for the full map in the rotating frame and~$j_\eta=|J_\eta F_\eta^{-\top}n_a|$ for its area Jacobian on~$\partial B$. By~\eqref{axis:phase}, $\eta=\chi\circ S_t$ where~$S_t$ shifts azimuth on each circle. It preserves volume and boundary area, and all scalar factors here are axisymmetric. Thus~$J_\eta=J$ and~$j_\eta=j_\chi$ at the same label. Spatial rotation preserves areas and distances as well.

The inward defining function~$d\circ\eta^{-1}$ has boundary gradient~$-F_\eta^{-\top}n_a$ of length~$j_\eta/J_\eta$. Its ratio to the inward distance tends to this length. Indeed, expand along the segment from a nearest boundary point, which is normal there, with a uniform first-order remainder by compactness in~$C^1$ on~$[0,T]$. Since~$h(\rho\circ\eta)=h(\bar R)J_\eta^{1-\gamma}$ and~$h(\bar R)/d\to c_0(\omega)=b_s(a_0)^{\gamma-1}\partial_d h(R_0)|_{d=0}>0$ uniformly, every interior approach gives
\begin{equation}\label{eq:slope-jacobians}
 \beta_\rho(t,\omega)=c_0(\omega)j_\chi(t,\omega)J(t,a_0)^{-\gamma}.
\end{equation}

Put~$E_\eta=D\eta_t F_\eta^{-1}$ and let~$n$ denote the current outward unit normal at~$\eta(t,a_0)$. Since~$\eta\in H^1_t\mathcal X\hookrightarrow H^1_t C^1$ and the Jacobians stay positive on the compact interval, differentiating the determinant and the length of the area vector in continuous boundary functions gives
\begin{equation}\label{eq:slope-area}
 \partial_t\log J_\eta=\operatorname{tr}E_\eta,\qquad
 \partial_t\log j_\eta=\operatorname{tr}E_\eta-n\cdot E_\eta n.
\end{equation}
Indeed, $(F_\eta^{-\top})_t=-E_\eta^\top F_\eta^{-\top}$. The pointwise traction condition proved in Lemma~\ref{loc:entry} applies at almost every time. Its trace argument uses only~$\eta,\eta_t\in\mathcal X$ at that time, invertibility and~\eqref{loc:path}. Since the Piola stress belongs to~$H^1\cap C^0$ and the test fields have arbitrary boundary traces, the traction vanishes pointwise. The pressure also vanishes on the free surface. Thus
\begin{equation}\label{eq:slope-traction}
 0=n\cdot\sigma(E_\eta)n
  =(2\mu+\lambda)\partial_t\log J_\eta-2\mu\partial_t\log j_\eta .
\end{equation}
Integrating~\eqref{eq:slope-traction} in time and using~\eqref{eq:slope-jacobians} gives~\eqref{eq:attack-slope-law} in both parametrizations.\endgroup{}
For the comparisons below let~$Y=\chi|_{\partial B}$, $Y_*=\pi_s\circ Y$ and~$Y_s=\Psi_s|_{\partial B}$, whenever~$Y$ is in the reference tube. Let~$j_s$ denote the area Jacobian of~$Y_s$. The reference slope is~$\beta_s=\partial_{n_s}\Phi_s$ on~$\Gamma_s$. We also use the physical notation~$\beta_\rho(t,\chi(t,R_*\omega))=\beta_\rho(t,\omega)$. For the normal graph~$y_t(z)=z+B(t,z)n_s(z)$, where~$B=b$ is the signed height, put~$\beta_t=\beta_\rho(t)\circ y_t$.

\begin{proof}[Proof of Theorem~\ref{thm:attack-surface-invariant}]
\begingroup\RevisionInk{}If~$c_J=1$, \eqref{eq:attack-slope-law} transports the slope itself. Otherwise put~$l=1/(1-c_J)$. The same identity conserves~$\beta_\rho^{-l}j_\chi$ pointwise in the original labels. Thus the boundary particle map~$\mathcal X_t^\partial=(X_{\rm phys}(t)\circ\eta_0^{-1})|_{\partial\Omega(0)}$ transports~$\beta_\rho(0)^{-l}\,dS$ to~$\beta_\rho(t)^{-l}\,dS$ by change of variables.\endgroup{}

Fix~$M$ and a finite interval as in the statement. Set~$a=1+\delta$. The dilation has initial density~$a^{-3}s(y/a)$ and multiplies the physical enthalpy by~$a^{-3(\gamma-1)}$ and physical distance by~$a$. Hence
\begin{equation}\label{eq:slope-dilation}
 j_\chi(0)=a^2 j_s\,,\qquad
 \beta_\rho(0,\omega)=a^{2-3\gamma}\beta_s(Y_s(R_*\omega))\,.
\end{equation}

\paragraph{The case~$c_J\ne1$.}
Write~$I_\beta=\int_{\Gamma_s}\beta_s^{-l}\,dS>0$. Conservation and~\eqref{eq:slope-dilation} give
\begin{equation}\label{eq:slope-moment}
 \frac1{I_\beta}\int_{\partial\Omega(t)}\beta_\rho(t)^{-l}\,dS
 =a^{\,2+(3\gamma-2)l}=a^{(3\gamma-2c_J)/(1-c_J)}\,.
\end{equation}
The numerator of the last exponent satisfies
\begin{equation*}
 3\gamma-2c_J=\gamma\frac{2\mu+3\lambda}{2\mu+\lambda}>0
\end{equation*}
by~$\lambda+2\mu/3>0$. Thus the exponent~$q_*=(3\gamma-2c_J)/(1-c_J)$ is nonzero, and for either sign of small~$\delta$ the absolute moment discrepancy is at least~$\tfrac12 I_\beta|q_*|\,|\delta|$ by the mean value theorem.

\begingroup\RevisionInk{}The metric of the graph of~$B$ is~$S^\top S+\nabla B\otimes\nabla B$, where~$S=I+B D_{\Gamma_s}n_s$ on tangent planes and~$\nabla$ denotes the surface gradient. Consequently its area Jacobian satisfies
\begin{equation}\label{eq:slope-area-error}
 J_B=\det S\,(1+|S^{-\top}\nabla B|^2)^{1/2},\qquad
 |J_B-1|\le C_s(|B|+|\nabla B|^2).
\end{equation}
Both slopes stay in a fixed compact subinterval of~$(0,\infty)$ by~\eqref{eq:slope-jacobians}. Thus for any of the small charts, with~$l$ fixed,
\begin{equation}\label{eq:surface-moment-control}
 \left|\int_{\partial\Omega(t)}\beta_\rho^{-l}\,dS-I_\beta\right|
 \le C_s\left(\|\beta_t-\beta_s\|_1+\|B\|_1+\|\nabla B\|_2^2\right)
\end{equation}
by the Lipschitz bound for~$u^{-l}$, with norms on~$\Gamma_s$. For dilations,~$\|B\|_{C^1}\le C_{s,M}|\delta|$ and~\eqref{eq:amplitude} with~\eqref{eq:obs-internal} gives~$\|B\|_1\le C_{s,M}|\delta|(1+t)^{-1/m}$ since we may take~$k=\sqrt{Me}$ and~$p/(m+1)=1/m$. First take~$T_{s,M}$ large and then~$|\delta|$ small so that the sum of the last two terms, including their constants, is bounded by~$I_\beta|q_*|\,|\delta|/4$ for~$T_{s,M}\le t\le T$. This proves the required discrepancy.\endgroup{}

\paragraph{The case~$c_J=1$.}
\begingroup\RevisionInk{}Put~$P_t=Y_*(t)\circ Y_s^{-1}$. The chart bound and smooth projection give~$\operatorname{dist}_{\Gamma_s}(P_t(z),z)\le C_0|\delta|$ for~$0\le t\le T$, with~$C_0$ depending only on~$s,M$. At~$y_t(P_t(z))$ the discrepancy is
\begin{equation*}
 (a^{2-3\gamma}-1)\beta_s(z)+\beta_s(z)-\beta_s(P_t(z)).
\end{equation*}
The first term has magnitude at least~$c_1|\delta|$ for small~$|\delta|$, where~$c_1=(3\gamma-2)\min_{\Gamma_s}\beta_s/2>0$. The reference slope is~$C^1$ since the Newton Hessian is the convolution of a locally integrable gradient kernel with the bounded compactly supported weak gradient of~$s$. Choose a disk about a maximum of~$\beta_s$ with~$|\nabla_{\Gamma_s}\beta_s|\le c_1/(2(C_0+1))$. For~$z$ in the concentric half disk~$U$ and~$|\delta|$ sufficiently small, a minimizing geodesic to~$P_t(z)$ stays in the disk. The last difference is then at most~$c_1|\delta|/2$ in absolute value. Since the area Jacobian of~$P_t$ is bounded below, integration on~$P_t(U)$ gives the desired~$L^1$ bound at every time.\endgroup{}
Finally~\eqref{final3:alltime} permits a single choice of~$M$ for all finite intervals. The resulting constants give~\eqref{eq:slope-global-discrepancy} in both cases.
\end{proof}
\subsection{Nonlinear dilations and the surface moment}\label{round:nonlineardilation}
Let~$B_\Gamma$ denote the signed outward height over~$\Gamma_s$ in this subsection. At a fixed time write~$X=\chi(t)\circ\Psi_s^{-1}$ and~$P_X=\pi_s\circ X|_{\Gamma_s}$. Thus
\begin{equation*}
 X(z)=P_X(z)+B_\Gamma(P_X(z))n_s(P_X(z))\qquad(z\in\Gamma_s)\,.
\end{equation*}
In the material parametrization this means~$Y=y_t\circ Y_*$ with~$Y_*=P_X\circ Y_s$. We retain the reference star and data assumptions of Theorem~\ref{thm:main}.

\begin{lemma}[A lower bound from the surface height and the physical slope]
\label{lem:height-slope-sharp}
Fix~$M\ge1$ and a strong solution interval~$[0,T]$ in the original labels with~$e+G_T\le Me$. Put~$\varepsilon=\sqrt e>0$. Assume either of the following conditions.
\begin{enumerate}
\item We have~$c_J\ne1$ and for a fixed~$q>0$,
\begin{equation*}
 \left|\int_{\partial\Omega(0)}\beta_\rho(0)^{-1/(1-c_J)}\,dS
       -\int_{\Gamma_s}\beta_s^{-1/(1-c_J)}\,dS\right|
       \ge q\varepsilon\,.
\end{equation*}
\item We have~$c_J=1$, the initial chart is~$a\Psi_s$ with~$a=1+\delta$, and the initial residual velocity vanishes at the prescribed angular momentum.
\end{enumerate}
There are~$b,c>0$ such that for all sufficiently small~$e$ and every~$t\in[0,T]$,
\begin{equation*}
 \mathcal L(t)\ge
 \begin{cases}
  c e & \text{if }\|B_\Gamma(t)\|_\infty\ge b\varepsilon\,,\\
  c e(1+t)^{-1-1/m} & \text{if }\|B_\Gamma(t)\|_\infty<b\varepsilon\,.
 \end{cases}
\end{equation*}
The constants and the data threshold may depend on~$s,M$ and in the first case on~$q$. They are independent of~$T$ and the particular datum in the indicated class.
\end{lemma}
\begin{proof}
\begingroup\RevisionInk{}The chart and projection bounds give~$\|X-\mathrm{Id}\|_{C^1}+\|B_\Gamma\|_{C^1}\le C_{s,M}\varepsilon$. Fix~$0<b<1$. If~$\|B_\Gamma\|_\infty\ge b\varepsilon$, the disk argument of Proposition~\ref{pr:obs-basic} gives~$|B_\Gamma|\ge b\varepsilon/2$ on a disk of radius~$c_{s,M}b$. By~\eqref{eq:wet-comparison} and~\eqref{eq:amplitude},
\begin{equation*}
 \mathcal L(t)\ge c D_s(t)\ge c'\varepsilon^{1-m}
 \int_{\Gamma_s}|B_\Gamma|^{m+1}\,dS\ge c_b e .
\end{equation*}
For the time-dependent bound we use the first-order expansion of~$D$ in~\eqref{surf:signed}.\endgroup{}

\medskip
\noindent\emph{Step 1. The value and the inward derivative.}
For~$z\in\Gamma_s$ put
\begin{equation*}
 \beta(z)=\beta_\rho(t,X(z))\,,\qquad V=-DX(z)n_s(z)\,,\qquad
 n_1=n_\chi(X(z))\,,\qquad n_2=n_s(P_X(z))\,.
\end{equation*}
\begingroup\RevisionInk{}Here~$n_\chi$ is the current outward normal and~$y=z-u n_s(z)$. The~$C^1$ bounds give~$|n_1-n_2|+|V+n_1|\le C\varepsilon$, hence~$\kappa=-n_1\cdot V=1+O(\varepsilon)$. Along~$X(z-u n_s(z))$ the inward distance is~$\kappa u+o(u)$ by the defining function calculation for~\eqref{eq:slope-jacobians}, since its gradient points along~$-n_1$. Thus~$h(\rho(X(y)))=u\kappa\beta(z)+o(u)$ and\endgroup{}
\begin{equation}\label{eq:slope-derivative}
 B_1(z)=\partial_u D(0,z)=\kappa\beta(z)+\nabla\Phi_s(X(z))\cdot V\,.
\end{equation}
\begingroup\RevisionInk{}By Proposition~\ref{prop:amplitude} and its proof, $|B_\Gamma\circ P_X|\le C|A|$, so~$\nabla\Phi_s(X(z))=\beta_s(P_X(z))n_2+O(|A|)$. The unit normal identity
\begin{equation*}
 (n_2-n_1)\cdot V=(n_2-n_1)\cdot(V+n_1)+\tfrac12|n_2-n_1|^2=O(\varepsilon^2)
\end{equation*}
thus gives in~\eqref{eq:slope-derivative}\endgroup{}
\begin{equation}\label{surf:inclination}
 B_1=\kappa(\beta-\beta_s\circ P_X)+O(|A|+\varepsilon^2)\,.
\end{equation}

\begingroup\RevisionInk{}If~$c_J\ne1$, apply conservation and~\eqref{eq:surface-moment-control} with~$B=B_\Gamma$. Use~$\beta_t\circ P_X=\beta$, the bounded area distortion of~$P_X$, $|B_\Gamma\circ P_X|\le C|A|$ and~\eqref{surf:inclination} to get
\begin{equation*}
 q\varepsilon\le C\big(\|\beta-\beta_s\circ P_X\|_1+\|A\|_1+\varepsilon^2\big)
 \le C'\big(\|B_1\|_2+\|A\|_2+\varepsilon^2\big).
\end{equation*}
If~$c_J=1$, Theorem~\ref{thm:attack-surface-invariant} gives~$\|\beta_t-\beta_s\|_1\ge c|\delta|=c\varepsilon/\|\Psi_s\|_{\mathcal X}$ at every time. The same change of variables and~\eqref{surf:inclination} again bound this by the last expression. Absorbing~$C'\varepsilon^2$ gives in both cases\endgroup{}
\begin{equation}\label{surf:joint}
 \|A\|_2+\|B_1\|_2\ge c_2\varepsilon\,.
\end{equation}

\medskip
\noindent\emph{Step 2. Expansion along a reference normal.}
For every~$0<\zeta<1$ we can choose~$b_0>0$ and then a data threshold so that, uniformly for~$0\le t\le T$,
\begin{equation}\label{surf:affine}
 |D(u,z)-A(z)-uB_1(z)|\le C\varepsilon u(\zeta+u)
 \qquad\big(0\le u\le H=b_0(1+t)^{-1/m}\big)\,.
\end{equation}
Here~$C$ is independent of~$\zeta,b_0,T$. We first compare the gradients on the reference segment. Put~$a_u=\Psi_s^{-1}(z-u n_s(z))$, $a_0=\Psi_s^{-1}(z)$ and~$P=F-F_s$. Then~$d(a_u)\asymp_s u$ and~$|a_u-a_0|\le C_s u$. Decrease~$u_0$ so that~$d(a_u)\le D_0$ in~\eqref{delay:front}.

\begingroup\RevisionInk{}Fix~$S>1$. On~$[0,\min(S,T)]$, the iteration in the proof of Corollary~\ref{loc:logtime} bounds the full displacement and velocity norms by~$C_{s,S}\varepsilon$. Decrease the data threshold for this fixed~$S$ so that~\eqref{axis:initial} applies throughout. Then~$\|\chi-\Psi_s\|_{\mathcal X}\le C_{s,S}\varepsilon$. For~$0<\theta<1/10$ the collar estimate is
\begin{equation*}
 \|P\|_{C^\theta_{d,\omega}}\le C_\theta\|P\|_{H^{3/5}_d H^{6/5}_\omega}
 \le C_\theta'\|P\|_{H^1_dL^2_\omega}^{3/5}\|P\|_{L^2_dH^3_\omega}^{2/5}
 \le C_{s,S,\theta}\varepsilon.
\end{equation*}
Indeed after reflection and cutoff in depth, H\"older's inequality on the depth Fourier and angular spectral weights gives interpolation. Sobolev embedding in depth and then on the sphere gives gains~$1/10$ and~$1/5$, controlling the change between~$a_u,a_0$ even when their angles differ.\endgroup{}

For~$S<t\le T$ use~\eqref{delay:front} with~$k^2=e+G_T\le Me$. Write~$\nu_0>0$ for the exponent of its time moment. At the fixed label~$a_u$,
\begin{equation*}
 |P(t,a_u)-P(S,a_u)|
 \le\int_S^t j_{\rm abs}(v)\,dv+C\varepsilon t u^m\,,\qquad
 \int_S^t j_{\rm abs}(v)\,dv\le C\varepsilon(1+S)^{-\nu_0}\,.
\end{equation*}
The time derivative has a spatially continuous representative for almost every time and the first bound holds simultaneously in the collar. At fixed~$t$ let~$u\downarrow0$ to obtain the same bound at~$a_0$ without the last term. Using~$tu^m\le b_0^m$ for~$u\le H$, we conclude for both time ranges that
\begin{equation*}
 |P(t,a_u)-P(t,a_0)|
 \le\varepsilon\big(C_{s,S,\theta} b_0^\theta+C(1+S)^{-\nu_0}+C b_0^m\big)\,.
\end{equation*}
Fix~$\theta$ and take~$S$ large enough to make the middle term at most~$\zeta/3$. Next take~$b_0\le\min(u_0,1)$ small enough for the other two terms to be at most~$\zeta/3$ each. The fixed~$C^1$ bound on~$F_s^{-1}$ and~$DX-I=(P F_s^{-1})\circ\Psi_s^{-1}$ give
\begin{equation}\label{surf:jet}
 |DX(y)-DX(z)|\le C\varepsilon(\zeta+u)
               \qquad(y=z-u n_s(z)\,,\quad 0\le u\le H)\,.
\end{equation}

\begingroup\RevisionInk{}The bounded Hessian of~$\Phi_s$ and~$s=h^{-1}(1)(U_s)_+^{m-1}$ imply~$s\in C^{1,\theta'}$ across the surface for~$0<\theta'<\min(1,m-2)$. Interior Schauder estimates on the two-sided tube thus give bounded third derivatives of~$\Phi_s$ on a smaller tube.

Write~$Z=X-\mathrm{Id}$ and~$f=(\det DX)^{1-\gamma}-1$. In~\eqref{surf:push} use
\begin{equation*}
 D(u,z)=U_s(y)f(y)+\int_0^1\nabla\Phi_s(y+\lambda Z(y))\cdot Z(y)\,d\lambda .
\end{equation*}
By~\eqref{surf:jet}, $f(y)=f(z)+O(\varepsilon(\zeta+u))$ and $Z(y)=Z(z)-u DZ(z)n_s(z)+O(\varepsilon u(\zeta+u))$. Since~$|f|+\|Z\|_{C^1}\le C\varepsilon$, the error after subtracting the constant and linear terms of the integral is~$O(\varepsilon u(\zeta+u))$ uniformly in~$z$. Indeed, the first-order expansion of~$\nabla\Phi_s$ has remainder~$O(u^2+\varepsilon u(\zeta+u))$ before multiplication by~$Z$. For the enthalpy term we obtain the same final error as for the integral by using~$U_s(y)=u\beta_s(z)+O(u^2)$. This proves~\eqref{surf:affine}.\endgroup{}

\medskip
\noindent\emph{Step 3. Energy in the layer.}
\begingroup\RevisionInk{}Scale~$u=Hv$. The Gram matrix of~$1,v$ in~$L^2((0,1),v^{m-2}\,dv)$ has positive determinant~$1/[m^2(m^2-1)]$. Hence
\begin{equation*}
 \int_0^H u^{m-2}|A+uB_1|^2\,du\ge c_m H^{m-1}(|A|^2+H^2|B_1|^2).
\end{equation*}
The squared error in~\eqref{surf:affine} contributes at most~$C e H^{m+1}(\zeta+H)^2$. Apply~$|v+w|^2\ge |v|^2/2-|w|^2$ on~$[0,H]$ in~\eqref{surf:tube}. Since~$H\le1$, \eqref{surf:joint} gives\endgroup{}
\begin{align}
 D_s(t)&\ge c H^{m-1}\big(\|A\|_2^2+H^2\|B_1\|_2^2\big)
            -C e H^{m+1}(\zeta+H)^2\notag\\
       &\ge e H^{m+1}\big(c' c_2^2-C(\zeta+b_0)^2\big)\,.\label{eq:slope-layer}
\end{align}
Here~$c',C$ are independent of~$\zeta,b_0,T$. Choose~$\zeta$ so that~$4C\zeta^2\le c' c_2^2/2$. Next choose~$S$ and~$b_0\le\min(\zeta,u_0,1)$ as in Step~2, and then decrease the data threshold. Since~$H^{m+1}=b_0^{m+1}(1+t)^{-1-1/m}$, \eqref{eq:wet-comparison} gives the asserted time-dependent lower bound for every~$0\le t\le T$. Combining it with the estimate on the disk where the height is large proves the lemma.
\end{proof}

\begin{proof}[Proof of Theorem~\ref{thm:attack-dilation-full}]
\begingroup\RevisionInk{}The dilation~$\rho_0(y)=a^{-3}s(y/a)$ preserves mass and center, with~$I_0=a^2I_s$. The linear momentum vanishes by centering. Since~$y\times Ly=|y_\perp|^2 e_z-y_3y_\perp$ and the mixed moment vanishes by axial symmetry, the angular momentum is~$(J_*/I_0) I_0 e_z=J_*e_z$. The residual velocity is zero and~$\xi_0=\delta\Psi_s$, giving the stated~$e$.\endgroup{}

First fix~$M$ and an interval as in the theorem. If~$c_J\ne1$, use~$I_\beta,q_*$ from~\eqref{eq:slope-moment}. The absolute difference of the initial and reference moments satisfies
\begin{equation}\label{eq:dilation-relative-moment}
 \frac{I_\beta|a^{q_*}-1|}{\sqrt e}
 \longrightarrow \frac{I_\beta |q_*|}{\|\Psi_s\|_{\mathcal X}}>0
 \qquad(\delta\to0)\,.
\end{equation}
\begingroup\RevisionInk{}For~$c_J\ne1$ take~$q$ equal to half this limit in Lemma~\ref{lem:height-slope-sharp}. For~$c_J=1$ its second hypothesis holds. Thus the lower bound holds throughout~$[0,T]$. For the upper bound take~$k^2=e+G_T$, so~$1\le t_0\le M^{1/p}$. Theorem~\ref{thm:main} and~\eqref{eq:main-rate} give~$\mathcal L(t)\le C_s e(1+t/t_0)^{-p}\le C_s M e(1+t)^{-p}$. Use~\eqref{final3:alltime} to fix~$M$ for every interval, proving~\eqref{eq:dilation-global-two-sided}.\endgroup{}
\end{proof}

\begin{proof}[Proof of Corollary~\ref{cor:attack-surface-charge}]
The first hypothesis of Lemma~\ref{lem:height-slope-sharp} is satisfied, including the case of equality in~\eqref{eq:dilation-surface-gap}. This gives the lower bound on~$[0,T]$. The estimate with~$1\le t_0\le M^{1/p}$ in the proof of Theorem~\ref{thm:attack-dilation-full} gives the upper bound. Use~\eqref{final3:alltime} to take the same~$M$ for every~$T$.

Let~$J_0=\det D\eta_0$ and~$j_0=|(\operatorname{cof}D\eta_0)n_a|$ on the boundary of the material ball~$B$. By~\eqref{eq:slope-jacobians} in the original labels,
\begin{equation*}
 \int_{\partial\Omega(0)}\beta_\rho(0)^{-l}\,dS
  =\int_{\partial B} c_0(\omega)^{-l}j_0^{\,1-l} J_0^{\gamma l}\,dS_a\,.
\end{equation*}
Both Jacobians are positive. Since~$\mathcal X\hookrightarrow C^1$, the map~$\eta_0\mapsto(J_0,j_0)$ is continuous from the admissible charts in~$\mathcal X$ to~$C(\partial B)^2$. The integral and~$\sqrt e$ are therefore continuous in the data topology of~\eqref{eq:data}. This proves relative openness. The last assertion follows from the positive limit in~\eqref{eq:dilation-relative-moment}.
\end{proof}

\begingroup\RevisionInk{}\clearpage
\appendix\endgroup{}
\section{The spectral condition and slowly rotating polytropes}\label{r5:equilibrium-regularity}

\subsection{The centered density form}\label{sec:strict-proof}

\begin{proof}[Proof of Proposition~\ref{r4:strict-secular}]
We use the index formula of Cheng, Lin, and Wang to relate the negative index of the density form to the unstable spectrum. After removing the axial translation mode, we obtain a strictly positive lower bound by compactness.

The shear and bulk viscosities in~\cite{CLW} are~$\nu_s=\mu$ and~$\nu_b=\lambda+2\mu/3$, respectively. Both are positive. For~$P(z)=Kz^\gamma$ the remainder in~\cite[(1.11)]{CLW} vanishes, and~$h$ is finite at zero. The extension of~$s$ by zero is continuous and compactly supported, $\Omega_s$ is connected with Lipschitz boundary, and~\eqref{eq:hydrostatic} gives the equilibrium equation in~\cite[(1.4)]{CLW} with~$c=-c_*$. Thus Hypothesis~1.1 and the regularity assumptions of that paper hold. Formula~\eqref{eq:polar-density} gives precisely the form in~\cite[(1.9)]{CLW}, since~$J_*^2/I_s^3=\omega_*^2/I_s$. By~\cite[Theorem~1.1, (1.10) and (1.12)]{CLW}, the spectrum in the open right half-plane consists of finitely many eigenvalues of finite algebraic multiplicity and
\begin{equation}\label{eq:secular-count}
 N_+(\mathcal A_{\rm NSP})=n^-(Q_J|_{X_0})\,.
\end{equation}
Here~$n^-$ is the maximal dimension of a subspace on which the form is negative definite.

\begingroup\RevisionInk{}For~$\tau=-\partial_3s$ we have~$h'(s)|\tau|^2\lesssim
\delta_s^{2-m}\delta_s^{2(m-2)}=\delta_s^{m-2}$ in the collar,
so~$\tau\in X_s$. Since~$s$ has zero trace, differentiation of its zero extension gives no surface measure. Thus~$V_\tau=-\partial_3V_s$ and~$h'(s)\tau+V_\tau=0$ by~\eqref{eq:hydrostatic}. Integration by parts gives
\begin{equation*}
 \int_{\Omega_s}(1,r^2,y_3)\tau\,dy
 =\int_{\Omega_s}s\,\partial_3(1,r^2,y_3)\,dy=(0,0,M).
\end{equation*}
As~$I_\tau=0$, symmetry of the Newton kernel gives $Q_J(\tau,v)=\int_{\Omega_s}(h'(s)\tau+V_\tau)\overline v\,dy=0$ for every~$v\in X_s$. Hence every~$q\in X_0$ has the unique continuous splitting\endgroup{}
\begin{equation}\label{eq:center-split}
 q=q_c+\frac1M\left(\int y_3q\,dy\right)\tau\,,\qquad
 q_c\in X_c\,,\qquad Q_J[q]=Q_J[q_c]\,.
\end{equation}
\begingroup\RevisionInk{}By~\eqref{eq:center-split}, projection onto~$X_c$ preserves the form and is injective on each negative subspace. Thus the two negative indices agree and
\begin{equation*}
 \ker(Q_J|_{X_0})=\ker(Q_J|_{X_c})\oplus\operatorname{span}\{\tau\}.
\end{equation*}
Together with~\eqref{eq:secular-count}, this proves that the two spectral conditions are necessary. Conversely, under these conditions the operator associated with the restriction of the density form to~$X_c$ is nonnegative and has trivial kernel. Under~$q\mapsto\sqrt{h'(s)}q$ it is the identity plus a compact self-adjoint operator. Indeed, the Newton kernel is square integrable even after multiplication in both variables by the bounded~$h'(s)^{-1/2}$, and the inertia term in~\eqref{eq:polar-density} has rank at most one. Orthogonal compression preserves compactness. A zero spectral infimum would therefore be an eigenvalue, contradicting injectivity. This proves~\eqref{eq:gapfront}.\endgroup{}
\end{proof}

\subsection{The surface and the normalized mass density}\label{sec:reference-construction}

We verify the geometric assumptions of Corollary~\ref{r4:sphere-gap}. Fix~$K$, $\gamma$ and the central density~$\nu$. In the notation of~\cite[Proposition~5.3]{CLW}, the two parameters are~$(\nu,\omega^2)$. Let~$D$ be a fixed ball centered at the origin containing the supports of the stars for all sufficiently small~$|\omega|$, and let~$c_{*,\omega}$ denote the constant in~\eqref{eq:hydrostatic} for~$s_\omega$. We define the signed enthalpy on~$D$ by
\begin{equation*}
 H_\omega(y)=c_{*,\omega}-V_{s_\omega}(y)+\frac12\omega^2|y_\perp|^2\,.
\end{equation*}
We denote its spherical limit by~$H_0^{\rm sph}$ to distinguish it from the internal energy density~$H_0$. The radial variable in this appendix is~$\varrho=|y|$.

\begin{lemma}[Regularity of the zero-enthalpy surface]\label{r5:zero-level}
The zero level of~$H_\omega$ bounding the star is a radial graph~$\varrho=B_\omega(\theta)$, $\theta\in\mathbb S^2$. For each nonnegative integer~$k$, $B_\omega\to R_*$ in~$C^k(\mathbb S^2)$ as~$\omega\to0$. There is an axisymmetric meridional diffeomorphism~$\Psi_\omega:\overline B\to\overline\Omega_{s_\omega}$ such that~$\Psi_\omega\to\mathrm{Id}$ in~$C^k(\overline B)$ for each such~$k$.
\end{lemma}
\begin{proof}
In~\cite[(5.9)--(5.11)]{CLW} the central density condition gives~$c_{*,\omega}=h(\nu)+V_{s_\omega}(0)$ and the zero extensions satisfy~$s_\omega\to s_0$ uniformly on~$D$. In particular
\begin{equation*}
 \|H_\omega-H_0^{\rm sph}\|_{C^1(D)}
 \le C_D\big(\|s_\omega-s_0\|_{C(D)}+\omega^2\big)\longrightarrow0\,,
\end{equation*}
since~$|y|^{-1}$ and~$|y|^{-2}$ are integrable on~$D-D$. At~$\varrho=R_*$ the radial derivative of~$H_0^{\rm sph}$ is~$-M_0/R_*^2$, where~$M_0=\int s_0\,dy$. Choose a fixed annulus around~$\partial B$ on which~$\partial_\varrho H_\omega$ is bounded above by a strictly negative constant for small~$|\omega|$. The enthalpy is positive inside the inner sphere and negative between the outer sphere and~$\partial D$, by uniform convergence and the exterior formula~$H_0^{\rm sph}=M_0(\varrho^{-1}-R_*^{-1})$. Thus each ray meets the zero level once in the annulus.

\begingroup\RevisionInk{}This level is the free surface by~\cite[(5.1) and (5.9)]{CLW}. With~$C_h=((\gamma-1)/(K\gamma))^\alpha$, on both sides we have\endgroup{}
\begin{equation*}
 s_\omega=C_h(H_\omega)_+^\alpha\,,\qquad
 \Delta H_\omega=F_\omega(H_\omega)\,,\qquad
 F_\omega(\ell)=2\omega^2-4\pi C_h\ell_+^\alpha\,.
\end{equation*}
The second identity holds across the surface in distributions by the Newton potential formula.

Fix~$0<\beta<\min(1,\alpha-1)$. Since~$F_\omega$ is uniformly Lipschitz on the range of~$H_\omega$, interior Schauder estimates give a uniform~$C^{2,\beta}$ bound on a smaller annulus. We use~$\ell=H_\omega$ as the transverse coordinate. For some~$a>0$ independent of~$\omega$ the equation~$H_\omega(b(\theta,\ell)\theta)=\ell$ defines~$b$ for~$|\ell|<a$. Both~$b$ and~$|b_\ell|$ are bounded above and away from zero, and~$b$ has a uniform~$C^{2,\beta}$ bound.

Write~$\nabla_S$ and~$\Delta_S$ for the gradient and Laplacian on the unit sphere. At fixed~$\varrho$, the angular gradient in the new coordinates is given by~$\nabla_S-(\nabla_S b/b_\ell)\partial_\ell$. Applying the chain rule twice, we obtain, at~$\varrho=b(\theta,\ell)$,
\begin{align*}
 \partial_\varrho H_\omega&=\frac1{b_\ell}\,,\qquad \partial_{\varrho\varrho}H_\omega=-\frac{b_{\ell\ell}}{b_\ell^3}\,,\qquad \nabla_S H_\omega=-\frac{\nabla_S b}{b_\ell}\,,\\
 \Delta_S H_\omega&=
 -\frac{\Delta_S b}{b_\ell}
 +\frac{2\langle\nabla_S b,\nabla_S b_\ell\rangle}{b_\ell^2}
 -\frac{|\nabla_S b|^2 b_{\ell\ell}}{b_\ell^3}\,.
\end{align*}
Substituting in the equation for~$H_\omega$ and multiplying by~$-b_\ell$ gives
\begin{equation}\label{eq:inverse-enthalpy}
 b^{-2}\Delta_S b
 -\frac{2\langle\nabla_S b,\nabla_S b_\ell\rangle}{b^2b_\ell}
 +\frac{1+b^{-2}|\nabla_S b|^2}{b_\ell^2}\,b_{\ell\ell}
 =\frac2b-b_\ell F_\omega(\ell)\,.
\end{equation}
The principal quadratic form is~$b^{-2}|\xi-\tau\nabla_S b/b_\ell|^2+\tau^2/b_\ell^2$. The bounds on~$b$, $b_\ell$ and~$\nabla_S b$ imply uniform ellipticity.

\begingroup\RevisionInk{}In an angular chart write~\eqref{eq:inverse-enthalpy} as~$A^{ij}D_{ij}b=B$, with coefficients depending on~$\theta,b,Db$ and with~$F_\omega(\ell)$ fixed under angular shifts. For a nonzero coordinate increment~$h$, define~$\delta_h b(\theta,\ell)=(b(\theta+h,\ell)-b(\theta,\ell))/|h|$. The difference quotient satisfies
\begin{equation*}
 A^{ij}D_{ij}\delta_h b=\delta_h B-(\delta_h A^{ij})(D_{ij}b)(\theta+h,\ell).
\end{equation*}
By the mean value formula the right side is affine in~$\delta_h b,D\delta_h b$ with uniformly~$C^{0,\beta}$ coefficients. Move the linear terms to the left. Interior Schauder estimates and~$\|\delta_h b\|_\infty\le\|D_\theta b\|_\infty$ give a uniform~$C^{2,\beta}$ bound on a smaller strip. At order~$j$ apply the same argument to the equation differentiated~$j-1$ times. All remaining products contain at most~$D^2D_\theta^i b$, $i<j$, and are bounded by induction. Passing to the limit on a finite cover gives the bound at every fixed order. Compactness and~$C^1$ convergence of the enthalpies imply~$B_\omega=b(\cdot,0)\to R_*$ in every~$C^k$.\endgroup{}

\begingroup\RevisionInk{}Choose a smooth radial cutoff~$\chi_0$ equal to one near~$R_*$ and zero near the origin. Put~$R_\omega=\varrho+\chi_0(\varrho)(B_\omega-R_*)$ and~$\Psi_\omega(\varrho\theta)=R_\omega\theta$. Since~$\partial_\varrho R_\omega\to1$ uniformly, the map is a diffeomorphism along rays with Jacobian~$(R_\omega/\varrho)^2\partial_\varrho R_\omega$ away from the origin. It equals the identity near zero, has the required symmetries, extends across the surface and converges in each~$C^k$.\endgroup{}
\end{proof}

\begin{lemma}[Convergence of the normalized mass density]\label{r5:normalized-mass}
Let~$R_0=s_0$ on~$B$ and take~$\Psi_\omega$ from Lemma~\ref{r5:zero-level}. The function
\begin{equation*}
 b_{s_\omega}=(\det D\Psi_\omega)\frac{s_\omega\circ\Psi_\omega}{R_0}
 \qquad\text{in }B
\end{equation*}
extends continuously to~$\overline B$. For the ordered products~$\mathcal R_I$ of the scalar rotations~$R_i=(e_i\times a)\cdot\nabla_a$,
\begin{equation*}
 \max_{|I|\le3}\|\mathcal R_I(b_{s_\omega}-1)\|_{W^{1,\infty}(B)}
 \longrightarrow0\qquad(\omega\to0)\,.
\end{equation*}
\end{lemma}

\begin{proof}
Both densities vanish at the boundary. To form their quotient, we first divide the corresponding enthalpies by the inward distance in~$B$. On a two-sided collar put~$d=R_*-\varrho$, $U_\omega=H_\omega\circ\Psi_\omega$ and
\begin{equation}\label{eq:normalized-enthalpy}
 a_\omega(\theta,d)=\int_0^1\partial_d U_\omega(\theta,ud)\,du\,,\qquad
 U_\omega(\theta,d)=d\,a_\omega(\theta,d)\,.
\end{equation}
The radial derivative bound in Lemma~\ref{r5:zero-level} gives~$0<c\le a_\omega\le C$ uniformly. With~$F_\omega^\Psi=D\Psi_\omega$ and~$J_\omega^\Psi=\det F_\omega^\Psi$, the equation for~$U_\omega$ reads
\begin{equation}\label{eq:pull-enthalpy}
 \mathscr L_\omega U_\omega:=
 \frac{1}{J_\omega^\Psi}\operatorname{div}_a
 \left(J_\omega^\Psi(F_\omega^\Psi)^{-1}(F_\omega^\Psi)^{-\top}D_a U_\omega\right)
 =2\omega^2-4\pi C_h d_+^\alpha a_\omega^\alpha\,.
\end{equation}
All coefficients and their derivatives of any fixed order are uniformly bounded by Lemma~\ref{r5:zero-level}. The operators are uniformly elliptic.

\begingroup\RevisionInk{}Use the angular difference quotients of Lemma~\ref{r5:zero-level} with the same~$\beta$ on successively smaller two-sided collars. Here the factor~$d_+^\alpha$ is independent of the angles. Suppose~$D_\theta^iU_\omega$ is uniformly bounded in~$C^{2,\beta}$ for~$i<j\le3$, starting with the bound for~$i=0$ in that lemma. The order-$j$ angular derivative is then bounded in~$C^{1,\beta}$. Thus
\begin{equation*}
 D_\theta^j a_\omega=\int_0^1\partial_d D_\theta^j U_\omega(\theta,ud)\,du
\end{equation*}
is bounded in~$C^{0,\beta}$, also with the last angular derivative replaced by a difference quotient. Since~$a_\omega\ge c$, the same holds for~$D_\theta^j(a_\omega^\alpha)$. The commutator with~$\mathscr L_\omega$ in~\eqref{eq:pull-enthalpy} uses at most two derivatives of $D_\theta^iU_\omega$, $i<j$. Applying the interior Schauder estimates to the difference quotients and passing to the limit complete the induction.

Compactness and the~$C^1$ limit identify the~$C^2$ limits of these derivatives with those of~$H_0^{\rm sph}$. The integral above then gives $C^1$ convergence of~$D_\theta^j a_\omega$ for~$j\le3$ (a depth derivative puts a factor~$u$ on the second derivative). Hence $b_{s_\omega}=J_\omega^\Psi(a_\omega/a_0)^\alpha$ extends to~$d=0$ and tends to one with all the stated derivatives, since the rotation fields have smooth angular coefficients. On the remaining compact core, positivity and interior regularity for the smooth semilinear equation give convergence of every required order.\endgroup{}
\end{proof}

\subsection{Coercivity along the slowly rotating family}\label{sec:family-proof}

\begin{proof}[Proof of Corollary~\ref{r4:sphere-gap}]
\begingroup\RevisionInk{}The family depends on~$\omega^2$ by~\cite[(5.9), (5.15)--(5.16)]{CLW}. We first work at~$\omega=0$. Put~$L_\nu=[h(\nu)/(4\pi\nu)]^{1/2}=L_1\nu^{(\gamma-2)/2}$. Then~$\Theta(\xi)=h(s_0(L_\nu\xi))/h(\nu)$ satisfies $(\xi^2\Theta')'=-\xi^2\Theta^\alpha$, $\Theta(0)=1$, $\Theta'(0)=0$. At its first zero~$\xi_*$ the radius is~$L_\nu\xi_*$ and the mass is~$4\pi\nu L_\nu^3\int_0^{\xi_*}\xi^2\Theta^\alpha\,d\xi$. Hence\endgroup{}
\begin{equation}\label{eq:spherical-scale}
 R(\nu)=C_R\nu^{(\gamma-2)/2}\,,\quad M(\nu)=C_M\nu^{(3\gamma-4)/2}\,,\quad
 c(\nu)=\frac{M(\nu)}{R(\nu)}=C_c\nu^{\gamma-1}\,.
\end{equation}
We denote by~$Q_0$ the form~\eqref{eq:polar-density} at~$s=s_0$ and~$J_*=0$. Here~$c(\nu)=-c_{*,0}$ since the potential at the surface is~$-M(\nu)/R(\nu)$. Both~$M'$ and~$c'$ are positive. Thus the spherical mass-to-radius ratio has no stationary point. With~$\nu_e$ denoting its first stationary point in central density, we have~$\nu_e=\infty$ by convention (see~$\mu_e$ in~\cite[Section~1]{CLW}). By~\cite[Lemma~5.1]{CLW}, the unrestricted axisymmetric form~$Q_0$ has negative index one and kernel~$\operatorname{span}\{\partial_3s_0\}$.

Set~$f=\partial_\nu s_0$, with the derivative taken after extension by zero. Differentiating the scaled profile at fixed~$\varrho$ gives
\begin{equation*}
 f(\varrho)=\frac1\nu\left(s_0(\varrho)+\frac{2-\gamma}{2}
                     \varrho\,\partial_\varrho s_0(\varrho)\right)\qquad(0<\varrho<R_*)\,.
\end{equation*}
The simple zero of the enthalpy gives~$f=O(d^{\alpha-1})$ near~$\partial B$, in agreement with~\cite[(5.10) and (5.13)]{CLW}. Thus~$h'(s_0)|f|^2=O(d^{\alpha-1})$ is integrable. The trace of~$s_0$ vanishes, so differentiating the mass and the interior equilibrium equation gives
\begin{equation*}
 \int f\,dy=M'(\nu)\,,\qquad
 h'(s_0)f+V_f=-c'(\nu)\quad\text{in }B\,.
\end{equation*}
\begingroup\RevisionInk{}Thus~$Q_0(f,v)=-c'\overline{\int v\,dy}$ and~$Q_0[f]=-c'M'<0$. Every~$v\in X_{s_0}$ decomposes as~$q+af$ with $a=(M')^{-1}\int v\,dy$, $\int q\,dy=0$ and~$Q_0(f,q)=0$. Since~$f$ exhausts the negative index, the mass-zero restriction is nonnegative. Its kernel pairs to zero with~$f$ and hence coincides with the full kernel, spanned by the translation. Centering as in~\eqref{eq:center-split} and the compactness argument of Proposition~\ref{r4:strict-secular} give the spherical lower bound~$c_0>0$.\endgroup{}

Choose the fixed ball~$D$ centered at the origin as in~\cite[Proposition~5.3]{CLW}. It contains all the supports. Put~$\mathcal H=L^2_{\rm ax}(D)$. On~$D$ define
\begin{equation*}
 g_\omega=(K\gamma)^{-1/2}s_\omega^{(2-\gamma)/2}\,,\qquad
 \mathcal U_\omega q=\mathbf 1_{\Omega_{s_\omega}}\sqrt{h'(s_\omega)}q\,,
\end{equation*}
where both functions are extended by zero off the star. The map~$\mathcal U_\omega$ is an isometry from~$X_{s_\omega}$ onto the subspace of~$\mathcal H$ supported on the star. For~$v=\mathcal U_\omega q$ we have~$q=g_\omega v$. Following the comparison in~\cite[Proposition~6.1]{CLW}, extend the operator of the form to~$\mathcal H$ by the identity off the star. With the inner product linear in its first argument, the resulting operator is
\begin{align*}
 A_\omega v&=v+T_\omega v+
 \frac{\omega^2}{I[s_\omega]}\langle v,r^2g_\omega\rangle r^2g_\omega\,,\\
 T_\omega v(y)&=-\int_D\frac{g_\omega(y)g_\omega(y')}{|y-y'|}v(y')\,dy'\,.
\end{align*}
\begingroup\RevisionInk{}By~\cite[Proposition~5.3]{CLW} and~$\gamma<2$, $g_\omega\to g_0$ uniformly. Since~$|y-y'|^{-1}\in L^2(D\times D)$, $\|T_\omega-T_0\|_{\rm HS}\le C_D\|g_\omega-g_0\|_\infty\to0$. The last rank-one term has norm~$\omega^2\|r^2g_\omega\|_2^2/I[s_\omega]=O(\omega^2)$ as~$I[s_\omega]\to I[s_0]>0$.\endgroup{}

The two constraints on~$q$ read~$\langle v,g_\omega\rangle=\langle v,y_3g_\omega\rangle=0$. Define~$B_\omega^{\rm mom}(a,b)=(a+b y_3)g_\omega$ on~$\mathbb C^2$. Its Gram matrix converges to an invertible matrix, since~$g_0$ is positive on~$B$. The orthogonal projection
\begin{equation*}
 P_\omega=\mathrm{Id}-B_\omega^{\rm mom}
 \big((B_\omega^{\rm mom})^* B_\omega^{\rm mom}\big)^{-1}(B_\omega^{\rm mom})^*
\end{equation*}
therefore converges in operator norm to~$P_0$. It follows that
\begin{equation*}
 P_\omega A_\omega P_\omega+\mathrm{Id}-P_\omega
 \ \longrightarrow\ P_0 A_0 P_0+\mathrm{Id}-P_0
 \ \ge\ \min(1,c_0)\mathrm{Id}
\end{equation*}
in operator norm. Indeed, the limit is the identity on fields supported off~$B$ and on the two moment directions. On the remaining subspace the spherical estimate applies. Restricting to~$v=\mathcal U_\omega q$ with~$q$ centered and of zero mass proves~\eqref{eq:gapfront} with constant~$\min(1,c_0)/2$ for small~$|\omega|$.

The stars are centered by symmetry. Lemmas~\ref{r5:zero-level} and~\ref{r5:normalized-mass} give the required~$C^5$ map and the angular bounds on the normalized mass density. At the surface, $\partial_n\Phi_{s_\omega}=|\nabla H_\omega|$ is bounded above and away from zero by the transversality estimate for the signed enthalpy~$H_\omega$ in Lemma~\ref{r5:zero-level}. This verifies the remaining hypotheses.
\end{proof}

\clearpage
\section{Convergence rates}\label{app:rates}
We collect the estimates of Theorems~\ref{thm:globalclosure} and~\ref{thm:main}. Let~$p=1+1/m$. Assume that~$e>0$ and~\mbox{$e+G_T\le k^2\le k_0^2$} on a strong solution interval~$[0,T]$, with~$k_0$ as in Theorem~\ref{thm:main}. For the Eulerian quantities in Table~\ref{tab:rates} put
\begin{equation*}
 t_0=(k^2/e)^{1/p}\,,\qquad E_*=E_*(t)=e(1+t/t_0)^{-p}\,.
\end{equation*}
In the surface estimates, the symbol~$r$ denotes the exponent~$m+1$. Set
\begin{equation*}
 M_\Gamma=\sup_{0\le t\le T}\|x(t)|_{\partial B}\|_{H^{7/2}(\partial B)}\le C_s k\,,\qquad
 A_\Gamma=M_\Gamma^{4/(5r+4)}(k^{m-1}E_*)^{5/(5r+4)}\,.
\end{equation*}
The normal graph~$y_t$ of Corollary~\ref{r5:surface-geometry} identifies~$\Gamma_s$ with~$\partial\Omega(t)$. We write~$n_s,n_t$ for the outward normals and~$\mathcal H_s,\mathcal H_t$ for the means of the two principal curvatures with these orientations. For the global solution use~$k=C_s\sqrt e$ and~$E_*=C_s e(1+t)^{-p}$ in the Eulerian estimates. The limits~$\chi_\infty,\eta_\infty$ are those of Corollary~\ref{r4:maps}.

\begin{table}[!ht]
\centering
\renewcommand{\arraystretch}{1.23}
\begin{tabularx}{\linewidth}{@{}X l@{}}
\toprule
Quantity & Upper bound up to a constant\\
\midrule
\multicolumn{2}{@{}l}{\textit{Eulerian estimates for~$0\le t\le T$, subject to the time restrictions below}}\\[3pt]
$\|\rho-s\|_{L^a(\mathbb R^3)}$, $1\le a\le2$ & $E_*^{1/2}$\\
$\|\rho-s\|_{L^a(\mathbb R^3)}$, $2\le a\le\infty$ & $\min\{k^{1-2/a}E_*^{1/a}, E_*^{1/8+3/(4a)}\}$\\
$|I-I_s|+|\varpi-\omega_*|$ & $E_*^{1/2}$\\
$|\Omega(t)\triangle\Omega_s|$ & $(k^{m-1}E_*)^{1/r}$\\
Hausdorff distances between the two surfaces and between the two closed fluid regions & $A_\Gamma$\\
$\|n_t\circ y_t-n_s\|_{L^\infty(\Gamma_s)}$ & $M_\Gamma^{2/5}A_\Gamma^{3/5}$\\
$\|\mathcal H_t\circ y_t-\mathcal H_s\|_{L^\infty(\Gamma_s)}$ & $M_\Gamma^{4/5}A_\Gamma^{1/5}$\\
$\|w\|_{H^1(\Omega(t))}+\|w\|_{L^6(\Omega(t))}$ & $E_*^{1/2}$\\
$\|w\|_{H^2(\Omega(t))}+\|w\|_{L^\infty(\Omega(t))}$, $1\le t\le T$ & $E_*^{1/2}$\\
$\|u-\omega_* Ly\|_{L^a(\Omega(t))}$, $1\le a\le6$ & $E_*^{1/2}$\\
$\|\mathbf1_{\Omega(t)}u-\mathbf1_{\Omega_s}\omega_* Ly\|_{L^a(\mathbb R^3)}$, $1\le a\le6$
 & $E_*^{1/2}+(k^{m-1}E_*)^{1/(ar)}$\\
\midrule
\multicolumn{2}{@{}l}{\textit{Material estimates for the global solution, $t\ge0$}}\\[3pt]
$E_3(\chi(t)-\Psi_s)$ on~$B$ & $\sqrt e$\vphantom{$\big|$}\\
$E_\sigma(\chi(t)-\chi_\infty)$ on~$B$, $0\le\sigma<3$
 & $\sqrt e(1+t)^{-(1-\sigma/3)/(2m)}$\\
$\|\chi(t)-\chi_\infty\|_{L^\infty(B)}$ & $\sqrt e(1+t)^{-5/(12m)}$\\
$\|\eta(t)-\eta_\infty\|_{L^\infty(B)}$, $\theta'=J_*/I(t)$
 & $\sqrt e(1+t)^{-1/[m(2m+3)]}$\\
\bottomrule
\end{tabularx}
\caption{Bounds for the physical fields and the particle maps. We extend each density by zero. In the last Eulerian row we extend the two velocity fields separately by zero. For~$1\le t\le T$, the bound for~$u-\omega_*Ly$ on~$\Omega(t)$ holds for~$1\le a\le\infty$, and the estimate for the difference of the zero extensions holds for every finite~$a\ge1$. The constants may depend on the star and on the indicated norm exponents.}\label{tab:rates}
\end{table}
\clearpage
\phantomsection
\section{Index of notation}\label{app:index}
\begingroup
\small\raggedright
\newcommand{\ixeq}[1]{\mbox{\hyperref[#1]{(\ref*{#1}), p.~\pageref*{#1}}}}
\newcommand{\ixloc}[2]{\mbox{\hyperref[#2]{#1~\ref*{#2}, p.~\pageref*{#2}}}}
\newcommand{\ixgroup}[1]{\addlinespace[.6em]\multicolumn{3}{@{}l}{\textbf{#1}}\\[.2em]}
\newcommand{\ixhead}{\toprule Symbol & Meaning & Definition or use\\\midrule}
\renewcommand{\arraystretch}{1.15}
\noindent
\begin{tabularx}{\linewidth}{@{}>{\raggedright\arraybackslash}p{.20\linewidth}>{\raggedright\arraybackslash}X>{\raggedright\arraybackslash}p{.23\linewidth}@{}}
\ixhead
\ixgroup{The equilibrium and the material coordinates}
$\rho,u,V_\rho$, $\Omega(t)$ &
Density, inertial velocity, Newton potential, and moving fluid region. &
\ixeq{eq:model}\\
$s,\Gamma_s,\omega_*,\Phi_s$ &
Reference density, free surface, angular velocity, and effective potential~$V_s-\tfrac12\omega_*^2|y_\perp|^2$. &
\ixeq{eq:hydrostatic}\\
$P,H_0,h,\gamma$, $\alpha,m,p$ &
Pressure~$P(z)=Kz^\gamma$ with~$K>0$ and~$4/3<\gamma<2$, internal energy density, and~$h=H_0'$. Here~$\alpha=1/(\gamma-1)$, $m=\alpha+1$, $p=1+1/m$, and~$r=m+1$ in the surface estimates. &
\ixeq{eq:hydrostatic}, \ixeq{eq:decay-scales}\\
$B,a,d,\Psi_s$, $R_0,b_s,dm$ &
Reference ball, label, inward depth~$R_*-|a|$, and reference map. The mass measure is~$dm=\bar R\,da=b_sR_0\,da$, with~$R_0$ radial. &
\hyperref[round:chartpoint]{Sect.~\ref*{round:system}, p.~\pageref*{round:chartpoint}}\\
$I,J_*,\varpi,L$ &
Moment of inertia~$I[\rho]=\int |y_\perp|^2\rho\,dy$, axial angular momentum~$J_*$, angular velocity~$\varpi=J_*/I[\rho]$, and~$Ly=e_z\times y$. &
\ixeq{eq:initial-moments}, \ixeq{eq:potentialfront}\\
$X_{\rm phys},\theta,\eta,\chi$ &
Inertial particle map, angle with~$\theta'=\varpi$, particle map~$\eta=e^{-\theta L}X_{\rm phys}$, and meridional map~$\chi$. &
\ixloc{Prop.}{axis:reduction}, \ixloc{Cor.}{r4:maps}\\
$\xi,x,F,F_s,J,J_s$ &
Displacements~$\xi=\eta-\Psi_s$ and~$x=\chi-\Psi_s$, gradients~$F=D_a\chi$, $F_s=D_a\Psi_s$, and determinants~$J,J_s$. &
\ixeq{eq:geometryfront}, \ixeq{loc:actual}\\
$v,w,W,P_m$ &
Residual velocities~$v=\eta_t$, $w=v\circ\eta^{-1}$, $W=w\circ\chi$ and meridional projection~$P_m$ with~$x_t=P_m W$. &
\ixloc{Prop.}{axis:reduction}\\
\ixgroup{Data, energy, and dissipation}
$\mathcal X,\mathcal Y,e$ &
Displacement and residual velocity spaces and the sum~$e$ of the squared initial norms. &
\ixeq{eq:data}\\
$H,V,\iota,j,j_H$ &
$H=L^2(B,dm;\mathbb R^3)$, $V=H^1(B;\mathbb R^3)$. The mass inclusion~$\iota$, also written~$j$ or~$j_H$, acts by~$(u,\varphi)_H$. Restrictions to equivariant fields are specified locally. &
\ixloc{Sect.}{loc:section}, \ixeq{eq:full-gyro-form}\\
$E_3,E_\sigma,G_T$, $k,M_T$ &
\begingroup\RevisionInk{}Angular norms in~$H^1$, geometric bound~$G_T$ and~$k^2\ge e+G_T$. We take equality for continuation and~$k^2=M_*e$ for global decay. The time windows in~$M_T$ have length at most one.\endgroup{} &
\ixeq{eq:geometryfront}, \ixeq{eq:kinfront}, \ixloc{Cor.}{r4:maps}\\
$X_s,X_0,X_c$, $Q_J,N_+$ &
Weighted axisymmetric densities and their subspaces of zero mass and zero mass with fixed center. The form~$Q_J$ is Hermitian, and~$N_+$ counts unstable eigenvalues with algebraic multiplicity. &
\ixeq{eq:polar-density}, \ixloc{Prop.}{r4:strict-secular}\\
$\mathcal P,\mathcal Q,D_s$, $F_{\rm pot}$ &
Energy at rigid velocity for fixed~$J_*$, its real second variation, relative internal energy, and~$F_{\rm pot}=\mathcal P[\rho]-\mathcal P[s]$. &
\ixeq{eq:gapfront}, \ixeq{eq:pot-expansion}\\
$\mathcal L,Y,E_*(t),t_0$ &
Excess mechanical energy and its dissipative modification. For~$e>0$, $E_*(t)=e(1+t/t_0)^{-p}$ with~$t_0=(k^2/e)^{1/p}$. &
\ixeq{eq:mechanical-excess}, \ixeq{eq:weak-lyapunov}, \ixeq{eq:decay-scales}\\
$D_T,\bar Q_T,D_{2,T}$ &
Time integrals of squared norms of the velocity, the force in the collar and core, and~$\partial_d J_0 f$, respectively. &
\ixloc{Thm.}{thm:unweightednew}, \ixeq{eq:I}\\
\bottomrule
\end{tabularx}\par

\clearpage
\noindent
\begin{tabularx}{\linewidth}{@{}>{\raggedright\arraybackslash}p{.20\linewidth}>{\raggedright\arraybackslash}X>{\raggedright\arraybackslash}p{.23\linewidth}@{}}
\ixhead
\ixgroup{Force, viscosity, and pressure relaxation}
$\Theta_\chi,c(t),U$, $G_\chi,f$ &
Material chemical potential, its mean against~$\zeta$, and~$U=\Theta_\chi-c(t)$. The force~$G_\chi$ is represented against~$da$ by~$f=\bar R F^{-\top}D_a U$. &
\ixeq{eq:chemical-center}, \ixeq{eq:force-definition}\\
$C_\chi,\mathsf C_\chi,B_\chi$, $\Pi_{\rm rig,\chi}$ &
Material viscosity tensor~$C_\chi=\mathsf C_\chi$, lower-order operator in~$M_\chi=a_\chi+j B_\chi$, and projection in~$H$ onto rigid motions. &
\begingroup\RevisionInk{}\ixeq{eq:full-gyro-form}\endgroup{}\\
$M_\chi,X,Z$ &
Augmented viscous operator with the gyroscopic term, $X=M_\chi^{-1}f$, and~$Z=P_mX$. The acceleration argument uses a separate symmetric inverse. &
\ixloc{Lemma}{attack:fullinverse}, \ixloc{Prop.}{loc:accel}\\
$Y,W+X$ &
Velocity correction~$Y=W+X$. The energy~$Y$ is scalar. In the surface transport law~$Y=\chi|_{\partial B}$. &
\ixloc{Sect.}{sec:kinetic-hessian}, \ixeq{eq:weak-lyapunov}\\
\begingroup\RevisionInk{}$A_s^{\rm Sch},K_s,a(x),H_2$\endgroup{} &
Meridional Schur form, restoring operator, nonlinear correction, and remainder~$H_2=K_s(x-a(x))-(\mathrm{Id}-Da(x))Z$. &
\ixeq{eq:full-schur}, \ixeq{eq:chemical-lift}, \ixeq{eq:ageactual}\\
$\rho_m,\pi,q,P$ &
Density~$\rho_m=\bar R/J$, pressure~$\pi=K\rho_m^\gamma$, radial integral~$q$ of the effective force, and difference~$P=\pi-q$. &
\ixeq{coll:physicalode}\\
$I_A,z,\kappa_c$ &
Dyadic time interval~$A\le 1+t<2A$ in~$[0,T]$, exponent~$1-1/m<z<1$, and weight~$\kappa_c(t,d)=d^m e^{-ctd^m}$. &
\begingroup\RevisionInk{}\ixeq{eq:II}, \ixeq{eq:strict-exponents}, \ixeq{eq:local-rates}\endgroup{}\\
\ixgroup{\begingroup\RevisionInk{}The displacement and the density variation\endgroup{}}
\begingroup\RevisionInk{}$T_s,\mathcal T,\mathcal N$\endgroup{} &
\begingroup\RevisionInk{}$T_s=F_s/b_s$, $\mathcal T=T_s^{-1}$. The test fields in~$\mathcal N$ satisfy~$\operatorname{div}(R_0 y)=0$.\endgroup{} &
\begingroup\RevisionInk{}\ixloc{Lemma}{kn:transport}, \ixeq{den:radial}\endgroup{}\\
$\Delta_n,Q_n,V_n$, $W_h,m_n(h)$ &
Dyadic angular multiplier, $Q_n=n^3\Delta_n$, $V_n=Q_n x$, layer~$h/2<d<h$, and radial trace weight~$\min\{\sqrt{nh},(nh)^{-1/2}\}$. &
\ixeq{eq:layer-norms}, \ixeq{eq:null-radial}\\
$M_n,u_{nh}$, $M,\mathfrak U$ &
Suprema of the~$H^1(B)$ norm of~$V_n$ and the~$L^2(W_h)$ norm of its gradient. Here~$M^2=\sum_n M_n^2$ and~$\mathfrak U^2=M^2+\sum_{n,h}u_{nh}^2$. &
\ixeq{eq:layer-norms}, \ixeq{eq:layer-improvement}\\
\begingroup\RevisionInk{}$p_0,\phi$\endgroup{} &
\begingroup\RevisionInk{}For~$r=R_*-d$, $p_0=r^2R_0$ and~$\phi=r^{-2}\partial_d p_0$.\endgroup{} &
\begingroup\RevisionInk{}\ixeq{den:radial}\endgroup{}\\
$\mathcal Q,K_{n,O},S(t)$ &
On an enlarged band, $\mathcal Q z=C_{\rm rad}z/R_0$. The pressure form defines~$K=K_{n,O}$ in the viscous inner product and~$S(t)=e^{-tK}$. &
\ixeq{eq:fixed-density-form}, \ixeq{eq:layer-duhamel}\\
$U_-,U_+(L)$ &
The~$\ell^2$ norms of~$u_{nh}$ on~$nh\le\delta$ and~$nh\ge L$. &
\ixeq{eq:fixed-shallow}, \ixeq{eq:fixed-deep}\\
\bottomrule
\end{tabularx}\par

\clearpage
\noindent
\begin{tabularx}{\linewidth}{@{}>{\raggedright\arraybackslash}p{.20\linewidth}>{\raggedright\arraybackslash}X>{\raggedright\arraybackslash}p{.23\linewidth}@{}}
\ixhead

\ixgroup{Material limits and sharp decay}
$\chi_\infty,\eta_\infty$ &
Limits of the meridional map~$\chi$ and of the full map~$\eta$ in the rotating frame. The latter uses the original labels. &
\ixloc{Cor.}{r4:maps}\\

$b,y_t,n_t,\mathcal H_t$ &
Signed outward height~$b$ (also written~$B$ or~$B_\Gamma$), normal graph, outward unit normal, and mean curvature. &
\ixloc{Cor.}{r5:surface-geometry}\\
$D,A,B_1$ &
Signed enthalpy difference, $A=D(0,\cdot)$, and~$B_1=\partial_u D(0,\cdot)$ in the inward reference coordinate. &
\ixeq{surf:signed}, \ixeq{eq:slope-derivative}\\
$\beta_\rho,j_\chi,c_J$ &
Inward enthalpy slope, surface area Jacobian, and~$c_J=2\mu\gamma/(2\mu+\lambda)$. &
\ixeq{eq:attack-slope-law}\\
\begingroup\RevisionInk{}$\delta,e,\mathcal L$\endgroup{} &
Dilation amplitude, squared size of the initial data, and excess mechanical energy. &
\begingroup\RevisionInk{}\ixloc{Thm.}{thm:attack-dilation-full}\endgroup{}\\
\bottomrule
\end{tabularx}\par
\endgroup
\clearpage
\phantomsection\pdfbookmark[1]{Declarations}{decl}
\addtocontents{toc}{\protect\contentsline{section}{Declarations}{\thepage}{decl.1}}
\section*{Declarations}
\begingroup\raggedright

\noindent\textbf{Funding.}
Ming Cheng is supported by the Natural Science Foundation of Jilin Province
(No.~20260102253JC) and the National Natural Science Foundation of China
(No.~12371191).
\par\noindent Zhiwu Lin is supported in part by the National Natural Science Foundation of China
(No.~12494544).
\par\noindent Yucong Wang was supported in part by the National Natural Science Foundation
of~China (No.~12501290), the Science and Technology Innovation Program of
Hunan Province (\mbox{No.~2026RC3168}), the Natural Science Foundation of Hunan
Province (No.~2025JJ60068), the Scientific Research Fund of the Hunan
Provincial Education Department (No.~25B0150), the 111~Project
(No.~D23017), and the Program for Science and Technology Innovative
Research Teams in Higher Educational Institutions of Hunan Province, China.

\par\endgroup

\smallskip
\noindent\textbf{Author contributions.}
The authors share responsibility for the mathematical analysis and the preparation of the manuscript.

\smallskip
\noindent\textbf{Competing interests.}
The authors declare no competing interests.

\smallskip
\noindent\textbf{Data availability.}
No datasets were generated or analyzed in this theoretical study.

\smallskip
\noindent\textbf{Use of generative AI.}
The authors used OpenAI Codex to edit the manuscript, review the dependencies among the proofs, and check citations and cross-references.

\phantomsection\pdfbookmark[1]{References}{refs}
\addtocontents{toc}{\protect\contentsline{section}{References}{\thepage}{refs.1}}

\end{document}